\documentclass[11pt,reqno,a4paper]{amsart}
\usepackage[T1]{fontenc}
\usepackage{lmodern}
\usepackage[a4paper,left=0.85in,right=0.85in,top=0.9in,bottom=0.9in]{geometry}
\usepackage{amsmath,amsthm,amssymb,mathtools,mathrsfs,enumitem,booktabs,longtable,array, xcolor}
\usepackage[hidelinks]{hyperref}
\hypersetup{
    pdftitle={K\"ahler--Ricci Flow from Positive Closed Currents on Noncompact Complex Manifolds},
    pdfauthor={Soumya Ganguly},
    pdfsubject={K\"ahler--Ricci flow, weak initial currents and instantaneous completeness}
}
\newtheorem{theorem}{Theorem}[section]
\newtheorem{lemma}[theorem]{Lemma}
\newtheorem{proposition}[theorem]{Proposition}
\newtheorem{corollary}[theorem]{Corollary}

\theoremstyle{definition}

\newtheorem{example}[theorem]{Example}
\theoremstyle{remark}
\newtheorem{remark}[theorem]{Remark}
\newcounter{krfproofstep}[theorem]
\newcommand{\krfstep}{\refstepcounter{krfproofstep}Step~\thekrfproofstep}
\newcommand{\ddbar}{\sqrt{-1}\,\partial\bar\partial}
\newcommand{\ii}{\sqrt{-1}}
\newcommand{\Ric}{\operatorname{Ric}}
\newcommand{\tr}{\operatorname{tr}}

\newcommand{\PSH}{\operatorname{PSH}}
\newcommand{\C}{\mathbb C}
\newcommand{\Vol}{\text{Vol}}
\newcommand{\R}{\mathbb R}
\newcommand{\Z}{\mathbb Z}
\newcommand{\D}{\mathbb D}

\newcommand{\B}{\mathbb B}
\newcommand{\OO}{\mathcal O}

\newcommand{\dist}{\operatorname{dist}}
\newcommand{\id}{\operatorname{id}}

\newcommand{\vol}{\operatorname{vol}}

\usepackage[expansion=false]{microtype}
\usepackage{esint}
\DeclareMathOperator{\supp}{supp}
\newcommand{\CP}{\mathbb{CP}}
\renewcommand{\epsilon}{\varepsilon}
\providecommand{\E}{\mathbb E}
\DeclareMathOperator{\capBT}{Cap}

\title[K\"ahler--Ricci flow from currents]{K\"ahler--Ricci Flow from Positive Closed Currents on Noncompact Complex Manifolds}
\author{Soumya Ganguly}
\address{Department of Mathematics, Rutgers University--New Brunswick, Piscataway, NJ 08854, USA}
\email{soumya.ganguly@rutgers.edu}
\date{}
\begin{document}

\begin{abstract}
We study the correspondence between instantaneously
complete K\"ahler--Ricci flows and their weak initial
currents on noncompact complex manifolds. In every
complex dimension, we prove that each such flow has
a weak initial limit. This limit is a positive closed
$(1,1)$-current with vanishing Lelong numbers.
Two such flows with the same initial current agree
throughout their common interval of existence.

On manifolds admitting a complete negative
K\"ahler--Einstein metric, we construct a canonical
K\"ahler--Ricci flow from every such current. The flow
is smooth for all positive times and, after normalization,
converges smoothly on compact subsets to the complete
K\"ahler--Einstein metric. We establish several geometric
criteria for instantaneous completeness, including
hyperconvexity in the Stein case.

For relatively compact domains, we characterize
Steinness by the existence of an instantaneously
complete immortal flow from every such current,
provided the complex Hessian of a bounded smooth
function on the domain dominates an ambient
K\"ahler metric. In particular, the correspondence
holds on every bounded pseudoconvex domain in
complex Euclidean space, without any boundary
regularity assumption.

In every complex dimension at least three, we construct
non-Stein domains in complex Euclidean space that admit
complete negative K\"ahler--Einstein metrics but no
instantaneously complete flow from the Euclidean metric,
even for a short time. In complex dimension two, if a
domain in a Stein surface admits a complete negative
K\"ahler--Einstein metric, then the domain is Stein,
without any assumption of relative compactness.
\end{abstract}

\maketitle

\tableofcontents

\section{Introduction and Main Results}\label{sec:introduction}

Since the work of Cao \cite{Cao1985}, the K\"ahler--Ricci
flow has played an important role in the study of the
geometry of compact K\"ahler manifolds. For a smooth
initial K\"ahler metric, the maximal existence time is
determined by the evolution of its K\"ahler class, and
the long-time behavior of the flow is closely related to
the geometry of the canonical bundle
\cite[Theorem~3.1 and \S5]{TosattiKAWA2018}.

On a noncompact manifold one must also account for
the geometry at infinity. We are interested in flows
which are complete at every positive time, even when
the initial metric is incomplete or the initial datum
is a current which need not define a distance.

Let $M$ be a connected complex manifold of complex
dimension $n\geq1$. We consider the K\"ahler--Ricci flow
\begin{equation}\label{eq:main-flow}
    \frac{\partial g(t)}{\partial t}=-\Ric(g(t))
\end{equation}
with initial condition
\begin{equation}\label{eq:intro-trace}
    g(t)\rightharpoonup T\qquad(t\downarrow0),
\end{equation}
where $T$ is a positive closed $(1,1)$-current on $M$
and the convergence is in the sense of currents. We
identify a K\"ahler metric with its associated form
and write $g_{\R}$ for the underlying Riemannian metric.
A smooth solution $g(t)$ of \eqref{eq:main-flow}
on $(0,S)$ is called instantaneously complete if
$g(t)$ is complete for every $t\in(0,S)$, and
immortal if $S=\infty$.

We seek to determine which currents arise in
\eqref{eq:intro-trace} and to what extent the initial
current determines the flow.

\subsection{Initial currents and uniqueness}

For the Ricci flow from a smooth initial metric, the
classical results of Shi \cite[Theorem~2.1]{Shi1997Kahler}
and Chen--Zhu \cite[Theorem~1.1]{ChenZhuRicciFlowUniqueness}
give short-time existence and uniqueness in the class
of complete flows of bounded curvature when the initial
metric is complete and has bounded curvature.

More recently, Huang--Peng
\cite[Corollary~1.2]{HuangPeng2026Pseudolocality}
obtained short-time uniqueness among smooth complete
Ricci flows when the initial metric is complete, has
Ricci curvature bounded below and has uniformly positive
injectivity radius.

For possibly incomplete initial metrics, Huang--Peng
\cite[Theorem~1.1]{HuangPeng26} proved short-time
uniqueness for instantaneously complete Chern--Ricci
flows under curvature, comparison and positivity
hypotheses on the smooth initial metric and a complete
Hermitian reference metric, both K\"ahler outside a
compact set.

On surfaces, Giesen--Topping
\cite[Theorem~1.3]{GiesenToppingIncompleteSurfaces2011}
constructed an instantaneously complete Ricci flow
from every smooth metric, and Topping
\cite[Theorem~1.1]{ToppingUniquenessInstantaneouslyComplete2013}
proved uniqueness. In a fixed conformal class the
area form determines the metric. This makes it natural
to prescribe a measure as initial data. Topping--Yin
established existence for every nonzero nonatomic Radon
measure \cite[Theorem~1.2]{ToppingYinSmoothingMeasures2024}
and subsequently proved uniqueness
\cite[Theorem~1.1]{ToppingYinUniquenessMeasures}.

Conversely, Peachey--Topping
\cite[Theorem~1.7]{ToppingPeachey2025} proved that the
area measures of every instantaneously complete Ricci
flow on a surface converge weakly as $t\downarrow0$
to a nonatomic Radon measure. They then asked how this
correspondence extends to higher dimensions.

On a Riemann surface the Lelong number of a positive
$(1,1)$-current at a point equals its mass there.
With vanishing Lelong numbers in place of the absence
of atoms, we extend the initial measure theorem of
Peachey--Topping and the uniqueness theorem of
Topping--Yin to arbitrary complex dimension.

\begin{theorem}\label{thm:intro-uniqueness}
Let $M$ be a complex manifold. Every smooth
instantaneously complete K\"ahler--Ricci flow on $M$
admits a weak initial limit which is a positive closed
$(1,1)$-current with vanishing Lelong numbers.
Moreover, any two smooth instantaneously complete
K\"ahler--Ricci flows on $M$ with the same weak initial
limit coincide on their common interval of existence.
\end{theorem}

The scalar curvature bound $R_{g(t)}\geq-n/t$ for
instantaneously complete flows
(Proposition~\ref{prop:complete-volume}) gives the
local mass bounds used to recover $T$. For uniqueness,
a difficulty appears already on the ball in dimension
$n\geq2$. Two smooth complete metrics ordered at time
zero can lose their order immediately
(Proposition~\ref{v5:prop:tensor-failure}).
Theorem~\ref{v4:thm:comparison} compares the integrated
logarithms of the volume densities at two possibly
different times. At equal times, for instantaneously
complete flows with $T_1\leq T_2$, it gives
\[
    \int_0^t\log\frac{g_1(s)^n}{g_2(s)^n}\,ds\leq0
    \quad\text{almost everywhere on }M
\]
for every common time $t>0$. By Lemma~\ref{p1:l:v3localgauge}
applied to each flow with the same volume form, the
integral converges in $L^1_{\rm loc}(M)$. If $T_1=T_2$,
interchanging the two flows shows that the integral
vanishes. Hence $g_1(t)=g_2(t)$ by
\eqref{eq:intrinsic-scalar-increment}.

On a complex surface, combining
Theorem~\ref{thm:intro-uniqueness} with
\cite[Proposition~5.1]{HuangPeng26} also gives
uniqueness throughout the common existence interval
for instantaneously complete Riemannian Ricci flows
starting smoothly from the same K\"ahler metric and
remaining Hermitian for the given complex structure
(Corollary~\ref{cor:hermitian-surface-uniqueness}).

For zero initial measure, Peachey--Topping
\cite[Theorem~1.7]{ToppingPeachey2025} identified the
flow as the expansion of a complete hyperbolic metric.
The reason for this rigidity persists in higher
dimensions. If $g(t)$ starts from zero, so does
$\lambda g(t/\lambda)$ for every $\lambda>0$, and
uniqueness forces $g(t)/t$ to be independent of $t$.

\begin{corollary}\label{cor:intro-zero}
A connected complex manifold $M$ admits a complete
K\"ahler--Einstein metric $\eta$ with $\Ric(\eta)=-\eta$ if and
only if there exists a smooth instantaneously complete
K\"ahler--Ricci flow on $M$ with weak initial limit zero.
In this case, every such flow is given by $g(t)=t\eta$ on its
interval of existence and extends uniquely as an instantaneously
complete flow for all positive times.
\end{corollary}

A complete negative K\"ahler--Einstein metric is
therefore necessary for existence from every current
in Theorem~\ref{thm:intro-uniqueness}. We turn to the converse.

\subsection{The canonical evolution from a current}

Example~\ref{ex:incomplete-nonuniqueness} shows that
without completeness, uniqueness fails even for the
zero current on the unit ball $\B^n\subset\C^n$.
Indeed, as $R>1$ varies, the expanding Einstein flows
on the concentric balls of radius $R$ restrict to
distinct incomplete solutions of \eqref{eq:main-flow}
on $\B^n$, all with weak initial limit zero.
To see how completeness singles out a solution, we
pass to the scalar formulation of \eqref{eq:main-flow}.

For a smooth positive volume form $\nu$ on $M$, we write
$\theta=\theta_\nu=\ddbar\log\nu$ for the curvature form of
the induced Hermitian metric on the canonical bundle
$K_M$. Every positive closed $(1,1)$-current $T$ admits
a representation $T=\alpha+\ddbar\psi$, where $\alpha$
is a smooth closed real $(1,1)$-form and $\psi$ is
quasi-plurisubharmonic (Lemma~\ref{v5:lem:bott}).
Writing $g(t)=\alpha+t\theta+\ddbar U(t)$, we consider
the scalar equation
\begin{equation}\label{eq:intro-scalar}
    U_t=\log\frac{(\alpha+t\theta+\ddbar U)^n}{\nu},
    \qquad U(0)=\psi.
\end{equation}

For singular initial data we use the viscosity
formulation of Eyssidieux--Guedj--Zeriahi
\cite[Definitions~2.1--2.2]{EGZParabolic2015} and
Guedj--Lu--Zeriahi
\cite[Definitions~3.1--3.3]{GuedjLuZeriahi2021Viscosity},
adapted to potentials with poles in
Subsection~\ref{sec:scalar-equations}. We call a viscosity
subsolution $u$ of \eqref{eq:intro-scalar} admissible if
$\limsup_{(s,y)\to(0,x),\,s>0}u(s,y)\leq\psi(x)$
for every $x\in M$. The potential of an instantaneously
complete solution of \eqref{eq:main-flow} with initial
current $T$ dominates every such $u$ on its interval of
existence (Lemma~\ref{v5:lem:local-compare}).

The expanding solution in Corollary~\ref{cor:intro-zero}
suggests how to construct admissible subsolutions.
For $\alpha=0$ and $\psi=0$, substituting $U=nt(\log t-1)+t\varphi$
in \eqref{eq:intro-scalar} gives
\begin{equation}\label{eq:stationary}
    (\theta_\nu+\ddbar\varphi)^n=e^\varphi\nu.
\end{equation}
We denote the class of stationary viscosity subsolutions
of \eqref{eq:stationary} by $\mathcal A_\nu$.

\begin{theorem}\label{intro:canonical}
Suppose $\mathcal A_\nu\ne\varnothing$.
For every positive closed $(1,1)$-current
$T=\alpha+\ddbar\psi$, the pointwise supremum $U_T$
of the admissible subsolutions of \eqref{eq:intro-scalar}
on $(0,\infty)\times M$ is itself admissible, and
$U_T(t)\to\psi$ in $L^p_{\rm loc}(M)$ as $t\downarrow0$
for every $1\leq p<\infty$. The positive closed currents
\[
    g_T(t)=\alpha+t\theta_\nu+\ddbar U_T(t)
\]
depend only on $T$. Every smooth instantaneously
complete solution of \eqref{eq:main-flow} with weak
initial limit $T$ agrees with $g_T$ throughout its
interval of existence.
\end{theorem}

For zero initial data the stationary hypothesis is
also necessary. An admissible subsolution of
\eqref{eq:intro-scalar} on any interval $(0,S)$, $S>0$,
already implies
$\mathcal A_\nu\ne\varnothing$. In this case
$\varphi_*=\sup_{\varphi\in\mathcal A_\nu}\varphi$
belongs to $\mathcal A_\nu$ and
$g_0(t)=t(\theta_\nu+\ddbar\varphi_*)$
(Theorem~\ref{thm:v14-stationary}).

We call $g_T$ the \emph{canonical evolution} from $T$.
If $\mathcal A_\nu\ne\varnothing$, this evolution exists
for every positive closed $(1,1)$-current $T$ and all
positive times (Theorem~\ref{v5:thm:perron}).
Restarting it at time $a>0$ gives
$g_{g_T(a)}(s)=g_T(a+s)$ for $s>0$
(Corollary~\ref{v5:cor:perron-restart}).

Under the same hypothesis, $t^{-1}g_T(t)$ converges weakly
to $g_0(1)$ as $t\to\infty$, independently of $T$.
If the Lelong numbers of $T$ vanish, the densities of the
normalized nonpluripolar measures $t^{-n}\langle g_T(t)^n\rangle$
relative to $\nu$ converge to $e^{\varphi_*}$ in
$L^p_{\rm loc}(M)$ for every $1\leq p<\infty$
(Theorem~\ref{thm:v14-weak-transfer}).

Without a stationary subsolution even the lifespan
can depend on the growth of the initial potential.
On $\C^n$ the maximal lifespan of an instantaneously
complete flow from $\ddbar(L\log(1+|z|^2))$, $L>0$,
is $L/n$, although the evolving Bott--Chern class
contains a K\"ahler metric for all positive times
(Corollary~\ref{cor:affine-lifespan}, using
\cite[Theorem~1.1]{ChauLiShen2018}). The same upper
bound holds for every flow converging smoothly
locally to this metric at time zero.

On products of Riemann surfaces, for sums of pullbacks
of nonatomic measures, the shortest lifespan of the
factors determines the lifespan of the product
(Proposition~\ref{v3:prop:products}). More generally,
on $N\times F$ a current pulled back from $N$ cannot
start an instantaneously complete flow if $\dim_\C F>0$
and $F$ admits a complete K\"ahler metric with Ricci
curvature bounded below and nonnegative scalar curvature
(Proposition~\ref{p1:t:v3missing}).

\subsection{Regularization at positive times}

On a compact K\"ahler manifold, Guedj--Zeriahi
\cite[Theorem~A]{GuedjZeriahiRegularizing2017} showed
that a positive closed $(1,1)$-current in a K\"ahler
class with vanishing Lelong numbers gives rise to a
flow smooth at positive times. Di Nezza--Lu
\cite[Definition~1.2 and Theorem~1.3]{DiNezzaLu2017}
proved uniqueness in their class of weak solutions.

On noncompact manifolds, Huang--Lee--Tam
\cite[Theorem~1.1]{HuangLeeTam2019} for Chern--Ricci
flow and Chau--Lee \cite[Theorem~1.4]{ChauLee2020}
for K\"ahler--Ricci flow treated degenerate initial
forms under comparison and positivity hypotheses
involving a complete reference metric.

A positive Lelong number persists for a positive time
(Remark~\ref{rem:lelong-waiting}). Even the zero current
can give a singular evolution for every $t>0$.
In the examples of Theorem~\ref{thm:v14-crepant}, in
every dimension $n\geq2$, both the stationary potential
and its Monge--Amp\`ere density are continuous and the
density is strictly positive. Thus control of the
density alone cannot ensure smoothness. A complete
negative K\"ahler--Einstein metric gives the following
regularization theorem.

\begin{theorem}\label{thm:intro-existence}
Let $(M,\eta)$ be a complete K\"ahler--Einstein
manifold with $\Ric(\eta)=-\eta$. For every positive
closed $(1,1)$-current $T$ on $M$ with vanishing
Lelong numbers, the evolution $g_T(t)$
is a smooth K\"ahler--Ricci flow for all $t>0$
with weak initial limit $T$. Moreover,
\[
    g_T(t)^n\geq t^n\eta^n,\qquad
    R_{g_T(t)}\geq-\frac nt\qquad(t>0).
\]
\end{theorem}

For an instantaneously complete flow the volume bound
also follows from Proposition~\ref{prop:complete-volume}.
Here it holds even before completeness is known and
even when the initial nonpluripolar measure
$\langle T^n\rangle$ vanishes identically, as can
happen in a K\"ahler class (Example~\ref{ex:zero-nonpluripolar-mass}).
Where $T$ is already a smooth K\"ahler metric, the flow
extends smoothly to time zero locally
(Corollary~\ref{v6:cor:perron-smooth}).

The flow also gives a global approximation of potentials.
On a compact K\"ahler manifold $(M,\omega)$,
B{\l}ocki--Ko{\l}odziej
\cite[Theorem~1]{BlockiKolodziej2007} approximated
$\omega$-plurisubharmonic functions from above by
decreasing sequences of smooth $\omega$-plurisubharmonic
functions. In our setting $\alpha$ need not be positive,
and we can prescribe the perturbations of its class
in advance. For a closed real $(1,1)$-current $S$, we
write $[S]_{\rm BC}$ for its real Bott--Chern class.
Thus $[S]_{\rm BC}=[T]_{\rm BC}$ if and only if
$S-T=\ddbar u$ for some real distribution $u$ on $M$.

\begin{corollary}\label{cor:intro-global-approximation}
Let $(M,\eta)$ be a complete K\"ahler--Einstein manifold with
$\Ric(\eta)=-\eta$, and let $T=\alpha+\ddbar\psi$ be a positive closed
$(1,1)$-current with vanishing Lelong numbers, where $\alpha$ is a
smooth closed real $(1,1)$-form and $\psi$ is quasi-plurisubharmonic.
For every sequence $\varepsilon_j\downarrow0$ of positive numbers,
there exist smooth functions $\psi_j$ on $M$ decreasing pointwise to
$\psi$ such that
\[
    g_j=\alpha+\varepsilon_j\eta+\ddbar\psi_j>0,
    \qquad [g_j]_{\rm BC}=[T]_{\rm BC}+\varepsilon_j[\eta]_{\rm BC}.
\]
Moreover, $g_j\rightharpoonup T$ and
$\psi_j\to\psi$ in $L^p_{\rm loc}(M)$ for every $1\leq p<\infty$.
\end{corollary}

On a Stein manifold the regularity question for all
these currents reduces to a single test, namely
smoothness of the canonical evolution from zero.

\begin{theorem}\label{intro:stein-smooth}
On a Stein manifold $M$ the following are equivalent.
\begin{enumerate}[label=\textup{(\roman*)}]
\item For every positive closed $(1,1)$-current $T$
with vanishing Lelong numbers, $g_T$ is a smooth
immortal solution of \eqref{eq:main-flow} with weak
initial limit $T$.
\item The canonical evolution from zero exists and is a
smooth K\"ahler metric for each $t>0$.
\item $M$ admits a K\"ahler metric $\eta$ with
$\Ric(\eta)=-\eta$, possibly incomplete.
\item Some smooth positive volume form $\nu$ satisfies
$\theta_\nu>0$ and $\theta_\nu^n\geq\nu$.
\end{enumerate}
\end{theorem}

Theorem~\ref{R12:smooth} extends this characterization
under more general exhaustion hypotheses.
On a Stein manifold one can often verify smoothness
using bounded holomorphic functions alone.

Let $b_{\D}$ denote the complete K\"ahler--Einstein metric
on the unit disc satisfying $\Ric(b_{\D})=-b_{\D}$. We use the
infinitesimal Carath\'eodory pseudometric with the normalization
\begin{equation}\label{eq:intro-car-metric}
F_C(x;v)=\sup_{f\in\mathcal O(M,\D)}|df_x(v)|_{(b_{\D})_{\R}},
    \qquad v\in T_xM.
\end{equation}

\begin{theorem}\label{thm:intro-car-stein}
Let $M$ be a connected Stein manifold on which the infinitesimal
Carath\'eodory pseudometric is nondegenerate at every point. For
every positive closed $(1,1)$-current $T$ with vanishing Lelong
numbers, the evolution $g_T(t)$ is a smooth immortal
K\"ahler--Ricci flow with weak initial limit $T$. Moreover,
\[
    |v|_{(g_T(t))_{\R}}^2\geq t F_C(x;v)^2,
    \qquad t>0,\quad v\in T_xM.
\]
There is a K\"ahler--Einstein metric $\eta_*$ satisfying
$\Ric(\eta_*)=-\eta_*$ such that $g_0(t)=t\eta_*$ and
\[
    t^{-1}g_T(t)\longrightarrow\eta_*
    \quad\text{in }C^\infty_{\rm loc}(M)\qquad(t\to\infty).
\]
\end{theorem}

\subsection{Stability and long-time convergence}

For compact manifolds with negative first Chern class,
Cao \cite[\S3, pp.~371--372]{Cao1985} used the normalized
flow to construct a negative K\"ahler--Einstein metric.
For the canonical evolution, parabolic scaling
\eqref{eq:canonical-scaling} gives
\[
    t^{-1}g_T(t)=g_{T/t}(1).
\]
Thus the long-time limit is governed by stability at
the zero current at time one.

In Theorem~\ref{thm:intro-existence} we can separate
the roles of the complete background metric and the
volume form. By Theorem~\ref{thm:v13-general} the
conclusions hold with $g_T(t)^n\geq t^n\nu$ whenever
a complete K\"ahler metric $h$ and a smooth positive
volume form $\nu$ satisfy
\begin{equation}\label{eq:intro-reference-geometry}
    \Ric(h)\geq-Kh,\qquad
    \kappa h\leq\theta_\nu\leq Ch,\qquad
    \theta_\nu^n\geq\nu
\end{equation}
for some $K\geq0$ and $C\geq\kappa>0$.
The limiting Einstein metric can be characterized
by comparing volume forms.

\begin{theorem}\label{thm:intro-convergence}
Under \eqref{eq:intro-reference-geometry} there is a
K\"ahler metric $\eta_*$ with $\Ric(\eta_*)=-\eta_*$
such that $g_0(t)=t\eta_*$ and, for every positive closed
$(1,1)$-current $T$ with vanishing Lelong numbers,
\[
    t^{-1}g_T(t)\longrightarrow\eta_*
    \quad\text{in }C^\infty_{\rm loc}(M)
    \qquad(t\to\infty).
\]
Among K\"ahler--Einstein metrics with Einstein constant
$-1$, the metric $\eta_*$ is uniquely characterized by
$\widetilde\eta^n\leq\eta_*^n$ for every such metric
$\widetilde\eta$. If one of these metrics is complete,
it equals $\eta_*$.
\end{theorem}

For an instantaneously complete immortal flow,
Theorem~\ref{thm:intro-uniqueness} recovers the initial
current. We also obtain convergence of the time
averages of the logarithmic volume ratio, including
the contribution from times near zero.

\begin{theorem}\label{p1:t:v4late}
Let $\eta$ be a complete K\"ahler metric on $M$
with $\Ric(\eta)=-\eta$.
Every smooth instantaneously complete immortal
K\"ahler--Ricci flow $g(t)$ on $M$ satisfies
\[
    t^{-1}g(t)\longrightarrow\eta
    \quad\text{in }C^\infty_{\rm loc}(M)
    \qquad(t\to\infty).
\]
Moreover, for $1\leq q<\infty$ the improper integral
below exists in $L^q_{\rm loc}(M)$ for each $t>0$, and
\[
    \frac1t\int_0^t\log\frac{g(s)^n}{s^n\eta^n}\,ds
    \longrightarrow0\quad\text{in }L^q_{\rm loc}(M)
    \qquad(t\to\infty).
\]
\end{theorem}

When $T=\ell\eta_*+\ddbar\psi$ with $\ell\geq0$ and
$\psi$ bounded, the convergence in
Theorem~\ref{thm:intro-convergence} has rate $O(t^{-1})$
in every $C^k$ norm on compact sets. The same rate holds
uniformly on $M$ for the convergence of
$g_T(t)^n/(t^n\eta_*^n)$ to one
(Proposition~\ref{prop:bounded-density-rate} and
Corollary~\ref{cor:bounded-geometry-tensor-rate}).

More generally, smooth convergence on compact subsets
holds on any open set where the stationary envelope
defines a smooth K\"ahler metric and the initial
potential is locally bounded
(Corollary~\ref{v6:cor:perron-smooth}\textup{(ii)}).

The same stability theory applies at nonzero currents.
For a fixed smooth representative $\alpha$, suppose
$\psi_j\geq\psi$ and $\psi_j\to\psi$ in $L^1_{\rm loc}(M)$,
and that the corresponding currents are positive with
vanishing Lelong numbers. Under
\eqref{eq:intro-reference-geometry} the flows converge
smoothly on compact sets for positive times
(Proposition~\ref{v5:prop:stability}). With only a
stationary subsolution of \eqref{eq:stationary}, the
potentials still converge locally in capacity and the
nonpluripolar volume densities in $L^p_{\rm loc}(M)$,
$1\leq p<\infty$, uniformly on compact time intervals
in $(0,\infty)$ (Proposition~\ref{v7:thm:perron-stability}).

\subsection{Instantaneous completeness}

On a Riemann surface covered by the disc,
Topping--Yin \cite[Theorem~1.1]{ToppingYinUniquenessMeasures}
obtained a unique instantaneously complete immortal
flow from every nonatomic Radon measure. In this
case the volume estimate of
Theorem~\ref{thm:intro-existence} reads $g_T(t)\geq t\eta$
and already gives completeness. In higher dimensions
a lower bound for the determinant allows the metric
to become small in the direction tangent to a curve.

For flows constructed by exhaustion, the issue is whether
a curve escaping to infinity can acquire finite length
in the limit. A noncompact manifold is \emph{hyperconvex}
if it admits a bounded negative plurisubharmonic function
$\rho$ with $\{\rho<-\varepsilon\}\Subset M$ for every
$\varepsilon>0$. Such a function detects escape to
infinity, since $\rho(x)\to0$ as $x$ leaves compact sets.

\begin{corollary}\label{heat:thm:hyper}\label{thm:intro-completeness}
Let $M$ be hyperconvex and $(D_j)$ an exhaustion of $M$.
Suppose that smooth instantaneously complete solutions
of \eqref{eq:main-flow} on $(0,\infty)\times D_j$ converge
in $C^\infty_{\rm loc}((0,\infty)\times M)$ to a family
of K\"ahler metrics $g(t)$. Then $g(t)$ is complete for
every $t>0$.

In particular, suppose $M$ admits a smooth positive
volume form $\nu$ with $\theta_\nu>0$ and $\theta_\nu^n\geq\nu$.
If $M$ admits an exhaustion by smoothly bounded
relatively compact strongly pseudoconvex domains,
or a proper surjective holomorphic map onto a
positive-dimensional Stein manifold with such an
exhaustion whose boundaries avoid the critical values,
then every positive closed $(1,1)$-current $T$ with
vanishing Lelong numbers admits a unique smooth
instantaneously complete immortal flow $g_T$ solving
\eqref{eq:main-flow} with weak initial limit $T$.
\end{corollary}

The key is to bound $-\rho$ away from zero on each ball
of the limiting metric. We obtain this bound by applying
a Harnack inequality for the heat equation on the
exhausting domains
(Proposition~\ref{prop:psh-length-comparison}).
In Lemma~\ref{heat:lem:harnack} we derive this estimate
from Cheng's inequality
\cite[Theorem~3.9\textup{(ii)}, p.~787]{ChengTimeDependent2017}.
Every closed ball therefore lies in a relatively compact
sublevel set of $\rho$.

On a hyperconvex Stein manifold even a stationary
subsolution with singularities suffices, provided
its Lelong numbers vanish.

\begin{theorem}\label{R12:hyper}
Let $M$ be a hyperconvex Stein manifold. The following
conditions are equivalent.
\begin{enumerate}[label=\textup{(\roman*)}]
\item For some smooth positive volume form $\nu$, the
equation \eqref{eq:stationary} admits a viscosity
subsolution with vanishing Lelong numbers.
\item $M$ admits a complete K\"ahler metric $\eta$
with $\Ric(\eta)=-\eta$.
\item For every positive closed $(1,1)$-current $T$
with vanishing Lelong numbers, $g_T$ is a smooth
instantaneously complete immortal solution of
\eqref{eq:main-flow} with weak initial limit $T$.
\item There exists a smooth instantaneously complete
solution of \eqref{eq:main-flow} with weak initial
limit zero on some interval $(0,S)$, $S>0$.
\end{enumerate}
These conditions are also equivalent to each of the
conditions in Theorem~\ref{intro:stein-smooth}.
\end{theorem}

In particular, the existence of a negative K\"ahler--Einstein
metric, even an incomplete one, implies the existence
of a complete one. Combining existence with
Theorem~\ref{thm:intro-uniqueness} gives the correspondence
suggested by the surface theory.

\begin{corollary}\label{cor:intro-hyperconvex-stein}
Let $M$ be a hyperconvex Stein manifold admitting a complete
K\"ahler--Einstein metric of negative Einstein constant.
Then taking the weak initial limit defines a bijection between
smooth instantaneously complete K\"ahler--Ricci flows on $M$
defined for all positive times and positive closed
$(1,1)$-currents on $M$ with vanishing Lelong numbers.
\end{corollary}

The correspondence holds on a Riemann surface precisely
when its universal cover is the disc
(Corollary~\ref{cor:surface-correspondence}).
In every dimension the equivalences in
Theorem~\ref{R12:hyper} hold as soon as some covering
space is hyperconvex and Stein
(Corollary~\ref{R12:cover}\textup{(ii)}).
The correspondence also holds on quotients of
homogeneous complete negative
K\"ahler--Einstein manifolds by free, properly
discontinuous groups of holomorphic isometries
(Corollary~\ref{cor:homogeneous-einstein}).

A proper map sends curves escaping to infinity to
curves escaping to infinity. Thus distance estimates
on the base can also give completeness on $M$.
Under the volume and proper map hypotheses of
Corollary~\ref{heat:thm:hyper}, the correspondence holds
if the base admits a complete K\"ahler metric of uniformly
negative holomorphic sectional curvature outside a
compact set (Corollary~\ref{v5:cor:proper-negative}).
For a noncompact hyperbolic Riemann surface as base,
the condition on the boundaries of the exhaustion
is automatic (Corollary~\ref{cor:hyperbolic-base-complete}).

Another family arises by pulling back the universal
cover of a complex torus along a holomorphic map with
finite fibers from a compact negative K\"ahler--Einstein
manifold. The correspondence holds on each connected
component of the pullback and on its product with a
compact negative K\"ahler--Einstein manifold, even for
currents which do not split over the factors
(Corollary~\ref{cor:torus-induced-cover}).

\subsection{Stein domains and holomorphic maps}

Mok--Yau \cite[\S3.2, pp.~52--53]{MokYau} characterized
relatively compact Stein domains in Stein manifolds by
the existence of a complete negative K\"ahler--Einstein
metric. On smoothly bounded strictly pseudoconvex
domains in $\C^n$, Ge--Lin--Shen
\cite[Theorem~1.1]{KRflowpscvdom2019} constructed
instantaneously complete immortal solutions of \eqref{eq:main-flow}
from incomplete K\"ahler metrics with uniformly bounded
covariant derivatives of the curvature tensor.

For a relatively compact domain $D$ in a complex
manifold $X$, suppose that a neighborhood of
$\overline D$ admits a holomorphic immersion into $\C^N$.
Under this hypothesis the author proved that $D$ is
Stein if and only if it admits a complete expanding
K\"ahler--Ricci soliton with complete soliton field
\cite[Theorem~1.1 and Remark~3.6\textup{(2)}]{GangulyKRsol2026Paper21}.
For the flow we can replace the immersion hypothesis
by a lower bound on the complex Hessian of a bounded
smooth function on $D$. The flow may start from a
current without a global plurisubharmonic potential.

\begin{theorem}\label{thm:intro-stein-domains}
Let $D\Subset X$ be a domain in a complex manifold.
Suppose that a neighborhood of $\overline D$ admits
a K\"ahler metric $b$ and that there exist a bounded
function $\rho\in C^\infty(D,\R)$ and a constant
$\delta>0$ such that
\[
    \ddbar\rho\geq\delta b\quad\text{on }D.
\]
Then the following conditions are equivalent.
\begin{enumerate}[label=\textup{(\roman*)}]
\item $D$ is Stein.

\item $D$ admits a complete K\"ahler--Einstein metric
$\eta$ satisfying $\Ric(\eta)=-\eta$.

\item For some $S>0$ there exists a smooth instantaneously
complete solution of \eqref{eq:main-flow} on $(0,S)\times D$
with weak initial limit zero.

\item Every positive closed $(1,1)$-current $T$ on $D$
with vanishing Lelong numbers admits a unique smooth
instantaneously complete immortal K\"ahler--Ricci flow
with weak initial limit $T$.
\end{enumerate}
\end{theorem}

The theorem applies whenever a neighborhood of
$\overline D$ admits a holomorphic immersion into
$\C^N$, in particular whenever $X$ is Stein
(Remark~\ref{v141:cor:paper21}). Thus for a bounded
domain in $\C^n$ the correspondence holds precisely
when the domain is pseudoconvex, regardless of the
regularity of its boundary.

Remark~\ref{v141:cor:paper21} also gives a domain in a compact complex
torus which satisfies the hypothesis of
Theorem~\ref{thm:intro-stein-domains} although no
neighborhood of its closure admits such an immersion.

For existence on a Stein manifold the inclusion
$D\hookrightarrow X$ can be replaced by a locally
biholomorphic map.

\begin{corollary}\label{cor:ambient-psh}
Let $\pi:M\to X$ be a locally biholomorphic map from
a Stein manifold to a complex manifold, with
$\pi(M)\Subset X$. Suppose a neighborhood of
$\overline{\pi(M)}$ admits a K\"ahler metric $b$ and
there is a bounded $\rho\in C^\infty(M,\R)$ with
$\ddbar\rho\geq\delta\pi^*b$ for some $\delta>0$.
Then $M$ admits a complete negative K\"ahler--Einstein
metric and the correspondence of
Corollary~\ref{cor:intro-hyperconvex-stein} holds on $M$.
There exists $c>0$ such that $g_T(t)\geq ct\pi^*b$
for every positive closed $(1,1)$-current $T$ with
vanishing Lelong numbers and every $t>0$.
\end{corollary}

Wu--Yau \cite[Theorem~1.3]{WuYauCover2018} use maps to
negatively curved targets to construct a complete
negative Einstein metric under curvature and comparison
hypotheses on a complete source. For a locally
biholomorphic map we can instead assume completeness
on the target and allow $\pi^*b$ to be incomplete.

\begin{corollary}\label{cor:intro-ambient-negative-curvature}
Let $(X,b)$ be a complete K\"ahler manifold with
holomorphic sectional curvature $H_b\leq-\kappa<0$.
Every Stein manifold $M$ admitting a locally
biholomorphic map $\pi:M\to X$ carries a
complete K\"ahler--Einstein metric $\eta$ satisfying
$\Ric(\eta)=-\eta$. Moreover, for every positive
closed $(1,1)$-current $T$ with vanishing Lelong
numbers, $g_T(t)$ is the unique smooth
instantaneously complete immortal K\"ahler--Ricci
flow with weak initial limit $T$, and
\[
    g_T(t)\geq\frac{(n+1)\kappa}{2n}\,t\pi^*b.
\]
\end{corollary}

Both corollaries follow from Theorem~\ref{thm:intro-ambient-flow},
which allows a complex Hessian to compensate for positive
holomorphic sectional curvature. There are limits to
what holomorphic maps alone can detect. In every dimension
$n\geq2$ we construct a Stein manifold with a complete
negative K\"ahler--Einstein metric. Every connected
unramified holomorphic covering of this manifold contains
a properly embedded copy of $\C$. Every holomorphic map
from the covering to a K\"ahler manifold of uniformly
negative holomorphic sectional curvature is constant
on this copy of $\C$ (Proposition~\ref{prop:v17-entire}).

For convex domains, the presence of an affine line
decides the question. Bracci--Saracco
\cite[Theorem~1.1]{BracciSaracco2009} showed that a convex
domain in $\C^n$ is biholomorphic to a bounded domain
precisely when it contains no complex affine line. The
same criterion determines whether the correspondence
holds. Passing to logarithmic coordinates gives a
parallel characterization for Reinhardt domains.

\begin{theorem}\label{thm:intro-convex-domains}
Let $M$ be a convex domain in $\C^n$ or a Reinhardt
domain in $(\C\setminus\{0\})^n$ with convex logarithmic
image $\Omega_M=\{(\log|z_1|,\ldots,\log|z_n|):z\in M\}$.
The following are equivalent.
\begin{enumerate}[label=\textup{(\roman*)}]
\item In the convex case $M$ contains no complex affine
line. In the Reinhardt case $\Omega_M$ contains no real
affine line.
\item $M$ admits a negative K\"ahler--Einstein metric.
\item $M$ admits a complete negative K\"ahler--Einstein metric.
\item Every positive closed $(1,1)$-current on $M$ with
vanishing Lelong numbers is the weak initial limit of
a unique smooth instantaneously complete immortal
K\"ahler--Ricci flow.
\end{enumerate}
\end{theorem}

Theorem~\ref{thm:v17-convex-domains} also characterizes
these domains by existence of a stationary subsolution
of \eqref{eq:stationary}. For general unbounded Stein
domains, even a smooth strongly pseudoconvex boundary
and the existence of such a subsolution together do
not guarantee a negative K\"ahler--Einstein metric
(Example~\ref{ex:unbounded-strongly-pseudoconvex}).

A smoothly bounded relatively compact strongly
pseudoconvex domain in a general complex manifold
may contain compact complex subvarieties of positive
dimension. In this setting van Coevering
\cite[Theorem~1.1]{VanCoevering2012} proved that
positivity of the canonical bundle is equivalent to
existence of a complete negative K\"ahler--Einstein
metric. We show that the same condition characterizes
existence of an instantaneously complete immortal flow
from every positive closed $(1,1)$-current with
vanishing Lelong numbers.

\begin{theorem}\label{thm:intro-strict-bound}
Let $D$ be a smoothly bounded relatively compact
strongly pseudoconvex domain in a complex manifold.
Then the following conditions are equivalent.
\begin{enumerate}[label=\textup{(\roman*)}]
\item The canonical bundle $K_D$ admits a smooth
Hermitian metric of strictly positive curvature.

\item $D$ admits a complete K\"ahler--Einstein metric
$\eta$ satisfying $\Ric(\eta)=-\eta$.

\item Every positive closed $(1,1)$-current $T$ on $D$
with vanishing Lelong numbers admits a unique smooth
instantaneously complete immortal K\"ahler--Ricci flow
with weak initial limit $T$.
\end{enumerate}
\end{theorem}

Near a divisor, we can prove completeness by bounding
a volume ratio on metric balls. Let $(D_j)$ be an
exhaustion of $M$ and let $g_j$ be instantaneously
complete solutions of \eqref{eq:main-flow} on
$(0,\infty)\times D_j$ satisfying $g_j(t)^n\geq t^n\nu$
for a continuous positive volume form $\nu$ on $M$.
Suppose that for some smooth positive volume form
$\Omega$ on $M$ with $\ddbar\log\Omega=0$, the function
$h=\log(\nu/\Omega)$ is bounded below and
$h(x)\to+\infty$ as $x\to\infty$ in $M$.
If a subsequence of the $g_j$ converges in
$C^\infty_{\rm loc}((0,\infty)\times M)$ to a family
of K\"ahler metrics $g(t)$, then $g(t)$ is complete
for every $t>0$ by Proposition~\ref{th:flat}.

In Proposition~\ref{prop:two-density-transfer} the
second volume form may have nonzero curvature.
The comparison there is with a sum of pullbacks of
K\"ahler metrics of nonpositive holomorphic sectional
curvature by holomorphic maps.

Let $D=\sum_iD_i$ be a reduced simple normal crossing
divisor on a smooth connected projective manifold
$\overline X$ with $K_{\overline X}+D$ ample.
We set $X=\overline X\setminus D$.
For rational numbers $a_i<1$ and a positive integer $m$
such that $ma_i\in\Z$ for every $i$, we set
\[
    L_{a,m}=K_{\overline X}^{\otimes m}\otimes
    \mathcal O_{\overline X}\!\left(\sum_i ma_iD_i\right).
\]
Suppose that for some such choice of $a_i$ and $m$
the line bundle $L_{a,m}$ admits a smooth Hermitian
metric satisfying the curvature bounds in
Theorem~\ref{thm:intro-logarithmic-pairs}.
Then every Stein manifold admitting a locally biholomorphic
map into $X$ carries a complete negative K\"ahler--Einstein
metric and satisfies the correspondence of
Corollary~\ref{cor:intro-hyperconvex-stein}.
The inequalities $a_i<1$ give precisely the growth
of the volume ratio needed near each component $D_i$.

If $L_{a,m}$ is unitary flat, its flat Hermitian metric
satisfies these bounds and $X$ itself is Stein
(Corollary~\ref{v10:thm:flat-log}).
When $\overline X=\mathbb P^n$ and $d=\deg D>n+1$,
we take $a_i=(n+1)/d$ for all $i$ and $m=d$.
Then $L_{a,d}$ is trivial.
Thus the correspondence holds in particular on
$\mathbb P^n\setminus D$ and on every Stein manifold
admitting a locally biholomorphic map into it
(Corollary~\ref{cor:projective-hypersurface}).

\subsection{Dependence of completeness on the initial current}

For the domains in Theorems~\ref{thm:intro-stein-domains}
and~\ref{thm:intro-strict-bound}, an instantaneously
complete flow exists from every positive closed
$(1,1)$-current with vanishing Lelong numbers as soon
as one exists from zero. In general, even a smooth flat
initial metric can fail to admit such a flow.

We construct a Stein domain $N\subset\C^n$ and a closed
complex submanifold $Z\subset N$ such that $M=N\setminus Z$
carries a complete K\"ahler--Einstein metric $\eta$ with
$\Ric(\eta)=-\eta$. By Corollary~\ref{cor:intro-zero}, the
instantaneously complete flow from zero is $t\eta$.
For the restricted Euclidean form $T$, however, the
canonical flow $g_T(t)$ extends smoothly across $Z$.
A half-open line segment in $M$ approaching a point
of $Z$ therefore has finite $g_T(t)$-length but
infinite length with respect to $t\eta$ for every $t>0$.

\begin{theorem}\label{C1}
For every pair of integers $2\leq k<n$ there is a Stein
domain $N\subset\C^n$, the complement of the zero set of
a polynomial, such that
\[
 Z=N\cap\{z_1=\cdots=z_k=0\}
\]
is a nonempty connected noncompact complex submanifold of
codimension $k$. The manifold $M=N\setminus Z$ is connected
and non-Stein and admits a complete K\"ahler metric $\eta$
satisfying
\[
    \Ric(\eta)=-\eta,\qquad \int_M\eta^n<\infty.
\]
For $T=(\ddbar |z|^2)|_M$ the following hold.
\begin{enumerate}[label=\textup{(\roman*)}]
    \item The canonical evolution $g_T(t)$ is a smooth
    solution of \eqref{eq:main-flow} on $(0,\infty)\times M$
    with weak initial current $T$ in the sense of
    \eqref{eq:intro-trace}. It is incomplete for every $t>0$.
    \item There is no smooth instantaneously complete
    solution of \eqref{eq:main-flow} with weak initial limit
    $T$ on any interval $(0,S)$, $S>0$.
\end{enumerate}
\end{theorem}

By \eqref{eq:counterexample-restriction}, $g_T(t)$ is
the restriction of a smooth metric on $N$.
Theorem~\ref{intro:canonical} forces any instantaneously
complete flow from $T$ to agree with $g_T$.
Although $g_T(t)$ is incomplete, its minimal heat
evolution preserves constants and satisfies the power
Harnack inequality (Remark~\ref{rem:heat-incomplete}).

More generally, let $Z$ be a closed analytic subset of
codimension at least two in a connected complex manifold $N$.
For data defined on $N$, the parabolic envelope exists on
$N\setminus Z$ if and only if it exists on $N$ for the same
time interval. Whenever it exists, the envelope on $N\setminus Z$
is the restriction of the one on $N$. The same conclusion
holds for the stationary envelope
(Theorem~\ref{thm:v12-hartogs}\textup{(i)} and
Proposition~\ref{prop:v17-stationary-deletion}).

\subsection{Holomorphic extension and the dimension of the complement}

The restriction $k<n$ in Theorem~\ref{C1} is essential.
Every holomorphic function on $M=N\setminus Z$
extends to $N$ by Hartogs' theorem
(Remark~\ref{rem:envelope-completeness-problem}).
In the presence of
a complete negative Einstein metric this extension
property precludes isolated points in the complement.

\begin{theorem}\label{intro:stein-extension}
Let $M$ be a domain in a connected Stein manifold $N$
such that $\OO(N)\to\OO(M)$ is bijective. If $M$ admits
a complete negative K\"ahler--Einstein metric, then
$N\setminus M$ is a closed analytic subset of $N$ of
complex codimension at least two and has no isolated points.
\end{theorem}

In particular, a compact complement must be empty
(Corollary~\ref{cor:envelope-compact-complement}).
Theorem~\ref{thm:stein-envelope} also gives a local
version in which one passes from a component of the
intersection with a coordinate ball to its envelope
of holomorphy. In complex dimension two an analytic
subset of codimension at least two is discrete, so the
local envelope adds no points. This removes the relative
compactness hypothesis in the direction of the
Mok--Yau theorem \cite[\S3.2]{MokYau} that deduces
Steinness from a complete negative Einstein metric.

\begin{corollary}\label{cor:stein-envelope-surface}
Let $M$ be a domain in a smooth complex
surface $X$.
If $M$ admits a complete K\"ahler--Einstein
metric $\eta$ satisfying
$\Ric(\eta)=-\eta$, then $M$ is locally
Stein in $X$.

If, in addition, $X$ is Stein, then
$M$ is Stein.
In particular, every domain in $\C^2$
admitting a complete negative
K\"ahler--Einstein metric is pseudoconvex.
\end{corollary}

\subsection{Organization of the paper}
\label{sec:intro-organization}

We treat the two directions of the correspondence together
because the same comparison argument underlies both.
Section~\ref{sec:preliminaries} gives the scalar formulation
of \eqref{eq:main-flow} and constructs the minimal heat
evolution. In Section~\ref{sec:initial} we recover the
weak initial current of an instantaneously complete flow
and deduce uniqueness from the comparison principle
of Theorem~\ref{v4:thm:comparison}.

For the converse, we start with a prescribed positive
closed $(1,1)$-current. In Section~\ref{sec:weak-evolution}
we construct its canonical evolution for all positive times
whenever \eqref{eq:stationary} admits a viscosity subsolution
(Theorem~\ref{v5:thm:perron}). Comparison with admissible
subsolutions (Lemma~\ref{v5:lem:local-compare}) shows that
every instantaneously complete flow from this current
agrees with the canonical evolution throughout its interval
of existence.

For initial currents with vanishing Lelong numbers,
Section~\ref{sec:smooth-existence} gives geometric criteria
for smoothness at positive times. Under
\eqref{eq:intro-reference-geometry}, we use stability at the
zero current in Section~\ref{sec:asymptotics} to prove smooth
convergence of the rescaled flow on compact subsets of $M$
(Theorem~\ref{thm:intro-convergence}).

To prove completeness in the limit of an exhaustion,
we derive lower bounds for distances in
Section~\ref{sec:general-length}. Section~\ref{app:applications}
applies these estimates to Stein domains, coverings
and complements of divisors. We conclude with the
counterexamples to instantaneous completeness in
Theorem~\ref{C1} and the obstruction to this construction
on domains in Stein surfaces
(Corollary~\ref{cor:stein-envelope-surface}).

\section{Conventions and Preliminaries}
\label{sec:preliminaries}

We first fix the normalizations for metrics, currents and
Monge--Amp\`ere measures. We then give the scalar formulation
of \eqref{eq:main-flow} and construct the minimal heat
evolution for \eqref{eq:heat-equation}. The maximum principles
in Section~\ref{sec:cutoff} will be used to compare flows
and to estimate lengths.

\subsection{Geometric conventions}

Unless otherwise specified, $M$ denotes a connected
complex manifold of complex dimension $n\geq1$.
A domain is a connected open set.
A \emph{Stein Riemann domain} over a complex manifold $X$
is a connected Stein manifold $M$ equipped with a
locally biholomorphic map $\pi:M\to X$.
We write $A\Subset M$ if $\overline A$ is compact
in $M$, and $x_j\to\infty$ in $M$ if $(x_j)$
eventually leaves every compact subset of $M$.
We denote by $\B^n$ the unit ball in $\C^n$.

We identify a Hermitian metric $g$ with its
associated positive $(1,1)$-form
\cite[Chapter~III, \S1.D]{DemaillyCADG}
and denote the associated Riemannian metric by
$g_{\R}$. We use the summation convention over
repeated indices and write
$g^{j\bar k}=(G^{-1})_{kj}$, where
$G=(g_{j\bar k})$. Thus,
in local holomorphic coordinates,
\begin{equation}\label{eq:metric-conventions}
    g=\ii g_{j\bar k}\,dz^j\wedge d\bar z^k,
    \qquad
    g_{\R}=2\operatorname{Re}
    (g_{j\bar k}\,dz^j\otimes d\bar z^k).
\end{equation}
Writing $J$ for the complex structure of $M$, we set
$v^{1,0}=(v-\ii Jv)/2$ for every real tangent vector $v$.
Then \eqref{eq:metric-conventions} gives
$|v|_{g_{\R}}^2=2|v^{1,0}|_g^2$.
We compute lengths of real curves with $g_{\R}$.
We take $d^c=\ii(\bar\partial-\partial)$, so that
$dd^c=2\ddbar$. For a Hermitian metric $g$,
we write $\Ric(g)$ for its Chern--Ricci form. By
\cite[Chapter~VIII, (6.6)--(6.7)]{DemaillyCADG},
\[
    \Ric(g)=-\ddbar\log\det(g_{j\bar k}).
\]
If $g$ is K\"ahler, the Chern and Levi--Civita
connections agree on $T^{1,0}M$, and hence
\begin{equation}\label{eq:kahler-real-ricci}
    \Ric(g)(V,W)=\Ric_{\R}(g_{\R})(JV,W)
\end{equation}
for real tangent vectors $V,W$.
On $\C^n$ we set
\begin{equation}\label{eq:euclidean-volume-convention}
    g_{\mathrm{Euc}}
    =\ii\sum_{j=1}^n dz^j\wedge d\bar z^j,
    \qquad
    dV_{\mathrm E}=g_{\mathrm{Euc}}^n.
\end{equation}
In particular,
\[
    g^n=\det(g_{j\bar k})\,dV_{\mathrm E},
    \qquad dV_{g_{\R}}=\frac{g^n}{n!}.
\]

For a positive Hermitian form $g$ and a real
$(1,1)$-form $\alpha$, we use
\[
    \tr_g\alpha
    =n\frac{\alpha\wedge g^{n-1}}{g^n}
    =\sum_{j=1}^n\lambda_j,
    \qquad
    |\alpha|_g^2=\sum_{j=1}^n\lambda_j^2,
\]
where $\lambda_j$ are the eigenvalues of $\alpha$
relative to $g$. If $\alpha\geq0$, the arithmetic--geometric mean
inequality gives
\begin{equation}\label{eq:trace-determinant}
    \tr_g\alpha
    \geq n\left(\frac{\alpha^n}{g^n}\right)^{1/n}.
\end{equation}
For positive Hermitian forms $g,b$, we also use
the elementary inequalities
\begin{equation}\label{eq:matrix-trace-control}
    \tr_b g\leq n\frac{g^n}{b^n}(\tr_g b)^{n-1},
    \qquad
    (\tr_g b)^{-1}b\leq g\leq(\tr_b g)b.
\end{equation}
We write $g\asymp b$ on a given set if
$C^{-1}b\leq g\leq Cb$ there for some $C\geq1$.

Our normalizations for the complex Laplacian
and scalar curvature are
\begin{equation}\label{eq:laplacian-conventions}
    \Delta_g u=\tr_g(\ddbar u)
    =g^{j\bar k}u_{j\bar k},
    \qquad
    R_g=\tr_g\Ric(g).
\end{equation}
For a K\"ahler metric $g$, we have
\begin{equation}\label{eq:real-complex-factors}
    \Delta_{g_{\R}}=2\Delta_g,\qquad
    R_{g_{\R}}=2R_g,\qquad
    |\nabla^{g_{\R}}u|_{g_{\R}}^2=2|\partial u|_g^2
\end{equation}
for real-valued functions $u$. In particular,
$\Delta_{\R^{2n}}=4\Delta_{g_{\mathrm{Euc}}}$,
where $\Delta_{\R^{2n}}$ denotes the ordinary
Euclidean Laplacian. We also write
\[
    \Gamma_g(u,v)
    =\operatorname{Re}
      \langle\partial u,\partial v\rangle_g,
    \qquad
    \Gamma_g(u)=\Gamma_g(u,u).
\]

Writing $z^j=x^j+\ii y^j$, we identify a Hermitian
matrix $H=A+\ii B$ with the real symmetric matrix
\[
    \iota(H)=
    \begin{pmatrix}
        A&B\\
        -B&A
    \end{pmatrix}.
\]
In these coordinates the complex structure has matrix
\[
    J=\begin{pmatrix}0&-I_n\\ I_n&0\end{pmatrix}.
\]
For $N\in\operatorname{Sym}(2n,\R)$ we set
\[
    p(N)=\tfrac12(N+J^TNJ),\qquad
    \mathcal H(N)=\tfrac12\iota^{-1}(p(N)).
\]
Thus $p$ is the projection onto the space of
$J$-invariant real symmetric matrices.
Equivalently, writing $N$ in block form,
\[
    \mathcal H(N)
    =\frac14\left(
       N_{xx}+N_{yy}+\ii(N_{xy}-N_{yx})
    \right).
\]
In particular, $\mathcal H(D^2u)=(u_{i\bar j})$.
The map $\mathcal H$ preserves semipositivity and satisfies
\begin{equation}\label{eq:complex-hessian-projection}
    \tr\mathcal H(N)=\tfrac14\tr N,
    \qquad N\in\operatorname{Sym}(2n,\R).
\end{equation}
Moreover,
\[
    \frac12\|N\|_{\rm op}
    \leq\|p(N)\|_{\rm op}
    \leq\|N\|_{\rm op},
    \qquad N\geq0,
\]
where $\|\cdot\|_{\rm op}$ denotes the operator norm.

Let $D'\Subset D$ be coordinate balls with
$\overline D$ contained in a holomorphic chart. For
$1<p<\infty$ and $P\in L^1(D)$ with distributional
Laplacian $f=\Delta_{\R^{2n}}P\in L^p(D)$, we have
\begin{equation}\label{eq:interior-scalar-poisson}
    \|P\|_{W^{2,p}(D')}\leq C_{D',D,p}
    \bigl(\|f\|_{L^p(D)}+\|P\|_{L^1(D)}\bigr).
\end{equation}
Indeed, by \cite[Theorem~9.15 and Lemma~9.17, (9.46)]{GilbargTrudinger2001},
the solution $v\in W^{2,p}(D)\cap W^{1,p}_0(D)$ of
$\Delta_{\R^{2n}}v=f$ satisfies
$\|v\|_{W^{2,p}(D)}\leq C_{D,p}\|f\|_{L^p(D)}$.
For a smooth radial probability kernel $\chi$ supported
in a ball about $0$ of radius less than
$\operatorname{dist}(D',\partial D)$, the mean-value
property applied to mollifications of $P-v$ gives
$P-v=(P-v)*\chi$ on $D'$ in distributions.
Differentiating $\chi$ through order two gives
$\|P-v\|_{W^{2,p}(D')}\leq C\|P-v\|_{L^1(D)}$,
which proves \eqref{eq:interior-scalar-poisson}.

Now let $P\in L^1(D)$. Suppose $b$ is a smooth positive Hermitian form near
$\overline D$, $\beta$ is a real $(1,1)$-form in $L^p(D,b)$
and $G=\beta+\ddbar P\geq0$ has locally integrable
coefficients with $\tr_b G\in L^p(D)$. By
\eqref{eq:complex-hessian-projection},
$f=4\tr_{g_{\rm Euc}}(G-\beta)$.
Since $b\asymp g_{\rm Euc}$ and $G\geq0$,
\eqref{eq:interior-scalar-poisson} gives
\begin{equation}\label{eq:local-poisson-control}
 \|P\|_{W^{2,p}(D')}\leq C_{D',D,p,b}\bigl(
     \|\tr_b G\|_{L^p(D)}
    +\|\beta\|_{L^p(D,b)}+\|P\|_{L^1(D)}\bigr).
\end{equation}
For $p>2n$ and $\gamma=1-2n/p$ we also have
\begin{equation}\label{eq:local-poisson-embedding}
    \|P\|_{C^{1,\gamma}(D')}\leq
       C_{D',p}\|P\|_{W^{2,p}(D')}
\end{equation}
by \cite[Theorem~7.26(ii)]{GilbargTrudinger2001}.

\medskip
\noindent\emph{Interior estimates for differences of potentials.}
By a coordinate cylinder we mean a product of a time
interval and a domain in a holomorphic chart.
Let $G_0,G_1$ be smooth positive Hermitian forms on an
open coordinate cylinder $Q$ and let $w$ be a smooth
real function on $Q$ with $G_1-G_0=\ddbar w$.
For $G_\sigma=(1-\sigma)G_0+\sigma G_1$,
integration of $\partial_\sigma\log\det G_\sigma$ gives
\begin{equation}\label{eq:potential-difference-identity}
 \log\frac{G_1^n}{G_0^n}
 =\int_0^1\Delta_{G_\sigma}w\,d\sigma.
\end{equation}
If $\partial_t w=\log(G_1^n/G_0^n)$, then for every
$Q'\Subset Q$ and integer $k\ge0$,
\begin{equation}\label{eq:potential-difference-estimate}
 \|w\|_{C^k(Q')}\le C_{Q',Q,k}\|w\|_{L^\infty(Q)}.
\end{equation}
The constants are uniform when the forms have common positive
lower and upper bounds and uniform bounds for their derivatives
on compact subcylinders.

Indeed, if $m_0I_n\le G_i\le M_0I_n$ for $i=0,1$ on an intermediate
cylinder, then \eqref{eq:complex-hessian-projection} gives
\[
 \frac{\tr N}{4M_0}
 \le\int_0^1\tr_{G_\sigma}\mathcal H(N)\,d\sigma
 \le\frac{\tr N}{4m_0}\qquad(N\ge0).
\]
Thus the real equation for $w$ is uniformly parabolic there.
By \cite[Theorem~4.9, p.~59]{Lieberman1996}, the interior
$C^{1+\gamma/2,2+\gamma}$ norm of $w$, $0<\gamma<1$, is
bounded by a constant times $\|w\|_{L^\infty(Q)}$.
After $j\ge1$ spatial differentiations, each term in which a
derivative falls on a coefficient involves at most $j+1$
spatial derivatives of $w$. Induction using the same estimate
on nested cylinders therefore bounds all spatial derivatives
by multiples of $\|w\|_{L^\infty(Q)}$. Successive differentiation
of the equation gives the mixed derivatives.

For a Hermitian metric $g$, we use the Chern
curvature tensor
\[
    R_{i\bar j k\bar l}
    =-\partial_i\partial_{\bar j}g_{k\bar l}
    +g^{p\bar q}
      (\partial_i g_{k\bar q})
      (\partial_{\bar j}g_{p\bar l}).
\]
The holomorphic sectional curvature is normalized by
\[
    H_g(x,\xi)
    =\frac{R_{i\bar j k\bar l}
      \xi^i\overline{\xi^j}
      \xi^k\overline{\xi^l}}
      {|\xi|_g^4},
    \qquad 0\ne\xi\in T_x^{1,0}M.
\]
Thus the Fubini--Study metric with local potential
$\log(1+|z|^2)$ has constant holomorphic sectional
curvature $2$.

We denote by $d_g$, $B_g(x,r)$ and
$\operatorname{Vol}_g$ the distance, metric balls
and Riemannian volume associated with $g_{\R}$.
By \cite[Theorem~6.19 and Corollary~6.21]{LeeRiemannian2018},
if $g$ is complete, then $\exp_x$ is defined on $T_xM$
and any two points are joined by a minimizing geodesic.
Thus the closed ball of radius $R$ about $x$ is compact,
since it is the image under $\exp_x$ of
$\{v\in T_xM:|v|_{g_{\R}}\le R\}$.

For a continuous, locally piecewise smooth curve
$\gamma:[a,b)\to M$, where $b\le+\infty$, we write
\[
 L_g(\gamma)=\sup_{a<r<b}\int_a^r
              |\dot\gamma(s)|_{g_{\R}}\,ds .
\]
We call $\gamma$ \emph{divergent} if for each compact $K\subset M$
there exists $r\in[a,b)$ such that $\gamma([r,b))\cap K=\varnothing$.
The metric $g$ is complete if and only if every divergent curve
has infinite length.
Indeed, a curve of finite length is Cauchy at
its endpoint. Conversely, from a nonconvergent
Cauchy sequence one can extract a subsequence
whose successive terms can be joined by
piecewise smooth arcs of lengths less than $2^{-j}$, $j\geq1$.
Their concatenation has finite length. If it met a compact set
arbitrarily late, the endpoints of a subsequence of the arcs
would converge, contrary to the choice of the Cauchy sequence.

In particular, a proper function $u\in C^1(M,\R)$ with bounded
$g_{\R}$-gradient implies completeness, since
\[
 |u(x)-u(y)|\leq\sup_M|\nabla^{g_{\R}}u|_{g_{\R}}\,d_g(x,y).
\]

For a locally bounded Borel function $F:TM\to[0,\infty)$
whose restriction to each real tangent space is a seminorm,
we define
\begin{equation}\label{eq:path-seminorm}
 L_F(\gamma)=\int F(\gamma(s);\dot\gamma(s))\,ds,\qquad
 d_F(x,y)=\inf_{\gamma:x\to y}L_F(\gamma).
\end{equation}
The integral is over the parameter interval of $\gamma$,
and the infimum is over piecewise smooth paths joining $x$ to $y$.
Reversal and concatenation of paths give symmetry and the
triangle inequality. Thus $d_F$ is a pseudodistance.
If $|v|_{g_{\R}}\ge cF(x;v)$ for all $v\in T_xM$ and $x\in M$,
with $c>0$, then $L_g\ge cL_F$ and $d_g\ge c d_F$.

For a K\"ahler solution $g(t)$ of \eqref{eq:main-flow}
on $(0,S)$, \eqref{eq:kahler-real-ricci} gives
\begin{equation}\label{eq:real-metric-evolution}
    \partial_t g_{\R}(t)=-\Ric_{\R}(g_{\R}(t)).
\end{equation}
Thus $G(\tau)=g_{\R}(2\tau)$ satisfies
$\partial_\tau G=-2\Ric_{\R}(G)$ for $0<\tau<S/2$.
By invariance of the Ricci form under constant
rescaling, for every $\lambda>0$,
\begin{equation}\label{eq:parabolic-scaling}
    g_\lambda(t)=\lambda g(t/\lambda),
    \qquad 0<t<\lambda S,
\end{equation}
is a solution of \eqref{eq:main-flow} with weak
initial limit $\lambda T$ whenever $g(t)$ has
weak initial limit $T$ on $(0,S)$.
This rescaling preserves instantaneous completeness.
Moreover, for any local biholomorphism $f:N\to M$,
the family $f^*g(t)$ satisfies \eqref{eq:main-flow}
with weak initial limit $f^*T$.

For a smooth family of K\"ahler metrics $g(t)$ we write
$P=\partial_t-\Delta_{g(t)}$. For smooth real-valued
functions $u,v$ of space and time and $f\in C^2(\R)$,
we have
\begin{equation}\label{eq:parabolic-product-chain}
\begin{aligned}
    P(uv)
    &=uPv+vPu-2\Gamma_{g(t)}(u,v),\\
    P(f(u))
    &=f'(u)Pu-f''(u)\Gamma_{g(t)}(u).
\end{aligned}
\end{equation}
If $g(t)$ solves \eqref{eq:main-flow} and $k=k(t)=g_{\R}(t)$,
then $\Delta_g=\tfrac12\Delta_k$ by
\eqref{eq:real-complex-factors}. In the Bochner formula
\cite[Problem~7-7, p.~223]{LeeRiemannian2018}, the Ricci
term in $\tfrac12\Delta_k|du|_k^2$ cancels the contribution
of $\partial_t k^{-1}$ to $\partial_t|du|_k^2$ by
\eqref{eq:real-metric-evolution}. Thus
\begin{equation}\label{eq:evolving-bochner-real}
    P|du|_k^2
    =2\langle du,dPu\rangle_k-|\nabla_k^2u|_k^2.
\end{equation}

For a real $(1,1)$-form
$\beta=\ii\beta_{j\bar k}\,dz^j\wedge d\bar z^k$,
we use the notation
$\beta(X,\overline Y)=\beta_{j\bar k}X^j\overline{Y^k}$
for the associated Hermitian form in the calculation
below and its applications.
For a holomorphic $(1,0)$-form $\lambda$ and a K\"ahler
metric $g$, let $\lambda^\sharp$ be the $(1,0)$-vector
with $g(X,\overline{\lambda^\sharp})=\lambda(X)$. Then
\begin{equation}\label{eq:holomorphic-covector}
 \Delta_g|\lambda|_g^2
 =|\nabla^{1,0}\lambda|_g^2+
   \Ric(g)(\lambda^\sharp,\overline{\lambda^\sharp}).
\end{equation}
In holomorphic normal coordinates the first derivatives of
the inverse metric vanish. Its traced mixed second derivative
is the negative of that of the metric with indices transposed,
giving the Ricci term by the K\"ahler symmetries.
Differentiating the holomorphic coefficients and their
conjugates gives the squared norm.
If $g(t)$ solves \eqref{eq:main-flow} and $\lambda$ is independent
of $t$, then
$\partial_t|\lambda|_{g(t)}^2
=\Ric(g(t))(\lambda^\sharp,\overline{\lambda^\sharp})$
by differentiation of the inverse metric. Hence
\begin{equation}\label{eq:holomorphic-covector-evolution}
 (\partial_t-\Delta_{g(t)})|\lambda|_{g(t)}^2
 =-|\nabla^{1,0}\lambda|_{g(t)}^2.
\end{equation}
The corresponding volume evolution is
\begin{equation}\label{eq:real-volume-evolution}
    \partial_t dV_{k(t)}
    =-\tfrac12 R_k\,dV_{k(t)}.
\end{equation}
Hence the formal adjoint of $P$ with respect to
$dV_{k(t)}\,dt$ is
\begin{equation}\label{eq:heat-adjoint}
    P^*=-\partial_t-\tfrac12\Delta_{k(t)}
                  +\tfrac12 R_k.
\end{equation}

\subsection{Positive currents and their potentials}
\label{sec:stein-exhaustion-criterion}

We denote by $\PSH(M)$ the set of
plurisubharmonic (psh) functions on $M$.
A quasi-plurisubharmonic (quasi-psh) function
is locally the sum of a psh function and a
smooth real-valued function. Unless otherwise
specified, such functions are not identically
$-\infty$ on any connected component.

For a smooth closed real $(1,1)$-form $\alpha$,
we write
\[
    \PSH(M,\alpha)
    =\{\psi:\psi\text{ is quasi-psh and }
                \alpha+\ddbar\psi\geq0\}.
\]
We call its elements $\alpha$-psh functions,
without requiring $\alpha\geq0$.

In local holomorphic coordinates we denote the Euclidean
ball of center $x$ and radius $r$ by $B_{\rm E}(x,r)$.
For $B=B_{\rm E}(x,r)$ we write
\[
    \fint_B v\,dV_{\rm E}
    =\frac{\int_B v\,dV_{\rm E}}{\int_B dV_{\rm E}}.
\]
If $v$ is psh on a neighborhood of $\overline B$, then
\cite[Chapter~I, (4.12)(c) and (5.3)]{DemaillyCADG}
gives the submean inequality
\begin{equation}\label{eq:psh-ball-mean}
    v(x)\leq\fint_B v\,dV_{\rm E}.
\end{equation}
By upper semicontinuity and \eqref{eq:psh-ball-mean},
\[
    \lim_{r\downarrow0}\fint_{B_{\rm E}(x,r)}v\,dV_{\rm E}=v(x).
\]
Adding a smooth function gives, for every quasi-psh function $u$,
\begin{equation}\label{eq:qpsh-ball-values}
    u(x)=\lim_{r\downarrow0}
    \fint_{B_{\rm E}(x,r)}u\,dV_{\rm E}.
\end{equation}
Consequently, an almost everywhere inequality between
quasi-psh functions holds everywhere. Whenever an
$L^1_{\rm loc}$ class has a quasi-psh representative, we use
this unique representative, including at its poles.

For a subharmonic function $u$ on a neighborhood of a
closed disc $\overline D\subset\C$, the maximum principle
\cite[Ch.~I, (4.14)]{DemaillyCADG} gives
$\sup_{\overline D}u=\sup_{\partial D}u$.
This applies in particular to the restriction of a psh
function to a complex line. The equality also holds if
the restriction is identically $-\infty$.

An exhaustion function $\rho$ on $M$ is understood to
satisfy $\rho<c_*$ on $M$ for some
$c_*\in\R\cup\{+\infty\}$, with
\[
    \{\rho<c\}\Subset M
    \qquad\text{for every }c<c_*.
\]
In the definition of hyperconvexity, we take $c_*=0$
and require $\rho$ to be bounded and plurisubharmonic.
Such an exhaustion need not be continuous.

Every Stein manifold admits a smooth strictly
plurisubharmonic exhaustion with $c_*=+\infty$
\cite[Ch.~I, Theorem~6.18 and its proof, p.~51]{DemaillyCADG}.
Conversely, by \cite[Theorem~5.2.10, p.~127]{Hormander1990},
a complex manifold $M$ is Stein if it admits a strictly
plurisubharmonic function $\chi\in C^2(M,\R)$ with
$\{\chi<c\}\Subset M$ for every $c\in\R$.
For $c_*<\infty$, a smooth strictly plurisubharmonic
exhaustion $\rho$ gives one with upper endpoint $+\infty$
by taking $(c_*-\rho)^{-1}$.

We will use the following two hypotheses on $M$.
\begin{enumerate}[label=\textup{(\Alph*)},ref=(\Alph*)]
\item\label{cond:intro-exhaustion}
$M$ admits an exhaustion by smoothly bounded,
relatively compact, strongly pseudoconvex domains.

\item\label{cond:intro-proper-map}
There exists a proper surjective holomorphic map
$\pi:M\to B$ onto a positive-dimensional Stein
manifold admitting an exhaustion by smoothly
bounded, relatively compact, strongly pseudoconvex
domains whose boundaries contain no critical
values of $\pi$.
\end{enumerate}

In condition~\ref{cond:intro-exhaustion} strict
pseudoconvexity is required only at the boundaries
of the exhausting domains.

\hypertarget{krf-stein-exhaustion}{For} a connected Stein manifold $M$, let $\chi$ be a smooth strictly plurisubharmonic
exhaustion with $c_*=+\infty$. We fix $o\in M$ and choose
regular values $c_j>\chi(o)$ with $c_j\nearrow\infty$
by \cite[Theorem~6.10]{LeesmoothmanifoldBook}.
Let $D_j$ be the component of $\{\chi<c_j\}$ containing $o$.
Then $\overline D_j\subset D_{j+1}$, and strict
plurisubharmonicity of $\chi$ gives strong pseudoconvexity
of the smooth boundary of $D_j$. For each $x\in M$, a path
from $o$ to $x$ lies in $\{\chi<c_j\}$ for all sufficiently
large $j$, by compactness of its image. Thus
$\bigcup_jD_j=M$, proving \ref{cond:intro-exhaustion}.

For a nonempty compact subset $K$ of a complex manifold $X$,
its \emph{holomorphic hull in $X$} is
\[
 \widehat K_X=\{x\in X: |f(x)|\leq\max_{y\in K}|f(y)|
                     \ \text{for every }f\in\OO(X)\}.
\]
The manifold $X$ is holomorphically convex if $\widehat K_X$
is compact in $X$ for every such $K$. For a domain in $\C^n$,
this is equivalent to Steinness, since the coordinates separate
points and give local holomorphic coordinates
\cite[Ch.~I, Definition~6.16]{DemaillyCADG}.

For a closed real $(1,1)$-current $T$, we denote
its real de Rham class by $[T]$ and its real
Bott--Chern class by $[T]_{\rm BC}$, the latter
being its class modulo $\ddbar$ of real
distributions.

Using the local plurisubharmonic potentials of
positive closed currents
\cite[Chapter~III, Proposition~1.19]{DemaillyCADG},
we obtain the global representation used in
\eqref{eq:intro-scalar}.

\begin{lemma}\label{v5:lem:bott}
Let $T$ be a positive closed $(1,1)$-current
on a complex manifold $M$. Then
\[
    T=\alpha+\ddbar\psi
\]
for some smooth closed real $(1,1)$-form $\alpha$
and $\psi\in\PSH(M,\alpha)$.

Any other such representation
$T=\alpha'+\ddbar\psi'$ is related to the first by
\[
    \psi'=\psi+f,\qquad
    \alpha'=\alpha-\ddbar f
\]
for some $f\in C^\infty(M,\R)$.
\end{lemma}

\begin{proof}
For a real distribution $h$ on an open set $D\subset M$,
we have
\begin{equation}\label{eq:ddbar-regularity}
    \ddbar h\text{ is smooth on }D
    \quad\Longrightarrow\quad
    h\in C^\infty(D,\R).
\end{equation}
Indeed, $\bar\partial(\partial h)=\ii\ddbar h$ is smooth.
By \cite[Chapter~I, Corollary~3.30]{DemaillyCADG}
applied to the $(1,0)$-current $\partial h$, it follows
that $\partial h$ is smooth. Since $h$ is real,
$\bar\partial h$ is smooth as well. The same corollary
applied to $h$ gives a smooth representative of $h$.
If $h$ is induced by a quasi-psh function, that function
agrees everywhere with the smooth representative by
\eqref{eq:qpsh-ball-values}.

On a locally finite coordinate cover $\{U_i\}$,
we choose psh potentials $\psi_i$ of $T$ and
a subordinate smooth partition of unity
$\{\lambda_i\}$. We define the distribution
\[
    \psi=\sum_i\lambda_i\psi_i,
\]
extending each summand by zero outside $U_i$.
On $U_i\cap U_j$, the distribution
$\psi_j-\psi_i$ is induced by a smooth
pluriharmonic function $h_{ji}$, since
$\ddbar(\psi_j-\psi_i)=0$. Thus on $U_i$,
\[
    \psi=\psi_i+\sum_j\lambda_j h_{ji}
\]
in the sense of distributions. The right-hand
sides are quasi-psh and agree pointwise on
overlaps by \eqref{eq:qpsh-ball-values}.
They therefore define a global quasi-psh
function $\psi$ for which
$\alpha=T-\ddbar\psi$ is smooth, real and closed.

For any other such representation,
\[
    \ddbar(\psi'-\psi)=\alpha-\alpha'.
\]
By \eqref{eq:ddbar-regularity}, the distribution
$\psi'-\psi$ is induced by a smooth real
function $f$. Applying \eqref{eq:qpsh-ball-values}
to $\psi'$ and $\psi+f$ gives
$\psi'=\psi+f$ everywhere.
\end{proof}

In particular, $[T]_{\rm BC}=[\alpha]_{\rm BC}$
and $[T]=[\alpha]$. We write $T_1\leq T_2$
if $T_2-T_1\geq0$. For a real $(1,1)$-current
$T$ and a smooth positive Hermitian form $g$,
we define
\[
    (\tr_g T)g^n=nT\wedge g^{n-1}.
\]
For $T\geq0$ and a Borel set $E\subset M$,
we define the $g$-mass of $T$ on $E$ by
\[
    \|T\|_g(E)
    =\int_E T\wedge g^{n-1}
    =\frac1n\int_E(\tr_g T)g^n.
\]
If $C^{-1}g\leq b\leq Cg$ on $E$ for some
$C\geq1$, positivity gives
\begin{equation}\label{eq:current-mass-comparison}
    C^{1-n}\|T\|_g(E)
    \leq\|T\|_b(E)
    \leq C^{n-1}\|T\|_g(E).
\end{equation}
In particular, the masses defined by any two
smooth positive Hermitian forms are comparable
on relatively compact subsets of $M$.

We will use the following form of Hartogs' lemma.
If $u_j,u\in\PSH(D)$ on a coordinate domain $D$
and $u_j\to u$ in $L^1_{\rm loc}(D)$, then
\begin{equation}\label{eq:hartogs-upper}
    \limsup_{\substack{j\to\infty\\y\to x}}u_j(y)
    \leq u(x),\qquad x\in D.
\end{equation}
If $x_j\to x$ and $B_{\rm E}(x,2r)\Subset D$, then
$B_{\rm E}(x_j,r)\subset B_{\rm E}(x,2r)$ for large $j$.
Applying \eqref{eq:psh-ball-mean} to $u_j$ gives
\[
    \limsup_{j\to\infty}u_j(x_j)
    \leq\lim_{j\to\infty}
    \fint_{B_{\rm E}(0,r)}u_j(x_j+z)\,dV_{\rm E}(z)
    =\fint_{B_{\rm E}(0,r)}u(x+z)\,dV_{\rm E}(z),
\]
where the equality follows from local $L^1$
convergence and continuity of translations
in $L^1$. Letting $r\downarrow0$ and using
\eqref{eq:qpsh-ball-values} proves
\eqref{eq:hartogs-upper}.

In particular, if $u\leq v$ for some continuous
function $v$, compactness gives
\[
    u_j\leq v+\varepsilon\quad\text{on }E
\]
for every $E\Subset D$ and $\varepsilon>0$,
provided $j$ is sufficiently large.

The same conclusions hold if
$u_j\in\PSH(M,\alpha_j)$,
$u\in\PSH(M,\alpha)$,
$u_j\to u$ in $L^1_{\rm loc}(M)$ and
$\alpha_j\to\alpha$ in $C^\infty_{\rm loc}$.
Indeed, on each relatively compact coordinate
ball there exists $C>0$ such that
\[
    \alpha_j,\alpha\leq C\ddbar|z|^2
    \qquad\text{for all }j.
\]
Applying \eqref{eq:hartogs-upper} to $u_j+C|z|^2$ and
$u+C|z|^2$ and subtracting $C|z|^2$ gives
\eqref{eq:hartogs-upper} for $u_j$ and $u$. The compact
estimate follows as before by a finite covering.

For a positive closed current $T$, we use the normalization
of the Lelong number $\nu(T,x)$ in
\cite[Chapter~III, (5.7)]{DemaillyCADG}.
For a quasi-psh function $u$, its Lelong
number at $x$ is
\[
    \nu(u,x)
    =\liminf_{z\to0}\frac{u(z)}{\log|z|},
\]
where $z$ denotes a system of local holomorphic
coordinates with $z(x)=0$.
The Lelong number $\nu(u,x)$ is independent of
the choice of coordinates and is unchanged by
the addition of a smooth function.

If $T=\ddbar u$ locally, then
\begin{equation}\label{eq:lelong-normalization}
    \nu(T,x)=\pi\nu(u,x),
\end{equation}
since the operator $dd^c$ in
\cite[Chapter~III, Example~6.9]{DemaillyCADG}
is $(\ii/\pi)\partial\bar\partial$.

Locally a quasi-psh function $u$ differs from a psh
function by a smooth function. This preserves Lelong
numbers and local integrability of $e^{-pu}$ for each
$p>0$. Thus \cite[Property~1.4(8)]{DemaillyKollar2001}
shows that $u$ has vanishing Lelong numbers everywhere
if and only if
\begin{equation}\label{eq:zero-lelong-integrability}
    e^{-pu}\in L^1_{\rm loc}
    \qquad\text{for every }p>0.
\end{equation}
For an arbitrary quasi-psh function $u$ and each $x\in M$,
the Lelong number $\nu(u,x)$ is finite. By
\cite[Property~1.4(8)]{DemaillyKollar2001}, there exist
a neighborhood $V$ of $x$ and $\delta>0$ such that
$e^{-\delta u}\in L^1(V)$. Since $s^p e^{-\delta s}$
is bounded for $s\geq0$ and $u$ is locally bounded above,
we obtain
\begin{equation}\label{eq:qpsh-finite-powers}
    u\in L^p_{\rm loc},\qquad 1\leq p<\infty.
\end{equation}

Vanishing Lelong numbers do not imply local
boundedness. For instance, the function
\begin{equation}\label{eq:sublogarithmic-pole}
    \psi_\gamma(z)
    =-(-\log|z^1|^2)^\gamma,
    \qquad 0<\gamma<1,
\end{equation}
on the unit polydisc is plurisubharmonic with
vanishing Lelong numbers, but is identically
$-\infty$ along $\{z^1=0\}$. Moreover, vanishing Lelong numbers are not
preserved under weak convergence. The K\"ahler
forms
\[
    g_\varepsilon
    =\ddbar\log(|z|^2+\varepsilon)
\]
on $\C^n$ converge weakly as $\varepsilon\downarrow0$
to $\ddbar\log|z|^2$, which has a positive Lelong
number at the origin. Thus the vanishing-Lelong-number
assertion in Theorem~\ref{thm:intro-uniqueness}
requires more than weak convergence alone.

\subsection{Monge--Amp\`ere measures}

For positive locally finite Borel measures on an open set $D$,
we write $\mu_j\rightharpoonup\mu$ if
\[
 \int_D f\,d\mu_j\longrightarrow\int_D f\,d\mu
 \qquad(f\in C_c(D)).
\]
It suffices to test against $C_c^\infty(D)$. Indeed, for
each compact $K\subset D$, a nonnegative cutoff equal to one
on $K$ gives $\sup_j\mu_j(K)<\infty$. The assertion follows
by uniform approximation with supports in a common compact
subset of $D$.

For locally bounded psh functions $u_1,\ldots,u_k$,
$1\leq k\leq n$, we use the Bedford--Taylor product
$\ddbar u_1\wedge\cdots\wedge\ddbar u_k$
\cite[\S2, (2.1) and Theorem~2.1]{BedfordTaylor1982Capacity}.
For continuous psh $u$, the weak continuity of the powers
$(\ddbar u)^k$ under locally uniform convergence is proved
in \cite[\S2, Proposition~2.3]{BedfordTaylor1976Dirichlet}.

For a bounded domain $D\subset\C^n$ and a Borel
set $E\subset D$, we use the relative capacity
\begin{equation}\label{eq:BT-capacity}
    \capBT(E,D)
    =\sup\left\{
        \int_E(\ddbar v)^n:
        v\in\PSH(D),\ 0\leq v\leq1
    \right\}.
\end{equation}
In the normalization of Bedford and Taylor, $dd^c=2\ddbar$.
Thus for compact $E$, \eqref{eq:BT-capacity} is $2^{-n}$ times
the capacity in \cite[(1.3)]{BedfordTaylor1982Capacity}.
For any $E\subseteq D$, the corresponding outer capacity
is given, as in \cite[\S6, (6.1)]{BedfordTaylor1982Capacity}, by
\[
    \capBT^*(E,D)
    =\inf\{\capBT(U,D): E\subseteq U\subseteq D,\ U\text{ open in }D\}.
\]
If $\capBT^*(E,D)<\infty$, then for each $\epsilon>0$
there is an open set $U$ with $E\subseteq U\subseteq D$ and
\[
    \capBT(U,D)<\capBT^*(E,D)+\epsilon.
\]
A set is \emph{pluripolar} if, near each of its points,
it is contained in $\{w=-\infty\}$ for some psh function
$w\not\equiv-\infty$ on a connected neighborhood.
In complex dimension one we say \emph{polar}.

Suppose that $E\subset D$ is Borel and pluripolar.
Since each ball $B\Subset D$ is strongly pseudoconvex,
\cite[Theorem~6.9]{BedfordTaylor1982Capacity} gives
\[
    \capBT(E\cap B,B)\leq\capBT^*(E\cap B,B)=0.
\]
Each $v$ in \eqref{eq:BT-capacity} restricts to a psh function
on $B$ with $0\leq v\leq1$, so $(\ddbar v)^n(E\cap B)=0$.
A countable cover of $D$ by such balls gives $(\ddbar v)^n(E)=0$
and hence $\capBT(E,D)=0$.

For Borel functions $u_j,u\colon D\to[-\infty,\infty)$,
we set $|u_j-u|=0$ where both values are $-\infty$ and
$|u_j-u|=+\infty$ where exactly one is $-\infty$.
We say that $u_j\to u$ \emph{locally in capacity} on $D$ if
\[
    \capBT\bigl(K\cap\{|u_j-u|>\varepsilon\},D\bigr)
    \longrightarrow0
\]
for every compact $K\Subset D$ and every $\varepsilon>0$.
For quasi-psh functions the common pole set
$\{u_j=u=-\infty\}$ is pluripolar, so the value assigned
there does not affect convergence in capacity.

On concentric balls $B_r\Subset B_R\Subset B$ and
Borel sets $E\subset B_r$, we have
\begin{equation}\label{eq:nested-BT-capacity}
    \capBT(E,B)\leq\capBT(E,B_R)\leq C\capBT(E,B).
\end{equation}
The first inequality follows by restriction.
With the common center at $0$, we choose $a>0$ and $b$
so that $\rho=a|z|^2-b<0$ on $\overline B_r$ and
$\rho>1$ near $\partial B_R$. For $v\in\PSH(B_R)$
with $0\leq v\leq1$, the function
\[
    V=\begin{cases}
        \max\{v,\rho\}&\text{on }B_R,\\
        \rho&\text{on }B\setminus B_R
       \end{cases}
\]
is psh on $B$ and agrees with $v$ near $\overline B_r$.
With $C_0=\max\{1,\sup_B\rho\}$ we have $0\leq V/C_0\leq1$.
Thus $\int_E(\ddbar v)^n\leq C_0^n\capBT(E,B)$ by
\eqref{eq:BT-capacity}. Taking the supremum over $v$
proves the second inequality.

For a positive Borel measure $\sigma$ and a Borel set $E$,
we denote the mass of $\sigma$ on $E$ by $\sigma(E)$ and
its restriction to $E$ by $\mathbf{1}_E\sigma$.
For a psh function $u$ on $D$, we set $u_k=\max\{u,-k\}$
for $k\geq1$ and define the nonpluripolar Monge--Amp\`ere measure
\begin{equation}\label{eq:nonpluripolar-product}
    \left\langle(\ddbar u)^n\right\rangle
    =\lim_{k\to\infty}\mathbf{1}_{\{u>-k\}}(\ddbar u_k)^n
\end{equation}
whenever the limit is locally finite, that is,
\[
    \sup_{k\geq1}\int_{K\cap\{u>-k\}}(\ddbar u_k)^n<\infty
    \qquad\text{for every compact }K\Subset D.
\]
The plurifine topology is the coarsest topology in which
all locally defined psh functions are continuous.
For $\ell\geq k$, the functions $u_\ell$ and $u_k$ agree
on the plurifinely open set $\{u>-k\}$. By locality of
the Bedford--Taylor product in this topology
\cite[\S\S1.1--1.2]{BEGZ2010BigClasses},
\[
    \mathbf{1}_{\{u>-k\}}(\ddbar u_k)^n
    =\mathbf{1}_{\{u>-k\}}(\ddbar u_\ell)^n
    \leq\mathbf{1}_{\{u>-\ell\}}(\ddbar u_\ell)^n.
\]
Thus the restricted measures in
\eqref{eq:nonpluripolar-product} increase.

On each ball $B\Subset D$, taking $C>\sup_B u_k$ gives
$0\leq (u_k+k)/(C+k)\leq1$. By \eqref{eq:BT-capacity},
\[
    \int_E(\ddbar u_k)^n\leq (C+k)^n\capBT(E,B)
    \qquad\text{for every Borel set }E\subset B.
\]
Each $(\ddbar u_k)^n$ therefore vanishes on Borel pluripolar
sets, as does the limit in \eqref{eq:nonpluripolar-product}. Wherever $u$ is locally bounded, $u_k=u$
locally for all sufficiently large $k$, so the limit agrees
with the Bedford--Taylor measure.

For a positive closed $(1,1)$-current $T$ on $M$, we apply
\eqref{eq:nonpluripolar-product} to local psh potentials $u$
with $T=\ddbar u$. On overlaps, two such potentials differ
by a pluriharmonic function, so both local finiteness and
the resulting measure are independent of the potential
\cite[\S1.2, Definition~1.1 and Proposition~1.4(a),(b)]{BEGZ2010BigClasses}.
When locally finite, these measures therefore define
$\langle T^n\rangle$ on $M$.

On a compact K\"ahler manifold, $\langle T^n\rangle$ is
always well defined \cite[Proposition~1.6]{BEGZ2010BigClasses}.
If $[T]$ is a K\"ahler class, we say that $T$ has
\emph{full Monge--Amp\`ere mass} if
\[
    \int_M\langle T^n\rangle=\int_M[T]^n.
\]
As Guedj and Zeriahi observe
\cite[p.~450, after Corollary~1.8]{GuedjZeriahi2007},
vanishing Lelong numbers do not imply this equality.
The following example shows that $\langle T^n\rangle$ can
vanish even when $[T]$ contains a complete negative
K\"ahler--Einstein metric.

\begin{example}\label{ex:zero-nonpluripolar-mass}
Let $B_\varnothing$ be the closed disc of radius
$r_0=1/2$ centered at $0$ in $\D$. For $j\geq1$,
we set $r_j=e^{-4^j}$. Since $2r_j<r_{j-1}$,
for each $\sigma\in\{0,1\}^{j-1}$ we can choose
two disjoint closed discs $B_{\sigma 0}$ and
$B_{\sigma 1}$ of radius $r_j$ in the interior
of $B_\sigma$. Here $\varnothing$ denotes the empty
word and $\sigma i$ denotes the word obtained by
appending $i\in\{0,1\}$ to $\sigma$. We set
\[
    K=\bigcap_{j\geq1}\ \bigcup_{\sigma\in\{0,1\}^j}B_\sigma.
\]

Let $\Omega=\prod_{i=1}^\infty\{0,1\}$ carry the
product of the discrete topologies. For $\xi\in\Omega$,
we write $\xi|_j=(\xi_1,\ldots,\xi_j)$. The discs
$B_{\xi|_j}$ are nested and compact, with diameters
$2r_j\to0$. Thus
\[
    \{\Phi(\xi)\}=\bigcap_{j\geq1} B_{\xi|_j}
\]
defines a map $\Phi\colon\Omega\to\D$ with image
contained in $K$.
Since the discs at each level are pairwise disjoint,
each $z\in K$ lies in a unique disc at every level.
By nesting, the corresponding words are the successive
prefixes of a unique $\xi\in\Omega$ with $\Phi(\xi)=z$.
In particular, $\Phi(\Omega)=K$.
Moreover, $\xi|_j=\xi'|_j$ implies
$|\Phi(\xi)-\Phi(\xi')|\leq2r_j$, proving continuity.

Let $\rho$ be the probability measure on $\{0,1\}$
with $\rho(\{0\})=\rho(\{1\})=1/2$.
We set $\mathbb P=\bigotimes_{i=1}^\infty\rho$ and
$\mu(E)=\mathbb P(\Phi^{-1}(E))$ for Borel sets
$E\subseteq\D$. Since $\Phi(\xi)\in B_{\xi|_j}$ and the
level-$j$ discs are pairwise disjoint, for every
$\sigma=(\sigma_1,\ldots,\sigma_j)\in\{0,1\}^j$ we have
\[
    \Phi^{-1}(B_\sigma)
    =\{\xi\in\Omega:\xi|_j=\sigma\},
    \qquad
    \mu(B_\sigma)
    =\prod_{i=1}^j\rho(\{\sigma_i\})=2^{-j}.
\]
Thus $\mu(K)=1$ and for every $z\in K$,
$\mu(\{z\})\leq2^{-j}$ for all $j\geq1$.
In particular, $\mu$ has no point masses.

We consider the logarithmic potential
\[
    v(z)=\int_K\log|z-\zeta|\,d\mu(\zeta).
\]
Writing $dA$ for planar Lebesgue measure, we have
\[
    \int_\D\bigl|\log|z-\zeta|\bigr|\,dA(z)
    \leq 2\pi\int_0^2 r|\log r|\,dr<\infty
    \qquad(\zeta\in K).
\]
Thus $v\in L^1(\D,dA)$ by Tonelli's theorem.
Fatou's lemma applied to $\log 2-\log|z-\zeta|\geq0$
gives upper semicontinuity of $v$. Integrating the submean
inequality for $\log|z-\zeta|$
\cite[Chapter~I, (4.12)(c)]{DemaillyCADG} against $\mu$ gives
subharmonicity of $v$, with equality in the mean value
formula on discs compactly contained in $\D\setminus K$.
Thus $v$ is harmonic off $K$.
By the Lelong--Poincar\'e equation
\cite[Chapter~III, (2.15)]{DemaillyCADG},
$\ddbar\log|z-\zeta|=\pi\delta_\zeta$,
where $\delta_\zeta$ is the unit point mass at $\zeta$.
Integrating against $\mu$ in the sense of distributions gives
$\ddbar v=\pi\mu$. By \eqref{eq:lelong-normalization}
and \cite[Chapter~III, (5.7)]{DemaillyCADG},
\[
    \pi\nu(v,z)=\nu(\ddbar v,z)=\pi\mu(\{z\})=0
    \qquad(z\in\D).
\]

For $z=\Phi(\xi)\in K$, splitting the integral defining
$v(z)$ over $K\cap B_{\xi|_j}$ and $K\setminus B_{\xi|_j}$
and using $\operatorname{diam} B_{\xi|_j}=2r_j$ gives
\[
    v(z)\leq 2^{-j}\log(2r_j)+(1-2^{-j})\log2
    \leq -2^j+\log2\longrightarrow-\infty.
\]
Thus $v=-\infty$ on $K$, so $K$ is polar.

Let $\Sigma$ be a compact connected Riemann surface
equipped with a K\"ahler form $\omega$. Identifying $\D$
with a coordinate disc in $\Sigma$, we regard $\mu$ as
a measure on $\Sigma$ and set
\[
    m=\int_\Sigma\omega,\qquad \lambda=m\mu.
\]
By Lemma~\ref{v5:lem:bott}, $\lambda=\alpha+\ddbar\psi$
for a smooth closed real $(1,1)$-form $\alpha$ and
$\psi\in\PSH(\Sigma,\alpha)$.
Since $\int_\Sigma\alpha=\int_\Sigma\lambda=\int_\Sigma\omega$,
the top form $\alpha-\omega$ is exact on $\Sigma$.
The $\partial\bar\partial$-lemma
\cite[Chapter~VI, Lemma~8.6]{DemaillyCADG}
gives $\alpha-\omega=\ddbar h$ for some $h\in C^\infty(\Sigma,\R)$.
Hence
\[
    \lambda=\omega+\ddbar u,\qquad
    u=\psi+h\in\PSH(\Sigma,\omega).
\]

On a neighborhood of $K$ in the coordinate disc,
we write $\omega=\ddbar a$ with $a$ smooth.
Since $\lambda=m\mu$ and $\ddbar v=\pi\mu$,
the distribution $u+a-(m/\pi)v$ is harmonic.
By \eqref{eq:ddbar-regularity}, this distribution
is represented by a smooth harmonic function $H$. Thus
\[
    u+a=\frac{m}{\pi}v+H
\]
almost everywhere. Both sides are subharmonic, so
\eqref{eq:qpsh-ball-values} gives equality everywhere.
It follows that $u=-\infty$ on $K$ and
$\nu(u,z)=(m/\pi)\nu(v,z)=0$ for $z\in K$.
On $\Sigma\setminus K$, the identity $\ddbar u=-\omega$
and \eqref{eq:ddbar-regularity} give smoothness of $u$.
There $\langle\lambda\rangle=\lambda=0$ by
\eqref{eq:nonpluripolar-product}, and
$\langle\lambda\rangle(K)=0$ since $K$ is polar.
Thus $\langle\lambda\rangle=0$.

For $n\geq2$, let $(N,b)$ be a compact connected
K\"ahler manifold of dimension $n-1$.
On $M=\Sigma\times N$, with projections $\pi_1,\pi_2$,
we have
\[
\begin{aligned}
    T&=\pi_1^*\lambda+\pi_2^*b
      =\eta+\ddbar(u\circ\pi_1),\\
    \eta&=\pi_1^*\omega+\pi_2^*b.
\end{aligned}
\]
By \eqref{eq:zero-lelong-integrability} and Fubini's theorem,
for every $p>0$,
\[
    \int_M e^{-p(u\circ\pi_1)}\eta^n
    =n\left(\int_\Sigma e^{-pu}\omega\right)
      \left(\int_N b^{n-1}\right)<\infty.
\]
Thus $u\circ\pi_1$, and hence $T$, has vanishing Lelong numbers.
The nonpluripolar measure $\langle T^n\rangle$ gives no mass
to $K\times N=\{u\circ\pi_1=-\infty\}$. On its complement
$T=\pi_2^*b$ has rank $n-1$. Consequently,
\[
    \langle T^n\rangle=0,\qquad
    \int_M[T]^n=\int_M\eta^n=nm\int_N b^{n-1}>0.
\]
If $\Sigma$ has genus at least two and
$\Ric(\omega)=-\omega$, $\Ric(b)=-b$, then
$\eta$ is a complete K\"ahler--Einstein metric
with $\Ric(\eta)=-\eta$.
By Theorem~\ref{thm:intro-existence}, $g_T(t)$ solves
\eqref{eq:main-flow} with weak initial condition
\eqref{eq:intro-trace}, is smooth for all $t>0$, and satisfies
\[
    g_T(t)^n\geq t^n\eta^n.
\]
\end{example}

\subsection{Scalar complex Monge--Amp\`ere equations}
\label{sec:scalar-equations}

For a smooth positive volume form $\nu$, we write
$\nu=e^{b_\nu}dV_{\mathrm E}$ in local holomorphic
coordinates. The induced Hermitian metric $k_\nu$ on
the canonical bundle $K_M=\bigwedge^n(T^{1,0}M)^*$ satisfies
\[
    |dz^1\wedge\cdots\wedge dz^n|_{k_\nu}^2=e^{-b_\nu}.
\]
Its curvature form is $\theta_\nu=\ddbar b_\nu$ in this
chart. By \cite[Chapter~V, Theorem~9.5]{DemaillyCADG},
\begin{equation}\label{eq:theta-class}
    [\theta_\nu]=2\pi c_1(K_M)=-2\pi c_1(M).
\end{equation}
We also write $\theta_\nu=\ddbar\log\nu$ and abbreviate
$\theta_\nu$ to $\theta$ when $\nu$ is fixed.
For each integer $m\geq1$, we denote the induced metric
on $K_M^m=K_M^{\otimes m}$ by $k_\nu^m$.
For $\sigma\in H^0(M,K_M^m)$,
\begin{equation}\label{eq:section-log-curvature}
    \ddbar\log|\sigma|_{k_\nu^m}^2=-m\theta_\nu
    \qquad\text{on }M\setminus Z(\sigma),
\end{equation}
where $Z(\sigma)$ is the zero set of $\sigma$.
For a K\"ahler metric $h$, we set $k_h=k_{h^n}$.

The Ricci form satisfies
\begin{equation}\label{eq:ricci-density}
    \Ric(g)=-\theta_\nu
       -\ddbar\log\frac{g^n}{\nu}.
\end{equation}
Thus, for $T=\alpha+\ddbar\psi$, every smooth
solution $U$ of \eqref{eq:intro-scalar} with
$g(t)=\alpha+t\theta_\nu+\ddbar U(t)>0$
determines a solution of \eqref{eq:main-flow}.
If $U(t)\to\psi$ in $L^1_{\rm loc}(M)$, then
\eqref{eq:intro-trace} holds. Conversely, given a smooth
solution $g(t)$ of \eqref{eq:main-flow} satisfying
\eqref{eq:intro-trace} and \eqref{eq:weighted-scalar-condition},
Lemma~\ref{p1:l:v3localgauge} with $\mu=\nu$ constructs
a potential $U$ solving \eqref{eq:intro-scalar} with
$U(t)\to\psi$ in $L^1_{\rm loc}(M)$.

We use the normalization
\begin{equation}\label{eq:scalar-normalization}
    I(t)=nt\log t-nt,\qquad I(0)=0,
    \qquad V=U-I.
\end{equation}
For a smooth solution of \eqref{eq:intro-scalar},
\begin{equation}\label{eq:normalized-density}
    F=\partial_t V
      =\log\frac{g(t)^n}{t^n\nu},
    \qquad
    g(t)=\alpha+t\theta_\nu+\ddbar V.
\end{equation}

We fix a representation $T=\alpha+\ddbar\psi$ as in
Lemma~\ref{v5:lem:bott} and let $0<S\leq\infty$.
On a coordinate ball we choose a smooth real function
$a_0$ with $\ddbar a_0=\alpha$ and set
\[
    \mu=\mu_m dV_{\mathrm E},\qquad
    b=\log(\nu/\mu)=b_\nu-\log\mu_m,\qquad
    w=U+a_0+tb,
\]
where $\mu_m>0$ is constant. Since $\ddbar b=\theta_\nu$
and $w_t=U_t+b$, the differential equation in
\eqref{eq:intro-scalar} becomes
\begin{equation}\label{eq:local-measure-equation}
    w_t=\log\frac{(\ddbar w)^n}{\mu}
       =\log\det(w_{i\bar j})-\log\mu_m
\end{equation}
by \eqref{eq:euclidean-volume-convention}.

For an extended real-valued function $v$ on $E$ and
$p\in\overline E$, its upper and lower semicontinuous
regularizations are
\begin{equation}\label{eq:sc-envelopes}
    v^*(p)=\limsup_{E\ni y\to p}v(y),\qquad
    v_*(p)=\liminf_{E\ni y\to p}v(y),
\end{equation}
where $y=p$ is allowed if $p\in E$. On a space-time
domain both variables vary. For a family $(v_\epsilon)_{\epsilon>0}$
on $E$, the upper relaxed limit as $\epsilon\downarrow0$ is
\begin{equation}\label{eq:upper-relaxed-limit}
    p\longmapsto\limsup_{\substack{\epsilon\downarrow0\\E\ni y\to p}}
    v_\epsilon(y).
\end{equation}
For a sequence $v_j$ we take $j\to\infty$ and $y\to p$
jointly, as in \cite[\S6, (6.1)]{CrandallIshiiLions1992}.

A real-valued test function $q$ touches $v$ from above
at $p\in E$ if $q(p)=v(p)\in\R$ and $v\leq q$ near
$p$ in $E$. We call this a finite upper contact.
At a finite lower contact we require $v\geq q$ instead.
The contact is strict if the inequality is strict
away from $p$ in that neighborhood.
We use $C^2$ tests for spatial equations and $C^{1,2}$
tests for parabolic equations, with continuous time
derivative and continuous spatial derivatives through
order two. The spatial complex Hessian is
$H(q)=(\partial^2 q/\partial z^i\partial\bar z^j)_{i,j=1}^n$.
All test inequalities are evaluated at the contact point.
We call $q$ an upper test or a lower test according as it
touches the function from above or from below.

\medskip\noindent\emph{Upper tests for an upper relaxed limit.}
Let $v_\epsilon$ be upper semicontinuous functions on an open
set $E$, with values in $[-\infty,\infty)$, locally uniformly
bounded above. Let $v$ be their upper relaxed limit
\eqref{eq:upper-relaxed-limit}. If $q$ touches $v$ from above
at $p\in E$, there exist $\epsilon_j\downarrow0$, $p_j\to p$
and upper tests $q_j$ for $v_{\epsilon_j}$ at $p_j$ such that
\begin{equation*}
\tag{\theequation a}\label{eq:upper-test-transfer}
 q_j(p_j)\to q(p),\qquad H(q_j)(p_j)\to H(q)(p),\qquad
 (q_j)_t(p_j)\to q_t(p).
\end{equation*}
The last assertion applies only in the parabolic case.

Indeed, in local coordinates centered at $p$ we set
$Q=q+|z|^4$ in the spatial case and
$Q=q+|z|^4+t^2$ in the parabolic case.
On a sufficiently small compact neighborhood $K$ of $p$
in $E$, the function $v-Q$ has a strict maximum of zero at $p$.
By \eqref{eq:upper-relaxed-limit} there are
$\epsilon_j\downarrow0$ and $y_j\to p$ in $K$ such that
$v_{\epsilon_j}(y_j)\to v(p)$. We choose $p_j\in K$ with
\[
 c_j=(v_{\epsilon_j}-Q)(p_j)=\max_K(v_{\epsilon_j}-Q).
\]
Comparison with the values at $y_j$ gives $\liminf_j c_j\geq0$.
For every subsequence with $p_{j_k}\to p'\in K$,
\[
 0\leq\liminf_k c_{j_k}\leq\limsup_k c_{j_k}
 \leq v(p')-Q(p')\leq0.
\]
Thus $p'=p$, so $p_j\to p$ and $c_j\to0$. For large $j$,
$p_j\in\operatorname{int}K$ and $q_j=Q+c_j$ touches
$v_{\epsilon_j}$ from above at $p_j$. Since $Q-q$ and its
derivatives occurring in \eqref{eq:upper-test-transfer}
vanish at $p$, the stated limits follow. The elliptic
formulation in terms of jets is given in
\cite[\S6, Lemma~6.1]{CrandallIshiiLions1992}.

\medskip\noindent\emph{Parabolic tests.}
For a domain $D\subseteq M$ and $a<b$, the lateral and
parabolic boundaries of $Q=(a,b]\times D$ are, respectively,
\[
 (a,b]\times\partial D,\qquad
 \partial_p Q=(\{a\}\times\overline D)\cup((a,b]\times\partial D).
\]
We call $[a,b]\times M$ a \emph{positive-time strip} if $0<a<b$.

We adapt the tests in
\cite[Definitions~2.1--2.2]{EGZParabolic2015} and
\cite[Definitions~3.1--3.3]{GuedjLuZeriahi2021Viscosity}
to potentials with poles by imposing the inequalities
only at finite contacts. For a Hermitian matrix $A$
with eigenvalues $\lambda_1,\ldots,\lambda_n$, we set
\[
    \det_+ A=\prod_{i=1}^n\max\{\lambda_i,0\}.
\]
We first take $\mu_m=1$, so $b=b_\nu$.
An upper semicontinuous function
$U:(0,S)\times M\to[-\infty,\infty)$,
$U\not\equiv-\infty$, is a viscosity subsolution of
\eqref{eq:intro-scalar} if, in every coordinate ball,
each finite upper contact of $w$ with $q$ satisfies
\begin{equation}\label{eq:flat-upper-test}
    H(q)>0,\qquad q_t\leq\log\det H(q).
\end{equation}
For lower semicontinuous $U:(0,S)\times M\to[-\infty,\infty)$,
the viscosity supersolution inequality for \eqref{eq:intro-scalar}
at each finite lower contact of $w$ with $q$ is
\begin{equation}\label{eq:flat-lower-test}
    \det_+ H(q)\leq e^{q_t}.
\end{equation}
If $H(q)>0$, this is $q_t\geq\log\det H(q)$.
Otherwise $\det_+H(q)=0$ and the inequality is automatic.
We call $U\in C((0,S)\times M,\R)$ a viscosity solution
of the differential equation in \eqref{eq:intro-scalar}
if its local representative $w$ satisfies
\eqref{eq:flat-upper-test} at upper contacts and
\eqref{eq:flat-lower-test} at lower contacts.
For general $\mu_m>0$, the upper and lower tests for
\eqref{eq:local-measure-equation} are respectively
$\det_+H(q)\geq\mu_m e^{q_t}$ and
$\det_+H(q)\leq\mu_m e^{q_t}$.

A test $\widetilde q$ for $U$ corresponds to the test
$q=\widetilde q+a_0+tb$ for $w$ on the same side.
Since
\begin{equation}\label{eq:scalar-test-change}
    \ddbar q=\alpha+t\theta_\nu+\ddbar\widetilde q,
    \qquad e^{q_t}\mu=e^{\widetilde q_t}\nu,
\end{equation}
both the positivity condition and the comparison of
the volume forms are independent of the coordinates
and the choice of $a_0$.

Thus, for a $C^{1,2}$ function $\widetilde q$ touching
$U$ from above at $(t,x)$ with $U(t,x)$ finite,
\eqref{eq:flat-upper-test} takes the form
\[
    \alpha+t\theta_\nu+\ddbar\widetilde q>0,\qquad
    (\alpha+t\theta_\nu+\ddbar\widetilde q)^n
       \geq e^{\partial_t\widetilde q}\nu
    \quad\text{at }(t,x).
\]

For $t\in(0,S)$, the \emph{time slice} of $(0,S)\times M$
at $t$ is $\{t\}\times M$. For a function
$u\colon(0,S)\times M\to[-\infty,\infty)$, we identify
its restriction to this slice with the function
\[
    u(t,\cdot)\colon M\to[-\infty,\infty),
    \qquad x\mapsto u(t,x).
\]
We call $u(t,\cdot)$ the \emph{time slice} or
\emph{spatial slice} of $u$ at $t$. This slice is
\emph{nontrivial} if $u(t,\cdot)\not\equiv-\infty$.

For $0<S\leq\infty$ a viscosity subsolution $u$ of
\eqref{eq:intro-scalar} on $(0,S)\times M$ is
\emph{admissible} if
\begin{equation}\label{eq:intro-upper-trace}
    \limsup_{(s,y)\to(0,x),\ s>0}u(s,y)\leq\psi(x)
    \qquad(x\in M).
\end{equation}
We denote the class of such subsolutions by $\mathcal S_S$.
Suppose that for every
$t\in(0,S)$ there exist $u\in\mathcal S_S$ and $x\in M$
such that $u(t,x)>-\infty$. Both $u$ and $x$ may depend on $t$.
We define the parabolic envelope, or maximal potential, by
\begin{equation}\label{eq:parabolic-envelope}
    U_S=\Bigl(\sup_{u\in\mathcal S_S}u\Bigr)^*.
\end{equation}
By Lemma~\ref{lem:general-envelope}, $U_S\in\mathcal S_S$ and
$U_S(t,\cdot)\in\PSH(M,\alpha+t\theta_\nu)$ for every $t\in(0,S)$.
Since $u\leq U_S$ for each $u\in\mathcal S_S$, it follows that
\[
    U_S(t,x)=\sup_{u\in\mathcal S_S}u(t,x)
    \qquad ((t,x)\in(0,S)\times M).
\]
We write $U_\infty$ when $S=\infty$. The canonical
evolution from $T$ on $(0,S)$ is the family of currents
\[
    g_T(t)=\alpha+t\theta_\nu+\ddbar U_S(t,\cdot).
\]

\begin{lemma}\label{lem:past-upper-test}
Let $w$ be a viscosity subsolution of
\eqref{eq:local-measure-equation} with $\mu_m=1$
on an open neighborhood of $p_0=(t_0,z_0)$.
A function $q\in C^{1,2}$ on this neighborhood is
a \emph{past upper test} for $w$ at $p_0$ if
$q(p_0)=w(p_0)\in\R$ and, for some $\delta>0$,
\[
    w\leq q\quad\text{on }
    (t_0-\delta,t_0]\times B_{\rm E}(z_0,\delta).
\]
Every such test satisfies \eqref{eq:flat-upper-test}
at $p_0$.
\end{lemma}

\begin{proof}
We set $\widetilde q=q+|z-z_0|^4+(t-t_0)^2$.
The contact is now strict for $t\leq t_0$, and
$\widetilde q_t(p_0)=q_t(p_0)$, $H(\widetilde q)(p_0)=H(q)(p_0)$.
For $0<r<\delta$ small enough, the closed cylinder
\[
    Q=[t_0-r,t_0+r]\times\overline{B_{\rm E}(z_0,r)}
\]
lies in the given neighborhood. Writing $s_+=\max\{s,0\}$,
we set, for $j\geq1$,
\[
    q_j=\widetilde q+j(t-t_0)_+^2,\qquad
    c_j=\max_Q(w-q_j)=(w-q_j)(p_j),
    \quad p_j=(t_j,z_j).
\]
Such a point $p_j$ exists by upper semicontinuity.
Since $c_j\geq(w-q_j)(p_0)=0$,
\[
    0\leq j(t_j-t_0)_+^2
    \leq(w-\widetilde q)(p_j)
    \leq\sup_Q(w-\widetilde q)<\infty.
\]
By upper semicontinuity, every cluster point $p=(t,z)$ satisfies
$t\leq t_0$ and $(w-\widetilde q)(p)\geq0$.
Strictness gives $p=p_0$, so $p_j\to p_0$.
For large $j$, $p_j$ lies in the interior of $Q$,
and $q_j+c_j$ touches $w$ from above there.
By \eqref{eq:flat-upper-test},
\[
    H(\widetilde q)(p_j)>0,\qquad
    \det H(\widetilde q)(p_j)
    \geq e^{\widetilde q_t(p_j)+2j(t_j-t_0)_+}
    \geq e^{\widetilde q_t(p_j)}.
\]
Hence $H(q)(p_0)\geq0$ and
$\det H(q)(p_0)\geq e^{q_t(p_0)}>0$.
Thus $H(q)(p_0)>0$, as required in \eqref{eq:flat-upper-test}.
\end{proof}

We now give the viscosity interpretation of the
stationary equation \eqref{eq:stationary}.
For $\varphi\in\PSH(M,\theta_\nu)$, the local weights
$b_z=b_\nu+\varphi$ are psh and satisfy
$e^{b_z}dV_{\mathrm E}=e^\varphi\nu$.
Conversely, if the measures $e^{b_z}dV_{\mathrm E}$ agree
on overlaps, their densities $e^{b_z-b_\nu}$ relative
to $\nu$ agree almost everywhere. For psh weights $b_z$,
\eqref{eq:qpsh-ball-values} then gives pointwise agreement
of the differences $b_z-b_\nu$, which define a function
in $\PSH(M,\theta_\nu)$.
We call such a family of weights a stationary log volume.

In the terminology of
\cite[Definitions~2.2, 2.3 and~2.7]{EGZ2011},
adapted to finite contacts, a function
$\varphi\in\PSH(M,\theta_\nu)$ is a stationary
viscosity subsolution of \eqref{eq:stationary}
if, in each chart, every finite upper contact of $b_z$
with $q$ satisfies
\begin{equation}\label{eq:stationary-upper-test}
    H(q)>0,\qquad \det H(q)\geq e^q.
\end{equation}
For lower semicontinuous $\varphi:M\to[-\infty,\infty)$, the stationary
supersolution inequality for \eqref{eq:stationary}
at each finite lower contact of $b_\nu+\varphi$ with $q$ is
\begin{equation}\label{eq:stationary-lower-test}
    \det_+H(q)\leq e^q.
\end{equation}

Let $\mathcal A_\nu$ denote the class of stationary
viscosity subsolutions of \eqref{eq:stationary}.
If $\mathcal A_\nu\ne\varnothing$, Theorem~\ref{thm:v14-stationary}
gives the stationary envelope
\[
    \varphi_*(x)=\sup_{\varphi\in\mathcal A_\nu}\varphi(x)
    \quad(x\in M),\qquad \varphi_*\in\mathcal A_\nu.
\]
Its lower semicontinuous regularization $(\varphi_*)_*$,
defined by \eqref{eq:sc-envelopes}, satisfies
\eqref{eq:stationary-lower-test} by the same theorem.

For a smooth $\theta_\nu$-psh solution $\varphi$ of
\eqref{eq:stationary}, the form
$\eta=\theta_\nu+\ddbar\varphi$ is semipositive
and $\eta^n=e^\varphi\nu>0$, so $\eta$ is positive
definite. By \eqref{eq:ricci-density}, $\Ric(\eta)=-\eta$.
Conversely, for a K\"ahler metric $\eta$ with
$\Ric(\eta)=-\eta$, the same identity gives
$\theta_\nu+\ddbar\varphi=\eta$ for
$\varphi=\log(\eta^n/\nu)$, which solves \eqref{eq:stationary}.
For $(\alpha,\psi)=(0,0)$, the corresponding solutions
of \eqref{eq:intro-scalar} and \eqref{eq:main-flow} are
\begin{equation}\label{eq:stationary-homothety}
    U(t)=I(t)+t\varphi,\qquad g(t)=t\eta,
\end{equation}
where $I$ is defined in \eqref{eq:scalar-normalization}.

A sufficient condition for $0\in\mathcal A_\nu$ is
\begin{equation}\label{eq:intro-density-condition}
    \theta=\ddbar\log\nu>0,\qquad \theta^n\geq\nu.
\end{equation}
Indeed, the smooth function $\varphi=0$ then satisfies
the subsolution inequality for \eqref{eq:stationary}.
For the regularity estimates we use
\eqref{eq:intro-reference-geometry}, where $h$ is
complete and $\theta=\theta_\nu$.
If $\eta$ is complete and $\Ric(\eta)=-\eta$, then
$h=\eta$ and $\nu=\eta^n$ satisfy
\eqref{eq:intro-reference-geometry} with $K=C=\kappa=1$,
since $\ddbar\log\eta^n=\eta$ by \eqref{eq:ricci-density}.

More generally, let $T=\alpha+\ddbar\psi$ be as in
Lemma~\ref{v5:lem:bott}. For each stationary viscosity
subsolution $\varphi\in\mathcal A_\nu$ of \eqref{eq:stationary},
the function
\begin{equation}\label{eq:stationary-parabolic-test}
    U_\varphi(t,x)=\psi(x)+I(t)+t\varphi(x),
    \qquad t>0,\quad x\in M,
\end{equation}
is an admissible viscosity subsolution of
\eqref{eq:intro-scalar} on $(0,\infty)\times M$.

Indeed, $U_\varphi$ is upper semicontinuous and is finite
almost everywhere on each time slice. Since $\varphi$ is
locally bounded above and $I(t)\to0$ as $t\downarrow0$,
upper semicontinuity of $\psi$ gives \eqref{eq:intro-upper-trace}.

In the notation of \eqref{eq:local-measure-equation}
with $\mu_m=1$, we have
\[
    w=\psi+a_0+I(t)+tb_z,\qquad b_z=b_\nu+\varphi.
\]
On every smaller concentric ball, the psh function
$\psi+a_0$ is the decreasing limit of smooth psh
functions $h_j$ by \cite[Chapter~I, Theorem~5.5]{DemaillyCADG}.
We set $w_j=h_j+I(t)+tb_z$.
At a finite upper contact of $w_j$ with $q$ at $(t,x)$,
fixing $x$ and using \eqref{eq:scalar-normalization}
gives $q_t(t,x)=n\log t+b_z(x)$. Moreover,
\[
    p=\frac{q(t,\cdot)-h_j-I(t)}{t}
\]
touches $b_z$ from above at $x$. By
\eqref{eq:stationary-upper-test},
\[
    H(q)=H(h_j)+tH(p)\geq tH(p)>0,\qquad
    \det H(q)\geq t^ne^{b_z(x)}=e^{q_t(t,x)}.
\]

The upper relaxed limit \eqref{eq:upper-relaxed-limit} of
$w_j$ is $w$. Indeed, if $p_j\to p$, then for each $k$,
\[
    \limsup_{j\to\infty}w_j(p_j)
    \leq\limsup_{j\to\infty}w_k(p_j)\leq w_k(p),
\]
since $w_j\downarrow w$ and $w_k$ is upper semicontinuous.
Letting $k\to\infty$ gives the upper bound, and taking
$p_j=p$ gives equality in \eqref{eq:upper-relaxed-limit}.
If $q$ touches $w$ from above at $(t,x)$, we apply
\eqref{eq:upper-test-transfer} to $w_j\leq w_1$ and pass
to the limit in \eqref{eq:flat-upper-test} for $w_j$. Thus
\[
    H(q)(t,x)\geq0,\qquad
    \det H(q)(t,x)\geq e^{q_t(t,x)}>0.
\]
It follows that $H(q)(t,x)>0$, as required in
\eqref{eq:flat-upper-test}.

For $\gamma,f\in C^\infty(M,\R)$ we set
\begin{equation}\label{eq:scalar-gauge-change}
\begin{aligned}
    \widehat\nu&=e^\gamma\nu,&
    \theta_{\widehat\nu}&=\theta_\nu+\ddbar\gamma,\\
    \widehat\alpha&=\alpha-\ddbar f,&
    \widehat\psi&=\psi+f,\\
    \widehat U&=U+f-t\gamma,&
    \widehat\varphi&=\varphi-\gamma.
\end{aligned}
\end{equation}
Then $\widehat\alpha+\ddbar\widehat\psi=T$ and
$\widehat\alpha+t\theta_{\widehat\nu}+\ddbar\widehat U
=\alpha+t\theta_\nu+\ddbar U$.
Keeping $\mu$ fixed, we take $\widehat a_0=a_0-f$.
Since $\widehat b=\log(\widehat\nu/\mu)=b+\gamma$
and $b_{\widehat\nu}=b_\nu+\gamma$,
\[
    \widehat U+\widehat a_0+t\widehat b=U+a_0+tb,
    \qquad
    b_{\widehat\nu}+\widehat\varphi=b_\nu+\varphi.
\]
Thus the tests for \eqref{eq:intro-scalar} and
\eqref{eq:stationary} are unchanged.
Since $f(y)-s\gamma(y)\to f(x)$ as $(s,y)\to(0,x)$,
the same term $f(x)$ is added to both sides of
\eqref{eq:intro-upper-trace}.
The translations in \eqref{eq:scalar-gauge-change}
preserve pointwise order, have inverses given by
$(-\gamma,-f)$, and commute with suprema and the
regularizations in \eqref{eq:sc-envelopes}.
They therefore carry the parabolic and stationary
envelopes to the corresponding envelopes for the
transformed data.

For Hermitian $n\times n$ matrices $G,Q$ with $Q>0$,
we write $\tr_QG=\operatorname{tr}(Q^{-1}G)$. Then
\begin{equation}\label{eq:tangent}
    \log\det G
    =\inf_{Q>0}\{\tr_QG-n+\log\det Q\},
    \qquad G>0,
\end{equation}
and
\begin{equation}\label{eq:det-root}
    (\det G)^{1/n}
    =\frac1n\inf_{\substack{Q>0\\\det Q=1}}\tr_QG,
    \qquad G\geq0.
\end{equation}
For $G>0$, applying $\log s\leq s-1$ and the
arithmetic--geometric mean inequality to the eigenvalues
of $Q^{-1/2}GQ^{-1/2}$ bounds each infimum from below
by the corresponding left-hand side.
Equality holds for $Q=G$ in \eqref{eq:tangent} and
$Q=(\det G)^{-1/n}G$ in \eqref{eq:det-root}.
For singular $G\geq0$, applying \eqref{eq:det-root} to
$G+\epsilon I_n$ gives
\[
    0\leq\frac1n\inf_{\substack{Q>0\\\det Q=1}}\tr_QG
    \leq\det(G+\epsilon I_n)^{1/n}\longrightarrow0
    \qquad(\epsilon\downarrow0),
\]
where $I_n$ is the identity matrix.
If $G$ has an eigenvalue $\lambda\leq0$, taking $Q$
diagonal in an orthonormal eigenbasis of $G$ with entry $\epsilon$
in that direction and $1$ elsewhere gives
$\lambda/\epsilon+\log\epsilon+O(1)\to-\infty$
for the expression under the infimum in \eqref{eq:tangent}.

By \eqref{eq:tangent}, the viscosity subsolution
condition for \eqref{eq:local-measure-equation}
is equivalent to the linear viscosity inequalities
\begin{equation}\label{eq:linearized-flat}
    L_Qw\leq c_Q,\qquad
    L_Q=\partial_t-Q^{i\bar j}\partial_i\partial_{\bar j},
    \qquad c_Q=\log\det Q-n-\log\mu_m,
\end{equation}
for all constant $Q>0$, where $Q^{i\bar j}=(Q^{-1})_{ji}$.
If a $C^2$ function $q$ touches a psh function $v$ from
above at $x$, the submean inequality on complex lines
\cite[Chapter~I, (5.2)]{DemaillyCADG} gives, for
$\xi\in\C^n$ and small $r>0$,
\[
    q(x)=v(x)\leq\frac1{2\pi}\int_0^{2\pi}q(x+re^{\ii s}\xi)\,ds
    =q(x)+r^2q_{i\bar j}(x)\xi^i\bar\xi^j+o(r^2).
\]
Consequently,
\begin{equation}\label{eq:psh-upper-hessian}
    H(q)(x)\geq0.
\end{equation}
Conversely, an upper semicontinuous $v$ with values in
$[-\infty,\infty)$ satisfying \eqref{eq:psh-upper-hessian}
at all finite upper contacts is psh or identically $-\infty$
on each component. Indeed, on a complex line every strict
upper test $q(z)$ at $z_0$ gives ambient tests by maximizing
$v(z,w)-q(z)-k|w|^2$ on a small closed product about
$(z_0,0)$ in coordinates in which the line is $w=0$.
At a maximizing point $(z_k,w_k)$, comparison with
$(z_0,0)$ gives $0\leq k|w_k|^2\leq v(z_k,w_k)-q(z_k)\leq C$.
Thus $w_k\to0$, and upper semicontinuity and strictness
give $z_k\to z_0$. Adding the maximum to $q(z)+k|w|^2$
gives an upper test at $(z_k,w_k)$ for large $k$.
Hence $q_{z\bar z}(z_k)\geq0$ by \eqref{eq:psh-upper-hessian},
and $q_{z\bar z}(z_0)\geq0$ by continuity. Adding
$|z-z_0|^4$ treats nonstrict contacts.
If harmonic comparison failed on a disc of radius $r$
centered at $a$, a harmonic majorant of the boundary
values plus $\delta(r^2-|z-a|^2)$, for small $\delta>0$,
would still fall below $v$ somewhere inside. Adding a
constant at an interior maximum of the difference gives
a test with negative Laplacian. This proves the assertion
by \cite[Chapter~I, (4.12) and (5.1)]{DemaillyCADG}.
Applying \eqref{eq:psh-upper-hessian} to $v=b_z$ and using
\eqref{eq:det-root}, we see that
\eqref{eq:stationary-upper-test} is equivalent to
\[
    \frac1n\tr_Q H(q)\geq e^{q/n}
    \qquad(Q>0,\ \det Q=1).
\]

For $\delta>0$, a smooth closed real $(1,1)$-form
$\chi$ and an upper semicontinuous function
$a:M\to[-\infty,\infty)$, we consider the implicit equation
\begin{equation}\label{eq:implicit-scalar-general}
    (\chi+\ddbar p)^n=e^{(p-a)/\delta}\nu.
\end{equation}
A function $p\in\PSH(M,\chi)$ is an implicit viscosity
subsolution of \eqref{eq:implicit-scalar-general} if,
at every finite upper contact of $p$ with $q$ at $x$,
\begin{equation}\label{eq:implicit-upper-test}
    (\chi+\ddbar q)_x>0,\qquad
    (\chi+\ddbar q)^n(x)\geq
    e^{(q(x)-a(x))/\delta}\nu(x).
\end{equation}
If $a(x)=-\infty$, the exponential in
\eqref{eq:implicit-upper-test} is $+\infty$ since
$q(x)\in\R$. Thus no finite upper test for $p$
can exist at such a point.

For fixed $(\chi,a,\delta,\nu)$ we write $\mathcal I$ for
this class. If it is nonempty and locally uniformly bounded
above, its \emph{maximal implicit envelope} is
\begin{equation}\label{eq:implicit-envelope}
 p_*=\Big(\sup_{p\in\mathcal I}p\Big)^*,
\end{equation}
with \eqref{eq:sc-envelopes} taken in space alone.
In fact $p_*$ is the pointwise greatest member of $\mathcal I$.

Suppose that $q\in C^2$ touches $p_*$ from above at $x$.
In local coordinates, adding $|z-x|^4$ to $q$ makes
the contact strict without changing $\ddbar q(x)$.
By \eqref{eq:implicit-envelope}, there exist
$p_i\in\mathcal I$ and $y_i\to x$ with $p_i(y_i)\to p_*(x)$.
On a sufficiently small closed ball centered at $x$,
let $x_i$ maximize $p_i-q$. Then
\[
    0\geq m_i:=p_i(x_i)-q(x_i)
      \geq p_i(y_i)-q(y_i)\longrightarrow0.
\]
Since $p_i\leq p_*$ and the contact is strict, every
cluster point of $(x_i)$ equals $x$. Thus $x_i\to x$,
and $q+m_i$ is an upper test at $x_i$ for large $i$.
By \eqref{eq:implicit-upper-test} and upper
semicontinuity of $a$,
\[
    (\chi+\ddbar q)_x\geq0,\qquad
    (\chi+\ddbar q)^n_x\geq
        e^{(q(x)-a(x))/\delta}\nu(x).
\]
The left side of the second inequality is finite, so
$a(x)>-\infty$ and $(\chi+\ddbar q)_x>0$.
Adding a local potential of $\chi$ and applying the
converse following \eqref{eq:psh-upper-hessian} gives
$p_*\in\PSH(M,\chi)$, since $p_*$ dominates a member of
$\mathcal I$. Hence $p_*\in\mathcal I$ and
$p_*(x)=\sup_{p\in\mathcal I}p(x)$ for every $x\in M$.

\subsection{The minimal heat evolution}\label{sec:minimal-heat}

Let $g(t)$ be a smooth family of K\"ahler metrics on $[a,b]$.
We write $k_t=g_{\R}(t)$, $dV_t=dV_{k_t}$,
$m_t=dV_t/dV_a$ and $P=\partial_t-\Delta_{g(t)}$.
For a function $f$ on $M$, we consider the heat equation
\begin{equation}\label{eq:heat-equation}
    u_t=\Delta_{g(t)}u,\qquad u(a,\cdot)=f,
    \qquad a<t\leq b,
\end{equation}
where $\Delta_{g(t)}$ is the complex Laplacian.
The classical subsolution and supersolution inequalities
for \eqref{eq:heat-equation} are
$Pu\leq0$ and $Pu\geq0$, respectively. At interior times,
an upper semicontinuous function is a viscosity subsolution
if $Pq\leq0$ at every finite upper contact with a
$C^{1,2}$ test $q$. A lower semicontinuous function is a
viscosity supersolution if $Pq\geq0$ at every finite lower
contact \cite[\S8, (8.2)--(8.3)]{CrandallIshiiLions1992}.
The proof of Lemma~\ref{lem:past-upper-test} applies to
upper contacts relative to the past, since the time
penalty has nonnegative derivative. Replacing $u$ by $-u$
gives the assertion for lower contacts. At $t=b$ we impose
the same inequalities for contacts relative to $t\leq b$,
with the time derivative taken from the left.

For a smoothly bounded domain $D\Subset M$ we write
\[
    H=L^2(D,dV_a),\qquad V=H^1_0(D,k_a),
\]
and denote by $V'$ the dual of $V$.
For $v\in H^1(D,k_a)$, we denote by
$\operatorname{Tr}_{\partial D}v$ its Sobolev trace
on $\partial D$. By the trace theorem applied in
boundary charts
\cite[\S5.5, Theorems~1 and~2]{PDEbookEvans_1998},
\[
    V=\{v\in H^1(D,k_a):
        \operatorname{Tr}_{\partial D}v=0\}.
\]
For $u\in L^2(a,b;H^1(D,k_a))$, the lateral
boundary condition $u=0$ is understood in the sense
that
\[
    \operatorname{Tr}_{\partial D}u(t,\cdot)=0
    \quad\text{for almost every }t\in(a,b).
\]
Lateral boundary inequalities are understood
analogously.

For $f\in H$ and $F\in L^2(a,b;H)$, a weak solution of
$Pu=F$ on $(a,b)\times D$ with zero lateral trace and
initial value $f$ is a function
\[
    u\in L^2(a,b;V)\cap C([a,b];H),\qquad
    u_t\in L^2(a,b;V'),\qquad u(a)=f,
\]
such that, for almost every $t\in(a,b)$,
\begin{equation}\label{eq:heat-weak}
    \langle u_t,v\rangle_{V',V}
    +\tfrac12\int_D\langle du,d(v/m_t)\rangle_{k_t}\,dV_t
    =(F,v)_H,\qquad v\in V.
\end{equation}
Indeed, by \eqref{eq:real-complex-factors},
$\Delta_{g(t)}=\tfrac12\Delta_{k_t}$. Integration by parts
against $v/m_t$ with respect to $dV_t=m_t\,dV_a$ gives
\eqref{eq:heat-weak} for smooth $u$. The spatial bilinear
form is bounded on $V$. Expanding $d(v/m_t)$ and using
Young's inequality for the mixed term gives the lower bound
$c\|v\|_V^2-C\|v\|_H^2$ on the diagonal, uniformly in $t$,
with $c>0$. For $F=0$ we denote the solution at time $t$
by $P^D_{a,t}f$.

For \eqref{eq:heat-weak} we adapt the Galerkin argument in
\cite[\S7.1.2, Theorems~1--4]{PDEbookEvans_1998}.
On nested finite-dimensional subspaces with dense union
in $V$, we use the $H$-orthogonal projections of $f$ as
initial values. Testing each system by its solution and
integrating the resulting differential inequality with
an exponential factor gives, uniformly in the dimension,
\begin{equation}\label{eq:heat-energy-bound}
    \sup_{a\leq t\leq b}\|u(t)\|_H^2+
    \int_a^b\|u(t)\|_V^2\,dt
    \leq C_D\left(\|f\|_H^2+\int_a^b\|F(t)\|_H^2\,dt\right).
\end{equation}
By \eqref{eq:heat-energy-bound}, a subsequence converges
weakly in $L^2(a,b;V)$ to a function $u$. We integrate the
Galerkin equations by parts in time against $\eta(t)v$,
where $\eta\in C^1([a,b])$, $\eta(b)=0$, and $v$ belongs
to the union of the approximating spaces. The projections
of $f$ converge to $f$ in $H$, so the initial term tends
to $\eta(a)(f,v)_H$. Passing to the limit and using density
gives the integrated identity for every $v\in V$.
Taking $\eta$ supported in $(a,b)$ gives
\eqref{eq:heat-weak} in distributions and hence
$u_t\in L^2(a,b;V')$.

We follow the proof of \cite[\S5.9.2, Theorem~3]{PDEbookEvans_1998}.
Since $V\subset H\subset V'$ continuously, we have
$u\in H^1((a,b);V')$. In particular, $u$ has a continuous
$V'$-valued representative on $[a,b]$. For $0<d<b-a$ we extend
$u$ to $(a-d,b+d)$ by
\[
 \widetilde u(t)=
 \begin{cases}
 u(2a-t),&a-d<t<a,\\
 u(t),&a\leq t\leq b,\\
 u(2b-t),&b<t<b+d.
 \end{cases}
\]
The $V'$-valued traces agree at $a$ and $b$. Thus integration
by parts on the three intervals gives the weak derivative
$-u_t(2a-t)$ on the left and $-u_t(2b-t)$ on the right,
with no boundary terms at $a$ or $b$.

Let $\rho_\epsilon(t)=\epsilon^{-1}\rho(t/\epsilon)$, where
$0\leq\rho\in C_c^\infty((-1,1))$ and $\int_\R\rho=1$.
For $0<\epsilon<d$ we set $u_\epsilon=\rho_\epsilon*\widetilde u$
on $[a,b]$. As $\epsilon\downarrow0$,
\[
 u_\epsilon\to u\quad\text{in }L^2(a,b;V),\qquad
 \partial_tu_\epsilon\to u_t\quad\text{in }L^2(a,b;V').
\]
For $z=u_\epsilon-u_\delta$ with $0<\epsilon,\delta<d$,
integration of
$(\|z\|_H^2)'=2\langle z_t,z\rangle_{V',V}$ from a minimum
point of $\|z\|_H^2$ gives
\[
 \sup_{[a,b]}\|z(t)\|_H^2\leq
 (b-a)^{-1}\|z\|_{L^2(a,b;H)}^2+
 2\|z_t\|_{L^2(a,b;V')}\|z\|_{L^2(a,b;V)}.
\]
Hence $u_\epsilon\to u$ in $C([a,b];H)$ after choosing this
representative of $u$. Passing to the limit in the integrated
identity for $u_\epsilon$ shows that $\|u(t)\|_H^2$ is
absolutely continuous and
\begin{equation}\label{eq:heat-pivot-energy}
    \frac{d}{dt}\|u(t)\|_H^2
    =2\langle u_t(t),u(t)\rangle_{V',V}
    \quad\text{for almost every }t.
\end{equation}
Integration by parts
in the limiting identity now gives $(u(a),v)_H=(f,v)_H$
for every $v\in V$, so $u(a)=f$. Testing \eqref{eq:heat-weak}
with $u$ and using \eqref{eq:heat-pivot-energy} gives
\eqref{eq:heat-energy-bound}, hence uniqueness by application
to the difference of two solutions. The same argument
allows a smooth zeroth-order term and, after time reversal,
a backward equation.

For comparison, we consider a weak subsolution $w$ of
\eqref{eq:heat-equation}. Thus, in the notation of
\eqref{eq:heat-weak},
\[
    \langle w_t,v\rangle_{V',V}
    +\frac12\int_D
        \langle dw,d(v/m_t)\rangle_{k_t}\,dV_t
    \leq0
\]
for every nonnegative $v\in V$ and almost every
$t\in(a,b)$.
We assume that $w$ has nonpositive lateral trace and, on
each $J=[a+\delta,b]$ with $0<\delta<b-a$,
$w\in L^2(J;H^1(D,k_a))\cap C(J;H)$ and $w_t\in L^2(J;V')$.
Testing with $m_tw_+$, where $w_+=\max\{w,0\}$, gives
\begin{equation}\label{eq:dirichlet-energy-comparison}
    \frac{d}{dt}\int_D w_+^2\,dV_t
    \leq-\int_D |dw_+|_{k_t}^2\,dV_t
    +\int_D w_+^2\,\partial_t\log m_t\,dV_t.
\end{equation}
Indeed, time mollification with a nonnegative kernel on
interior intervals preserves the trace inequality.
For $z\in H^1(D)$, smooth approximations to $s_+$ with
derivatives bounded by one and tending to $\mathbf1_{\{s>0\}}$
give $dz_+=\mathbf1_{\{z>0\}}dz$. Applying this also to $-z$
gives $dz=0$ almost everywhere on $\{z=0\}$.
Thus the positive parts of the mollifications converge in
$L^2(J;V)$ on interior intervals $J$, and the chain rule
passes to the limit.
Since $\partial_t\log m_t$ is bounded, Gronwall's inequality
applied to \eqref{eq:dirichlet-energy-comparison} on
$[a+\delta,b]$ gives, as $\delta\downarrow0$,
\begin{equation}\label{eq:weak-heat-comparison}
    \lim_{t\downarrow a}\|w_+(t)\|_H=0
    \quad\Longrightarrow\quad
    w(t,\cdot)\leq0\ \text{a.e.\ on }D
    \quad(a<t\leq b).
\end{equation}
A related Euclidean maximum principle is proved in
\cite[Corollary~6.26, under (6.2) and (6.40)]{Lieberman1996}.

We next estimate weak solutions of $Pv=0$ in
\eqref{eq:heat-equation}. In a coordinate chart we take
$Q=(s_0,s_1]\times B$ and $Q'=(s'_0,s'_1]\times B'$,
where $B'\Subset B$ are Euclidean balls, $\overline B$
lies in the chart and $a\leq s_0<s'_0<s'_1\leq s_1\leq b$.
For every integer $m\geq0$ we have
\begin{equation}\label{eq:heat-interior-energy}
    \|v\|_{C^m(Q')}\leq C_{m,Q',Q}\|v\|_{L^2(Q)}.
\end{equation}
The estimate also holds with smooth lower-order terms.

Indeed, in real coordinates we consider
\[
    v_t-\operatorname{div}(A_0\nabla v)
    =B_0\cdot\nabla v+cv+\operatorname{div}G+G_0,
\]
where $A_0,B_0,c$ are smooth, $A_0$ is uniformly elliptic,
$G\in L^2(Q;\R^{2n})$ and $G_0\in L^2(Q)$.
We choose $0\leq\zeta\leq1$ smooth, equal to one on $Q'$
and vanishing near $\{s_0\}\times\overline B$ and
$[s_0,s_1]\times\partial B$. Testing by $\zeta^2v$ after
time averaging and absorbing the mixed gradient terms gives
\begin{equation}\label{eq:local-heat-energy}
    \sup_{s_0<s\leq s_1}\int_B(\zeta v)^2(s)+\int_Q\zeta^2|\nabla v|^2
    \leq C\int_Q\bigl((1+|\nabla\zeta|^2+|\zeta_t|)v^2
                         +|G|^2+|G_0|^2\bigr).
\end{equation}
Starting with $G=G_0=0$, we apply \eqref{eq:local-heat-energy}
on a smaller cylinder to the difference quotient
$D_h^iv=(v(t,x+he_i)-v(t,x))/h$, where $e_i$ is the $i$th coordinate vector and $0<|h|$ is small.
With coefficients translated by $he_i$, the new terms are
$G=(D_h^iA_0)\nabla v$ and
$G_0=(D_h^iB_0)\cdot\nabla v+(D_h^ic)v$.
The $L^2$ bounds for $G,G_0$ and $D_h^iv$, uniform in $h$,
follow from \eqref{eq:local-heat-energy} and \cite[\S5.8.2, Theorem~3]{PDEbookEvans_1998}.
The uniform bound for $\nabla D_h^iv$ gives two spatial
derivatives in $L^2$. Iterating \eqref{eq:local-heat-energy}
on nested cylinders bounds all spatial derivatives in $L^2$,
since each commutator differentiates a coefficient at least once.
Differentiating $Pv=0$ expresses each derivative containing
a time derivative in terms of derivatives of lower time order
with smooth coefficients. Induction therefore gives the
corresponding $L^2$ bounds for all mixed derivatives.

We choose a smoothly bounded domain $U\subset(s_0,s_1)\times B$
with $\overline{Q'}\subseteq\overline U\subset Q$,
rounding the corners of an intermediate cylinder away
from $\overline{Q'}$. For $k=m+n+2$ we have
$k-(2n+1)/2=m+3/2$. Thus
\cite[\S5.6.3, Theorem~6(ii)]{PDEbookEvans_1998} gives
\[
 \|v\|_{C^m(Q')}\leq C\|v\|_{W^{k,2}(U)}
 \leq C'\|v\|_{L^2(Q)},
\]
which proves \eqref{eq:heat-interior-energy}.

For bounded nonnegative Borel $f$ on $M$ we set $A=\sup_M f$
and $u_k=P^{D_k}_{a,t}(f|_{D_k})$ on a smoothly bounded
exhaustion $D_k\Subset D_{k+1}\Subset M$. If $M$ is compact
we take $D_k=M$ and $V=H^1(M)$ throughout.
Comparison by \eqref{eq:weak-heat-comparison}
with $0$ and $A$, and then on nested domains, gives
\begin{equation}\label{eq:heat-uniform-bound}
    0\leq u_k\leq u_{k+1}\leq A
    \qquad\text{on }(a,b]\times D_k.
\end{equation}
Indeed, on $D_k$ the difference $u_k-u_{k+1}$ has
nonpositive lateral trace and zero initial $L^2$ trace.
Tests on $D_k$ extend by zero to $D_{k+1}$.
The inequalities hold pointwise by \eqref{eq:heat-interior-energy}.

We define
\begin{equation}\label{eq:minimal-heat-evolution}
    P^{\min}_{a,t}f=\lim_{k\to\infty}u_k.
\end{equation}
Every compact subset of $(a,b]\times M$ is covered by
finitely many cylinders $Q'$ as in
\eqref{eq:heat-interior-energy}, with the larger cylinders
contained in $(a,b]\times D_k$ for all sufficiently large $k$.
By \eqref{eq:heat-uniform-bound} and
\eqref{eq:heat-interior-energy} with $m+1$ in place of $m$,
the Arzel\`a--Ascoli theorem gives precompactness in $C^m$
on that subset. Monotonicity identifies every subsequential
limit with \eqref{eq:minimal-heat-evolution}. Thus the
convergence is in $C^\infty_{\rm loc}$ for $t>a$, and
$P^{\min}_{a,t}f$ satisfies the differential equation
in \eqref{eq:heat-equation} there.

To verify that \eqref{eq:minimal-heat-evolution}
is independent of the exhaustion, let
$\{\widetilde D_j\}_{j\geq1}$ be another smoothly
bounded exhaustion of $M$. For each $k$, there exists
$j(k)$ such that $\overline D_k\subset\widetilde D_{j(k)}$.
By \eqref{eq:weak-heat-comparison},
\[
    P^{D_k}_{a,t}f
    \leq P^{\widetilde D_{j(k)}}_{a,t}f
    \leq\lim_{j\to\infty}P^{\widetilde D_j}_{a,t}f
    \quad\text{on }D_k.
\]
Letting $k\to\infty$ and interchanging the two
exhaustions gives the desired equality.

For a fixed smoothly bounded $D\Subset M$ we have
\begin{equation}\label{eq:heat-domain-squeeze}
    P^D_{a,t}f\leq P^{\min}_{a,t}f
    \leq A-P^D_{a,t}(A-f)\quad\text{on }D.
\end{equation}
Indeed, for $\overline D\subset D_k$ we compare $u_k$
with $P^D_{a,t}f$ and $A-P^D_{a,t}(A-f)$ by
\eqref{eq:weak-heat-comparison}. All three have
initial trace $f|_D$, and the lateral values of $u_k$
lie between $0$ and $A$ by \eqref{eq:heat-uniform-bound}.
Both bounds in \eqref{eq:heat-domain-squeeze} tend to
$f|_D$ in $L^2(D,dV_a)$ as $t\downarrow a$. Thus
$P^{\min}_{a,t}f\to f$ in $L^2_{\rm loc}(M)$ and hence
in $L^1_{\rm loc}(M)$.

If $f$ is continuous, for compact $E\subset D$ we take
$\eta\in C_c^\infty(D)$ with $0\leq\eta\leq1$ and
$\eta=1$ on $E$. By local mollification and a partition
of unity we choose a smooth $h$ with $|h-f|\leq\varepsilon$
on $\operatorname{supp}\eta$. Then
\[
    \phi=\eta(h-\varepsilon)\leq f\leq
    \psi=\eta(h+\varepsilon)+(1-\eta)A.
\]
For $C$ bounding $|\Delta_{g(t)}\phi|$ and $|\Delta_{g(t)}\psi|$
on $[a,b]\times\overline D$, the functions $\phi-C(t-a)$
and $\psi+C(t-a)$ are respectively a subsolution and
a supersolution of \eqref{eq:heat-equation}. Their lateral
values bound $u_k$ from below and above. Applying
\eqref{eq:weak-heat-comparison} and letting $k\to\infty$
gives $|P^{\min}_{a,t}f-f|\leq2\varepsilon+C(t-a)$ on $E$.
Letting $t\downarrow a$ and then $\varepsilon\downarrow0$ gives
\begin{equation}\label{eq:heat-continuous-trace}
    \lim_{t\downarrow a}\sup_{x\in E}
    |P^{\min}_{a,t}f(x)-f(x)|=0.
\end{equation}

For a nonnegative classical solution $v$ of the differential
equation $Pv=0$ in \eqref{eq:heat-equation} with
$\liminf_{t\downarrow a,\,y\to x}v(t,y)\geq f(x)$ for
each $x$, we have on every $D_k$, with $H=L^2(D_k,dV_a)$,
\[
    \|(u_k(t)-v(t))_+\|_H
    \leq\|u_k(t)-f\|_H+\|(f-v(t))_+\|_H\longrightarrow0.
\]
The second term tends to zero by dominated convergence,
since $(f-v(t))_+\leq A$. The lateral trace of $u_k-v$
is nonpositive, so \eqref{eq:weak-heat-comparison}
gives $u_k\leq v$ and hence $P^{\min}_{a,t}f\leq v$.

For a bounded signed Borel function $f$, we define
\[
    P^{\min}_{a,t}f
    =P^{\min}_{a,t}f_+-P^{\min}_{a,t}f_-,
    \qquad f_\pm=\max\{\pm f,0\}.
\]
Since each $P^{D_k}_{a,t}$ is linear, we have
\[
    P^{\min}_{a,t}f
    =\lim_{k\to\infty}P^{D_k}_{a,t}f.
\]
In particular, $P^{\min}_{a,t}$ is linear on the
space of bounded Borel functions on $M$.

For $a\leq r<t\leq b$ we write $B^D_{r,t}h$ for the value
at $r$ of the solution with terminal value $h\in L^2(D,dV_t)$,
zero lateral trace and equation
\begin{equation}\label{eq:heat-backward-general}
    -v_r-\Delta_{g(r)}v-(\partial_r\log m_r)v=0.
\end{equation}
Along \eqref{eq:main-flow} this agrees with
\eqref{eq:heat-adjoint} by \eqref{eq:real-volume-evolution}.
If $u$ solves \eqref{eq:heat-weak} and $v$ solves
\eqref{eq:heat-backward-general}, both with zero lateral
trace, testing their weak equations against $m_rv$ and
$m_ru$, respectively, gives
\begin{equation}\label{eq:heat-duality}
    \frac{d}{dr}\int_D uv\,dV_r=\int_D Fv\,dV_r.
\end{equation}
Indeed, time mollification as in the proof of
\eqref{eq:heat-pivot-energy} justifies differentiating the
pairing. The term $\int_D uv\,\partial_r\log m_r\,dV_r$
from the measure cancels the zeroth-order term from
\eqref{eq:heat-backward-general}. Taking $F=0$ shows that
$B^D_{r,t}$ is the adjoint of $P^D_{r,t}$ for the measures
$dV_r$ and $dV_t$.

For $x\in D$, \eqref{eq:heat-energy-bound} and
\eqref{eq:heat-interior-energy} make $f\mapsto P^D_{r,t}f(x)$
a bounded linear functional on $L^2(D,dV_r)$, positive by
\eqref{eq:weak-heat-comparison}. We denote its
nonnegative Riesz representative by $H^D_{r,t}(x,\cdot)$.
For $r<s<t$, uniqueness gives $P^D_{r,t}=P^D_{s,t}P^D_{r,s}$,
so \eqref{eq:heat-duality} gives
\begin{equation}\label{eq:heat-kernel-split}
    H^D_{r,t}(x,\cdot)=B^D_{r,s}H^D_{s,t}(x,\cdot).
\end{equation}
By \eqref{eq:heat-interior-energy} after time reversal,
the right side is smooth in $(r,y)$ for $r<s$, and
different choices of $s$ agree everywhere by continuity.
The forward gradient estimate in \eqref{eq:heat-interior-energy},
uniform for data in the $L^2(D,dV_s)$ unit ball by
\eqref{eq:heat-energy-bound}, gives local Lipschitz
dependence of $H^D_{s,t}(x,\cdot)$ on $x$ in $L^2(D,dV_s)$.
Applying the backward estimates in \eqref{eq:heat-kernel-split}
therefore gives joint continuity in $(r,x,y)$ for fixed $t$.

For $D\Subset D'$ and $x\in D$, extending each bounded
nonnegative Borel function $f$ on $D$ by zero to $D'$,
we obtain by \eqref{eq:weak-heat-comparison}
\[
    \int_D (H^{D'}_{r,t}-H^D_{r,t})(x,y)f(y)\,dV_r(y)
    =P^{D'}_{r,t}f(x)-P^D_{r,t}f(x)\geq0.
\]
Thus $H^D_{r,t}(x,y)\leq H^{D'}_{r,t}(x,y)$ almost
everywhere in $y$, hence everywhere in $D$ by continuity.
Extending the kernels by zero in both spatial variables,
we set $H_{r,t}=\lim_{k\to\infty}H^{D_k}_{r,t}$.
To see that this increasing limit
is finite, we fix $t,x$ and set
$v_k(\tau,y)=H^{D_k}_{t-\tau,t}(x,y)$. In local coordinates
we write $Q_R=(\tau_0-R^2,\tau_0]\times B_{\rm E}(y_0,R)$,
where $0<\tau_0-4R^2<\tau_0\leq t-a$ and
$\overline{B_{\rm E}(y_0,2R)}$ lies in the chart.
For large $k$, reversing time in \eqref{eq:heat-backward-general}
gives on $Q_{2R}$
\[
    \partial_\tau v_k-\operatorname{div}(A_0\nabla v_k)
       =B\cdot\nabla v_k+cv_k.
\]
Here $A_0$ is uniformly elliptic with lower bound $\lambda>0$,
and $A_0,B,c$ are bounded independently of $k$. For
$z\in\R$ and $p\in\R^{2n}$ we have
$z(B\cdot p+cz)\leq\lambda|p|^2/4+Cz^2$.
Thus the hypotheses of \cite[(6.30)]{Lieberman1996} hold
with zero forcing. Since $v_k\geq0$,
\cite[Theorem~6.17, (6.31)]{Lieberman1996} with $m=1$
gives
\[
    \sup_{Q_R}v_k\leq C R^{-2n-2}
    \int_{Q_{2R}}v_k\,dy\,d\tau\leq C'R^{-2n}.
\]
Indeed, $dV_{t-\tau}$ is uniformly comparable with $dy$
there, and $\int_{D_k}v_k\,dV_{t-\tau}
=P^{D_k}_{t-\tau,t}1(x)\leq1$ by \eqref{eq:heat-uniform-bound}.
The constants are independent of $k$.

For bounded Borel $f\geq0$, monotone convergence in the
Dirichlet kernel formula gives, with the same conclusion
for bounded signed Borel $f$ by subtraction,
\begin{equation}\label{eq:heat-kernel-representation}
    P^{\min}_{a,t}f(x)=\int_M H_{a,t}(x,y)f(y)\,dV_a(y),
    \qquad \int_M H_{a,t}(x,y)\,dV_a(y)\leq1.
\end{equation}
For an arbitrary nonnegative Borel function $f$ on $M$,
we define $P^{\min}_{a,t}f$ by
\eqref{eq:heat-kernel-representation}, allowing the
value $+\infty$. The monotone convergence theorem gives
\[
    P^{\min}_{a,t}f(x)
    =\lim_{N\to\infty}P^{\min}_{a,t}\bigl(\min\{f,N\}\bigr)(x).
\]

For $a<s<t\leq b$ and every nonnegative or bounded signed
Borel function $f$ on $M$, we have
\begin{equation}\label{eq:heat-composition}
    P^{\min}_{a,t}f
    =P^{\min}_{s,t}\bigl(P^{\min}_{a,s}f\bigr).
\end{equation}
Indeed, for a bounded nonnegative Borel function $f$,
uniqueness of solutions to the Dirichlet problem
\eqref{eq:heat-weak} with $F=0$ gives
\[
    P^{D_k}_{a,t}f(x)
    =\int_{D_k}H^{D_k}_{s,t}(x,y)
        P^{D_k}_{a,s}f(y)\,dV_s(y).
\]
Extending both factors in the integrand by zero
outside $D_k$, we obtain \eqref{eq:heat-composition}
by the monotone convergence theorem and
\eqref{eq:heat-kernel-representation}.

For an arbitrary nonnegative Borel function $f$,
applying \eqref{eq:heat-composition} to
$f_N=\min\{f,N\}$ and letting $N\to\infty$ gives
the same identity by the monotone convergence theorem.
For a bounded signed Borel function $f$, the identity
follows by applying \eqref{eq:heat-composition}
to its positive and negative parts separately.

We adopt the convention $P^{\min}_{a,a}f=f$.
The evolution is \emph{conservative} on an interval if
\begin{equation}\label{eq:heat-conservative}
    P^{\min}_{a,t}1=1\qquad
    \text{for all }a<t\text{ in that interval}.
\end{equation}

Under \eqref{eq:heat-conservative},
$H_{a,t}(x,y)\,dV_a(y)$ is a probability measure in $y$.
For a fixed metric, \eqref{eq:heat-conservative} is the
conservation property in \cite[Definition~2.2]{Grigoryan1999}.

For $v(t,x)=P^D_{a,t}1(x)$ we show that
$v(t,x)\to0$ as $(t,x)\to(s,y)$ from within
$(a,b]\times D$ for each $(s,y)\in(a,b]\times\partial D$.
We choose a smooth defining function $\rho$ positive
inside $D$, with $d\rho\ne0$ on a compact collar
$0\leq\rho\leq d_0$, and set $h=1-e^{-L\rho}$.
By \eqref{eq:parabolic-product-chain}, for large fixed $L$,
\[
    -\Delta_{g(t)}h=e^{-L\rho}
    \left(\tfrac12 L^2|d\rho|_{k_t}^2-L\Delta_{g(t)}\rho\right)
    \geq c>0
\]
uniformly on the collar. Since $P((t-a)v)=v\leq1$,
choosing $Cc\geq1$ and $C(1-e^{-Ld_0})\geq b-a$ gives
$(t-a)v\leq Ch$ by \eqref{eq:weak-heat-comparison}.
Indeed, the inequality holds in trace sense initially
and on $\rho=0$ and $\rho=d_0$. Thus $v\to0$ at
each lateral boundary point with $t>a$.

For $0\le f\in C_c^\infty(D)$, the function $u(s)=P^D_{a,s}f$
is continuous up to the parabolic boundary. Indeed,
\eqref{eq:weak-heat-comparison} gives
\[
 0\le u(s)\le\|f\|_\infty P^D_{a,s}1,\qquad
 |u(s)-f|\le (s-a)\sup_{[a,b]\times D}|\Delta_{g(s)}f|.
\]
The first bound gives zero lateral values by the estimate for
$P^D_{a,s}1$, and the second gives continuity also at the corners.

If $f\not\equiv0$, then
\begin{equation}\label{eq:dirichlet-positive}
 P^D_{a,s}f(x)>0\qquad (a<s\le b,\ x\in D).
\end{equation}
To see this, let $\overline B(c(s),r)$ be Euclidean balls
in a coordinate chart in $D$, with smooth center $c(s)$
for $s_0\le s\le s_1$. We put $q=r^2-|z-c(s)|^2$ and
\[
 w(s,z)=
 \begin{cases}
 \exp(-A(s-s_0)-1/q),&q>0,\\
 0,&q\le0,
 \end{cases}
\]
extending $w$ by zero outside the chart. On $\{q>0\}$,
\eqref{eq:parabolic-product-chain} and \eqref{eq:real-complex-factors} give
\[
 \frac{Pw}{w}=-A+\frac{Pq}{q^2}
       +\left(\frac{1}{q^3}-\frac{1}{2q^4}\right)|dq|_{k_s}^2 .
\]
Here $dq$ is the spatial differential. Since $|dq|_{k_s}$
is bounded below by a positive constant near $q=0$, we have
$Pw\le0$ for sufficiently large $A$. If $u(s_0)>0$ on the
initial closed ball, \eqref{eq:weak-heat-comparison} gives
$u\ge\delta w$ on $[s_0,s_1]\times D$ for some $\delta>0$.
A piecewise smooth path from a point of $\{f>0\}$ to $x$
is a finite union of smooth arcs in coordinate charts.
Subdividing $[a,s]$ accordingly, we take the centers along
these arcs and at each step choose the radius so that the balls
stay in the chart and the initial closed ball lies in the
region of positivity already obtained. This proves
\eqref{eq:dirichlet-positive}.

We also record the dependence on the metric. Suppose that
$g_j\to g$ smoothly on $[a,b]\times\overline D$, and let
$P^{D,j}_{a,s}$ denote the Dirichlet evolution of
\eqref{eq:heat-equation} on $D$ for $g_j$. For $f\in H$,
\begin{equation}\label{eq:heat-fixed-domain-limit}
 P^{D,j}_{a,s}f\longrightarrow P^D_{a,s}f
 \quad\text{in }C^\infty_{\rm loc}((a,b]\times D).
\end{equation}
Indeed, we use $H=L^2(D,dV_a)$ and $V=H^1_0(D,k_a)$ for
all $j$. With $k_{j,s}=g_{j,\R}(s)$ and
$m_{j,s}=dV_{k_{j,s}}/dV_a$, the spatial operator
$A_j(s):V\to V'$ in \eqref{eq:heat-weak} is given by
\[
 \langle A_j(s)u,v\rangle
 =\tfrac12\int_D\langle du,d(v/m_{j,s})\rangle_{k_{j,s}}
                      \,dV_{k_{j,s}}.
\]
Thus $\sup_s\|A_j(s)-A(s)\|_{\mathcal L(V,V')}\to0$,
where $A(s)$ is the operator for $g$. The lower bound following
\eqref{eq:heat-weak} holds uniformly in $j$. For $u=P^D_{a,s}f$
and $w_j=P^{D,j}_{a,s}f-u$ we have
\[
 w_j(a)=0,\qquad \partial_s w_j+A_jw_j=(A-A_j)u.
\]
Testing with $w_j$ and using \eqref{eq:heat-pivot-energy} gives
\[
 \frac{d}{ds}\|w_j\|_H^2+c\|w_j\|_V^2
 \le C\|w_j\|_H^2+C\|(A-A_j)u\|_{V'}^2 .
\]
Since $u\in L^2(a,b;V)$, Gronwall's inequality gives
$w_j\to0$ in $C([a,b];H)$. The interior bounds
\eqref{eq:heat-interior-energy} for $P^{D,j}_{a,s}f$
are uniform in $j$ by smooth convergence of the coefficients.
Compactness now gives \eqref{eq:heat-fixed-domain-limit}.

Suppose that \eqref{eq:heat-conservative} holds on $[a,b]$
and that $u$ is a bounded-above upper semicontinuous
viscosity subsolution of \eqref{eq:heat-equation} on
$(a,b]\times M$ with
$\limsup_{t\downarrow a,\,y\to x}u(t,y)\leq0$ for each $x$.
We fix a smoothly bounded $D\Subset M$ and take
$v(t,x)=P^D_{a,t}1(x)$. For $A=\sup_{(a,b]\times M}u_+$
and $\varepsilon>0$, the function
\[
    u-A(1-v)-\varepsilon(t-a)
\]
has nonpositive upper limit on the lateral boundary
and at $t=a$, including the corners since $0\leq v\leq1$.
A positive maximum $m$ would give the upper test
$q=A(1-v)+\varepsilon(t-a)+m$ with $Pq=\varepsilon>0$,
also at $b$ by our past-test convention. Letting
$\varepsilon\downarrow0$ gives $u\leq A(1-v)$.
Taking $D=D_k$ and letting $k\to\infty$, we obtain
from \eqref{eq:minimal-heat-evolution} and
\eqref{eq:heat-conservative} that
\begin{equation}\label{eq:bounded-heat-comparison}
    u(t,x)\leq A\bigl(1-P^{\min}_{a,t}1(x)\bigr)=0.
\end{equation}
For compact $M$ the maximum argument applies with $v=1$.
If $u$ is a bounded continuous viscosity solution of
\eqref{eq:heat-equation} with locally uniform initial value
$f$, then $w(t,x)=P^{\min}_{a,t}f(x)$ has the same initial
value by \eqref{eq:heat-continuous-trace} applied to $f_\pm$.
Since $w$ is smooth for $t>a$ and $Pw=0$, translating the
test functions by $w$ shows that both $u-w$ and $w-u$ are
viscosity subsolutions of \eqref{eq:heat-equation}.
Applying \eqref{eq:bounded-heat-comparison} to both gives $u=w$.

We derive Duhamel's formula under \eqref{eq:heat-conservative}
on $[a,b]$. Let $u$ be bounded and smooth on $(a,b]\times M$
with locally uniform initial value $f$. Suppose $Pu=\sigma S$,
where $\sigma\in\{-1,1\}$ is fixed and $S\geq0$ is continuous
on $[a,b]\times M$. Then
\begin{equation}\label{eq:heat-duhamel}
    u(t,x)=P^{\min}_{a,t}f(x)
    +\sigma\int_a^t P^{\min}_{s,t}S(s,\cdot)(x)\,ds.
\end{equation}

On a smoothly bounded $D\Subset M$ we set $v_D=P^D_{a,t}f$
and take the solution $w_D$ of \eqref{eq:heat-weak} with
$F=S|_D$ and zero initial and lateral traces.
For $h\in C_c^\infty(D)$, integrating \eqref{eq:heat-duality}
with $v(s)=B^D_{s,t}h$ gives
\[
    \int_D w_D(t)h\,dV_t
    =\int_a^t\!\int_D S(s)v(s)\,dV_s\,ds
    =\int_a^t\!\int_D (P^D_{s,t}S(s))h\,dV_t\,ds.
\]
Hence we have the continuous spatial representative
\begin{equation}\label{eq:heat-dirichlet-duhamel}
    w_D(t,x)=\int_a^t P^D_{s,t}S(s,\cdot)(x)\,ds.
\end{equation}
Indeed, for fixed $t,x$, \eqref{eq:heat-kernel-split}
and continuity in $H$ of the backward solution give
continuity of $s\mapsto H^D_{s,t}(x,\cdot)$ in $L^2(D,dV_a)$
for $s<t$. Since $dV_s=m_s\,dV_a$, the integral of this
kernel against $S(s,\cdot)\,dV_s$ is continuous in $s<t$.
It is continuous in $x$ by \eqref{eq:heat-interior-energy}
and bounded by $\sup_{[a,b]\times\overline D}S$ by
\eqref{eq:heat-uniform-bound}. Dominated convergence now
gives continuity of the right side of
\eqref{eq:heat-dirichlet-duhamel} in $x$.

The difference $z=u-v_D-\sigma w_D$ satisfies $Pz=0$
with zero initial $L^2$ trace and lateral trace $u$.
Applying \eqref{eq:weak-heat-comparison} to
$\pm z-\|u\|_\infty(1-P^D_{a,t}1)$ gives
\[
    |z(t,x)|\leq\|u\|_\infty(1-P^D_{a,t}1(x)).
\]
Along an exhaustion the right side tends to zero by
\eqref{eq:heat-conservative}. Hence $w_{D_k}$ tends to
$\sigma(u-P^{\min}_{a,t}f)$, which is finite.
For each $s<t$, the increasing kernels and $S(s,\cdot)\geq0$
give $P^{D_k}_{s,t}S(s,\cdot)\uparrow P^{\min}_{s,t}S(s,\cdot)$
by \eqref{eq:heat-kernel-representation}. Monotone convergence
in $s$ in \eqref{eq:heat-dirichlet-duhamel} now gives
\eqref{eq:heat-duhamel}.

For a metric family $g_j(t)$ on $D_j$ we write $P^j_{a,t}$
for the minimal evolution \eqref{eq:minimal-heat-evolution}
obtained by exhaustion within $D_j$ using $g_j(t)$.

\subsection{Maximum principles and geometric estimates}
\label{sec:cutoff}

We first obtain pointwise bounds for holomorphic sections
from local $L^2$ bounds. We use \eqref{eq:section-norm-lap}
to estimate the Laplacian of the squared norm and then apply
the mean value inequality \eqref{eq:local-section-mean}.

For a Hermitian holomorphic line bundle $(L,k)$, we write
$\ii\Theta(k)=-\ddbar\log|e|_k^2$ in a holomorphic frame $e$.
On a K\"ahler manifold $(M,h)$, a holomorphic section $s$ satisfies
\begin{equation}\label{eq:section-norm-lap}
 \tfrac12\Delta_{h_{\R}}|s|_k^2
 =|\nabla^{1,0}s|_{h,k}^2
  -\tr_h(\ii\Theta(k))|s|_k^2 .
\end{equation}
Indeed, if $s=fe$ and $|e|_k^2=e^{-\phi}$, then
$\nabla^{1,0}s=(\partial f-f\partial\phi)e$ for the Chern
connection of $k$. Taking the $h$-trace of
\[
 \ddbar(|f|^2e^{-\phi})=
 \ii e^{-\phi}(\partial f-f\partial\phi)
 \wedge\overline{(\partial f-f\partial\phi)}
 -|f|^2e^{-\phi}\ddbar\phi
\]
and using \eqref{eq:real-complex-factors} gives
\eqref{eq:section-norm-lap}.

Suppose $h$ is complete with $\Ric(h)\ge-Kh$, $K\ge0$.
For $0<r\le1$ and $q\ge0$ smooth on $B_h(y,r)$ with
$\Delta_{h_{\R}}q\ge-Aq$, $A\ge0$, we have
\begin{equation}\label{eq:local-section-mean}
 q(y)\le\frac{C(n,K)e^{\sqrt A r}}{\Vol_h B_h(y,r)}
            \int_{B_h(y,r)}q\,dV_h.
\end{equation}
Here $dV_h=h^n/n!$ and $\Vol_h E=\int_E dV_h$.
We also write $d\vol_h=dV_h$ and $\vol_h E=\Vol_h E$.

By
\eqref{eq:kahler-real-ricci}, the complete product
$(M\times\R,\widehat h=h_{\R}+ds^2)$ has Ricci curvature
bounded below by $-K\widehat h$ and infinite diameter.
For $\widehat q(z,s)=e^{\sqrt A s}q(z)$ we have
\[
 \Delta_{\widehat h}\widehat q
 =e^{\sqrt A s}(\Delta_{h_{\R}}q+Aq)\ge0
 \quad\text{on } B_h(y,r)\times\R.
\]
Writing $\widehat B_R=B_{\widehat h}((y,0),R)$, we take
$R=r/6$, so that $\widehat B_{5R}\subset B_h(y,r)\times\R$.
By \cite[Theorem~2.1, p.~287]{LiSchoen1984} with
$p=1$ and $\tau=1/4$,
\[
 q(y)\le\frac{C(n,K)}{\Vol_{\widehat h}\widehat B_R}
     \int_{\widehat B_R}\widehat q\,dV_{\widehat h}.
\]
The inclusions
\[
 B_h(y,R/2)\times(-R/2,R/2)\subset\widehat B_R
 \subset B_h(y,r)\times(-R,R)
\]
and \cite[Theorem~11.19]{LeeRiemannian2018} give
\[
\begin{aligned}
 \Vol_{\widehat h}\widehat B_R
 &\ge R\Vol_h B_h(y,r/12)\ge c(n,K)R\Vol_h B_h(y,r),\\
 \int_{\widehat B_R}\widehat q\,dV_{\widehat h}
 &\le 2Re^{\sqrt A R}\int_{B_h(y,r)}q\,dV_h .
\end{aligned}
\]
These bounds imply \eqref{eq:local-section-mean}.

On a positive-time strip, the local maximum principle in
Lemma~\ref{lem:max}\textup{(i)} applies to any smooth family
of K\"ahler metrics. For a solution of
\eqref{eq:main-flow} complete at each time, we use the
distance from a fixed point to obtain global estimates
without assuming a global curvature bound.

\begin{lemma}\label{lem:dist}
Let $g(t)$ be a smooth solution of \eqref{eq:main-flow}
on $[\varepsilon,S]$, complete at each time. For $o\in M$ we write
$r(t,x)=d_{g(t)}(o,x)$. There exist $r_0,C_{\varepsilon,S}>0$
such that at every $(t_0,x_0)$ with $r(t_0,x_0)\geq r_0$
there is a smooth function $\widetilde r$ satisfying
$\widetilde r\geq r$ near $(t_0,x_0)$ in $[\varepsilon,S]\times M$,
$\widetilde r(t_0,x_0)=r(t_0,x_0)$ and
\begin{equation}\label{eq:distance-support}
    |d_x\widetilde r|_{g_{\R}(t_0)}=1,\qquad
    P\widetilde r\geq-C_{\varepsilon,S}
    \quad\text{at }(t_0,x_0).
\end{equation}
Moreover, $r$ is jointly continuous and
\begin{equation}\label{eq:distance-balls}
    \bigcup_{\varepsilon\leq t\leq S}
    \overline B_{g(t)}(o,R)\Subset M
    \qquad (R>0).
\end{equation}
\end{lemma}

\begin{proof}
We write $k_t=g_{\R}(t)$ and $m=2n$. On the closure
of a relatively compact coordinate ball $U$ of Euclidean
radius $b$ centered at $o$, smoothness gives constants
$c,K>0$ such that $k_t\geq c^2g_{\rm flat}$ and
$\Ric_{\R}(k_t)\leq Kk_t$ throughout $[\varepsilon,S]$,
where $g_{\rm flat}$ is the Euclidean metric in the chart.
Every curve from $o$ leaving $U$ has $k_t$-length at least
$cb$ before its first exit. Choosing $0<r_0<cb$ with
$Kr_0^2\leq m-1$ gives
\begin{equation}\label{eq:distance-ricci}
    \Ric_{\R}(k_t)\leq(m-1)r_0^{-2}k_t
    \quad\text{on }B_{g(t)}(o,r_0)
    \quad(\varepsilon\leq t\leq S).
\end{equation}

Let $\ell=r(t_0,x_0)\geq r_0$ and $k=k_{t_0}$.
By \cite[Corollary~6.21]{LeeRiemannian2018} there is a
unit-speed minimizing $k$-geodesic $\gamma:[0,\ell]\to M$
from $o$ to $x_0$. We choose a parallel $k$-orthonormal
frame $E_1,\ldots,E_m$ along $\gamma$ with $E_m=\dot\gamma$.
For $f(s)=\min\{s/r_0,1\}$ and
$Y=\sum_iY_iE_i(\ell)$ sufficiently small, we set
\[
    \gamma_Y(s)=\exp^k_{\gamma(s)}
    \left(f(s)\sum_{i<m}Y_iE_i(s)
                 +\frac{s}{\ell}Y_mE_m(s)\right),
    \qquad
    \widetilde r(t,\exp^k_{x_0}Y)=L_{k_t}(\gamma_Y).
\]
The curves join $o$ to $\exp^k_{x_0}Y$. On each nontrivial
interval of the partition at $r_0$ their speeds remain
positive for small $Y$. Integrating separately on these
fixed intervals gives smooth dependence on $(t,Y)$.
Since $\gamma_0=\gamma$ is minimizing, $\widetilde r\geq r$
with equality at $(t_0,x_0)$.

At $(t_0,x_0)$ the first variation formula
\cite[Theorem~6.3]{LeeRiemannian2018} gives
$d_x\widetilde r=k(\dot\gamma(\ell),\cdot)$.
For $Y=yE_i(\ell)$ we write $V=\partial_y\gamma_Y|_{y=0}$
and denote covariant differentiation for $k$ by $D$.
For each fixed $s$ the curve $y\mapsto\gamma_Y(s)$ is
a geodesic, so $D_y\partial_y\gamma_Y=0$ even at the
moving endpoint. Differentiating the speed on each
piece as in \cite[(10.20), p.~300]{LeeRiemannian2018}
therefore gives
\begin{equation}\label{eq:distance-speed-variation}
    \left.\partial_y^2|\partial_s\gamma_Y|_k\right|_{y=0}
    =|D_sV|_k^2-\langle D_sV,\dot\gamma\rangle_k^2
    -\langle R^k(V,\dot\gamma)\dot\gamma,V\rangle_k,
\end{equation}
where $R^k$ is the curvature tensor of $k$.
For $V=(s/\ell)\dot\gamma$ the right side vanishes.
Tracing over the other fields $V=fE_i$ in normal
coordinates at $x_0$ gives, with
$\rho(s)=\Ric_{\R}(k)(\dot\gamma(s),\dot\gamma(s))$,
\[
    \Delta_k\widetilde r
    =\int_0^\ell\bigl((m-1)(f')^2-f^2\rho\bigr)\,ds.
\]
By \eqref{eq:real-metric-evolution},
$\partial_t k_t=-\Ric_{\R}(k_t)$. Differentiating
$L_{k_t}(\gamma)$ gives
$2\partial_t\widetilde r=-\int_0^\ell\rho(s)\,ds$.
Using $2\Delta_{g(t_0)}=\Delta_k$ from
\eqref{eq:real-complex-factors} and
\eqref{eq:distance-ricci}, we obtain at $(t_0,x_0)$
\[
    2P\widetilde r
    =-\frac{m-1}{r_0}
     -\int_0^{r_0}(1-s^2/r_0^2)\rho(s)\,ds
    \geq-\frac{5(m-1)}{3r_0}.
\]
This proves \eqref{eq:distance-support} with
$C_{\varepsilon,S}=5(m-1)/(6r_0)$, in agreement with
\cite[Lemma~8.3(a)]{Perelman2002Entropy} after time rescaling.

For $s\in[\varepsilon,S]$ and $R>0$, completeness implies
that $K_s=\overline B_{g(s)}(o,2R)$ is compact. Indeed,
by \cite[Theorem~6.19 and Corollary~6.21]{LeeRiemannian2018}
it is the image of the closed radius-$2R$ ball in $T_oM$
under $\exp_o^{k_s}$. For $t$ close to $s$ we have
$k_t\geq\tfrac12 k_s$ on $K_s$. Every curve from $o$
leaving $K_s$ then has $k_t$-length at least $\sqrt2 R$
before its first exit. Hence $\overline B_{g(t)}(o,R)\subset K_s$.
A finite subcover of $[\varepsilon,S]$ by these time
neighborhoods places all the radius-$R$ balls in a finite
union of the compact sets $K_s$, proving \eqref{eq:distance-balls}.

For $(t,x)\to(t_0,x_0)$ we choose $R>r(t_0,x_0)+1$.
Since $r(t_0,x)\to r(t_0,x_0)$, a minimizing $k_{t_0}$-geodesic
from $o$ to $x$ lies in $\overline B_{g(t_0)}(o,R)$ for $x$
near $x_0$. Uniform convergence of the metrics there gives
$r(t,x)\leq(1+o(1))r(t_0,x)<R$. A minimizing $k_t$-geodesic
to $x$ thus lies in $\overline B_{g(t)}(o,R)$.
By \eqref{eq:distance-balls} all these geodesics lie in a
common compact set, where $k_{t_0}\leq(1+o(1))k_t$ uniformly.
Comparing lengths along the latter geodesic gives
$r(t_0,x)\leq(1+o(1))r(t,x)$, proving joint continuity.
\end{proof}

We next state the maximum principles in the
form needed for the gradient and trace estimates.

\begin{lemma}\label{lem:max}
Let $g(t)$ be a smooth family of K\"ahler
metrics on $[\varepsilon,S]\Subset(0,\infty)$.
For a time-dependent $(1,0)$-covector field $Z$ we define
\[
    Du=Pu-2\Re\langle\partial u,Z\rangle_g,
    \qquad P=\partial_t-\Delta_{g(t)}.
\]
In \textup{(i)} and \textup{(ii)}, let $Q\geq0$
be continuous and smooth where positive.
On the respective domains specified below,
we assume that
\begin{equation}\label{eq:quadratic-differential-inequality}
    DQ\leq\frac atQ-dQ^2,
    \qquad |Z|_g\leq e\sqrt Q
\end{equation}
where $Q>0$, with $a,e\geq0$ and $d>0$.

\begin{enumerate}[label=\textup{(\roman*)}]
\item Let $0\leq\xi\leq1$ be smooth, with
spatial support contained in a fixed compact
subset of $M$ throughout the time interval.
Suppose that $Q$ and $Z$ are defined on a
neighborhood of the space-time support of $\xi$,
where \eqref{eq:quadratic-differential-inequality}
holds, and that
\[
    P\xi+2\frac{\Gamma_g(\xi)}{\xi}\leq C_0,
    \qquad
    \frac{\Gamma_g(\xi)}{\xi}\leq C_1
\]
where $\xi>0$, with $C_0,C_1\geq0$.
Writing $L=S-\varepsilon$, we have
\begin{equation}\label{eq:localized-maximum}
    (t-\varepsilon)\xi Q
    \leq\frac{2(1+a+LC_0)}{d}
       +\frac{4e^2LC_1}{d^2}.
\end{equation}

\item Suppose that $g(t)$ satisfies the
hypotheses of Lemma~\ref{lem:dist}.
If \eqref{eq:quadratic-differential-inequality}
holds on $[\varepsilon,S]\times M$, then
\begin{equation}\label{eq:maximum-global}
    (t-\varepsilon)Q\leq\frac{1+a}{d}.
\end{equation}

More generally, let $K$ be the closure
of a relatively compact open subset of $M$
with smooth boundary. Suppose that $Q$
is continuous on
$[\varepsilon,S]\times(M\setminus\operatorname{int}K)$
and that \eqref{eq:quadratic-differential-inequality}
holds on $(\varepsilon,S]\times(M\setminus K)$
where $Q>0$. Then
\begin{equation}\label{eq:maximum-complement}
\begin{aligned}
    &(t-\varepsilon)Q(t,x) \leq\max\left\{
        \frac{1+a}{d},
        \sup_{\substack{\varepsilon\leq s\leq t\\
                        y\in\partial K}}
        (s-\varepsilon)Q(s,y)
    \right\},
\end{aligned}
\end{equation}
for $\varepsilon<t\leq S$ and $x\in M\setminus K$.

\item Suppose that $g(t)$ satisfies the
hypotheses of Lemma~\ref{lem:dist}.
Let $u$ be an upper semicontinuous viscosity subsolution
of \eqref{eq:heat-equation} on $(\varepsilon,S]\times M$,
with upper tests at $S$ taken relative to the past as in
Section~\ref{sec:minimal-heat}. For a fixed $o\in M$ let
$r(t,x)=d_{g(t)}(o,x)$. Suppose that for some $C\geq0$,
\begin{equation}\label{eq:heat-linear-growth}
    u_+(t,x)\leq C(1+r(t,x))
    \qquad ((t,x)\in(\varepsilon,S]\times M).
\end{equation}
If
\begin{equation}\label{eq:heat-upper-initial}
    \limsup_{\substack{t\downarrow\varepsilon\\y\to x}}
    u(t,y)\leq0\qquad (x\in M),
\end{equation}
then $u\leq0$ on $(\varepsilon,S]\times M$.
\end{enumerate}
\end{lemma}

\begin{proof}
For \textup{(i)} we set $\varsigma=t-\varepsilon$ and
$A=\varsigma\xi Q$, extending $\xi Q$ by zero outside the
support of $\xi$. At a positive maximum we have
$DA\geq0$ and $\partial Q=-Q\,\partial\xi/\xi$.
The time derivative is taken from the left if $t=S$.
Expanding $DA$ by \eqref{eq:parabolic-product-chain},
dividing by $Q$ and using \eqref{eq:quadratic-differential-inequality}
gives
\begin{equation}\label{eq:local-maximum-calculation}
    d\,A\leq \xi(1+a\varsigma/t)
       +\varsigma\left(P\xi+2\frac{\Gamma_g(\xi)}{\xi}\right)
       +2e\varsigma|\partial\xi|_g\sqrt Q .
\end{equation}
The right side is at most $1+a+LC_0+2e\sqrt{LC_1A}$.
Since $2e\sqrt{LC_1A}\leq d\,A/2+2e^2LC_1/d$, we obtain
\eqref{eq:localized-maximum}.

For \textup{(ii)} we choose a smooth nonincreasing function
$\chi:[0,\infty)\to[0,1]$ equal to one on $[0,1]$ and
zero on $[2,\infty)$, with $(\chi')^2\leq C\chi$.
Such a function is obtained by squaring a smooth cutoff
with the same monotonicity and boundary values. We set
\begin{equation}\label{eq:distance-cutoff}
    \chi_R(t,x)=\chi\bigl(r(t,x)/R\bigr),\qquad
    r(t,x)=d_{g(t)}(o,x),\quad R>\max\{1,r_0\},
\end{equation}
where $o$ and $r_0$ are as in Lemma~\ref{lem:dist}.
By \eqref{eq:distance-balls}, for each $R$ the spatial
supports of $\chi_R$ lie in a common compact set.

At a point with $\chi_R>0$ and $r\geq r_0$ we take
$\widetilde\chi_R=\chi(\widetilde r/R)$ using
\eqref{eq:distance-support}. Where $r<r_0$ we take
$\widetilde\chi_R=1$ locally. In either case
$\widetilde\chi_R\leq\chi_R$ near the point, with equality
at the point. In the first case
$\Gamma_g(\widetilde r)=1/2$ by \eqref{eq:distance-support}
and \eqref{eq:real-complex-factors}.
Thus \eqref{eq:parabolic-product-chain} gives
\[
    P\widetilde\chi_R
    =\frac{\chi'(r/R)}{R}P\widetilde r
      -\frac{\chi''(r/R)}{2R^2},
    \qquad
    \Gamma_g(\widetilde\chi_R)=\frac{\chi'(r/R)^2}{2R^2}.
\]
Since $\chi'\leq0$ and $(\chi')^2\leq C\chi$, in both cases
we obtain
\begin{equation}\label{eq:distance-cutoff-estimates}
    P\widetilde\chi_R+
        2\frac{\Gamma_g(\widetilde\chi_R)}{\widetilde\chi_R}
        \leq\frac{C_{\varepsilon,S}'}R+\frac C{R^2},
    \qquad
    \frac{\Gamma_g(\widetilde\chi_R)}{\widetilde\chi_R}
        \leq\frac C{R^2}.
\end{equation}

For $\varepsilon<t\leq S$, let $M_R$ be the maximum of
$(s-\varepsilon)\chi_R(s,x)Q(s,x)$ on
$[\varepsilon,t]\times M$. At a positive maximum,
replacing $\chi_R$ by $\widetilde\chi_R$ preserves the
maximum locally and its value. Thus
\eqref{eq:local-maximum-calculation} and
\eqref{eq:distance-cutoff-estimates} give, for a constant
$C_*$ independent of $R$,
\[
    d\,M_R\leq 1+a+\frac{C_*}{R}(1+\sqrt{M_R}).
\]
Since $\sqrt{M_R}\leq1+M_R$, for $R>C_*/d$ we have
\begin{equation}\label{eq:cutoff-maximum-bound}
    M_R\leq\frac{1+a+2C_*/R}{d-C_*/R}.
\end{equation}
For each fixed $x$, $\chi_R(t,x)=1$ for all sufficiently
large $R$. Letting $R\to\infty$ proves \eqref{eq:maximum-global}.

For the exterior estimate \eqref{eq:maximum-complement},
let $M_R^K$ denote the maximum of $(s-\varepsilon)\chi_R Q$
on $[\varepsilon,t]\times(M\setminus\operatorname{int}K)$.
The product vanishes at $s=\varepsilon$. If a positive
maximum occurs in $M\setminus K$, then
\eqref{eq:local-maximum-calculation} and
\eqref{eq:distance-cutoff-estimates} give
\eqref{eq:cutoff-maximum-bound} with $M_R^K$ in
place of $M_R$. If it occurs on $\partial K$, then
$\chi_R\leq1$ gives
\[
    M_R^K\leq\sup_{\substack{\varepsilon\leq s\leq t\\y\in\partial K}}
    (s-\varepsilon)Q(s,y).
\]
Taking the larger of the two bounds and letting $R\to\infty$
gives \eqref{eq:maximum-complement}.

For \textup{(iii)} we use the $C^2$ function
$\psi(s)=1+(s-r_0)_+^3$. We set
\[
    \lambda=3C_{\varepsilon,S}+4,\qquad
    \Phi(t,x)=e^{\lambda(t-\varepsilon)}\psi(r(t,x)).
\]
At a point with $r\geq r_0$, replacing $r$ by the upper
support $\widetilde r$ in \eqref{eq:distance-support}
gives an upper support $\widetilde\Phi$ for $\Phi$, since
$\psi$ is nondecreasing. At that point,
\eqref{eq:parabolic-product-chain} gives
\[
    e^{-\lambda(t-\varepsilon)}P\widetilde\Phi
    =\lambda\psi(r)+\psi'(r)P\widetilde r-\tfrac12\psi''(r)
    \geq\psi(r)>0,
\]
because $0\leq\psi'\leq3\psi$ and $0\leq\psi''\leq6\psi$.
Where $r<r_0$ we have $\Phi=e^{\lambda(t-\varepsilon)}$
locally, so we may take $\widetilde\Phi=\Phi$ there.

By \eqref{eq:heat-upper-initial}, extending $u_+$ by
zero at $t=\varepsilon$ preserves upper semicontinuity.
For each $\eta>0$, \eqref{eq:heat-linear-growth} gives
$u_+-\eta\Phi<0$ for all sufficiently large $r$, uniformly
in $t$. By \eqref{eq:distance-balls}, any positive supremum
$m_\eta$ of $u_+-\eta\Phi$ is attained at a point with
$t>\varepsilon$ and $u>0$. There
$q=m_\eta+\eta\widetilde\Phi$ touches $u$ from above,
relative to the past if $t=S$. The viscosity inequality
for \eqref{eq:heat-equation} gives $Pq\leq0$, whereas
$Pq=\eta P\widetilde\Phi>0$. Hence $u_+\leq\eta\Phi$.
Letting $\eta\downarrow0$ proves \textup{(iii)}.
\end{proof}

In particular, if a smooth solution of \eqref{eq:main-flow}
is complete at each time of $[a,b]$, then
\begin{equation}\label{eq:complete-heat}
    P^{\min}_{a,t}1=1\qquad (a<t\leq b).
\end{equation}
Indeed, by \eqref{eq:heat-uniform-bound} and
\eqref{eq:minimal-heat-evolution}, $u=1-P^{\min}_{a,t}1$
takes values in $[0,1]$ and satisfies $Pu=0$ as in
\eqref{eq:heat-equation}. By \eqref{eq:heat-continuous-trace}
with $f=1$, we have $u(t,\cdot)\to0$ locally uniformly
as $t\downarrow a$. Applying
Lemma~\ref{lem:max}\textup{(iii)} in the time variable
$s=1+t-a$ gives $u\leq0$, proving \eqref{eq:complete-heat}.
This time translation allows $a=0$ when the flow is smooth
and complete up to the initial time.

For a smooth K\"ahler solution $g(t)$ of \eqref{eq:main-flow}
and a fixed smooth positive volume form $\nu$,
\eqref{eq:laplacian-conventions} gives
\begin{equation}\label{eq:log-density-time}
    \partial_t\log\frac{g(t)^n}{\nu}
    =\tr_{g(t)}(\partial_tg(t))=-R_{g(t)}.
\end{equation}
Differentiating \eqref{eq:ricci-density} in time gives
$\partial_t\Ric(g)=\ddbar R_g$. Differentiating
$R_g=\tr_g\Ric(g)$ and tracing \eqref{eq:ricci-density}
therefore give, respectively,
\begin{align}
    PR_g&=|\Ric(g)|_g^2\geq R_g^2/n,
        \label{eq:scalar-curvature-evolution}\\
    P\log\frac{g^n}{\nu}&=\tr_g\theta_\nu.
        \label{eq:log-density-evolution}
\end{align}
Here $|\Ric(g)|_g^2$ comes from differentiating the inverse
metric, and the inequality follows from Cauchy--Schwarz
applied to the eigenvalues of $\Ric(g)$ relative to $g$.

\begin{proposition}\label{prop:complete-volume}
Let $g(t)$ be an instantaneously complete solution of
\eqref{eq:main-flow} on $(0,S)$. Then
\begin{equation}\label{eq:scalar-lower}
    R_{g(t)}\geq-\frac nt.
\end{equation}
If $\nu$ satisfies \eqref{eq:intro-density-condition},
then
\begin{equation}\label{eq:volume}
\begin{gathered}
    g(t)^n\geq t^n\nu,\\
    F=\log\frac{g^n}{t^n\nu},\qquad
    PF=\tr_g\theta_\nu-\frac nt,\qquad F_t\leq0.
\end{gathered}
\end{equation}
\end{proposition}

\begin{proof}
On $[\varepsilon,S']\Subset(0,S)$, the function
$Q=(-R_g)_+$ satisfies $PQ\leq-Q^2/n$ wherever $Q>0$
by \eqref{eq:scalar-curvature-evolution}. Thus
\eqref{eq:maximum-global} with $Z=0$, $a=e=0$ and $d=1/n$
gives $(t-\varepsilon)(-R_g)_+\leq n$.
Letting $\varepsilon\downarrow0$ proves \eqref{eq:scalar-lower}.

Under \eqref{eq:intro-density-condition} we set
$z=(\nu/g^n)^{1/n}$. Since $\theta_\nu>0$ and
$\theta_\nu^n\geq\nu$, \eqref{eq:log-density-evolution}
and \eqref{eq:trace-determinant} give
\[
    P\log z=-\frac1n\tr_g\theta_\nu
    \leq-\left(\frac{\theta_\nu^n}{g^n}\right)^{1/n}
    \leq-z.
\]
By \eqref{eq:parabolic-product-chain},
\[
    Pz=z\bigl(P\log z-\Gamma_g(\log z)\bigr)\leq-z^2.
\]
Applying \eqref{eq:maximum-global} to $Q=z$ with $Z=0$,
$a=e=0$ and $d=1$ gives $(t-\varepsilon)z\leq1$.
Letting $\varepsilon\downarrow0$ yields $g(t)^n\geq t^n\nu$.
Finally, \eqref{eq:log-density-evolution} gives
$PF=\tr_g\theta_\nu-n/t$, and \eqref{eq:scalar-lower}
gives $F_t=-R_g-n/t\leq0$.
\end{proof}

In particular, if $\eta$ is a complete
K\"ahler--Einstein metric with $\Ric(\eta)=-\eta$
and $\widetilde\eta$ is any K\"ahler--Einstein
metric with $\Ric(\widetilde\eta)=-\widetilde\eta$,
then \eqref{eq:volume}, applied to $g(t)=t\eta$
with $\nu=\widetilde\eta^n$, gives
\[
    \widetilde\eta^n\leq\eta^n.
\]
Equality holds if $\widetilde\eta$ is complete,
in which case $\widetilde\eta=\eta$ by
\eqref{eq:ricci-density}.

For $m\geq1$ and $s\in\R$, we set
\begin{equation}\label{eq:royden-coefficient}
    \Lambda_m(s)=
    \begin{cases}
        s, & s\geq0,\\
        \dfrac{m+1}{2m}s, & s<0.
    \end{cases}
\end{equation}

For the next two propositions, let $g(t)$, $0<t<S$, solve
\eqref{eq:main-flow} on $M$, and let $\Omega\subseteq M$
be open. Let $f:\Omega\to(N,b)$ be a holomorphic map into
a K\"ahler manifold with $H_b\leq B$ for some $B:N\to\R$.
We assume that $\operatorname{rank}_{\C}df\leq r_0$ for
a positive integer $r_0$, write $H=\tr_g f^*b$, and use
$\Lambda_{r_0}$ as in \eqref{eq:royden-coefficient}.

\begin{proposition}\label{prop:parabolic-schwarz}
On $(0,S)\times\Omega$ we have
\begin{equation}\label{eq:parabolic-schwarz}
\begin{aligned}
    PH&\leq\Lambda_{r_0}(B\circ f)H^2,\\
    P\log H&\leq\Lambda_{r_0}(B\circ f)H
    \qquad(H>0).
\end{aligned}
\end{equation}
\end{proposition}

\begin{proof}
At a fixed $(t,x)$ we choose normal holomorphic coordinates
for $g(t)$ at $x$ and for $b$ at $f(x)$. By unitary changes
of coordinates we may assume that
$df(\partial_{z^i})=\sqrt{\lambda_i}\,\partial_{w^i}$
for $1\leq i\leq r=\operatorname{rank}_{\C}df_x$, where
$\lambda_1,\ldots,\lambda_r$ are the positive eigenvalues
of $f^*b$ relative to $g(t)$, and $df(\partial_{z^i})=0$
for $i>r$.
Then $H=\sum_{i=1}^r\lambda_i$. We write
\[
    \mathcal R=\sum_{i,j=1}^r
        R^b_{i\bar i j\bar j}\lambda_i\lambda_j,
    \qquad T=\nabla^{1,0}df,
\]
where $\nabla$ is induced by $g(t)$ and $b$.
Writing $f_i^\alpha=\partial_i f^\alpha$, we differentiate
$H=g^{i\bar j}b_{\alpha\bar\beta}(f)
f_i^\alpha\overline{f_j^\beta}$ to obtain
\[
    \Delta_g H=|T|_{g,b}^2+
        \langle\Ric(g),f^*b\rangle_g-\mathcal R.
\]
Indeed, the mixed derivatives of $g^{-1}$ and $b(f)$ give
the source Ricci term and $-\mathcal R$, respectively,
while the derivatives of $f_i^\alpha$ and
$\overline{f_j^\beta}$ give $|T|_{g,b}^2$.
The corresponding computations for fixed metrics appear in
\cite[proof of Proposition~4, p.~551]{Royden1980} and
\cite[(3.16) and Theorem~4.1, (4.12)]{Lu1968}.

By \eqref{eq:main-flow},
$\partial_tH=\langle\Ric(g),f^*b\rangle_g$.
Moreover, $\partial_kH=\sum_{i,\alpha}
T^\alpha_{ki}\overline{f_i^\alpha}$ in these coordinates.
Subtracting the formula for $\Delta_g H$ from that for
$\partial_t H$ and applying Cauchy--Schwarz to $\partial H$
gives
\[
    PH=\mathcal R-|T|_{g,b}^2,\qquad
    \Gamma_g(H)\leq H|T|_{g,b}^2.
\]
For $r>0$, Royden's lemma
\cite[Lemma, p.~552]{Royden1980}, applied to the orthogonal
vectors $\sqrt{\lambda_i}\,\partial_{w^i}$, gives
\[
    \mathcal R\leq\frac{B(f(x))}{2}
         \left(H^2+\sum_{i=1}^r\lambda_i^2\right)
    \leq\Lambda_{r_0}(B(f(x)))H^2.
\]
For the second inequality we use $\sum_i\lambda_i^2\leq H^2$
if $B(f(x))\geq0$ and $\sum_i\lambda_i^2\geq H^2/r\geq H^2/r_0$
if $B(f(x))<0$. At rank zero $\mathcal R=H=0$ and
$PH=-|T|_{g,b}^2\leq0$. Where $H>0$,
\eqref{eq:parabolic-product-chain} gives
\[
    P\log H=\frac{PH}{H}+\frac{\Gamma_g(H)}{H^2}
    \leq\frac{\mathcal R}{H}
    \leq\Lambda_{r_0}(B\circ f)H.
\]
\end{proof}

Combining \eqref{eq:parabolic-schwarz} with
\eqref{eq:log-density-evolution} gives the
following weighted estimate.

\begin{proposition}\label{prop:weighted-schwarz}
Let $\nu$ be a smooth positive volume form on $\Omega$
and $\phi\in C^\infty(\Omega,\R)$. Suppose that
\begin{equation}\label{eq:weighted-schwarz-condition}
    \ddbar\phi+A\theta_\nu
    \geq
    \bigl(\Lambda_{r_0}(B\circ f)+ce^\phi\bigr)f^*b
    \quad\text{on }\Omega,
\end{equation}
where $A\geq0$ and $c>0$.
We set
\[
    F=\log\frac{g(t)^n}{t^n\nu},
    \qquad W=e^{\phi-AF}H.
\]
Then
\begin{equation}\label{eq:weighted-schwarz-exact}
    PW\leq\frac{An}{t}W-ce^{AF}W^2
    \quad\text{on }(0,S)\times\Omega.
\end{equation}

If $F\geq-C_0$ for some $C_0\geq0$, then,
with $c_*=ce^{-AC_0}$,
\begin{equation}\label{eq:weighted-schwarz-evolution}
    PW\leq\frac{An}{t}W-c_*W^2.
\end{equation}

If $\Omega=M$, $g(t)$ is instantaneously
complete and $F\geq-C_0$ on $(0,S)\times M$,
then
\begin{equation}\label{eq:trace}
    W\leq\frac{1+An}{c_*t},
\end{equation}
and
\begin{equation}\label{eq:weighted-schwarz-tensor}
    g(t)\geq\frac{c_*t}{1+An}
             e^{\phi-AF}f^*b.
\end{equation}

Let $0<a<t<S$, and let $K$ be the closure of a relatively
compact open subset of $M$ with smooth boundary. Suppose
that $\Omega=M\setminus K$, that $W$ extends continuously
to $[a,t]\times\partial K$, and that $g(s)$ is complete
on $M$ for each $s\in[a,t]$. If $F\geq-C_0$ on
$[a,t]\times\Omega$ for some $C_0\geq0$, then
\begin{equation}\label{eq:exterior-map-trace}
\begin{aligned}
    &(t-a)W(t,x) \leq\max\left\{
        \frac{1+An}{c_*},
        \sup_{\substack{a\leq s\leq t\\
                        y\in\partial K}}
        (s-a)W(s,y)
    \right\},
    \qquad x\in\Omega.
\end{aligned}
\end{equation}

When $A=0$, \eqref{eq:weighted-schwarz-condition} reduces to
\[
    \ddbar\phi\geq
    \bigl(\Lambda_{r_0}(B\circ f)+ce^\phi\bigr)f^*b.
\]
In this case the conclusions hold with $W=e^\phi\tr_g f^*b$
and $c_*=c$, without choosing $\nu$ or imposing a lower
bound on $F$.
\end{proposition}

\begin{proof}
On $\{H>0\}$,
\eqref{eq:parabolic-schwarz},
\eqref{eq:log-density-evolution} and
\eqref{eq:weighted-schwarz-condition} give
\[
\begin{aligned}
    P\log W
    &=P\log H-\tr_g\ddbar\phi-APF\\
    &\leq\Lambda_{r_0}(B\circ f)H
       -\tr_g(\ddbar\phi+A\theta_\nu)
       +\frac{An}{t}\\
    &\leq\frac{An}{t}-ce^\phi H.
\end{aligned}
\]
By \eqref{eq:parabolic-product-chain} and
$e^\phi H=e^{AF}W$, we have
\[
    PW=W\bigl(P\log W-\Gamma_g(\log W)\bigr)
    \leq\frac{An}{t}W-ce^{AF}W^2.
\]
At a zero of $W$, smoothness and nonnegativity give
$\partial_tW=0$ and $\Delta_g W\geq0$. Thus
\eqref{eq:weighted-schwarz-exact} holds everywhere.
If $F\geq-C_0$, then $ce^{AF}\geq ce^{-AC_0}=c_*$,
which gives \eqref{eq:weighted-schwarz-evolution}.
For $A=0$ the same calculation with $W=e^\phi H$
gives $PW\leq-cW^2$ without any condition on $F$.

Inequality \eqref{eq:weighted-schwarz-evolution} is
\eqref{eq:quadratic-differential-inequality} with $Q=W$,
$Z=0$, $e=0$, $d=c_*$ and $An$ in place of the coefficient
$a$. Under the hypotheses of \eqref{eq:trace},
\eqref{eq:maximum-global} on $[\varepsilon,t]$ gives
\[
    (t-\varepsilon)W
    \leq\frac{1+An}{c_*}.
\]
Letting $\varepsilon\downarrow0$ proves
\eqref{eq:trace}.
Since $f^*b\leq Hg$,
\eqref{eq:weighted-schwarz-tensor} follows.

Under the hypotheses of \eqref{eq:exterior-map-trace},
the same substitution in \eqref{eq:maximum-complement}
on $[a,t]$ gives \eqref{eq:exterior-map-trace}.
\end{proof}

\section{Initial Currents, Comparison and Uniqueness}
\label{sec:initial}

We first show that a local lower bound for the scalar
curvature, integrable near $t=0$ with respect to $t\,dt$,
suffices for the existence of the initial current and
the vanishing of its Lelong numbers. We then study
comparison and uniqueness for instantaneously complete
solutions of \eqref{eq:main-flow}.

\subsection{Existence of the initial current}

Let $g(t)$, $0<t<S$, be a smooth K\"ahler solution of
\eqref{eq:main-flow} on $M$. To obtain a weak initial
limit we will integrate the logarithm of the volume
density in time. Since its time derivative is $-R_{g(t)}$,
a local lower bound for the scalar curvature suffices
if its growth at zero satisfies the following condition. For each relatively compact open set $D\Subset M$
there exist $t_0\in(0,S)$ and a continuous function
$k_D:(0,t_0]\to[0,\infty)$ such that
\begin{equation}\label{eq:weighted-scalar-condition}
    R_{g(t)}\geq-k_D(t)\quad\text{on }D,\quad 0<t\leq t_0,
    \qquad \int_0^{t_0}t k_D(t)\,dt<\infty.
\end{equation}
If $g(t)$ is instantaneously complete, we may take
$k_D(t)=n/t$ by \eqref{eq:scalar-lower}.

\begin{theorem}\label{p1:t:trace}
Suppose that \eqref{eq:weighted-scalar-condition} holds.
Then there is a unique positive closed $(1,1)$-current $T$
on $M$ satisfying \eqref{eq:intro-trace}. Moreover, for
every compact set $E\subset M$, every smooth positive
Hermitian form $h$ on $M$ and every $S'\in(0,S)$,
\begin{equation}\label{eq:trace-uniform-mass}
    \sup_{0<t\leq S'}\|g(t)\|_h(E)<\infty.
\end{equation}
\end{theorem}

\begin{proof}
Let $D\Subset M$ be a coordinate neighborhood of $x\in M$,
and let $t_0,k_D$ be as in \eqref{eq:weighted-scalar-condition}.
We write $B_s=B_{\rm E}(x,s)$. By
\cite[Chapter~III, Proposition~1.19]{DemaillyCADG} and
\eqref{eq:ddbar-regularity}, there is a smooth potential
$u_{t_0}$ of $g(t_0)$ on some ball $B_{5r}\Subset D$.
For $0<t\leq t_0$ we set
\[
    u(t)=u_{t_0}+\int_{t_0}^t\log\frac{g(s)^n}{dV_{\rm E}}\,ds.
\]
Since $\theta_{dV_{\rm E}}=0$, \eqref{eq:main-flow},
\eqref{eq:ricci-density} and \eqref{eq:log-density-time} give
\[
    \ddbar u(t)=g(t),\qquad u_{tt}=-R_{g(t)}\leq k_D(t).
\]
The function
\[
    \kappa(t)=\int_t^{t_0}(s-t)k_D(s)\,ds
\]
satisfies $\kappa''=k_D$ and, by dominated convergence,
$\kappa(t)\to \kappa(0)=\int_0^{t_0}s k_D(s)\,ds<\infty$.
Thus $u-\kappa$ is concave in time. Since $\kappa'(t_0)=0$,
choosing $C_0\geq0$ with $u_t(t_0)\geq-C_0$ on
$\overline B_{4r}$ gives
\[
    w(t)=u(t)-\kappa(t)+C_0t,\qquad w_t\geq0
    \quad\text{on }(0,t_0]\times B_{4r}.
\]
Since $u(t)\leq w(t_0)+\kappa(0)$, subtracting a constant
from $u_{t_0}$ allows us to assume that $u\leq-1$ on
$(0,t_0]\times B_{4r}$.

We write $\beta=\ddbar|z|^2$, so that
$\beta^n=dV_{\rm E}$ by \eqref{eq:euclidean-volume-convention},
and set
\[
    A(t)=-\fint_{B_r}u(t)\,dV_{\rm E}\geq1.
\]
There exists $x_t\in B_r$ with $-u(t,x_t)\leq A(t)$.
Since $B_{2r}\subset B_{\rm E}(x_t,3r)\Subset B_{4r}$,
\eqref{eq:psh-ball-mean} applied to $u(t)$ gives
\begin{equation}\label{eq:trace-local-L1}
    \int_{B_{2r}}|u(t)|\,dV_{\rm E}
    \leq-\int_{B_{\rm E}(x_t,3r)}u(t)\,dV_{\rm E}
    \leq A(t)\int_{B_{3r}}dV_{\rm E}.
\end{equation}
Let $\chi\in C_c^\infty(B_{2r})$ satisfy $0\leq\chi\leq1$
and $\chi=1$ on $B_r$. Integration by parts and
\eqref{eq:trace-local-L1} give
\begin{equation}\label{eq:trace-local-mass}
\begin{aligned}
    \int_{B_r}\tr_\beta g(t)\,dV_{\rm E}
    &\leq n\int_{B_{2r}}\chi\,\ddbar u(t)\wedge\beta^{n-1}\\
    &=n\int_{B_{2r}}u(t)\ddbar\chi\wedge\beta^{n-1}
    \leq C A(t),
\end{aligned}
\end{equation}
where $C$ is independent of $t$, since $\tr_\beta\ddbar\chi$
is bounded. By \eqref{eq:trace-determinant}, Jensen's
inequality and \eqref{eq:trace-local-mass},
\[
\begin{aligned}
    -A'(t)
    &=\fint_{B_r}\log\frac{g(t)^n}{\beta^n}\,dV_{\rm E}\\
    &\leq n\log\left(\frac1n
       \fint_{B_r}\tr_\beta g(t)\,dV_{\rm E}\right)
    \leq C_1+n\log A(t).
\end{aligned}
\]
Since $A\geq1$, we have $A'\geq-C_2A$ for some $C_2>0$.
Thus $e^{C_2t}A(t)$ is nondecreasing and
\[
    A(t)\leq e^{C_2(t_0-t)}A(t_0),\qquad 0<t\leq t_0.
\]

By \eqref{eq:trace-local-L1}, $u(t)$ and hence $w(t)$
are uniformly bounded in $L^1(B_{2r},dV_{\rm E})$.
As $t\downarrow0$, the functions $w(t_0)-w(t)$ increase
and have bounded integrals. For any sequence $t_j\downarrow0$,
monotone convergence therefore gives
$w(t_j)\to w_0=\inf_{0<t\leq t_0}w(t)$ in
$L^1(B_{2r},dV_{\rm E})$.
Since the psh functions $w(t_j)$ decrease to $w_0$,
\cite[Chapter~I, Theorem~5.4]{DemaillyCADG} gives
$w_0\in\PSH(B_{2r})$. For $0<t\leq t_j$,
\[
    0\leq w(t)-w_0\leq w(t_j)-w_0
    \quad\text{almost everywhere on }B_{2r}.
\]
Thus $u(t)\to\psi=w_0+\kappa(0)$ pointwise and in
$L^1(B_{2r},dV_{\rm E})$ as $t\downarrow0$. It follows
that $g(t)=\ddbar u(t)\rightharpoonup\ddbar\psi$ on $B_{2r}$.

If $T_1,T_2$ are the limits on two such balls and $\eta$
is a smooth $(n-1,n-1)$-form compactly supported in
their intersection, then
\[
    \langle T_1,\eta\rangle
    =\lim_{t\downarrow0}\langle g(t),\eta\rangle
    =\langle T_2,\eta\rangle.
\]
The local limits thus define a current $T$ on $M$.
A partition of unity on the support of any test form gives
\eqref{eq:intro-trace}, which determines $T$ uniquely.
Positivity and closedness pass to the limit.

Finitely many of the balls $B_r$ cover $E$. On each,
\eqref{eq:trace-local-mass} and \eqref{eq:current-mass-comparison}
bound the $h$-mass uniformly for $0<t\leq t_0$.
Taking the minimum of the corresponding times $t_0$ and
using smoothness for the remaining times up to $S'$ gives
\eqref{eq:trace-uniform-mass}.
\end{proof}

Let $g(t)$ and $T$ be as in Theorem~\ref{p1:t:trace}.
On an open set $\Omega\subseteq M$ we fix a smooth positive
volume form $\mu$ and write
\begin{equation}\label{eq:trace-log-integral}
    J_\mu(t)=\log\frac{g(t)^n}{\mu},\qquad
    p_\mu(t)=\int_0^t J_\mu(s)\,ds.
\end{equation}
Given a representation $T=\alpha+\ddbar\psi$ on $\Omega$,
the sum $\psi+p_\mu(t)$, initially defined as a distribution,
will yield a smooth solution of \eqref{eq:intro-scalar}
with $\nu=\mu$ for positive times.

\begin{lemma}\label{p1:l:v3localgauge}
For every $0<t<S$ and $1\leq p<\infty$, the limit
$p_\mu(t)=\lim_{a\downarrow0}\int_a^t J_\mu(s)\,ds$
exists in $L^p_{\rm loc}(\Omega)$. In the sense of currents,
\begin{equation}\label{eq:intrinsic-scalar-increment}
    g(t)=T+t\theta_\mu+\ddbar p_\mu(t)
    \qquad\text{on }\Omega,\quad 0<t<S.
\end{equation}
For a compact set $E\subset D\Subset\Omega$ with $D$ open,
let $t_0,k_D$ be as in \eqref{eq:weighted-scalar-condition}.
There is a constant $C_{E,p}$ independent of $t$ such that
\begin{equation}\label{eq:scalar-increment-rate}
    \|p_\mu(t)\|_{L^p(E,\mu)}
    \leq C_{E,p}t+\mu(E)^{1/p}
      \int_0^{t_0}\min\{t,s\}k_D(s)\,ds,
    \qquad 0<t\leq t_0.
\end{equation}
In particular, $p_\mu(t)\to0$ in $L^p_{\rm loc}(\Omega)$
as $t\downarrow0$. Under \eqref{eq:scalar-lower},
$\|p_\mu(t)\|_{L^p(E,\mu)}=O(t(1+|\log t|))$.

Suppose that $T=\alpha+\ddbar\psi$ on $\Omega$, where
$\alpha$ is a smooth closed real $(1,1)$-form and
$\psi\in\PSH(\Omega,\alpha)$. Then $\psi+p_\mu(t)$
has a representative $U\in C^\infty((0,S)\times\Omega)$
solving \eqref{eq:intro-scalar} with $\nu=\mu$ and satisfying
\[
    g(t)=\alpha+t\theta_\mu+\ddbar U(t).
\]
Moreover, $U(t)\to\psi$ in $L^p_{\rm loc}(\Omega)$
as $t\downarrow0$ and $U$ satisfies
\eqref{eq:intro-upper-trace} on $\Omega$.
\end{lemma}

\begin{proof}
Let $E,D,t_0,k_D$ be as in \eqref{eq:scalar-increment-rate},
with $E\ne\varnothing$. We write
$f^\pm=\max\{\pm f,0\}$. By \eqref{eq:log-density-time}
and \eqref{eq:weighted-scalar-condition},
$\partial_tJ_\mu=-R_{g(t)}\leq k_D(t)$ on $D$.
Integrating from $t$ to $t_0$ gives, on $E$,
\[
    J_\mu^-(t)\leq\sup_E J_\mu^-(t_0)+\int_t^{t_0}k_D(s)\,ds,
    \qquad 0<t\leq t_0.
\]
For a smooth positive Hermitian form $b$ on $M$,
\eqref{eq:trace-determinant} gives
\[
    J_\mu^+(t)\leq C_E+n\log^+\!\bigl(\tr_b g(t)\bigr)
    \quad\text{on }E,
\]
where $\log^+x=\max\{\log x,0\}$ and we may take
$C_E=\sup_E\log^+(b^n/\mu)$. Since $(\log^+x)^p\leq C_px$ for $x>0$ and
\[
    \int_E\tr_b g(t)\,d\mu
    \leq n\sup_E\frac{\mu}{b^n}\,\|g(t)\|_b(E),
\]
\eqref{eq:trace-uniform-mass} with $S'=t_0$ bounds
$J_\mu^+(t)$ uniformly in $L^p(E,\mu)$. Hence
\[
    \|J_\mu(t)\|_{L^p(E,\mu)}
    \leq C_{E,p}+\mu(E)^{1/p}\int_t^{t_0}k_D(s)\,ds.
\]
By Tonelli's theorem and \eqref{eq:weighted-scalar-condition},
\[
    \int_0^t\!\int_r^{t_0}k_D(s)\,ds\,dr
    =\int_0^{t_0}\min\{t,s\}k_D(s)\,ds
    \leq\int_0^{t_0}s k_D(s)\,ds<\infty.
\]
The map $s\mapsto J_\mu(s)$ is continuous from $(0,S)$
to $L^p(E,\mu)$, and its norm is integrable on $(0,t_0)$.
Thus the integral in \eqref{eq:trace-log-integral} converges in $L^p(E,\mu)$
for every $0<t<S$. Minkowski's inequality gives
\eqref{eq:scalar-increment-rate}, whose right-hand side
tends to zero by dominated convergence. Under
\eqref{eq:scalar-lower} we may take $k_D(s)=n/s$, giving
\[
    \int_0^{t_0}\min\{t,s\}\frac ns\,ds
    =nt\bigl(1+\log(t_0/t)\bigr),\qquad 0<t\leq t_0.
\]

By \eqref{eq:main-flow} and \eqref{eq:ricci-density},
for $0<a<t<S$ we have
\[
    g(t)-g(a)=(t-a)\theta_\mu+\ddbar\int_a^t J_\mu(s)\,ds.
\]
As $a\downarrow0$, \eqref{eq:intro-trace} and convergence
of the integral in $L^1_{\rm loc}(\Omega)$ give
\eqref{eq:intrinsic-scalar-increment} by continuity of
$\ddbar$ on distributions.

If $T=\alpha+\ddbar\psi$ on $\Omega$, then
\[
    \ddbar(\psi+p_\mu(t))=g(t)-\alpha-t\theta_\mu.
\]
For each $0<t<S$, \eqref{eq:ddbar-regularity} therefore gives
a unique smooth representative $U(t)$ of $\psi+p_\mu(t)$.
For $a,t\in(0,S)$, \eqref{eq:trace-log-integral} gives
\[
    U(t)=U(a)+\int_a^t J_\mu(s)\,ds
\]
as distributions, hence everywhere on $\Omega$ since both
sides are smooth in space. With $a$ fixed, this identity
gives joint smoothness and $\partial_tU=J_\mu$, proving
\eqref{eq:intro-scalar} for $\nu=\mu$ at positive times.

Since $\psi=U(a)-p_\mu(a)$ almost everywhere, we have
$\psi\in L^p_{\rm loc}(\Omega)$ for every $1\leq p<\infty$.
Thus \eqref{eq:scalar-increment-rate} gives $U(t)\to\psi$
in each of these spaces. For any sequence $t_j\to0$ with
$0<t_j<S$, we have
\[
    U(t_j)\in\PSH(\Omega,\alpha+t_j\theta_\mu),\qquad
    \alpha+t_j\theta_\mu\longrightarrow\alpha
    \quad\text{in }C^\infty_{\rm loc}(\Omega).
\]
Applying \eqref{eq:hartogs-upper} with these forms gives
\eqref{eq:intro-upper-trace}.
\end{proof}

For the maximal weak K\"ahler--Ricci flow on a compact
K\"ahler manifold, Di Nezza and Lu
\cite[Lemma~4.4 and Theorem~4.5, pp.~977--979]{DiNezzaLu2017}
proved that positive Lelong numbers persist for short
times. The following local estimate yields an obstruction
to smoothness at positive times.

We write $B_r=B_{\rm E}(0,r)$. Let $0<R<1$ and
$B_R\Subset V\subseteq\C^n$, with $V$ open. Let $w$ be
a viscosity subsolution of \eqref{eq:local-measure-equation}
with $\mu_m=1$ on $(0,S)\times V$. Suppose that for some $c>0$ and $C\in\R$,
\begin{equation}\label{eq:log-pole-initial}
    \limsup_{\substack{s\downarrow0\\y\to z}}w(s,y)
    \leq c\log|z|^2+C,\qquad z\in\overline B_R,
\end{equation}
where $\log 0=-\infty$. With $d(z)=R^2-|z|^2$ and
$B=n\log(1+4c)$, we claim that
\begin{equation}\label{eq:log-pole-bound}
    w(t,z)\leq(c-nt)\log|z|^2+C+Bt-2nt\log d(z)
\end{equation}
for $0<t<\min\{S,c/n\}$ and $z\in B_R$.

For $0<\varepsilon<1$ we set $\rho_\varepsilon=|z|^2+\varepsilon$
and
\begin{equation}\label{eq:log-pole-barrier}
    q_\varepsilon(t,z)
    =(c-nt)\log\rho_\varepsilon+C+Bt-2nt\log d(z).
\end{equation}
Direct differentiation gives
\[
    0<H(\log\rho_\varepsilon)\leq\rho_\varepsilon^{-1}I_n,
    \qquad
    0<H(-\log d)\leq R^2d^{-2}I_n.
\]
Indeed, in the radial direction the eigenvalues are
$\varepsilon/\rho_\varepsilon^2$ and $R^2/d^2$, respectively,
and on its orthogonal complement they are
$1/\rho_\varepsilon$ and $1/d$. At $z=0$ both Hessians
are scalar matrices. Since $d<1$ and $\rho_\varepsilon<2$,
for $0<t<c/n$ we have
\[
    0<H(q_\varepsilon)
    \leq\frac{(c-nt)d^2+2ntR^2\rho_\varepsilon}
              {\rho_\varepsilon d^2}I_n
    \leq\frac{4c}{\rho_\varepsilon d^2}I_n.
\]
Consequently,
\begin{equation}\label{eq:log-pole-strict}
    \log\det H(q_\varepsilon)
    <B-n\log\rho_\varepsilon-2n\log d
    =\partial_tq_\varepsilon.
\end{equation}

Let $0<t_0<\min\{S,c/n\}$. At each $z\in\overline B_R$,
\eqref{eq:log-pole-initial} and $-2nt\log d\geq0$ give
\[
    \limsup_{\substack{t\downarrow0,\ y\to z\\y\in B_R}}
       (w-q_\varepsilon)(t,y)
    \leq c\log|z|^2-c\log\rho_\varepsilon(z)\leq0.
\]
At each point of $(0,t_0]\times\partial B_R$,
$q_\varepsilon$ tends to $+\infty$ from within the ball
and $w$ is locally bounded above. Hence the extension
of $w-q_\varepsilon$ by zero to the initial and lateral
boundaries is upper semicontinuous on the compact set
$[0,t_0]\times\overline B_R$. If its maximum $m$ were
positive, $q_\varepsilon+m$ would touch $w$ from above
at a point of $(0,t_0]\times B_R$, relative to the past
if $t=t_0$. By \eqref{eq:flat-upper-test} and
Lemma~\ref{lem:past-upper-test},
$\partial_tq_\varepsilon\leq\log\det H(q_\varepsilon)$,
contrary to \eqref{eq:log-pole-strict}. Hence
$w\leq q_\varepsilon$. Letting $\varepsilon\downarrow0$
and varying $t_0$ proves \eqref{eq:log-pole-bound}.

\begin{proposition}\label{v4:prop:lelong}
Under the hypotheses of Theorem~\ref{p1:t:trace},
$\nu(T,x)=0$ for every $x\in M$.
\end{proposition}

\begin{proof}
Suppose that $\nu(T,x)>0$. In holomorphic coordinates
centered at $x$, we write $T=\ddbar\psi$ with $\psi$ psh
by \cite[Chapter~III, Proposition~1.19]{DemaillyCADG}.
By \eqref{eq:lelong-normalization}, we have
$\nu(\psi,x)>0$. Choosing $0<2c<\nu(\psi,x)$
and applying \cite[Chapter~III, (6.9e)]{DemaillyCADG},
we obtain, after shrinking the coordinate ball,
\[
    \psi(z)\leq c\log|z|^2\qquad(0<|z|\leq R)
\]
for some $0<R<1$ with $\overline B_R$ in the chart.
Averaging over $B_r$, $0<r<R$, and using
\eqref{eq:qpsh-ball-values} as $r\downarrow0$ gives
$\psi(0)=-\infty$.

By Lemma~\ref{p1:l:v3localgauge} with $\alpha=0$ and
$\mu=dV_{\rm E}$, the smooth representative $u$ of
$\psi+p_\mu(t)$ satisfies $\ddbar u(t)=g(t)>0$ and
solves \eqref{eq:local-measure-equation} with $\mu_m=1$.
At an upper contact with $q$ we have
$q_t=u_t$ and $H(q)\geq H(u)>0$, so
\eqref{eq:flat-upper-test} holds. Moreover,
\eqref{eq:intro-upper-trace} gives \eqref{eq:log-pole-initial}
with $C=0$. By \eqref{eq:log-pole-bound},
$u(t,0)=-\infty$ for $0<t<\min\{S,c/n\}$, contradicting
the smoothness of $u$.
\end{proof}

\begin{remark}\label{rem:lelong-waiting}
Let $T=\alpha+\ddbar\psi$ and $\nu=e^{b_\nu}dV_{\rm E}$
in coordinates centered at $x$. Suppose that
$\psi(z)\leq c\log|z|^2+C_0$ near $x$ for some $c>0$.
For a smooth local potential $a_0$ of $\alpha$, we may
choose $0<R<1$ and $C\in\R$ so that
$\psi+a_0\leq c\log|z|^2+C$ on $\overline B_R$.

For each admissible viscosity subsolution
$u\in\mathcal S_S$ of \eqref{eq:intro-scalar}, the function
$w=u+a_0+tb_\nu$ satisfies \eqref{eq:flat-upper-test}
by \eqref{eq:scalar-test-change} and
\eqref{eq:log-pole-initial} by \eqref{eq:intro-upper-trace}.
The comparison proving \eqref{eq:log-pole-bound} gives
$w\leq q_\varepsilon$ on $(0,\min\{S,c/n\})\times B_R$
for $0<\varepsilon<1$. The function $q_\varepsilon$ in
\eqref{eq:log-pole-barrier} is independent of $u$.
Whenever the envelope $U_S$ in \eqref{eq:parabolic-envelope}
exists, taking the supremum and then the upper semicontinuous
regularization in \eqref{eq:sc-envelopes} gives
\[
    U_S(t,z)+a_0(z)+tb_\nu(z)\leq q_\varepsilon(t,z)
\]
by continuity of $q_\varepsilon-a_0-tb_\nu$.
Letting $\varepsilon\downarrow0$ gives
\eqref{eq:log-pole-bound} for $w=U_S+a_0+tb_\nu$.
In particular, $U_S(t,x)=-\infty$ for $0<t<\min\{S,c/n\}$.

More precisely, the canonical evolution satisfies
\begin{equation}\label{eq:lelong-propagation}
    \nu(g_T(t),x)
    \geq\max\{\nu(T,x)-2\pi nt,0\},
    \qquad 0<t<S.
\end{equation}
Indeed, if $2nt<\nu(\psi,x)$, then for every
$nt<c<\nu(\psi,x)/2$, \eqref{eq:log-pole-bound} gives
\[
    U_S(t,z)\leq(c-nt)\log|z|^2+O(1)
    \qquad(z\to0).
\]
Hence $\nu(U_S(t),x)\geq2(c-nt)$.
Letting $2c\uparrow\nu(\psi,x)$ and using
\eqref{eq:lelong-normalization} gives
\eqref{eq:lelong-propagation}. The remaining case
follows from positivity.
In particular, if $\nu(T,x)>0$, then $\nu(g_T(t),x)>0$
for all sufficiently small $t>0$. For the corresponding
result on compact manifolds we refer to
\cite[Lemma~4.4 and Theorem~4.5]{DiNezzaLu2017}.

\end{remark}

For incomplete solutions of \eqref{eq:main-flow},
\eqref{eq:weighted-scalar-condition} need not imply
\eqref{eq:scalar-lower}.

\begin{example}\label{ex:incomplete-scalar-bound}
On $M=\{z\in\C^n:\Re z^1>1\}$ we write $x=\Re z^1$ and set
\[
\begin{aligned}
    u(t,x)&=\frac{1}{4(1-e^{t-x})},\\
    g(t)&=\ii u(t,x)\,dz^1\wedge d\bar z^1
        +\ii\sum_{j=2}^n dz^j\wedge d\bar z^j,
    \qquad 0\leq t<1.
\end{aligned}
\]
Since
\[
    4u_t=(\log u)_{xx}=\frac{e^{t-x}}{(1-e^{t-x})^2},
\]
\eqref{eq:ricci-density} with $\nu=dV_{\rm E}$ gives
$\partial_tg=-\Ric(g)$. For fixed $0<t<1$, the curve
$\gamma(s)=(2-s,0,\ldots,0)$, $0\leq s<1$, leaves every
compact subset of $M$. By \eqref{eq:metric-conventions},
\[
    L_{g_{\R}(t)}(\gamma)=\int_1^2\sqrt{2u(t,x)}\,dx<\infty
\]
since $1-t>0$. Thus $g(t)$ is incomplete.

By \eqref{eq:log-density-time},
\[
    R_{g(t)}=-\frac{u_t}{u}=-\frac1{e^{x-t}-1}.
\]
For $0<t\leq1/2$ we have $x-t>1/2$, so
\eqref{eq:weighted-scalar-condition} holds with
$t_0=1/2$ and $k_D(t)=(e^{1/2}-1)^{-1}$ for every $D$.
Along $x=2-t$ as $t\uparrow1$, however,
$R_{g(t)}\to-\infty$ while $-n/t\to-n$.
Hence \eqref{eq:scalar-lower} fails.
\end{example}

\subsection{Cohomological evolution}\label{sec:intrinsic-uniqueness}

On a compact K\"ahler manifold with smooth initial metric
$g_0$, the maximal existence time for \eqref{eq:main-flow}
is the supremum of the times $t>0$ for which
$[g_0]-2\pi t c_1(M)$ is a K\"ahler class
\cite[Theorem~3.1]{TosattiKAWA2018}.
The evolution of the de Rham class still follows from
\eqref{eq:main-flow} and \eqref{eq:intro-trace} when
$M$ is noncompact and $T$ is singular.

\begin{proposition}\label{v3:prop:class}
Let $g(t)$ be a smooth K\"ahler solution of
\eqref{eq:main-flow} on $(0,S)$ satisfying
\eqref{eq:intro-trace}. Then, for $0<t<S$,
\begin{equation}\label{eq:de-rham-class-evolution}
    [g(t)]=[T]-2\pi t c_1(M).
\end{equation}
For every compact irreducible analytic subvariety
$V\subset M$ of complex dimension $k\geq1$,
\begin{equation}\label{eq:subvariety-obstruction}
    \left\langle([T]-2\pi t c_1(M))^k,[V]\right\rangle>0.
\end{equation}
In particular, if $C\subset M$ is a compact irreducible
analytic curve with $\langle c_1(M),[C]\rangle>0$, then
\[
    S\leq\frac{\langle[T],[C]\rangle}
    {2\pi\langle c_1(M),[C]\rangle}.
\]
If \eqref{eq:weighted-scalar-condition} also holds, then
for every smooth positive volume form $\mu$,
\begin{equation}\label{eq:class-evolution}
    [g(t)]_{\rm BC}=[T]_{\rm BC}+t[\theta_\mu]_{\rm BC},
    \qquad 0<t<S.
\end{equation}
\end{proposition}

\begin{proof}
For a smooth positive volume form $\mu$ and $0<a<t<S$,
\eqref{eq:main-flow} and \eqref{eq:ricci-density} give
\[
    g(t)-g(a)=(t-a)\theta_\mu
      +\ddbar\int_a^t\log\frac{g(s)^n}{\mu}\,ds.
\]
By Lemma~\ref{v5:lem:bott}, we may write
$T=\alpha+\ddbar\psi$ with $\alpha$ smooth and closed.
For every compactly supported smooth closed real
$(2n-2)$-form $\xi$, Stokes' theorem and
\eqref{eq:intro-trace} give
\[
    \int_M(g(t)-t\theta_\mu)\wedge\xi
    =\lim_{a\downarrow0}\int_M(g(a)-a\theta_\mu)\wedge\xi
    =\langle T,\xi\rangle=\int_M\alpha\wedge\xi.
\]
By Poincar\'e duality with compact supports
\cite[Chapter~IV, Corollary~16.20]{DemaillyCADG},
$[g(t)-t\theta_\mu]=[\alpha]=[T]$.
Equation~\eqref{eq:theta-class} now gives
\eqref{eq:de-rham-class-evolution}.

By \cite[Chapter~III, \S2.B, Theorem~2.7]{DemaillyCADG},
integration over $V_{\rm reg}$ defines a closed positive
current $[V]$ of locally finite mass. Since $V$ is compact
and $g(t)$ is K\"ahler, \eqref{eq:de-rham-class-evolution}
gives
\[
    \left\langle([T]-2\pi t c_1(M))^k,[V]\right\rangle
    =\int_{V_{\rm reg}}g(t)^k>0.
\]
For $V=C$, this yields
$2\pi t\langle c_1(M),[C]\rangle<\langle[T],[C]\rangle$
for every $0<t<S$, giving the asserted bound on $S$.

Under \eqref{eq:weighted-scalar-condition},
Lemma~\ref{p1:l:v3localgauge} with $\Omega=M$ gives
$g(t)-T-t\theta_\mu=\ddbar p_\mu(t)$
by \eqref{eq:intrinsic-scalar-increment}.
Taking Bott--Chern classes gives \eqref{eq:class-evolution}.
\end{proof}

On $\C^n$, the growth of the initial potential at infinity
can obstruct existence even when the class in
\eqref{eq:class-evolution} contains a K\"ahler metric
for every $t>0$.

\begin{proposition}\label{prop:affine-lifespan-obstruction}
Suppose that $\psi\in\PSH(\C^n)$ satisfies
\begin{equation}\label{eq:affine-log-growth}
    \psi(z)\leq L\log(1+|z|^2)+C
    \qquad(z\in\C^n)
\end{equation}
for some $L>0$ and $C\in\R$.
If $w$ is a viscosity subsolution of
\eqref{eq:local-measure-equation} with $\mu_m=1$ on
$(0,S)\times\C^n$ satisfying \eqref{eq:intro-upper-trace}
with initial potential $\psi$, then
\[
    w(t,\cdot)\equiv-\infty\qquad(L/n<t<S).
\]
In particular, every instantaneously complete solution
of \eqref{eq:main-flow} on $(0,S)$ satisfying
\eqref{eq:intro-trace} with $T=\ddbar\psi$ has $S\leq L/n$.
\end{proposition}

\begin{proof}
For $x\in\C^n$ and $R>0$, we write $B=B_{\rm E}(x,R)$
and $\rho=R^2-|z-x|^2$ on $B$. The metric
\begin{equation}\label{eq:affine-ball-metric}
    \eta_R=-(n+1)\ddbar\log\rho,\qquad
    b_R=\log\frac{\eta_R^n}{dV_{\rm E}}
        =\log\frac{(n+1)^nR^2}{\rho^{n+1}}
\end{equation}
satisfies $\ddbar b_R=\eta_R=-\Ric(\eta_R)$.
Indeed, differentiating $-(n+1)\log\rho$ gives the
eigenvalues $(n+1)/\rho$ with multiplicity $n-1$ and
$(n+1)R^2/\rho^2$ in the complex radial direction
relative to $g_{\mathrm{Euc}}$. Their product gives
the density in \eqref{eq:affine-ball-metric} by
\eqref{eq:euclidean-volume-convention}.
Writing $r=|z-x|$, we have along every smooth curve in
$B\setminus\{x\}$, by \eqref{eq:metric-conventions},
\[
    ds_{\eta_R}\geq\sqrt{2(n+1)}\,\frac{R\,|dr|}{R^2-r^2}.
\]
The integral diverges as $r\uparrow R$, so $\eta_R$
is complete.

For $\delta>0$ we set
\[
    A_R=L\log(1+(|x|+R)^2)+C,\qquad
    q_\delta(t,z)=A_R+I(t)+t(b_R(z)+\delta).
\]
By \eqref{eq:scalar-normalization} and
\eqref{eq:affine-ball-metric},
\[
    \ddbar q_\delta=t\eta_R,\qquad
    \partial_t q_\delta=n\log t+b_R+\delta
    =\log\det H(q_\delta)+\delta.
\]
Since $b_R\geq b_R(x)$, \eqref{eq:intro-upper-trace}
and \eqref{eq:affine-log-growth} give
\[
    \limsup_{\substack{(t,y)\to(0,z)\\ t>0,\ y\in B}}
    (w-q_\delta)(t,y)\leq\psi(z)-A_R\leq0
    \qquad(z\in\overline B).
\]
At each $(t,z)\in(0,S)\times\partial B$, the difference
tends to $-\infty$ from within the cylinder, since $w$
is locally bounded above there and $b_R(y)\to+\infty$
as $y\to z$ in $B$.

For $0<t_0<S$, any positive supremum $m$ of
$w-q_\delta$ on $(0,t_0]\times B$ would therefore be
attained. At a maximum, $q_\delta+m$ would be a past
upper test for $w$, contradicting
Lemma~\ref{lem:past-upper-test} and \eqref{eq:flat-upper-test}.
Letting $\delta\downarrow0$ and evaluating at $x$ gives
\[
    w(t,x)\leq A_R+I(t)+nt\log(n+1)-2nt\log R.
\]
Since $A_R=2L\log R+O_x(1)$ as $R\to\infty$, the
right-hand side tends to $-\infty$ for $t>L/n$.

For an instantaneously complete solution of
\eqref{eq:main-flow}, \eqref{eq:scalar-lower} gives
\eqref{eq:weighted-scalar-condition} with $k_D(t)=n/t$.
By Lemma~\ref{p1:l:v3localgauge} with $\Omega=\C^n$,
$\alpha=0$ and $\mu=dV_{\rm E}$, the smooth representative
of $\psi+p_\mu(t)$ solves \eqref{eq:local-measure-equation}
with $\mu_m=1$ and satisfies \eqref{eq:intro-upper-trace}.
It satisfies \eqref{eq:flat-upper-test} by the upper
contact argument in the proof of
Proposition~\ref{v4:prop:lelong}. Its finiteness gives
$S\leq L/n$.

Finally, $T=\ddbar\psi$ and $\theta_{dV_{\rm E}}=0$,
so the right-hand side of \eqref{eq:class-evolution}
is the zero class, represented by
$g_{\mathrm{Euc}}=\ddbar|z|^2$ for every $t>0$.
\end{proof}

For the potential attaining equality in
\eqref{eq:affine-log-growth} with $C=0$, we can also
write down an incomplete flow.

\begin{example}\label{ex:affine-finite-lifespan}
On $\C^n$, let $f(z)=\log(1+|z|^2)$ and $\psi=Lf$
with $L>0$. For $a(t)=L-(n+1)t$ we set
\[
    w(t,z)=a(t)f(z)+n\int_0^t\log a(s)\,ds,
    \qquad 0<t<\frac{L}{n+1}.
\]
Since $\det(f_{i\bar j})=(1+|z|^2)^{-n-1}$,
\[
    \partial_t w=n\log a(t)-(n+1)f
    =\log\det(w_{i\bar j}).
\]
Thus $w$ solves \eqref{eq:local-measure-equation} with
$\mu_m=1$ and initial value $\psi$. The corresponding
solution $g(t)=a(t)\ddbar f$ of \eqref{eq:main-flow}
converges to $\ddbar\psi$ in $C^\infty_{\rm loc}(\C^n)$
as $t\downarrow0$. Along the ray $(r,0,\ldots,0)$,
$f_{1\bar1}=(1+r^2)^{-2}$. By \eqref{eq:metric-conventions},
the length of this ray at time $t$ is
\[
    \sqrt{2a(t)}\int_0^\infty\frac{dr}{1+r^2}<\infty.
\]
Hence $g(t)$ is incomplete for every $0<t<L/(n+1)$.
\end{example}

\begin{remark}
For a K\"ahler metric $\eta$, \eqref{eq:ricci-density}
gives $\theta_{\eta^n}=-\Ric(\eta)$.
If $\Ric(\eta)=-\eta$ and $[T]_{\rm BC}=0$, then
$t\eta$ represents $[T]_{\rm BC}+t[\theta_{\eta^n}]_{\rm BC}$
for every $t>0$.
If $\Ric(\eta)=0$ and $[T]=0$, then $c_1(M)=0$ in real
cohomology by \eqref{eq:theta-class}. In this case,
\eqref{eq:subvariety-obstruction} rules out a smooth
K\"ahler solution of \eqref{eq:main-flow} satisfying
\eqref{eq:intro-trace} whenever $M$ contains a compact
analytic subvariety of positive dimension.
\end{remark}

For $T=\ddbar(L\log(1+|z|^2))$ on $\C^n$, $L>0$, the
incomplete solution in Example~\ref{ex:affine-finite-lifespan}
converges to zero in $C^\infty_{\rm loc}$ as $t\uparrow L/(n+1)$.
By Corollary~\ref{cor:affine-lifespan}, the maximal interval for
the envelope \eqref{eq:parabolic-envelope} is $(0,L/n)$ and
$S_{\max}(\C^n,T)=L/n$, where $S_{\max}$ denotes the
supremum of the existence times for instantaneously complete
solutions with weak initial limit $T$. The canonical flow is complete
for $0<t<L/n$ and converges to $T$ in $C^\infty_{\rm loc}$ as
$t\downarrow0$. No smooth solution with this latter convergence
can exist beyond $L/n$, although the class in
\eqref{eq:class-evolution} contains a K\"ahler metric for
every $t>0$.

For general $T$, Theorem~\ref{v5:thm:perron} gives the
envelope on $(0,\infty)$ if $\mathcal A_\nu\ne\varnothing$.
For $T=0$, Theorem~\ref{thm:v14-stationary} shows that
this condition is necessary even for short-time existence
of the envelope.

\subsection{Comparison and uniqueness}\label{v4:sec:comparison}
In Lemma~\ref{p1:relative} and
Proposition~\ref{prop:relative-volume-uniqueness},
$g_1,g_2$ are smooth K\"ahler solutions of \eqref{eq:main-flow}
on $(0,S)$ satisfying \eqref{eq:intro-trace} for the
same current $T$. We write
\begin{equation}\label{eq:relative-log-integral}
    \phi(t)=\log\frac{g_1(t)^n}{g_2(t)^n},\qquad
    q(t)=\lim_{a\downarrow0}\int_a^t\phi(s)\,ds
\end{equation}
whenever the limit exists in $L^1_{\rm loc}(M)$.

\begin{lemma}\label{p1:relative}
If $R_{g_i(t)}\geq-n/t$ for $i=1,2$, the limit in
\eqref{eq:relative-log-integral} exists in
$L^p_{\rm loc}(M)$ for every $1\leq p<\infty$.
For each compact $E\subset M$ and smooth positive volume
form $\mu$, we have, for all sufficiently small $t>0$,
\[
    \|q(t)\|_{L^p(E,\mu)}\leq C_{E,p,\mu}t(1+|\log t|).
\]
Moreover, $q$ has a smooth representative on $(0,S)\times M$
satisfying
\begin{equation}\label{eq:relative-identities}
    \ddbar q=g_1-g_2,\qquad q_t=\phi,
\end{equation}
and
\begin{equation}\label{eq:relative-heat-bound}
\begin{aligned}
    (\partial_t-\Delta_{g_2})q
       &\leq-n(e^{\phi/n}-1-\phi/n)\leq0,\\
    (\partial_t-\Delta_{g_1})(-q)
       &\leq-n(e^{-\phi/n}-1+\phi/n)\leq0.
\end{aligned}
\end{equation}
\end{lemma}

\begin{proof}
By Lemma~\ref{v5:lem:bott}, we may write $T=\alpha+\ddbar\psi$.
For both flows we use this representation and the same
volume form $\mu$. With $p_{\mu,i}$ given by
\eqref{eq:trace-log-integral} for $g_i$, Lemma~\ref{p1:l:v3localgauge}
gives $q=p_{\mu,1}-p_{\mu,2}$ in $L^p_{\rm loc}(M)$.
The estimate follows from \eqref{eq:scalar-increment-rate}
with $k_D(t)=n/t$.
The smooth representatives $U_i$ of $\psi+p_{\mu,i}$
solve \eqref{eq:intro-scalar} with $\nu=\mu$.
Thus $U_1-U_2$ represents $q$ and satisfies
\eqref{eq:relative-identities}.

By \eqref{eq:relative-identities} and \eqref{eq:trace-determinant},
\[
    (\partial_t-\Delta_{g_2})q
       =\phi+n-\tr_{g_2}g_1
       \leq\phi+n-ne^{\phi/n}\leq0.
\]
Interchanging the flows gives the second inequality
in \eqref{eq:relative-heat-bound}.
\end{proof}

The derivation of \eqref{eq:relative-heat-bound} uses only
\eqref{eq:relative-identities}. We next recover these
identities directly from \eqref{eq:relative-log-integral}.

\begin{proposition}\label{prop:relative-volume-uniqueness}
Suppose the limit in \eqref{eq:relative-log-integral}
exists in $L^1_{\rm loc}(M)$ for every $0<t<S$ and
the minimal heat evolution of $g_2$ satisfies
\eqref{eq:heat-conservative} on $(0,S)$. If
\begin{equation}\label{eq:relative-volume-majorant}
    \sup_{x\in M}\phi(t,x)\leq b(t)
       \quad\text{for almost every }t\in(0,S)
\end{equation}
for some $b\geq0$ in $L^1(0,S')$ for every $0<S'<S$,
then $q$ has a smooth representative satisfying $q\leq0$.

If both minimal heat evolutions satisfy
\eqref{eq:heat-conservative} on $(0,S)$ and
\[
    \int_0^{S'}\|\phi(t,\cdot)\|_{L^\infty(M)}\,dt<\infty
       \qquad(0<S'<S),
\]
then $g_1=g_2$.
\end{proposition}

\begin{proof}
For $0<a<t<S$, \eqref{eq:main-flow} and
\eqref{eq:ricci-density} give
\[
    \ddbar\int_a^t\phi(s)\,ds
       =g_1(t)-g_2(t)-g_1(a)+g_2(a).
\]
By \eqref{eq:intro-trace} and \eqref{eq:relative-log-integral},
$\ddbar q(t)=g_1(t)-g_2(t)$ in distributions.
Thus \eqref{eq:ddbar-regularity} gives a smooth
representative of $q(t)$ for each $t$. For $s,t\in(0,S)$,
\[
    q(t)-q(s)=\int_s^t\phi(r)\,dr
\]
holds first in $L^1_{\rm loc}(M)$ and hence everywhere
for these representatives. Fixing $s$ shows that $q$ is
jointly smooth and $q_t=\phi$. We obtain
\eqref{eq:relative-heat-bound} from \eqref{eq:relative-identities}
as in the proof of Lemma~\ref{p1:relative}.

We set $B(t)=\int_0^t b(r)\,dr$.
By \eqref{eq:relative-volume-majorant},
$\int_a^t\phi(r)\,dr\leq B(t)$. Passing to the local
$L^1$ limit gives $q(t)\leq B(t)$ almost everywhere,
hence everywhere by continuity.
For $0<a<S'<S$, the function $q-B(a)$ is a subsolution
of \eqref{eq:heat-equation} for $g_2$ on $[a,S']\times M$.
It is bounded above by $B(S')$ and nonpositive at $t=a$.
By \eqref{eq:bounded-heat-comparison}, $q(t)\leq B(a)$
for $a\leq t\leq S'$. Letting $a\downarrow0$ gives $q\leq0$.

For the second assertion, continuity in space gives
$b(t):=\|\phi(t,\cdot)\|_{L^\infty(M)}=\sup_M|\phi(t,\cdot)|$.
Hence, for $0<a<a'<t$,
\[
    \sup_M\left|\int_a^{a'}\phi(s)\,ds\right|
       \leq\int_a^{a'}b(s)\,ds\longrightarrow0
       \qquad(a'\downarrow0).
\]
Thus the limit in \eqref{eq:relative-log-integral} exists
uniformly on $M$ for each $t$. Applying the first assertion
in both orders gives $q=0$, whence $g_1=g_2$ by
\eqref{eq:relative-identities}.
\end{proof}

The following family shows the role of conservativity
in Proposition~\ref{prop:relative-volume-uniqueness}.

\begin{example}\label{ex:incomplete-nonuniqueness}
For $R>1$, let $\eta_R$ be the metric in
\eqref{eq:affine-ball-metric} centered at $0$.
By \eqref{eq:stationary-homothety},
$g_R(t)=t\eta_R|_{\B^n}$ solves \eqref{eq:main-flow}
with weak initial current zero and $R_{g_R(t)}=-n/t$.
Since $\eta_R$ extends smoothly across $\partial\B^n$
as a K\"ahler metric, a radial segment reaching the
boundary has finite length. Thus $g_R(t)$ is incomplete.

For $1<r<R$, the function
$\phi=\log(\eta_r^n/\eta_R^n)$ is bounded on $\B^n$.
For $g_1=g_r$ and $g_2=g_R$, \eqref{eq:relative-log-integral}
gives $q(t)=t\phi$. By \eqref{eq:affine-ball-metric},
\[
    q(t,0)=2nt\log(R/r)>0.
\]
Hence the flows are distinct, and
Proposition~\ref{prop:relative-volume-uniqueness} shows
that the minimal heat evolution of $g_R$ fails
\eqref{eq:heat-conservative} on $(0,S)$ for every $S>0$.
\end{example}

For a viscosity subsolution of \eqref{eq:intro-scalar},
an upper bound on the initial trace is essential for
comparison with a complete flow. Under the ordering
assumptions of Lemma~\ref{v5:lem:local-compare}, each
tangent line to the normalized potential of the flow
bounds the normalized potential of the subsolution
from above.

\begin{lemma}\label{v5:lem:local-compare}
Let $\alpha'\leq\alpha$ be smooth closed real $(1,1)$-forms
on a complex manifold $D$, and let $\nu$ be a smooth
positive volume form on $D$. Suppose $U_b$ is a smooth
solution of \eqref{eq:intro-scalar} with
\[
    b(s)=\alpha+s\theta_\nu+\ddbar U_b(s)
\]
a complete K\"ahler metric for $0<s<S_2$ and
$U_b(s)\to\psi_b\in\PSH(D,\alpha)$ in $L^1_{\rm loc}(D)$
as $s\downarrow0$. Suppose $U$ is a viscosity subsolution
of \eqref{eq:intro-scalar} with $\alpha$ replaced by
$\alpha'$ on $(0,S_1)\times D$ and
\[
    \limsup_{\substack{t\downarrow0\\y\to x}}U(t,y)
       \leq\psi_b(x)\qquad(x\in D).
\]
With $V_b=U_b-I$ and $F_b=\partial_s V_b$ as in
\eqref{eq:scalar-normalization} and \eqref{eq:normalized-density},
we have
\begin{equation}\label{eq:viscosity-two-time}
    U(t)-I(t)\leq V_b(s)+(t-s)F_b(s)
    \qquad(0<t<S_1,\ 0<s<S_2).
\end{equation}
In particular, $U(t)\leq U_b(t)$ for $0<t<\min\{S_1,S_2\}$.
\end{lemma}

\begin{proof}
If $q$ touches $U$ from above at a finite value,
\eqref{eq:scalar-test-change} and \eqref{eq:flat-upper-test}
give
\[
    \alpha'+t\theta_\nu+\ddbar q>0,\qquad
    (\alpha'+t\theta_\nu+\ddbar q)^n\geq e^{q_t}\nu.
\]
Adding $\alpha-\alpha'\geq0$ preserves both inequalities.
We may therefore use $\alpha$ for both potentials.

By \eqref{eq:ricci-density}, $b$ solves \eqref{eq:main-flow}.
Equations \eqref{eq:normalized-density}, \eqref{eq:log-density-time}
and \eqref{eq:scalar-lower} give
\[
    F_b(s)=\log\frac{b(s)^n}{s^n\nu},\qquad
    \partial_sF_b=-R_{b(s)}-n/s\leq0.
\]
Thus $V_b(r)\leq V_b(s)+(r-s)F_b(s)$ for $0<r,s<S_2$.
Passing to the local $L^1$ limit as $r\downarrow0$ gives
$\psi_b\leq V_b(s)-sF_b(s)$ almost everywhere, hence
everywhere by \eqref{eq:qpsh-ball-values}.

We write $P_s^b=\partial_s-\Delta_{b(s)}$ and
\[
    W(t,s,x)=U(t,x)-I(t)-V_b(s,x)-(t-s)F_b(s,x).
\]
Suppose $\Phi$ touches $W$ from above at a finite value
at $(t_0,s_0,x_0)$ relative to $t\leq t_0$ and $s\leq s_0$.
Thus $W\leq\Phi$ locally under these restrictions, with
equality at the point. We assume $\Phi$ has continuous
first derivatives in $t,s$ and continuous spatial
derivatives through order two.

With $s=s_0$ fixed, $q=\Phi+I(t)+V_b(s)+(t-s)F_b(s)$
touches $U$ from above relative to $t\leq t_0$.
At the contact point, writing $b=b(s)$, we have by
\eqref{eq:ricci-density} and \eqref{eq:normalized-density}
\[
\begin{aligned}
    G_\Phi&=\alpha+t\theta_\nu+\ddbar q
       =b-(t-s)\Ric(b)+\ddbar\Phi,\\
    q_t&=\Phi_t+\log\frac{(t/s)^n b^n}{\nu}.
\end{aligned}
\]
In local coordinates, $q+a_0+tb_\nu$ is a past upper
test for $U+a_0+tb_\nu$, where $\ddbar a_0=\alpha$ and
$\nu=e^{b_\nu}dV_{\rm E}$. By Lemma~\ref{lem:past-upper-test},
\eqref{eq:flat-upper-test} and \eqref{eq:scalar-test-change},
\[
    G_\Phi>0,\qquad G_\Phi^n\geq e^{\Phi_t}(t/s)^n b^n.
\]
With $t=t_0$ and $x=x_0$ fixed, $W-\Phi$ has nonnegative
left derivative at $s_0$. Hence
$\Phi_s\leq W_s=(t-s)(R_b+n/s)$.
Since $\tr_bG_\Phi=n-(t-s)R_b+\Delta_b\Phi$,
\eqref{eq:trace-determinant} gives
\begin{equation}\label{v4:eq:two-time}
    P_s^b\Phi\leq\frac{nt}{s}-\tr_bG_\Phi
      \leq-\frac{nt}{s}\bigl(e^{\Phi_t/n}-1\bigr).
\end{equation}

For every compact $E\subset D$ and $0<a<d<S_2$,
\begin{equation}\label{v4:eq:zero-corner}
    \limsup_{t\downarrow0}
      \sup_{\substack{x\in E\\a\leq s\leq d}}W(t,s,x)\leq0.
\end{equation}
Indeed, along any sequence with $t\downarrow0$ and
$(s,x)\to(s_*,x_*)\in[a,d]\times E$, the upper initial
condition gives
\[
    \limsup W(t,s,x)
       \leq\psi_b(x_*)-V_b(s_*,x_*)+s_*F_b(s_*,x_*)\leq0.
\]
Compactness gives \eqref{v4:eq:zero-corner}.

We fix $0<T<S_1$, $0<a<d<S_2$, $\varepsilon>0$ and
$o\in D$. For $b(s)$ on $[a,d]$ we use the cutoff
$\chi_R$ of \eqref{eq:distance-cutoff} with
$R>\max\{1,r_0\}$ and set $\sigma(s)=\log(s/a)$.
By \eqref{eq:distance-balls}, for fixed $R$ the supports
of $\chi_R(s,\cdot)$ lie in a common compact set.
There $(W-\varepsilon)_+=0$ for all sufficiently small
$t$ by \eqref{v4:eq:zero-corner}. Thus if
\[
    m=\sup_{(0,T]\times[a,d]\times D}
       \frac{\sigma\chi_R}{t}(W-\varepsilon)_+
\]
is positive, upper semicontinuity gives a maximum at
$(t_0,s_0,x_0)$ with $t_0>0$, $s_0>a$ and
$\chi_R(s_0,x_0)>0$.

By \eqref{eq:distance-cutoff-estimates}, $\chi_R$ has
a smooth local lower support $\widetilde\chi_R$ at
$(s_0,x_0)$, positive nearby, with
\[
    P_s^b\widetilde\chi_R+
    2\frac{\Gamma_b(\widetilde\chi_R)}{\widetilde\chi_R}
       \leq\frac{C_{a,d}}R+\frac C{R^2}.
\]
Since $\widetilde\chi_R\leq\chi_R$ with equality at
$(s_0,x_0)$, the function
\[
    \Phi=\varepsilon+\frac{mt}{\sigma\widetilde\chi_R}
\]
touches $W$ from above relative to $t\leq t_0$, $s\leq s_0$.
At this point we set $Z=m/(\sigma\widetilde\chi_R)>0$.
By \eqref{eq:parabolic-product-chain},
\[
    \Phi_t=Z,\qquad
    P_s^b\Phi=-tZ\left(
       \frac{\sigma'}{\sigma}
       +\frac{P_s^b\widetilde\chi_R}{\widetilde\chi_R}
       +2\frac{\Gamma_b(\widetilde\chi_R)}{\widetilde\chi_R^2}
    \right).
\]
Substitution in \eqref{v4:eq:two-time} and the inequality
$e^{Z/n}-1\geq Z^2/(2n^2)$ give, since $s\sigma'=1$,
\[
    \frac{m}{2n}\leq\widetilde\chi_R+
       s\sigma\left(P_s^b\widetilde\chi_R+
          2\frac{\Gamma_b(\widetilde\chi_R)}{\widetilde\chi_R}\right)
    \leq1+d\log(d/a)\left(\frac{C_{a,d}}R+\frac C{R^2}\right).
\]
The last bound on $m/(2n)$ also holds if $m=0$.
For fixed $a,d$, letting $R\to\infty$ gives
\[
    (W(t,s,x)-\varepsilon)_+
       \leq\frac{2nt}{\log(s/a)}
       \qquad(0<t\leq T,\ a<s\leq d).
\]
For fixed $t,s,x$, letting $a\downarrow0$ and then
$\varepsilon\downarrow0$ proves \eqref{eq:viscosity-two-time}.
Taking $s=t$ gives the last assertion.
\end{proof}

By letting $t\to\infty$ at fixed $s$ in
\eqref{eq:viscosity-two-time} for $U_\varphi$ in
\eqref{eq:stationary-parabolic-test}, we obtain a volume
bound for each stationary viscosity subsolution $\varphi$
of \eqref{eq:stationary}.

\begin{proposition}\label{prop:stationary-volume-comparison}
Let $b(s)$ be an instantaneously complete solution of
\eqref{eq:main-flow} on $(0,S)$ and $\nu$ a smooth
positive volume form on $M$. For every
$\varphi\in\mathcal A_\nu$,
\begin{equation}\label{eq:stationary-volume-lower}
    b(s)^n\geq s^ne^\varphi\nu,\qquad 0<s<S.
\end{equation}
If $\mathcal A_\nu\ne\varnothing$, then
\[
    b(s)^n\geq s^n\nu_{*,M},\qquad
    \nu_{*,M}=e^{\varphi_*}\nu,\qquad
    \varphi_*=\sup_{\varphi\in\mathcal A_\nu}\varphi.
\]
\end{proposition}

\begin{proof}
By \eqref{eq:scalar-lower}, Theorem~\ref{p1:t:trace}
and Lemma~\ref{v5:lem:bott}, $b$ has weak initial current
$T=\alpha+\ddbar\psi$. Lemma~\ref{p1:l:v3localgauge}
with $\mu=\nu$ gives a smooth solution $U_b$ of
\eqref{eq:intro-scalar} converging to $\psi$ in
$L^1_{\rm loc}(M)$. Applying Lemma~\ref{v5:lem:local-compare}
to $U_\varphi$ in \eqref{eq:stationary-parabolic-test}
and $U_b$ gives, for fixed $0<s<S$,
\[
    \psi+t\varphi\leq V_b(s)+(t-s)F_b(s)\qquad(t>0).
\]
Where $\psi$ and $\varphi$ are finite, division by $t$
and passage to the limit as $t\to\infty$ give
$\varphi\leq F_b(s)$. Both functions $\psi,\varphi$
are locally integrable, so the inequality holds almost
everywhere and hence everywhere by \eqref{eq:qpsh-ball-values}.
Exponentiating and using \eqref{eq:normalized-density}
gives \eqref{eq:stationary-volume-lower}. Taking the
pointwise supremum over $\mathcal A_\nu$ gives the
second inequality.
\end{proof}

For ordered initial currents, we apply
Lemma~\ref{v5:lem:local-compare} after adding a potential
of their difference to the first solution of
\eqref{eq:intro-scalar}.

\begin{theorem}\label{v4:thm:comparison}
Let $g_i(t)$ be smooth K\"ahler solutions of
\eqref{eq:main-flow} on $(0,S_i)$, $i=1,2$.
Suppose that $g_1$ satisfies \eqref{eq:weighted-scalar-condition},
$g_2$ is instantaneously complete and their weak initial
currents satisfy $T_1\leq T_2$.
For a smooth positive volume form $\mu$, let $p_{\mu,i}$
be given by \eqref{eq:trace-log-integral} for $g_i$.
With $I$ as in \eqref{eq:scalar-normalization}, we define
the normalized scalar increments and their time derivatives by
\[
    V_i(t)=p_{\mu,i}(t)-I(t),\qquad
    F_i(t)=\partial_t V_i(t)=\log\frac{g_i(t)^n}{t^n\mu}.
\]
Then
\begin{equation}\label{v4:eq:tangent}
    V_1(t)\leq V_2(s)+(t-s)F_2(s)
    \qquad(0<t<S_1,\ 0<s<S_2).
\end{equation}
For each $t,s$, the distribution
$V_1(t)-V_2(s)-(t-s)F_2(s)$ has a unique quasi-psh
representative on $M$, which is everywhere nonpositive.
It is smooth if $T_1=T_2$.
In particular, $V_1(t)\leq V_2(t)$ in this sense at
each common time. If $T_1=T_2$ and both flows are
instantaneously complete, then $g_1=g_2$ on their
common interval.
\end{theorem}

\begin{proof}
By \eqref{eq:scalar-lower}, $g_2$ satisfies
\eqref{eq:weighted-scalar-condition} with $k_D(t)=n/t$.
The initial currents therefore exist by
Theorem~\ref{p1:t:trace}. By Lemma~\ref{v5:lem:bott},
we may write
\[
    T_1=\alpha_1+\ddbar\psi_1,\qquad
    T_2-T_1=\beta+\ddbar\chi.
\]
We take $\alpha_2=\alpha_1+\beta$ and $\psi_2=\psi_1+\chi$.
By Lemma~\ref{p1:l:v3localgauge}, $\psi_i+p_{\mu,i}(t)$
has a smooth representative $U_i$ solving
\eqref{eq:intro-scalar} with data $(\alpha_i,\psi_i,\mu)$
and satisfying \eqref{eq:intro-upper-trace}.

By upper semicontinuity of $\chi$ and
\eqref{eq:intro-upper-trace} for $U_1$, the function
$U=U_1+\chi$ satisfies \eqref{eq:intro-upper-trace}
with initial potential $\psi_2$. If $q$ touches $U$
from above at a finite value, then $q_t=\partial_t U_1$.
At the contact time, for a smooth local potential $a$
of $\beta$, the function $q-U_1+a$ touches the psh
function $\chi+a$ from above. Thus \eqref{eq:psh-upper-hessian}
gives
\[
    \alpha_2+t\theta_\mu+\ddbar q
       \geq\alpha_1+t\theta_\mu+\ddbar U_1=g_1(t)>0.
\]
The $n$th power of the left side is at least
$g_1(t)^n=e^{q_t}\mu$. By \eqref{eq:scalar-test-change}
and \eqref{eq:flat-upper-test}, $U$ is a viscosity
subsolution of \eqref{eq:intro-scalar} with data
$(\alpha_2,\psi_2,\mu)$.

Applying \eqref{eq:viscosity-two-time} to $U$ and $U_2$
gives
\begin{equation}\label{eq:ordered-increment-representative}
    W(t,s)=U_1(t)+\chi-I(t)-U_2(s)+I(s)-(t-s)F_2(s)\leq0.
\end{equation}
For fixed $t,s$, $W(t,s)$ is the sum of $\chi$ and a
smooth function. Since $\psi_2=\psi_1+\chi$, it represents
$V_1(t)-V_2(s)-(t-s)F_2(s)$ in $L^1_{\rm loc}(M)$.
By \eqref{eq:qpsh-ball-values}, this quasi-psh
representative is unique and hence independent of the
chosen decompositions. Replacing $\mu$ by $e^f\mu$
subtracts $tf$ from $V_i(t)$ and $f$ from $F_i(t)$.
The change in the difference is $-tf+sf+(t-s)f=0$.

If $T_1=T_2$, we may take $\beta=\chi=0$, so $W(t,s)$
is smooth. When both flows are instantaneously complete,
taking $s=t$ in \eqref{v4:eq:tangent} in both orders
gives $p_{\mu,1}(t)=p_{\mu,2}(t)$.
Equation~\eqref{eq:intrinsic-scalar-increment} then gives
$g_1(t)=g_2(t)$.
\end{proof}

Together with Theorem~\ref{p1:t:trace} and
Proposition~\ref{v4:prop:lelong}, this proves
Theorem~\ref{thm:intro-uniqueness}, since
\eqref{eq:scalar-lower} gives
\eqref{eq:weighted-scalar-condition} with $k_D(t)=n/t$.

\begin{remark}\label{rem:weighted-two-time}
For \eqref{v4:eq:tangent}, we may replace the completeness
of $b=g_2$ in Theorem~\ref{v4:thm:comparison} by the bound
$R_{b(s)}\geq-n/s$ and the following conditions.
We write $P_s^b=\partial_s-\Delta_{b(s)}$ and define $W$
by the expression in \eqref{eq:ordered-increment-representative}.

Suppose there is a continuous function
$\Xi:(0,S_2)\times M\to[1,\infty)$ such that at each
$(s,x)$ there is a smooth function $\widetilde\Xi\geq\Xi$
nearby with
\[
    \widetilde\Xi(s,x)=\Xi(s,x),\qquad
    P_s^b\widetilde\Xi(s,x)\geq-\Xi(s,x)/s.
\]
For smooth $\Xi$ we may take $\widetilde\Xi=\Xi$ if
$P_s^b\Xi\geq-\Xi/s$. We also assume that for every
$0<T<S_1$ and $0<a<d<S_2$,
\begin{equation}\label{eq:weighted-two-time-growth}
    \lim_{x\to\infty}
    \sup_{\substack{0<t\leq T\\a\leq s\leq d}}
    \frac{W(t,s,x)_+}{t\Xi(s,x)}=0.
\end{equation}

Indeed, the curvature bound gives \eqref{eq:weighted-scalar-condition}
for $b$. Thus the construction of $U_1+\chi$ in the proof
of Theorem~\ref{v4:thm:comparison} applies. The same bound
gives $\partial_sF_2\leq0$ by \eqref{eq:log-density-time}.
The proof of Lemma~\ref{v5:lem:local-compare} up to
\eqref{v4:eq:zero-corner} therefore gives
\eqref{v4:eq:two-time} and \eqref{v4:eq:zero-corner}
for $W$.

For fixed $T,a,d$ as above and $\varepsilon>0$, we set
$\sigma(s)=\log(s/a)$ and consider
\[
    \frac{\sigma(s)(W(t,s,x)-\varepsilon)_+}{t\Xi(s,x)}
    \qquad(0<t\leq T,\ a\leq s\leq d,\ x\in M).
\]
If this function takes a value $c>0$, it is less than
$c/2$ outside a compact spatial set by
\eqref{eq:weighted-two-time-growth}. On that set it
vanishes for small $t$ by \eqref{v4:eq:zero-corner}.
It therefore attains a positive maximum $m$ at some
$(t_0,s_0,x_0)$ with $s_0>a$. For the smooth upper
support $\widetilde\Xi$ at $(s_0,x_0)$, the function
\[
    \Phi=\varepsilon+\frac{mt\widetilde\Xi}{\sigma}
\]
touches $W$ from above relative to $t\leq t_0$, $s\leq s_0$,
since $\widetilde\Xi\geq\Xi$ with equality at $(s_0,x_0)$.
At the maximum, writing $Z=m\Xi/\sigma>0$, we have
$\Phi_t=Z$ and
\[
    P_s^b\Phi=\frac{mt}{\sigma}P_s^b\widetilde\Xi
              -\frac{tZ}{s\sigma}
       \geq-\frac{tZ}{s}(1+\sigma^{-1}).
\]
It follows from \eqref{v4:eq:two-time} that
\[
    Z+\frac{Z^2}{2n}\leq n(e^{Z/n}-1)
       \leq Z(1+\sigma^{-1}).
\]
Hence $m\leq m\Xi=Z\sigma\leq2n$. In all cases,
\[
    (W(t,s,x)-\varepsilon)_+
       \leq\frac{2nt\Xi(s,x)}{\log(s/a)}
       \qquad(0<t\leq T,\ a<s\leq d).
\]
For fixed $t,s,x$ and the same $\Xi$, letting $a\downarrow0$
and then $\varepsilon\downarrow0$ gives \eqref{v4:eq:tangent}.
\end{remark}

The order in \eqref{v4:eq:tangent} concerns the normalized
scalar increments. In dimension at least two, the initial
order of the K\"ahler forms can fail immediately.

\begin{proposition}\label{v5:prop:tensor-failure}
For $n\geq2$ there are smooth complete K\"ahler metrics
$T_1\leq T_2$ on $\B^n$ and complete solutions $g_i(t)$
of \eqref{eq:main-flow} with $g_i(0)=T_i$ such that
$g_1(t)\nleq g_2(t)$ for all sufficiently small $t>0$.
\end{proposition}

\begin{proof}
For the unit ball metric $\eta$ in
\eqref{eq:affine-ball-metric} centered at $0$, we take
\[
    T_1=c\eta,\qquad
    T_2=c\eta+\varepsilon\ii dz^2\wedge d\bar z^2,
    \qquad c,\varepsilon>0.
\]
Since $\Ric(\eta)=-\eta$, we have $g_1(t)=(c+t)\eta$.
The complete metric $\eta$ has bounded curvature.
Indeed, for $-1<a<1$ and $z'=(z^2,\ldots,z^n)$, the maps
\[
    \Phi_a(z)=\frac{(z^1-a,\sqrt{1-a^2}\,z')}{1-az^1}
\]
satisfy $\Phi_a^{-1}=\Phi_{-a}$ and
\[
    1-|\Phi_a(z)|^2
        =\frac{(1-a^2)(1-|z|^2)}{|1-az^1|^2}.
\]
Taking $\ddbar$ of the logarithm gives $\Phi_a^*\eta=\eta$.
Together with the unitary maps these isometries take
every point to $0$, so the curvature norm is constant.

Since $\eta\geq(n+1)g_{\mathrm{Euc}}$ by
\eqref{eq:affine-ball-metric},
\[
    T_1\leq T_2\leq
       \left(1+\frac{\varepsilon}{c(n+1)}\right)T_1.
\]
Thus \cite[(1.1)--(1.2), Theorem~1.1]{ChauLee2020}
with reference metric $T_1$ gives a solution $g_2$ of
\eqref{eq:main-flow} smooth up to $t=0$ and uniformly
equivalent to $T_1$ for a short time. In particular,
$g_2(t)$ is complete.

On the line $z=(\zeta,0,\ldots,0)$ both matrices are
diagonal and $(T_1)_{2\bar2}=c(n+1)/(1-|\zeta|^2)$.
Only this entry changes in $T_2$, so
\[
    \frac{\det T_2}{\det T_1}
       =1+\frac{\varepsilon(1-|\zeta|^2)}{c(n+1)}.
\]
At the origin $(T_2-T_1)_{1\bar1}=0$, whereas
\eqref{eq:main-flow} and \eqref{eq:ricci-density} give
\[
    \left.\partial_t(g_2-g_1)_{1\bar1}(t,0)\right|_{t=0}
      =\partial_1\partial_{\bar1}\log\frac{\det T_2}{\det T_1}(0)
      =-\frac{\varepsilon}{c(n+1)+\varepsilon}<0.
\]
Thus $(g_2-g_1)_{1\bar1}(t,0)<0$ for all sufficiently
small $t>0$.
\end{proof}

For comparison, we record the hypotheses of the
uniqueness theorem of Huang--Peng for instantaneously
complete Chern--Ricci flows with smooth initial data
\cite[Theorem~1.1 and (1.3)--(1.5)]{HuangPeng26}.
Their initial Hermitian metric $\omega_0$ and complete
Hermitian reference metric $\widehat\omega$ are K\"ahler
outside a compact set and satisfy
\[
    \Ric(\widehat\omega)\geq-K\widehat\omega,\qquad
    \omega_0\leq C\widehat\omega,\qquad
    \omega_0-s\Ric(\widehat\omega)+\ddbar u
       \geq\beta\widehat\omega
\]
for some $K\geq0$, $C\geq1$, $s,\beta>0$ and
$u\in C^\infty(M,\R)\cap L^\infty(M)$.
Two such flows on $[0,S]$ that are smooth up to time
zero with initial metric $\omega_0$ agree on
$[0,\min\{S,s\}]$.

Since $d\omega(t)=d\omega_0$ by \cite[(1.2)]{HuangPeng26},
a Chern--Ricci flow with K\"ahler initial metric remains
K\"ahler. In this case Theorem~\ref{thm:intro-uniqueness}
gives uniqueness throughout the common interval of
existence for every smooth K\"ahler initial metric.

We conclude with an application of
Theorem~\ref{thm:intro-uniqueness} to the Riemannian
Ricci flow on complex surfaces. It removes the
reference metric hypothesis and the corresponding time
restriction in \cite[Corollary~1.5]{HuangPeng26}.

\begin{corollary}\label{cor:hermitian-surface-uniqueness}
Let $(M,J)$ be a complex surface and $G_0$ a
K\"ahler metric on $(M,J)$. For $i=1,2$, let
$G_i(t)$ be a smooth solution of
\[
    \partial_tG_i(t)=-2\Ric_{\R}(G_i(t)),\qquad
    G_i(0)=G_0,\qquad 0\leq t<S_i.
\]
Suppose that $G_i(t)$ is Hermitian with respect to $J$
for every $t\in[0,S_i)$ and complete for every
$t\in(0,S_i)$. Then
\[
    G_1(t)=G_2(t)\qquad
    (0\leq t<\min\{S_1,S_2\}).
\]
\end{corollary}

\begin{proof}
Since $G_i(0)=G_0$ is K\"ahler, applying
\cite[Proposition~5.1]{HuangPeng26} on $[0,b]$ for
each $0<b<S_i$ shows that $G_i(t)$ is K\"ahler
throughout $[0,S_i)$. For real tangent vectors $V,W$
and $0\leq\tau<2S_i$, we set
\[
    \omega_i(\tau)(V,W)=G_i(\tau/2)(JV,W).
\]
By \eqref{eq:kahler-real-ricci},
\[
    \partial_\tau\omega_i(\tau)(V,W)
    =-\Ric_{\R}(G_i(\tau/2))(JV,W)
    =-\Ric(\omega_i(\tau))(V,W).
\]
Thus $\omega_i$ solves \eqref{eq:main-flow} and is
complete for $\tau>0$, since its associated Riemannian
metric is $G_i(\tau/2)$. Smoothness at $t=0$ gives
\[
    \omega_i(\tau)\longrightarrow G_0(J\cdot,\cdot)
    \quad\text{in }C^\infty_{\rm loc}(M)
    \qquad(\tau\downarrow0).
\]
Theorem~\ref{thm:intro-uniqueness} gives
$\omega_1(\tau)=\omega_2(\tau)$ for
$0<\tau<2\min\{S_1,S_2\}$. Hence
\[
    G_1(t)(V,W)=\omega_1(2t)(V,JW)
    =\omega_2(2t)(V,JW)=G_2(t)(V,W)
\]
for every $0<t<\min\{S_1,S_2\}$.
\end{proof}

\subsection{Lifespan and products}

For a projection $\pi$ onto a factor of a product, the
pullback of a current $T$ is given by
\begin{equation}\label{eq:projection-current}
    \langle\pi^*T,\zeta\rangle=\langle T,\pi_*\zeta\rangle,
\end{equation}
where $\pi_*\zeta$ is obtained by integrating the smooth
compactly supported test form $\zeta$ along the fibers.
In particular, pullback by $\pi$ preserves weak convergence
\cite[Chapter~I, \S2.C.2 and (2.20)]{DemaillyCADG}.

Let $\pi_i:\prod_{j=1}^s X_j\to X_i$ be the projections,
and let $h_i$ be a K\"ahler metric on $X_i$. We set
$d_i=\dim_\C X_i$, $d=\sum_i d_i$ and $h=\sum_i\pi_i^*h_i$.
In holomorphic coordinates on the factors, let $H_i$ denote
the Hermitian matrix of $h_i$. In the resulting coordinates
on the product, the matrix $H$ of $h$ satisfies
\[
 H=\operatorname{diag}(H_1\circ\pi_1,\ldots,H_s\circ\pi_s),
 \qquad \det H=\prod_{i=1}^s(\det H_i)\circ\pi_i.
\]
Applying $-\ddbar\log$ to the determinant identity as in
\eqref{eq:ricci-density}, and expanding $h^d$, we obtain
\begin{equation*}
 \tag{\theequation a}\label{eq:ricci-product}
 \Ric(h)=\sum_{i=1}^s\pi_i^*\Ric(h_i),\qquad
 \frac{h^d}{d!}=\bigwedge_{i=1}^s\pi_i^*
                     \left(\frac{h_i^{d_i}}{d_i!}\right).
\end{equation*}
Indeed, a nonzero term in $h^d$ must contain exactly $d_i$
copies of $\pi_i^*h_i$ for each $i$.

When the initial current is pulled back from one factor,
the geometry of the other factor can preclude existence
even for arbitrarily short times.

\begin{proposition}\label{p1:t:v3missing}
Let $N$ and $F$ be connected complex manifolds, where
$N$ may be a point and $m=\dim_{\C}F>0$. Suppose $F$
admits a complete K\"ahler metric $\xi$ satisfying
\[
    \Ric(\xi)\geq-K\xi,\qquad R_\xi\geq0
\]
for some $K\geq0$. Let $\pi_N:N\times F\to N$ be the
projection and $T_N$ a positive closed $(1,1)$-current
on $N$. For every $S>0$, the class $\mathcal S_S$ of
admissible viscosity subsolutions of \eqref{eq:intro-scalar}
on $(0,S)\times(N\times F)$ with initial current
$\pi_N^*T_N$ is empty.

In particular, no smooth K\"ahler solution of
\eqref{eq:main-flow} with weak initial current $\pi_N^*T_N$
satisfies \eqref{eq:weighted-scalar-condition}.
\end{proposition}

\begin{proof}
Suppose $U\in\mathcal S_S$ is finite at $(t_0,x_0)$.
We write $k=\dim_{\C}N$ and $n=k+m$. If $k>0$, we
choose a coordinate ball $B\Subset N$ containing
$\pi_N(x_0)$ such that $T_N=\ddbar\psi$ for a psh
function $\psi$ on a neighborhood of $\overline B$
\cite[Chapter~III, Proposition~1.19]{DemaillyCADG}.
The metric $b=\eta_{R_B}$ of \eqref{eq:affine-ball-metric}
in dimension $k$, with $R_B$ the coordinate radius of $B$,
is complete and satisfies $\Ric(b)=-b$.
If $k=0$, we have $T_N=0$ and take $B=N$, $\psi=0$
and $b=0$.

For the projections $\pi_B,\pi_F$ of $B\times F$ and
$0<\varepsilon\leq1$, we set
\[
    h_\varepsilon=\pi_B^*b+\varepsilon\pi_F^*\xi,\qquad
    \nu_\varepsilon=h_\varepsilon^n=\varepsilon^m\nu_1.
\]
The product metric is complete. By \eqref{eq:ricci-product},
\[
    \Ric(h_\varepsilon)=-\pi_B^*b+\pi_F^*\Ric(\xi)
       \geq-K_\varepsilon h_\varepsilon,\qquad
    K_\varepsilon=\max\{1,K/\varepsilon\}.
\]
In particular,
\begin{equation}\label{eq:product-background-trace}
    \tr_{h_\varepsilon}\theta_{\nu_\varepsilon}
      =k-\varepsilon^{-1}R_\xi\circ\pi_F\leq k.
\end{equation}

On $B\times F$, we use the representation
$(0,\psi\circ\pi_B)$ of $\pi_N^*T_N$. By
Lemma~\ref{v5:lem:bott} and \eqref{eq:scalar-gauge-change},
the representatives $U_\varepsilon$ of the restriction of $U$
for the volume forms $\nu_\varepsilon$ satisfy
\begin{equation}\label{eq:product-volume-change}
    U_\varepsilon=U_1-mt\log\varepsilon.
\end{equation}
They are finite at $(t_0,x_0)$.

We fix $t_0<S'<S$, choose $C>1+kS'/n$ and set
$A=\sup_B\psi$ and $v=U_\varepsilon-A-nt\log C$.
If $p$ touches $v$ from above at a finite value with
$0<t\leq S'$, then $q=p+A+nt\log C$ touches
$U_\varepsilon$ from above. By \eqref{eq:scalar-test-change}
and \eqref{eq:flat-upper-test},
\[
    G=t\theta_{\nu_\varepsilon}+\ddbar q>0,\qquad
    G^n\geq e^{q_t}\nu_\varepsilon.
\]
Both inequalities hold also for a past upper test $p$.
Indeed, in a chart with $\nu_\varepsilon=e^{b_{\nu_\varepsilon}}dV_{\rm E}$,
$q+tb_{\nu_\varepsilon}$ is then a past upper test for
$U_\varepsilon+tb_{\nu_\varepsilon}$, so
Lemma~\ref{lem:past-upper-test} applies.
Since $q_t=p_t+n\log C$ and $\ddbar p=\ddbar q$,
\eqref{eq:trace-determinant} and \eqref{eq:product-background-trace}
give
\begin{equation}\label{eq:product-test-inequality}
    \begin{aligned}
    \Delta_{h_\varepsilon}p
    &=\tr_{h_\varepsilon}G-t\tr_{h_\varepsilon}\theta_{\nu_\varepsilon}\\
    &\geq nCe^{p_t/n}-kt
    \geq nC(e^{p_t/n}-1).
    \end{aligned}
\end{equation}
Moreover, \eqref{eq:intro-upper-trace} gives
\begin{equation}\label{eq:product-upper-initial}
    \limsup_{\substack{t\downarrow0\\y\to x}}v(t,y)
    \leq\psi(\pi_B(x))-A\leq0.
\end{equation}

For fixed $\varepsilon$, we abbreviate $h=h_\varepsilon$.
Let $r=d_h(o,\cdot)$ for $o\in B\times F$ and
$\chi_R=\chi(r/R)$, with $\chi$ as in
\eqref{eq:distance-cutoff} and $R>1$.
By Hopf--Rinow \cite[Theorem~6.19 and Corollary~6.21]{LeeRiemannian2018},
$\chi_R$ has compact support.

At a point $x$ with $r(x)=\ell\geq R$, let
$\gamma:[0,\ell]\to B\times F$ be a unit-speed minimizing
$h_{\R}$-geodesic from $o$ to $x$. In the variation of
$\gamma$ in the proof of Lemma~\ref{lem:dist}, we use
a parallel orthonormal frame with $E_{2n}=\dot\gamma$.
We take the transverse fields $fE_i$, $i<2n$, with
$f(s)=\max\{0,s-\ell+1\}$ and retain the longitudinal
field $(s/\ell)\dot\gamma$. For $Y\in T_x(B\times F)$ near $0$, the resulting curve
$\gamma_Y$ joins $o$ to $\exp_x^{h_{\R}}Y$. We set
\[
    \widetilde r(\exp_x^{h_{\R}}Y)
    =\int_0^{\ell-1}|\partial_s\gamma_Y|_{h_{\R}}\,ds
     +\int_{\ell-1}^{\ell}|\partial_s\gamma_Y|_{h_{\R}}\,ds.
\]
On each of $[0,\ell-1]$ and $[\ell-1,\ell]$,
$\partial_s\gamma_Y$ depends smoothly on $(s,Y)$,
with the derivative at $\ell-1$ taken from the
corresponding side. Since $|\partial_s\gamma_0|_{h_{\R}}=1$,
compactness gives $|\partial_s\gamma_Y|_{h_{\R}}\geq1/2$
on both intervals for all sufficiently small $Y$.
Thus $\widetilde r$ is smooth near $x$, with
$\widetilde r\geq r$ and $\widetilde r(x)=\ell=r(x)$.

At $x$, the first variation formula
\cite[Theorem~6.3]{LeeRiemannian2018} gives
$|d\widetilde r|_{h_{\R}}=1$.
By \eqref{eq:kahler-real-ricci},
$\Ric_{\R}(h_{\R})\geq-K_\varepsilon h_{\R}$.
Tracing \eqref{eq:distance-speed-variation} and using
\eqref{eq:real-complex-factors}, we obtain
\[
    2\Delta_h\widetilde r
    \leq\int_{\ell-1}^{\ell}
       \bigl(2n-1+K_\varepsilon f(s)^2\bigr)\,ds
    =2n-1+\frac{K_\varepsilon}{3}.
\]
Where $\chi_R>0$, we take
$\widetilde\chi_R=\chi(\widetilde r/R)$ if $r\geq R$,
and $\widetilde\chi_R=1$ locally if $r<R$.
Since $\chi$ is nonincreasing, $\widetilde\chi_R$ is
a local lower support of $\chi_R$. For $r\geq R$,
\eqref{eq:real-complex-factors} and
\eqref{eq:parabolic-product-chain} give at $x$
\[
    \Delta_h\widetilde\chi_R
    =\frac{\chi'(r/R)}R\Delta_h\widetilde r
       +\frac{\chi''(r/R)}{2R^2},\qquad
    \Gamma_h(\widetilde\chi_R)=\frac{\chi'(r/R)^2}{2R^2}.
\]
Since $\chi'\leq0$ and $(\chi')^2\leq C_0\chi$ for some
$C_0>0$, the bound on $\Delta_h\widetilde r$ gives
in both cases
\begin{equation}\label{eq:product-cutoff}
    -\Delta_h\widetilde\chi_R+
    2\frac{\Gamma_h(\widetilde\chi_R)}{\widetilde\chi_R}
    \leq C_\varepsilon(R^{-1}+R^{-2}),
\end{equation}
where $C_\varepsilon$ is independent of $R$.

By \eqref{eq:product-upper-initial}, the function
$e^{-t}\chi_Rv_+$ extends upper semicontinuously by
zero at $t=0$. Its spatial support lies in the closed
$h$-ball of radius $2R$ about $o$. Hence it attains
its maximum $M_R$ on $[0,S']\times B\times F$.
If $M_R>0$, the maximum occurs at some $(t_*,x_*)$ with
$t_*>0$ and $\chi_R(x_*)>0$.
Since $\widetilde\chi_R\leq\chi_R$ with equality at $x_*$,
\[
    p=\frac{M_Re^t}{\widetilde\chi_R}
\]
touches $v$ from above relative to $t\leq t_*$.
At this point $p_t=v>0$. By \eqref{eq:product-test-inequality},
\eqref{eq:parabolic-product-chain} and \eqref{eq:product-cutoff},
\[
\begin{aligned}
    nC(e^{v/n}-1)
    &\leq\Delta_h p\\
    &=\frac{v}{\widetilde\chi_R}
       \left(-\Delta_h\widetilde\chi_R+
       2\frac{\Gamma_h(\widetilde\chi_R)}{\widetilde\chi_R}\right)
    \leq\frac{v}{\widetilde\chi_R}C_\varepsilon(R^{-1}+R^{-2}).
\end{aligned}
\]
Since $e^{v/n}-1\geq v^2/(2n^2)$ for $v>0$, we obtain
\[
    M_R\leq\frac{2nC_\varepsilon}{C}(R^{-1}+R^{-2}).
\]
The bound also holds when $M_R=0$. Letting $R\to\infty$
at fixed $\varepsilon$ gives $v\leq0$. Hence
\eqref{eq:product-volume-change} yields
\[
    U_1(t_0,x_0)-mt_0\log\varepsilon
       \leq A+nt_0\log C.
\]
As $\varepsilon\downarrow0$ the left side tends to
$+\infty$, a contradiction.

A smooth solution of \eqref{eq:main-flow} as in the
second assertion would give, by Lemma~\ref{p1:l:v3localgauge},
a smooth solution of \eqref{eq:intro-scalar} satisfying
\eqref{eq:intro-upper-trace}. At a contact from above,
\eqref{eq:flat-upper-test} holds as in the proof of
Proposition~\ref{v4:prop:lelong}, contradicting
$\mathcal S_S=\varnothing$.
\end{proof}

For a positive closed $(1,1)$-current $T$ on a connected
complex manifold $M$, we denote by $S_{\max}(M,T)$ the supremum of the times
$S>0$ for which there is an instantaneously complete
solution of \eqref{eq:main-flow} on $(0,S)$ satisfying
\eqref{eq:intro-trace}. We set $S_{\max}(M,T)=0$ if
there is no such solution.

If $S_{\max}(M,T)>0$, each $t\in(0,S_{\max}(M,T))$
belongs to such an interval $(0,S)$. By
Theorem~\ref{v4:thm:comparison}, the solutions agree
on overlaps. They therefore define a unique maximal
instantaneously complete solution on $(0,S_{\max}(M,T))$
with weak initial current $T$.

\begin{proposition}\label{v9:prop:lifespan}
For every connected unramified holomorphic covering $\pi:N\to M$
and every $\lambda>0$,
\[
    S_{\max}(N,\pi^*T)=S_{\max}(M,T),\qquad
    S_{\max}(M,\lambda T)=\lambda S_{\max}(M,T).
\]
\end{proposition}

\begin{proof}
A K\"ahler metric is complete if and only if its
pullback by $\pi$ is complete
\cite[Corollary~6.24]{LeeRiemannian2018}.
Since \eqref{eq:main-flow} and \eqref{eq:intro-trace}
pull back under local biholomorphisms, every interval
of existence on $M$ is also one on $N$.

Conversely, let $h(t)$ be an instantaneously complete
solution of \eqref{eq:main-flow} on $N$ with weak initial
current $\pi^*T$. We use the two projections
$p_1,p_2:P\to N$ of the fiber product
\[
    P=N\times_M N
     =\{(x,y)\in N\times N:\pi(x)=\pi(y)\}.
\]
Each point of $M$ has a coordinate ball $B$ for which
\[
    \pi^{-1}(B)=\bigsqcup_{\alpha\in I}V_\alpha,\qquad
    \sigma_\alpha=(\pi|_{V_\alpha})^{-1}:B\longrightarrow V_\alpha,
\]
where the $V_\alpha$ are open and each restriction is
biholomorphic. Over $B$, the maps
\[
    \sigma_{\alpha\beta}=(\sigma_\alpha,\sigma_\beta):
    B\longrightarrow P,\qquad \alpha,\beta\in I,
\]
parametrize disjoint open subsets of $P$ mapped
biholomorphically by $p_1$ onto $V_\alpha$ and by $p_2$
onto $V_\beta$. For each connected component $Q$ of $P$,
$p_i(Q)$ therefore contains every $V_\alpha$ it meets.
Thus $p_i(Q)$ is open and closed in $N$, so
$p_i|_Q:Q\to N$ is a covering for $i=1,2$.

By \cite[Corollary~6.24]{LeeRiemannian2018}, the solutions
$p_i^*h(t)$ of \eqref{eq:main-flow} are complete on $Q$.
Their weak initial currents agree, since
\[
    p_1^*\pi^*T=(\pi\circ p_1)^*T
              =(\pi\circ p_2)^*T=p_2^*\pi^*T.
\]
Theorem~\ref{v4:thm:comparison} gives $p_1^*h(t)=p_2^*h(t)$
on every $Q$. Consequently, on $B$,
\[
    \sigma_\alpha^*h(t)
    =\sigma_{\alpha\beta}^*p_1^*h(t)
    =\sigma_{\alpha\beta}^*p_2^*h(t)
    =\sigma_\beta^*h(t).
\]
Hence $g(t)|_B=\sigma_\alpha^*h(t)$ defines a solution
of \eqref{eq:main-flow} on $M$ with $\pi^*g(t)=h(t)$ and
\[
    g(t)|_B\rightharpoonup\sigma_\alpha^*\pi^*T=T|_B
    \qquad(t\downarrow0).
\]
Completeness follows from \cite[Corollary~6.24]{LeeRiemannian2018}.

Finally, \eqref{eq:parabolic-scaling} takes a solution
from $T$ on $(0,S)$ to one from $\lambda T$ on
$(0,\lambda S)$ and preserves completeness.
Rescaling by $1/\lambda$ gives the inverse correspondence.
Taking suprema gives both equalities.
\end{proof}

For a smooth positive volume form $\mu$, let
$S_{\rm BC}(M,T)$ be the supremum of all $S>0$ such that
$[T]_{\rm BC}+t[\theta_\mu]_{\rm BC}$ contains a K\"ahler
metric for every $0<t<S$, with value zero if the set is
empty. This definition is independent of $\mu$, since
\eqref{eq:scalar-gauge-change} gives
\[
    \theta_{\widehat\mu}-\theta_\mu
       =\ddbar\log(\widehat\mu/\mu).
\]
For an instantaneously complete solution of
\eqref{eq:main-flow}, \eqref{eq:scalar-lower} implies
\eqref{eq:weighted-scalar-condition}. Thus
\eqref{eq:class-evolution} gives
\begin{equation}\label{eq:cohomological-lifespan}
    S_{\max}(M,T)\leq S_{\rm BC}(M,T).
\end{equation}
On a compact manifold, the evolving K\"ahler class
determines the maximal existence time from a smooth
K\"ahler metric \cite[Theorem~3.1]{TosattiKAWA2018}.

For $T=\ddbar(L\log(1+|z|^2))$ on $\C^n$, $L>0$,
the inequality in \eqref{eq:cohomological-lifespan} is strict.
Indeed, Corollary~\ref{cor:affine-lifespan} gives
$S_{\max}(\C^n,T)=L/n$, whereas $S_{\rm BC}(\C^n,T)=\infty$
since $g_{\mathrm{Euc}}$ represents the class in
\eqref{eq:class-evolution} for every $t>0$
by Proposition~\ref{prop:affine-lifespan-obstruction}.

For $M=\prod_{i=1}^m M_i$ with projections $\pi_i:M\to M_i$
and positive closed $(1,1)$-currents $T_i$ on $M_i$, let
$T=\sum_i\pi_i^*T_i$. Then
\begin{equation}\label{eq:product-lifespan}
    S_{\max}(M,T)\geq\min_{1\leq i\leq m}S_{\max}(M_i,T_i).
\end{equation}
It suffices to consider a positive minimum. If $g_i(t)$
is the maximal instantaneously complete solution of
\eqref{eq:main-flow} from $T_i$, we set $g(t)=\sum_i\pi_i^*g_i(t)$
on the common interval. By \eqref{eq:ricci-product},
\[
 \partial_tg(t)=-\sum_i\pi_i^*\Ric(g_i(t))=-\Ric(g(t)).
\]
The metric $g(t)$ is complete since Cauchy
sequences converge componentwise, and its weak initial
current is $T$ by \eqref{eq:projection-current}.
Theorem~\ref{v4:thm:comparison} identifies any other
instantaneously complete solution from $T$ with $g(t)$
on their common interval.

For Riemann surfaces, Topping and Yin proved existence
for nonzero nonatomic Radon measures
\cite[Theorem~1.2]{ToppingYinSmoothingMeasures2024}
and subsequently determined the maximal existence time
and proved uniqueness, allowing also the zero measure
\cite[Theorem~1.1]{ToppingYinUniquenessMeasures}.
We use the formulation of Peachey and Topping
\cite[Theorem~1.3]{ToppingPeachey2025} to prove equality
in \eqref{eq:product-lifespan} for products of surfaces.

\begin{proposition}\label{v3:prop:products}
Let $M=\prod_{i=1}^m\Sigma_i$ be a product of connected
Riemann surfaces and $T=\sum_i\pi_i^*T_i$, where each
$T_i$ is a nonatomic nonnegative Radon measure on
$\Sigma_i$, regarded as a $(1,1)$-current. For the lift
$\widetilde T_i$ to the universal cover $\widetilde\Sigma_i$,
we set
\[
    L_i=
    \begin{cases}
        \infty,&\widetilde\Sigma_i\cong\D,\\[2pt]
        \displaystyle\frac{\widetilde T_i(\widetilde\Sigma_i)}
             {2\pi},&\widetilde\Sigma_i\cong\C,\\[8pt]
        \displaystyle\frac{\widetilde T_i(\widetilde\Sigma_i)}
             {4\pi},&\widetilde\Sigma_i\cong\mathbb P^1.
    \end{cases}
\]
Then $S_{\max}(M,T)=\min_i L_i$. If this minimum is
positive, the maximal instantaneously complete solution
of \eqref{eq:main-flow} from $T$ is the product of the
corresponding solutions on the factors.
\end{proposition}

\begin{proof}
On a Riemann surface a conformal metric is K\"ahler
and its area form is the K\"ahler form by
\eqref{eq:metric-conventions}. For positive measures,
convergence against smooth compactly supported functions
implies convergence against continuous compactly supported
functions. Indeed, a smooth cutoff bounds the masses on
each compact set uniformly near time zero, and uniform
approximation then gives the assertion.
By \eqref{eq:real-metric-evolution}, $g_{\R}(2\tau)$
solves the Riemannian Ricci flow equation in time
$\tau=t/2$. Thus
\cite[Theorem~1.3]{ToppingPeachey2025} gives
$S_{\max}(\Sigma_i,T_i)=L_i$.

Let $L=\min_i L_i$. If $L=0$, some $T_i$ vanishes and
$\widetilde\Sigma_i$ is $\C$ or $\mathbb P^1$.
Writing $N=\prod_{j\ne i}\Sigma_j$, with an empty
product understood as a point, we pass to the covering
$N\times\widetilde\Sigma_i\to M$ by
Proposition~\ref{v9:prop:lifespan}. The lifted current
is pulled back from $N$. The flat metric on $\C$ and
the Fubini--Study metric $\omega$ on $\mathbb P^1$ are
complete with nonnegative Ricci curvature. Indeed, in the
affine chart $\omega=\ddbar\log(1+|z|^2)$, so
$\Ric(\omega)=2\omega$ by \eqref{eq:ricci-density}. Hence
Proposition~\ref{p1:t:v3missing} and \eqref{eq:scalar-lower}
give $S_{\max}(M,T)=0$.

If $L>0$, the product solution exists on $(0,L)$ by
\eqref{eq:product-lifespan} and is unique there by
Theorem~\ref{v4:thm:comparison}. This settles $L=\infty$.
For $0<L<\infty$, we choose $i$ with $L_i=L$.
The measure $T_i$ has finite mass since its lift does.
By the area formula in \cite[Theorem~1.3]{ToppingPeachey2025},
\[
    \int_{\Sigma_i}g_i(t)
       =(1-t/L)T_i(\Sigma_i)\longrightarrow0
       \qquad(t\uparrow L).
\]
Fixing the other coordinates gives an embedding
$\iota:\Sigma_i\to M$. If an instantaneously complete
solution $g(t)$ of \eqref{eq:main-flow} from $T$ existed
on a longer interval, then $\iota^*g(t)=g_i(t)$ for
$0<t<L$ by Theorem~\ref{v4:thm:comparison}.
For any relatively compact
coordinate disc $D\Subset\Sigma_i$, smoothness at $L$
would give
\[
    0<\int_D\iota^*g(L)
      =\lim_{t\uparrow L}\int_D g_i(t)
      \leq\lim_{t\uparrow L}\int_{\Sigma_i}g_i(t)=0,
\]
a contradiction.
\end{proof}

For the initial metric in Example~\ref{ex:affine-finite-lifespan},
we combine the existence theorem of Chau, Li and Shen
\cite[Theorem~1.1]{ChauLiShen2018} with
Proposition~\ref{prop:affine-lifespan-obstruction}
and Lemma~\ref{v5:lem:local-compare}.

\begin{corollary}\label{cor:affine-lifespan}
Let $\psi(z)=L\log(1+|z|^2)$ on $\C^n$, where $L>0$,
and let $T=\ddbar\psi$. Then $S_{\max}(\C^n,T)=L/n$.
For $\alpha=0$ and $\nu=dV_{\rm E}$, the maximal open time
interval for the envelope \eqref{eq:parabolic-envelope} is
$(0,L/n)$. On this interval $U_{L/n}$ is smooth and
$g_T(t)=\ddbar U_{L/n}(t)$ is an instantaneously complete
solution of \eqref{eq:main-flow}. Moreover,
\[
    U_{L/n}(t)\longrightarrow\psi,\qquad
    g_T(t)\longrightarrow T
    \quad\text{in }C^\infty_{\rm loc}(\C^n)
    \quad(t\downarrow0).
\]
Every smooth K\"ahler solution of \eqref{eq:main-flow}
on $(0,S)$ converging to $T$ in $C^\infty_{\rm loc}(\C^n)$
as $t\downarrow0$ satisfies $S\leq L/n$.
\end{corollary}

\begin{proof}
We identify $\C^n$ with $X\setminus D$, where
$X=\mathbb P^n$ and $D=\{Z_0=0\}$. Let $\omega_{\rm FS}$
be the Fubini--Study metric with potential $\log(1+|z|^2)$
on the chart $z^j=Z_j/Z_0$. In
\cite[Theorem~1.1]{ChauLiShen2018} we take
$\eta=L\omega_{\rm FS}$ and $\varphi_0=0$.
Then $\omega_0=\eta|_{X\setminus D}=T$, so
\cite[(1.5)]{ChauLiShen2018} holds with $c=1$.

We compute the class in \cite[(1.2)]{ChauLiShen2018}
using the curvature forms in
\cite[Definition~2.1 and Assumption~1]{ChauLiShen2018}.
Let $\Omega=\omega_{\rm FS}^n$ and let $h$ be the
Hermitian metric on $\mathcal O(D)=\mathcal O(1)$ with
$|Z_0|_h^2=e^{-A}(1+|z|^2)^{-1}$ on $X\setminus D$,
where $A>0$.
Here $\Ric(\Omega)=-\ddbar\log\Omega$.
By the determinant formula in Example~\ref{ex:affine-finite-lifespan}
and \eqref{eq:ricci-density},
\[
    -\Ric(\Omega)=-(n+1)\omega_{\rm FS},\qquad
    \Theta_h=-\ddbar\log|Z_0|_h^2=\omega_{\rm FS}
    \quad\text{on }X\setminus D.
\]
Both curvature forms extend smoothly across $D$ and are
independent of $A$. Thus
\[
    \bigl[\eta+t(-\Ric(\Omega)+\Theta_h)\bigr]
       =(L-nt)[\omega_{\rm FS}]\quad\text{on }X.
\]
This class is K\"ahler for $0\leq t<L/n$.
For $t\geq L/n$ its integral over a projective line is
nonpositive. Hence $T_{[\omega_0]}=L/n$ in
\cite[(1.2)]{ChauLiShen2018}.

By \cite[Theorem~1.1 and \S3.1, p.~323]{ChauLiShen2018},
there is a smooth solution $g(t)$ of \eqref{eq:main-flow}
on $[0,L/n)\times\C^n$ with $g(0)=T$.
By \cite[(1.6) and \S2.1]{ChauLiShen2018}, there is a
complete Carlson--Griffiths metric $\widehat\omega$ such that
$g(t)\geq c_1(t)\widehat\omega$ with $c_1(t)>0$ for each
$0<t<L/n$. Hence $g(t)$ is complete and
$S_{\max}(\C^n,T)\geq L/n$. The opposite inequality follows
from Proposition~\ref{prop:affine-lifespan-obstruction}.

For $n=1$ the formula for $S_{\max}$ also follows from
Proposition~\ref{v3:prop:products}, since
\eqref{eq:euclidean-volume-convention} gives
\[
    \int_{\C}T
    =4\pi L\int_0^\infty\frac{r\,dr}{(1+r^2)^2}=2\pi L.
\]
For any smooth K\"ahler solution $k(t)$ of \eqref{eq:main-flow}
on $(0,S)$ with $k(t)\to T$ in $C^\infty_{\rm loc}(\C^n)$
as $t\downarrow0$, we set
\[
    U_k(t)=\psi+\int_0^t\log\frac{k(r)^n}{dV_{\rm E}}\,dr.
\]
Since $T>0$,
\[
    \log\frac{k(r)^n}{dV_{\rm E}}
    \longrightarrow \log\frac{T^n}{dV_{\rm E}}
    \quad\text{in }C^\infty_{\rm loc}(\C^n)
    \quad(r\downarrow0).
\]
Integrating \eqref{eq:main-flow} and using
\eqref{eq:ricci-density} gives $\ddbar U_k(t)=k(t)$.
Thus $U_k$ solves \eqref{eq:intro-scalar} and
$U_k(t)\to\psi$ in $C^\infty_{\rm loc}(\C^n)$ as $t\downarrow0$.
If $q$ touches $U_k$ from above, then
$q_t=\partial_t U_k$ and $H(q)\geq H(U_k)>0$.
Hence \eqref{eq:flat-upper-test} and \eqref{eq:intro-upper-trace}
give $U_k\in\mathcal S_S$.

For $S>L/n$, Proposition~\ref{prop:affine-lifespan-obstruction}
gives $v(t,\cdot)\equiv-\infty$ for all $v\in\mathcal S_S$
and $L/n<t<S$. Since $U_k$ is finite, we must have $S\leq L/n$.
For $S>L/n$ the hypothesis preceding
\eqref{eq:parabolic-envelope} also fails.

For the complete solution $g$ on $(0,L/n)$,
Lemma~\ref{v5:lem:local-compare} with $\alpha'=\alpha=0$
and $s=t$ in \eqref{eq:viscosity-two-time} gives
$v(t)\leq U_g(t)$ for every $v\in\mathcal S_{L/n}$.
Since $U_g\in\mathcal S_{L/n}$ is continuous,
\eqref{eq:parabolic-envelope} gives $U_{L/n}=U_g$ and
$g_T(t)=g(t)$.
\end{proof}

\subsection{The zero current and K\"ahler--Einstein metrics}

\begin{proof}[Proof of Corollary~\ref{cor:intro-zero}]
If $\eta$ is complete and $\Ric(\eta)=-\eta$, then
$g(t)=t\eta$ is an instantaneously complete solution of
\eqref{eq:main-flow} with weak initial current zero by
\eqref{eq:stationary-homothety}.

Conversely, let $g(t)$ be such a solution on $(0,S)$.
For $s,t\in(0,S)$ we set $\lambda=t/s$. The solution
$g_\lambda$ in \eqref{eq:parabolic-scaling} is complete
on $(0,\lambda S)$ and has the same weak initial current.
Since $t=\lambda s<\lambda S$, Theorem~\ref{v4:thm:comparison}
gives
\[
    g(t)=g_\lambda(t)=\frac{t}{s}g(s).
\]
Thus $\eta=t^{-1}g(t)$ is independent of $t$ and complete.
By \eqref{eq:main-flow} and \eqref{eq:ricci-density},
\[
    \eta=\partial_t g(t)=-\Ric(t\eta)=-\Ric(\eta).
\]
The formula $g(t)=t\eta$ extends the solution to all
$t>0$, uniquely by Theorem~\ref{v4:thm:comparison}.
\end{proof}

In particular, $S_{\max}(M,0)\in\{0,\infty\}$, with
$S_{\max}(M,0)=\infty$ precisely when $M$ admits a complete
K\"ahler metric $\eta$ satisfying $\Ric(\eta)=-\eta$.

\begin{remark}\label{rem:nonnegative-einstein}
Suppose $h(s)$ is a solution of \eqref{eq:main-flow}
on $M$ for $-\infty<s<0$, complete at each time.
Then $\mathcal A_\nu=\varnothing$ for every smooth
positive volume form $\nu$ on $M$.

Indeed, suppose $\varphi\in\mathcal A_\nu$ is a stationary
viscosity subsolution of \eqref{eq:stationary}. We choose
$x\in M$ with $\varphi(x)>-\infty$. For $s_0<0$ and
$A>0$, the time translate
\[
    g_A(t)=h(s_0-A+t),\qquad 0<t<A-s_0,
\]
is an instantaneously complete solution of \eqref{eq:main-flow}.
Applying \eqref{eq:stationary-volume-lower} at $t=A$ gives
\[
    \frac{h(s_0)^n}{\nu}(x)
    =\frac{g_A(A)^n}{\nu}(x)\geq A^n e^{\varphi(x)},
\]
which is impossible as $A\to\infty$.

Consequently $S_{\max}(M,0)=0$. Otherwise,
Corollary~\ref{cor:intro-zero} would give a complete
metric $b$ with $\Ric(b)=-b$. For $\nu=b^n$,
\eqref{eq:ricci-density} gives $\theta_\nu=b$,
so $\varphi=0$ solves \eqref{eq:stationary} and belongs
to $\mathcal A_\nu$ by \eqref{eq:stationary-upper-test}.

In particular, if $\eta$ is a complete K\"ahler metric
with $\Ric(\eta)=\lambda\eta$ and $\lambda\geq0$, then
\[
    h(s)=(1-\lambda s)\eta,\qquad s<0,
\]
is a complete ancient solution of \eqref{eq:main-flow}
by \eqref{eq:ricci-density}. Hence $S_{\max}(M,0)=0$.

If $\lambda>0$, then \eqref{eq:kahler-real-ricci} gives
$\Ric_{\R}(\eta_{\R})=\lambda\eta_{\R}$. Thus $M$ is
compact by the Bonnet--Myers theorem
\cite[Theorem~12.24]{LeeRiemannian2018}.
For any smooth solution $g(t)$ of \eqref{eq:main-flow}
on $(0,S)$ with weak initial current $T$,
\eqref{eq:theta-class}, \eqref{eq:ricci-density} and
\eqref{eq:de-rham-class-evolution} give
\[
    [g(t)]=[T]-2\pi t c_1(M)=[T]-\lambda t[\eta].
\]
Pairing with $[\eta]^{n-1}$ yields
\[
    0<\int_M g(t)\wedge\eta^{n-1}
      =\int_M T\wedge\eta^{n-1}-\lambda t\int_M\eta^n.
\]
Since this holds for every $0<t<S$, we obtain
\[
    S\leq\frac{\int_M T\wedge\eta^{n-1}}
                   {\lambda\int_M\eta^n}.
\]
\end{remark}

\begin{remark}\label{v4:cor:compact}
Let $M$ be compact K\"ahler and $T$ a positive closed
$(1,1)$-current on $M$ with vanishing Lelong numbers.
We denote by $\mathcal K_M\subset H^{1,1}(M,\R)$ the
K\"ahler cone and set $\beta_t=[T]-2\pi t c_1(M)$.
By Lemma~\ref{v5:lem:bott}, \eqref{eq:theta-class} and
the $\partial\bar\partial$-lemma
\cite[Chapter~VI, Lemma~8.6]{DemaillyCADG},
$[T]_{\rm BC}+t[\theta_\mu]_{\rm BC}$ contains a K\"ahler
form if and only if $\beta_t\in\mathcal K_M$.

A class is nef if it belongs to $\overline{\mathcal K_M}$.
The cone $\mathcal K_M$ is convex and open, since
positivity persists under small perturbations in a fixed
basis of smooth closed real $(1,1)$-forms representing
cohomology classes. If $\beta\in\mathcal K_M$ and
$\gamma_j\in\mathcal K_M$ tend to $\gamma$, then
$\beta+\gamma-\gamma_j\in\mathcal K_M$ for large $j$.
Adding $\gamma_j$ gives
\[
    \mathcal K_M+\overline{\mathcal K_M}\subset\mathcal K_M.
\]

Suppose $[T]\in\mathcal K_M$. We claim that
\begin{equation}\label{eq:compact-lifespan}
    S_{\max}(M,T)=S_{\rm BC}(M,T)
       =\sup\{t>0:\beta_t\in\mathcal K_M\}.
\end{equation}
With zero twist, Guedj--Zeriahi
\cite[\S1.1 and Theorem~A]{GuedjZeriahiRegularizing2017}
give a smooth solution $\omega(s)$ for small $s>0$ with
weak initial current $T$. Their convention
$dd^c=(\ii/\pi)\partial\bar\partial$ gives
$\partial_s\omega=-\pi^{-1}\Ric(\omega)$ in our notation.
Hence $g(t)=\omega(\pi t)$ solves \eqref{eq:main-flow}
and $[g(t)]=\beta_t$ by \eqref{eq:de-rham-class-evolution}.

For $a>0$ in this initial interval, the solution starting
from $g(a)$ at time $a$ has maximal forward endpoint
\[
 \sup\{t>a:[g(a)]-2\pi(t-a)c_1(M)\in\mathcal K_M\}
 =\sup\{t>0:\beta_t\in\mathcal K_M\}
\]
by \cite[Theorem~3.1]{TosattiKAWA2018} and convexity of
$\mathcal K_M$. By Theorem~\ref{v4:thm:comparison} applied
after translation of time, the two solutions agree wherever
both are defined. Since $M$ is compact, the continued flow
is complete. Together with \eqref{eq:cohomological-lifespan}
this proves \eqref{eq:compact-lifespan}.

The supremum in \eqref{eq:compact-lifespan} is unchanged
if we allow $\beta_t$ to be nef. Indeed, if $\beta_\tau$
is nef for some $\tau>0$, then
\[
 \beta_t=(1-t/\tau)[T]+(t/\tau)\beta_\tau\in\mathcal K_M
 \qquad(0<t<\tau).
\]

If $c_1(M)$ is nef, then $S_{\max}(M,T)>0$ if and only
if $[T]\in\mathcal K_M$. Indeed, for any solution $g(t)$
of \eqref{eq:main-flow} from $T$,
\eqref{eq:de-rham-class-evolution} gives
\[
    [T]=[g(t)]+2\pi t c_1(M)\in\mathcal K_M.
\]
The converse follows from \eqref{eq:compact-lifespan}
and openness of $\mathcal K_M$.

Suppose now that $-c_1(M)\in\mathcal K_M$. We write
$T=\alpha+\ddbar\psi$ as in Lemma~\ref{v5:lem:bott}
and fix a K\"ahler form $\omega_0$ on $M$.
By \eqref{eq:lelong-normalization}, $\psi$ has vanishing
Lelong numbers. Theorem~2 of
\cite{BlockiKolodziej2007}, applied on $M$, gives
$\psi_j\in C^\infty(M)$ and $\varepsilon_j\downarrow0$,
$\varepsilon_j>0$, such that
\[
    \alpha+\ddbar\psi_j\geq-\varepsilon_j\omega_0.
\]
Thus $[T]+2\varepsilon_j[\omega_0]\in\mathcal K_M$,
so $[T]$ is nef and $\beta_t\in\mathcal K_M$ for all $t>0$.
Since $[T]$ is nef and $-c_1(M)$ is K\"ahler, the untwisted
case of \cite[Theorem~7.1]{GuedjZeriahiRegularizing2017}
gives, after the same change of time, a solution $g(t)$ of
\eqref{eq:main-flow} for small $t>0$ with weak initial
current $T$. For any $a>0$ in this interval,
\[
 [g(a)]-2\pi(t-a)c_1(M)=\beta_t\in\mathcal K_M
 \qquad(t\geq a).
\]
Thus \cite[Theorem~3.1]{TosattiKAWA2018} gives a smooth
continuation for all $t\geq a$, and
$S_{\max}(M,T)=S_{\rm BC}(M,T)=\infty$.

In particular, if $\Ric(\eta)=\lambda\eta$ for a
K\"ahler metric $\eta$ on $M$, then
$2\pi c_1(M)=\lambda[\eta]$ by \eqref{eq:theta-class}
and \eqref{eq:ricci-density}. For $\lambda\geq0$,
a smooth solution of \eqref{eq:main-flow} from $T$ exists
precisely when $[T]\in\mathcal K_M$. Its maximal lifespan
is finite for $\lambda>0$ by Remark~\ref{rem:nonnegative-einstein}
and infinite for $\lambda=0$ by \eqref{eq:compact-lifespan}.
For $\lambda<0$, every positive closed $(1,1)$-current
with vanishing Lelong numbers admits such a solution
for all positive times. In each case uniqueness follows
from Theorem~\ref{v4:thm:comparison}.
\end{remark}
\section{Weak Solutions of the K\"ahler--Ricci Flow}\label{sec:weak-evolution}

If \eqref{eq:stationary} admits a viscosity subsolution,
the parabolic envelope \eqref{eq:parabolic-envelope}
defines a canonical evolution $g_T(t)$ from every positive
closed $(1,1)$-current $T$ on $M$
(Theorem~\ref{v5:thm:perron}). When $T$ has vanishing
Lelong numbers, Theorem~\ref{v6:thm:measure} identifies
the nonpluripolar Monge--Amp\`ere measure of $g_T(t)$
for every $t>0$.

\subsection{Smooth approximation of positive closed currents}

\begin{lemma}\label{lem:local-current-approximation}
Let $T=\alpha+\ddbar\psi$ be a positive closed
$(1,1)$-current on a complex manifold $M$, represented
as in Lemma~\ref{v5:lem:bott}. Suppose $T$ has vanishing
Lelong numbers and let $b$ be a smooth positive Hermitian
form on $M$. For every open set $D\Subset M$ and every
sequence $\varepsilon_j\downarrow0$ of positive numbers,
there exist $\psi_j\in C^\infty(D)$ such that
\[
    \psi_j\downarrow\psi,\qquad
    \alpha+\ddbar\psi_j\geq-\varepsilon_j b
    \quad\text{on }D.
\]
Moreover, $\psi_j\to\psi$ in $L^p_{\rm loc}(D)$ for
every $1\leq p<\infty$, and
\begin{equation}\label{eq:approximation-upper-limit}
    \limsup_{\substack{j\to\infty\\y\to x}}\psi_j(y)
    \leq\psi(x),\qquad x\in D.
\end{equation}
\end{lemma}

\begin{proof}
By \eqref{eq:lelong-normalization}, the potential $\psi$
has vanishing Lelong numbers. The regularization theorem
of B{\l}ocki--Ko{\l}odziej
\cite[Theorem~2]{BlockiKolodziej2007} gives
$v_k\in C^\infty(D)$ and $\delta_k\downarrow0$ with
\[
    v_k\downarrow\psi,\qquad
    \alpha+\ddbar v_k\geq-\delta_k b.
\]
Writing $dd^c=c\,\ddbar$ with $c>0$ in that theorem,
we use $c\alpha$ as the background form and $cb$ as the
Hermitian form.
We choose $k_1<k_2<\cdots$ with
$\delta_{k_j}\leq\varepsilon_j$ and set $\psi_j=v_{k_j}$.

By \eqref{eq:zero-lelong-integrability} and local upper
boundedness, $\psi\in L^p_{\rm loc}(D)$ for every
$1\leq p<\infty$. Since
$0\leq\psi_j-\psi\leq\psi_1-\psi$ almost everywhere,
dominated convergence gives the asserted $L^p_{\rm loc}$
convergence. For each fixed $k$, monotonicity and
continuity of $\psi_k$ give
\[
    \limsup_{\substack{j\to\infty\\y\to x}}\psi_j(y)
    \leq\psi_k(x).
\]
Letting $k\to\infty$ gives \eqref{eq:approximation-upper-limit}.
\end{proof}

\begin{corollary}\label{cor:exhaustion-current-approximation}
Let $T=\alpha+\ddbar\psi$ and $b$ be as in
Lemma~\ref{lem:local-current-approximation}, and let
$D_j\Subset D_{j+1}$ be open sets exhausting $M$.
For every sequence $\varepsilon_j\downarrow0$ of
positive numbers there exist $\psi_j\in C^\infty(D_{j+1})$
such that
\[
\begin{aligned}
    \alpha+\ddbar\psi_j&\geq-\varepsilon_j b,\qquad
    \psi_j\geq\psi+2^{-j} &&\text{on }D_{j+1},\\
    \psi_{j+1}&\leq\psi_j &&\text{on }\overline D_j.
\end{aligned}
\]
For each $i$, the sequence $(\psi_j)_{j\geq i}$ decreases
pointwise to $\psi$ on $\overline D_i$ and converges
to $\psi$ in $L^p(D_i,b^n)$ for every $1\leq p<\infty$.
In particular, \eqref{eq:approximation-upper-limit} holds
for every $x\in M$.
\end{corollary}

\begin{proof}
For each $j\geq1$, Lemma~\ref{lem:local-current-approximation}
on $D_{j+1}$ with errors $2^{-k}\varepsilon_j$ gives
$\phi_{j,k}\in C^\infty(D_{j+1})$ satisfying
\[
    \phi_{j,k}\downarrow\psi\quad(k\to\infty),\qquad
    \alpha+\ddbar\phi_{j,k}\geq-2^{-k}\varepsilon_j b.
\]
Starting with $k_1=1$, we choose $k_{j+1}>k_j$ so that
\begin{equation}\label{eq:exhaustion-approximation-choice}
    \phi_{j+1,k_{j+1}}+2^{-j-1}
    <\phi_{i,k_j}+2^{-j}
    \quad\text{on }\overline D_i,\qquad 1\leq i\leq j.
\end{equation}
For fixed $j$ and $1\leq i\leq j$, let
\[
    F_{i,k}=\{x\in\overline D_i:
    \phi_{j+1,k}(x)+2^{-j-1}\geq\phi_{i,k_j}(x)+2^{-j}\}.
\]
These sets are compact and $F_{i,k+1}\subseteq F_{i,k}$.
Since
\[
    \lim_{k\to\infty}\bigl(\phi_{j+1,k}(x)+2^{-j-1}\bigr)
    =\psi(x)+2^{-j-1}<\phi_{i,k_j}(x)+2^{-j}
    \qquad(x\in\overline D_i),
\]
we have $\bigcap_{k\geq1}F_{i,k}=\varnothing$.
By compactness, $F_{i,N_i}=\varnothing$ for some $N_i$.
Thus any $k_{j+1}>\max\{k_j,N_1,\ldots,N_j\}$ satisfies
\eqref{eq:exhaustion-approximation-choice}.

We set $\psi_j=\phi_{j,k_j}+2^{-j}$. On $D_{j+1}$,
\[
    \alpha+\ddbar\psi_j\geq-2^{-k_j}\varepsilon_j b
    \geq-\varepsilon_j b,\qquad
    \psi_j\geq\psi+2^{-j}.
\]
Taking $i=j$ in \eqref{eq:exhaustion-approximation-choice}
gives $\psi_{j+1}\leq\psi_j$ on $\overline D_j$.
For fixed $i$ and every $j\geq i$, the same inequality gives
\[
    \psi\leq\psi_{j+1}<\phi_{i,k_j}+2^{-j}
    \quad\text{on }\overline D_i.
\]
Hence, for every $x\in D_i$, \eqref{eq:approximation-upper-limit}
applied to $(\phi_{i,k})_k$ yields
\[
    \psi(x)\leq\lim_{j\to\infty}\psi_j(x)
    \leq\limsup_{\substack{j\to\infty\\y\to x}}\psi_j(y)
    \leq\limsup_{\substack{j\to\infty\\y\to x}}\phi_{i,k_j}(y)
    \leq\psi(x).
\]
Since $\bigcup_iD_i=M$, these equalities hold at every
$x\in M$. Finally, for $1\leq p<\infty$, Lemma~\ref{lem:local-current-approximation}
and $D_i\Subset D_{i+1}$ give
\[
    \|\psi_{j+1}-\psi\|_{L^p(D_i,b^n)}
    \leq\|\phi_{i,k_j}-\psi\|_{L^p(D_i,b^n)}
       +2^{-j}\left(\int_{D_i}b^n\right)^{1/p}
    \xrightarrow[j\to\infty]{}0.
\]
\end{proof}

\subsection{Complete scalar solutions on Stein domains}
\label{sec:fixed}
We will also use the following lemma in
Section~\ref{sec:smooth-existence}. The case of semipositive initial
data on a complete noncompact K\"ahler manifold is treated in
\cite[Theorem~1.4]{ChauLee2020}. In the noncompact case
we apply \cite[Theorem~1.1]{ChauLee2020} to the regularized
initial metrics. We derive the uniform bounds
\eqref{eq:fixed-equivalence} from the volume comparison
\eqref{eq:volume} and the weighted Schwarz inequality
\eqref{eq:weighted-schwarz-tensor}.

\begin{lemma}\label{lem:fixed-domain-existence}
Let $(D,h)$ be a connected complete K\"ahler manifold
of bounded curvature and $A$ a smooth closed real
$(1,1)$-form on $D$ with $0\leq A\leq h$. Suppose that
\begin{equation}\label{eq:fixed-positivity}
    -\Ric(h)+\ddbar f\geq ch
\end{equation}
for some $f\in C^\infty(D,\R)\cap L^\infty(D)$ and $c>0$.
There is a unique instantaneously complete solution $g$
of \eqref{eq:main-flow} on $(0,\infty)\times D$ with
weak initial current $A$. For some $C>0$ and
$p\in C^\infty((0,\infty)\times D)$ we have
\begin{equation}\label{eq:fixed-potential}
\begin{gathered}
    g(t)=A-t\Ric(h)+\ddbar p(t),\qquad
    \partial_t p=\log\frac{g^n}{h^n},\\
    p(t)\geq I(t)-Ct,\qquad
    \lim_{t\downarrow0}\|p(t)\|_{L^\infty(D)}=0,
\end{gathered}
\end{equation}
where $I$ is given by \eqref{eq:scalar-normalization}.

For $0<\varepsilon\leq1$, the complete solution
$g_\varepsilon$ of \eqref{eq:main-flow} with
$g_\varepsilon(0)=A+\varepsilon h$ exists for all $t\geq0$,
and
\[
    g_\varepsilon\longrightarrow g
    \quad\text{in }C^\infty_{\rm loc}((0,\infty)\times D)
    \quad(\varepsilon\downarrow0).
\]
For $0<a<S<\infty$ there is a constant $C_{a,S}\geq1$
independent of $\varepsilon$ such that, with $g_0=g$,
\begin{equation}\label{eq:fixed-equivalence}
    C_{a,S}^{-1}h\leq g_\varepsilon(t)\leq C_{a,S}h
    \qquad(a\leq t\leq S,\ 0\leq\varepsilon\leq1).
\end{equation}
\end{lemma}

\begin{proof}
For $0<\varepsilon\leq1$ we set $A_\varepsilon=A+\varepsilon h$.
If $D$ is noncompact, then
\[
    \varepsilon h\leq A_\varepsilon
    \leq 2h=(2/\varepsilon)(\varepsilon h).
\]
By \cite[(1.2), Theorem~1.1]{ChauLee2020} with reference
metric $\varepsilon h$, there is a complete solution
$g_\varepsilon$ of \eqref{eq:main-flow} with initial metric
$A_\varepsilon$ for a short time. If $D$ is compact, then
\[
    A_\varepsilon+t(-\Ric(h)+\ddbar f)
\]
is a K\"ahler representative of
$[A_\varepsilon]-2\pi t c_1(D)$ for all $t\geq0$ by
\eqref{eq:fixed-positivity}, \eqref{eq:theta-class} and
\eqref{eq:ricci-density}. Hence
\cite[Theorem~3.1]{TosattiKAWA2018} gives existence
for all $t\geq0$. By Theorem~\ref{v4:thm:comparison},
complete solutions with the same initial metric agree
on common intervals.
We denote the maximal interval of $g_\varepsilon$ by
$[0,T_\varepsilon)$.

We also use a complete solution $b$ of \eqref{eq:main-flow}
with $b(0)=2h$ and $b(s)\asymp h$ on $[0,\tau]\times D$
for some $\tau>0$. For noncompact $D$ this follows from
\cite[Theorem~1.1]{ChauLee2020} with reference metric $h$.
For compact $D$ it follows from \cite[Theorem~3.1]{TosattiKAWA2018}
and continuity. We write
\[
    p_\varepsilon(t)=\int_0^t\log\frac{g_\varepsilon(r)^n}{h^n}\,dr,
    \qquad p_b(s)=\int_0^s\log\frac{b(r)^n}{h^n}\,dr.
\]
By \eqref{eq:main-flow} and \eqref{eq:ricci-density},
\begin{equation}\label{eq:fixed-regularized}
    g_\varepsilon(t)=A_\varepsilon-t\Ric(h)+\ddbar p_\varepsilon(t).
\end{equation}
Both flows satisfy \eqref{eq:weighted-scalar-condition}
by \eqref{eq:scalar-lower}. Since $A_\varepsilon\leq2h$,
\eqref{v4:eq:tangent} with $\mu=h^n$ and $s=\min\{t,\tau\}$
gives
\[
    p_\varepsilon(t)\leq p_b(s)+(t-s)\partial_s p_b(s)
        +n\bigl(t\log(t/s)-t+s\bigr).
\]
Here $|\partial_s p_b|$ is bounded on $[0,\tau]\times D$.
Thus $p_\varepsilon(t)\leq C_S t$ for
$0<t<\min\{S,T_\varepsilon\}$. Applying \eqref{v4:eq:tangent}
with both flows equal to $g_\varepsilon$ at times $r$ and $t$
and letting $r\downarrow0$ gives
\[
    t\partial_t p_\varepsilon(t)\leq p_\varepsilon(t)+nt.
\]

For $\nu_0=c^n e^{f-\sup_D f}h^n$,
\eqref{eq:ricci-density} and \eqref{eq:fixed-positivity} give
\[
    \theta_{\nu_0}=-\Ric(h)+\ddbar f\geq ch,\qquad
    \theta_{\nu_0}^n\geq c^n h^n\geq\nu_0.
\]
Thus \eqref{eq:intro-density-condition} holds for $\nu_0$,
and \eqref{eq:volume} gives $g_\varepsilon(t)^n\geq t^n\nu_0$.
Since $f$ is bounded, we obtain, after enlarging $C_S$,
\begin{equation}\label{eq:fixed-scalar-bounds}
\begin{gathered}
    n\log t-C\leq\partial_t p_\varepsilon(t)\leq C_S,\qquad
    I(t)-Ct\leq p_\varepsilon(t)\leq C_S t,\\
    0<t<\min\{S,T_\varepsilon\}.
\end{gathered}
\end{equation}
Both constants are independent of $\varepsilon$, and $C$
is independent of $S$.

Let $K\geq0$ be an upper bound for the holomorphic sectional
curvature of $h$. We choose $L>0$ with $Lc\geq K+1$.
Since $\Lambda_n(K)=K$ by \eqref{eq:royden-coefficient},
$L\theta_{\nu_0}\geq(K+1)h$ gives
\eqref{eq:weighted-schwarz-condition} for the identity map
to $(D,h)$ with $\phi=0$ and coefficients $L$ and $1$
in place of $A$ and $c$, respectively. Since
$F_\varepsilon=\log(g_\varepsilon(t)^n/(t^n\nu_0))\geq0$,
\eqref{eq:weighted-schwarz-tensor} with $C_0=0$ gives
\[
    g_\varepsilon(t)\geq\frac{t}{1+nL}e^{-LF_\varepsilon}h.
\]
For $a\leq t<\min\{S,T_\varepsilon\}$,
\eqref{eq:fixed-scalar-bounds} bounds both $F_\varepsilon$
and $g_\varepsilon(t)^n/h^n$ from above. Hence
\eqref{eq:matrix-trace-control} gives \eqref{eq:fixed-equivalence}
on this interval for $\varepsilon>0$.

If $T_\varepsilon<\infty$, then $D$ is noncompact.
Taking $a=T_\varepsilon/2$ and $S>T_\varepsilon$, we have
\[
    \lambda h\leq g_\varepsilon(t_0)\leq\lambda^{-1}h
    \qquad(a\leq t_0<T_\varepsilon)
\]
for some $0<\lambda<1$ independent of $t_0$.
By \cite[Theorem~1.1]{ChauLee2020} with reference metric
$\lambda h$, we obtain a complete solution of \eqref{eq:main-flow}
with initial metric $g_\varepsilon(t_0)$ on $[0,\eta)$,
where $\eta>0$ is independent of $t_0$. Indeed, the ratio
of the metric bounds is $\lambda^{-2}$ and the curvature
bound for $\lambda h$ is fixed. By Theorem~\ref{v4:thm:comparison},
this solution agrees with $g_\varepsilon(t_0+\cdot)$ on their common
interval. For $t_0$ sufficiently close to $T_\varepsilon$
this contradicts maximality. Thus $T_\varepsilon=\infty$.

On each relatively compact coordinate ball,
\eqref{eq:fixed-equivalence} for $\varepsilon>0$ on $[a/2,S]$
gives uniform equivalence to the Euclidean metric.
Applying \cite[Corollary~1.2]{ShermanWeinkove2012} with
initial time $a/2$ gives uniform bounds for all spatial
derivatives of $g_\varepsilon$ on the concentric ball of
half the radius for $a\leq t\leq S$.
Equation~\eqref{eq:main-flow} then bounds all mixed
space and time derivatives there. By Arzel\`a--Ascoli
and a diagonal argument, every sequence $\varepsilon\downarrow0$
has a subsequence along which
\[
    g_\varepsilon\longrightarrow g
    \quad\text{in }C^\infty_{\rm loc}((0,\infty)\times D).
\]
The limit solves \eqref{eq:main-flow} and is complete
by the lower bound in \eqref{eq:fixed-equivalence}.

By \eqref{eq:fixed-scalar-bounds},
$|\partial_t p_\varepsilon(t)|\leq C+C_S+n|\log t|$
for $0<t<S$. Integration along the same subsequence gives
\[
    p_\varepsilon(t)\longrightarrow
    p(t):=\int_0^t\log\frac{g(r)^n}{h^n}\,dr
    \quad\text{locally uniformly on }D.
\]
Indeed, the integral over $(0,\delta)$ is uniformly
$O(\delta(1+|\log\delta|))$, and convergence on
$[\delta,t]$ is locally smooth. Passing to the limit in
\eqref{eq:fixed-regularized} in the sense of currents gives
$g(t)=A-t\Ric(h)+\ddbar p(t)$. The bounds for $p$ in
\eqref{eq:fixed-potential} follow from
\eqref{eq:fixed-scalar-bounds}, so $g(t)\rightharpoonup A$
as $t\downarrow0$. By \eqref{eq:scalar-lower},
\eqref{eq:weighted-scalar-condition} holds with $k_E(t)=n/t$
on every relatively compact open set $E\Subset D$.
Lemma~\ref{p1:l:v3localgauge} with $(\alpha,\psi,\mu)=(A,0,h^n)$
therefore gives a smooth representative of $p$, which agrees
everywhere with the integral by continuity.
Theorem~\ref{v4:thm:comparison} gives uniqueness and hence
convergence of the full family.
\end{proof}

Let $M$ be a connected Stein manifold and $\mu$ a smooth
positive volume form on $M$. We use the
\hyperlink{krf-stein-exhaustion}{exhaustion by regular sublevel sets}
from Subsection~\ref{sec:stein-exhaustion-criterion}.
For a smooth strictly plurisubharmonic exhaustion $\chi$,
we fix $o\in M$ and regular values $\chi(o)<c_1<c_2<\cdots$
tending to infinity. The components $D_j$ of $\{\chi<c_j\}$
containing $o$ exhaust $M$, have smooth strongly
pseudoconvex boundary and satisfy
$\overline D_j\subset D_{j+1}$.

We fix $j$ and a smooth closed semipositive $(1,1)$-form
$T_j$ on a neighborhood of $\overline D_j$. On $D_j$ we set
\[
    d=c_j-\chi,\qquad v=-\log d+C_j,\qquad b_j=\ddbar v,
\]
where $C_j$ is chosen so that $v\geq0$.
Since $\ddbar\chi>0$ and $\overline D_j$ is compact,
there exists $A_j>0$ such that $\widehat\mu=e^{A_j\chi}\mu$
satisfies
\[
    \theta_{\widehat\mu}=\theta_\mu+A_j\ddbar\chi>0
\]
on a neighborhood of $\overline D_j$.

We have
\[
    b_j=d^{-1}\ddbar\chi+d^{-2}\ii\partial\chi\wedge\bar\partial\chi
        \geq\ii\partial v\wedge\bar\partial v.
\]
In holomorphic coordinates let $H=(\chi_{\alpha\bar\beta})$
and let $u$ be the column vector with entries $\chi_\alpha$.
Since $\det(I+xy^*)=1+y^*x$ for column vectors $x,y$,
factoring $d^{-1}H$ out of $d^{-1}H+d^{-2}uu^*$ gives
\begin{equation}\label{eq:fixed-determinant}
    \det b_j=d^{-(n+1)}\det H\,\bigl(d+u^*H^{-1}u\bigr).
\end{equation}
Since $H>0$ and $\partial\chi\ne0$ on $\partial D_j$,
$d^{n+1}\det b_j$ extends smoothly and positively to
the boundary. Moreover, $|\partial v|_{b_j}^2\leq1$, so
$|dv|_{(b_j)_{\R}}\leq\sqrt2$ by \eqref{eq:real-complex-factors}.
Every $b_j$-Cauchy sequence therefore lies in a compact
sublevel set of $v$, proving completeness.

To bound the curvature of $b_j$, we cover $\partial D_j$
by finitely many coordinate balls relatively compact in
larger holomorphic charts. For $x\in D_j$ sufficiently near
$\partial D_j$, a translation and a unitary change of
coordinates in one such chart give
\[
    z(x)=0,\qquad \chi_\alpha(x)=0\quad(1\leq\alpha<n).
\]
Writing $d_x=d(x)$, we define $\Phi_x$ and $q_x$ by
\begin{equation}\label{eq:fixed-boundary-charts}
    z\circ\Phi_x(\zeta)
       =(\sqrt{d_x}\,\zeta^1,\ldots,\sqrt{d_x}\,\zeta^{n-1},
          d_x\zeta^n),\qquad
    q_x=\frac{d\circ\Phi_x}{d_x}.
\end{equation}
Then $q_x(0)=1$ and $\partial q_x(0)=-\chi_n(x)\,d\zeta^n$,
so $|Dq_x(0)|$ is uniformly bounded. On a fixed ball about $0$,
the chain rule gives
\[
    |D^k q_x|\leq C_k d_x^{k/2-1}\qquad(k\geq2).
\]
Taylor's theorem thus gives $1/2\leq q_x\leq2$ on a smaller
fixed ball, which $\Phi_x$ maps into $D_j$.
There the coefficients of $\Phi_x^*b_j=\ddbar(-\log q_x)$
and all their derivatives are bounded uniformly in $x$.

Since $|\det D(z\circ\Phi_x)|^2=d_x^{n+1}$,
\eqref{eq:fixed-determinant} gives
\[
    \det(\Phi_x^*b_j)
      =q_x^{-(n+1)}\bigl((d^{n+1}\det b_j)\circ\Phi_x\bigr)
      \geq c_0>0
\]
with $c_0$ independent of $x$. The inverse matrices are
uniformly bounded as well. In particular, for some $C>0$,
\begin{equation}\label{eq:fixed-chart-bounds}
    C^{-1}g_{\mathrm{Euc}}\leq\Phi_x^*b_j\leq Cg_{\mathrm{Euc}}.
\end{equation}
Together with the first and second derivative bounds,
\eqref{eq:fixed-chart-bounds} gives bounded curvature near
$\partial D_j$. For sufficiently small $\delta>0$,
$\{x\in D_j:d(x)\geq\delta\}$ is compact, so the curvature
is bounded on all of $D_j$.

With $a=n+1$, \eqref{eq:fixed-determinant} gives
\begin{equation}\label{eq:fixed-log-volume}
    \log\frac{b_j^n}{\widehat\mu}=av+\ell_j,\qquad
    \ell_j=\log\frac{d^a b_j^n}{\widehat\mu}-aC_j
          \in C^\infty(\overline D_j).
\end{equation}
Since $T_j$ is smooth near $\overline D_j$ and
$b_j\geq d^{-1}\ddbar\chi$, we may choose $C>0$ such that
$h=Cb_j\geq T_j$. By \eqref{eq:ricci-density} and
\eqref{eq:fixed-log-volume},
\[
    -\Ric(h)-\ddbar\ell_j
       =ab_j+\theta_{\widehat\mu}\geq(a/C)h.
\]
Lemma~\ref{lem:fixed-domain-existence} with $A=T_j$
and $f=-\ell_j$ gives a unique instantaneously complete
solution $g_j$ of \eqref{eq:main-flow} with weak initial
current $T_j$. We denote the potential in
\eqref{eq:fixed-potential} by $p_j$. By the same lemma,
the complete solutions $g_{j,\varepsilon}$ of
\eqref{eq:main-flow} with $g_{j,\varepsilon}(0)=T_j+\varepsilon h$
satisfy
\[
    g_{j,\varepsilon}\longrightarrow g_j
    \quad\text{in }C^\infty_{\rm loc}((0,\infty)\times D_j)
    \quad(\varepsilon\downarrow0).
\]

Suppose $T_j=\ddbar\psi_j$ with $\psi_j$ smooth near
$\overline D_j$. For the volume form $\mu$ we set
\begin{equation}\label{eq:fixed-U}
    U_j=\psi_j+p_j+t\log\frac{h^n}{\mu}.
\end{equation}
By \eqref{eq:fixed-potential} and \eqref{eq:ricci-density},
\begin{equation}\label{eq:scalar}
    g_j=t\theta_\mu+\ddbar U_j,\qquad
    \partial_t U_j=\log\frac{g_j^n}{\mu}.
\end{equation}
Since $\log(h^n/\mu)$ is locally bounded on $D_j$,
\eqref{eq:fixed-potential} also gives
\begin{equation}\label{eq:fixed-initial}
    U_j(t)\longrightarrow\psi_j
    \quad\text{in }C^0_{\rm loc}(D_j)
    \quad(t\downarrow0).
\end{equation}

By \eqref{eq:fixed-log-volume},
\[
    \log\frac{h^n}{\mu}=av+n\log C+\ell_j+A_j\chi.
\]
Since $\ell_j+A_j\chi$ is bounded on $\overline D_j$,
\eqref{eq:fixed-potential} and \eqref{eq:fixed-U} give,
for some $C_j'>0$,
\begin{equation}\label{eq:corner}
    U_j(t,x)\geq\psi_j(x)+I(t)+atv(x)-C_j't
    \qquad(t>0,\ x\in D_j).
\end{equation}
As $v\geq0$, we have
\[
    \inf_{D_j}(U_j(t)-\psi_j)\geq I(t)-C_j't.
\]
Moreover, $\psi_j$ is bounded below on $\overline D_j$
and $v(x)\to+\infty$ as $x\to\partial D_j$. Thus
\[
    \lim_{x\to\partial D_j}
    \inf_{s_1\leq t\leq s_2}U_j(t,x)=+\infty
    \qquad(0<s_1<s_2<\infty).
\]

Let $\psi\in\PSH(M)$. Since $M$ admits the smooth strictly
plurisubharmonic exhaustion $\chi$,
\cite[Theorem~4.1]{HarveyLawsonPlis2016} gives smooth
strictly plurisubharmonic functions $\psi_j$ on $M$ with
$\psi_j(x)\downarrow\psi(x)$ for every $x\in M$.
For $T_j=\ddbar\psi_j$ we take $U_j$ as in \eqref{eq:fixed-U}.
By \eqref{eq:scalar}, $U_j$ solves \eqref{eq:intro-scalar}
on $(0,\infty)\times D_j$ with $\alpha=0$ and $\nu=\mu$.

By \eqref{eq:fixed-initial}, for $x\in D_j$,
\[
    \lim_{\substack{t\downarrow0\\y\to x}}U_{j+1}(t,y)
         =\psi_{j+1}(x)\leq\psi_j(x).
\]
Since $g_j(t)$ is complete, \eqref{eq:viscosity-two-time}
on $D_j$ with $U=U_{j+1}$, $U_b=U_j$ and $s=t$ gives
\begin{equation}\label{eq:exhaustion-monotonicity}
    U_{j+1}\leq U_j\quad\text{on }(0,\infty)\times D_j.
\end{equation}

More generally, let $\widetilde U$ be a viscosity subsolution
of \eqref{eq:intro-scalar} on $(0,S)\times M$ with
$\alpha=0$ and $\nu=\mu$, satisfying \eqref{eq:intro-upper-trace}.
For each $j$ we have
\[
    \limsup_{\substack{t\downarrow0\\y\to x}}
         \widetilde U(t,y)\leq\psi(x)\leq\psi_j(x)
         \qquad(x\in D_j).
\]
On $(0,S)\times D_j$ we have $\widetilde U\leq U_j$.
Indeed, if $\widetilde U$ is not identically $-\infty$
there, this follows from \eqref{eq:viscosity-two-time}
with $U_b=U_j$ and $s=t$. Hence
\eqref{eq:exhaustion-monotonicity} gives
\begin{equation}\label{eq:exhaustion-upper-comparison}
    \widetilde U(t,x)\leq\lim_{j\to\infty}U_j(t,x)
    \qquad((t,x)\in(0,S)\times M).
\end{equation}

This applies in particular to smooth subsolutions
$\widetilde U$ of \eqref{eq:intro-scalar} with
$\alpha=0$, $\nu=\mu$, $t\theta_\mu+\ddbar\widetilde U(t)>0$
and $\widetilde U(t)\to u_0$ in $L^1_{\rm loc}(M)$ as
$t\downarrow0$, where $u_0\in\PSH(M)$ and $u_0\leq\psi$.
Indeed, in a chart with $\mu=e^{b_\mu}dV_{\rm E}$,
$\widetilde U(t)+tb_\mu$ is plurisubharmonic.
Applying \eqref{eq:hartogs-upper} along any sequence
$t_k\downarrow0$ gives
\[
    \limsup_{\substack{t\downarrow0\\y\to x}}
         \widetilde U(t,y)\leq u_0(x)\leq\psi(x).
\]

\subsection{Existence of maximal weak solutions}
Let $T=\alpha+\ddbar\psi$ be a positive closed
$(1,1)$-current on a connected complex manifold $M$.
For a smooth positive volume form $\nu$, we write
$\theta=\theta_\nu$ and use the class $\mathcal S_S$
of admissible viscosity subsolutions of
\eqref{eq:intro-scalar} defined in
Section~\ref{sec:scalar-equations}.

\begin{lemma}\label{lem:general-envelope}
Let $0<S\leq\infty$. On a coordinate ball $B$ compactly
contained in a chart, let $\ddbar a_0=\alpha$ near
$\overline B$ and $\nu=e^{b_\nu}dV_{\rm E}$. We write
$\eta_B,b_B$ for the metric and log density in
\eqref{eq:affine-ball-metric}. Every $u\in\mathcal S_S$
satisfies
\begin{equation}\label{eq:general-ball-upper}
    u(t)+a_0+tb_\nu
    \leq I(t)+tb_B+\sup_{\overline B}(\psi+a_0)
    \qquad\text{on }(0,S)\times B.
\end{equation}
Suppose that for each $t\in(0,S)$ there exist
$u\in\mathcal S_S$ and $x\in M$ with $u(t,x)>-\infty$.
Then $U_S$ in \eqref{eq:parabolic-envelope} belongs
to $\mathcal S_S$ and dominates every member pointwise.
For every $0<t<S$, $U_S(t)\in\PSH(M,\alpha+t\theta)$.
In the coordinates of \eqref{eq:scalar-test-change},
$(U_S)_*+a_0+tb_\nu$ satisfies \eqref{eq:flat-lower-test}.
For $0<R<S$ the restriction of $U_S$ to $(0,R)\times M$
equals $U_R$.

If $\varphi\in\mathcal A_\nu$, these conclusions hold
for $S=\infty$, and
\begin{equation}\label{eq:stationary-lower-barrier}
    U_\infty(t)\geq\psi+I(t)+t\varphi.
\end{equation}
Moreover, $U_\infty(t)\to\psi$ in
$L^p_{\mathrm{loc}}(M)$ for every $1\leq p<\infty$
as $t\downarrow0$, and pointwise on
$\{\varphi>-\infty\}\cup\{\psi=-\infty\}$.
\end{lemma}
\begin{proof}
The function $I(t)+tb_B+\sup_{\overline B}(\psi+a_0)$
solves \eqref{eq:local-measure-equation} with $\mu_m=1$
and has complete metric $t\eta_B$ by
\eqref{eq:affine-ball-metric}. Its initial constant
dominates the upper trace of $u+a_0+tb_\nu$.
Unless this last function is identically $-\infty$ on
the cylinder, Lemma~\ref{v5:lem:local-compare} with zero
background and volume $dV_{\rm E}$ gives
\eqref{eq:general-ball-upper}. Otherwise the bound is immediate.
We now assume the slice hypothesis of the lemma.
Since the right side of \eqref{eq:general-ball-upper}
is continuous at positive times and independent of $u$,
\eqref{eq:parabolic-envelope} gives the same inequality
with $u=U_S$.
First letting $(t,y)\to(0,x)$ in a fixed ball centered
at $x$, then shrinking the ball, gives
\eqref{eq:intro-upper-trace} by upper semicontinuity of
$\psi+a_0$, also when $\psi(x)=-\infty$.

To verify the subsolution inequality we adapt the argument
of \cite[Lemma~4.2]{CrandallIshiiLions1992}.
Let $q$ touch $w=U_S+a_0+tb_\nu$ from above at
$p=(t_0,z_0)$, with $w(p)\in\R$. Adding
$|z-z_0|^4+(t-t_0)^2$ to $q$ makes the contact strict
without changing $H(q)(p)$ or $q_t(p)$.
By \eqref{eq:parabolic-envelope} there exist
$u_j\in\mathcal S_S$ and $p_j\to p$ such that
$w_j(p_j)\to w(p)$, where $w_j=u_j+a_0+tb_\nu$.
On a sufficiently small closed cylinder $Q$ centered
at $p$, let $x_j$ maximize $w_j-q$. Then
\[
    0\geq m_j:=w_j(x_j)-q(x_j)
       \geq w_j(p_j)-q(p_j)\longrightarrow0.
\]
Since $w_j\leq w$ and $w-q$ has a unique maximum at $p$,
we have $x_j\to p$. For large $j$, $q+m_j$ touches $w_j$
from above at the interior point $x_j$. Passing to the
limit in \eqref{eq:flat-upper-test} gives
\[
    H(q)(p)\geq0,\qquad
    \det H(q)(p)\geq e^{q_t(p)}>0.
\]
Thus $H(q)(p)>0$. By hypothesis $U_S(t)$ is finite
somewhere for each $t$. Together with the upper trace
this gives $U_S\in\mathcal S_S$, whence
$U_S=\sup_{u\in\mathcal S_S}u$ pointwise.

Suppose now that $q(z)$ touches $w(t_0,\cdot)$ from
above at $z_0$. As above, we may assume strict contact.
For $\delta>0$ let $(t_\delta,z_\delta)$ maximize
\[
    w(t,z)-q(z)-(t-t_0)^2/\delta
\]
on a small closed cylinder centered at $(t_0,z_0)$.
Comparison with $(t_0,z_0)$ and local upper boundedness
give $|t_\delta-t_0|^2\leq C\delta$. Upper semicontinuity
and strict contact then give $z_\delta\to z_0$.
At these interior points, after adding the maximum to
the test, \eqref{eq:flat-upper-test} yields
$H(q)(z_\delta)>0$. Hence $H(q)(z_0)\geq0$.
The converse following \eqref{eq:psh-upper-hessian}
gives $w(t_0,\cdot)\in\PSH(B)$ wherever the restriction
is nontrivial. Since $M$ is connected and $U_S(t_0)$
is finite somewhere, overlapping coordinate balls give
$U_S(t_0)\in\PSH(M,\alpha+t_0\theta)$.

Suppose that a lower test $q$ for
$w_*=(U_S)_*+a_0+tb_\nu$ at $p=(t_0,z_0)$ violates
\eqref{eq:flat-lower-test}. Then $H(q)>0$ and
$\det H(q)>e^{q_t}$ on a small closed cylinder $Q$
centered at $p$ on which $q\leq w_*$.
Writing $d(t,z)=|z-z_0|^2+(t-t_0)^2$, we choose
$\epsilon>0$ so small that both strict inequalities
hold for $q-\epsilon d$ on $Q$. For
$0<\delta<\epsilon\min_{\partial Q}d$ the function
$h=q-\epsilon d+\delta$ satisfies the same inequalities
and $h<w_*\leq w$ near $\partial Q$.
We set
\[
    \widehat U=
    \begin{cases}
      \max\{U_S,h-a_0-tb_\nu\}&\text{on }Q,\\
      U_S&\text{elsewhere}.
    \end{cases}
\]
At a finite upper contact with a maximum of two functions,
the test touches each function attaining that maximum.
Thus \eqref{eq:flat-upper-test} and \eqref{eq:scalar-test-change}
give $\widehat U\in\mathcal S_S$, since the initial trace
is unchanged. But there exist $p_j\to p$ with
$w(p_j)\to w_*(p)=h(p)-\delta$. Hence
$\widehat U(p_j)>U_S(p_j)$ for large $j$, a contradiction.

For $0<R<S$, the restriction of $U_S$ is admissible
and nontrivial on every slice, so it is bounded above by
$U_R$. Given $u\in\mathcal S_R$ and $0<d<R$, we extend
$u$ from $(0,d]$ by $-\infty$ for $d<t<S$.
The extension is upper semicontinuous. At $d$ every
finite upper contact gives a past upper test, so
Lemma~\ref{lem:past-upper-test} applies after
\eqref{eq:scalar-test-change}. The extension is either
identically $-\infty$ or in $\mathcal S_S$. In either
case $u\leq U_S$ through $d$. Taking the supremum over
$u$ and letting $d\uparrow R$ proves equality.

For $\varphi\in\mathcal A_\nu$, the function $U_\varphi$
in \eqref{eq:stationary-parabolic-test} belongs to
$\mathcal S_\infty$ and is finite almost everywhere on
each time slice. In particular, for every $t>0$ there is
an $x\in M$ with $U_\varphi(t,x)>-\infty$. Thus the
envelope in \eqref{eq:parabolic-envelope} is defined for
$S=\infty$ and dominates $U_\varphi$ pointwise, giving
\eqref{eq:stationary-lower-barrier}.

By \eqref{eq:stationary-lower-barrier} and
\eqref{eq:intro-upper-trace}, $U_\infty(t)\to\psi$
pointwise on $\{\varphi>-\infty\}\cup\{\psi=-\infty\}$.
For a compact set $E\subset M$, finitely many coordinate
balls $B'_i\Subset B_i$ suffice to cover $E$ by the $B'_i$.
Since $b_{B_i}$ is bounded on $\overline{B'_i}$,
\eqref{eq:general-ball-upper} and
\eqref{eq:stationary-lower-barrier} give
\[
    |U_\infty(t)|\leq C_E+\psi^-+\varphi^-
    \qquad\text{almost everywhere on }E
\]
for $0<t\leq1$. The bound is locally in every finite
$L^p$ by \eqref{eq:qpsh-finite-powers}, and the pointwise
convergence holds almost everywhere. Dominated convergence
gives the asserted $L^p_{\rm loc}$ trace.
\end{proof}

Let $T=\alpha+\ddbar\psi$ and let $\nu$ be a smooth
positive volume form on $M$. Suppose that $b(t)$ is
an instantaneously complete solution of \eqref{eq:main-flow}
on $(0,S)$ with weak initial limit $T$.
By \eqref{eq:scalar-lower} and
Lemma~\ref{p1:l:v3localgauge}, its potential $U_b$
for $(\alpha,\psi,\nu)$ belongs to $\mathcal S_S$.
In particular, the supremum in \eqref{eq:parabolic-envelope}
is not identically $-\infty$ on any time slice.
For every $u\in\mathcal S_S$, setting $s=t$ in
\eqref{eq:viscosity-two-time} gives $u(t)\leq U_b(t)$.
Consequently $U_S=U_b$ and $g_T(t)=b(t)$ for $0<t<S$.

We prove Theorem~\ref{intro:canonical} together with
the bounds on its potential that will be used to
identify the Monge--Amp\`ere measure.

\begin{theorem}\label{v5:thm:perron}
Let $M$ be a connected complex manifold and
$\nu$ a smooth positive volume form on $M$.
Suppose $\mathcal A_\nu\ne\varnothing$. For every positive closed
$(1,1)$-current $T=\alpha+\ddbar\psi$, there
exists a pointwise greatest admissible viscosity
subsolution $U$ of
\begin{equation}\label{v5:eq:perron}
    U_t=\log\frac{(\alpha+t\theta+\ddbar U)^n}{\nu}
\end{equation}
on $(0,\infty)\times M$.
For every $\varphi\in\mathcal A_\nu$,
we have
\[
    U(t)\in\PSH(M,\alpha+t\theta),\qquad
    U(t)\geq\psi+I(t)+t\varphi,
\]
and $U(t)\to\psi$ in $L^p_{\mathrm{loc}}(M)$
as $t\downarrow0$, for every $1\leq p<\infty$.
The lower semicontinuous regularization of
$U$ satisfies the viscosity supersolution
inequality \eqref{eq:flat-lower-test} after the local change \eqref{eq:scalar-test-change}.

If a smooth instantaneously complete
solution $b(t)$ of \eqref{eq:main-flow} with weak initial
limit $T$ exists on $(0,S)$, then
\[
    U(t)=\psi+
    \int_0^t\log\frac{b(s)^n}{\nu}\,ds,
    \qquad 0<t<S,
\]
where the right-hand side is taken in its
smooth representative.

The associated canonical evolution 
\[
    g_T(t)=\alpha+t\theta+\ddbar U(t)
\]
is independent of the representation of $T$
and the choice of $\nu$.

In particular, under \eqref{eq:intro-density-condition},
$\varphi=0$ belongs to $\mathcal A_\nu$ and
$U(t)\geq\psi+I(t)$.
\end{theorem}

\begin{proof}
Lemma~\ref{lem:general-envelope} gives the assertions
about $U=U_\infty$. For a complete realization $b$,
\eqref{eq:scalar-lower} and Lemma~\ref{p1:l:v3localgauge}
give the smooth representative $U_b$ of the sum
of $\psi$ and the displayed integral. Its local $L^1$ trace gives
\eqref{eq:intro-upper-trace} by \eqref{eq:hartogs-upper}.
Thus $U_b\in\mathcal S_S$, so $U_b\leq U_S=U|_{(0,S)}$.
Lemma~\ref{v5:lem:local-compare} gives the reverse inequality.
The order-preserving bijections in
\eqref{eq:scalar-gauge-change} take greatest elements to
greatest elements and preserve the currents. Finally,
\eqref{eq:intro-density-condition} gives
\eqref{eq:stationary-upper-test} for $\varphi=0$.
\end{proof}

The construction proving \eqref{eq:product-lifespan}
starts with complete flows on the factors. For a compact
negative Einstein factor we can first split the canonical
currents, even in the absence of complete realizations.

\begin{proposition}\label{prop:canonical-compact-factor}
Let $N$ and $F$ be connected complex manifolds,
where $F$ is compact and admits a K\"ahler--Einstein
metric $\eta_F$ satisfying
\[
    \Ric(\eta_F)=-\eta_F.
\]
Suppose that the stationary subsolution class on $N$
is nonempty.

Let $T_N$ be a positive closed $(1,1)$-current
on $N$. We set
\[
    M=N\times F,\qquad T=\pi_N^*T_N,
\]
where $\pi_N$ and $\pi_F$ denote the natural
projections.

Then the stationary subsolution class on $M$
is nonempty, and the canonical evolutions satisfy
\begin{equation}\label{eq:canonical-compact-factor}
    g_T(t)
    =
    \pi_N^*g_{T_N}(t)
    +t\pi_F^*\eta_F,
    \qquad t>0.
\end{equation}
In particular, $g_T(t)$ is smooth and strictly
positive if and only if $g_{T_N}(t)$ is smooth
and strictly positive.

Whenever the canonical evolution is smooth and
strictly positive, $g_T(t)$ is complete at a
positive time $t$ if and only if $g_{T_N}(t)$
is complete at that time.
\end{proposition}

\begin{proof}
We write $p=\dim_{\C}N$, $q=\dim_{\C}F$ and $n=p+q$.
For $q=0$ the projection identifies the two manifolds.
If $N$ is a point we use the empty determinant $1$,
the zero current and zero potential for unit density
on the point. The product assertion then follows from
$\Ric(\eta_F)=-\eta_F$ and Theorem~\ref{v5:thm:perron}
on $F$, using $\eta_F^q$ as volume and zero stationary
potential. We may thus take $p,q>0$.
We choose a representation
$T_N=\alpha_N+\ddbar\psi_N$ and a smooth positive volume
form $\nu_N$ on $N$. We set
\[
    \nu_M=\binom{n}{p}\pi_N^*\nu_N
                  \wedge\pi_F^*\eta_F^q,
    \qquad \theta_N=\ddbar\log\nu_N.
\]
Since $\Ric(\eta_F)=-\eta_F$, we have
\[
    \theta_M:=\ddbar\log\nu_M
    =\pi_N^*\theta_N+\pi_F^*\eta_F.
\]

We first state an observation concerning upper tests.
Suppose that $\chi$ touches $u\circ\pi_N$ from above at
$(x_0,y_0)$. We write the matrix representing
$\pi_N^*\beta+a\pi_F^*\eta_F+\ddbar\chi$, where $a>0$
and $\beta$ is a smooth real $(1,1)$-form on $N$, as
\[
    G=\begin{pmatrix} A&B\\ B^*&C\end{pmatrix},
    \qquad E=a(\eta_F)_{\alpha\bar\gamma}(y_0).
\]
Since $\chi(x_0,\cdot)$ has a local minimum at $y_0$,
we have $C\geq E>0$. In local product coordinates,
we restrict $\chi$ to the holomorphic graph
\[
    y=y_0+\overline L(x-x_0),\qquad L=-C^{-1}B^*.
\]
With $J_0=\begin{pmatrix}I_p\\\overline L\end{pmatrix}$, the pullback of $G$
has matrix $J_0^tG\overline{J_0}=A-BC^{-1}B^*$.
The restriction $\chi_L$ is an upper test for
$u$ at $x_0$, and the matrix of $\beta+\ddbar\chi_L$ is
\[
    H=A-BC^{-1}B^*-L^*EL.
\]
In particular, if $H>0$, then the Schur complement
$A-BC^{-1}B^*$ is positive definite and
\[
\begin{aligned}
    G&>0,\\
    \det G
    &=\det C\det(A-BC^{-1}B^*)\\
    &\geq\det E\det H.
\end{aligned}
\]
The same observation applies to space-time upper tests
since the graph is fixed in time and restriction preserves
the time derivative at the contact.

Let $\varphi_N\in\mathcal A_{\nu_N}$.
The function $\varphi_N\circ\pi_N$ is
$\theta_M$-plurisubharmonic. Applying the preceding
observation with $\beta=\theta_N$ and $a=1$ to any
finite upper test $\chi$ of $\varphi_N\circ\pi_N$,
\eqref{eq:stationary-upper-test} on $N$ gives $H>0$ and
\[
\begin{aligned}
    \frac{(\theta_M+\ddbar\chi)^n}{\nu_M}(x_0,y_0)
    &\geq
    \frac{(\theta_N+\ddbar\chi_L)^p}{\nu_N}(x_0)\\
    &\geq e^{\varphi_N(x_0)}.
\end{aligned}
\]
Thus $\varphi_N\circ\pi_N\in\mathcal A_{\nu_M}$,
and Theorem~\ref{v5:thm:perron} applies on
both manifolds.

Let $U_N$ and $U_M$ be the maximal potentials in
the representations with data $(\alpha_N,\psi_N,\nu_N)$ and
$(\pi_N^*\alpha_N,\psi_N\circ\pi_N,\nu_M)$,
respectively. We set $J(t)=t\log t-t$. We claim that
\begin{equation}\label{eq:canonical-compact-factor-potential}
    U_M(t,x,y)=U_N(t,x)+qJ(t).
\end{equation}

Suppose that $\chi$ is a finite upper test for
$V(t,x,y)=U_N(t,x)+qJ(t)$ at $(t_0,x_0,y_0)$.
We apply the graph calculation to $\chi-qJ$ with
$\beta=\alpha_N+t_0\theta_N$ and $a=t_0$.
Here $\chi_L$ denotes the restriction of $\chi-qJ$
to this fixed graph. Its time derivative is
$\chi_t-q\log t_0$. By \eqref{eq:flat-upper-test} and
\eqref{eq:scalar-test-change} for $U_N$, we have $H>0$ and
\[
    \frac{(\beta+\ddbar\chi_L)^p}{\nu_N}(x_0)
    \geq e^{\chi_t(t_0,x_0,y_0)-q\log t_0}.
\]
Consequently, at the contact point,
\[
    \pi_N^*\alpha_N+t_0\theta_M+\ddbar\chi>0,
\]
and
\[
    \frac{(\pi_N^*\alpha_N+t_0\theta_M+
                 \ddbar\chi)^n}{\nu_M}
    \geq t_0^q e^{\chi_t-q\log t_0}
    =e^{\chi_t}.
\]
This proves the viscosity subsolution inequality for
$V$. Since $J(t)\to0$ as $t\downarrow0$, $V$ also
satisfies \eqref{eq:intro-upper-trace}. By maximality,
\begin{equation}\label{eq:canonical-compact-factor-lower}
    U_M(t,x,y)\geq U_N(t,x)+qJ(t).
\end{equation}

Conversely, let $W$ be any admissible viscosity
subsolution on $M$. We set
\[
    w(t,x)=\max_{y\in F}W(t,x,y)-qJ(t).
\]
Compactness of $F$ and upper semicontinuity of $W$
imply that $w$ is upper semicontinuous. If $\chi$ is
a finite upper test for $w$ at $(t_0,x_0)$, we choose
$y_0$ attaining the maximum at $(t_0,x_0)$.
Then $\widetilde\chi=\chi+qJ(t)$ is an upper test for
$W$ at $(t_0,x_0,y_0)$. The corresponding spatial
background Hessian is block diagonal, with blocks
$\alpha_N+t_0\theta_N+\ddbar\chi$ and $t_0\eta_F$.
By \eqref{eq:flat-upper-test} and \eqref{eq:scalar-test-change}
for $W$, we have $\alpha_N+t_0\theta_N+\ddbar\chi>0$ and
\[
    \chi_t+q\log t_0
    \leq q\log t_0+
    \log\frac{(\alpha_N+t_0\theta_N+
                     \ddbar\chi)^p}{\nu_N}.
\]
Cancelling $q\log t_0$ gives the subsolution inequality
for \eqref{eq:intro-scalar} on $N$ with data
$(\alpha_N,\psi_N,\nu_N)$.

For any sequence $(t_j,x_j)\to(0,x)$, we take maximizing
points $y_j\in F$ and pass to a subsequence realizing
the limsup along which $y_j\to y\in F$. The upper
initial condition for $W$ gives
\[
    \limsup_{j\to\infty}w(t_j,x_j)\leq\psi_N(x).
\]
Since $W$ is not identically $-\infty$, neither is $w$.
Thus $w$ is admissible, and maximality of $U_N$ implies
$w\leq U_N$. Taking $W=U_M$ and using
\eqref{eq:canonical-compact-factor-lower} proves
\eqref{eq:canonical-compact-factor-potential}.
Applying $\ddbar$ in the spatial variables gives
\eqref{eq:canonical-compact-factor}.

Suppose $g_T(t)$ is smooth and strictly positive.
By \eqref{eq:projection-current}, integrating its
horizontal coefficients against a smooth probability
volume form on $F$ gives smooth coefficients of
$g_{T_N}(t)$. For $0\ne v\in T_x^{1,0}N$ and $y\in F$,
\eqref{eq:canonical-compact-factor} gives
\[
 g_{T_N}(t)_x(v,\bar v)=g_T(t)_{(x,y)}((v,0),(\bar v,0))>0.
\]
The converse follows from the same product formula.
A sequence is Cauchy in the product precisely when both
projections are Cauchy, by projection and concatenation
of paths. Since $t\eta_F$ is complete, this proves the
completeness assertion.
\end{proof}

The splitting also gives the reverse lifespan inequality
in \eqref{eq:product-lifespan} for these data.

\begin{corollary}\label{cor:compact-factor-lifespan}
Under the hypotheses of
Proposition~\ref{prop:canonical-compact-factor},
we have
\[
    S_{\max}(N\times F,\pi_N^*T_N)
    =
    S_{\max}(N,T_N).
\]
Whenever this common lifespan is positive,
the maximal instantaneously complete
flow on $N\times F$ is the product of
the maximal instantaneously complete
flow on $N$ and the expanding Einstein
flow $t\eta_F$ on $F$.
\end{corollary}

\begin{proof}
If $b_N(t)$ is an instantaneously complete
K\"ahler--Ricci flow on $N$ with weak initial
limit $T_N$, then
\[
    b_M(t)
    =
    \pi_N^*b_N(t)+t\pi_F^*\eta_F
\]
is an instantaneously complete
K\"ahler--Ricci flow on $N\times F$
with weak initial limit $\pi_N^*T_N$.
Hence
\[
    S_{\max}(N\times F,\pi_N^*T_N)
    \geq S_{\max}(N,T_N).
\]

Conversely, suppose that $b_M(t)$ is an
instantaneously complete K\"ahler--Ricci
flow on $N\times F$ with weak initial
limit $\pi_N^*T_N$, defined for $0<t<S$.

By Theorem~\ref{v5:thm:perron},
$b_M(t)$ agrees with the canonical
evolution on this interval.
Proposition~\ref{prop:canonical-compact-factor}
therefore gives
\[
    b_M(t)
    =
    \pi_N^*g_{T_N}(t)+t\pi_F^*\eta_F.
\]
It follows that $g_{T_N}(t)$ is smooth,
strictly positive and complete for
$0<t<S$.

Since $\Ric(t\eta_F)=\Ric(\eta_F)=-\eta_F$,
\eqref{eq:ricci-product} gives
\[
 \Ric(b_M(t))=\pi_N^*\Ric(g_{T_N}(t))-\pi_F^*\eta_F,\qquad 0<t<S.
\]
Pulling back \eqref{eq:main-flow} for $b_M$ by
$x\mapsto(x,y)$ for fixed $y\in F$ gives
$\partial_tg_{T_N}=-\Ric(g_{T_N})$.
Theorem~\ref{v5:thm:perron} on $N$ gives the weak
initial limit $T_N$.

Consequently,
\[
    S\leq S_{\max}(N,T_N).
\]
Taking the supremum over all such
intervals proves the reverse inequality.

The assertion concerning the maximal
complete flow follows from
Theorem~\ref{v4:thm:comparison}.
\end{proof}

Formula \eqref{eq:canonical-compact-factor} describes how
the canonical evolution changes when we adjoin a compact
negative K\"ahler--Einstein factor. We next compare
evolutions on a fixed manifold as the initial current
varies. For this we use the linear inequalities
\eqref{eq:linearized-flat}.

\begin{lemma}\label{lem:affine-subsolutions}
Let $\alpha_1,\alpha_2$ be smooth closed real
$(1,1)$-forms on a complex manifold $M$, and let
$\nu$ be a smooth positive volume form.
We set $\theta=\ddbar\log\nu$. Suppose that
$u_i$, $i=1,2$, are upper semicontinuous
viscosity subsolutions of
\[
    \partial_tu_i
    =\log\frac{(\alpha_i+t\theta+\ddbar u_i)^n}{\nu}
\]
on $(0,S)\times M$. For $0<\lambda<1$, we set
\[
    u_\lambda=\lambda u_1+(1-\lambda)u_2,
    \qquad
    \alpha_\lambda
      =\lambda\alpha_1+(1-\lambda)\alpha_2.
\]
Then at finite upper contacts $u_\lambda$ satisfies
the subsolution inequality for \eqref{eq:intro-scalar}
with $\alpha=\alpha_\lambda$. If
\[
    \limsup_{\substack{t\downarrow0\\y\to x}}
    u_i(t,y)\leq\psi_i(x),\qquad i=1,2,
\]
then
\[
    \limsup_{\substack{t\downarrow0\\y\to x}}
    u_\lambda(t,y)
    \leq\lambda\psi_1(x)+(1-\lambda)\psi_2(x).
\]
Moreover, every locally integrable viscosity subsolution
$w$ of \eqref{eq:local-measure-equation} satisfies
\eqref{eq:linearized-flat} in distributions.
\end{lemma}
\begin{proof}
For a fixed constant Hermitian matrix $Q>0$,
\eqref{eq:linearized-flat} gives $L_Qw\leq c_Q$
in the viscosity sense. The truncation
\[
    w^{(L)}=\max\{w,c_Qt-L\},\qquad L>0,
\]
satisfies this same linear inequality, since an upper
test for the maximum touches $w$ or $c_Qt-L$ at that point and $L_Q(c_Qt-L)=c_Q$.

Let $\mathcal Q$ be a relatively compact closed coordinate
cylinder. We write $y=(t,x)$ in real space-time coordinates.
We define the sup-convolution
\begin{equation}\label{eq:flat-sup-convolution}
    w^{(L),\varepsilon}(y)
    =\sup_{\zeta\in\mathcal Q}
    \left\{
        w^{(L)}(\zeta)
        -\frac{|y-\zeta|^2}{2\varepsilon}
    \right\}.
\end{equation}
Since $w^{(L)}$ is bounded and upper semicontinuous on
$\mathcal Q$, the supremum is attained.

We fix a smaller cylinder
$\mathcal Q'\Subset\operatorname{int}\mathcal Q$.
If $\zeta_y$ is a maximizing point corresponding to
$y\in\mathcal Q'$, then, by taking $\zeta=y$ in \eqref{eq:flat-sup-convolution},
\[
\begin{aligned}
    \frac{|y-\zeta_y|^2}{2\varepsilon}
    &=w^{(L)}(\zeta_y)-w^{(L),\varepsilon}(y)\\
    &\leq w^{(L)}(\zeta_y)-w^{(L)}(y)\\
    &\leq\operatorname{osc}_{\mathcal Q}w^{(L)}.
\end{aligned}
\]
Consequently,
\[
    |y-\zeta_y|
    \leq
    \sqrt{2\varepsilon
          \operatorname{osc}_{\mathcal Q}w^{(L)}}.
\]
Thus, for sufficiently small $\varepsilon$, every such
maximizing point lies in the interior of $\mathcal Q$.

Suppose that $q$ is an upper test for
$w^{(L),\varepsilon}$ at $y_0\in\mathcal Q'$.
Let $\zeta_0$ be a corresponding maximizing point. We set
$d=\zeta_0-y_0$. For $\zeta$ sufficiently close to
$\zeta_0$, the definition of the sup-convolution gives
\[
    w^{(L),\varepsilon}(\zeta-d)
    \geq w^{(L)}(\zeta)
         -\frac{|d|^2}{2\varepsilon}.
\]
Since $q$ touches $w^{(L),\varepsilon}$ from above
at $y_0$, it follows that
\[
    w^{(L)}(\zeta)
    \leq q(\zeta-d)+\frac{|d|^2}{2\varepsilon},
\]
with equality at $\zeta=\zeta_0$. Hence
\[
    \widetilde q(\zeta)
    =q(\zeta-d)+\frac{|d|^2}{2\varepsilon}
\]
is an upper test for $w^{(L)}$ at $\zeta_0$.
The coefficients of $L_Q$ are constant, so
\[
    L_Qq(y_0)
    =L_Q\widetilde q(\zeta_0)
    \leq c_Q.
\]
This proves that $w^{(L),\varepsilon}$ satisfies
$L_Qw^{(L),\varepsilon}\leq c_Q$ in the viscosity sense
on $\mathcal Q'$.

We next show that this inequality holds distributionally.
The identity
\[
\begin{aligned}
    w^{(L),\varepsilon}(y)
    +\frac{|y|^2}{2\varepsilon}
    =
    \sup_{\zeta\in\mathcal Q}
    \left\{
        w^{(L)}(\zeta)
        +\frac{\langle y,\zeta\rangle}{\varepsilon}
        -\frac{|\zeta|^2}{2\varepsilon}
    \right\}
\end{aligned}
\]
shows that $v=w^{(L),\varepsilon}$ is semiconvex,
that is, convex after addition of a quadratic.
It is locally Lipschitz and has a second-order Taylor
expansion almost everywhere by
\cite[Theorem~A.2]{CrandallIshiiLions1992}.
In real coordinates $L_Q=\partial_t-\tr(A_QD_x^2)$
with $A_Q$ constant positive definite, as is seen by
unitarily diagonalizing $Q$.

The distributional Hessian of a convex function is a
positive matrix of measures, since second differences
in each direction are nonnegative. Subtracting the
quadratic thus gives
\[
    D_x^2v=B\,dy+\Sigma,\qquad \Sigma\geq0,\quad \Sigma\perp dy.
\]
At almost every expansion point $y_0$, $B(y_0)$ is the
spatial block of the Taylor Hessian. Indeed, subtracting
the affine Taylor polynomial from $v(y_0+r\,\cdot)$
and dividing by $r^2$ gives local uniform convergence
to the quadratic term. Its spatial Hessian is the
distributional limit of the rescaled Hessians, which
also converge to $B(y_0)\,dy$ by differentiation of
measures, since $\Sigma$ has density zero there.

Adding $\delta|y-y_0|^2$ to the Taylor polynomial
gives an upper test for each $\delta>0$.
Letting $\delta\downarrow0$ yields
$v_t-\tr(A_QB)\leq c_Q$ almost everywhere.
The weak time derivative agrees almost everywhere with
$v_t$ by local Lipschitz continuity. Consequently
\[
    L_Qv=(v_t-\tr(A_QB))\,dy-\tr(A_Q\Sigma)\leq c_Q\,dy.
\]

As $\varepsilon\downarrow0$, upper semicontinuity of
$w^{(L)}$ and the displacement estimate above give
\[
    w^{(L),\varepsilon}\downarrow w^{(L)}
    \qquad\text{pointwise}.
\]
Since these functions are uniformly bounded on compact
subsets for fixed $L$, the convergence also holds in
$L^1_{\rm loc}$. We may therefore pass to the
distributional inequality
\[
    L_Qw^{(L)}\leq c_Q.
\]
If $w\in L^1_{\rm loc}$, then
$w^{(L)}\downarrow w$ in $L^1_{\rm loc}$ as
$L\to\infty$, which proves the distributional assertion
for $w$.

We now prove the assertion concerning convex combinations.
In a holomorphic coordinate chart, we write $\nu=e^b\mu$,
where $\mu$ is a constant positive coordinate volume form,
and choose smooth local potentials $a_i$ of $\alpha_i$.
The functions
\[
    w_i=u_i+a_i+tb,\qquad i=1,2,
\]
satisfy
\[
    L_Qw_i\leq c_Q
\]
in the viscosity sense for every $Q>0$, by
\eqref{eq:linearized-flat}.

We fix $Q>0$. Applying the preceding construction to each
$w_i$, with the same truncation function $c_Qt-L$, gives
\[
    L_Qw_i^{(L),\varepsilon}\leq c_Q
\]
distributionally on smaller cylinders. By linearity,
the function
\[
    v_{\lambda,L,\varepsilon}
    =\lambda w_1^{(L),\varepsilon}
     +(1-\lambda)w_2^{(L),\varepsilon}
\]
satisfies
\[
    L_Qv_{\lambda,L,\varepsilon}
    \leq\lambda c_Q+(1-\lambda)c_Q=c_Q
\]
in the sense of distributions.

Let $\rho_\delta$ be a smooth nonnegative space-time
mollifier of integral one. Since $L_Q$ has constant
coefficients, convolution on a smaller cylinder gives
\[
\begin{aligned}
    L_Q(v_{\lambda,L,\varepsilon}*\rho_\delta)
    &=(L_Qv_{\lambda,L,\varepsilon})*\rho_\delta\\
    &\leq c_Q.
\end{aligned}
\]
The functions $v_{\lambda,L,\varepsilon}*\rho_\delta$
are smooth and converge locally uniformly to
$v_{\lambda,L,\varepsilon}$ as $\delta\downarrow0$,
because $v_{\lambda,L,\varepsilon}$ is locally Lipschitz.
Suppose $q$ touches $f$ strictly from above at $p$
and $f_j\to f$ locally uniformly or $f_j\downarrow f$,
with all functions upper semicontinuous.
On a small closed cylinder centered at $p$ let $p_j$
maximize $f_j-q$. Along any subsequence with $p_j\to p'$,
\[
    0=\lim_j(f_j-q)(p)
       \leq\liminf_j(f_j-q)(p_j)
       \leq\limsup_j(f_j-q)(p_j)
       \leq(f-q)(p')\leq0.
\]
In the decreasing case the penultimate inequality follows
by bounding $f_j$ by $f_m$ for $j\geq m$ and then letting
$m\to\infty$. Thus $p_j\to p$ by strictness, and
$q+(f_j-q)(p_j)$ is an upper test for $f_j$ at $p_j$
for large $j$. Passing to the limit preserves the
viscosity inequality for $L_Q$.
The perturbation $|x-x_0|^4+(t-t_0)^2$ handles nonstrict
contacts. We first let $\delta\downarrow0$, then
$\varepsilon\downarrow0$ and finally $L\to\infty$.
The last two limits decrease pointwise, first to
$\lambda w_1^{(L)}+(1-\lambda)w_2^{(L)}$ and then to
$\lambda w_1+(1-\lambda)w_2$. Thus
\[
    L_Q(\lambda w_1+(1-\lambda)w_2)\leq c_Q
\]
at finite upper contacts.

Since $Q>0$ was arbitrary, \eqref{eq:tangent} and
\eqref{eq:linearized-flat} imply that
\[
\begin{aligned}
    w_\lambda
    &=\lambda w_1+(1-\lambda)w_2\\
    &=u_\lambda
      +\lambda a_1+(1-\lambda)a_2+tb
\end{aligned}
\]
satisfies the upper tests for \eqref{eq:local-measure-equation}.
Since $\ddbar(\lambda a_1+(1-\lambda)a_2)=\alpha_\lambda$,
\eqref{eq:scalar-test-change} gives the asserted inequality
for $u_\lambda$. The upper initial condition
\eqref{eq:intro-upper-trace} follows from
\[
\begin{aligned}
    \limsup_{\substack{t\downarrow0\\y\to x}}
        u_\lambda(t,y)
    &\leq
      \lambda\limsup_{\substack{t\downarrow0\\y\to x}}
        u_1(t,y)
      +(1-\lambda)\limsup_{\substack{t\downarrow0\\y\to x}}
        u_2(t,y)\\
    &\leq\lambda\psi_1(x)+(1-\lambda)\psi_2(x).
\end{aligned}
\]
\end{proof}

\begin{proposition}\label{v5:prop:perron-concavity}
We fix $\varphi\in\mathcal A_\nu$. For
$T=\alpha+\ddbar\psi$ we write $U_T=U_\infty$ in this
representation and put $V_T=U_T-I$. For $0<\lambda<1$,
using the convex combination of the pairs
$(\alpha_i,\psi_i)$ on the left, we have
\[
    V_{\lambda T_1+(1-\lambda)T_2}(t)
    \geq\lambda V_{T_1}(t)+(1-\lambda)V_{T_2}(t).
\]
For $\gamma T$ represented by $(\gamma\alpha,\gamma\psi)$,
the scaling law is
\begin{equation}\label{eq:canonical-scaling}
    V_{\gamma T}(t)=\gamma V_T(t/\gamma),
    \qquad \gamma>0.
\end{equation}
The function $V_T$ is concave in time and satisfies
\[
    V_T(t)\geq V_T(s)+(t-s)\varphi,
    \qquad 0<s<t.
\]
For each $E\Subset M$ and $0<a<S<\infty$,
\begin{equation}\label{eq:stationary-secant-bound}
    \varphi(x)\leq D^+V_T(t,x)\leq D^-V_T(t,x)
    \leq C_{E,a,S}+\frac{\psi^-(x)}{a},
    \qquad a\leq t\leq S,
\end{equation}
where both $\psi(x)$ and $\varphi(x)$ are finite,
and $D^\pm$ denote the right and left time
derivatives, respectively. In particular,
$V_T$ is locally Lipschitz in time into
$L^p_{\mathrm{loc}}(M)$ for every $1\leq p<\infty$.
If $T$ has vanishing Lelong numbers, then
\[
    e^{\partial_t V_T}\in
    L^\infty([a,S];L^p(E,\nu))
\]
for every such $p$. Under
\eqref{eq:intro-density-condition}, these conclusions
apply with $\varphi=0$.
\end{proposition}

\begin{proof}
The convex combination of $U_{T_1}$ and $U_{T_2}$
is finite almost everywhere on each slice by
Lemma~\ref{lem:general-envelope}. By
Lemma~\ref{lem:affine-subsolutions} it is admissible for
the combined pair. Domination by the pointwise supremum
in \eqref{eq:parabolic-envelope} and subtraction of $I$
give the first inequality.

For $\gamma>0$ we set $U^\gamma(t)=\gamma U(t/\gamma)+nt\log\gamma$.
An upper test $q$ for $U^\gamma$ at time $t=\gamma s$
induces the test $\gamma^{-1}q(\gamma s)-ns\log\gamma$
for $U$. Its time derivative is $q_t-n\log\gamma$ and
its form is $\gamma^{-1}(\gamma\alpha+t\theta+\ddbar q)$.
The factors cancel in \eqref{eq:intro-scalar}.
The upper trace scales by $\gamma$, and the inverse
uses $1/\gamma$. The bijection preserves pointwise order,
so $I(t)=\gamma I(t/\gamma)+nt\log\gamma$ gives
\eqref{eq:canonical-scaling}.

For $s=\lambda s_1+(1-\lambda)s_2$, we set
$\gamma_i=s/s_i$ and $c_1=\lambda s_1/s$,
$c_2=(1-\lambda)s_2/s$.
Then $\sum_i c_i=\sum_i c_i\gamma_i=1$, and
\begin{equation}\label{eq:temporal-concavity-weights}
\begin{aligned}
    V_T(s)
    &\geq\sum_i c_i V_{\gamma_iT}(s)\\
    &=\lambda V_T(s_1)+(1-\lambda)V_T(s_2).
\end{aligned}
\end{equation}
Thus $V_T$ is concave in time.

Where both $\psi(x)$ and $\varphi(x)$ are finite,
$V_T(t,x)-t\varphi(x)$ is finite, concave and
bounded below by $\psi(x)$ by
\eqref{eq:stationary-lower-barrier}. It is therefore
nondecreasing, since a negative secant would force
divergence to $-\infty$. The inequality
$V_T(t)\geq V_T(s)+(t-s)\varphi$ for $s<t$ holds
almost everywhere and hence everywhere by
\eqref{eq:qpsh-ball-values}.

At the same finite points, Lemma~\ref{lem:general-envelope}
gives $V_T(0+)=\psi$. Concavity and
\eqref{eq:general-ball-upper} on a finite cover give
\[
    \varphi\leq D^+V_T\leq D^-V_T
    \leq\frac{V_T(t)-\psi}{t}
    \leq C_{E,a,S}+\psi^-/a .
\]
The secants on $[a,S]$ are therefore bounded in absolute
value by $C_{E,a,S}+\psi^-/a+\varphi^-$, which belongs
to every finite $L^p(E,\nu)$ by \eqref{eq:qpsh-finite-powers}.
This proves the Lipschitz assertion. For zero Lelong numbers,
both one-sided derivatives satisfy
$e^{pD^\pm V_T}\leq e^{pC_{E,a,S}}e^{p\psi^-/a}$,
integrable by \eqref{eq:zero-lelong-integrability}.
The slopes are measurable limits of difference quotients
and agree almost everywhere in space-time by concavity
and Fubini's theorem.
\end{proof}

\begin{corollary}\label{v5:cor:perron-restart}
Suppose that the maximal scalar potential $U$
associated with $(\alpha,\psi)$ on $(0,S)$
satisfies $U(t,\cdot)\not\equiv-\infty$ for
every $t\in(0,S)$.
For $0<a<S$, let $U^{(a)}$ denote the maximal
scalar potential on $(0,S-a)$ associated with
the initial representative
$(\alpha+a\theta,U(a))$. Then $U^{(a)}$ exists
and
\begin{equation}\label{eq:canonical-semigroup}
\begin{gathered}
    U^{(a)}(s)=U(a+s),\\
    g_{g_T(a)}(s)=g_T(a+s),
    \qquad 0<s<S-a.
\end{gathered}
\end{equation}
\end{corollary}

\begin{proof}
By upper semicontinuity of $U$, the function
$U(a+s)$ satisfies the upper initial condition
for $(\alpha+a\theta,U(a))$. Thus
Lemma~\ref{lem:general-envelope} gives the
existence of $U^{(a)}$ and
\[
    U(a+s)\leq U^{(a)}(s).
\]
Conversely, we define
\[
    \widetilde U(t)=
    \begin{cases}
        U(t),&0<t\leq a,\\
        U^{(a)}(t-a),&a<t<S.
    \end{cases}
\]
The joint upper trace of $U^{(a)}$ makes $\widetilde U$
upper semicontinuous across $t=a$. Since $\widetilde U=U$
for $t\leq a$, a finite upper test there restricts to a
past upper test of $U$. By \eqref{eq:scalar-test-change}
and Lemma~\ref{lem:past-upper-test} it satisfies the
subsolution inequality for \eqref{eq:intro-scalar}.
For $t>a$ the background is
$(\alpha+a\theta)+(t-a)\theta=\alpha+t\theta$.
Thus $\widetilde U\in\mathcal S_S$ and
$\widetilde U\leq U$ by Lemma~\ref{lem:general-envelope}.
This gives the reverse inequality and, after applying
$\ddbar$ in space, \eqref{eq:canonical-semigroup}.
\end{proof}

For the twisted K\"ahler--Ricci flow in a fixed K\"ahler
class on a compact manifold, Di Nezza, Guedj and Lu
deduce the semigroup property from maximality
\cite[Theorem~1.5 and the following paragraph, p.~5]{DiNezzaGuedjLu2026GeometricSmoothing}.
Their subsolutions are smooth at positive times on a
Zariski dense open set
\cite[Definition~1.3, p.~5]{DiNezzaGuedjLu2026GeometricSmoothing}.
In the proof of Corollary~\ref{v5:cor:perron-restart},
the viscosity subsolution inequality for $\widetilde U$
at $t=a$ follows from \eqref{eq:scalar-test-change}
and Lemma~\ref{lem:past-upper-test}.

\begin{proposition}\label{v5:prop:perron-tangent}
Suppose that $T$ is smooth and strictly positive on an
open set $\Omega\subset M$ and that some stationary
viscosity subsolution $\varphi\in\mathcal A_\nu$ of
\eqref{eq:stationary} is locally bounded on $\Omega$.
Then the envelope $U=U_\infty$ defined by
\eqref{eq:parabolic-envelope} satisfies, uniformly on
compact subsets of $\Omega$,
\[
 U(t)=\psi+t\log(T^n/\nu)+O(t^2(1+|\log t|))\quad(t\downarrow0).
\]
\end{proposition}
\begin{proof}
Since $\ddbar\psi=T-\alpha$ is smooth on $\Omega$,
\eqref{eq:ddbar-regularity} gives $\psi\in C^\infty(\Omega)$.

Let $B_0\Subset B_1\Subset B_2\Subset\Omega$ be nested
coordinate balls and let $J=\log(T^n/\nu)$.

We choose $B'$ with $B_1\Subset B'\Subset B_2$ and a smooth
cutoff $0\leq\rho\leq1$ on $\overline B_2$, zero on
$\overline{B'}$ and one near $\partial B_2$.
Since $T>0$ on $\overline B_2$, we can choose $\delta,\tau>0$
so that $G(t)=T+\delta\ddbar\rho+t\theta>0$ on
$[0,\tau]\times\overline B_2$. We fix
\[
    K>\max\left\{0,\sup_{[0,\tau]\times\overline B_2}
                    \log\frac{G(t)^n}{\nu}\right\},
    \qquad H=\psi+\delta\rho+Kt .
\]
Then $\partial_tH>\log(G(t)^n/\nu)$. Extending $U$ to
$t=0$ by $\psi$, we obtain an upper semicontinuous function
by \eqref{eq:intro-upper-trace}. Since $\rho=1$ near
$\partial B_2$, compactness gives $U\leq H$ on
$[0,\tau]\times\partial B_2$ after decreasing $\tau$.
If $m=\max_{[0,\tau]\times\overline B_2}(U-H)>0$,
then $H+m$ is a past upper test for $U$ at a point of
$(0,\tau]\times B_2$. By \eqref{eq:scalar-test-change}
and Lemma~\ref{lem:past-upper-test}, this would give
$K\leq\log(G(t)^n/\nu)$ at that point.
Thus $U\leq\psi+Kt$ on $\overline{B'}$.

Let $0\leq\sigma\leq1$ be smooth on $\overline{B'}$,
zero on $\overline B_1$ and one near $\partial B'$.
We fix $D>\max\{0,K-\inf_{\overline{B'}}J\}$. For
\[
    H_1=\psi+t(J+D\sigma)+C_0t^2
\]
the associated form $T+t(\theta+\ddbar J+D\ddbar\sigma)$
has log density relative to $\nu$ equal to $J+O(t)$
uniformly on $\overline{B'}$, independently of $C_0$.
If $Ct$ bounds the absolute error, then $2C_0>C$ gives
a strict supersolution for $t>0$, since
$\partial_tH_1=J+D\sigma+2C_0t$. By the first estimate
and the choice of $D$, we have $U\leq H_1$ at $t=0$ and
on $(0,\tau]\times\partial B'$ after decreasing $\tau$.
The same maximum argument on $B'$ gives
\[
    U(t)\leq\psi+tJ+C_0t^2
    \qquad\text{on }\overline B_1
\]
for all sufficiently small $t>0$.

For the lower bound on $U$ in $B_0$, we choose a smooth
function $\chi:\overline B_1\to[0,1]$ equal to zero near
$\overline B_0$ and to one near $\partial B_1$.
Since $\varphi$ is locally bounded on $\Omega$, we may fix
\[
    c\geq n+\max\{0,\sup_{\overline B_1}(J-\varphi)\}.
\]
For $C>0$ we set
\[
    U_-=\psi+tJ-Ct^2(1-\log t)
                 +(nt\log t-ct)\chi.
\]
The corresponding form is
\[
    G_-:=\alpha+t\theta+\ddbar U_-
    =T+t(\theta+\ddbar J)
       +(nt\log t-ct)\ddbar\chi.
\]
By strict positivity of $T$ on $\overline B_1$,
there exists $C_1>0$ such that
\[
    (1-\delta(t))T\leq G_-(t)
        \leq(1+\delta(t))T,
    \qquad
    \delta(t)=C_1t(1+|\log t|).
\]
These estimates are independent of $C$.
For sufficiently small $t>0$, we therefore
have $G_-(t)>0$ and
\[
    \log\frac{G_-(t)^n}{\nu}
    \geq J+n\log(1-\delta(t))
    \geq J-C_2t(1+|\log t|).
\]
On the other hand,
\[
    \partial_tU_-
    =J-Ct(1-2\log t)
       +(n\log t+n-c)\chi.
\]
For $0<t<1$, the last term is nonpositive.
Choosing $C\geq C_2$, we obtain
\begin{equation}\label{eq:perron-tangent-lower}
    \partial_tU_-
    \leq J-C_2t(1+|\log t|)
    \leq\log\frac{G_-(t)^n}{\nu}.
\end{equation}
Thus, for sufficiently small $t_0>0$, $U_-$ is a
smooth subsolution of \eqref{eq:intro-scalar}
on $(0,t_0]\times B_1$.

Near $\partial B_1$, where $\chi=1$,
we have
\[
    U_--(\psi+I(t)+t\varphi)
    =t(J+n-c-\varphi)-Ct^2(1-\log t)\leq0.
\]
For $U_\varphi$ as in \eqref{eq:stationary-parabolic-test},
we set
\[
    \widetilde U(t,x)=
    \begin{cases}
      \max\{U_-(t,x),U_\varphi(t,x)\},
           &0<t\leq t_0,\ x\in B_1,\\
      U_\varphi(t,x),&\text{otherwise}.
    \end{cases}
\]
The inequality near $\partial B_1$ gives
$\widetilde U=U_\varphi$ there. Since
$\widetilde U(t_0)\geq U_\varphi(t_0)$, the function
$\widetilde U$ is upper semicontinuous also at $t_0$.
The uniform convergence $U_-(t)\to\psi$ on $\overline B_1$
and \eqref{eq:intro-upper-trace} for $U_\varphi$ give
\eqref{eq:intro-upper-trace} for $\widetilde U$.

Suppose that $q$ touches $\widetilde U$ from above
at $(t,x)$, where $\widetilde U(t,x)>-\infty$.
If $\widetilde U(t,x)=U_\varphi(t,x)$, then $q$
also touches $U_\varphi$ from above at $(t,x)$.
Since $U_\varphi$ in \eqref{eq:stationary-parabolic-test}
is a viscosity subsolution of \eqref{eq:intro-scalar},
\eqref{eq:flat-upper-test} and \eqref{eq:scalar-test-change}
give
\begin{equation}\label{eq:perron-tangent-test}
\begin{aligned}
    \alpha+t\theta+\ddbar q&>0,\\
    \partial_tq
    &\leq\log\frac{(\alpha+t\theta+\ddbar q)^n}{\nu}
\end{aligned}
\end{equation}
at $(t,x)$.

Otherwise, $x\in B_1$, $0<t\leq t_0$, and $q$
touches $U_-$ from above relative to
$(0,t_0]\times B_1$. Consequently, at $(t,x)$,
\[
    \partial_tq\leq\partial_tU_-,
    \qquad
    \alpha+t\theta+\ddbar q\geq G_->0.
\]
The time derivatives agree if $t<t_0$, while
the inequality at $t=t_0$ follows by taking
the left derivative of $q-U_-$.
By \eqref{eq:perron-tangent-lower} and monotonicity
of the determinant on positive definite Hermitian
matrices, we obtain
\[
    \partial_tq
    \leq\partial_tU_-
    \leq\log\frac{G_-^n}{\nu}
    \leq\log\frac{(\alpha+t\theta+\ddbar q)^n}{\nu}.
\]
Thus \eqref{eq:perron-tangent-test} holds in
both cases, and $\widetilde U\in\mathcal S_\infty$.

By \eqref{eq:parabolic-envelope}, $U=U_\infty\geq\widetilde U$.
Since $\chi=0$ on $B_0$, we obtain
\[
    U(t)\geq\psi+tJ-Ct^2(1-\log t)
\]
on $\overline B_0$ for $0<t\leq t_0$. Combining this with
the upper estimate on $\overline B_1$ proves the expansion
on $\overline B_0$. For a compact subset of $\Omega$, a finite cover by
such balls gives the assertion with $C=\max_i C_i$
and $t_0=\min_i t_{0,i}$, where $C_i,t_{0,i}$ are the
corresponding local constants and times.
\end{proof}

\subsection{The nonpluripolar Monge--Amp\`ere equation}\label{v6:sec:measure}

We first show how to pass from bounded truncations
to a nonpluripolar equation when the densities have
a weak $L^p$ limit.

\begin{lemma}\label{lem:measure-convergence}
Let $u_j,u\in\PSH(B)$ on a coordinate ball
$B\subset\C^n$, and suppose that $u_j\to u$
locally in capacity as defined after \eqref{eq:BT-capacity}.
Assume that the $u_j$ are locally uniformly
bounded above and possess a common
plurisubharmonic lower bound $\ell$.
Let $\mu$ be a smooth positive volume form
on $B$, and suppose that
\[
    \left\langle(\ddbar u_j)^n\right\rangle=f_j\mu,
    \qquad
    f_j\rightharpoonup f
    \quad\text{in }L^p_{\mathrm{loc}}(B,\mu)
\]
for some $p>1$. Then
\[
    \left\langle(\ddbar u)^n\right\rangle=f\mu.
\]
The same conclusion holds if local convergence in capacity
is replaced by monotone almost everywhere convergence.
\end{lemma}

\begin{proof}
A positive affine rescaling of $|z|^2$ taking values
in $[0,1]$ on $B$ shows by \eqref{eq:BT-capacity}
that convergence in capacity implies convergence in
measure on compact subsets. Thus $u\geq\ell$ almost
everywhere, hence everywhere by \eqref{eq:qpsh-ball-values}.
For integers $k\geq1$ we set
\[
    r_k(s)=\min\{1,\max\{0,s+k\}\},
    \qquad r_k(-\infty)=0.
\]
Since $\{\ell>-k\}\subseteq\{u_j>-k\}$, by
\cite[Corollary~4.3 and p.~236]{BedfordTaylor1987FineTopology}
(also \cite[Proposition~1.4]{BEGZ2010BigClasses}),
we have
\begin{equation}\label{eq:weighted-truncation}
    r_k(\ell)f_j\mu
    =r_k(\ell)
    \bigl(\ddbar\max\{u_j,-k\}\bigr)^n.
\end{equation}

For fixed $k$ we set $a_j=\max\{u_j,-k\}$ and
$a=\max\{u,-k\}$. Truncation does not increase differences.
Let $B_r\Subset B_R\Subset B$ be concentric.
The functions $a_j,a,|z|^2$ are
uniformly bounded on $B_R$. There exist $c\in\R$ and
$C_0>0$, independent of $j$, such that
\[
    V_j=(a_j+a+|z|^2+c)/C_0\in\PSH(B_R),
       \qquad 0\leq V_j\leq1.
\]
For every Borel set $E\subset B_r$,
\eqref{eq:BT-capacity} and \eqref{eq:nested-BT-capacity}
give
\[
    \int_E(\ddbar V_j)^n\leq\capBT(E,B_R)
                 \leq C\capBT(E,B).
\]
All terms in the expansion of $(\ddbar V_j)^n$ are
nonnegative. Thus for $l,m\geq0$ with $l+m\leq n$,
\[
 \int_E(\ddbar a_j)^l\wedge(\ddbar a)^m
           \wedge(\ddbar|z|^2)^{n-l-m}
       \leq C C_0^n\capBT(E,B).
\]

For real $\chi\in C_c^\infty(B_r)$, the Bedford--Taylor
integration-by-parts formula
\cite[Corollary~2.8]{BedfordTaylor1982Capacity}
gives
\[
\begin{aligned}
    &\int_B\chi\bigl((\ddbar a_j)^n
                         -(\ddbar a)^n\bigr)\\
    &\quad=
    \int_B(a_j-a)\ddbar\chi\wedge
    \sum_{l=0}^{n-1}
    (\ddbar a_j)^l\wedge(\ddbar a)^{n-1-l}.
\end{aligned}
\]
On $K=\supp\chi$ we have $-Cg_{\mathrm{Euc}}\leq
\ddbar\chi\leq Cg_{\mathrm{Euc}}$.
Splitting at $|a_j-a|=\delta$ bounds the absolute
value by
\[
 C\delta\capBT(K,B)+C\capBT(K\cap\{|a_j-a|>\delta\},B).
\]
The first capacity is finite by
\cite[Theorem~2.10(i)]{BedfordTaylor1982Capacity}
and the local mass bound for bounded psh functions.
Letting $j\to\infty$ and then $\delta\downarrow0$ gives
weak convergence, also against continuous compactly
supported tests by the uniform local mass bound.

By \cite[Theorem~3.5]{BedfordTaylor1982Capacity},
$r_k(\ell)$ is continuous outside an open set of
arbitrarily small capacity. On the remaining closed
part of a compact neighborhood of $K$ it has a continuous
extension to the neighborhood with values in $[0,1]$.
Replacing $r_k(\ell)$ by this extension in the integral
against $\chi$ changes its value by at most $C\|\chi\|_\infty$ times the exceptional capacity
for both the limit and the approximants. Thus
\[
    r_k(\ell)(\ddbar a_j)^n\rightharpoonup
    r_k(\ell)(\ddbar a)^n .
\]
Since $\chi r_k(\ell)$ belongs to the dual test space
$L^{p'}$ on $K$, weak convergence of $f_j$ gives
$r_k(\ell)f\mu=r_k(\ell)(\ddbar a)^n$ by
\eqref{eq:weighted-truncation}, with $f\geq0$.
Dividing on $\{r_k(\ell)\geq1/m\}$ and letting
$m\to\infty$ gives equality on $\{\ell>-k\}$.

We fix a positive integer $h$. For every $k\geq h$,
plurifine locality of the Bedford--Taylor product
gives
\[
\begin{aligned}
    &\mathbf{1}_{\{u>-h\}\cap\{\ell>-k\}}
    \bigl(\ddbar\max\{u,-h\}\bigr)^n\\
    &\qquad=
    \mathbf{1}_{\{u>-h\}\cap\{\ell>-k\}}f\mu.
\end{aligned}
\]
By the capacity-zero property following
\eqref{eq:BT-capacity}, the locally bounded truncation
measure gives no mass to $\{\ell=-\infty\}$. This set
also has volume zero since $\ell$ is locally integrable.
Letting $k\to\infty$ therefore gives
\[
    \mathbf{1}_{\{u>-h\}}(\ddbar\max\{u,-h\})^n
    =\mathbf{1}_{\{u>-h\}}f\mu .
\]
The mass on each compact $K\Subset B$ is bounded by
$\int_K f\,d\mu$ independently of $h$. Thus
\eqref{eq:nonpluripolar-product} is locally finite
\cite[Definition~1.1]{BEGZ2010BigClasses}. Letting
$h\to\infty$ gives the assertion since $\{u=-\infty\}$
has volume zero. In the monotone case
\cite[Theorem~7.2]{BedfordTaylor1982Capacity} gives
uniform convergence on compact subsets outside an
open set of arbitrarily small capacity, which suffices.
\end{proof}

We next approximate the maximal potential on a coordinate
ball by solutions with continuous boundary values.

\begin{lemma}\label{lem:local-dirichlet-reconstruction}
Under the hypotheses of Proposition~\ref{v5:prop:perron-concavity},
let $B\Subset B'\Subset M$ be coordinate balls with
$\overline{B'}$ contained in one holomorphic chart.
Let $a_0$ be a smooth local potential of $\alpha$.
For a constant positive coordinate volume form $\mu$ on $B'$,
we write $\nu=e^b\mu$ and set $b_*=b+\varphi\in\PSH(B')$.
For the maximal potential $U=U_T$, we define
\[
    w=U+a_0+tb,\qquad q=w-I,\qquad \psi_B=\psi+a_0.
\]
We fix a nonnegative radial
$\chi\in C_c^\infty(\B^n)$ of integral one with
respect to real coordinate Lebesgue measure, and put
$\chi_\varepsilon(z)=\varepsilon^{-2n}\chi(z/\varepsilon)$.
For a sequence $\varepsilon_j\downarrow0$ with
$\varepsilon_1$ sufficiently small for convolution
on $\overline B$, we set
\[
    q_j(t)=q(t)*\chi_{\varepsilon_j},\qquad
    q_j(0)=\psi_B*\chi_{\varepsilon_j}.
\]
Then the problems
\begin{equation}\label{eq:local-measure-dirichlet}
\begin{cases}
    (\ddbar v_j)^n=e^{\partial_t v_j}\mu
    &\text{on }(0,\infty)\times B,\\
    v_j(0)=q_j(0)&\text{on }\overline B,\\
    v_j(t)=q_j(t)+I(t)&\text{on }\partial B,\quad t>0
\end{cases}
\end{equation}
have unique continuous viscosity solutions $v_j$
of \eqref{eq:local-measure-equation} with the indicated
data. Their slices are psh and
\[
    dt\wedge(\ddbar v_j(t))^n
      =e^{\partial_t v_j}\,dt\wedge\mu
\]
as measures on $(0,\infty)\times B$, with the spatial
Bedford--Taylor product. They satisfy
\begin{equation}\label{eq:local-measure-order}
    w\leq v_{j+1}\leq v_j,\qquad
    v_j\downarrow w
    \quad\text{on }(0,\infty)\times B.
\end{equation}
Moreover, $N_j=v_j-I$ is concave in time and satisfies
\[
    N_j(t)\geq N_j(s)+(t-s)b_*,
    \qquad 0<s<t.
\]
In particular, if $b_*\geq0$ on $B'$, then
$N_j$ is nondecreasing in time. 
\end{lemma}

\begin{proof}
By Lemma~\ref{lem:general-envelope},
$q(t)\geq\psi_B+tb_*$ and $q(t)\to\psi_B$ locally in
$L^1$ at zero. By \eqref{eq:intro-upper-trace},
$\limsup_{t\downarrow0,\,y\to x}q(t,y)\leq\psi_B(x)$
for $x\in B'$.
The slices of $q$ are plurisubharmonic.
By Proposition~\ref{v5:prop:perron-concavity},
$q$ is concave in time and
\[
    q(t)\geq q(s)+(t-s)b_*,
    \qquad 0<s<t.
\]
Integrating the concavity and slope inequalities against
the nonnegative kernel proves concavity of $q_j$ and gives
\[
    q_j(t)\geq q_j(s)+(t-s)b_{*,j},
    \qquad b_{*,j}=(b_*)\ast\chi_{\varepsilon_j},
\]
where $b_{*,j}$ is smooth and bounded on
$\overline B$ for each fixed $j$.
By radial regularization
\cite[Chapter~I, Theorem~5.5]{DemaillyCADG},
$q_j(t)\downarrow q(t)$ and $q_j(0)\downarrow\psi_B$.
Indeed, the convolution averages spherical means, which
increase with radius. The local $L^1$
continuity of $q$ in time, including at zero,
gives $q_j\in C([0,\infty)\times\overline B)$.

We fix $j$ and a finite horizon $R>0$. On $(0,R)\times\partial B$
we write $h_j=q_j+I$, and on $\{0\}\times\overline B$ we set
$h_j=q_j(0)$. These data are continuous, including at
$\{0\}\times\partial B$, and bounded since $q_j$ is continuous
through $R$. The initial function is psh. For $0<t<R$,
concavity, continuity at zero and the slope inequality give
\[
    tb_{*,j}\leq tD^+q_j(t)\leq tD^-q_j(t)
       \leq q_j(t)-q_j(0).
\]
Thus $h_j$ is locally uniformly Lipschitz in positive time
and $t|D^\pm h_j|\leq C_{j,R}$ on $(0,R)\times\partial B$.
On this lateral boundary we also have, in distributions,
$t^2\partial_{tt}h_j\leq nt\leq nR$.
These are the estimates in
\cite[\textup{(6.4)}, Theorem~6.5]{GuedjLuZeriahi2021Dirichlet}.

The ball is smoothly bounded and strictly pseudoconvex.
We use zero nonlinearity and the positive constant density
of $\mu$ with respect to real Lebesgue measure, namely
$2^n n!\mu_m$ by \eqref{eq:euclidean-volume-convention}.
The cited theorem gives the continuous pluripotential
solution on $[0,R)\times\overline B$ as the envelope
of pluripotential subsolutions with boundary upper bound
$h_j$. By \cite[Theorem~4.5]{GuedjLuZeriahi2021Viscosity}
this is the unique continuous viscosity solution with
these data. Uniqueness on each shorter interval identifies
the restrictions, giving $v_j$ for all times.

For $0<S<R$, the smooth solution
\[
    w_0=|z|^2+t\log((\ddbar|z|^2)^n/\mu)-C
\]
lies below $v_j$ on $[0,S]\times\overline B$ for $C$
large. The function $\max\{w,w_0\}$ is a bounded
viscosity subsolution of \eqref{eq:local-measure-equation}
in the interior. Indeed, an upper test for the maximum
touches $w$ or $w_0$ at the same point. The lower bound
follows from $w_0$ and the upper bound from
\eqref{eq:general-ball-upper} on a finite cover by smaller balls.
Its upper boundary limits are at most $h_j$ by the
joint initial bound and $q\leq q_j$ on $\partial B$
with upper semicontinuity of $w$ across that boundary.
Thus \cite[Lemma~4.3]{GuedjLuZeriahi2021Viscosity}
gives $w\leq v_j$ on $(0,S)\times B$.
The same comparison gives $v_{j+1}\leq v_j$ since
$h_{j+1}\leq h_j$. Both inequalities hold for every $S$.

For $s=\lambda s_1+(1-\lambda)s_2$ as in
\eqref{eq:temporal-concavity-weights}, we take
$\gamma_i=s/s_i$, $c_1=\lambda s_1/s$ and
$c_2=(1-\lambda)s_2/s$. By the upper-test calculation
in the proof of \eqref{eq:canonical-scaling} and
Lemma~\ref{lem:affine-subsolutions},
\[
    \widehat v_j(r)=\sum_i c_i
        \bigl(\gamma_i v_j(r/\gamma_i)+nr\log\gamma_i\bigr)
\]
is a subsolution of \eqref{eq:local-measure-equation}.
Its initial value is $q_j(0)$. On $\partial B$,
\[
    \widehat v_j(r)-I(r)
     =\sum_i c_i\gamma_i q_j(r/\gamma_i)\leq q_j(r)
\]
by concavity with weights $c_i\gamma_i$ summing to one
and weighted mean time $r$. Applying
\cite[Lemma~4.3]{GuedjLuZeriahi2021Viscosity} on any
finite interval containing $s$ in its interior gives
$N_j(s)\geq\lambda N_j(s_1)+(1-\lambda)N_j(s_2)$.
Since $N_j(t)\geq q(t)\geq\psi_B+tb_*$, the concave
function $N_j(t,x)-tb_*(x)$ is bounded below on the
whole positive half-line wherever $\psi_B,b_*$ are finite.
It is therefore nondecreasing. For fixed $s<t$,
$N_j(t)\geq N_j(s)+(t-s)b_*$ holds everywhere by
\eqref{eq:qpsh-ball-values}, since both sides are psh.

The decreasing limit $v_\infty$ dominates $w$ and satisfies
the upper tests for \eqref{eq:local-measure-equation}
by the decreasing-limit argument in the proof of
Lemma~\ref{lem:affine-subsolutions}, applied for every $Q$.
At $(t_0,x_0)\in(0,\infty)\times\partial B$ its upper
limit from inside is at most
$\inf_j v_j(t_0,x_0)=w(t_0,x_0)$ by continuity of each
$v_j$. At $(0,x_0)$ for $x_0\in\overline B$ it is at
most $\inf_j q_j(0,x_0)=\psi_B(x_0)$ by the same argument.

We set $\widetilde U=v_\infty-a_0-tb$ inside $B$
and $\widetilde U=U$ elsewhere. These bounds give upper
semicontinuity and \eqref{eq:intro-upper-trace}.
At a finite contact on $\partial B$, any upper test
also touches $U$, since $\widetilde U\geq U$ with
equality there. There is no finite test at a pole.
Thus $\widetilde U\in\mathcal S_\infty$, and
Lemma~\ref{lem:general-envelope} gives $\widetilde U\leq U$.
This proves \eqref{eq:local-measure-order}.
\end{proof}

The measure identity in Lemma~\ref{lem:local-dirichlet-reconstruction}
holds in space and time for the local approximations.
To recover the volume measure at \emph{each} positive
time, we use concavity in time from
Proposition~\ref{v5:prop:perron-concavity} and approach
the prescribed time from both sides.

\begin{theorem}\label{v6:thm:measure}
\label{v6:cor:measure-density}
Under the hypotheses of Proposition~\ref{v5:prop:perron-concavity},
suppose that $T=\alpha+\ddbar\psi$ has vanishing Lelong numbers. Let $U$
be its maximal potential. We set
\[
    V=U-I,\qquad
    g_T(t)=\alpha+t\theta+\ddbar U(t).
\]
For every $t>0$, the left and right
time derivatives of $V(\,\cdot\,,x)$
coincide for almost every $x\in M$.
We denote their common value by $F(t,x)$.
Then
\begin{equation}\label{v6:eq:measure}
    \left\langle g_T(t)^n\right\rangle
    =t^n e^{F(t,\cdot)}\nu,
    \qquad t>0.
\end{equation}
Moreover, for every $1\leq p<\infty$,
\[
    V\in C^1((0,\infty);L^p_{\mathrm{loc}}(M)),
\]
and
\[
    e^F\in C((0,\infty);L^p_{\mathrm{loc}}(M)).
\]
In particular, \eqref{v6:eq:measure} also
holds as an identity of local space-time
measures.
\end{theorem}
\begin{proof}
We use the notation of Lemma~\ref{lem:local-dirichlet-reconstruction}.
We fix $E\Subset B$ and $0<a<S<\infty$.
Since $N_j$ is concave, $N_j\leq N_1$ and
$N_j(0)=q_j(0)\geq\psi_B$, we have
\begin{equation}\label{v6:eq:measure-dom}
\begin{aligned}
    b_*&\leq D^+N_j\leq D^-N_j \leq\frac{N_1(t)-\psi_B}{t}
    \leq C_{E,a,S}+\frac{\psi_B^-}{a}
\end{aligned}
\end{equation}
on $[a,S]\times E$ wherever both $\psi_B$ and $b_*$
are finite. The same bounds hold for $q$. With the
one-sided derivatives of \eqref{eq:stationary-secant-bound},
we obtain
\[
\begin{aligned}
    |D^\pm N_j|
        &\leq C_{E,a,S}
             +\frac{\psi_B^-}{a}+b_*^-,\\
    e^{D^\pm N_j}
        &\leq
        \exp\left(C_{E,a,S}
                   +\frac{\psi_B^-}{a}\right),
\end{aligned}
\]
and the analogous bounds hold for $D^\pm q$.
Since $\psi_B$ and $b_*$ are plurisubharmonic
on $B'$, \eqref{eq:qpsh-finite-powers} puts the first
majorant in
$L^p(E,\mu)$ for every $1\leq p<\infty$.
Furthermore, $\psi_B$ has vanishing Lelong
numbers, so \eqref{eq:zero-lelong-integrability}
implies that the second majorant also belongs
to every such $L^p(E,\mu)$.
Both majorants are independent of $j$ and
$t\in[a,S]$.

At every point where $q$ and all $N_j$ are
differentiable in time, concavity gives
\[
    \frac{N_j(t+h)-N_j(t)}h
    \leq\partial_t N_j(t)
    \leq\frac{N_j(t)-N_j(t-h)}h.
\]
Letting $j\to\infty$ by
\eqref{eq:local-measure-order} and then
$h\downarrow0$ gives
$\partial_tN_j\to\partial_tq$.
Outside a fixed spatial null set all these concave
functions are finite for every positive time. By Fubini's theorem, for almost every $t>0$ this
convergence holds for $\mu$-almost every $x$.

For each $j$ and each open rectangle $E\Subset B$ with
rational endpoints in real coordinates, we have
\[
 \int_E(\ddbar v_j(t))^n
   =t^n\int_E e^{\partial_tN_j(t)}\,d\mu
 \quad\text{for a.e. }t>0.
\]
Indeed, the integrals over every interval $J\Subset(0,\infty)$
agree by Lemma~\ref{lem:local-dirichlet-reconstruction}
on $J\times E$ and $I'(t)=n\log t$.
Since the family of pairs $(j,E)$ is countable,
there exists a set $\mathcal G\subset(0,\infty)$
of full measure such that, for every $t\in\mathcal G$,
the preceding identity holds for all $j$ and $E$, and
\[
    \partial_tN_j(t,\cdot)\longrightarrow
    \partial_tq(t,\cdot)
    \quad\mu\text{-almost everywhere on }B.
\]
These rectangles, together with $\varnothing$, form a
$\pi$-system generating the Borel $\sigma$-algebra of $B$.
They cover $B$ and both measures are finite on each of
them. Thus \cite[Theorem~10.3, p.~163]{Billingsley1995} gives
\[
    (\ddbar v_j(t))^n=t^ne^{\partial_tN_j(t)}\mu
    \qquad(t\in\mathcal G,\ j\geq1).
\]
For $t\in\mathcal G$, dominated convergence gives
\[
    e^{\partial_tN_j(t)}
    \longrightarrow e^{\partial_tq(t)}
    \quad\text{in }L^p_{\mathrm{loc}}(B,\mu)
\]
for every finite $p$.
Since $v_j(t)\downarrow w(t)$ with common
plurisubharmonic lower bound
$\psi_B+tb_*+I(t)$,
Lemma~\ref{lem:measure-convergence} yields
\begin{equation}\label{eq:measure-good-times}
    \left\langle(\ddbar w(t))^n\right\rangle
    =t^ne^{\partial_tq(t)}\mu,
    \qquad t\in\mathcal G.
\end{equation}

For an arbitrary $t>0$, we choose
$t_k^-,t_k^+\in\mathcal G$ with
$t_k^-\uparrow t$ and $t_k^+\downarrow t$.
By concavity,
$\partial_tq(t_k^\pm,x)\to D^\pm q(t,x)$
for almost every $x$. By
\eqref{v6:eq:measure-dom} and dominated
convergence,
\[
    (t_k^\pm)^ne^{\partial_tq(t_k^\pm)}
    \longrightarrow t^ne^{D^\pm q(t)}
    \quad\text{in }L^p_{\mathrm{loc}}(B,\mu)
\]
for every $1\leq p<\infty$.

We fix $0<a<t<S$ and discard finitely many terms so
$t_k^\pm\in[a,S]$. For $E\Subset B$, \eqref{v6:eq:measure-dom}
bounds the secants of $q$ on $[a,S]$ by
\[
    |q(s,x)-q(t,x)|\leq |s-t|
    \left(C_{E,a,S}+\psi_B^-(x)/a+b_*^-(x)\right).
\]
On $E$ outside $\{\psi_B<-L\}\cup\{b_*<-L\}$
the factor is at most $C_{E,a,S}+L/a+L$.
By \cite[Theorem~6.10]{BedfordTaylor1982Capacity},
\[
    \lim_{L\to\infty}\capBT\bigl(\overline E\cap
    (\{\psi_B<-L\}\cup\{b_*<-L\}),B\bigr)=0.
\]
Taking $L$ large and then $k$ large proves local
convergence in capacity of $q(t_k^\pm)$ to $q(t)$.

Moreover, choosing $C_0\geq0$ such that
$b_*\leq C_0$ on a smaller coordinate ball,
the function
\[
    \ell=\psi_B+S(b_*-C_0)
\]
is a common plurisubharmonic lower bound
for $q(s)$, $0<s\leq S$.
Applying Lemma~\ref{lem:measure-convergence}
to both sequences, using
$\ddbar q(s)=\ddbar w(s)$ and
\eqref{eq:measure-good-times}, gives
\[
    t^ne^{D^-q(t)}\mu
    =\left\langle(\ddbar w(t))^n\right\rangle
    =t^ne^{D^+q(t)}\mu.
\]
Thus $D^-q(t)=D^+q(t)$ almost everywhere for
every $t>0$. Since $\ddbar w=g_T$,
$\partial_tq=F+b$ and $\mu e^b=\nu$,
this proves \eqref{v6:eq:measure}.
A countable coordinate cover gives the assertion on $M$
for each $t$, with a null set that may depend on $t$.

Given any sequence $t_k\to t>0$, remove the countable
union of the spatial exceptional sets at $t$ and all $t_k$.
For $h>0$ small and $|t_k-t|<h$, concavity gives
\[
 \frac{q(t+h,x)-q(t_k,x)}{t+h-t_k}
 \leq \partial_t q(t_k,x)
 \leq \frac{q(t_k,x)-q(t-h,x)}{t_k-t+h}.
\]
Letting $k\to\infty$ and then $h\downarrow0$ gives
$\partial_t q(t_k,x)\to\partial_t q(t,x)$.
By \eqref{v6:eq:measure-dom}, on a compact time interval
inside $(0,\infty)$ containing these times, dominated
convergence gives
\[
    \partial_t q(t_k)\to\partial_t q(t),\qquad
    e^{\partial_t q(t_k)}\to e^{\partial_t q(t)}
    \quad\text{in }L^p_{\rm loc}(B),\qquad 1\leq p<\infty.
\]
For $|h|<t/2$, the quotients $(q(t+h)-q(t))/h$
are dominated by the same type of secant bound on
$[t/2,3t/2]$ and converge almost everywhere to
$\partial_t q(t)$. Thus differentiation holds in local
$L^p$. Since $q=V+a_0+tb$, these statements give the
asserted regularity of $V$ and $e^F$. Integration of
\eqref{v6:eq:measure} against time tests gives the
space-time identity.
\end{proof}

To interpret \eqref{eq:main-flow} for currents, we need
the logarithm of the volume density. If
$\mathcal A_\nu\ne\varnothing$ and $T$ has vanishing
Lelong numbers, Theorem~\ref{v6:thm:measure} gives,
for each $t>0$ and $1\leq p<\infty$,
\[
    \log\frac{\langle g_T(t)^n\rangle}{\nu}
      =n\log t+F(t)\in L^p_{\rm loc}(M),
    \qquad F(t)=\partial_t V(t),
\]
by \eqref{v6:eq:measure}. We define
\[
    \Ric(g_T(t))=-\theta_\nu-\ddbar
       \log\frac{\langle g_T(t)^n\rangle}{\nu}
       =-\theta_\nu-\ddbar F(t).
\]
When $\nu$ is replaced by $e^\gamma\nu$,
\eqref{eq:scalar-gauge-change} replaces $\theta_\nu$ by
$\theta_\nu+\ddbar\gamma$ and $F$ by $F-\gamma$,
leaving this current unchanged. Pairing
$g_T=\alpha+t\theta_\nu+\ddbar V$ with any smooth
compactly supported test form of bidegree $(n-1,n-1)$
and using Theorem~\ref{v6:thm:measure} gives
\begin{equation}\label{eq:weak-current-evolution}
       \partial_t g_T=\theta_\nu+\ddbar F=-\Ric(g_T).
\end{equation}
The weak trace is $T$ by Lemma~\ref{lem:general-envelope}.
In particular, a normalized negative K\"ahler--Einstein metric
$\eta$, complete or not, supplies the weak existence hypotheses
with $\nu=\eta^n$ and $\varphi=0$.

\subsection{Stationary subsolutions and immortal evolution}\label{sec:v14-intrinsic}

Throughout this subsection, $\nu$ is an arbitrary
smooth positive volume form on $M$, and
$\theta=\ddbar\log\nu$. 

\begin{theorem}
\label{thm:v14-stationary}
Let $M$ be a connected complex manifold.
For $(\alpha,\psi)=(0,0)$ the following conditions
are equivalent.
\begin{enumerate}[label=\textup{(\alph*)}]
    \item $\mathcal A_\nu\ne\varnothing$.
    \item $\mathcal S_S\ne\varnothing$ for some finite $S>0$.
    \item $\mathcal S_\infty\ne\varnothing$.
    \item The zero-current envelope $U_0^\infty$ in
    \eqref{eq:parabolic-envelope} is defined on $(0,\infty)$.
\end{enumerate}
In this case $\mathcal A_\nu$ has a pointwise greatest
element $\varphi_*$, and
\begin{equation}\label{eq:canonical-zero-stationary}
    U_0^\infty(t)=I(t)+t\varphi_*.
\end{equation}
For each $S>0$, $U_0^\infty|_{(0,S)\times M}$ is the
envelope for these data on $(0,S)$.
The function $\varphi_*$ and its lower regularization
$(\varphi_*)_*$ satisfy, respectively,
\eqref{eq:stationary-upper-test} and
\eqref{eq:stationary-lower-test} for
\begin{equation}\label{eq:stationary-maximal}
    (\theta+\ddbar\varphi_*)^n=e^{\varphi_*}\nu.
\end{equation}
Moreover,
\[
    \left\langle(\theta+\ddbar\varphi_*)^n\right\rangle
    =e^{\varphi_*}\nu.
\]
If $\mathcal A_\nu$ contains a locally bounded member,
$\varphi_*$ is locally bounded and \eqref{eq:stationary-maximal}
holds in the Bedford--Taylor sense.

Every K\"ahler--Einstein metric
$\widetilde\eta$ on $M$ satisfying
$\Ric(\widetilde\eta)=-\widetilde\eta$ obeys
\[
    \widetilde\eta^n\leq e^{\varphi_*}\nu.
\]
The evolution from zero is smooth
and strictly positive if and only if
$\varphi_*$ is smooth and
$\theta+\ddbar\varphi_*>0$. In this case,
\[
    \eta_*=\theta+\ddbar\varphi_*
\]
is the unique normalized negative K\"ahler--Einstein
metric on $M$ satisfying $\eta_*^n\geq\eta^n$ for
every normalized negative K\"ahler--Einstein metric
$\eta$ on $M$.
\end{theorem}

\begin{proof}
If $\varphi\in\mathcal A_\nu$, then
\eqref{eq:stationary-parabolic-test} with zero data gives
$I(t)+t\varphi\in\mathcal S_\infty$. Thus (a) implies (c).
Condition (d) implies (c) by Lemma~\ref{lem:general-envelope},
and (c) implies (b) by restricting to a finite interval
containing a point where the chosen member is finite.

Under (b), we choose $u\in\mathcal S_S$ finite at
$(t_0,x_0)$. For $\lambda>0$ the function
\[
    u_\lambda(t)=\lambda u(t/\lambda)+nt\log\lambda
\]
belongs to $\mathcal S_{\lambda S}$. Indeed, the change
of tests in the proof of \eqref{eq:canonical-scaling}
uses only \eqref{eq:flat-upper-test} and
\eqref{eq:scalar-test-change}, and preserves the zero
upper trace \eqref{eq:intro-upper-trace}.
For any $t>0$ we take $\lambda=t/t_0$ and
$t<d<\lambda S$. Extending $u_\lambda$ from $(0,d]$
by $-\infty$ as in the restriction argument of
Lemma~\ref{lem:general-envelope} gives a member of
$\mathcal S_\infty$ finite at $(t,x_0)$. This proves (d).

Under (d), the same scaling and its inverse with factor
$1/\lambda$ preserve $\mathcal S_\infty$ and its pointwise
order. Hence its greatest member satisfies
\[
    U_0^\infty(t)=\lambda U_0^\infty(t/\lambda)+nt\log\lambda.
\]
Taking $\lambda=t$ gives \eqref{eq:canonical-zero-stationary}
with $\varphi_*=U_0^\infty(1)-I(1)\in\PSH(M,\theta)$
by Lemma~\ref{lem:general-envelope}.
At a finite upper contact of $\varphi_*$ with $q$,
$I(t)+tq$ touches $U_0^\infty$ from above at every
positive time at that point. By \eqref{eq:flat-upper-test}
and \eqref{eq:scalar-test-change},
\[
    \theta+\ddbar q>0,\qquad
    n\log t+q\leq\log\frac{t^n(\theta+\ddbar q)^n}{\nu}.
\]
Thus $\varphi_*\in\mathcal A_\nu$, proving (a).
For each $\varphi\in\mathcal A_\nu$,
$I(t)+t\varphi\leq U_0^\infty(t)$ by
\eqref{eq:stationary-parabolic-test}. This gives
$\varphi\leq\varphi_*$.

We write $(\varphi_*)_*$ for its lower
semicontinuous regularization. By
\eqref{eq:canonical-zero-stationary},
\[
    (U_0^\infty)_*(t,x)
    =I(t)+t(\varphi_*)_*(x).
\]
If $q$ is a finite lower test for
$(\varphi_*)_*$ at $x_0$ with
$\theta+\ddbar q>0$, then $I(t)+tq(x)$
is a lower test for $(U_0^\infty)_*$
at $(t_0,x_0)$, $t_0>0$. By Lemma~\ref{lem:general-envelope}
and \eqref{eq:flat-lower-test},
\[
    n\log t_0+q(x_0)\geq
       \log\frac{t_0^n(\theta+\ddbar q)^n}{\nu}.
\]
This gives \eqref{eq:stationary-lower-test}, which is
automatic when the test form is not positive definite.

The zero current has vanishing Lelong numbers.
Since $V_0(t)=t\varphi_*$, \eqref{v6:eq:measure} at $t=1$
gives the stated nonpluripolar identity. A locally bounded
member of $\mathcal A_\nu$ bounds $\varphi_*$ below
locally, and $\varphi_*$ is locally bounded above.
For locally bounded potentials the truncations in
\eqref{eq:nonpluripolar-product} stabilize on each compact
set, giving the Bedford--Taylor identity.

The finite-interval assertion is exactly the restriction property
of Lemma~\ref{lem:general-envelope}.

Finally, if $\widetilde\eta$ is a
K\"ahler--Einstein metric satisfying
$\Ric(\widetilde\eta)=-\widetilde\eta$,
then
\[
    \widetilde\varphi
       =\log\frac{\widetilde\eta^n}{\nu}
\]
satisfies $\theta+\ddbar\widetilde\varphi=\widetilde\eta$
by \eqref{eq:ricci-density}. Thus
$\widetilde\varphi\in\mathcal A_\nu$ and
$\widetilde\eta^n=e^{\widetilde\varphi}\nu\leq e^{\varphi_*}\nu$.

By \eqref{eq:canonical-zero-stationary},
\[
    g_0(t)=t(\theta+\ddbar\varphi_*).
\]
If $g_0(t)$ is smooth and strictly positive for some $t>0$,
then $\ddbar\varphi_*=t^{-1}g_0(t)-\theta$ is smooth.
By \eqref{eq:ddbar-regularity}, $\varphi_*$ is smooth.
Conversely, if $\varphi_*$ is smooth and
$\theta+\ddbar\varphi_*>0$, then
\eqref{eq:stationary-maximal} gives
\[
    \Ric(\theta+\ddbar\varphi_*)
    =-\theta-\ddbar\varphi_*.
\]
In this case $\eta_*^n=e^{\varphi_*}\nu$ dominates every
such volume. Equality of volumes forces equality of
metrics by $\eta=\ddbar\log\eta^n$ for
$\Ric(\eta)=-\eta$.
\end{proof}

We next compare arbitrary initial currents with the
evolution from zero.

\begin{theorem}\label{thm:v14-weak-transfer}\label{thm:intro-weak}
On a connected complex manifold $M$ with
$\mathcal A_\nu\ne\varnothing$, for each positive
closed $(1,1)$-current $T=\alpha+\ddbar\psi$, the envelope
$U_T^\infty$ in \eqref{eq:parabolic-envelope} for $S=\infty$
exists and satisfies
\[
    U_T^\infty(t)\longrightarrow\psi
    \quad\text{in }L^p_{\mathrm{loc}}(M)
    \quad(t\downarrow0)
\]
for every $1\leq p<\infty$.

We set
\[
    V_T=U_T^\infty-I,\qquad
    g_T(t)=\alpha+t\theta+\ddbar U_T^\infty(t).
\]
Then $V_T$ is concave in time and satisfies
\[
    V_T(t)\geq V_T(s)+(t-s)\varphi_*,
    \qquad 0<s<t.
\]
In particular,
\[
    V_T(t)\geq\psi+t\varphi_*.
\]

If, in addition, $T$ has vanishing Lelong numbers,
then for every $t>0$ the time derivative
$F_T(t)=\partial_tV_T(t)$ exists almost everywhere
on $M$, with the exceptional set allowed to depend on $t$, and
\begin{equation}\label{eq:v14-weak-volume}
    \left\langle g_T(t)^n\right\rangle
    =t^n e^{F_T(t)}\nu,\qquad
    F_T(t)\geq\varphi_*
    \quad\text{almost everywhere}.
\end{equation}
Moreover, for every $1\leq p<\infty$,
\[
    V_T\in C^1((0,\infty);L^p_{\mathrm{loc}}(M)),
    \qquad
    e^{F_T}\in C((0,\infty);L^p_{\mathrm{loc}}(M)).
\]
For such $T$, on every open subset of $(0,\infty)\times M$
where $g_T$ is smooth and strictly positive,
we have $R_{g_T(t)}\geq-n/t$.

Finally, for every positive closed current $T$,
\[
    t^{-1}g_T(t)\rightharpoonup
    \theta+\ddbar\varphi_*
    \qquad(t\to\infty).
\]
If $T$ has vanishing Lelong numbers, we also have
\begin{equation}\label{eq:v14-weak-limit}
    \frac{\left\langle g_T(t)^n\right\rangle}
         {t^n\nu}
    \longrightarrow e^{\varphi_*}
    \quad\text{in }L^p_{\mathrm{loc}}(M)
    \qquad(t\to\infty)
\end{equation}
for every $1\leq p<\infty$.
\end{theorem}

\begin{proof}
We use the greatest member $\varphi_*$ of $\mathcal A_\nu$
from Theorem~\ref{thm:v14-stationary}. Applying
Lemma~\ref{lem:general-envelope} and
Proposition~\ref{v5:prop:perron-concavity} with $\varphi_*$
gives existence, the trace, concavity and both lower
bounds. For zero Lelong numbers Theorem~\ref{v6:thm:measure}
gives the two continuity assertions and the measure identity
in \eqref{eq:v14-weak-volume}. The slope inequality
\eqref{eq:stationary-secant-bound} applies off the pole
sets of $\psi,\varphi_*$, hence almost everywhere at each
positive time.

On any open subset of $(0,\infty)\times M$
where $g_T$ is smooth and strictly positive,
equation \eqref{eq:weak-current-evolution}
reduces to the classical K\"ahler--Ricci flow
equation \eqref{eq:main-flow}. Moreover, the measure identity
\eqref{eq:v14-weak-volume} identifies $F_T$
there with the smooth representative
\[
    F_T=\log\frac{g_T^n}{t^n\nu}.
\]
Since $V_T$ is concave in time and
$F_T=\partial_tV_T$, we have
$\partial_tF_T\leq0$ in the distributional
sense, and hence pointwise wherever this
representative is smooth. Differentiating
the preceding identity and using the flow
equation \eqref{eq:main-flow} gives
\[
\begin{aligned}
    0\geq\partial_tF_T
    &=\tr_{g_T}(\partial_tg_T)-\frac nt\\
    &=-R_{g_T}-\frac nt.
\end{aligned}
\]
Hence $R_{g_T(t)}\geq-n/t$ on this open set.

\medskip
\noindent
\emph{Convergence of the normalized evolution.}
For $0<\lambda\leq1$, we represent $\lambda T$
by $(\lambda\alpha,\lambda\psi)$.
Lemma~\ref{lem:general-envelope}, applied with $\varphi=\varphi_*$,
gives
\begin{equation}\label{eq:scaled-stationary-lower}
    V_{\lambda T}(t)\geq
    \lambda\psi+t\varphi_*.
\end{equation}
On each coordinate ball $B$, applying
\eqref{eq:general-ball-upper} to the scaled
initial representative gives
\begin{equation}\label{eq:scaled-stationary-upper}
    V_{\lambda T}(t)
    \leq
    \lambda\left(
       \sup_{\overline B}(\psi+a_0)-a_0
    \right)
    +t(b_B-b_\nu).
\end{equation}

We define
\[
    U^*(t,x)=
    \limsup_{\substack{\lambda\downarrow0\\
                      (s,y)\to(t,x)}}
             U_{\lambda T}^\infty(s,y).
\]
The estimate \eqref{eq:scaled-stationary-upper}
shows that $U^*$ is locally bounded above.
Furthermore,
\eqref{eq:scaled-stationary-lower} gives
\[
    U^*(t,x)\geq I(t)+t\varphi_*(x)
\]
wherever $\psi(x)$ is finite. Since both $\psi$ and
$\varphi_*$ are finite almost everywhere, $U^*(t,\cdot)$
is nontrivial for each $t>0$.

By \eqref{eq:scalar-test-change}, the functions
$w_\lambda=U_{\lambda T}^\infty+\lambda a_0+tb_\nu$
satisfy \eqref{eq:flat-upper-test}. Their upper relaxed
limit \eqref{eq:upper-relaxed-limit} is $w^*=U^*+tb_\nu$
since $\lambda a_0\to0$ locally uniformly.
Let $q$ touch $w^*$ from above at $p=(t_0,x_0)$.
By \eqref{eq:upper-test-transfer} there are upper tests
$q_j$ for $w_{\lambda_j}$ at $p_j$, with
$\lambda_j\downarrow0$ and $p_j\to p$. Passing to the limit
in \eqref{eq:flat-upper-test} for $q_j$ gives
\[
 H(q)(p)\geq0,\qquad \det H(q)(p)\geq e^{q_t(p)}>0.
\]
Hence $H(q)(p)>0$, which proves the subsolution inequality
for \eqref{eq:intro-scalar} with $\alpha=0$.

For \eqref{eq:intro-upper-trace} the estimate
\eqref{eq:scaled-stationary-upper}, together
with the local uniform convergence
\[
    \lambda\left(
        \sup_{\overline B}(\psi+a_0)-a_0
    \right)\longrightarrow0,
\]
gives, upon taking the upper relaxed limit,
\[
    U^*(t,x)\leq I(t)+t(b_B(x)-b_\nu(x)),
    \qquad x\in B.
\]
Since $b_B-b_\nu$ is smooth on $B$ and
$I(t)\to0$ as $t\downarrow0$, we obtain
\[
    \limsup_{\substack{t\downarrow0\\y\to x}}
    U^*(t,y)\leq0,
    \qquad x\in B.
\]
As the argument applies on every such
coordinate ball, $U^*$ satisfies the
required upper initial condition on $M$.
Thus $U^*\in\mathcal S_\infty$ for zero data.
By Lemma~\ref{lem:general-envelope} and
\eqref{eq:canonical-zero-stationary},
\[
    U^*(t)\leq U_0^\infty(t)
             =I(t)+t\varphi_*.
\]

Combining this upper bound with
\eqref{eq:scaled-stationary-lower}, we conclude
that
\begin{equation}\label{eq:scaled-pointwise}
    V_{\lambda T}(t,x)\longrightarrow t\varphi_*(x)
    \qquad(\lambda\downarrow0)
\end{equation}
at every point where both $\psi$ and $\varphi_*$ are finite.

For each fixed $t>0$ and $E\Subset M$,
\eqref{eq:scaled-stationary-lower} and
\eqref{eq:scaled-stationary-upper} give
\[
|V_{\lambda T}(t)|
    \leq C_{E,t}+\psi^-+t\varphi_*^-
\]
almost everywhere on $E$, uniformly for
$0<\lambda\leq1$. Dominated convergence yields
\begin{equation}\label{eq:vanishing-current-limit}
    V_{\lambda T}(t)\longrightarrow
    t\varphi_*
    \quad\text{in }L^p_{\mathrm{loc}}(M),
    \qquad 1\leq p<\infty.
\end{equation}

In particular,
\[
\begin{aligned}
    g_{\lambda T}(1)
    &=\lambda\alpha+\theta
       +\ddbar V_{\lambda T}(1)\\
    &\rightharpoonup\theta+\ddbar\varphi_*.
\end{aligned}
\]
Applying $\ddbar$ in \eqref{eq:canonical-scaling} gives
\[
    g_{\lambda T}(1)=\lambda g_T(1/\lambda),
\]
which yields the current limit with $\lambda=1/t$.

Suppose now that $T$ has vanishing Lelong
numbers. Let $(\lambda_j)$ be any sequence
in $(0,1]$ converging to zero.
By the time concavity in
Proposition~\ref{v5:prop:perron-concavity} and the
fixed-time derivative in Theorem~\ref{v6:thm:measure},
for every fixed $0<h<1$,
\[
    \frac{V_{\lambda_jT}(1+h)
                -V_{\lambda_jT}(1)}{h}
    \leq F_{\lambda_jT}(1)
    \leq
    \frac{V_{\lambda_jT}(1)
                -V_{\lambda_jT}(1-h)}{h}
\]
almost everywhere on $M$.

For one fixed $h\in(0,1)$, remove the countable union
of the exceptional sets in these inequalities.
By \eqref{eq:scaled-pointwise} both secants then tend
to $\varphi_*$ wherever $\psi$ and $\varphi_*$ are finite.
Hence
\[
    F_{\lambda_jT}(1)\longrightarrow\varphi_*
    \qquad\text{almost everywhere on }M.
\]
On each relatively compact subset $E\Subset M$,
concavity and \eqref{eq:scaled-stationary-upper}
also give
\[
    F_{\lambda_jT}(1)
    \leq V_{\lambda_jT}(1)-\lambda_j\psi
    \leq C_E+\psi^-.
\]
Since $\psi$ has vanishing Lelong numbers,
\eqref{eq:zero-lelong-integrability} and
dominated convergence imply
\[
    e^{F_{\lambda_jT}(1)}
    \longrightarrow e^{\varphi_*}
    \quad\text{in }L^p_{\mathrm{loc}}(M)
\]
for every $1\leq p<\infty$.

Since the sequence $(\lambda_j)$ was arbitrary,
the same convergence holds as $\lambda\downarrow0$.
Finally, differentiating \eqref{eq:canonical-scaling}
in local $L^p$ gives $F_{T/t}(1)=F_T(t)$.
Thus \eqref{eq:v14-weak-volume} gives
\[
    \frac{\left\langle g_T(t)^n\right\rangle}
         {t^n\nu}
    =
    \frac{\left\langle g_{T/t}(1)^n\right\rangle}
         {\nu}
    =e^{F_{T/t}(1)}.
\]
This proves \eqref{eq:v14-weak-limit}.
\end{proof}

When the Lelong numbers of $T$ vanish,
\eqref{eq:v14-weak-volume} gives
\[
    \log\frac{\langle g_T(t)^n\rangle}{\nu}
    =n\log t+F_T(t)\in L^1_{\rm loc}(M)
    \qquad(t>0).
\]
Thus \eqref{eq:weak-current-evolution} identifies the
time derivative of $g_T$ with the negative of its
Ricci current at every positive time.

\subsection{The stationary volume and holomorphic maps}

Let $\eta_{\B^n}$ and $\eta_{\D^n}$ denote the
complete K\"ahler--Einstein metrics on the unit
ball and the unit polydisc, respectively, normalized
by $\Ric(\eta)=-\eta$. Explicitly,
\[
    \eta_{\B^n}
    =-(n+1)\ddbar\log(1-|z|^2),
\]
and
\[
    \eta_{\D^n}
    =-2\sum_{j=1}^n\ddbar\log(1-|z^j|^2).
\]
We write $\nu_{\B^n}=\eta_{\B^n}^n$ and
$\nu_{\D^n}=\eta_{\D^n}^n$. In particular,
\[
    \nu_{\B^n}(0)=(n+1)^n dV_{\mathrm E}(0),
    \qquad
    \nu_{\D^n}(0)=2^n dV_{\mathrm E}(0).
\]

On an $n$-dimensional complex manifold $M$ we take
infima and suprema of volume elements by comparing their
coefficients relative to any fixed positive element at
the point. The order is independent of this choice.
For the Kobayashi--Eisenman pseudovolume we use the
following ball normalization, in analogy with the
polydisc definition in \cite[\S2.1]{Dedieu2010V14}.
\begin{equation}\label{eq:eisenman-ball}
    \Psi_M(x)
    =\inf_F (dF_0)_*\nu_{\B^n}(0).
\end{equation}
The infimum is taken over all holomorphic
maps $F:\B^n\to M$ satisfying $F(0)=x$ and
$\det dF_0\ne0$. Here
$(dF_0)_*\nu_{\B^n}(0)$ denotes the pushforward
of the volume element by the complex linear
isomorphism $dF_0$.

Replacing $\B^n$ and $\nu_{\B^n}$ by $\D^n$
and $\nu_{\D^n}$ in \eqref{eq:eisenman-ball}
defines the polydisc version
$\Psi_M^{\D^n}$. We also define the
Carath\'eodory pseudovolume, with the
polydisc normalization, by
\begin{equation}\label{eq:caratheodory-volume}
    \mathcal C_M(x)
    =\sup_{f\in\mathcal O(M,\D^n)}
       (f^*\nu_{\D^n})(x).
\end{equation}
These definitions use the normalized Einstein volumes
above. In particular $\nu_{\D^n}=4^n n!\,\kappa_n$ for
the Poincar\'e volume $\kappa_n$ of the cited reference.

\begin{proposition}\label{prop:v14-eisenman}
Let $M$ be a connected complex manifold of
dimension $n$ and let $\nu$ be a smooth
positive volume form on $M$.
Every $\varphi\in\mathcal A_\nu$ satisfies
\[
    e^\varphi\nu\leq\Psi_M,
    \qquad
    e^\varphi\nu\leq\Psi_M^{\D^n}.
\]
If $\mathcal A_\nu\ne\varnothing$, its pointwise greatest
member $\varphi_*$ therefore satisfies
\[
    \nu_{*,M}:=e^{\varphi_*}\nu
    \leq\min\{\Psi_M,\Psi_M^{\D^n}\}.
\]
The density $\nu_{*,M}$ is independent of
the choice of the reference volume form $\nu$. 

Moreover, if $F:N\to M$ is a holomorphic map
between connected complex manifolds of the
same dimension and $dF$ is invertible at some point,
then it is invertible on a dense open set. We call this
generically maximal rank. In this case, if
$\mathcal A_\nu\ne\varnothing$ on $M$, then $N$ also
admits a stationary subsolution of \eqref{eq:stationary}, and
\begin{equation}\label{eq:stationary-pullback}
    F^*\nu_{*,M}\leq\nu_{*,N}.
\end{equation}
\end{proposition}

\begin{proof}
If $\widehat\nu=e^\gamma\nu$, then
\eqref{eq:scalar-gauge-change} gives an order-preserving
bijection $\mathcal A_\nu\to\mathcal A_{\widehat\nu}$,
$\varphi\mapsto\varphi-\gamma$. It takes $\varphi_*$
to $\widehat\varphi_*=\varphi_*-\gamma$, so
$e^{\widehat\varphi_*}\widehat\nu=e^{\varphi_*}\nu$.

For $F$ of generically maximal rank and
$\varphi\in\mathcal A_\nu$, we write $e^\varphi\nu=e^b dV_{\rm E}$
in target coordinates. The local weights of its pullback are
\[
    \widetilde b=b\circ F+\log|\det F'|^2 .
\]
They are psh and not identically $-\infty$ on any open
set, since every such set contains an open set mapped
biholomorphically onto an open subset of the target.
On overlaps their exponentials times the coordinate
volume agree by the Jacobian rule. Thus subtracting
the log density of a smooth positive volume on $N$
gives a global potential as in Section~\ref{sec:scalar-equations}.

At regular points we use coordinates transported by $F$
to obtain \eqref{eq:stationary-upper-test}. At critical
points $\widetilde b=-\infty$, so there is no finite upper
contact. This proves existence on $N$. Taking
$\varphi=\varphi_{*,M}$ and using the pointwise order
in Theorem~\ref{thm:v14-stationary} gives
\eqref{eq:stationary-pullback}.

Next, let $D$ denote either $\B^n$ or $\D^n$.
We claim that
\begin{equation}\label{eq:model-stationary-volume}
    \nu_{*,D}=\nu_D.
\end{equation}
Indeed, putting
\[
    b_D=\log\frac{\nu_D}{dV_{\mathrm E}},
\]
the Einstein equation gives
$\ddbar b_D=\eta_D$, so $b_D$ solves
\eqref{eq:stationary} relative to $dV_{\rm E}$.
If $b\in\mathcal A_{dV_{\rm E}}$, then $I(t)+tb$
is admissible for \eqref{eq:intro-scalar} with zero
initial data and $\nu=dV_{\rm E}$ by
\eqref{eq:stationary-parabolic-test}.
On the other hand, $I(t)+tb_D$ is a
solution of the same equation whose associated metric
$t\eta_D$ is complete for every $t>0$.
Lemma~\ref{v5:lem:local-compare} gives
\[
    I(t)+tb\leq I(t)+tb_D.
\]
Thus $b\leq b_D$, proving
\eqref{eq:model-stationary-volume}.

Now let $F:D\to M$ be holomorphic with
$F(0)=x$ and $\det dF_0\ne0$.
By the pullback property established above
and \eqref{eq:model-stationary-volume},
\[
    F^*(e^\varphi\nu)\leq\nu_D.
\]
Evaluating at the origin and using the
invertibility of $dF_0$, we obtain
\[
    (e^\varphi\nu)(x)
    \leq(dF_0)_*\nu_D(0).
\]
Taking the infimum over all such maps
gives \eqref{eq:eisenman-ball} as an upper bound for
$D=\B^n$ and its polydisc analogue for $D=\D^n$.
\end{proof}

The ball and polydisc pseudovolumes satisfy
\[
    \left(\frac{n+1}{2n}\right)^n
        \Psi_M^{\D^n}
    \leq\Psi_M
    \leq
    \left(\frac{n+1}{2}\right)^n
        \Psi_M^{\D^n}.
\]
Indeed, restricting a holomorphic map
$F:\D^n\to M$ to $\B^n$ gives the upper
inequality. Conversely, composing a
holomorphic map $F:\B^n\to M$ with
\[
    \D^n\longrightarrow\B^n,\qquad
    z\longmapsto\frac{z}{\sqrt n},
\]
gives the lower inequality.
The constants follow from the values of
$\nu_{\B^n}$ and $\nu_{\D^n}$ at the origin
and the Jacobian of the dilation.
In particular, $\Psi_M$ and $\Psi_M^{\D^n}$
have the same zero set.

A holomorphic map from $M$ to the polydisc gives a
lower bound for the stationary volume by pullback.
Maps into $M$ from the ball or polydisc give upper
bounds by the same argument. Taking the corresponding
extrema yields the following comparison.

\begin{proposition}\label{prop:v17-volumes}
Let $M$ be a connected complex manifold of dimension $n$.
If $\mathcal A_\nu\ne\varnothing$ for some smooth positive
volume form $\nu$, then
\[
    \mathcal C_M\leq\nu_{*,M}
    \leq\min\{\Psi_M,\Psi_M^{\D^n}\}.
\]
On any connected complex manifold $M$, positivity of $\mathcal C_M$
everywhere implies the existence of a smooth positive
volume form satisfying \eqref{eq:intro-density-condition},
independently of the first hypothesis.
\end{proposition}

\begin{proof}
For every holomorphic map $f:M\to\D^n$ of
generically maximal rank, Proposition~\ref{prop:v14-eisenman}
and \eqref{eq:model-stationary-volume} give
\[
    f^*\nu_{\D^n}\leq\nu_{*,M}.
\]
If $f$ has nowhere maximal rank, its pulled-back
volume form vanishes identically, so the same
inequality holds. Taking the supremum over
all such maps gives $\mathcal C_M\leq\nu_{*,M}$.
The upper inequalities follow from
Proposition~\ref{prop:v14-eisenman}.

Suppose now that $\mathcal C_M$ is everywhere
positive. Then every point of $M$ has a
neighborhood on which some holomorphic map
from $M$ to $\D^n$ has maximal rank.
By second countability, we may choose a
sequence of holomorphic maps
$f_j:M\to\D^n$, each having maximal rank
at some point, such that their regular
loci cover $M$. In particular, since $M$
is connected, the regular locus of each
$f_j$ is open and dense.

We set
\[
    \nu_j=f_j^*\nu_{\D^n}.
\]
We choose a compact exhaustion $(K_j)$ of $M$
with $K_j\subset\operatorname{int}K_{j+1}$,
and define the $C^j(K_j)$ norms using a
fixed auxiliary Hermitian metric. We set
\[
    \lambda_j=
    \frac{2^{-j}}{1+\|\nu_j\|_{C^j(K_j)}}.
\]
Then $\sum_{j=1}^\infty\lambda_j\leq1$.
Furthermore, for any fixed $k$ and
nonnegative integer $\ell$, we have
\[
    \|\lambda_j\nu_j\|_{C^\ell(K_k)}
    \leq\lambda_j\|\nu_j\|_{C^j(K_j)}
    \leq 2^{-j},
    \qquad j\geq\max\{k,\ell\}.
\]
Consequently, the series
\[
    \nu=\sum_{j=1}^\infty\lambda_j\nu_j
\]
converges in $C^\infty_{\mathrm{loc}}(M)$.
Each $\nu_j$ is nonnegative everywhere and
strictly positive on the regular locus of
$f_j$. Since these regular loci cover $M$
and every $\lambda_j$ is positive, the
resulting smooth volume form $\nu$ is
strictly positive everywhere.

To prove \eqref{eq:intro-density-condition} we first
consider $\nu^{(m)}=\sum_{j=1}^m\lambda_j\nu_j$
on the common regular locus of $f_1,\ldots,f_m$.
There we write $b_j=\log(\nu_j/dV_{\rm E})$ and
$b^{(m)}=\log(\nu^{(m)}/dV_{\rm E})$. Since
$\log|\det f_j'|^2$ is pluriharmonic there,
\[
    \ddbar b_j=f_j^*\eta_{\D^n}>0,\qquad
    (\ddbar b_j)^n=\nu_j=e^{b_j}dV_{\rm E}
\]
by \eqref{eq:model-stationary-volume} and
$\Ric(\eta_{\D^n})=-\eta_{\D^n}$.

We set
\[
    w_j=\frac{\lambda_j e^{b_j}}
                   {\sum_{k=1}^m\lambda_k e^{b_k}},
    \qquad 1\leq j\leq m.
\]
Then $\sum_{j=1}^m w_j=1$. Differentiating
$b^{(m)}=\log\bigl(\sum_{j=1}^m\lambda_j e^{b_j}\bigr)$,
we obtain
\[
\begin{aligned}
    \ddbar b^{(m)}
    ={}&\sum_{j=1}^m w_j\ddbar b_j\\
    &+\ii\sum_{j=1}^m w_j
        \partial(b_j-b^{(m)})
        \wedge\bar\partial(b_j-b^{(m)}).
\end{aligned}
\]
In particular,
\[
    \ddbar b^{(m)}
    \geq\sum_{j=1}^m w_j\ddbar b_j.
\]
By \eqref{eq:det-root}, the determinant root is increasing
and concave on semipositive forms, being the infimum of
positive linear functionals. Thus
\[
\begin{aligned}
    \det((b^{(m)})_{i\bar k})^{1/n}
    &\geq\sum_{j=1}^m
           w_j\det((b_j)_{i\bar k})^{1/n}\\
    &=\frac{\sum_{j=1}^m
               \lambda_j e^{(1+1/n)b_j}}
            {\sum_{j=1}^m\lambda_j e^{b_j}}.
\end{aligned}
\]
Since $\sum_{j=1}^m\lambda_j\leq1$,
Jensen's inequality for the convex function
$s\mapsto s^{1+1/n}$ on $[0,\infty)$ gives
\[
    \sum_{j=1}^m\lambda_j e^{(1+1/n)b_j}
    \geq
    \left(\sum_{j=1}^m\lambda_j e^{b_j}\right)^{1+1/n},
\]
where the remaining weight is assigned to zero.
Consequently,
\[
    \det((b^{(m)})_{i\bar k})^{1/n}
    \geq e^{b^{(m)}/n}.
\]
Writing $\theta^{(m)}=\ddbar\log\nu^{(m)}$,
we have proved
\[
    \theta^{(m)}>0,\qquad
    (\theta^{(m)})^n\geq\nu^{(m)}
\]
away from the critical loci of the maps.

The common regular locus is dense. Wherever $\nu^{(m)}>0$,
continuity gives $\theta^{(m)}\geq0$ and
$(\theta^{(m)})^n\geq\nu^{(m)}>0$, hence $\theta^{(m)}>0$.

On every compact subset of $M$, the
covering property of the regular loci
ensures that $\nu^{(m)}>0$ for all
sufficiently large $m$. Since
$\nu^{(m)}\to\nu$ in $C^\infty_{\mathrm{loc}}(M)$,
passing to the limit gives
\[
    \theta_\nu\geq0,\qquad
    \theta_\nu^n\geq\nu>0.
\]
Thus $\theta_\nu>0$, and
\eqref{eq:intro-density-condition} holds.
\end{proof}

The existence of a smooth positive volume form satisfying
\eqref{eq:intro-density-condition} is equivalent to the
existence of a smooth member of $\mathcal A_\nu$ for any
chosen smooth positive volume form $\nu$.
Indeed, for such a member $\varphi$,
the volume form $\widetilde\nu=e^\varphi\nu$
satisfies
\[
    \theta_{\widetilde\nu}
    =\theta_\nu+\ddbar\varphi>0,
    \qquad
    \theta_{\widetilde\nu}^n\geq\widetilde\nu.
\]
Conversely, if $\widetilde\nu$ satisfies
\eqref{eq:intro-density-condition}, then
$\log(\widetilde\nu/\nu)\in\mathcal A_\nu$ by
\eqref{eq:scalar-gauge-change}.

More generally, if a smooth positive volume
form $\nu$ satisfies
\[
    \theta_\nu>0,\qquad
    \theta_\nu^n\geq c\nu
\]
for some constant $c>0$, then $c\nu$ satisfies
\eqref{eq:intro-density-condition}. For a smooth positive volume
form $\nu$, the conditions
$\theta_\nu\geq0$ and $\theta_\nu^n\geq\nu$
already imply $\theta_\nu>0$.

The quantity $\inf_M(\theta_\nu^n/\nu)$
depends on the choice of the smooth positive
volume form $\nu$. Moreover, positivity of
$\theta_\nu$ alone does not imply that this
quantity is strictly positive.
For example, on $\B^n$
we consider
\[
    \nu=e^{s-s^2/4}dV_{\mathrm E},
    \qquad s=|z|^2.
\]
For $P(s)=s-s^2/4$, the matrix is
$P'(s)I_n+P''(s)(\bar z^i z^j)_{ij}$.
Its tangential and radial eigenvalues are $P'(s)=1-s/2$
and $P'(s)+sP''(s)=1-s$. Thus
$\theta_\nu>0$ on $\B^n$, but
\[
    \inf_{\B^n}\frac{\theta_\nu^n}{\nu}=0.
\]
Nevertheless, $\B^n$ admits a volume form
satisfying \eqref{eq:intro-density-condition},
namely $\nu_{\B^n}$.

Even existence of a volume form with $\theta_\nu>0$
need not imply $\mathcal A_\nu\ne\varnothing$.
On $\C^n$, $\nu=e^{|z|^2}dV_{\rm E}$ has
$\theta_\nu=g_{\mathrm{Euc}}$. Yet for each $x\in\C^n$
the maps
\[
    F_R:\B^n\to\C^n,\qquad
    F_R(z)=x+Rz,\qquad R>0,
\]
give
\[
    \Psi_{\C^n}(x)
    \leq R^{-2n}(n+1)^n dV_{\mathrm E}(x).
\]
Letting $R\to\infty$, we obtain
$\Psi_{\C^n}\equiv0$.
Proposition~\ref{prop:v14-eisenman} therefore precludes
any member of $\mathcal A_\nu$, since its density would
be positive almost everywhere.

\subsection{A singular stationary solution}

We now show that the existence of a locally
bounded stationary subsolution does not imply
the existence of a smooth stationary subsolution,
nor does it guarantee instantaneous
regularization of the evolution
from the zero current.

\begin{theorem}\label{thm:v14-crepant}
For every $n\geq2$, there exists a connected
complex manifold $X$ of dimension $n$ and a smooth
positive volume form $\nu_0$ with the following properties.
\begin{enumerate}[label=\textup{(\alph*)}]
\item The pointwise greatest member $\varphi_*$ of
$\mathcal A_{\nu_0}$ is continuous. The Bedford--Taylor
measure $(\theta_{\nu_0}+\ddbar\varphi_*)^n$ equals
$e^{\varphi_*}\nu_0$, with strictly positive continuous
density. The current $g_0(t)$ is nonsmooth for every $t>0$.

\item Both Kobayashi--Eisenman pseudovolumes
$\Psi_X$ and $\Psi_X^{\D^n}$ are bounded
below by a strictly positive continuous
volume density.

\item The canonical bundle $K_X$ is
holomorphically trivial, but $X$ admits
neither a smooth subsolution of \eqref{eq:stationary}
nor a K\"ahler--Einstein metric of negative
Einstein constant.
\end{enumerate}
\end{theorem}

\begin{proof}
Let $L=\OO_{\mathbb P^{n-1}}(-1)$ be the
tautological line bundle, equipped with
the Hermitian metric induced by the
Euclidean metric on $\C^n$. Let $X$ be
the unit disc bundle of
\[
    L^{\otimes n}
    =\OO_{\mathbb P^{n-1}}(-n),
\]
with the induced Hermitian metric,
and let $E$ denote its zero section.

The map
\[
    P:\B^n\setminus\{0\}\longrightarrow X\setminus E,
    \qquad
    P(z)=([z],z^{\otimes n}),
\]
is an unramified $n$-sheeted holomorphic
covering. Its deck transformations are
the maps $z\mapsto\zeta z$, where $\zeta^n=1$.

Over the affine chart of $\mathbb P^{n-1}$
where the first homogeneous coordinate
does not vanish, we write
\[
    \xi_j=\frac{z_{j+1}}{z_1},
    \quad 1\leq j\leq n-1,
    \qquad s=z_1^n.
\]
Here $(s,\xi)$ are the corresponding
holomorphic coordinates on $X$. On the
preimage of this affine chart, we have
\[
    ds=nz_1^{n-1}dz^1,\qquad
    d\xi_j=\frac{dz^{j+1}-\xi_jdz^1}{z_1},
    \quad 1\leq j\leq n-1.
\]
Taking the exterior product, we obtain
\[
    P^*(ds\wedge d\xi_1\wedge\cdots
                  \wedge d\xi_{n-1})
    =n\,dz^1\wedge\cdots\wedge dz^n.
\]
The holomorphic $n$-form
$dz^1\wedge\cdots\wedge dz^n$ is invariant
under $z\mapsto\zeta z$ for each $n$th root of unity
$\zeta$, since the Jacobian determinant is $\zeta^n=1$.
It therefore descends to a holomorphic
$n$-form on $X\setminus E$. In the
coordinates $(s,\xi)$, the descended form is
\[
    \frac1n\,ds\wedge d\xi_1\wedge\cdots
                           \wedge d\xi_{n-1}.
\]
In particular, it extends holomorphically
and without zeros across $E$. The same
calculation in the remaining affine charts
gives a nowhere vanishing holomorphic
$n$-form on $X$. Thus $K_X$ is
holomorphically trivial.

Let $\nu_0$ be the smooth positive volume
form determined by this holomorphic
$n$-form, normalized by
\[
    P^*\nu_0=dV_{\mathrm E}.
\]
More explicitly, in the coordinates
$(s,\xi)$ we have
\[
    \nu_0=\frac1{n^2}dV_{\mathrm E}^{(s,\xi)},
\]
where $dV_{\mathrm E}^{(s,\xi)}$ denotes the
coordinate Euclidean volume form with the
convention \eqref{eq:euclidean-volume-convention}.
In particular,
$\theta_{\nu_0}=\ddbar\log\nu_0=0$.

For a fiber vector $v\in L^{\otimes n}$ we set
$\rho(v)=\|v\|^{2/n}$. In the holomorphic frame
$(1,\xi)^{\otimes n}$, the vector with coefficient $s$
has squared norm $|s|^2(1+|\xi|^2)^n$. Thus
\[
    \rho(s,\xi)=|s|^{2/n}(1+|\xi|^2),
    \qquad \rho\circ P=|z|^2.
\]
Since $X$ is the unit disc bundle,
we have $0\leq\rho<1$. We define
\begin{equation}\label{eq:crepant-stationary-potential}
    p_*=n\log(n+1)-(n+1)\log(1-\rho).
\end{equation}
By \eqref{eq:crepant-stationary-potential},
\[
    p_*\circ P
    =n\log(n+1)-(n+1)\log(1-|z|^2)
    =\log\frac{\eta_{\B^n}^n}{dV_{\mathrm E}}.
\]
Since $\Ric(\eta_{\B^n})=-\eta_{\B^n}$,
we obtain
\[
    P^*(\ddbar p_*)=\eta_{\B^n},
    \qquad
    (\ddbar p_*)^n=e^{p_*}\nu_0
\]
on $X\setminus E$, with the pullback
identity understood on $\B^n\setminus\{0\}$.

The function $p_*$ is continuous on $X$
and plurisubharmonic on $X\setminus E$.
Since $E$ is an analytic hypersurface and
hence locally pluripolar, 
\cite[Chapter~I, Theorem~5.24]{DemaillyCADG}
implies that $p_*\in\PSH(X)$.

As $p_*$ is locally bounded, its
Bedford--Taylor Monge--Amp\`ere measure
is well defined on all of $X$. On any
relatively compact coordinate ball $B$,
the set $E\cap B$ has zero outer
Bedford--Taylor capacity by
\cite[Theorem~6.9]{BedfordTaylor1982Capacity}.
After adding a constant and multiplying
by a positive constant, the restriction
of $p_*$ to $B$ is an admissible
plurisubharmonic test function in the
definition of this capacity
\cite[Definition~3.1]{BedfordTaylor1982Capacity}.
Consequently,
\[
    (\ddbar p_*)^n(E\cap B)=0.
\]
Since this holds locally, $(\ddbar p_*)^n$
does not charge $E$. Neither does the
measure $e^{p_*}\nu_0$, since it has a
continuous density with respect to
the smooth volume form $\nu_0$.

The two measures agree on $X\setminus E$
and both vanish on $E$. Therefore,
\begin{equation}\label{eq:crepant-stationary-measure}
    (\ddbar p_*)^n=e^{p_*}\nu_0
\end{equation}
on all of $X$ in the Bedford--Taylor sense.

We check \eqref{eq:stationary-upper-test} relative to
$\nu_0$ directly. Off $E$ it follows from the smooth
equation and positivity. At a point
$(0,\xi_0)\in E$, we have
\[
\begin{aligned}
    p_*(s,\xi_0)-p_*(0,\xi_0)
    ={}&(n+1)(1+|\xi_0|^2)|s|^{2/n}\\
       &+O(|s|^{4/n}).
\end{aligned}
\]
If a $C^2$ function $q$ touched $p_*$
from above at $(0,\xi_0)$, then, for
sufficiently small $s$,
\[
\begin{aligned}
    q(s,\xi_0)+q(-s,\xi_0)-2q(0,\xi_0)
    &\geq p_*(s,\xi_0)+p_*(-s,\xi_0)
               -2p_*(0,\xi_0)\\
    &\geq c|s|^{2/n}
\end{aligned}
\]
for some $c>0$. The left-hand side is
$O(|s|^2)$, which is impossible since
$n\geq2$.

Thus no $C^2$ upper test exists on $E$, and
$p_*\in\mathcal A_{\nu_0}$. To prove pointwise domination,
let $p\in\mathcal A_{\nu_0}$. Since $\theta_{\nu_0}=0$,
$p$ is psh.

For each $0<r<1$, the image of
$B_r(0)\setminus\{0\}$ under $P$ lies
in the compact closed disc subbundle
$\{\rho\leq r^2\}$. Hence $p\circ P$
is locally bounded above near the origin.

For $\varepsilon>0$, we set
\[
    b_\varepsilon
    =p\circ P+\varepsilon\log|z|^2
\]
on $\B^n\setminus\{0\}$. By holomorphic
pullback and the identity
$P^*\nu_0=dV_{\mathrm E}$, the function
$p\circ P$ satisfies the stationary
subsolution inequality relative to
$dV_{\mathrm E}$.

Suppose that $q$ is a finite upper test
for $b_\varepsilon$ at a point
$z\in\B^n\setminus\{0\}$. Then
\[
    \widetilde q
    =q-\varepsilon\log|z|^2
\]
is an upper test for $p\circ P$ there.
Since $\log|z|^2$ is smooth and
plurisubharmonic away from the origin,
we have, at the contact point,
\[
    \ddbar q
    =\ddbar\widetilde q
       +\varepsilon\ddbar\log|z|^2
    \geq\ddbar\widetilde q>0.
\]
By the stationary subsolution inequality
and the fact that $\log|z|^2\leq0$ on
$\B^n\setminus\{0\}$, we obtain
\[
\begin{aligned}
    \det(q_{i\bar j})
    &\geq\det(\widetilde q_{i\bar j})\\
    &\geq e^{p\circ P}\\
    &\geq e^{b_\varepsilon}.
\end{aligned}
\]
Thus $b_\varepsilon$ is a stationary
subsolution on the punctured ball.

Moreover, the local upper bound for
$p\circ P$ near the origin implies that
$b_\varepsilon(z)\to-\infty$ as $z\to0$.
By the removable singularity theorem
\cite[Chapter~I, Theorem~5.24]{DemaillyCADG},
its extension by $-\infty$ at the origin
is plurisubharmonic on $\B^n$.
Condition \eqref{eq:stationary-upper-test}
continues to hold there, since no finite
upper test exists at the origin.

By \eqref{eq:model-stationary-volume},
\[
    b_\varepsilon
   \leq\log\frac{\eta_{\B^n}^n}{dV_{\mathrm E}}
   =p_*\circ P\qquad\text{on }\B^n\setminus\{0\}.
\]
Letting $\varepsilon\downarrow0$ on
$\B^n\setminus\{0\}$ and using the
surjectivity of $P$, we obtain
$p\leq p_*$ on $X\setminus E$.

Since $E$ has Lebesgue measure zero, the
inequality holds almost everywhere on $X$.
The submean inequality for $p$ on
coordinate balls, together with continuity
of $p_*$, then gives $p\leq p_*$ everywhere
on $X$.

Thus $\varphi_*=p_*$ relative to $\nu_0$.
By Theorem~\ref{thm:v14-stationary},
the maximal potential and the associated current
for the zero initial current are
\[
    U_0^\infty(t)=I(t)+tp_*,
    \qquad
    g_0(t)=t\ddbar p_*.
\]
By \eqref{eq:crepant-stationary-measure},
\[
    \left\langle g_0(t)^n\right\rangle
    =t^n e^{p_*}\nu_0.
\]

We now verify explicitly that the current
$\ddbar p_*$ is not smooth along $E$.
We fix $(0,\xi_0)\in E$ and put
$A=1+|\xi_0|^2$. For $s\ne0$, differentiating
\eqref{eq:crepant-stationary-potential}
in the fiber direction gives
\[
    \frac{\partial^2p_*}
         {\partial s\,\partial\bar s}(s,\xi_0)
    =
    \frac{(n+1)A}{n^2}
    \frac{|s|^{2/n-2}}
         {(1-A|s|^{2/n})^2}.
\]
Since $n\geq2$, the right-hand side tends
to $+\infty$ as $s\to0$. Hence the
fiber component of $\ddbar p_*$ is
unbounded near every point of $E$,
although $(\ddbar p_*)^n$ has the strictly
positive continuous density given by
\eqref{eq:crepant-stationary-measure}.
Consequently, $g_0(t)=t\ddbar p_*$ is
singular along $E$ for every $t>0$.

Finally, Proposition~\ref{prop:v14-eisenman}
gives
\[
    e^{p_*}\nu_0
    \leq\min\{\Psi_X,\Psi_X^{\D^n}\}.
\]
This proves \textup{(a)} and \textup{(b)}.

Suppose that $X$ admits a smooth positive
volume form $\nu$ with $\theta_\nu>0$.
Since $\theta_{\nu_0}=0$, writing
$\nu=e^f\nu_0$ with $f\in C^\infty(X,\R)$
gives
\[
    \theta_\nu=\ddbar f.
\]
As $n\geq2$, the zero section
$E\cong\mathbb P^{n-1}$ contains a
projective line $C$. By Stokes' theorem,
\[
    \int_C\theta_\nu
    =\int_C\ddbar f=0,
\]
contrary to $\theta_\nu>0$.

A smooth subsolution of \eqref{eq:stationary} would
produce such a volume form by the argument following
Proposition~\ref{prop:v17-volumes}. A negative Einstein
metric would do so as well, since its volume has curvature
equal to a positive multiple of the metric.
\end{proof}

The Carath\'eodory pseudovolume \eqref{eq:caratheodory-volume}
vanishes along $E$.
Indeed, every holomorphic map
$f:X\to\D^n$ is constant on the compact
connected complex submanifold $E$.
Hence $df$ has rank at most one at each
point of $E$, and therefore
$\mathcal C_X|_E=0$.

\subsection{Coverings and nonmaximal weak solutions}
\label{sec:covering-envelopes}

Pullback under a covering preserves the local
subsolution inequalities. To compare the envelopes,
we must also control subsolutions on the covering
space that do not descend. We take the supremum over
each fiber, using a local upper bound independent of
the inverse branch.

\begin{corollary}\label{cor:v14-cover}
Let $\pi:\widetilde M\to M$ be a connected unramified
holomorphic covering. We fix a smooth positive volume
form $\nu$ on $M$ and use $\pi^*\nu$ on $\widetilde M$.
We consider the following classes, using pullbacks of
all forms and functions on the covering space.
\begin{itemize}
\item $\mathcal A_\nu$ for \eqref{eq:stationary},
\item $\mathcal S_S$ for \eqref{eq:intro-scalar} with
data $(\alpha,\psi)$ and $0<S\leq\infty$,
\item $\mathcal I$ for \eqref{eq:implicit-scalar-general}
with data $(\chi,a,\delta)$.
\end{itemize}
Each class is nonempty on $M$ if and only if its
counterpart is nonempty on $\widetilde M$.
For the parabolic class, the condition that at every
time some member be finite at some point is likewise
equivalent on the two manifolds. Whenever defined,
the stationary envelope $\varphi_*$, the parabolic
envelope $U_S$ and the implicit envelope $p_*$ in
\eqref{eq:implicit-envelope} pull back to the
corresponding envelopes on $\widetilde M$.

In particular, if $\widetilde M$
satisfies the hypotheses of
Theorem~\ref{thm:v13-general} or
Theorem~\ref{thm:v17-car-stein}, then
for every positive closed $(1,1)$-current
$T$ on $M$ with vanishing Lelong numbers,
the evolution $g_T(t)$ is a smooth K\"ahler--Ricci flow
for all positive times.

A smooth metric $g_T(t)$ on $M$
is complete if and only if its
pullback to $\widetilde M$ is complete.
\end{corollary}

\begin{proof}
Pullback preserves \eqref{eq:stationary-upper-test},
\eqref{eq:flat-upper-test} and \eqref{eq:implicit-upper-test}
in transported coordinates, as well as
\eqref{eq:intro-upper-trace}. On an evenly covered
coordinate neighborhood $W$, we write
\[
    \pi^{-1}(W)=\bigsqcup_{\lambda\in\Lambda}W_\lambda,
    \qquad \sigma_\lambda=(\pi|_{W_\lambda})^{-1}:W\to W_\lambda.
\]
For a member $\widetilde u$ of any of the three classes,
we write $u_\lambda=\widetilde u\circ\sigma_\lambda$,
leaving time unchanged. We take a ball $B\Subset W$,
$\nu=e^{b_\nu}dV_{\rm E}$, and $\eta_B,b_B$ as in
\eqref{eq:affine-ball-metric}.

For the stationary class, \eqref{eq:model-stationary-volume}
on the ball gives $u_\lambda\leq b_B-b_\nu$.
For the parabolic class, choosing $\ddbar a_0=\alpha$
near $\overline B$, \eqref{eq:general-ball-upper} bounds
$u_\lambda+a_0+tb_\nu$ by
$I(t)+tb_B+\sup_{\overline B}(\psi+a_0)$, also for
identically $-\infty$ restrictions. Both estimates are
locally uniform in $\lambda$.

For \eqref{eq:implicit-scalar-general}, we choose a smooth
potential $c$ of $\chi$ near $\overline B$.
Let $C_B$ be a constant satisfying
\[
    C_B\geq
    \sup_{\overline B}(a+c-\delta b_\nu)
       +n\delta\log\delta.
\]
We define
\[
    \overline p_B=\delta b_B-c+C_B.
\]
Then
\[
    \chi+\ddbar\overline p_B
    =\delta\eta_B
\]
and
\[
\begin{aligned}
    (\chi+\ddbar\overline p_B)^n
    &=\delta^n e^{b_B-b_\nu}\nu\\
    &\leq e^{(\overline p_B-a)/\delta}\nu.
\end{aligned}
\]
Moreover, $\lim_{x\to\partial B}\overline p_B(x)=+\infty$.

For each $\lambda$, $u_\lambda$ is bounded above
on $\overline B$ by upper semicontinuity. If
$u_\lambda-\overline p_B$ were positive somewhere,
it would attain a positive maximum $m$ inside $B$.
Then $\overline p_B+m$ is an upper test. At $a=-\infty$
this is impossible by \eqref{eq:implicit-upper-test}.
Otherwise that inequality gives
\[
\begin{aligned}
    (\chi+\ddbar\overline p_B)^n
    &\geq e^{(\overline p_B+m-a)/\delta}\nu\\
    &>e^{(\overline p_B-a)/\delta}\nu\\
    &\geq(\chi+\ddbar\overline p_B)^n,
\end{aligned}
\]
a contradiction. Thus $u_\lambda\leq\overline p_B$
for every $\lambda$, independently of $\widetilde u$.
The same argument on $M$ gives the local upper bounds
in the definition of both implicit envelopes.

For any of the three classes we now set
\[
    u=\left(x\longmapsto\sup_{\pi(y)=x}\widetilde u(y)\right)^*,
\]
including the common time variable and regularizing in
both variables for the parabolic class. On $B$ this is
$(\sup_\lambda u_\lambda)^*$ by \eqref{eq:sc-envelopes}.
In the stationary and implicit cases we add a local potential
of $\theta_\nu$ and $\chi$, respectively. The upper
regularization of the resulting locally upper bounded
family of psh functions is psh by
\cite[Chapter~I, Theorem~5.7]{DemaillyCADG}.

At a strict finite upper contact with $q$, the maximizing
argument of Lemma~\ref{lem:general-envelope} gives contacts
of $q+m_j$ with $u_{\lambda_j}$ at points tending to the
contact, with $m_j\to0$. Thus \eqref{eq:stationary-upper-test}
and \eqref{eq:flat-upper-test} pass to the limit in
the corresponding coordinates. For the implicit class,
at contact points $y_j\to x_0$, \eqref{eq:implicit-upper-test}
gives
\[
    \chi+\ddbar q>0,\qquad
    \frac{(\chi+\ddbar q)^n}{\nu}(y_j)
    \geq
    \exp\left(\frac{q(y_j)+m_j-a(y_j)}{\delta}\right).
\]
By upper semicontinuity of $a$,
\[
    \frac{(\chi+\ddbar q)^n}{\nu}(x_0)
    \geq
    \exp\left(\frac{q(x_0)-a(x_0)}{\delta}\right).
\]
In particular, $a(x_0)>-\infty$ and the limiting
semipositive form $\chi+\ddbar q$ is positive
definite at $x_0$.

In the parabolic case,
\eqref{eq:general-ball-upper} holds uniformly
for all $u_\lambda$ and hence gives
\[
    u(t)+a_0+tb_\nu
    \leq I(t)+tb_B+
        \sup_{\overline B}(\psi+a_0).
\]
Consequently, for $x\in B$,
\[
    \limsup_{\substack{t\downarrow0\\y\to x}}u(t,y)
    \leq\sup_{\overline B}(\psi+a_0)-a_0(x).
\]
Shrinking $B$ to $x$ gives
\eqref{eq:intro-upper-trace}.

By construction $\widetilde u\leq u\circ\pi$, so
nontriviality, also on any specified time slice, passes
to $u$. Conversely every member on $M$ pulls back to
a member on $\widetilde M$. Taking suprema in both
directions gives equality of the pointwise suprema
under pullback. Upper regularization commutes with
composition by a local homeomorphism. Thus for the
parabolic envelopes on the same interval, with the
pulled-back data,
\begin{equation}\label{eq:regular-covering-potential}
    U_{\pi^*T}(t)=U_T(t)\circ\pi,
    \qquad g_{\pi^*T}(t)=\pi^*g_T(t).
\end{equation}
Here the current identity follows by applying $\ddbar$
in local coordinates and adding the pulled-back background.

Under the hypotheses of Theorem~\ref{thm:v13-general}
or Theorem~\ref{thm:v17-car-stein} on $\widetilde M$,
the pullback of $T$ still has vanishing Lelong numbers
by \eqref{eq:zero-lelong-integrability} in transported
coordinates. The applicable theorem gives a smooth
positive solution of \eqref{eq:main-flow} there for all
positive times. Theorem~\ref{v5:thm:perron} identifies
the same canonical currents for $\pi^*\nu$.
By \eqref{eq:regular-covering-potential}, on every
evenly covered $W$ we have
$g_T=\sigma_\lambda^*g_{\pi^*T}$ for each $\lambda$.
Thus $g_T$ is a smooth, strictly positive solution of
\eqref{eq:main-flow} on $(0,\infty)\times M$. For each fixed time, completeness
in either direction follows from
\cite[Corollary~6.24]{LeeRiemannian2018} applied to
the Riemannian covering in \eqref{eq:regular-covering-potential}.
\end{proof}

The maximality requirement in Theorem~\ref{v5:thm:perron}
is essential. The nonpluripolar product in
\eqref{eq:nonpluripolar-product} gives no mass to the
pole set of a potential. This permits a singular part
of the initial current to persist without changing the
volume equation \eqref{v6:eq:measure}.

\begin{example}
\label{ex:polar}
We construct a positive closed $(1,1)$-current with vanishing
Lelong numbers on $\D^n$ and a singular potential satisfying both
finite-contact viscosity inequalities of
Section~\ref{sec:scalar-equations}, but not equal to the maximal
potential.

Let $K\Subset\D$, $\mu$ and $\psi_1=v$
be as in Example~\ref{ex:zero-nonpluripolar-mass}. Let $\pi_1:\D^n\to\D$ denote projection
onto the first coordinate. We set
\[
    \psi=\psi_1\circ\pi_1,\qquad
    T=\ddbar\psi.
\]
Since $\psi_1$ has vanishing Lelong
numbers, \eqref{eq:zero-lelong-integrability}
and Fubini's theorem give
\[
    e^{-p\psi}
    =e^{-p\psi_1}\circ\pi_1
    \in L^1_{\mathrm{loc}}(\D^n)
    \qquad\text{for every }p>0.
\]
Thus $T$ also has vanishing Lelong numbers.
Moreover, since $\psi_1$ is harmonic
outside $K$ and is identically $-\infty$
on $K$, the function $\psi$ is pluriharmonic
outside the pluripolar set
\[
    E=K\times\D^{n-1}
\]
and equals $-\infty$ on $E$. In particular,
$T$ is supported on $E$.

Let $\eta$ be the complete normalized
negative K\"ahler--Einstein metric on
$\D^n$. With the reference volume form
$\nu=\eta^n$ and the initial representative
$(\alpha,\psi)=(0,\psi)$, we define
\[
    \widehat U(t)=\psi+I(t),\qquad
    \widehat g(t)=T+t\eta.
\]
Since $\psi$ is pluriharmonic outside $E$,
\[
    \partial_t\widehat U
    =n\log t
    =\log\frac{(\widehat g(t))^n}{\eta^n}
\]
on $(0,\infty)\times(\D^n\setminus E)$.

At each point of $(0,\infty)\times E$, upper
semicontinuity and the value $-\infty$ give
$\widehat U^*=\widehat U_*=-\infty$. Thus there are
no finite contacts there. Off $E$ the smooth equation
gives both \eqref{eq:flat-upper-test} and
\eqref{eq:flat-lower-test} after \eqref{eq:scalar-test-change}.
Upper semicontinuity of $\psi$ and $I(0)=0$ give
\eqref{eq:intro-upper-trace}.

In a local potential of $\widehat g(t)$ the pole set
is exactly $E$. On each strict truncation set in
\eqref{eq:nonpluripolar-product} the measure is the
restriction of $t^n\eta^n$ by locality off $E$.
The masses are therefore locally bounded independently
of the truncation level. Since $E$ has volume zero,
\[
    \left\langle\widehat g(t)^n\right\rangle
       =t^n\eta^n=t^n e^{\partial_t\widehat V}\eta^n ,
    \qquad \widehat V=\widehat U-I=\psi ,
\]
where the derivative is zero almost everywhere.
The normalized potential is constant in time.
We also have
\[
    \widehat g(t)\rightharpoonup T
       \quad(t\downarrow0),
    \qquad
    t^{-1}\widehat g(t)\rightharpoonup\eta
       \quad(t\to\infty).
\]

By \eqref{eq:parabolic-envelope},
$\widehat U\leq U_T^\infty$.
On the other hand, since $\eta$ is
complete and satisfies $\Ric(\eta)=-\eta$,
the reference metric and volume form
\[
    h=\eta,\qquad \nu=\eta^n
\]
satisfy \eqref{eq:intro-reference-geometry}
with $K=\kappa=C=1$. As $T$ has vanishing
Lelong numbers, Theorem~\ref{thm:v13-general} implies that $U_T^\infty$ is smooth
for every positive time. Consequently,
\[
    \widehat U(t,x)=-\infty
    <U_T^\infty(t,x),
    \qquad t>0,\quad x\in E.
\]

Moreover, $\widehat g(t)$ retains the nonzero singular
current $T$ supported on $E$, whereas $g_T(t)$ is smooth.
Thus \eqref{v6:eq:measure}, time concavity of the
normalized potential and the weak initial trace do not
characterize the canonical evolution.
\end{example}

\subsection{Local regularity and stability}\label{v7:sec:perron}

We first control the upper relaxed limit of the parabolic
envelopes. Initial order will give the reverse bound.

\begin{proposition}\label{v6:prop:weak-stability}
Let $\varphi\in\mathcal A_\nu$ for a smooth positive
volume form $\nu$.
We fix a smooth closed real $(1,1)$-form $\alpha$
and let $\psi_j,\psi\in\PSH(M,\alpha)$ satisfy
\[
    \psi_j\longrightarrow\psi
    \quad\text{in }L^1_{\mathrm{loc}}(M).
\]
We denote the corresponding maximal potentials
relative to $\nu$ by $U_j$ and $U$, respectively.
Then
\begin{equation}\label{eq:stability-upper-limit}
    \limsup_{\substack{j\to\infty\\
                      (s,y)\to(t,x)}}U_j(s,y)
    \leq U(t,x).
\end{equation}

If, in addition, $\psi_j\geq\psi$ on $M$
for every $j$, then $U_j\geq U$ and, for
every $t>0$,
\[
    U_j(t)\longrightarrow U(t)
\]
pointwise on $M$ and in
$L^p_{\mathrm{loc}}(M)$ for every
$1\leq p<\infty$. In particular, the
currents at time $t$ satisfy
\[
    \alpha+t\theta_\nu+\ddbar U_j(t)
       \rightharpoonup\alpha+t\theta_\nu+\ddbar U(t).
\]
\end{proposition}

\begin{proof}
Let $B$ be a coordinate ball whose closure
is contained in a holomorphic coordinate
chart. We choose a smooth local potential
$a_0$ of $\alpha$ on a neighborhood of
$\overline B$ and write $\nu=e^{b_\nu}dV_{\mathrm E}$.
By \eqref{eq:general-ball-upper},
\[
    U_j(t)+a_0+tb_\nu
    \leq I(t)+tb_B+
           \sup_{\overline B}(\psi_j+a_0),
\]
where $b_B=\log(\eta_B^n/dV_{\mathrm E})$
and $\eta_B$ is the complete normalized
negative K\"ahler--Einstein metric on $B$.

By \eqref{eq:hartogs-upper},
\[
    \limsup_{j\to\infty}
       \sup_{\overline B}(\psi_j+a_0)
    \leq\sup_{\overline B}(\psi+a_0).
\]
In particular, the $U_j$ are locally
uniformly bounded above on
$(0,\infty)\times M$.

We define
\[
    U^*(t,x)=
    \limsup_{\substack{j\to\infty\\
                      (s,y)\to(t,x)}}U_j(s,y).
\]
Applying the strict-contact argument for the upper relaxed
limit in Theorem~\ref{thm:v14-weak-transfer} to
$U_j+a_0+tb_\nu$ gives \eqref{eq:flat-upper-test}
for $U^*+a_0+tb_\nu$ at finite contacts.
By \eqref{eq:general-ball-upper} and \eqref{eq:hartogs-upper},
\[
    U^*(t)+a_0+tb_\nu
    \leq I(t)+tb_B+
          \sup_{\overline B}(\psi+a_0).
\]
Taking the upper limit as $(t,y)\to(0,x)$,
with $t>0$, and then taking coordinate
balls centered at $x$ with radii tending
to zero, we obtain
\[
    \limsup_{\substack{t\downarrow0\\y\to x}}
    U^*(t,y)\leq\psi(x).
\]
If $U^*\equiv-\infty$, \eqref{eq:stability-upper-limit}
holds everywhere. Otherwise $U^*\in\mathcal S_\infty$,
so $U^*\leq U$ by Lemma~\ref{lem:general-envelope}.
This proves \eqref{eq:stability-upper-limit}.

Suppose now that $\psi_j\geq\psi$ on $M$.
Every admissible subsolution for $\psi$
is admissible for $\psi_j$, and hence
$U_j\geq U$. Together with
\eqref{eq:stability-upper-limit}, this
gives pointwise convergence at every
positive time, including at the poles
of $U$ in the extended-real sense.

By \eqref{eq:stationary-lower-barrier},
\[
    U_j(t)\geq U(t)\geq\psi+I(t)+t\varphi.
\]
For each $E\Subset M$ the local upper bounds therefore give
\[
    |U_j(t)|\leq C_{E,t}+\psi^-+t\varphi^-
\]
almost everywhere on $E$.
By \eqref{eq:qpsh-finite-powers}, dominated convergence gives convergence
in every finite local $L^p$ space.
Applying $\ddbar$ in the sense of
distributions gives the convergence
of the currents at time $t$.
\end{proof}

We use a local perturbation estimate to pass from uniform
control of potentials to smooth control of their Hessians.

\begin{lemma}\label{lem:wang}
Let $Q=(a,b)\times B_R(x_0)$ be a relatively compact
coordinate cylinder. We consider
\begin{equation}\label{eq:local-perturbation}
    u_t=\log\frac{(B+\ddbar u)^n}{\mu}-\kappa u ,
\end{equation}
where $B$ is a smooth time-dependent real $(1,1)$-form,
$\mu=\mu_m dV_{\rm E}$ a smooth positive time-dependent
volume form and $\kappa\geq0$ a constant. Assume the data
and a smooth solution $u_*$ are defined near $\overline Q$,
with $G_*=B+\ddbar u_*>0$ there. Let $u_j$ be continuous
viscosity solutions on $Q$ of
\begin{equation}\label{eq:wang-modified}
    (u_j)_t=\log\max\left\{d_j,
        \frac{\det_+\bigl((B_{i\bar k}+(u_j)_{i\bar k})_{i,k}\bigr)}
             {\mu_m}\right\}-\kappa u_j ,
\end{equation}
where $0<d_j\leq d_*<\min_{\overline Q}\det G_*/\mu_m$.
At contacts we use the matrix of the test function in
place of the Hessian of $u_j$.

For each $Q'\Subset Q$ there is $\epsilon>0$, independent
of $j$ and $d_j$, such that $\|u_j-u_*\|_{L^\infty(Q)}<\epsilon$
implies smoothness, uniform two-sided metric bounds and
uniform estimates of every derivative on $Q'$.
Uniform convergence to $u_*$ thus implies smooth local
convergence. The same conclusions hold for smooth solutions
of \eqref{eq:local-perturbation} with $B+\ddbar u_j>0$,
without a common determinant lower bound.
\end{lemma}

\begin{proof}
We set $v_j=u_j-u_*$ and $G_*=B+\ddbar u_*$.
Subtracting the equation for $u_*$, we obtain
\[
    \partial_t v_j
    =\widetilde{\mathcal F}_j(D^2v_j,v_j,x,t),
\]
where
\[
    \widetilde{\mathcal F}_j(A,r,x,t)
    =
    \log\max\left\{
        d_j,
        \frac{\det_+(G_*+\mathcal H(A))}{\mu_m}
    \right\}
    -\log\frac{\det G_*}{\mu_m}-\kappa r,
\]
and $\mathcal H$ is the real-to-complex Hessian map
in \eqref{eq:complex-hessian-projection}.
By the positivity
of $\mathcal H(N)$ for $N\geq0$, addition of $N$ to $A$
increases each ordered eigenvalue weakly. Thus the continuous
operators $\widetilde{\mathcal F}_j$ are nondecreasing in
$A$ and satisfy
\[
    \widetilde{\mathcal F}_j(0,0,x,t)=0.
\]

On $\overline Q$ we choose constants
$0<m_0\leq M_0$ such that
\[
    m_0I_n\leq G_*\leq M_0I_n.
\]
By compactness and the strict inequality
$\det G_*/\mu_m>d_*$, there exists $\rho>0$ such that
\[
    \frac{m_0}{2}I_n
    \leq G_*+\mathcal H(A)\leq 2M_0I_n,
    \qquad
    \frac{\det(G_*+\mathcal H(A))}{\mu_m}>d_*
\]
whenever $\|A\|_{\rm op}\leq 2\rho$.
In this neighborhood, all $\widetilde{\mathcal F}_j$ coincide with
\[
    \widetilde{\mathcal F}(A,r,x,t)
    =\log\det(G_*+\mathcal H(A))
     -\log\det G_*-\kappa r.
\]

For $\|A\|_{\rm op}\leq\rho$ and
$N\geq0$ with $\|N\|_{\rm op}\leq\rho$, we have
\[
\begin{aligned}
 &\widetilde{\mathcal F}(A+N,r,x,t)
  -\widetilde{\mathcal F}(A,r,x,t)\\
 &\quad=
 \int_0^1
 \tr\left(
 (G_*+\mathcal H(A+sN))^{-1}\mathcal H(N)
 \right)\,ds.
\end{aligned}
\]
Since $\tr\mathcal H(N)=\frac14\tr N$, it follows that
\[
    \frac{1}{8M_0}\tr N
    \leq
    \widetilde{\mathcal F}(A+N,r,x,t)
    -\widetilde{\mathcal F}(A,r,x,t)
    \leq\frac{1}{2m_0}\tr N.
\]
For $N\geq0$ we have
$\|N\|_{\rm op}\leq\tr N\leq 2n\|N\|_{\rm op}$.
On $\|A\|_{\rm op}\leq 2\rho$, $|r|\leq2\rho$ the
inverse matrix in the preceding integral has norm
at most $2/m_0$. Thus the first derivatives of
$\widetilde{\mathcal F}$ in all arguments and its second
matrix derivatives are uniformly bounded. The operator
is independent of the gradient.

Since $Q'\Subset Q$, we can fix $0<\ell\leq1$ such that
for every $(t_1,x_1)\in\overline{Q'}$,
\[
 (\tau-\ell^2,\tau]\times B_\ell(x_1)\Subset Q,
 \qquad \tau=t_1+\ell^2/8.
\]
With $x=x_1+\ell y$, $t=\tau+\ell^2s$ and
$\widehat v_j(s,y)=\ell^{-2}v_j(t,x)$, we have
\[
   \partial_s\widehat v_j
    =\widetilde{\mathcal F}_j(D_y^2\widehat v_j,
                        \ell^2\widehat v_j,x,t)
    \quad\text{on }(-1,0]\times B_1(0).
\]
For the zero reference function, conditions
\textup{(H$_0$1)--(H$_0$5)} in
\cite[pp.~672--673, Theorem~1.1]{YuWang2013ParabolicPerturbations}
now hold on a neighborhood of radius $\delta\leq\rho$
in the matrix, gradient and value variables. Indeed we have
monotonicity for arbitrary positive increments, the two
operator-norm bounds for increments of norm at most
$\delta$, vanishing at zero, bounded first derivatives
and a common Lipschitz modulus for the matrix derivative.
The change of variables introduces only factors $\ell$
and $\ell^2$ in the space, time and value derivatives.

We fix $0<\beta<1$ and choose $\delta$ small enough that
the $C^2$ bound in \cite[Theorem~1.1]{YuWang2013ParabolicPerturbations}
implies $\|D_y^2\widehat v_j\|_{\rm op}\leq\rho$.
Let $\mu_0$ be the corresponding smallness constant.
With $\epsilon=\ell^2\mu_0/2$, the assumption
$\|v_j\|_{L^\infty(Q)}<\epsilon$ gives
\[
 \|\widehat v_j\|_{L^\infty((-1,0]\times B_1(0))}
 \leq\ell^{-2}\|v_j\|_{L^\infty(Q)}<\mu_0 .
\]
Thus Wang's theorem gives a uniform $C^{1+\beta/2,2+\beta}$
bound on $(-1/4,0]\times B_{1/2}(0)$.
In the original variables this gives a uniform bound
in the same space on
\[
 (t_1-\ell^2/8,t_1+\ell^2/8)\times B_{\ell/2}(x_1).
\]
Since $D_x^2v_j=D_y^2\widehat v_j$, we also have
$\|D_x^2v_j\|_{\rm op}\leq\rho$ on each of these
neighborhoods of $(t_1,x_1)$.
There $G_j=B+\ddbar u_j=G_*+\mathcal H(D^2v_j)$
lies between $(m_0/2)I_n$ and $2M_0 I_n$, and
$\det G_j/\mu_m>d_*\geq d_j$ by the choice of $\rho$.
Thus \eqref{eq:wang-modified} reduces to
\eqref{eq:local-perturbation} classically.

For a real coordinate vector $e_a$ we write
$D_h f(t,x)=(f(t,x+he_a)-f(t,x))/h$ and
$v_{j,h}=D_hu_j$. Integrating the differential of
$\log\det$ along the segment between the two matrices gives
\[
    \partial_tv_{j,h}
      -a_{j,h}^{i\bar l}(v_{j,h})_{i\bar l}
      +\kappa v_{j,h}
    =
    a_{j,h}^{i\bar l}D_hB_{i\bar l}
    -D_h\log\mu_m,
\]
where
\[
    a_{j,h}^{i\bar l}(t,x)
    =\int_0^1
    \bigl((1-s)G_j(t,x)+sG_j(t,x+he_a)\bigr)^{i\bar l}
    \,ds.
\]
The matrices $(a_{j,h}^{i\bar l})$ are uniformly elliptic
and uniformly bounded in $C^{\beta/2,\beta}$,
independently of $j$ and sufficiently small $h$.
The right side of the difference-quotient equation
is bounded in the same space by smoothness of $B,\mu_m$.
The gradient bound gives a uniform supremum bound for
$v_{j,h}$. For fixed $h$ it already has classical
$C^{1+\beta/2,2+\beta}$ regularity. In real coordinates
the principal part is uniformly parabolic by
\eqref{eq:complex-hessian-projection}. Thus
\cite[Theorem~4.9]{Lieberman1996} gives interior estimates
in this space independent of $h$ and $j$. Compactness
in smaller H\"older exponents and passage of the uniform
seminorm bounds to the limit give the same estimates for
$\partial_{x^a}u_j$. In particular, these derivatives
satisfy the linear equations
\begin{equation}\label{eq:wang-parabolic-linearization}
\begin{aligned}
    \partial_t(\partial_{x^a}u_j)
    -G_j^{i\bar l}(\partial_{x^a}u_j)_{i\bar l}
    +\kappa\partial_{x^a}u_j
    ={}&G_j^{i\bar l}\partial_{x^a}B_{i\bar l}\\
       &-\partial_{x^a}\log\mu_m.
\end{aligned}
\end{equation}
At each further step we take spatial difference quotients
of the differentiated equation on a smaller cylinder.
In each commutator at least one derivative falls on a
coefficient. Derivatives of the inverse matrix of order
$k$ involve spatial derivatives of $u_j$ of order at
most $k+2$, controlled at the preceding step. The same
estimate and limit thus give all spatial orders.
Equation~\eqref{eq:local-perturbation} expresses one time
derivative through spatial derivatives and smooth data.
Differentiating this identity inductively gives the mixed
estimates. These bounds are uniform for families with
common positivity margins and uniform smooth data bounds
of the required orders.

For smooth positive solutions of the unmodified equation
we first shrink $Q$ while keeping $\overline{Q'}$ in its
interior. On this smaller closed cylinder we choose
\[
    0<d_j<
    \min\left\{
        d_*,
        \inf\frac{\det(B+\ddbar u_j)}{\mu_m}
    \right\},
\]
where the infimum is taken over the closed cylinder.
Then $u_j$ also satisfies the modified equation,
and the preceding estimates are uniform in $d_j$.

Finally, the uniform interior estimates of all orders,
together with $u_j\to u_*$ uniformly, imply
$u_j\to u_*$ in $C^\infty_{\mathrm{loc}}$.
\end{proof}

We apply Lemma~\ref{lem:wang} near the initial metric
and near a smooth stationary limit.

\begin{corollary}\label{v6:cor:perron-smooth}
Let $T=\alpha+\ddbar\psi$ be a positive closed
$(1,1)$-current, and assume $\mathcal A_\nu\ne\varnothing$.

\begin{enumerate}[label=\textup{(\roman*)}]
\item Suppose that some $\varphi\in\mathcal A_\nu$ is
locally bounded on an open set $\Omega\subset M$
on which $T$ is smooth and strictly positive.
For every compact subset $K\subset\Omega$,
there exist an open neighborhood
$K\subset\Omega'\subset\Omega$ and $\tau>0$
such that the evolution $g_T(t)$
is smooth and strictly positive on
$(0,\tau)\times\Omega'$ and extends smoothly
to $t=0$ there, with $g_T(0)=T$.

\item Suppose that the stationary envelope $\varphi_*$ of
Theorem~\ref{thm:v14-stationary} is smooth on an open set
$\Omega\subset M$, with
$\eta_*=\theta+\ddbar\varphi_*>0$ there.
If $\psi$ is locally bounded on $\Omega$,
then for every compact subset $K\subset\Omega$,
$g_T(t)$ is smooth and strictly
positive on a neighborhood of $K$ for all
sufficiently large times, and
\[
    t^{-1}g_T(t)\longrightarrow\eta_*
    \quad\text{in }C^\infty_{\mathrm{loc}}(\Omega)
    \qquad(t\to\infty).
\]
\end{enumerate}
\end{corollary}
\begin{proof}
\emph{Local viscosity approximations.}
In either assertion, we choose the locally bounded
stationary subsolution $\varphi$ on the region
under consideration, taking $\varphi=\varphi_*$
in assertion \textup{(ii)}.
For coordinate balls $B\Subset B'\Subset\Omega$ in one
chart, we set $\mu=\mu_m dV_{\rm E}$ and $b=\log(\nu/\mu)$.
Since $\varphi$ is bounded below on $\overline{B'}$,
taking $\mu_m>0$ small gives $b_*=b+\varphi\geq0$ there.
With $\ddbar a_0=\alpha$, $U=U_T^\infty$ and $w=U+a_0+tb$,
Lemma~\ref{lem:local-dirichlet-reconstruction} gives
continuous solutions $v_j$ of \eqref{eq:local-measure-dirichlet}
decreasing to $w$, with $N_j=v_j-I$ nondecreasing and
concave in time.

We fix $0<a<S<\infty$. We consider contacts in the open
domain $(0,\infty)\times B$ at points of $[a,S]\times B$.
At a lower contact of $v_j$ with a test
function $q$, monotonicity of $N_j$ gives
\[
\begin{aligned}
    q(t,x)-q(t-h,x)
    &\geq v_j(t,x)-v_j(t-h,x)\\
    &\geq I(t)-I(t-h)
\end{aligned}
\]
for sufficiently small $h>0$.
Dividing by $h$ and letting $h\downarrow0$,
we obtain
\[
    q_t(t,x)\geq n\log t.
\]

Consequently, for any $0<d<a^n$,
the functions $v_j$ satisfy
\begin{equation}\label{eq:local-clipped-equation}
    \partial_tv_j
    =\log\max\left\{
        d,\frac{\det_+(\ddbar v_j)}{\mu_m}
        \right\}
\end{equation}
in viscosity tests at these points, where
$\mu_m=\mu/dV_{\rm E}$. Indeed, by
\eqref{eq:local-measure-equation} and the test convention
following \eqref{eq:flat-lower-test},
$\det_+H(q)/\mu_m\geq e^{q_t}$ at upper contacts,
so taking the maximum preserves the inequality.
At lower contacts $\det_+H(q)/\mu_m\leq e^{q_t}$,
including when $H(q)$ is not positive definite.
Since also $d<a^n\leq e^{q_t}$, the maximum satisfies
the same upper bound.

\medskip
\noindent
\emph{Regularity near the smooth part of the initial current.}
We work near an arbitrary point of $\Omega$, taken as
the origin. The function $\psi_B=\psi+a_0$ is smooth
there by \eqref{eq:ddbar-regularity}. Let $P_2$ be its
real Taylor polynomial of degree two at zero. The
constant form $\ddbar P_2=T(0)>0$ descends to a flat
complex torus containing a copy of a small coordinate
ball. For a smooth cutoff $\chi$ supported in the unit
ball and equal to one on the half ball, we set
\[
    b_0=\ddbar P_2+
          \ddbar\bigl(\chi(z/\epsilon)(\psi_B-P_2)\bigr)
\]
on this torus, extending the cut-off function times
the remainder by zero. For $0\leq l\leq2$, Taylor's theorem gives
$|D^l(\psi_B-P_2)|\leq C\epsilon^{3-l}$ on $|z|\leq\epsilon$.
The product rule thus bounds the Hessian of the cut-off
remainder by $C'\epsilon$. Hence $b_0$ is
K\"ahler for small $\epsilon$ and equals $T$ near zero.
By \cite[Theorem~3.1]{TosattiKAWA2018} it starts a smooth
solution $h_b(t)$ of \eqref{eq:main-flow}. On nested balls
$B_0\Subset B_1\Subset B_2\Subset B$ where $b_0=T$, we set
\[
    w_b(t)=\psi_B+\int_0^t\log\frac{h_b(s)^n}{\mu}\,ds .
\]
Since $\mu$ is constant,
$\ddbar w_b=h_b(t)$ by \eqref{eq:ricci-density}.
Thus $w_b$ solves \eqref{eq:local-measure-equation}
smoothly through time zero, with
$w_b(t)=\psi_B+t\log(T^n/\mu)+O(t^2)$.
By Proposition~\ref{v5:prop:perron-tangent} and
$w=U+a_0+t\log(\nu/\mu)$,
\begin{equation}\label{eq:initial-local-difference}
    |w(t)-w_b(t)|\leq Ct^2(1+|\log t|)
\end{equation}
on $\overline B_1$ for all sufficiently small $t>0$.

For $x\in\overline B_0$ and $t_0>0$, we set
\[
 r^2=t_0/4,\quad z=x+ry,\quad t=t_0+r^2\sigma,\qquad
 (\sigma,y)\in P:=(-1,1)\times B_{\rm E}(0,1).
\]
For all sufficiently small $t_0$, the image of
$\overline P$ lies in $[3t_0/4,5t_0/4]\times B_1$
for every $x\in\overline B_0$, since $B_0\Subset B_1$. We write
$G_b=H(w_b)$ and $h_j=r^{-2}(v_j-w_b)$ in these variables.
We choose $d_*>0$ strictly below the minimum of
$\det G_b/\mu_m$ on $[0,\tau_0]\times\overline B_1$
for some small $\tau_0>0$. With
$0<d<\min\{d_*,(3t_0/4)^n\}$, \eqref{eq:local-clipped-equation}
gives in viscosity tests
\[
    \partial_\sigma h_j
    =\log\max\left\{d,\frac{\det_+(G_b+\mathcal H(D_y^2h_j))}
                               {\mu_m}\right\}
       -\log\frac{\det G_b}{\mu_m}.
\]
Here $G_b$ is evaluated at $(t,z)$. This is the difference
equation in the proof of Lemma~\ref{lem:wang}. The metric
bounds for $G_b$, the determinant margin and the bounds
for its rescaled derivatives are uniform in $x,t_0,j$.

By \eqref{eq:initial-local-difference}, on $\overline P$
we have
\[
    h_j\downarrow h:=r^{-2}(w-w_b),\qquad
    |h|\leq A(t_0):=Ct_0(1+|\log t_0|),
\]
where $C>0$ is independent of $x$ and $t_0$. For fixed
$x,t_0$ the sets
\[
    E_j=\{(\sigma,y)\in\overline P:
                     h_j(\sigma,y)\geq 2A(t_0)\}
\]
are closed, $E_{j+1}\subset E_j$ and $\bigcap_j E_j=\varnothing$.
Compactness of $\overline P$ gives $E_{j_0}=\varnothing$
for some $j_0=j_0(x,t_0)$. Thus
$-A(t_0)\leq h_j<2A(t_0)$ on $\overline P$ for $j\geq j_0$.
For all sufficiently small $t_0$, $2A(t_0)$ is below
the uniform threshold in Lemma~\ref{lem:wang}.
On smaller cylinders
we therefore have uniform ellipticity and all derivative
bounds, independent of $x,t_0$ and of $j$ beyond the
chosen index. Smooth subsequential compactness identifies
the limit with $r^{-2}(w-w_b)$ there. In particular $w$
solves \eqref{eq:local-measure-equation} classically and
$g_T(t)$ is smooth and uniformly positive definite on
$(0,\tau)\times B_0$ for some $\tau>0$.

\medskip
\noindent
\emph{Smooth extension to time zero.}
Let $Q\Subset B_0$ be a closed cube in the real
coordinates. We set $d_0=w-w_b$. On $(0,\tau)\times Q$,
subtracting \eqref{eq:local-measure-equation} for these
two functions and integrating the differential of
$\log\det$ along the segment of Hessians gives
\begin{equation}\label{eq:local-difference-linear}
\begin{aligned}
    \partial_t d_0&=A^{i\bar j}(d_0)_{i\bar j},\\
    A^{i\bar j}
      &=\int_0^1\bigl((1-s)H(w_b)+sH(w)\bigr)^{i\bar j}\,ds .
\end{aligned}
\end{equation}
The two-sided bounds for $H(w)$ from Lemma~\ref{lem:wang}
on the rescaled cylinders and those for $H(w_b)$
hold on the whole segment. Thus
$C^{-1}\mathrm{Id}\leq A\leq C\mathrm{Id}$, and
\eqref{eq:initial-local-difference} gives a continuous
extension $d_0(0,\cdot)=0$.

For each face $l$ of $Q$, let $\ell_l$ be the affine
function vanishing on its supporting hyperplane with
gradient the inward Euclidean unit normal. For fixed
$k>0$ we set $H_{k,l}=\exp(-k\ell_l+C_1k^2t)$. Then
\[
   (\partial_t-A^{i\bar j}\partial_i\partial_{\bar j})
       H_{k,l}
    =k^2\bigl(C_1-A^{i\bar j}(\ell_l)_i(\ell_l)_{\bar j}\bigr)
       H_{k,l}\geq0
\]
for $C_1$ larger than the uniform upper eigenvalue bound
in \eqref{eq:local-difference-linear}. The sum
$H_k=\sum_l H_{k,l}$ is at least one on
$(0,\tau)\times\partial Q$. After decreasing $\tau$,
$C_2=\sup_{[0,\tau]\times Q}|d_0|$ is finite. Since
$d_0(0,\cdot)=0$, the maximum principle applied to
$\pm d_0-C_2H_k$ on each shorter closed cylinder gives
$|d_0|\leq C_2 H_k$.

For a closed cube $Q'\Subset\operatorname{int} Q$, we set
$\delta=\operatorname{dist}_{\mathrm E}(Q',\partial Q)$.
Evaluating this family of bounds at time $t$ with
$k=\delta/(2C_1t)$ gives
\begin{equation}\label{eq:local-difference-exp}
    \sup_{Q'}|d_0(t)|\leq 4nC_2 e^{-\delta^2/(4C_1t)} .
\end{equation}

We take a closed cube $Q''\Subset\operatorname{int} Q'$.
For $x\in Q''$ and small $t_0>0$, we use the variables
$z=x+ry$, $t=t_0+r^2\sigma$, $r^2=t_0/4$.
A tilde denotes composition with this map.
On $P'=(-1/2,1/2)\times B_{\rm E}(0,1/2)$,
\eqref{eq:local-difference-linear} becomes
\[
    \partial_\sigma\widetilde d_0
       =\widetilde A^{i\bar j}(\widetilde d_0)_{i\bar j}.
\]
By the estimates for $h_j$ from Lemma~\ref{lem:wang},
their limit $r^{-2}\widetilde d_0$ has uniform bounds
of all orders on $P'$. Thus
$\widetilde{H(w)}=\widetilde{H(w_b)}
+r^{-2}H_y(\widetilde d_0)$ and the integral formula
in \eqref{eq:local-difference-linear} give uniform
bounds of all orders for $\widetilde A$ there.

By \eqref{eq:local-difference-exp},
$\sup_{P'}|\widetilde d_0|\leq Ce^{-c/t_0}$ for some
$c>0$ independent of $x,t_0$. For $r^{-2}\widetilde d_0$
the two forms in \eqref{eq:potential-difference-identity}
are $\widetilde{H(w_b)}$ and $\widetilde{H(w)}$.
By \eqref{eq:local-difference-linear} and
\eqref{eq:potential-difference-estimate}, for $P''\Subset P'$
and every $k\ge0$,
\[
 \|\widetilde d_0\|_{C^k(P'')}
 \le C_k\|\widetilde d_0\|_{L^\infty(P')}.
\]
Taking $P''$ to contain $(0,0)$ and returning to $(t,z)$ gives
\[
    |D_x^\gamma\partial_t^m d_0(t_0,x)|
       \leq C_{\gamma,m} r^{-|\gamma|-2m}e^{-c/t_0}.
\]
All derivatives therefore tend locally uniformly to zero.
Extending $d_0$ by zero for $t\leq0$ is smooth, so
$w$ and $g_T(t)=\ddbar w(t)$ extend smoothly to
$\psi_B$ and $T$, respectively.

\medskip
\noindent
\emph{Regularity at large times.}
Assume the hypotheses of assertion \textup{(ii)}.
By Theorem~\ref{thm:v14-stationary},
$\eta_*=\theta+\ddbar\varphi_*$ is a normalized
negative K\"ahler--Einstein metric on $\Omega$.
For $0<\lambda\leq1$ we represent $\lambda T$ by
$(\lambda\alpha,\lambda\psi)$. The lower bound
$V_{\lambda T}(t)\geq\lambda\psi+t\varphi_*$ follows
from \eqref{eq:scaled-stationary-lower}. In the proof
of Theorem~\ref{thm:v14-weak-transfer} we obtained
$U^*\leq I+t\varphi_*$ for the upper relaxed limit
of $U_{\lambda T}^\infty$. Since $V_{\lambda T}=U_{\lambda T}^\infty-I$
and $I$ is continuous, we obtain
\[
    \limsup_{\substack{\lambda\downarrow0\\
                       (s,y)\to(t,x)}}
    V_{\lambda T}(s,y)\leq t\varphi_*(x).
\]
Since $\varphi_*$ is smooth and $\psi$ is locally
bounded on $\Omega$, it follows that
$V_{\lambda T}(t)\to t\varphi_*$ locally uniformly
on positive-time cylinders contained in
$(0,\infty)\times\Omega$.
By \eqref{eq:canonical-scaling},
\[
    t^{-1}V_T(t)=V_{T/t}(1)
    \longrightarrow\varphi_*
\]
locally uniformly on $\Omega$ as $t\to\infty$.

On a coordinate ball in $\Omega$, we write
$\eta_*^n=e^{b_*}\mu$, where $b_*=b+\varphi_*$,
so that $\ddbar b_*=\eta_*$. Using the local
solutions $v_j$ introduced above, we set $s=\log t$
and define
\[
    u_j(s,x)=\frac{v_j(t,x)-I(t)}{t}-b_*(x).
\]
Then
\[
    u_j(s,x)\downarrow u(s,x)
      :=\frac{V_T(t,x)+a_0(x)}{t}-\varphi_*(x).
\]
In particular, $u(s)\to0$ locally uniformly
as $s\to\infty$.

If $q$ touches $u_j$ from above or below at $(s,x)$,
then $I(t)+t(b_*+q(\log t,\cdot))$ touches $v_j$ on
the same side at $(t,x)$. Its complex Hessian is
$t(\eta_*+\ddbar q)$ and its time derivative is
$n\log t+b_*+q+q_s$. Since $\eta_*^n=e^{b_*}\mu$,
\eqref{eq:local-measure-dirichlet} gives
\[
    \frac{\det_+(\eta_*+\ddbar q)}{\eta_*^n/dV_{\mathrm E}}
      \ \begin{cases}
         \geq e^{q_s+q}&\text{at upper contacts},\\
         \leq e^{q_s+q}&\text{at lower contacts}.
      \end{cases}
\]
At a lower contact, $tq(\log t,x)$ touches the
nondecreasing function $N_j(t,x)-tb_*(x)$ from below
by Lemma~\ref{lem:local-dirichlet-reconstruction}.
Left differences give $q_s+q\geq0$. Thus for fixed
$0<d<1$ the same inequalities hold after taking the
maximum of the quotient with $d$, even for a singular
or indefinite test matrix. Equivalently,
\[
   \partial_su_j
     =\log\max\left\{d,
        \frac{\det_+(\eta_*+\ddbar u_j)}
             {\eta_*^n/dV_{\mathrm E}}\right\}-u_j
\]
in the viscosity sense.

The zero solution has determinant ratio one. The
threshold in Lemma~\ref{lem:wang} is independent of
translations in $s$ on cylinders of fixed size with
fixed spatial closure inside the chart. On each such
closed cylinder sufficiently far to the right, $|u|$
is below half that threshold. Since $u_j\downarrow u$,
the increasing open sets where $u_j$ is less than the
threshold cover this compact cylinder. The lower bound
follows from $u_j\geq u$. The required index may depend
on the translate, but the resulting interior derivative
and positivity bounds do not. Smooth subsequential
compactness passes them to $u$. Every sequence of
translates tending to infinity has a subsequence
converging smoothly on smaller cylinders to zero,
by the locally uniform limit. Hence
\[
    t^{-1}g_T(t)=\eta_*+\ddbar u(\log t)
       \longrightarrow\eta_*
       \quad\text{in }C^\infty_{\rm loc}(\Omega).
\]

For arbitrary positive closed initial currents,
the global weak convergence of $t^{-1}g_T(t)$
to $\theta+\ddbar\varphi_*$ follows from
Theorem~\ref{thm:v14-weak-transfer}.
\end{proof}

Under one-sided approximation, the weak stability of
Proposition~\ref{v6:prop:weak-stability} also controls
the time derivatives and Monge--Amp\`ere measures.

\begin{proposition}\label{v7:thm:perron-stability}
Let $M$ admit a stationary subsolution $\varphi$
relative to a smooth positive volume form $\nu$.
We fix a smooth closed real $(1,1)$-form $\alpha$
and let $\psi_j,\psi\in\PSH(M,\alpha)$
have vanishing Lelong numbers. Suppose that
$\psi_j\geq\psi$ on $M$ and
\[
    \psi_j\longrightarrow\psi
    \quad\text{in }L^1_{\mathrm{loc}}(M).
\]
Let $V_j,V$ be the corresponding normalized
potentials relative to $\nu$. We set
$F_j=\partial_tV_j$ and $F=\partial_tV$.
For every $[a,S]\Subset(0,\infty)$ and
$1\leq p<\infty$, we have
\begin{equation}\label{v7:eq:perron-stability}
\begin{aligned}
    V_j&\longrightarrow V
        &&\text{in }C^1([a,S];L^p_{\mathrm{loc}}(M)),\\
    e^{F_j}&\longrightarrow e^F
        &&\text{in }C([a,S];L^p_{\mathrm{loc}}(M)).
\end{aligned}
\end{equation}
Moreover, the potentials converge locally in
Bedford--Taylor capacity, uniformly for
$t\in[a,S]$. By \eqref{v6:eq:measure} the densities
relative to $\nu$ of the corresponding nonpluripolar
Monge--Amp\`ere measures are $t^ne^{F_j}$ and $t^ne^F$.
They therefore converge in
$C([a,S];L^p_{\rm loc}(M))$.
\end{proposition}

\begin{proof}
By Proposition~\ref{v6:prop:weak-stability},
\[
    V_j\geq V,\qquad
    V_j(t,x)\longrightarrow V(t,x)
\]
for every $t>0$ and $x\in M$. Moreover, the
$V_j$ are locally uniformly bounded above.

\medskip
\noindent
\emph{Convergence of the time derivatives.}
We fix $0<a'<a<S<S'<\infty$ and $K\Subset M$.
By Proposition~\ref{v5:prop:perron-concavity}, where
$\psi,\varphi$ are finite the one-sided derivatives of
each $Z=V_j,V$ on $[a',S']$ satisfy
\[
   \varphi\leq D^+Z\leq D^-Z
   \leq\frac{Z(t)-\psi}{t}
   \leq C_K+\frac{\psi^-}{a'} .
\]
Here $C_K\geq0$ is independent of $j$ by the local
uniform upper bound. In particular,
\begin{equation}\label{eq:stability-time-modulus}
   |Z(s,x)-Z(r,x)|
    \leq (C_K+\psi^-(x)/a'+\varphi^-(x))|s-r|
\end{equation}
for $r,s\in[a',S']$, $x\in K$ off these pole sets.
Thus if $t_j\to t$ in $[a,S]$, then
$V_j(t_j,x)\to V(t,x)$ there, and likewise for
$t_j\pm h$ and $t\pm h$ for each sufficiently small $h>0$.

By Theorem~\ref{v6:thm:measure}, outside a single null
set the derivatives $F_j(t_j)$ for all $j$ and $F(t)$
exist. For $h_k\downarrow0$ with
$0<h_1<\min(a-a',S'-S)$, concavity gives there
\[
   \frac{V_j(t_j+h_k)-V_j(t_j)}{h_k}
   \leq F_j(t_j)
   \leq\frac{V_j(t_j)-V_j(t_j-h_k)}{h_k}.
\]
Taking lower and upper limits in $j$ and then letting
$k\to\infty$ gives $F_j(t_j)\to F(t)$ almost everywhere.

On each compact subset $K\Subset M$, we have
\[
    |F_j(t_j)|
    \leq C_K+\frac{\psi^-}{a'}+\varphi^-,
    \qquad
    e^{F_j(t_j)}
    \leq e^{C_K}\exp(\psi^-/a').
\]
Since quasi-plurisubharmonic functions belong locally
to every finite $L^p$ space and $\psi$ has vanishing
Lelong numbers, \eqref{eq:zero-lelong-integrability}
and dominated convergence give
\[
    F_j(t_j)\to F(t),\qquad
    e^{F_j(t_j)}\to e^{F(t)}
\]
in every finite local $L^p$ space. Similarly, the lower bound
$V_j(t_j)\geq\psi+t_j\varphi$ and the local
upper bounds give dominated convergence for
$V_j(t_j)$. Thus
\[
\begin{aligned}
    V_j(t_j)&\longrightarrow V(t),\\
    F_j(t_j)&\longrightarrow F(t),\\
    e^{F_j(t_j)}&\longrightarrow e^{F(t)}
\end{aligned}
\]
in $L^p_{\mathrm{loc}}(M)$ for every
$1\leq p<\infty$.
If any of these convergences failed to be uniform on
$[a,S]$ in $L^p(K)$, a subsequence of times with error
bounded below would have a further subsequence converging
to some $t\in[a,S]$. The limits just proved and continuity
of $V,F,e^F$ into $L^p(K)$ by Theorem~\ref{v6:thm:measure}
give a contradiction. This proves \eqref{v7:eq:perron-stability}.

\medskip
\noindent
\emph{Convergence in capacity.}
Let again $t_j\to t\in[a,S]$. On a coordinate
ball $B\Subset M$ whose closure is contained
in a holomorphic chart, we choose smooth potentials
$a_0$ and $b$ of $\alpha$ and $\theta$,
respectively, and put $b_*=b+\varphi$.
The functions
\[
    w_j=V_j(t_j)+a_0+t_jb,\qquad
    w=V(t)+a_0+tb
\]
are plurisubharmonic. Choosing $C_0\geq0$
such that $b_*\leq C_0$ on $B$, they have
the common plurisubharmonic lower bound
\[
    \ell=\psi+a_0+S'(b_*-C_0).
\]

By \eqref{eq:stability-upper-limit},
\[
    \limsup_{\substack{j\to\infty\\y\to x}}
    w_j(y)\leq w(x).
\]
We set $W_j=(\sup_{k\geq j} w_k)^*$. The common local upper
bounds and \cite[Chapter~I, Theorem~5.7]{DemaillyCADG}
give a decreasing sequence of plurisubharmonic functions.
Its limit is at most $w(x)$ at each $x$, since we can
choose $y_j\to x$ and $k_j\geq j$ approaching the
regularized suprema and apply the joint upper bound.
The common lower bound $\ell$ rules out a limit identically equal to $-\infty$. Since $w_j\to w$ almost
everywhere, the limit equals $w$ almost everywhere,
hence everywhere by uniqueness of plurisubharmonic
representatives.

For $K\Subset B$ let $E_L=K\cap\{\ell<-L\}$. By
\cite[Theorem~6.10]{BedfordTaylor1982Capacity},
$\capBT(E_L,B)\to0$ as $L\to\infty$.
Off $E_L$ in $K$, the lower bound for $\ell$ and the
separate upper bounds for $\psi$ and $\varphi$ bound
$\psi^-$ and $\varphi^-$ in terms of $K,L$.
Hence \eqref{eq:stability-time-modulus} gives there
\[
   0\leq V_j(t_j)-V(t_j)
      \leq W_j-w+C_{K,L}|t_j-t|,
\]
where $C_{K,L}$ also absorbs $\sup_K|b|$.
By \cite[Theorem~7.2]{BedfordTaylor1982Capacity},
$W_j\downarrow w$ uniformly on $K$ outside a set of
arbitrarily small capacity. For fixed $L$ and
$\varepsilon>0$ the upper limit of the capacities of
$K\cap\{V_j(t_j)>V(t_j)+\varepsilon\}$ is therefore
at most $\capBT(E_L,B)$. Letting $L\to\infty$ gives
zero. Extracting convergent subsequences of times as
before proves uniformity on $[a,S]$.
\end{proof}

\section{Instantaneous Regularization}
\label{sec:smooth-existence}

For a positive closed $(1,1)$-current $T$ with vanishing
Lelong numbers, Theorem~\ref{thm:v14-weak-transfer} gives
the volume measure of $g_T(t)$ whenever
$\mathcal A_\nu\ne\varnothing$. To prove smoothness, we
also need estimates in individual tangent directions.
Under \eqref{eq:intro-density-condition} and either
\ref{cond:intro-exhaustion} or \ref{cond:intro-proper-map},
we use pluricanonical sections to obtain these estimates
for the flows of Lemma~\ref{lem:closed-comparison}
(Propositions~\ref{R12:jet} and~\ref{R12:transfer}). Under
\eqref{eq:intro-reference-geometry} we approximate the
flow by solving a sequence of elliptic equations
in Subsection~\ref{sec:v13-general}.

\subsection{Local metric estimates and heat comparison}
\label{heat:sec:pluribarrier}\label{heat:sec:form}

Let $\nu$ be a smooth positive volume form satisfying
\eqref{eq:intro-density-condition}. We write
$\theta=\theta_\nu$. On an exhaustion $D_j\Subset D_{j+1}$
of $M$, let $g_j(t)$ be smooth solutions of
\eqref{eq:main-flow} for $0<t<S_*$, $0<S_*\leq\infty$.
When $U_j$ solves \eqref{eq:intro-scalar} with background
$\alpha_j+t\theta$ and metric $g_j$, we put
$V_j=U_j-I$ as in \eqref{eq:scalar-normalization}.
Here $\alpha_j$ is a smooth closed real $(1,1)$-form on $D_j$.
With this notation,
\begin{equation}\label{heat:eq:scalar}
\begin{aligned}
    g_j&=\alpha_j+t\theta+\ddbar V_j,\\
    F_j&=\partial_tV_j
        =\log\frac{g_j^n}{t^n\nu},\\
    J_j&=\log\frac{g_j^n}{\nu}
        =F_j+n\log t,\qquad
    H_j^\theta=\tr_{g_j}\theta.
\end{aligned}
\end{equation}
The logarithmic densities $F_j,J_j$ are defined by the
volume ratios even when no global potential is specified.
We put $P_j=\partial_t-\Delta_{g_j(t)}$. For flows
with potentials as above, the identities
\eqref{eq:log-density-evolution} and \eqref{heat:eq:scalar} give
\begin{equation}\label{heat:eq:basic}
\begin{aligned}
    P_jJ_j&=H_j^\theta,\\
    P_jV_j&=F_j-n+tH_j^\theta+\tr_{g_j}\alpha_j.
\end{aligned}
\end{equation}
If $g_j$ is instantaneously complete, then
\eqref{eq:scalar-lower} and \eqref{eq:volume} give
\[
    F_j\geq0,\qquad R_{g_j}\geq-n/t,\qquad \partial_tF_j\leq0.
\]

For the flows constructed in Section~\ref{sec:fixed} and
Lemma~\ref{lem:closed-comparison}, we record a bound for
fixed $j$. We write $h_j$ for the reference metric
($h=Cb_j$ in Section~\ref{sec:fixed}). In the charts
\eqref{eq:fixed-boundary-charts}, their extensions to
submersion coordinates in Lemma~\ref{lem:closed-comparison}
and finitely many interior charts, $h_j\asymp g_{\rm Euc}$
and the coefficients of $h_j$ have bounded derivatives
of every order. For $0<a<S<\infty$, \eqref{eq:fixed-equivalence}
gives $g_j(t)\asymp h_j$ on $[a/2,S]\times D_j$.
With $a/2$ as initial time and $g_{\rm Euc}$ as reference,
\cite[Theorem~1.1 and Corollary~1.2]{ShermanWeinkove2012}
give uniform bounds on the smaller coordinate balls for
the curvature and all spatial derivatives of $g_j$ on $[a,S]$.

In particular, $\log(g_j^n/h_j^n)$ and all its spatial
derivatives are bounded in these coordinates.
By \eqref{eq:fixed-log-volume} or
\eqref{eq:exhaustion-reference-volume}, respectively,
\begin{equation}\label{heat:eq:jgrowth}
 J_j=(d+1)v_j+O_{j,a,S}(1),\qquad
 |dJ_j|_{(h_j)_{\R}}\leq C_{j,a,S}
 \quad\text{on }[a,S]\times D_j.
\end{equation}
Here $d=n$ for strongly pseudoconvex domains and
$d=\dim_\C B$ for inverse images of domains in $B$.
In Section~\ref{sec:fixed}, $v_j=-\log(c_j-\chi)+C_j$.
The remainder in \eqref{heat:eq:jgrowth} has bounded
spatial derivatives of every order in the same charts,
since the change of reference volume adds a function
smooth near $\overline D_j$. The bound on
$|dv_j|_{(h_j)_{\R}}$ gives
$|v_j(x)-v_j(o)|\leq C_j' d_{h_j}(o,x)$
for $o,x$ in the same component of $D_j$.

\begin{lemma}\label{heat:lem:W}
Let $M$ be a connected complex manifold
admitting a complete K\"ahler metric $h$
and a smooth positive volume form $\nu$
satisfying
\[
    \Ric(h)\geq-Kh,\qquad
    \kappa h\leq\theta=\ddbar\log\nu\leq Ch,
\]
for some $K\geq0$ and $C\geq\kappa>0$.

Then the following assertions hold.
\begin{enumerate}[label=\textup{(\alph*)}]
\item For every $b_0>0$, every $x\in M$ and all sufficiently
large integers $m$, every first jet of
$K_M^m$ at $x$ is realized by a global
holomorphic section $\sigma$ satisfying
\[
    \int_M e^{2b_0d_h(x,y)}
       |\sigma(y)|_{k_\nu^m}^2 h^n(y)<\infty
\]
and
\[
    |\sigma(y)|_{k_\nu^m}^2
    \leq C_\sigma e^{-c_\sigma d_h(x,y)}
\]
for some positive constants $C_\sigma$
and $c_\sigma$.

\item For every $o\in M$ and every nonnegative
continuous function $\omega:[0,\infty)
\to[0,\infty)$ satisfying $\omega(r)=o(r)$,
there exists a continuous proper function
$W:M\to[0,\infty)$ such that
\[
    W(x)\geq\omega(d_h(o,x)),
    \qquad \ddbar W\leq\theta
\]
in the sense of currents.
\end{enumerate}
\end{lemma}

\begin{proof}
\emph{Pluricanonical jet interpolation.}
We fix $x\in M$ and $b_0>0$ as in \textup{(a)}.
We work in a holomorphic coordinate ball centered at $x$.
For a positive integer $m$ and a prescribed first jet
(value and first derivatives in a local holomorphic frame),
let $\sigma_0$ be a local holomorphic
section of $K_M^m$ realizing this jet at $x$. Multiplying by a smooth cutoff
$\chi$ supported in the coordinate ball
and equal to one near $x$, we obtain a
smooth global section $\chi\sigma_0$.

Its $\bar\partial$-derivative
\[
    f=\bar\partial(\chi\sigma_0)
\]
is supported away from $x$ and can be
regarded as a $\bar\partial$-closed
$(n,1)$-form with values in $K_M^{m-1}$.
On $K_M^{m-1}$ we use the metric $k_\nu^m k_h^{-1}$
in the notation of Section~\ref{sec:scalar-equations}. By
\eqref{eq:ricci-density} its curvature form satisfies
\[
    m\theta+\Ric(h)\geq(m\kappa-K)h.
\]
With respect to $h$, the induced norm
of a $(n,0)$-form with values in this
bundle agrees with its norm as a
section of $(K_M^m,k_\nu^m)$.

For a smooth cutoff $0\leq\chi_0\leq1$ supported in
the coordinate ball and equal to one near $x$, we put
\[
    \lambda_\varepsilon
    =(n+1)\chi_0\log(|z|^2+\varepsilon^2),
\]
which we extend by zero outside the coordinate ball.
The logarithm is plurisubharmonic and has uniformly
bounded derivatives through order two on the support
of $d\chi_0$. Hence
\[
    \ddbar\lambda_\varepsilon\geq-C_xh
\]
for a constant $C_x$ independent of
$0<\varepsilon\leq1$.

We use the bundle metric
\[
    k_\nu^m k_h^{-1}e^{-\lambda_\varepsilon}
\]
and denote the associated $L^2$ inner
product, with volume $h^n$, by $(\cdot,\cdot)_\varepsilon$.
We take $\bar\partial$ with its maximal distributional
domain and denote its Hilbert space adjoint by
$\bar\partial_\varepsilon^*$.
On bundle-valued $(n,1)$-forms let
$\mathcal D_\varepsilon=\operatorname{Dom}\bar\partial
\cap\operatorname{Dom}\bar\partial_\varepsilon^*$
in this space. We use the Hermitian form
\[
   Q_\varepsilon(v,w)
    =(\bar\partial v,\bar\partial w)_\varepsilon+
     (\bar\partial_\varepsilon^*v,\bar\partial_\varepsilon^*w)_\varepsilon .
\]
We take $m$ so large that $L_m=m\kappa-K-C_x>0$. The curvature
$m\theta+\Ric(h)+\ddbar\lambda_\varepsilon$ dominates
$L_m h$. In an $h$-unitary frame diagonalizing it, the
curvature commutator on $(n,1)$-forms multiplies each
component by the eigenvalue corresponding to its antiholomorphic index.
By completeness and \cite[Chapter~VIII, Theorem~3.2(a)]{DemaillyCADG},
compactly supported smooth forms are dense in
$\mathcal D_\varepsilon$ for the joint graph norm.
Since $h$ is K\"ahler, the torsion term in
\cite[Chapter~VIII, (4.1)--(4.2)]{DemaillyCADG} vanishes.
Thus for $v\in\mathcal D_\varepsilon$,
\begin{equation}\label{eq:pluricanonical-coercivity}
    Q_\varepsilon(v,v)
    \geq L_m\|v\|_\varepsilon^2,
    \qquad L_m=m\kappa-K-C_x.
\end{equation}
By closedness of the two operators and
\eqref{eq:pluricanonical-coercivity},
$v\mapsto Q_\varepsilon(v,v)^{1/2}$ defines a complete
norm equivalent to the joint graph norm.
Since $|(f,w)_\varepsilon|\leq
\|f\|_\varepsilon Q_\varepsilon(w,w)^{1/2}/\sqrt{L_m}$,
the Riesz representation theorem gives a unique
$v_\varepsilon\in\mathcal D_\varepsilon$ such that
\begin{equation}\label{eq:jet-weak}
    Q_\varepsilon(v_\varepsilon,w)=(f,w)_\varepsilon
       \qquad(w\in\mathcal D_\varepsilon).
\end{equation}

Let $P_\varepsilon$ denote the orthogonal projection
in the weighted $L^2$ space of bundle-valued $(n,1)$-forms
onto the kernel of the closed operator $\bar\partial$.
We set
\[
    w_\varepsilon=(I-P_\varepsilon)v_\varepsilon.
\]
Since $\operatorname{Ran}\bar\partial$ from degree $(n,0)$
is contained in $\ker\bar\partial$ in degree $(n,1)$,
we have
\[
    w_\varepsilon\in\operatorname{Dom}
       \bar\partial_\varepsilon^*,
    \qquad
    \bar\partial_\varepsilon^*w_\varepsilon=0.
\]
Moreover, $P_\varepsilon v_\varepsilon\in\ker\bar\partial$,
so $w_\varepsilon\in\operatorname{Dom}\bar\partial$ and
$\bar\partial w_\varepsilon=\bar\partial v_\varepsilon$.
Thus $w_\varepsilon$ belongs to $\mathcal D_\varepsilon$.
Since $\bar\partial f=0$, testing \eqref{eq:jet-weak} with
$w_\varepsilon$ gives
\[
    \|\bar\partial v_\varepsilon\|_\varepsilon^2
    =Q_\varepsilon(v_\varepsilon,w_\varepsilon)
    =(f,w_\varepsilon)_\varepsilon=0.
\]

We set
\[
    u_\varepsilon=\bar\partial_\varepsilon^*v_\varepsilon.
\]
Then \eqref{eq:jet-weak} becomes
\[
    (u_\varepsilon,\bar\partial_\varepsilon^*w)_\varepsilon
    =(f,w)_\varepsilon.
\]
Taking smooth compactly supported test forms $w$ proves
$\bar\partial u_\varepsilon=f$ in the sense of distributions.

For $b\geq b_0$ and $R>0$ we set
\[
    \ell_R(y)=b\min\{d_h(x,y),R\}.
\]
Let $\rho$ be a bounded real-valued Lipschitz function
on $M$. By Rademacher's theorem, $\bar\partial\rho$
is defined almost everywhere and
$|\bar\partial\rho|_h\in L^\infty(M)$.
We denote exterior multiplication by $\bar\partial\rho$
by $A_\rho$ and its pointwise adjoint by $A_\rho^*$.

For $v\in\mathcal D_\varepsilon$, we claim that
$\rho v\in\mathcal D_\varepsilon$ and
\begin{equation}\label{eq:jet-product-rules}
\begin{aligned}
    \bar\partial(\rho v)
        &=\rho\bar\partial v+A_\rho v,\\
    \bar\partial_\varepsilon^*(\rho v)
        &=\rho\bar\partial_\varepsilon^*v-A_\rho^*v.
\end{aligned}
\end{equation}
Indeed, by
\cite[Chapter~VIII, Theorem~3.2(a)]{DemaillyCADG},
there exist smooth compactly supported forms $v_k$
such that
\[
\begin{aligned}
    v_k&\longrightarrow v,\\
    \bar\partial v_k&\longrightarrow\bar\partial v,\\
    \bar\partial_\varepsilon^*v_k
        &\longrightarrow\bar\partial_\varepsilon^*v
\end{aligned}
\]
in the respective weighted $L^2$ spaces.
Since $\rho\in W^{1,\infty}_{\rm loc}(M)$,
distributional differentiation gives
\[
    \bar\partial(\rho v_k)
    =\rho\bar\partial v_k+A_\rho v_k.
\]
Both sides converge in the sense of distributions,
and the right-hand side converges in weighted $L^2$.
This proves the first identity in
\eqref{eq:jet-product-rules}.

The same argument in degree $(n,0)$ gives
\[
    \bar\partial(\rho u)
    =\rho\bar\partial u+A_\rho u
    \qquad
    (u\in\operatorname{Dom}\bar\partial).
\]
Consequently,
\[
\begin{aligned}
    (\bar\partial u,\rho v)_\varepsilon
    &=(\bar\partial(\rho u),v)_\varepsilon
       -(A_\rho u,v)_\varepsilon\\
    &=(u,\rho\bar\partial_\varepsilon^*v
              -A_\rho^*v)_\varepsilon.
\end{aligned}
\]
The definition of the Hilbert space adjoint gives
the second identity in \eqref{eq:jet-product-rules}.

In a unitary frame, we have
\[
    |A_\rho v|^2+|A_\rho^*v|^2
    =|\bar\partial\rho|_h^2|v|^2.
\]
Expanding both terms in
\[
    Q_\varepsilon(\rho v,\rho v)
    -\operatorname{Re}Q_\varepsilon(v,\rho^2v)
\]
using \eqref{eq:jet-product-rules}, the mixed terms
cancel. Taking $\rho=e^{\ell_R}$ and
$v=v_\varepsilon$, we obtain
\begin{equation}\label{eq:pluricanonical-weighted}
\begin{aligned}
    Q_\varepsilon(e^{\ell_R}v_\varepsilon,
                  e^{\ell_R}v_\varepsilon)
    ={}&\operatorname{Re}
         Q_\varepsilon(v_\varepsilon,
                         e^{2\ell_R}v_\varepsilon)\\
       &+\big\|
          |\bar\partial\ell_R|_h
          e^{\ell_R}v_\varepsilon
         \big\|_\varepsilon^2.
\end{aligned}
\end{equation}
The corresponding identity on scalar forms appears in
\cite[Lemmas~3.1--3.2, (54) and (56)]{BergerDallAraSon2020}.

Since $\ell_R$ is $b$-Lipschitz, \eqref{eq:real-complex-factors}
gives $|\bar\partial\ell_R|_h\leq b/\sqrt{2}\leq b$ almost
everywhere. By \eqref{eq:pluricanonical-coercivity},
\eqref{eq:jet-weak} with $w=e^{2\ell_R}v_\varepsilon$ and
\eqref{eq:pluricanonical-weighted},
\[
\begin{aligned}
    (L_m-b^2)
    \|e^{\ell_R}v_\varepsilon\|_\varepsilon^2
    &\leq
    \operatorname{Re}
    (f,e^{2\ell_R}v_\varepsilon)_\varepsilon\\
    &\leq
    \|e^{\ell_R}f\|_\varepsilon
    \|e^{\ell_R}v_\varepsilon\|_\varepsilon.
\end{aligned}
\]
For sufficiently large $m$, we have
$L_m>b^2$. Since $f$ has compact
support away from $x$,
$\|e^{\ell_R}f\|_\varepsilon$ is bounded
independently of $R$ and $\varepsilon$.

It follows that both
$\|e^{\ell_R}v_\varepsilon\|_\varepsilon$
and
$Q_\varepsilon(e^{\ell_R}v_\varepsilon,
e^{\ell_R}v_\varepsilon)$
are uniformly bounded.
The product rule for
$\bar\partial_\varepsilon^*$ then gives
\[
    \|e^{\ell_R}u_\varepsilon\|_\varepsilon
    \leq C.
\]
Letting $R\to\infty$ by monotone convergence gives
\[
    \int_M e^{2bd_h(x,y)}
    |u_\varepsilon(y)|_{k_\nu^m}^2
    e^{-\lambda_\varepsilon(y)}h^n(y)
    \leq C.
\]
Since $\lambda_\varepsilon$ is uniformly bounded above,
the $u_\varepsilon$ are bounded in the fixed space
$L^2(M,K_M^m;k_\nu^m,h^n)$.
Passing to a weakly convergent subsequence, we obtain
a section $u$ satisfying $\bar\partial u=f$
distributionally on $M$.

Let $\lambda_0=(n+1)\chi_0\log|z|^2$ off $x$, extended
by zero outside the chart. On each compact subset of
$M\setminus\{x\}$ the multipliers
$e^{bd_h(x,\cdot)-\lambda_\varepsilon/2}$ converge
uniformly to the multiplier with $\varepsilon=0$.
Thus the products with $u_\varepsilon$ converge weakly
there to the corresponding product with $u$.
Lower semicontinuity of the norm and exhaustion of
$M\setminus\{x\}$ give the same integral bound with the
limiting weight. Since $\lambda_0$ is bounded above,
\[
    \int_M e^{2bd_h(x,y)}
    |u(y)|_{k_\nu^m}^2h^n(y)<\infty.
\]
Moreover, on a sufficiently small coordinate ball
centered at $x$,
\[
    \int |u|_{k_\nu^m}^2
         |z|^{-2(n+1)}h^n<\infty.
\]

Since $f=0$ near $x$, the coefficient of $u$ in a local
holomorphic frame has holomorphic mollifications there.
Their $L^2_{\rm loc}$ convergence implies locally uniform
convergence by the mean-value inequality. Hence $u$ has
a holomorphic representative near $x$. If the first
nonzero homogeneous term of its coefficient has degree
$k$, the spherical mean of the squared modulus is
comparable to $r^{2k}$ for small $r>0$. Thus
\[
    \int_0^\delta
       r^{2k+2n-1-2(n+1)}\,dr
    =\int_0^\delta r^{2k-3}\,dr<\infty.
\]
Hence $k\geq2$, so in all cases the first jet of $u$
at $x$ vanishes. Since $\bar\partial u=f=\bar\partial(\chi\sigma_0)$,
the same local mollification argument shows that
\[
    \sigma=\chi\sigma_0-u
\]
is a global holomorphic section realizing
the prescribed first jet and satisfying
\begin{equation}\label{eq:pluricanonical-decay}
    \int_M e^{2bd_h(x,y)}
           |\sigma(y)|_{k_\nu^m}^2\,h^n(y)
    <\infty.
\end{equation}

For $q=|\sigma|_{k_\nu^m}^2$, we have
$\ii\Theta(k_\nu^m)=m\theta\le mCh$. Thus
\eqref{eq:section-norm-lap} gives $\Delta_{h_{\R}}q\ge-2mnCq$.
By \eqref{eq:local-section-mean} with $r=1$,
\[
 q(y)\le\frac{C_m}{\Vol_h B_h(y,1)}
           \int_{B_h(y,1)}q\,dV_h,
 \qquad dV_h=\frac{h^n}{n!},
\]
where $C_m$ is independent of $y$.
For $r=d_h(x,y)$, the volume comparison theorem
\cite[Theorem~11.19]{LeeRiemannian2018} at $y$ and the inclusion $B_h(x,1)\subset B_h(y,r+1)$ give
\[
    \operatorname{Vol}_h B_h(y,1)
    \geq \operatorname{Vol}_h B_h(x,1)
       \frac{V_c(1)}{V_c(r+1)},
    \qquad c=-K/(2n-1),
\]
where $V_c$ is the real $2n$-dimensional model ball
volume at curvature $c$. The derivative $V_c'(s)$ is a constant
multiple of $s^{2n-1}$ if $c=0$ and
$\sinh(\sqrt{-c}\,s)^{2n-1}$ otherwise. Thus for some
$\beta>0$ depending only on $n,K$ and some $c_x>0$,
\[
    \operatorname{Vol}_h B_h(y,1)
    \geq c_x e^{-\beta d_h(x,y)}.
\]
Since $d_h(x,z)\geq r-1$ on $B_h(y,1)$,
\eqref{eq:pluricanonical-decay} gives
\[
    q(y)\leq C_\sigma e^{-(2b-\beta)r}.
\]
Choosing $b\geq b_0$ with $2b>\beta$, and then $m$ so
large that $L_m>b^2$, proves \textup{(a)}.

\medskip
\noindent
\emph{Construction of the proper function.}
By \textup{(a)}, the sets on which the resulting
pluricanonical sections are nonzero cover $M$. Second
countability gives a countable subcover, with sections
$\sigma_i\in H^0(M,K_M^{m_i})$. We write $r=d_h(o,\cdot)$.
Replacing $\omega(s)$ by $\max\{\omega(s),\sqrt{1+s}\}$
preserves $\omega(s)=o(s)$ and ensures
$\lim_{s\to\infty}\omega(s)=\infty$.

For each $i$, part \textup{(a)} and the triangle
inequality bound $|\sigma_i|_{k_\nu^{m_i}}^{2/m_i}$
by $C_i e^{-a_i r}$ for some $a_i>0$. Since
$\omega(r)=o(r)$, the product of this bound with
$e^{\omega(r)}$ is bounded. Thus we may choose $c_i>0$
so that
\[
    c_i|\sigma_i|_{k_\nu^{m_i}}^{2/m_i}
    \leq 2^{-i}e^{-\omega(r)}.
\]
The series
\[
    S=\sum_i
    c_i|\sigma_i|_{k_\nu^{m_i}}^{2/m_i}
\]
converges uniformly to a strictly
positive continuous function satisfying
$S\leq e^{-\omega(r)}$.

In a local holomorphic frame $e$ of $K_M$
with squared norm $e^{-\varphi}$, we write
$\sigma_i=f_i e^{\otimes m_i}$.
Then
\[
    \log S+\varphi
    =\log\left(\sum_i c_i|f_i|^{2/m_i}\right)
\]
is plurisubharmonic. For finite sums this follows by
convexity and coordinatewise monotonicity of
$(s_i)\mapsto\log\sum_i c_i e^{s_i}$ applied to
$m_i^{-1}\log(|f_i|^2+\delta)$ and then
$\delta\downarrow0$. Near each point one summand is
bounded below by a positive constant, so the logarithms of the partial
sums converge locally uniformly once that term is included.

Setting $W=-\log S$, we obtain
\[
    W\geq\omega(r),\qquad
    \ddbar W\leq\ddbar\varphi=\theta.
\]
By Hopf--Rinow
\cite[Theorem~6.19 and Corollary~6.21]{LeeRiemannian2018},
each closed $h$-ball centered at $o$ is the image under
$\exp_o$ of a compact ball in $T_oM$. Since
$\lim_{r\to\infty}\omega(r)=\infty$, every sublevel set
of $W$ is a closed subset of such a ball. Thus $W$ is proper.
\end{proof}

Ratios of the sections in Lemma~\ref{heat:lem:W}\textup{(a)}
give local coordinates. A factor vanishing at their common
zeros will allow us to apply Lemma~\ref{lem:max}\textup{(ii)}
on each component of $D_j$.

\begin{lemma}\label{lem:projective-local}
Let $h,\nu,\theta$ satisfy the hypotheses
of Lemma~\ref{heat:lem:W}, and suppose
that $\theta^n\geq\nu$.
Let $\{D_j\}$ be an exhaustion of an
open subset $Y\subset M$, and let $g_j(t)$
be smooth instantaneously complete solutions of
\eqref{eq:main-flow} on $(0,S_*)\times D_j$,
where $0<S_*\leq\infty$.

For every $E\Subset Y$, there exist
constants $A_E,C_E>0$, independent of
$j$, such that for all sufficiently
large $j$,
\begin{equation}\label{eq:projective-trace}
    \tr_{g_j}h
    \leq \frac{C_E}{t}e^{A_EF_j}
    \qquad\text{on }(0,S_*)\times E,
\end{equation}
where $F_j=\log(g_j^n/(t^n\nu))$ as in \eqref{heat:eq:scalar}.
\end{lemma}

\begin{proof}
We fix $x\in Y$ and local coordinates centered at $x$.
By Lemma~\ref{heat:lem:W}\textup{(a)}, for a common $m$
there are sections $\sigma_0,\ldots,\sigma_n$ of $K_M^m$
on $M$ whose coefficients in a local holomorphic frame
have the same first jets at $x$ as $1,z^1,\ldots,z^n$.
We put
\[
    S=\sum_{i=0}^n|\sigma_i|_{k_\nu^m}^2.
\]
By the decay in Lemma~\ref{heat:lem:W}\textup{(a)},
we may multiply the sections by a common positive
constant so that $S\leq1$ on $M$. This leaves the ratios
$\sigma_i/\sigma_0$ unchanged near $x$.

On $\{S>0\}$ we consider the holomorphic map
\[
    f=[\sigma_0:\cdots:\sigma_n]:
    \{S>0\}\longrightarrow\mathbb P^n.
\]
The first jet condition implies that
$f$ is a local biholomorphism near $x$.
Let $\omega_{\rm FS}$ be the
Fubini--Study metric with local
potential $\log(1+|z|^2)$. We set
\[
    B_f=f^*\omega_{\rm FS},\qquad
    H_f=\tr_{g_j}B_f.
\]
By the local formula for $k_\nu$ in Section~\ref{sec:scalar-equations},
\[
    \ddbar\log S=B_f-m\theta.
\]

Since $\omega_{\rm FS}$ has constant
holomorphic sectional curvature $2$,
Proposition~\ref{prop:parabolic-schwarz} gives
\[
    P_j\log H_f\leq2H_f
\]
where $H_f>0$.

We set
\[
    Q=S^3e^{-3mF_j}H_f.
\]
In a local holomorphic frame $e$ of $K_M$ with
$|e|_{k_\nu}^2=e^{-\varphi}$, we write
$\sigma_i=f_i e^{\otimes m}$ and
$S_{\rm loc}=\sum_i|f_i|^2$. Then
\[
    S=e^{-m\varphi}S_{\rm loc}
\]
and, on $\{S>0\}$,
\[
    S^3B_f
    =e^{-3m\varphi}
    \left(
        S_{\rm loc}^2\ddbar S_{\rm loc}
        -S_{\rm loc}\ii\partial S_{\rm loc}
                          \wedge\bar\partial S_{\rm loc}
    \right).
\]
Consequently, $Q$ extends by zero to a smooth
nonnegative function on $D_j$ for every $0<t<S_*$.

By \eqref{eq:volume} and \eqref{eq:parabolic-product-chain}, we obtain on $\{Q>0\}$
\[
\begin{aligned}
    P_j\log Q
    &\leq 2H_f
      +3(m\tr_{g_j}\theta-H_f)
      -3m\left(\tr_{g_j}\theta-\frac nt\right)\\
    &=\frac{3mn}{t}-H_f.
\end{aligned}
\]
Since $S\leq1$ and $F_j\geq0$, we have $Q\leq H_f$.
Therefore,
\[
\begin{aligned}
    P_jQ
    &=QP_j\log Q-\frac{|\partial Q|_{g_j}^2}{Q}\\
    &\leq\frac{3mn}{t}Q-Q^2.
\end{aligned}
\]
On each component of $D_j$, Lemma~\ref{lem:max}\textup{(ii)}
applies on $[\varepsilon,S']\Subset(0,S_*)$ with
$Z=0$, $e=0$, $a=3mn$ and $d=1$ in
\eqref{eq:quadratic-differential-inequality}.
Thus \eqref{eq:maximum-global} gives
\[
    (t-\varepsilon)Q\leq1+3mn.
\]
Letting $\varepsilon\downarrow0$, we conclude that
\begin{equation}\label{eq:projective-weighted-trace}
    Q=S^3e^{-3mF_j}H_f\leq\frac{1+3mn}{t}.
\end{equation}

On a sufficiently small fixed
neighborhood of $x$, there exist
constants $c_x,c'_x>0$ such that
$S\geq c_x$ and $B_f\geq c'_x h$.
Thus
\[
    \tr_{g_j}h
    \leq\frac{C_x}{t}e^{3mF_j}
\]
on this neighborhood for all sufficiently
large $j$. For a finite cover of $\overline E$ by such
neighborhoods with centers $x_i$ and powers $m_i$,
\eqref{eq:projective-trace} follows with
$A_E=\max_i 3m_i$ and $C_E=\max_i C_{x_i}$, since
$F_j\geq0$.
\end{proof}

We next combine a bound for $\tr_{g_j}b$ with local
integral estimates for $V_j$ and $e^{F_j}$.

\begin{lemma}\label{lem:local-ellipticity}
Let $U_j$ be smooth solutions of \eqref{eq:intro-scalar}
with backgrounds $\alpha_j+t\theta$ and K\"ahler
metrics $g_j$ as in \eqref{heat:eq:scalar}
on $(0,S_*)\times D_j$, where $\alpha_j\to\alpha$
in $C^\infty_{\rm loc}(M)$. We use $V_j,F_j$ from
\eqref{heat:eq:scalar}. Suppose $F_j\geq0$ and
$\partial_tF_j\leq0$. Assume that for every compact
$E\subset M$ and $0<a<S<S_*$ the following bounds hold
on $[a,S]\times E$ uniformly for all sufficiently large $j$.
\begin{enumerate}[label=\textup{(\roman*)}]
\item
\[
    \sup_{t\in[a,S]}
        \|V_j(t)\|_{L^1(E,\nu)}
    \leq C_{E,a,S}.
\]

\item For every $1\leq p<\infty$,
\[
    \sup_{t\in[a,S]}
        \|e^{F_j(t)}\|_{L^p(E,\nu)}
    \leq C_{E,a,S,p}.
\]

\item For some fixed smooth positive
Hermitian form $b$ on a neighborhood of
$E$,
\[
    \tr_{g_j}b\leq C(1+e^{F_j})^A
\]
for constants $C,A>0$.
\end{enumerate}

Then every subsequence of $(U_j,g_j)$ admits a further
subsequence converging in
$C^\infty_{\rm loc}((0,S_*)\times M)$ to a pair
$(U,g)$ with $g(t)=\alpha+t\theta+\ddbar U(t)>0$
for $0<t<S_*$.
If $U_j$ converges in $L^1_{\rm loc}$ in space-time,
or in $L^1_{\rm loc}$ in space at each positive time,
then $U_j$ converges smoothly locally for positive time
to the smooth representative of that limit, and $g_j$
also converges smoothly locally.
\end{lemma}

\begin{proof}
By \eqref{eq:matrix-trace-control} and assumption
\textup{(iii)}, we have
\[
\begin{aligned}
    \tr_b g_j
    &\leq n\frac{g_j^n}{b^n}
                (\tr_{g_j}b)^{n-1}\\
    &\leq C t^n\frac{\nu}{b^n}
        e^{F_j}(1+e^{F_j})^{A(n-1)}\\
    &\leq C'e^{(1+A(n-1))F_j}
\end{aligned}
\]
on each compact positive-time cylinder, where we used
$F_j\geq0$ in the last inequality.
For each $1<p<\infty$, assumption \textup{(ii)}
with exponent $p(1+A(n-1))$ therefore gives
\[
 \sup_{a\leq t\leq S}
       \|\tr_b g_j(t)\|_{L^p(E,\nu)}\leq C_{E,a,S,p}
\]
for every compact $E\subset M$, $0<a<S<S_*$ and all
sufficiently large $j$.

Let $D'\Subset D$ be coordinate balls with $\overline D$
in a chart. We fix $0<a_0<a_1<a<S<S_*$. Using this trace bound
on $[a_0,S]\times\overline D$, assumption \textup{(i)}
and the smooth local convergence of $\alpha_j$,
we apply \eqref{eq:local-poisson-control} with
$P=V_j(t)$ and $\beta=\alpha_j+t\theta$. Thus
\[
    \sup_{t\in[a_0,S]}
    \|V_j(t)\|_{W^{2,p}(D')}\leq C_p.
\]
For $p>2n$, \eqref{eq:local-poisson-embedding} gives
$\sup_{a_0\leq t\leq S}\|V_j(t)\|_{C^{1,\gamma}(D')}\leq C$
with $\gamma=1-2n/p$.

Since $\partial_tF_j\leq0$, the function $V_j$
is concave in time. Consequently,
\[
    0\leq F_j(t)
    \leq\frac{V_j(t)-V_j(a_0)}{t-a_0}
    \leq\frac{2C}{a_1-a_0},
    \qquad a_1\leq t\leq S.
\]
Assumption \textup{(iii)} and \eqref{heat:eq:scalar}
now give
\[
    \tr_{g_j}b\leq C,
    \qquad
    C^{-1}\leq\frac{g_j^n}{b^n}\leq C
\]
on $[a_1,S]\times D'$. Hence
\eqref{eq:matrix-trace-control} implies
\[
    C^{-1}b\leq g_j(t)\leq Cb.
\]

Applying the interior estimates 
\cite[Corollary~1.2]{ShermanWeinkove2012}
after translating $a_1$ to zero, with the Euclidean metric as
the fixed local reference metric, gives uniform bounds
for all spatial derivatives of $g_j$ on smaller
coordinate balls for $a\leq t\leq S$.
Successive differentiation of \eqref{eq:main-flow} in
coordinates gives the time and mixed derivative bounds,
since $g_j^{-1}$ is uniformly bounded.

Finally, the identities
\[
    \Delta_{\R^{2n}}U_j
    =4\tr_{g_{\mathrm{Euc}}}
        (g_j-\alpha_j-t\theta),
    \qquad
    \partial_tU_j=\log\frac{g_j^n}{\nu},
\]
give the corresponding estimates for $U_j$. Indeed,
for each spatial multi-index $\eta$, the first identity
bounds $\Delta_{\R^{2n}}D^\eta U_j$ in $L^p$ on smaller
balls. Starting with the $L^1$ bound for $U_j=V_j+I$,
we apply \eqref{eq:interior-scalar-poisson} to $D^\eta U_j$
in order of increasing $|\eta|$, shrinking the balls at
each step. The estimate at the preceding order supplies
the required $L^1$ bound. By \eqref{eq:local-poisson-embedding}
we obtain all spatial derivative bounds.
The second identity gives all derivatives involving time.
Arzel\`a--Ascoli and a diagonal argument on a compact
exhaustion give smooth local convergence along a subsequence.
The lower bound for $g_j$ passes to the limit. Under either
$L^1_{\rm loc}$ convergence hypothesis, any two smooth
limits of $U_j$ agree almost everywhere and hence everywhere.
The identity $g_j=\alpha_j+t\theta+\ddbar U_j$ then gives
uniqueness of the metric limit and convergence of the full
sequence.
\end{proof}

We now use the inequality $\ddbar W\leq\theta_\nu$ to
compare subsolutions of \eqref{eq:heat-equation} with
a function determined by $W$ and the evolving volume.

\begin{proposition}\label{prop:heat-proper-barrier}
Let $g(s)$ be a smooth solution of \eqref{eq:main-flow} on $[a,S]\times M$,
where $0<a<S$, and let $\nu$ be a smooth positive volume form.
Suppose that $g(s)^n\geq s^n\nu$ and that there exists a nonnegative
continuous function $W$ satisfying $\ddbar W\leq\theta_\nu$
in the sense of currents. We set
\[
    \Xi(s,x)=1+W(x)+\log\frac{g(s,x)^n}{a^n\nu(x)}.
\]
If $\Omega\Subset M$ is a smoothly bounded domain and
$\inf_{\partial\Omega}(1+W)\geq N>0$, then
\begin{equation}\label{eq:heat-exit-bound}
    1-P^\Omega_{a,s}1(x)\leq\frac{\Xi(s,x)}{N},
    \qquad x\in\Omega,\quad a<s\leq S.
\end{equation}
This estimate only requires the data on a neighborhood of
$\overline\Omega$. If $W$ is proper on $M$, then the minimal heat
evolution is conservative.

For $W$ satisfying the stated current inequality,
let $z$ be an upper semicontinuous
viscosity subsolution of \eqref{eq:heat-equation} for
$g(s)$ on $(a,S]\times M$, with the terminal convention
of Section~\ref{sec:minimal-heat}. If
\begin{equation}\label{eq:heat-relative-growth}
\begin{aligned}
   &\limsup_{\substack{s\downarrow a\\y\to x}}z(s,y)
      \leq0\quad(x\in M),\\
   &\sup_{a<s\leq S}\frac{z_+(s,x)}{1+W(x)}
      \longrightarrow0\quad(x\to\infty),
\end{aligned}
\end{equation}
then $z\leq0$.
\end{proposition}

\begin{proof}
We set $P=\partial_s-\Delta_g$ and
\[
    L=\log\frac{g^n}{a^n\nu}.
\]
We claim that $\Xi$ is a viscosity supersolution
of \eqref{eq:heat-equation} on $(a,S]\times M$.
If $q$ touches $\Xi$ from below at $(s_0,x_0)$, then
$s\mapsto(q-L-1)(s,x_0)$ has a local maximum at $s_0$
because it lies below the constant $W(x_0)$ with
equality there. Consequently, at $(s_0,x_0)$,
\[
 \partial_s(q-L)=0\quad(s_0<S),\qquad
 \partial_s(q-L)\geq0\quad(s_0=S),
\]
where the derivative at $S$ is taken from the left.
For a local potential $\rho$ of $\theta_\nu$, the
continuous function $\rho-W$ is plurisubharmonic,
since its spatial mollifications are plurisubharmonic
and converge locally uniformly. At $s=s_0$ it has upper test $\rho-q+L+1$.
Thus \eqref{eq:psh-upper-hessian} gives
$\ddbar(q-L)\leq\theta_\nu$. By
\eqref{eq:log-density-evolution},
\[
    Pq\geq PL-\tr_g\theta_\nu=0.
\]
Moreover, the volume lower bound gives
\[
    \Xi\geq1+W.
\]

By \eqref{eq:heat-uniform-bound}, \eqref{eq:heat-continuous-trace}
and the boundary estimate following \eqref{eq:heat-conservative},
$u(s,x)=1-P^\Omega_{a,s}1(x)$ satisfies $Pu=0$, $0\leq u\leq1$
and
\[
 \lim_{\substack{s\downarrow a\\y\to x}}u(s,y)=0
     \quad(x\in\Omega),\qquad
 \lim_{\substack{s\to t\\y\to x}}u(s,y)=1
     \quad(a<t\leq S,\ x\in\partial\Omega),
\]
with $(s,y)\in(a,S]\times\Omega$. At $\{a\}\times\partial\Omega$
we have $\limsup u\leq1$ and $\Xi\geq1+W\geq N$.
Thus $u-\Xi/N$ has nonpositive upper limit on the
parabolic boundary. If $m=\sup(u-\delta(s-a)-\Xi/N)>0$
for some $\delta>0$, this supremum is attained in
$(a,S]\times\Omega$. There $N(u-\delta(s-a)-m)$ touches
$\Xi$ from below and
\[
    P\bigl[N(u-\delta(s-a)-m)\bigr]=-N\delta<0,
\]
contrary to the supersolution inequality for
\eqref{eq:heat-equation}. Letting $\delta\downarrow0$
gives \eqref{eq:heat-exit-bound}.

If $W$ is proper and $M$ is noncompact, we choose a smooth
exhaustion $\Omega_j$ with $\{W\leq j\}\subset\Omega_j$.
By \eqref{eq:heat-exit-bound} with $N=j+1$ and
\eqref{eq:minimal-heat-evolution}, $P^{\min}_{a,s}1=1$.
The same argument with any initial time in $[a,S)$ gives
\eqref{eq:heat-conservative} on $[a,S]$. On compact $M$
the constant solution gives this identity.

For $\varepsilon,\delta>0$ we put
$H=\varepsilon\Xi+\delta(s-a)$. If $\sup(z-H)>0$,
then \eqref{eq:heat-relative-growth} and $\Xi\geq1+W$
imply that the supremum is attained at some
$(s_0,x_0)\in(a,S]\times M$. In local coordinates let
\[
    \eta(s,x)=|x-x_0|^4+(s-s_0)^2.
\]
We choose a small closed cylinder about $(s_0,x_0)$,
with upper time endpoint $S$ if $s_0=S$, on which
$|P\eta|\leq\delta/2$. This is possible since
$P\eta(s_0,x_0)=0$. On this cylinder $z-H-\eta$
has a strict maximum at $(s_0,x_0)$.

With $\ddbar\rho=\theta_\nu$ on a larger coordinate ball
and a spatial mollifier $\chi_k$, we set
\[
 W_k=\rho-(\rho-W)*\chi_k,\qquad
 H_k=\varepsilon(1+W_k+L)+\delta(s-a).
\]
Since $\rho-W$ is continuous and plurisubharmonic,
$W_k\to W$ uniformly and $\ddbar W_k\leq\theta_\nu$.
By \eqref{eq:log-density-evolution},
\[
 P(H_k+\eta)=\varepsilon\tr_g(\theta_\nu-\ddbar W_k)
              +\delta+P\eta\geq\delta/2.
\]
Let $m_k=\max(z-H_k-\eta)$ on the cylinder.
Upper semicontinuity, uniform convergence and strictness
give $(s_k,x_k)\to(s_0,x_0)$ for any choice of maximizers.
For large $k$ these points are interior relative to
$(a,S]\times M$. Thus $H_k+\eta+m_k$ touches $z$ from
above there, contradicting the subsolution inequality
for \eqref{eq:heat-equation}, also when $s_k=S$.
It follows that $z\leq\varepsilon\Xi+\delta(s-a)$
for all $\varepsilon,\delta>0$, whence $z\leq0$.
\end{proof}

With the complete reference metric of Lemma~\ref{heat:lem:W},
we can impose the growth condition directly in its distance.

\begin{proposition}\label{heat:thm:linear}
Let $h,\nu,\theta$ satisfy the hypotheses of
Lemma~\ref{heat:lem:W}. If $g(s)$ is a smooth solution
of \eqref{eq:main-flow} on
$[a,S]\times M$, where $0<a<S$, and $g(s)^n\geq s^n\nu$, then
the minimal heat evolution is conservative.

Moreover, if $z$ is an upper semicontinuous viscosity
subsolution of \eqref{eq:heat-equation} on $(a,S]\times M$
and, for a fixed $o\in M$,
\[
   \limsup_{\substack{s\downarrow a\\y\to x}}z(s,y)
       \leq0\quad(x\in M),\qquad
   \sup_{a<s\leq S}z_+(s,x)=o(d_h(o,x))
        \quad(x\to\infty),
\]
then $z\leq0$.
\end{proposition}

\begin{proof}
Lemma~\ref{heat:lem:W}\textup{(b)} with $\omega=0$
and Proposition~\ref{prop:heat-proper-barrier} give
conservativity. Writing $r(x)=d_h(o,x)$, we set
\[
 b(k)=\sup\bigl(\{0\}\cup
   \{z_+(s,x):a<s\leq S,\ |r(x)-k|\leq1\}\bigr)
 \qquad(k=0,1,\ldots).
\]
Compactness of closed balls, upper semicontinuity and
the initial inequality give $b(k)<\infty$, and the
growth assumption gives $b(k)=o(k)$. We extend $b$ by
linear interpolation. If $k\leq r(x)\leq k+1$, then
$z_+(s,x)\leq\min\{b(k),b(k+1)\}\leq b(r(x))$.
For $\omega(r)=\sqrt{(1+r)(1+b(r))}$ we have
\[
 \omega(r)=o(r),\qquad
 \frac{b(r)}{1+\omega(r)}
 \leq\sqrt{\frac{1+b(r)}{1+r}}\longrightarrow0
 \quad(r\to\infty).
\]
Lemma~\ref{heat:lem:W}\textup{(b)} gives a proper function
$W\geq\omega(d_h(o,\cdot))$. Thus $z$ satisfies
\eqref{eq:heat-relative-growth}, and Proposition~\ref{prop:heat-proper-barrier}
gives $z\leq0$.
\end{proof}

For later use, suppose the hypotheses of
\eqref{eq:heat-exit-bound} hold on domains $\Omega_j$
for $g_j$ with the same $W,\nu$ and
$N_j=\inf_{\partial\Omega_j}(1+W)$. If $E\Subset M$
is contained in $\Omega_j$ for all sufficiently large $j$
and $\log(g_j^n/\nu)$ is uniformly bounded above on
$[a,S]\times E$, then
\[
 1-P^{\Omega_j}_{a,s}1(x)\leq C_{E,a,S}/N_j
 \qquad(a<s\leq S,\ x\in E).
\]
Here the heat evolution on $\Omega_j$ is taken with respect to
$g_j$. The required upper bound holds, in particular, under
smooth local convergence near $[a,S]\times\overline E$.

\subsection{Approximation by complete flows on exhaustion domains}

We work on strongly pseudoconvex domains or on their inverse
images under a proper holomorphic map that is a submersion over
a neighborhood of each boundary in the base. The first two
estimates of Lemma~\ref{lem:local-ellipticity} will hold on every
compact positive-time cylinder. We obtain smooth convergence if, in addition,
$\tr_{g_j}b$ satisfies \textup{(iii)} of that lemma.

\begin{lemma}\label{lem:closed-comparison}
Let $\nu$ be a smooth positive volume form
on $M$ satisfying
\[
    \theta=\ddbar\log\nu>0,\qquad
    \theta^n\geq\nu.
\]
Suppose that $M$ satisfies either
condition~\ref{cond:intro-exhaustion} or
condition~\ref{cond:intro-proper-map}.

For every positive closed $(1,1)$-current
$T=\alpha+\ddbar\psi$ with vanishing
Lelong numbers, there exist an exhaustion
$\{D_j\}$ of $M$, positive numbers
$\varepsilon_j\downarrow0$, and smooth
instantaneously complete K\"ahler--Ricci
flows
\[
    g_j(t)=\alpha+(t+\varepsilon_j)\theta
                    +\ddbar U_j(t)
\]
on $(0,\infty)\times D_j$, satisfying
\begin{equation}\label{eq:exhausted-flow}
    \partial_t U_j=\log(g_j^n/\nu).
\end{equation}
For each $j$ there is a function $\psi_j$ smooth on a
neighborhood of $\overline D_j$ such that
\[
    U_j(t)\longrightarrow\psi_j
    \quad\text{locally uniformly on }D_j\quad(t\downarrow0).
\]
For every $i$ and $x\in D_i$ we have
$\psi_j(x)\downarrow\psi(x)$ as $j\to\infty$, $j\geq i$.

The potentials $U_j$ satisfy
\[
    U_{j+1}\leq U_j
    \qquad\text{on }(0,\infty)\times D_j
\]
and for each $t>0$ decrease pointwise to the greatest
admissible viscosity subsolution $U$ of \eqref{v5:eq:perron}
with initial potential $\psi$ (Theorem~\ref{v5:thm:perron}).

Writing $V_j=U_j-I$ and
$F_j=\partial_tV_j$, we have
$F_j\geq0$ and $\partial_tF_j\leq0$.
Moreover, for every $E\Subset M$,
$0<a<S<\infty$ and $1\leq p<\infty$,
\[
\begin{aligned}
    \sup_{t\in[a,S]}
        \|V_j(t)\|_{L^1(E,\nu)}&\leq C,\\
    \sup_{t\in[a,S]}
        \|e^{F_j(t)}\|_{L^p(E,\nu)}&\leq C_p
\end{aligned}
\]
for all sufficiently large $j$, with
constants independent of $j$.

If assumption \textup{(iii)} of
Lemma~\ref{lem:local-ellipticity} also
holds, then $g_T(t)$
is smooth and strictly positive, and
\[
    U_j\longrightarrow U,\qquad
    g_j\longrightarrow g_T
\]
in $C^\infty_{\mathrm{loc}}((0,\infty)\times M)$.
\end{lemma}

\begin{proof}
\emph{Approximation of the initial current.}
In case~\ref{cond:intro-exhaustion},
we choose an exhaustion by smoothly bounded, strongly
pseudoconvex domains $D_j$ satisfying
$\overline D_j\subset D_{j+1}$.
In case~\ref{cond:intro-proper-map},
we take the given exhaustion of $B$, passing to a
subsequence with $B_j\Subset B_{j+1}$, and set
$D_j=\pi^{-1}(B_j)$.
By properness,
$\overline D_j\subseteq\pi^{-1}(\overline B_j)\Subset D_{j+1}$.
Since the critical values of $\pi$
form a closed subset of $B$, the map
$\pi$ is a submersion over a neighborhood
of $\partial B_j$.

Since $\overline D_j$ is a compact manifold with smooth
boundary, $D_j$ has only finitely many components. We work
on each separately and take the maximum of the resulting
upper bounds for fixed $j$.

Let $(\varepsilon_j)$ be a sequence decreasing to zero.
Applying Corollary~\ref{cor:exhaustion-current-approximation}
with $b=\theta$ and approximation errors
$\varepsilon_j/2$, we obtain smooth
functions $\psi_j$ on neighborhoods
of $\overline D_j$ such that
\[
\begin{aligned}
    T_j:=\alpha+\varepsilon_j\theta
                  +\ddbar\psi_j
        &\geq\frac{\varepsilon_j}{2}\theta,\\
    \psi_j&\geq\psi+2^{-j},\\
    \psi_{j+1}&\leq\psi_j
        \quad\text{on }\overline D_j.
\end{aligned}
\]
For each $i$, $\psi_j\downarrow\psi$ on $\overline D_i$ as
$j\to\infty$, $j\ge i$, and $\psi_j\to\psi$ in $L^p(D_i,\nu)$
for every $1\leq p<\infty$, since $\nu/\theta^n$
is bounded above on $\overline D_i$.

\medskip
\noindent
\emph{Construction of complete reference metrics.}
In case~\ref{cond:intro-exhaustion} we work on $D_j$, and in
case~\ref{cond:intro-proper-map} we first work on $B_j$.
We write $d$ for the dimension of this domain and $-r_j$ for a
defining function strictly plurisubharmonic in a collar of its
boundary. Such a function is obtained from any smooth defining
function $\rho$ by replacing it near the boundary by
$\rho+A\rho^2$. On the boundary,
\[
 \ddbar(\rho+A\rho^2)
 =\ddbar\rho+2A\ii\partial\rho\wedge\bar\partial\rho.
\]
The first term is positive on complex tangent vectors
and $\partial\rho\ne0$. Compactness gives positivity in
all directions for a single sufficiently large $A$, and
then throughout a smaller collar.

We restrict to a collar $0<r_j<r_0$ and choose
$c>1-\log(r_0/2)$ with $c>1$. Convolving $\max\{c,s\}$ in $s$ with a
smooth even probability density supported in $(-1,1)$ gives a
convex nondecreasing function $\chi$. Thus $\chi(-\log r_j)$
equals $c$ for $r_0/2\leq r_j<r_0$, extends by $c$
to the rest of the domain and equals
$-\log r_j$ near the boundary. We denote this plurisubharmonic
function by $v_j$, using the same symbols $r_j,v_j$ for their
pullbacks under $\pi$ in the second case.

The form $b_j=\theta+\ddbar v_j$ is K\"ahler. Near the boundary,
also after holomorphic pullback,
\[
    \ddbar v_j-\ii\partial v_j\wedge\bar\partial v_j
       =r_j^{-1}\ddbar(-r_j)\ge0.
\]
Hence $|\partial v_j|_{b_j}$ is bounded, by compactness off the
collar. The proper function $v_j$ is therefore Lipschitz in the
metric $b_j$. Every $b_j$-Cauchy sequence lies in a compact
sublevel set of $v_j$, so $b_j$ is complete.

Near $\partial D_j$ we put
\[
    \beta_j=\ddbar(-r_j),
    \qquad
    \gamma_j=\ii\partial r_j\wedge\bar\partial r_j.
\]
Then
\[
    \ddbar v_j=r_j^{-1}\beta_j+r_j^{-2}\gamma_j.
\]
Since $\gamma_j^2=0$, for $1\leq k\leq d$ we have
\[
    (\ddbar v_j)^k
    =r_j^{-k}\beta_j^k
     +kr_j^{-k-1}\beta_j^{k-1}\wedge\gamma_j.
\]
Consequently,
\[
    b_j^n
    =\sum_{k=0}^{d}\binom{n}{k}
       \theta^{n-k}\wedge(\ddbar v_j)^k.
\]
Multiplying by $r_j^{d+1}$, we obtain a smooth
volume form whose boundary value, as an ambient
$(n,n)$-form, is
\[
    d\binom{n}{d}
    \theta^{n-d}\wedge\beta_j^{d-1}\wedge\gamma_j.
\]
This is strictly positive by strong pseudoconvexity
and, in the proper-map case, positivity of $\theta$
in the fiber directions. It follows that
\begin{equation}\label{eq:exhaustion-reference-volume}
    \log\frac{b_j^n}{\nu}
    =(d+1)v_j+\ell_j,
    \qquad
    \ell_j\in C^\infty(\overline D_j).
\end{equation}

Near $\partial D_j$ we use \eqref{eq:fixed-boundary-charts}
in dimension $d$, replacing $d_x$ there by $r_j(x)$.
In case~\ref{cond:intro-proper-map} we use holomorphic
coordinates in which $\pi$ is projection onto the first $d$
coordinates and leave the fiber coordinates unscaled.
For the resulting maps $\Phi_x$ centered at $x$, we set
$q_x=r_j\circ\Phi_x/r_j(x)$. As in the proof of
\eqref{eq:fixed-chart-bounds}, on a ball of fixed radius
we have $1/2\leq q_x\leq2$ and uniform bounds for all
derivatives of $q_x$. Thus
\[
 \Phi_x^*b_j=\Phi_x^*\theta+\ddbar_\zeta(-\log q_x)
\]
has uniformly bounded coefficients and derivatives.
In the chosen coordinates the squared modulus of the
complex Jacobian of $\Phi_x$ is $r_j(x)^{d+1}$.
Writing $\nu=e^{b_\nu}dV_{\rm E}$, we obtain from
\eqref{eq:exhaustion-reference-volume}
\[
 \det\bigl((\Phi_x^*b_j)_{k\bar l}\bigr)
   =q_x^{-(d+1)}
      \exp\bigl((\ell_j+b_\nu)\circ\Phi_x\bigr)\geq c>0.
\]
The bounds are uniform in $x$ for fixed $j$ by a finite
cover of $\partial D_j$. Hence the inverse matrices are
uniformly bounded. Together with the derivative bounds
through order two and compactness away from the boundary,
this gives bounded curvature on $D_j$.

\medskip
\noindent
\emph{Existence on the exhaustion domains.}
Since $T_j$ extends smoothly across
$\partial D_j$ and $b_j\geq\theta$,
there exists $C_j\geq1$ such that
$h_j=C_jb_j\geq T_j$.

By \eqref{eq:exhaustion-reference-volume},
\[
    -\Ric(h_j)
    =\theta+(d+1)\ddbar v_j+\ddbar\ell_j.
\]
For $f_j=-\ell_j$ we obtain
\[
    -\Ric(h_j)+\ddbar f_j
    =\theta+(d+1)\ddbar v_j\geq C_j^{-1}h_j.
\]
Thus \eqref{eq:fixed-positivity} holds with bounded $f_j$.
Lemma~\ref{lem:fixed-domain-existence} with $A=T_j$ gives
a complete solution $g_j(t)$ of \eqref{eq:main-flow}
for all $t>0$. By \eqref{eq:fixed-equivalence} it is uniformly equivalent
to $h_j$ on $[a,S]\times D_j$ for $0<a<S<\infty$ and fixed $j$.
Writing $p_j$ for the potential in \eqref{eq:fixed-potential},
we use \eqref{eq:ricci-density} in the form
$\ddbar\log(h_j^n/\nu)=-\Ric(h_j)-\theta$ to obtain
\[
\begin{aligned}
    g_j(t)&=\alpha+(t+\varepsilon_j)\theta+\ddbar U_j(t),\\
    U_j(t)&=\psi_j+p_j(t)+t\log(h_j^n/\nu).
\end{aligned}
\]
Since $\partial_tp_j=\log(g_j^n/h_j^n)$ and
$\lim_{t\downarrow0}\|p_j(t)\|_{L^\infty(D_j)}=0$ by
\eqref{eq:fixed-potential}, we have
\[
    \partial_tU_j=\log\frac{g_j^n}{\nu},
    \qquad
    U_j(t)\longrightarrow\psi_j
    \quad\text{locally uniformly on }D_j
    \quad(t\downarrow0).
\]

To estimate $U_j$ at the boundary we use
\[
    \nu_j=e^{(d+1)v_j}\nu.
\]
Then $\theta_{\nu_j}=\ddbar\log\nu_j$ satisfies
\[
    \theta_{\nu_j}
    =\theta+(d+1)\ddbar v_j
    \geq b_j.
\]
By \eqref{eq:exhaustion-reference-volume},
we have $\theta_{\nu_j}^n\geq b_j^n=e^{\ell_j}\nu_j
\geq c_j\nu_j$ with $c_j=\min_{\overline D_j}e^{\ell_j}>0$.
Applying \eqref{eq:volume} with the
reference volume form $c_j\nu_j$ gives
\[
    g_j(t)^n\geq
          c_jt^ne^{(d+1)v_j}\nu.
\]
For fixed $x\in D_j$, integrating \eqref{eq:exhausted-flow}
from $\tau$ to $t$ and using $U_j(\tau,x)\to\psi_j(x)$
as $\tau\downarrow0$ gives
\begin{equation}\label{eq:exhaustion-boundary-lower}
    U_j(t)\geq\psi_j+I(t)
                   +(d+1)tv_j+t\log c_j.
\end{equation}
In particular,
\[
    \liminf_{t\downarrow0}
       \inf_{D_j}(U_j(t)-\psi_j)\geq0,
\]
and for every $0<a<S<\infty$,
\[
    \lim_{x\to\partial D_j}
       \inf_{t\in[a,S]}U_j(t,x)=+\infty.
\]

\medskip
\noindent
\emph{Comparison and identification of the limit.}
Since $\overline D_j\subset D_{j+1}$ and
$\psi_{j+1}\leq\psi_j$ on $\overline D_j$, we have
\[
 \limsup_{\substack{t\downarrow0\\y\to x}}U_{j+1}(t,y)
     =\psi_{j+1}(x)\leq\psi_j(x)\qquad(x\in D_j).
\]
Moreover, $\alpha+\varepsilon_{j+1}\theta
\leq\alpha+\varepsilon_j\theta$ and
$\psi_j\in\PSH(D_j,\alpha+\varepsilon_j\theta)$.
Applying Lemma~\ref{v5:lem:local-compare} on each component
of $D_j$ to $U_{j+1}$ and the solution $U_j$ of
\eqref{eq:exhausted-flow} with complete metric $g_j(t)$
gives $U_{j+1}\leq U_j$.

By \eqref{eq:intro-density-condition}, $0\in\mathcal A_\nu$
for the stationary equation \eqref{eq:stationary}.
The greatest admissible viscosity subsolution $U$ of
\eqref{v5:eq:perron} therefore satisfies
$U(t)\geq\psi+I(t)$ by Theorem~\ref{v5:thm:perron}.
In particular, $U(t)$ is not identically $-\infty$ on any
component of $D_j$. Since $\alpha\leq\alpha+\varepsilon_j\theta$
and \eqref{eq:intro-upper-trace} holds with
$\psi\leq\psi_j$, Lemma~\ref{v5:lem:local-compare} gives
$U\leq U_j$ on $(0,\infty)\times D_j$.

For $x\in D_i$ we set
\[
 U_{\rm lim}(t,x)=\inf_{j\geq i}U_j(t,x).
\]
Monotonicity makes this independent of $i$. The function
$U_{\rm lim}$ is upper semicontinuous and
$U_{\rm lim}\geq U\geq\psi+I(t)$.

Suppose $q$ touches $U_{\rm lim}$ from above at
$\xi_0=(t_0,x_0)$. On a fixed open coordinate cylinder
about $\xi_0$ with compact closure in $(0,\infty)\times M$,
the $U_j$ are defined for all large $j$ and decrease to
$U_{\rm lim}$. For each sufficiently large $k$, their upper
relaxed limit lies between $U_{\rm lim}$ and $U_k$ by
continuity of $U_k$. Letting $k\to\infty$ gives equality
with $U_{\rm lim}$.
By \eqref{eq:upper-test-transfer}, after passage to a
subsequence there are upper tests $q_j$ for $U_j$ at
$\xi_j=(t_j,x_j)\to\xi_0$ satisfying
\[
    (q_j)_t(\xi_j)\to q_t(\xi_0),\qquad
    \ddbar q_j(\xi_j)\to\ddbar q(\xi_0).
\]
At $\xi_j$ we have $\partial_tU_j=(q_j)_t$ and
$\ddbar U_j\leq\ddbar q_j$. Hence \eqref{eq:exhausted-flow} gives
\[
    A_j:=\alpha+(t_j+\varepsilon_j)\theta+\ddbar q_j
    \geq g_j(t_j)>0,\qquad
    A_j^n\geq e^{(q_j)_t}\nu
    \quad\text{at }\xi_j.
\]
At $\xi_0$ we obtain
\[
 A:=\alpha+t_0\theta+\ddbar q\geq0,\qquad
 A^n\geq e^{q_t}\nu>0.
\]
Thus $A>0$. By \eqref{eq:scalar-test-change} and
\eqref{eq:flat-upper-test}, $U_{\rm lim}$ is a viscosity
subsolution of \eqref{v5:eq:perron}.

For $x\in D_i$ and every $j\geq i$,
\[
 \limsup_{\substack{t\downarrow0\\y\to x}}
   U_{\rm lim}(t,y)\leq\psi_j(x).
\]
Taking the infimum over $j\geq i$ gives
\eqref{eq:intro-upper-trace}. Thus $U_{\rm lim}$ is
admissible, and Theorem~\ref{v5:thm:perron} gives
$U_{\rm lim}\leq U$. Hence $U_{\rm lim}=U$.

\medskip
\noindent
\emph{Uniform local estimates.}
By \eqref{eq:volume}, $F_j=\partial_tV_j\geq0$
and $\partial_tF_j\leq0$. Since $V_j(t)\to\psi_j$
locally uniformly as $t\downarrow0$, we have
\[
    V_j(t)\geq\psi_j\geq\psi.
\]
For $E\Subset M$ and $0<a<S<\infty$ we fix $j_0$ with $\overline E\subset D_{j_0}$. On $[a,S]\times E$,
$V_j\le V_{j_0}$ for $j\ge j_0$.
Since $\psi\in L^1(E,\nu)$ and $V_{j_0}$ is bounded on
$[a,S]\times\overline E$, we obtain
$\sup_{t\in[a,S]}\|V_j(t)\|_{L^1(E,\nu)}\leq C_{E,a,S}$,
independently of large $j$.

Concavity of $V_j$ in time gives
\[
    0\leq F_j(t)
    \leq\frac{V_j(t)-\psi_j}{t}.
\]
Hence, on $[a,S]\times E$,
\[
    0\leq F_j(t)
    \leq C_{E,a,S}+\frac{\psi^-}{a}.
\]
For each $1\leq p<\infty$,
\[
 e^{pF_j(t)}\leq e^{pC_{E,a,S}}e^{p\psi^-/a}
 \leq e^{pC_{E,a,S}}(1+e^{-p\psi/a})\quad\text{on }E.
\]
The right side belongs to $L^1(E,\nu)$ by
\eqref{eq:zero-lelong-integrability}, independently of $t$ and $j$.

Assuming \textup{(iii)} of Lemma~\ref{lem:local-ellipticity},
we apply that lemma with $\alpha_j=\alpha+\varepsilon_j\theta$.
Since $U_j\downarrow U$ pointwise, every smooth
subsequential limit of the potentials equals $U$.
The identity $g_j=\alpha_j+t\theta+\ddbar U_j$
then determines the limit of the metrics. Thus
\[
 U_j\longrightarrow U,\qquad
 g_j=\alpha+(\varepsilon_j+t)\theta+\ddbar U_j
 \longrightarrow \alpha+t\theta+\ddbar U=g_T
\]
in $C^\infty_{\rm loc}((0,\infty)\times M)$, with $g_T>0$.
\end{proof}

\subsection{Smooth realization with varying
Einstein reference metrics}
\label{sec:varying-Einstein-reference}

To apply Lemma~\ref{lem:local-ellipticity} to the flows of
Lemma~\ref{lem:closed-comparison}, we seek a local inverse trace
bound independent of the exhaustion index. We construct complete
negative K\"ahler--Einstein metrics on the exhaustion domains and
use pluricanonical jets to transfer their volume bounds to a
trace estimate for the evolving metrics.

The following result includes Theorem~\ref{intro:stein-smooth}
and specifies how the canonical solution is obtained as
a limit of complete flows.

\begin{theorem}\label{R12:smooth}
Let $M$ be a connected complex manifold
satisfying either
condition~\ref{cond:intro-exhaustion}
or condition~\ref{cond:intro-proper-map}.
Then the following conditions are equivalent.
\begin{enumerate}[label=\textup{(\roman*)}]
\item Every positive closed $(1,1)$-current
$T$ on $M$ with vanishing Lelong numbers
admits a smooth immortal canonical
solution $g_T(t)$ of \eqref{eq:main-flow}
with weak initial trace $T$.

\item The canonical evolution from the
zero current is smooth and strictly
positive for every positive time.

\item There exists a possibly incomplete K\"ahler metric
$\eta$ on $M$ satisfying
\[
    \Ric(\eta)=-\eta.
\]

\item There exists a smooth positive
volume form $\nu$ on $M$ such that
\[
    \theta_\nu=\ddbar\log\nu>0,
    \qquad
    \theta_\nu^n\geq\nu.
\]
\end{enumerate}
Under these conditions, for every $T$ as in \textup{(i)} the
flows and potentials of Lemma~\ref{lem:closed-comparison}
converge to $g_T$ and $U$, respectively, in
$C^\infty_{\rm loc}((0,\infty)\times M)$.

In particular, these four conditions are equivalent
on every Stein manifold, since condition~\ref{cond:intro-exhaustion}
holds by the \hyperlink{krf-stein-exhaustion}{construction from regular
sublevel sets} in Subsection~\ref{sec:stein-exhaustion-criterion}.
\end{theorem}

To compare smooth and weak stationary subsolutions
of \eqref{eq:stationary}, we distinguish three conditions.
We fix a smooth positive volume form $\mu$ on $M$ and put
$\theta_\mu=\ddbar\log\mu$. As in \eqref{eq:stationary},
$v\in\mathcal A_\mu$ means that $v\in\PSH(M,\theta_\mu)$
satisfies
\begin{equation}\label{R12:stat}
    (\theta_\mu+\ddbar v)^n\ge e^v\mu
\end{equation}
in the viscosity sense of \eqref{eq:stationary-upper-test}.
\begin{description}
\item[\textup{(V)}] Some smooth positive volume form $\nu$
satisfies \eqref{eq:intro-density-condition}.
\item[\textup{(W)}] The class $\mathcal A_\mu$ contains a
locally bounded function.
\item[\textup{(Z)}] Some $v\in\mathcal A_\mu$ has vanishing
Lelong numbers at every point of $M$.
\end{description}

For $\widetilde\mu=e^f\mu$, $f\in C^\infty(M,\R)$, we have
\[
 \theta_{\widetilde\mu}+\ddbar(v-f)=\theta_\mu+\ddbar v,
 \qquad e^{v-f}\widetilde\mu=e^v\mu.
\]
Subtracting $f$ from each upper test function in
\eqref{eq:stationary-upper-test} shows that $v\mapsto v-f$
maps $\mathcal A_\mu$ bijectively onto $\mathcal A_{\widetilde\mu}$.
It preserves local boundedness and Lelong numbers.
Thus \textup{(W)} and \textup{(Z)} are independent of $\mu$.

Under \textup{(V)}, $v=\log(\nu/\mu)$ satisfies \eqref{R12:stat}
smoothly. Since locally bounded potentials have zero Lelong
numbers, we obtain
\[
 \textup{(V)}\Longrightarrow\textup{(W)}
 \Longrightarrow\textup{(Z)}.
\]
For $v$ as in \textup{(Z)}, \eqref{eq:zero-lelong-integrability}
gives
\begin{equation}\label{R12:stationary-integrability}
 e^{-pv}\in L^1_{\mathrm{loc}}(M)\qquad(0<p<\infty).
\end{equation}

\subsubsection{Volume bounds for varying
Einstein metrics}

Let $\{D_j\}$ be an increasing
exhaustion of $M$ by connected
relatively compact domains.
Suppose that each $D_j$ admits a
complete K\"ahler--Einstein metric
$h_j$ satisfying
\[
    \Ric(h_j)=-h_j.
\]

We use the metric $k_\mu$ on $K_M$ from
Section~\ref{sec:scalar-equations}, with volume normalization
\eqref{eq:euclidean-volume-convention}. For
$k_j=k_{h_j^n}$ on $K_{D_j}$, the identity
$\ddbar\log h_j^n=-\Ric(h_j)=h_j$ gives
\begin{equation}\label{R12:canonical-curvature}
    \sqrt{-1}\Theta(K_{D_j},k_j)
    =h_j.
\end{equation}

Let $v\in\mathcal A_\mu$ be as in \textup{(Z)}.
On $D_j$ the metric $t h_j$ is a complete solution of
\eqref{eq:main-flow}. Applying \eqref{eq:stationary-volume-lower}
to $t h_j$ and $v|_{D_j}$ gives
\[
    t^n e^v\mu\le (t h_j)^n=t^n h_j^n\qquad(t>0).
\]

For a coordinate ball $B\Subset M$, let $h_B$ be its complete
K\"ahler--Einstein metric with $\Ric(h_B)=-h_B$.
Whenever $\overline B\subset D_j$, the function
$w_j=\log(h_j^n/\mu)$ satisfies
\[
 \theta_\mu+\ddbar w_j=-\Ric(h_j)=h_j,\qquad
 e^{w_j}\mu=h_j^n
 \quad\text{on }B.
\]
Thus $w_j$ solves \eqref{eq:stationary} relative to $\mu$ on $B$.
Applying \eqref{eq:stationary-volume-lower} to the complete
solution $t h_B$ of \eqref{eq:main-flow} and $w_j$ yields
$h_j^n\le h_B^n$ on $B$. In particular, $h_j^n/\mu$ is bounded
uniformly in $j$ on each smaller ball $B'\Subset B$.

Covering a given compact set $E$ by finitely many such smaller
balls and taking $j$ large enough to contain all the larger
closed balls in $D_j$, we obtain
\begin{equation}\label{R12:vol}
    e^v\mu\leq h_j^n,
    \qquad
    \sup_E\frac{h_j^n}{\mu}\leq C_E,
\end{equation}
for every compact subset $E\Subset M$
and all sufficiently large $j$.

Under \textup{(V)},
we may take $\mu=\nu$ and $v=0$,
so that \eqref{R12:vol} becomes
\[
    \nu\leq h_j^n,
    \qquad
    \sup_E\frac{h_j^n}{\nu}\leq C_E.
\]

We set
\[
    a_j=\log\frac{h_j^n}{\mu}.
\]
Since $\ddbar\log h_j^n=h_j$, we have
\begin{equation}\label{R12:reference-potential}
    h_j=\theta_\mu+\ddbar a_j.
\end{equation}
Consequently, \eqref{R12:vol} gives
\begin{equation}\label{R12:reference-potential-bounds}
    v\leq a_j\leq C_E'
    \qquad\text{on }E,
\end{equation}
for all sufficiently large $j$.

For each compact $E\Subset M$, let $j_E$ be such that
\eqref{R12:reference-potential-bounds} holds for $j\ge j_E$.
By \eqref{R12:stationary-integrability}, for $0<p<\infty$,
\begin{equation}\label{R12:reference-moments}
    \sup_{j\ge j_E}
    \int_E e^{-pa_j}\mu
    \leq
    \int_E e^{-pv}\mu
    <\infty.
\end{equation}

On $E$, \eqref{R12:reference-potential-bounds} gives
$|a_j|\le (C_E')^++v^-$. Thus \eqref{R12:stationary-integrability}
bounds $\int_E|a_j|^p\mu$ for every $0<p<\infty$.
We next use these scalar bounds to estimate intrinsic distances.

\subsubsection{Uniform intrinsic distance moments}
\label{sec:varying-reference-distance}

We continue to work under the assumptions
of the preceding subsection.
In particular, the complete normalized
negative K\"ahler--Einstein metrics $h_j$
on the exhaustion domains $D_j$ satisfy
\eqref{R12:vol}, where $v$ has vanishing
Lelong numbers.

Let $d_{h_j}$ denote the distance
associated with the underlying
Riemannian metric of $h_j$, and
let $\Vol_{h_j}$ denote its
Riemannian volume.

\begin{lemma}\label{R12:dist}
Let $z:W\to z(W)\subset\C^n$ be a holomorphic chart on $M$.
In these coordinates let $Q\subset\operatorname{int} Q^+$
be concentric closed Euclidean cubes of positive side length
with $Q^+\Subset W$.

Then, for all sufficiently large $j$,
there exist points $p_j\in Q$ such that,
writing
\[
    r_j(y)=d_{h_j}(p_j,y),
\]
we have
\begin{equation}\label{R12:mom}
    \Vol_{h_j}\bigl(B_{h_j}(p_j,1)\bigr)
    \geq c_Q>0,
    \qquad
    \int_Q e^{b r_j}\,dV_{\rm E}
    \leq C_{Q,b}
\end{equation}
for every finite $b>0$.

The constants $c_Q$ and $C_{Q,b}$
are independent of $j$.
Moreover, the points $p_j$ may be
chosen independently of $b$.
\end{lemma}

\begin{proof}
We take $j$ large enough that $Q^+\subset D_j$ and write in
the chart $z$
\[
    \mu=f_\mu\,dV_{\rm E},
    \qquad
    h_j^n=e^{A_j}\,dV_{\rm E},
\]
where $f_\mu$ is smooth and strictly
positive.
With $a_j=\log(h_j^n/\mu)$ as in \eqref{R12:reference-potential},
\[
    A_j=a_j+\log f_\mu.
\]
Since $\Ric(h_j)=-h_j$, we have
\begin{equation}\label{R12:local-reference-potential}
    h_j=\ddbar A_j.
\end{equation}
In particular, the functions $A_j$
are plurisubharmonic.

We set
\[
    A=v+\log f_\mu.
\]
Then $\ddbar A=\theta_\mu+\ddbar v\ge0$ on $W$ and $A$ has
zero Lelong numbers by \textup{(Z)} and
\eqref{eq:lelong-normalization}, since $\log f_\mu$ is smooth.

By \eqref{R12:vol}, we have
\begin{equation}\label{R12:local-reference-bounds}
    A\leq A_j\leq C_{Q^+}
    \qquad\text{on }Q^+.
\end{equation}
Consequently, the functions $A_j$
are uniformly bounded in
$L^1(Q^+,dV_{\rm E})$.

Furthermore, by
\eqref{R12:stationary-integrability},
for every finite $p>0$,
\begin{equation}\label{R12:local-reference-exponential}
    \sup_j\int_{Q^+}e^{-pA_j}\,dV_{\rm E}
    \leq
    \int_{Q^+}e^{-pA}\,dV_{\rm E}
    <\infty.
\end{equation}

\medskip
\noindent
\textit{\krfstep. Uniform local trace mass.}

Let $g_{\rm E}=\ddbar|z|^2$ denote
the Euclidean K\"ahler form. We set
\[
    H_j=\tr_{g_{\rm E}}h_j.
\]
Writing $|E|_{\rm E}=\int_E dV_{\rm E}$ and
$\Delta_{\rm E}=\Delta_{\R^{2n}}$, we obtain from
\eqref{R12:local-reference-potential} and
\eqref{eq:real-complex-factors}
\[
    \Delta_{\rm E}A_j=4H_j.
\]

We choose a nonnegative smooth cutoff
function $\chi$ supported in the
interior of $Q^+$ and equal to one
on a neighborhood of $Q$.
Integration by parts gives
\begin{align*}
    \int_Q H_j\,dV_{\rm E}
    &\leq
    \int_{Q^+}\chi H_j\,dV_{\rm E}\\
    &=
    \tfrac14
    \int_{Q^+}A_j\Delta_{\rm E}\chi\,
        dV_{\rm E}\\
    &\leq
    \tfrac14\|\Delta_{\rm E}\chi\|_{L^\infty}
    \|A_j\|_{L^1(Q^+)}.
\end{align*}
Thus
\begin{equation}\label{R12:traceL}
    \sup_j\int_Q H_j\,dV_{\rm E}
    \leq C_Q.
\end{equation}

Replacing $\chi$ by a cutoff equal to one on any fixed
intermediate cube gives the corresponding bound there.

\medskip
\noindent
\textit{\krfstep. Uniform vanishing of
normalized trace masses.}

We write $d=2n$ for the real dimension.
We claim that
\begin{equation}\label{R12:vanish}
    \lim_{s\downarrow0}
    \sup_j\sup_{y\in Q}
    s^{2-d}
    \int_{B_{\rm E}(y,s)}
        H_j\,dV_{\rm E}
    =0.
\end{equation}

We choose $s_0>0$ sufficiently small
that
\[
    \overline{B_{\rm E}(y,2s_0)}
    \subset\operatorname{int}(Q^+)
    \qquad\text{for every }y\in Q.
\]
For $0<s\leq s_0$, let
\[
    m_j(y,s)
    =
    \fint_{\partial B_{\rm E}(y,s)}
        A_j\,dS_{\rm E}
\]
denote the spherical mean.

Differentiation on the unit sphere gives the average of
$s\partial_r A_j$ on the sphere of radius $s$. Integrating
the normal derivative and using $\Delta_{\rm E}A_j=4H_j$
gives
\begin{equation}\label{R12:spherical-mean-derivative}
    \frac{d}{d\log s}m_j(y,s)
    =
    c_d s^{2-d}
    \int_{B_{\rm E}(y,s)}
        H_j\,dV_{\rm E},
\end{equation}
where $c_d>0$ is a dimensional
constant.

For a unit vector $\xi$, the derivative with respect to
$\log s$ of the circular mean of $u(w)=A_j(y+w\xi)$ is
$(2\pi)^{-1}\int_{|w|<s}\Delta_{\R^2}u\,dA$, with $dA$ ordinary
area. It is nondecreasing since $u$ is subharmonic.
Averaging the circular means over the unit sphere in $\xi$
recovers $m_j(y,s)$ by rotation invariance. Hence
$t\mapsto m_j(y,e^t)$ is convex.

It follows from convexity and
\eqref{R12:spherical-mean-derivative}
that, for $0<s<s_0$,
\begin{equation}\label{R12:normalized-trace-slope}
    s^{2-d}
    \int_{B_{\rm E}(y,s)}
        H_j\,dV_{\rm E}
    \leq
    C_d
    \frac{m_j(y,s_0)-m_j(y,s)}
         {\log(s_0/s)}.
\end{equation}

By \eqref{R12:local-reference-bounds},
\[
    m_j(y,s_0)\leq C_{Q^+}
\]
uniformly in $j$ and $y$.

By \eqref{R12:spherical-mean-derivative}, $m_j(y,s)$ is
nondecreasing in $s$. Radial integration therefore gives
\[
    m_j(y,s)
    \geq
    \fint_{B_{\rm E}(y,s)}
        A_j\,dV_{\rm E}.
\]
For any fixed $p>0$, Jensen's
inequality gives
\[
    \exp\left(
        -p\fint_{B_{\rm E}(y,s)}
            A_j\,dV_{\rm E}
    \right)
    \leq
    \fint_{B_{\rm E}(y,s)}
        e^{-pA_j}\,dV_{\rm E}.
\]
Using
\eqref{R12:local-reference-exponential},
we therefore obtain
\begin{align*}
    m_j(y,s)
    &\geq
    -\frac1p
    \log\left(
        \fint_{B_{\rm E}(y,s)}
            e^{-pA_j}\,dV_{\rm E}
    \right)\\
    &\geq
    -\frac1p\log\left(
        \frac{C_p}{s^d}
    \right),
\end{align*}
where $C_p$ is independent of $j$,
$y$, and $s$.

Substituting this estimate into
\eqref{R12:normalized-trace-slope}
gives
\[
    s^{2-d}
    \int_{B_{\rm E}(y,s)}
        H_j\,dV_{\rm E}
    \leq
    C_d
    \frac{
        C_{Q^+}
        +p^{-1}\log C_p
        +(d/p)\log(1/s)
    }{
        \log(s_0/s)
    }.
\]
Hence, for every fixed $p>0$,
\[
    \limsup_{s\downarrow0}
    \sup_j\sup_{y\in Q}
    s^{2-d}
    \int_{B_{\rm E}(y,s)}
        H_j\,dV_{\rm E}
    \leq\frac{C_dd}{p}.
\]
Since $p$ may be arbitrarily large,
we obtain \eqref{R12:vanish}. In particular the term involving
$\log C_p$ disappears for each fixed $p$ before we let
$p\to\infty$.

\medskip
\noindent
\textit{\krfstep. Mean oscillation of
intrinsic distance functions.}

For fixed $j$ and $z\in D_j$, we set
\[
    f(y)=d_{h_j}(z,y).
\]
Since $h_j$ is smooth and positive
definite, $f$ is locally Lipschitz
with respect to the Euclidean
coordinates.

At each differentiability point $y$ of $f$ and for every
real tangent vector $\xi$ at $y$, the triangle inequality
gives, in local coordinates,
\[
 |df_y(\xi)|\leq\limsup_{s\to0}
 \frac{d_{h_j}(y,y+s\xi)}{|s|}
 \leq|\xi|_{(h_j)_{\R},y}.
\]
The second inequality follows by estimating the distance
by the length of the coordinate segment. Summing the squares
over the $2n$ real coordinate vectors gives
\begin{equation}\label{R12:distance-gradient}
 |D_{\rm E}f|^2\le 4H_j\qquad\text{almost everywhere}.
\end{equation}

For a Euclidean cube $P$, we write
\[
    f_P=\fint_P f\,dV_{\rm E}.
\]
For a Lipschitz function on a cube $P$ of side $s$,
\[
 \fint_P |f-f_P|^2\,dV_{\rm E}
 \le C_d s^2\fint_P |D_{\rm E}f|^2\,dV_{\rm E}.
\]
Indeed, if $P_i$ denotes averaging in the $i$th coordinate,
the fundamental theorem of calculus and Cauchy--Schwarz give
$\|(I-P_i)f\|_{L^2(P)}\le s\|\partial_i f\|_{L^2(P)}$.
Since each $P_i$ is an $L^2$ contraction,
\[
 \|f-f_P\|_{L^2(P)}
 \le\sum_{i=1}^d\|P_1\cdots P_{i-1}(I-P_i)f\|_{L^2(P)}
 \le s\sqrt d\,\|D_{\rm E}f\|_{L^2(P)}.
\]
On $Q$,
\eqref{R12:distance-gradient} and \eqref{R12:traceL} now give
\[
    \fint_Q|f-f_Q|^2\,dV_{\rm E}
    \leq C_Q.
\]
The constant is independent of $j$
and of the base point $z$.

More importantly, let $P\subset Q$
be any cube of side length $s$.
By the Poincar\'e inequality and
Cauchy--Schwarz,
\begin{align*}
    \fint_P|f-f_P|\,dV_{\rm E}
    &\leq
    \left(
        \fint_P|f-f_P|^2\,dV_{\rm E}
    \right)^{1/2}\\
    &\leq
    C_ds
    \left(
        \fint_P|D_{\rm E}f|^2\,
            dV_{\rm E}
    \right)^{1/2}\\
    &\leq
    C_d
    \left(
        s^{2-d}
        \int_P H_j\,dV_{\rm E}
    \right)^{1/2}.
\end{align*}

The cube $P$ is contained in a
Euclidean ball of radius $C_ds$
centered at its center, which
belongs to $Q$.
It follows from \eqref{R12:vanish}
that
\begin{equation}\label{R12:vmo}
    \lim_{\ell\downarrow0}
    \sup_j\sup_{z\in D_j}
    \sup_{\substack{P\subset Q\\
                    \operatorname{side}(P)\leq\ell}}
    \fint_P
        |d_{h_j}(z,\cdot)
        -(d_{h_j}(z,\cdot))_P|
        \,dV_{\rm E}
    =0.
\end{equation}

\medskip
\noindent
\textit{\krfstep\label{step:moment-base-points}. Choice of base points.}
Since \eqref{R12:vmo} is invariant under addition of constants,
we choose $p_j$ by bounding the average of $d_{h_j}(x,y)$
over $Q\times Q$.

For $x,y\in Q$, the Euclidean
line segment
\[
    \gamma_{x,y}(t)=(1-t)x+ty,
    \qquad 0\leq t\leq1,
\]
is contained in $Q$.

Since the largest eigenvalue of
$h_j$ with respect to the Euclidean
metric is bounded above by its
trace, we have
\begin{align*}
    d_{h_j}(x,y)
    &\leq L_{h_j}(\gamma_{x,y})\\
    &\leq
    C_n|x-y|
    \int_0^1
        H_j((1-t)x+ty)^{1/2}\,dt\\
    &\leq
    C_n\operatorname{diam}_{\rm E}(Q)
    \int_0^1
        H_j((1-t)x+ty)^{1/2}\,dt.
\end{align*}

We integrate this inequality over
$Q\times Q$.
For $0\leq t\leq1/2$, we fix $y$
and use the change of variables
\[
    \zeta=(1-t)x+ty.
\]
Its inverse Jacobian is
$(1-t)^{-d}\leq2^d$.
Convexity gives $(1-t)Q+ty\subset Q$.
Consequently,
\[
    \int_Q H_j((1-t)x+ty)^{1/2}
        \,dV_{\rm E}(x)
    \leq
    2^d\int_Q H_j(\zeta)^{1/2}
        \,dV_{\rm E}(\zeta).
\]
For $1/2\leq t\leq1$, the same
estimate follows by fixing $x$
and changing the $y$ variable.

Using Fubini's theorem, we obtain
\[
    \fint_Q\fint_Q d_{h_j}(x,y)
        \,dV_{\rm E}(x)\,dV_{\rm E}(y)
    \leq
    C_Q\fint_Q H_j^{1/2}\,dV_{\rm E}.
\]
By Cauchy--Schwarz and
\eqref{R12:traceL}, the right-hand
side is uniformly bounded.
Thus there exists $C_Q'>0$ such that
\begin{equation}\label{R12:average-pairwise-distance}
    \fint_Q\fint_Q d_{h_j}(x,y)
        \,dV_{\rm E}(x)\,dV_{\rm E}(y)
    \leq C_Q'.
\end{equation}

We may therefore choose $p_j\in Q$
such that
\begin{equation}\label{R12:distance-average}
    \fint_Q r_j\,dV_{\rm E}
    \leq C_Q',
    \qquad
    r_j=d_{h_j}(p_j,\cdot).
\end{equation}
In particular, this choice is
independent of the exponent $b$
appearing in \eqref{R12:mom}.

\medskip
\noindent
\textit{\krfstep. Noncollapsing at the
chosen base points.}

We set
\[
    R=\max\{1,2C_Q'+1\}.
\]
By \eqref{R12:distance-average}
and Chebyshev's inequality,
\[
    \left|
        \{y\in Q:r_j(y)\geq R\}
    \right|_{\rm E}
    \leq\frac12|Q|_{\rm E}.
\]
Hence the measurable set
\[
    E_j=Q\cap B_{h_j}(p_j,R)
\]
satisfies
\begin{equation}\label{R12:large-ball-Euclidean-measure}
    |E_j|_{\rm E}\geq\frac12|Q|_{\rm E}.
\end{equation}

By \eqref{R12:local-reference-bounds},
we have
\[
    h_j^n\geq e^A\,dV_{\rm E}
    \qquad\text{on }Q.
\]
Since $A$ is plurisubharmonic and
not identically $-\infty$, the
function $e^A$ is positive almost
everywhere.

We choose $\varepsilon_Q>0$ sufficiently
small that
\[
    \left|
        \{y\in Q:e^{A(y)}<\varepsilon_Q\}
    \right|_{\rm E}
    \leq\frac14|Q|_{\rm E}.
\]
Then
\eqref{R12:large-ball-Euclidean-measure}
implies
\begin{align*}
    \int_{E_j}e^A\,dV_{\rm E}
    &\geq
    \varepsilon_Q
    |E_j\cap\{e^A\geq\varepsilon_Q\}|_{\rm E}\\
    &\geq
    \frac{\varepsilon_Q}{4}|Q|_{\rm E}.
\end{align*}
Consequently, since
$dV_{h_j}=h_j^n/n!$, we obtain
\begin{equation}\label{R12:large-ball-volume}
    \Vol_{h_j}\bigl(B_{h_j}(p_j,R)\bigr)
    \geq c_Q'>0.
\end{equation}

Since $\Ric(h_j)=-h_j$, the associated
Riemannian metrics satisfy
\[
    \Ric_{\R}((h_j)_{\R})=-(h_j)_{\R}.
\]
By completeness, the Bishop--Gromov volume
comparison theorem
\cite[Theorem~11.19]{LeeRiemannian2018}
applies with $\kappa=-1/(d-1)$.
Writing $V_\kappa(s)$ for the volume of a ball
of radius $s$ in the $d$-dimensional space form
of curvature $\kappa$, we obtain
\[
    \frac{
        \Vol_{h_j}(B_{h_j}(p_j,1))
    }{
        V_\kappa(1)
    }
    \geq
    \frac{
        \Vol_{h_j}(B_{h_j}(p_j,R))
    }{
        V_\kappa(R)
    }.
\]
Together with
\eqref{R12:large-ball-volume}, this
gives
\begin{equation}\label{R12:unit-ball-noncollapse}
    \Vol_{h_j}(B_{h_j}(p_j,1))
    \geq
    c_Q'\frac{V_\kappa(1)}{V_\kappa(R)}
    =:c_Q>0.
\end{equation}
This proves the first assertion
of \eqref{R12:mom}.

\medskip
\noindent
\textit{\krfstep. Exponential integrability
of the distance functions.}

We fix a finite number $b>0$.
For a locally integrable function
$f$ on a cube $P$, we write
\[
    [f]_{\operatorname{BMO}(P)}
    =
    \sup_{P'\subset P}
    \fint_{P'}|f-f_{P'}|\,dV_{\rm E},
\]
where the supremum is taken over
parallel Euclidean subcubes $P'$ of $P$.

By \cite[Lemma~1$'$, p.~417]{JohnNirenberg1961},
there exist dimensional constants
$c_d,C_d>0$ such that, whenever
$[f]_{\operatorname{BMO}(P)}>0$,
\[
    \frac{
        |\{y\in P:|f(y)-f_P|>\lambda\}|_{\rm E}
    }{|P|_{\rm E}}
    \leq
    C_d
    \exp\left(
        -\frac{c_d\lambda}
        {[f]_{\operatorname{BMO}(P)}}
    \right)
\]
for every $\lambda>0$.

In particular, if
\[
    [f]_{\operatorname{BMO}(P)}
    \leq\frac{c_d}{2b},
\]
then, with $X=|f-f_P|$,
\[
 \fint_P e^{bX}\,dV_{\rm E}
 =1+b\int_0^\infty e^{b\lambda}
      \frac{|\{X>\lambda\}\cap P|_{\rm E}}{|P|_{\rm E}}\,d\lambda
 \le 1+C_d b\int_0^\infty e^{-b\lambda}\,d\lambda.
\]
Thus, also when $f=f_P$ almost everywhere,
\begin{equation}\label{R12:JN-exponential}
    \fint_P e^{b|f-f_P|}\,dV_{\rm E}
    \leq C_d',
\end{equation}
where $C_d'$ depends only on the
dimension.

By \eqref{R12:vmo} we choose a subdivision
\[
    Q=\bigcup_{\alpha=1}^{N_b}Q_\alpha
\]
into congruent Euclidean cubes,
with disjoint interiors, such that
\begin{equation}\label{R12:small-BMO}
    [r_j]_{\operatorname{BMO}(Q_\alpha)}
    \leq\frac{c_d}{2b}
\end{equation}
for all $j$ and $\alpha$. Indeed, once the mesh is below the
threshold for $c_d/(2b)$ in \eqref{R12:vmo}, every parallel
subcube satisfies the same bound.

The subdivision may depend on $b$,
but it is independent of $j$.
Moreover, since $r_j\geq0$,
equation \eqref{R12:distance-average}
implies
\begin{align*}
    (r_j)_{Q_\alpha}
    &=
    \frac{1}{|Q_\alpha|_{\rm E}}
    \int_{Q_\alpha}r_j\,dV_{\rm E}\\
    &\leq
    \frac{1}{|Q_\alpha|_{\rm E}}
    \int_Q r_j\,dV_{\rm E}\\
    &\leq N_b C_Q'.
\end{align*}

Applying \eqref{R12:JN-exponential}
and \eqref{R12:small-BMO}, we obtain
\begin{align*}
    \int_{Q_\alpha}e^{b r_j}\,dV_{\rm E}
    &=
    e^{b(r_j)_{Q_\alpha}}
    \int_{Q_\alpha}
        e^{b(r_j-(r_j)_{Q_\alpha})}
        \,dV_{\rm E}\\
    &\leq
    e^{bN_bC_Q'}
    \int_{Q_\alpha}
        e^{b|r_j-(r_j)_{Q_\alpha}|}
        \,dV_{\rm E}\\
    &\leq
    C_d'e^{bN_bC_Q'}|Q_\alpha|_{\rm E}.
\end{align*}

Summing over $\alpha$ gives
\[
    \int_Q e^{b r_j}\,dV_{\rm E}
    \leq
    C_d'e^{bN_bC_Q'}|Q|_{\rm E}.
\]
This proves the second assertion
of \eqref{R12:mom}, with a constant
independent of $j$.

Since the base points $p_j$ were
chosen in Step~\ref{step:moment-base-points}, before the
exponent $b$ was fixed, the same
sequence of base points works
for every finite $b>0$.
\end{proof}

The unit ball bound at $p_j$ controls balls centered anywhere
in $D_j$. On $Q$ we can also combine the distance and density
estimates.

\begin{corollary}\label{R12:weighted-localization}
Under the assumptions of
Lemma~\ref{R12:dist}, let $p_j$ and
$r_j=d_{h_j}(p_j,\cdot)$ be as
in that lemma.

Then the following assertions hold.

\begin{enumerate}[label=\textup{(\roman*)}]
\item There exist constants $c>0$
and $C>0$, independent of $j$, such
that
\begin{equation}\label{R12:global-ball-volume}
    \Vol_{h_j}(B_{h_j}(y,s))
    \geq
    c\,s^{2n}e^{-Cr_j(y)}
\end{equation}
for every $y\in D_j$ and every
$0<s\leq1$.

\item For every finite $b>0$ and
$p>0$, there exists a constant
$C_{Q,b,p}>0$, independent of $j$,
such that
\begin{equation}\label{R12:mixed-weight-moments}
    \int_Q e^{b r_j-pA_j}\,dV_{\rm E}
    \leq C_{Q,b,p},
\end{equation}
where
$h_j^n=e^{A_j}dV_{\rm E}$ in the
fixed coordinates.

\item For every finite $b>0$,
\begin{equation}\label{R12:reference-volume-distance-moments}
    \int_Q e^{b r_j}\,dV_{h_j}
    \leq C_{Q,b}'.
\end{equation}
\end{enumerate}
\end{corollary}

\begin{proof}
For the first assertion, we observe
that
\[
    B_{h_j}(p_j,1)
    \subset
    B_{h_j}(y,r_j(y)+1).
\]
By \cite[Theorem~11.19]{LeeRiemannian2018} at $y$, with
$\kappa=-1/(2n-1)$,
\begin{align*}
    \Vol_{h_j}(B_{h_j}(y,s))
    &\geq
    \frac{V_\kappa(s)}
         {V_\kappa(r_j(y)+1)}
    \Vol_{h_j}
        (B_{h_j}(y,r_j(y)+1))\\
    &\geq
    c_Q\frac{V_\kappa(s)}
              {V_\kappa(r_j(y)+1)},
\end{align*}
where the last inequality follows
from \eqref{R12:unit-ball-noncollapse}.

The model volume satisfies
\[
    V_\kappa(s)\geq c_ns^{2n}
    \qquad(0<s\leq1),
\]
and
\[
    V_\kappa(r+1)\leq C_ne^{C_nr}
    \qquad(r\geq0).
\]
This proves
\eqref{R12:global-ball-volume}.

For the second assertion,
Cauchy--Schwarz gives
\begin{align*}
    \int_Q e^{b r_j-pA_j}\,dV_{\rm E}
    &\leq
    \left(
        \int_Q e^{2b r_j}\,dV_{\rm E}
    \right)^{1/2}\\
    &\quad\times
    \left(
        \int_Q e^{-2pA_j}\,dV_{\rm E}
    \right)^{1/2}.
\end{align*}
The first factor is uniformly
bounded by Lemma~\ref{R12:dist},
whereas the second is uniformly
bounded by
\eqref{R12:local-reference-exponential}.
This proves
\eqref{R12:mixed-weight-moments}.

Finally, by
\eqref{R12:local-reference-bounds},
\[
    dV_{h_j}
    =
    \frac{e^{A_j}}{n!}\,dV_{\rm E}
    \leq C_Q\,dV_{\rm E}
    \qquad\text{on }Q.
\]
The third assertion therefore
follows directly from
Lemma~\ref{R12:dist}.
\end{proof}

\subsubsection{Uniform pluricanonical jets}
\label{sec:varying-reference-jets}

We construct sections with prescribed first jets and bounded
norms in $k_j^m$, using Corollary~\ref{R12:weighted-localization}.
For $x\in\operatorname{int}Q$, we translate the chart of
Lemma~\ref{R12:dist} so that $z(x)=0$ and choose
\[
    0<r_1<r_2<r_3<r_4<\frac12
\]
such that the closed coordinate
ball of radius $r_4$ is contained
in the interior of $Q$.

We choose a smooth cutoff function
$\chi_0$ satisfying
\[
    0\leq\chi_0\leq1,
    \qquad
    \chi_0=1\text{ on }\{|z|\leq r_3\},
    \qquad
    \supp\chi_0\subset\{|z|<r_4\}.
\]
For $0<\epsilon<1/2$, we set
\[
    \lambda_\epsilon
    =
    (n+1)\chi_0
    \log(|z|^2+\epsilon^2),
\]
extended by zero off $W$. Then $\lambda_\epsilon\le0$.
On $\supp d\chi_0$, the logarithm and its first two derivatives
are bounded uniformly in $\epsilon$, so
$\ddbar\lambda_\epsilon\ge-C_xg_{\rm E}$, where
$g_{\rm E}=\ddbar|z|^2$. Elsewhere $\chi_0$ is locally constant
and $\ddbar\lambda_\epsilon\ge0$.

Let
\[
    \mathcal A
    =
    \{r_1\leq|z|\leq r_2\}.
\]
For each $x$ we require an integer $\ell\ge0$, constants
$c_x,C_x>0$ and, for each sufficiently large $j$, a smooth
Hermitian metric $b_j$ on $K_M^{\otimes\ell}|_{D_j}$ such
that for every $0<\epsilon<1/2$,
\begin{equation}\label{R12:twist}
\begin{aligned}
    \sqrt{-1}\Theta(b_j)
        +\ddbar\lambda_\epsilon
    &\geq0
        &&\text{on }D_j,\\
    \sqrt{-1}\Theta(b_j)
        +\ddbar\lambda_\epsilon
    &\geq g_{\rm E}
        &&\text{on }\mathcal A,\\
    b_j&\geq c_x k_j^\ell
        &&\text{on }D_j,\\
    b_j&\leq C_x k_j^\ell
        &&\text{on }Q.
\end{aligned}
\end{equation}
Thus, for example, $b_j\ge c_x k_j^\ell$ means
$|\xi|_{b_j}^2\ge c_x|\xi|_{k_j^\ell}^2$ in each fiber.
On $\mathcal A$ the extra curvature controls the inverse
curvature pairing of the cutoff data. At $x$ the limiting
weight $|z|^{-2(n+1)}$ forces the correction to vanish to
second order. We first check \eqref{R12:twist} under \textup{(V)}.

Let $k_\nu$ be the Hermitian metric
on $K_M$ determined by the smooth
positive volume form $\nu$.
Then
\[
    \sqrt{-1}\Theta(k_\nu)
    =\theta_\nu>0.
\]
For a sufficiently large fixed
integer $\ell$, we take
\[
    b_j=k_\nu^\ell|_{D_j}.
\]

Since $\theta_\nu$ is strictly
positive on the fixed coordinate
neighborhood, we may choose $\ell$
large enough that
\[
    \ell\theta_\nu+
    \ddbar\lambda_\epsilon\geq0
    \qquad\text{on }D_j
\]
and
\[
    \ell\theta_\nu+
    \ddbar\lambda_\epsilon\geq g_{\rm E}
    \qquad\text{on }\mathcal A,
\]
uniformly in $\epsilon$.

Furthermore, by the volume
comparisons in \eqref{R12:vol},
with $\mu=\nu$ and $v=0$, we have
\[
    \frac{k_\nu}{k_j}
    =
    \frac{h_j^n}{\nu}
    \geq1
    \qquad\text{on }D_j,
\]
and
\[
    \sup_Q\frac{k_\nu}{k_j}
    \leq C_Q.
\]
Consequently,
\[
    k_j^\ell\leq b_j
    \qquad\text{on }D_j,
    \qquad
    b_j\leq C_Q^\ell k_j^\ell
    \qquad\text{on }Q.
\]
This verifies \eqref{R12:twist}
under condition \textup{(V)}.

Corollary~\ref{R12:hyperconvex-twist} will give another
construction of \eqref{R12:twist}, with $\ell=0$.

\begin{proposition}\label{R12:jet}
In the setting of Lemma~\ref{R12:dist}, let
$x\in\operatorname{int}Q$. We use the coordinates centered at
$x$ chosen above. Suppose that \eqref{R12:twist} holds at $x$.

Then, for every sufficiently large fixed integer $m$
and all sufficiently large $j$, there exist
holomorphic sections
\[
    \sigma_{j,0},\ldots,\sigma_{j,n}
    \in H^0(D_j,K_{D_j}^{\otimes m})
\]
such that, in the coordinate frame
\[
    e=dz_1\wedge\cdots\wedge dz_n,
\]
their Taylor expansions at $x$ satisfy
\begin{align}
    \sigma_{j,0}
    &=
    (1+O(|z|^2))e^{\otimes m},
    \label{R12:jet-constant}\\
    \sigma_{j,\alpha}
    &=
    (z_\alpha+O(|z|^2))e^{\otimes m},
    \qquad 1\leq\alpha\leq n.
    \label{R12:jet-linear}
\end{align}
Moreover, there exists a constant
$C_{x,m}>0$, independent of $j$,
such that
\begin{equation}\label{R12:jet-uniform-bound}
    \sup_{D_j}
    |\sigma_{j,\alpha}|_{k_j^m}^2
    \leq C_{x,m},
    \qquad 0\leq\alpha\leq n.
\end{equation}
\end{proposition}

\begin{proof}
Let $p_j$ and
$r_j=d_{h_j}(p_j,\cdot)$ be as in
Lemma~\ref{R12:dist}.

By
Corollary~\ref{R12:weighted-localization},
there exist constants $c>0$ and
$\beta_n>0$, independent of $j$,
such that
\begin{equation}\label{R12:ball}
    \Vol_{h_j}(B_{h_j}(y,1))
    \geq ce^{-\beta_n r_j(y)}
    \qquad(y\in D_j).
\end{equation}
We choose $b>0$ such that
\[
    2b>\beta_n.
\]

We write
\[
    m=N+\ell+1,
\]
where $N$ is a positive integer
to be chosen sufficiently large.
On the line bundle
\[
    L_j=K_{D_j}^{\otimes(m-1)}
\]
we consider the Hermitian metric
\[
    H_{j,\epsilon}
    =
    k_j^N b_j e^{-\lambda_\epsilon}.
\]
By \eqref{R12:canonical-curvature}
and \eqref{R12:twist}, its curvature
satisfies
\begin{equation}\label{R12:jet-curvature}
\begin{aligned}
    \sqrt{-1}\Theta(H_{j,\epsilon})
    &\geq Nh_j
        &&\text{on }D_j,\\
    \sqrt{-1}\Theta(H_{j,\epsilon})
    &\geq Nh_j+g_{\rm E}
        &&\text{on }\mathcal A.
\end{aligned}
\end{equation}

Under $K_{D_j}^{\otimes m}=K_{D_j}\otimes L_j$, the local
section $s=P(z)e^{\otimes m}$ is the $L_j$-valued top form
$P(z)e\otimes e^{\otimes(m-1)}$. Here
$P\in\{1,z_1,\ldots,z_n\}$.

We choose a smooth cutoff function
$\chi$ satisfying
\[
    0\leq\chi\leq1,
    \qquad
    \chi=1\text{ on }\{|z|\leq r_1\},
    \qquad
    \supp\chi\subset\{|z|<r_2\}.
\]
Extending $\chi s$ by zero, we obtain
\[
 f=\bar\partial(\chi s)
  =P\,\bar\partial\chi\wedge e\otimes e^{\otimes(m-1)}
\]
on the chart, with $f=0$ elsewhere. Thus $f$ is a smooth $L_j$-valued
$(n,1)$-form, supported in the
fixed annulus $\mathcal A$, and
$\bar\partial f=0$.

\medskip
\noindent
\textit{\krfstep. Uniform curvature-weighted
estimate for the data.}

Let
\[
    \mathcal C_{j,\epsilon}
    =
    [\sqrt{-1}\Theta(H_{j,\epsilon}),
      \Lambda_{h_j}]
\]
act on $L_j$-valued $(n,1)$-forms. The first operator is
exterior multiplication by the curvature form and
$\Lambda_{h_j}$ is the adjoint of exterior multiplication by
$h_j$. In an $h_j$-unitary coframe diagonalizing the curvature,
wedging after contraction multiplies the component with
antiholomorphic index $a$ by its curvature eigenvalue, while
wedging first gives zero.

By \eqref{R12:jet-curvature},
\[
    \mathcal C_{j,\epsilon}
    \geq N\,\operatorname{Id}.
\]
We claim that
\begin{equation}\label{R12:data}
    \int_{D_j}
        e^{2br_j}
        \left\langle
            \mathcal C_{j,\epsilon}^{-1}f,
            f
        \right\rangle
        dV_{h_j}
    \leq C_{x,m,b},
\end{equation}
uniformly in $j$ and $\epsilon$.

To verify this estimate, we write
\[
    f=
    \sum_{\alpha=1}^n
    f_{\bar\alpha}\,
    d\bar z_\alpha\wedge e
    \otimes e^{\otimes(m-1)}
\]
in the fixed coordinate
neighborhood.
The coefficients $f_{\bar\alpha}$
are uniformly bounded and
supported in $\mathcal A$.

Let $C$ denote the positive form $\ii\Theta(H_{j,\epsilon})$
and $\xi=\sum f_{\bar\alpha}d\bar z_\alpha$.
The unitary computation above gives
\[
 \langle\mathcal C_{j,\epsilon}^{-1}f,f\rangle\,dV_{h_j}
  =|\xi|_C^2 |e^{\otimes(m-1)}|_{H_{j,\epsilon}}^2
       \frac{dV_{\rm E}}{n!},
\]
where $|\xi|_C$ is the dual norm. Indeed
$|e|_{k_j}^2=e^{-A_j}$ and
$dV_{h_j}=e^{A_j}dV_{\rm E}/n!$.
On $\mathcal A$, \eqref{R12:jet-curvature} gives
$|\xi|_C^2\le|\xi|_{g_{\rm E}}^2$. Since $|z|\ge r_1$ there,
$e^{-\lambda_\epsilon}\le r_1^{-2(n+1)}$, so
\eqref{R12:twist} yields
\[
 |e^{\otimes(m-1)}|_{H_{j,\epsilon}}^2
 \le C_{x,m}|e|_{k_j}^{2(m-1)}=C_{x,m}e^{-(m-1)A_j}.
\]

Consequently,
\[
\begin{aligned}
    &\int_{D_j}
        e^{2br_j}
        \left\langle
            \mathcal C_{j,\epsilon}^{-1}f,
            f
        \right\rangle dV_{h_j}\\
    &\qquad\leq
    C_{x,m}
    \int_Q e^{2br_j-(m-1)A_j}
        dV_{\rm E}.
\end{aligned}
\]
The right-hand side is uniformly
bounded by
\eqref{R12:mixed-weight-moments}.
This proves \eqref{R12:data}.

\medskip
\noindent
\textit{\krfstep\label{step:weighted-problem}. The complete weighted $\bar\partial$ problem.}

For fixed $j$ and $\epsilon$, we use the $L^2$ inner products
induced by $h_j$, $H_{j,\epsilon}$ and $dV_{h_j}$.
Let $\mathcal D_q$ denote distributional $\bar\partial$ on
$L_j$-valued $(n,q)$-forms with maximal $L^2$ domain.
On the orthogonal sum over all degrees we write
$D=\bigoplus_q\mathcal D_q$ and denote its Hilbert adjoint by
$D^*$. On $(n,1)$-forms these operators act as $\mathcal D_1$
and $\mathcal D_0^*$, respectively. We set
\[
 \mathcal V=\operatorname{Dom}\mathcal D_1
       \cap\operatorname{Dom}\mathcal D_0^*,\qquad
 \mathcal Q(v,w)=(Dv,Dw)+(D^*v,D^*w)\quad(v,w\in\mathcal V).
\]
By \cite[Lemma~4.4, p.~473]{Demailly1982Estimates} and
\eqref{R12:jet-curvature}, every smooth compactly supported
$L_j$-valued $(n,1)$-form $w$ satisfies
\begin{equation}\label{R12:jet-coercivity}
    \mathcal Q(w,w)
    \geq
    \int_{D_j}
        \langle\mathcal C_{j,\epsilon}w,w\rangle
        dV_{h_j}
    \geq N\|w\|^2.
\end{equation}
Since $h_j$ is complete,
\cite[Lemma~4.3, p.~473]{Demailly1982Estimates} gives density
of these forms in $\mathcal V$ for the norm
$(\|w\|^2+\mathcal Q(w,w))^{1/2}$.
For $w\in\mathcal V$, a subsequence of the approximating forms
converges almost everywhere to $w$. Fatou's lemma applied to
the nonnegative curvature integrand gives
\eqref{R12:jet-coercivity} for $w$.

Cauchy--Schwarz applied to $\mathcal C_{j,\epsilon}^{-1/2}f$
and $\mathcal C_{j,\epsilon}^{1/2}w$ gives
\[
\begin{aligned}
    |(f,w)|
    &\leq
    \left(
        \int_{D_j}
            \langle
                \mathcal C_{j,\epsilon}^{-1}f,f
            \rangle dV_{h_j}
    \right)^{1/2}\\
    &\quad\times
    \left(
        \int_{D_j}
            \langle
                \mathcal C_{j,\epsilon}w,w
            \rangle dV_{h_j}
    \right)^{1/2}\\
    &\leq C_{x,m,b}\mathcal Q(w,w)^{1/2},
\end{aligned}
\]
where we used \eqref{R12:data}
and \eqref{R12:jet-coercivity}.

Closedness of both operators makes $\mathcal V$ complete
in the graph norm, equivalent by \eqref{R12:jet-coercivity}
to $\mathcal Q(w,w)^{1/2}$. Riesz representation gives
a unique $v_0\in\mathcal V$ with
\begin{equation}\label{R12:jet-weak-equation}
    \mathcal Q(v_0,w)=(f,w)
\end{equation}
for every $w$ in that domain.

We claim that $Dv_0=0$.
We write
\[
    v_0=v_0^0+v_0^1,
    \qquad
    v_0^0\in\ker \mathcal D_1,
    \qquad
    v_0^1\in(\ker \mathcal D_1)^\perp.
\]
Since $\operatorname{im}\mathcal D_0\subset\ker \mathcal D_1$, we have
$(\mathcal D_0u,v_0^1)=0$ for all $u\in\operatorname{Dom}\mathcal D_0$,
so $v_0^1\in\ker \mathcal D_0^*$. Also $v_0^1=v_0-v_0^0$ belongs to
$\operatorname{Dom}\mathcal D_1$. Thus both components lie in $\mathcal V$.

As $Df=0$, testing
\eqref{R12:jet-weak-equation}
against $v_0^1$ gives
\[
    \mathcal Q(v_0^1,v_0^1)=0.
\]
By \eqref{R12:jet-coercivity},
$v_0^1=0$.
For every smooth compactly supported $L_j$-valued $(n,1)$-form
$w$, \eqref{R12:jet-weak-equation} now reads
\[
 (D^*v_0,D^*w)=(f,w).
\]
Thus the $L_j$-valued $(n,0)$-form $u_{j,\epsilon}=D^*v_0$
satisfies
\begin{equation}\label{R12:jet-dbar-equation}
    \bar\partial u_{j,\epsilon}=f
\end{equation}
in the sense of distributions.

\medskip
\noindent
\textit{\krfstep. Exponentially weighted
solution estimate.}

For $R>0$, we set
\[
    L_R=b\min\{r_j,R\},
    \qquad
    \rho_R=e^{L_R}.
\]
Both functions are bounded and Lipschitz. Since $r_j$ is a
distance function, \eqref{eq:real-complex-factors} gives
\[
 |\bar\partial L_R|_{h_j}^2
 =\tfrac12|dL_R|_{(h_j)_{\R}}^2\le\tfrac12 b^2
 \quad\text{almost everywhere}.
\]
For a bounded real-valued Lipschitz function $a$ on $(D_j,h_j)$,
we write $E_a u=\bar\partial a\wedge u$ and denote its pointwise
adjoint by $E_a^*$. We verify \eqref{eq:jet-product-rules}
for $(L_j,H_{j,\epsilon})$ on $(D_j,h_j)$.

Let $q\in\{0,1\}$ and $u\in\operatorname{Dom}\mathcal D_q$.
Since $h_j$ is complete, \cite[Chapter~VIII, Theorem~3.2(a)
and the end of \S3]{DemaillyCADG} gives smooth compactly
supported $L_j$-valued $(n,q)$-forms $u_k$ such that
\[
 u_k\to u,\qquad \mathcal D_q u_k\to\mathcal D_q u
 \quad\text{in }L^2.
\]
Since $a\in W^{1,\infty}_{\rm loc}(D_j)$, distributional
differentiation gives
\[
 \mathcal D_q(au_k)=a\mathcal D_q u_k+E_a u_k.
\]
As $a$ and $|\bar\partial a|_{h_j}$ are bounded,
\[
 au_k\to au,\qquad
 \mathcal D_q(au_k)\to a\mathcal D_q u+E_a u
 \quad\text{in }L^2.
\]
Closedness of $\mathcal D_q$ gives
$au\in\operatorname{Dom}\mathcal D_q$ and
$\mathcal D_q(au)=a\mathcal D_q u+E_a u$.

For $w\in\mathcal V$ and $u\in\operatorname{Dom}\mathcal D_0$,
the formula for $q=0$ gives
\[
\begin{aligned}
 (\mathcal D_0u,aw)
 &= (\mathcal D_0(au),w)-(E_a u,w)\\
 &= (u,a\mathcal D_0^*w-E_a^*w).
\end{aligned}
\]
Thus $aw\in\operatorname{Dom}\mathcal D_0^*$ by the definition
of the adjoint. Combining this with the formula for $q=1$,
we obtain $aw\in\mathcal V$ and
\begin{equation}\label{eq:jet-multiplier}
 D(aw)=aDw+E_a w,\qquad D^*(aw)=aD^*w-E_a^*w.
\end{equation}
In a unitary coframe,
$|E_a w|^2+|E_a^*w|^2=|\bar\partial a|_{h_j}^2|w|^2$.
Expanding \eqref{eq:jet-multiplier} for $a=\rho_R,\rho_R^2$
and using $\bar\partial\rho_R=\rho_R\bar\partial L_R$ gives
\begin{equation}\label{R12:jet-localization}
\begin{aligned}
    \mathcal Q(\rho_Rv_0,\rho_Rv_0)
    &=\operatorname{Re}
        \mathcal Q(v_0,\rho_R^2v_0)\\
    &\quad+
    \big\||\bar\partial L_R|_{h_j}
          \rho_Rv_0\big\|^2.
\end{aligned}
\end{equation}
Taking $w=\rho_R^2v_0$ in \eqref{R12:jet-weak-equation} yields
\[
 \mathcal Q(\rho_Rv_0,\rho_Rv_0)
 \le |(f,\rho_R^2v_0)|+\tfrac12 b^2\|\rho_Rv_0\|^2.
\]

Applying Cauchy--Schwarz as in Step~\ref{step:weighted-problem} to $\rho_R f$ and $\rho_R v_0$ gives
\[
\begin{aligned}
    |(f,\rho_R^2v_0)|
    &\leq
    \left(
        \int_{D_j}
            \rho_R^2
            \langle
                \mathcal C_{j,\epsilon}^{-1}f,f
            \rangle dV_{h_j}
    \right)^{1/2}\\
    &\quad\times
    \left(
        \int_{D_j}
            \langle
                \mathcal C_{j,\epsilon}\rho_Rv_0,
                \rho_Rv_0
            \rangle dV_{h_j}
    \right)^{1/2}.
\end{aligned}
\]
Since $\rho_R\leq e^{br_j}$,
equations \eqref{R12:data} and
\eqref{R12:jet-coercivity} give
\[
    |(f,\rho_R^2v_0)|
    \leq
    C_{x,m,b}
    \mathcal Q(\rho_Rv_0,\rho_Rv_0)^{1/2}.
\]

For $N>b^2$, \eqref{R12:jet-coercivity} gives
\[
 \tfrac12 b^2\|\rho_Rv_0\|^2
 \le \frac{b^2}{2N}\mathcal Q(\rho_Rv_0,\rho_Rv_0)
 \le \tfrac12\mathcal Q(\rho_Rv_0,\rho_Rv_0).
\]
Thus $X=\mathcal Q(\rho_Rv_0,\rho_Rv_0)^{1/2}$ satisfies
$X^2/2\le C_{x,m,b}X$, whence
\begin{equation}\label{R12:jet-weighted-energy}
    \mathcal Q(\rho_Rv_0,\rho_Rv_0)
    \leq C_{x,m,b},
\end{equation}
uniformly in $j$, $\epsilon$,
and $R$.

By \eqref{eq:jet-multiplier},
\[
 \rho_Ru_{j,\epsilon}=D^*(\rho_Rv_0)+E_{\rho_R}^*v_0 .
\]
Consequently,
\[
\begin{aligned}
    \|\rho_Ru_{j,\epsilon}\|
    &\leq
    \mathcal Q(\rho_Rv_0,\rho_Rv_0)^{1/2}
    +\frac{b}{\sqrt2}\|\rho_Rv_0\|\\
    &\leq C_{x,m,b},
\end{aligned}
\]
where the last inequality follows
from \eqref{R12:jet-coercivity}
and \eqref{R12:jet-weighted-energy}.

Letting $R\to\infty$ and using
monotone convergence, we obtain
\begin{equation}\label{R12:jet-weighted-solution}
    \int_{D_j}
        e^{2br_j}
        |u_{j,\epsilon}|_{h_j,H_{j,\epsilon}}^2
        dV_{h_j}
    \leq C_{x,m,b}.
\end{equation}

\medskip
\noindent
\textit{\krfstep. Passage to the singular
weight and vanishing of the first jet.}

We now fix $j$ and let
$\epsilon\downarrow0$.

By \eqref{R12:twist} and
$\lambda_\epsilon\leq0$, we have
\[
    H_{j,\epsilon}
    \geq c_x k_j^{m-1}.
\]
Thus, under the identification
with sections of $K_{D_j}^{\otimes m}$,
equation
\eqref{R12:jet-weighted-solution}
implies
\begin{equation}\label{R12:jet-unweighted-comparison}
    \int_{D_j}
        e^{2br_j}
        |u_{j,\epsilon}|_{k_j^m}^2
        dV_{h_j}
    \leq C_{x,m,b}.
\end{equation}

We set
\[
 \mathscr H_j=L^2(D_j,K_{D_j}^{\otimes m},k_j^m,
                      e^{2br_j}dV_{h_j}).
\]
By \eqref{R12:jet-unweighted-comparison}, there exist
$\epsilon_k\downarrow0$ and $u_j\in\mathscr H_j$ such that
\[
 u_{j,\epsilon_k}\rightharpoonup u_j
 \quad\text{in }\mathscr H_j.
\]
On a coordinate ball $B\Subset D_j$, let
$e=dz_1\wedge\cdots\wedge dz_n$. We set
\[
    W_{j,e}
    =e^{2br_j}|e^{\otimes m}|_{k_j^m}^2
      \frac{dV_{h_j}}{dV_{\rm E}}.
\]
Writing $u_{j,\epsilon_k}=F_{j,k}e^{\otimes m}$
and $u_j=F_je^{\otimes m}$ on $B$, we have
\[
    F_{j,k}\rightharpoonup F_j
    \quad\text{in }L^2(B,W_{j,e}\,dV_{\rm E}).
\]
Since $W_{j,e}$ is continuous and strictly positive,
for every $B'\Subset B$ we have
\[
    0<\inf_{B'}W_{j,e}
    \leq\sup_{B'}W_{j,e}<\infty.
\]
Consequently,
\[
    F_{j,k}\rightharpoonup F_j
    \quad\text{in }L^2(B',dV_{\rm E}).
\]
Thus $u_{j,\epsilon_k}\to u_j$ in distributions
on $D_j$, and \eqref{R12:jet-dbar-equation} gives
\[
    \bar\partial u_j=f.
\]

On $D_j\setminus\{x\}$ we set
\[
 \lambda_0=(n+1)\chi_0\log|z|^2,\qquad
 H_{j,0}=k_j^N b_j e^{-\lambda_0},
\]
where $\lambda_0$ is extended by zero outside $W$.
For each compact $K\subset D_j\setminus\{x\}$, let
$\mathscr H_{j,K}$ be the space of square-integrable
$L_j$-valued $(n,0)$-forms on $K$ with norm
\[
 \|v\|_{\mathscr H_{j,K}}^2
 =\int_K e^{2br_j}|v|_{h_j,H_{j,0}}^2\,dV_{h_j}.
\]
Since $H_{j,0}/k_j^{m-1}$ is bounded on $K$, the restriction
map $R_K\colon\mathscr H_j\to\mathscr H_{j,K}$ is bounded.
Thus
\[
 R_Ku_{j,\epsilon_k}\rightharpoonup R_Ku_j
 \quad\text{in }\mathscr H_{j,K}.
\]
On $K$, $H_{j,0}/H_{j,\epsilon_k}
=e^{\lambda_{\epsilon_k}-\lambda_0}\to1$ uniformly.
By weak lower semicontinuity and
\eqref{R12:jet-weighted-solution},
\[
\begin{aligned}
 \|R_Ku_j\|_{\mathscr H_{j,K}}^2
 &\le\liminf_{k\to\infty}
     \|R_Ku_{j,\epsilon_k}\|_{\mathscr H_{j,K}}^2\\
 &=\liminf_{k\to\infty}\int_K e^{2br_j}
     |u_{j,\epsilon_k}|_{h_j,H_{j,\epsilon_k}}^2\,dV_{h_j}
 \le C_{x,m,b}.
\end{aligned}
\]
Since the bound is independent of $K$, monotone convergence
along a compact exhaustion of $D_j\setminus\{x\}$ gives
\begin{equation}\label{R12:jet-singular-estimate}
    \int_{D_j\setminus\{x\}}
        e^{2br_j}
        |u_j|_{h_j,H_{j,0}}^2
        dV_{h_j}
    \leq C_{x,m,b}.
\end{equation}

Since $f=0$ near $x$, the coefficient $F_j$ in
$u_j=F_j e^{\otimes m}$ belongs to $L^2_{\rm loc}$ there and
satisfies $\bar\partial F_j=0$ in distributions.
For any $F\in L^2_{\rm loc}(B)$ on a coordinate ball
with $\bar\partial F=0$, let
$\eta_\delta(z)=\delta^{-2n}\eta(z/\delta)$, where
$\eta\in C_c^\infty(B_{\rm E}(0,1))$ is nonnegative with integral one.
For $B'\Subset B$ and $0<\delta<\operatorname{dist}_{\rm E}(B',\partial B)$,
\[
 \bar\partial(F*\eta_\delta)=(\bar\partial F)*\eta_\delta=0
 \quad\text{on }B',\qquad
 F*\eta_\delta\longrightarrow F\quad\text{in }L^2(B').
\]
For $B''\Subset B'$, \eqref{eq:psh-ball-mean} applied to
$|G|^2$ gives $\sup_{B''}|G|\le C_{B'',B'}\|G\|_{L^2(B')}$
for every holomorphic $G$ on $B'$. Applying this to differences
of the convolutions proves locally uniform convergence to a
holomorphic representative of $F$. We use this representative
for $F_j$ near $x$.

On a smaller closed ball, $h_j,k_j,b_j$ are smooth and
positive and $e^{2br_j}$ is positive and continuous.
Moreover, $\chi_0=1$ near $x$,
so that
\[
    e^{-\lambda_0}
    =
    |z|^{-2(n+1)}.
\]
It follows that
\begin{equation}\label{R12:jet-pole-integrability}
    \int_{|z|<r}
        |F_j(z)|^2
        |z|^{-2(n+1)}
        dV_{\rm E}
    <\infty
\end{equation}
for some $r>0$.

We claim that
\[
    F_j(0)=0,
    \qquad
    \frac{\partial F_j}{\partial z_\alpha}(0)=0
    \quad(1\leq\alpha\leq n).
\]

Indeed, suppose that $F_j$
is not identically zero, and
let $k$ be its order of vanishing
at the origin.
For its leading homogeneous polynomial $P_k$ we have
$s^{-k}F_j(s\zeta)\to P_k(\zeta)$ uniformly on the unit sphere.
Since $\int_{|\zeta|=1}|P_k|^2\,dS>0$, it follows that
$\int_{|\zeta|=1}|F_j(s\zeta)|^2\,dS\ge c_j s^{2k}$ for small $s$.

Using polar coordinates in
\eqref{R12:jet-pole-integrability},
we find that
\[
    \int_0^r
        s^{2k-2(n+1)+2n-1}\,ds
    =
    \int_0^r s^{2k-3}\,ds
\]
must be finite.
This is possible only if $k\geq2$. Thus the constant and linear
terms of $F_j$ vanish, as claimed.

By $\bar\partial u_j=f=\bar\partial(\chi s)$,
$\sigma_j=\chi s-u_j$ has distributionally holomorphic
coefficients in every local holomorphic frame. The preceding
argument gives holomorphic representatives that agree on overlaps
since they agree almost everywhere. As $\chi=1$ near $x$,
\[
 \sigma_j=(P(z)+O(|z|^2))e^{\otimes m}.
\]

\medskip
\noindent
\textit{\krfstep. Uniform weighted norm
of the interpolating section.}

By weak lower semicontinuity of the squared Hilbert norm
in \eqref{R12:jet-unweighted-comparison},
\[
    \int_{D_j}
        e^{2br_j}|u_j|_{k_j^m}^2
        dV_{h_j}
    \leq C_{x,m,b}.
\]

On $\supp\chi$, $|\chi P|$ is bounded, so in the metric $k_j^m$
\[
    |\chi s|_{k_j^m}^2
    \leq C_{x,m}e^{-mA_j}.
\]
Since
\[
    dV_{h_j}
    =
    \frac{e^{A_j}}{n!}dV_{\rm E},
\]
we obtain
\[
\begin{aligned}
    \int_{D_j}
        e^{2br_j}|\chi s|_{k_j^m}^2
        dV_{h_j}
    &\leq
    C_{x,m}
    \int_Q e^{2br_j-(m-1)A_j}
        dV_{\rm E} \leq C_{x,m,b},
\end{aligned}
\]
where the last inequality
follows from
\eqref{R12:mixed-weight-moments}. Therefore
\begin{equation}\label{R12:weighted}
    \int_{D_j}
        e^{2br_j}|\sigma_j|_{k_j^m}^2
        dV_{h_j}
    \leq C_{x,m,b}.
\end{equation}

\medskip
\noindent
\textit{\krfstep. Uniform global pointwise
bound.}

We set
\[
    q_j=|\sigma_j|_{k_j^m}^2.
\]
Since $\ii\Theta(k_j^m)=m h_j$, \eqref{eq:section-norm-lap}
gives $\Delta_{(h_j)_{\R}} q_j\ge-2mn q_j$.
Applying \eqref{eq:local-section-mean} at radius one gives
\[
 q_j(y)\le\frac{C_{n,m}}{\Vol_{h_j}(B_{h_j}(y,1))}
           \int_{B_{h_j}(y,1)}q_j\,dV_{h_j}.
\]

For $z\in B_{h_j}(y,1)$,
the triangle inequality gives
\[
    r_j(z)\geq r_j(y)-1.
\]
Hence, by \eqref{R12:weighted},
\[
\begin{aligned}
    \int_{B_{h_j}(y,1)}
        q_j\,dV_{h_j}
    &\leq
    e^{-2b(r_j(y)-1)}
    \int_{D_j}e^{2br_j}q_j\,dV_{h_j}\\
    &\leq C_{x,m,b}e^{-2br_j(y)}.
\end{aligned}
\]

Combining this with
\eqref{R12:ball}, we conclude
that
\begin{equation}\label{R12:jet-global-decay}
    |\sigma_j(y)|_{k_j^m}^2
    \leq
    C_{x,m,b}
    e^{-(2b-\beta_n)r_j(y)}.
\end{equation}
Since $2b>\beta_n$, this implies
\[
    \sup_{D_j}|\sigma_j|_{k_j^m}^2
    \leq C_{x,m,b},
\]
uniformly in $j$.

The choice of $b$ depends only on $\beta_n$, and
$N=m-\ell-1>b^2$ suffices for each of the $n+1$
polynomials. Taking the maximum of their bounds gives
\eqref{R12:jet-uniform-bound} with the same $m$ and all
sufficiently large $j$.
\end{proof}

The jets now give a projective map with controlled differential
at $x$.

\begin{corollary}\label{R12:projective-jets}
Under the hypotheses of
Proposition~\ref{R12:jet}, there
exist sections
$\sigma_{j,0},\ldots,\sigma_{j,n}$
of a common fixed degree $m$
such that
\begin{equation}\label{R12:normalized-section-sum}
    S_j=
    \sum_{\alpha=0}^n
        |\sigma_{j,\alpha}|_{k_j^m}^2
    \leq1
    \qquad\text{on }D_j.
\end{equation}

On the open set
\[
    D_j^\circ=\{S_j>0\},
\]
the sections define a holomorphic
map
\[
    \Phi_j:D_j^\circ\longrightarrow\CP^n,
    \qquad
    \Phi_j=
    [\sigma_{j,0}:\cdots:\sigma_{j,n}].
\]
If $\omega_{\rm FS}$ is normalized
by the local potential
$\log(1+|w|^2)$, then
\begin{equation}\label{R12:projective-curvature-identity}
    \ddbar\log S_j
    =
    \Phi_j^*\omega_{\rm FS}-mh_j
    \qquad\text{on }D_j^\circ.
\end{equation}
Moreover,
\begin{equation}\label{R12:projective-center}
    \Phi_j(x)=[1:0:\cdots:0],
    \qquad
    (\Phi_j^*\omega_{\rm FS})_x
    =
    (g_{\rm E})_x.
\end{equation}
Finally, there exists $c_x>0$,
independent of $j$, such that
\begin{equation}\label{R12:projective-center-lower}
    S_j(x)\geq c_x.
\end{equation}
\end{corollary}

\begin{proof}
Multiplying the sections of Proposition~\ref{R12:jet} by
$c=(1+(n+1)C_{x,m})^{-1/2}$ gives
\eqref{R12:normalized-section-sum} by
\eqref{R12:jet-uniform-bound}.

In any local holomorphic frame $e$ of $K_{D_j}$ we write
\[
    \sigma_{j,\alpha}
    =
    f_{j,\alpha}e^{\otimes m}.
\]
Then
\[
    S_j
    =
    |e|_{k_j}^{2m}
    \sum_{\alpha=0}^n
        |f_{j,\alpha}|^2.
\]
Taking $\ddbar\log$ on $D_j^\circ$ and using \eqref{R12:canonical-curvature} gives
\[
\begin{aligned}
    \ddbar\log S_j
    &=
    \ddbar\log
        \left(
            \sum_{\alpha=0}^n
                |f_{j,\alpha}|^2
        \right)
    +m\ddbar\log|e|_{k_j}^2\\
    &=
    \Phi_j^*\omega_{\rm FS}-mh_j.
\end{aligned}
\]
This proves
\eqref{R12:projective-curvature-identity}.

In the coordinate frame at $x$, \eqref{R12:jet-constant} and \eqref{R12:jet-linear} give after rescaling
\[
    f_{j,0}(z)=c+O(|z|^2),
    \qquad
    f_{j,\alpha}(z)
        =cz_\alpha+O(|z|^2)
\]
for $1\leq\alpha\leq n$.
In particular, $f_{j,0}(x)=c\ne0$.

In the affine chart $[1:w_1:\cdots:w_n]$, $\Phi_j$ has coordinates
\[
    \left(
        \frac{f_{j,1}}{f_{j,0}},
        \ldots,
        \frac{f_{j,n}}{f_{j,0}}
    \right)
    =
    z+O(|z|^2).
\]
Thus its differential at $x$
is the identity in the chosen
coordinates.
This proves
\eqref{R12:projective-center}.

Finally,
\[
    S_j(x)
    =
    c^2|e(x)|_{k_j}^{2m}
    =
    c^2e^{-mA_j(x)}.
\]
Thus $S_j(x)\ge c^2 e^{-m C_{Q^+}}$ by
\eqref{R12:local-reference-bounds}, proving
\eqref{R12:projective-center-lower}.
\end{proof}

\subsubsection{Transfer to the evolving metrics}
\label{sec:varying-reference-transfer}

In the argument of Lemma~\ref{lem:projective-local} we now
allow both the Einstein metric and the sections to vary with
$j$. The main point is to obtain a common neighborhood on
which the projective differentials remain nondegenerate.

\begin{proposition}\label{R12:transfer}
Let $h_j$ be the complete normalized negative Einstein metrics
above, with \eqref{R12:vol} for a fixed $v$ as in \textup{(Z)}.
Suppose that \eqref{R12:twist} holds at each point of $M$.

Let $g_j(t)$ be smooth instantaneously
complete K\"ahler--Ricci flows on
$D_j$ for $0<t<S$. We set
\[
    F_j^h(t)
    =
    \log\frac{g_j(t)^n}{t^nh_j^n}.
\]
Then, for every compact subset
$E\Subset M$ and every fixed smooth
Hermitian metric $b_0$ defined on
a neighborhood of $E$, there exist
constants $A_E,C_E>0$, independent
of $j$ and of the flows $g_j$, such
that
\begin{equation}\label{R12:trans}
    \tr_{g_j(t)}b_0
    \leq
    \frac{C_E}{t}
    \exp(A_EF_j^h(t))
\end{equation}
on $(0,S)\times E$ for all
sufficiently large $j$.

In particular, there exist positive
constants $c_E$ and $C_E'$ such that
\begin{equation}\label{R12:reference-equivalence}
    c_Eb_0\leq h_j\leq C_E'b_0
    \qquad\text{on }E
\end{equation}
for all sufficiently large $j$.
\end{proposition}

\begin{proof}
We write
\[
    P_j=\partial_t-\Delta_{g_j(t)}.
\]
Since $h_j$ is a complete normalized
negative K\"ahler--Einstein metric,
the complete volume comparison
\eqref{eq:volume}, applied with
reference volume form $h_j^n$,
gives
\begin{equation}\label{R12:relative-volume-positive}
    F_j^h\geq0.
\end{equation}

The evolution in \eqref{eq:volume} with
$\theta_{h_j^n}=h_j$ gives
\begin{equation}\label{R12:relative-volume-evolution}
    P_jF_j^h
    =
    \tr_{g_j}h_j-\frac nt.
\end{equation}

We fix $x\in E$. We take the centered chart of
Proposition~\ref{R12:jet} and the normalized sections of
Corollary~\ref{R12:projective-jets}, of degree $m=m_x$
independent of $j$. With $S_j$ as in
\eqref{R12:normalized-section-sum}, let $\Phi_j$ be their
projective map on $D_j^\circ=\{S_j>0\}$. We set
\[
 B_j=\Phi_j^*\omega_{\rm FS},\qquad H_j=\tr_{g_j}B_j,
\]
using the potential $\log(1+|w|^2)$ in the chart $[1:w]$.

By \eqref{R12:projective-curvature-identity},
we have
\begin{equation}\label{R12:transfer-curvature}
    \ddbar\log S_j=B_j-mh_j
    \qquad\text{on }D_j^\circ.
\end{equation}

\medskip
\noindent
\textit{\krfstep. Uniform projective
nondegeneracy on a fixed neighborhood.}

We first show that there exists
a neighborhood $U_x$ of $x$,
independent of $j$, on which
\begin{equation}\label{R12:local}
    S_j\geq c_x,
    \qquad
    B_j\geq c_xb_0
\end{equation}
for a constant $c_x>0$ independent
of $j$.

We write
\[
    \sigma_{j,\alpha}
    =
    f_{j,\alpha}e^{\otimes m},
    \qquad
    e=dz_1\wedge\cdots\wedge dz_n,
\]
in the fixed coordinate
neighborhood.

On the cube $Q$, \eqref{R12:normalized-section-sum}
and \eqref{R12:local-reference-bounds} give
\[
 \sum_{\alpha=0}^n|f_{j,\alpha}|^2
   =e^{mA_j} S_j\le e^{m C_{Q^+}} .
\]
The Cauchy estimates therefore bound the first two derivatives
of the $f_{j,\alpha}$ on a fixed smaller ball about zero.
By \eqref{R12:jet-constant} and \eqref{R12:jet-linear} with
the common multiplier $c$ of Corollary~\ref{R12:projective-jets},
$f_{j,0}(0)=c>0$. On a fixed smaller ball,
$|f_{j,0}|\ge c/2$ and $S_j\ge e^{-m C_{Q^+}}c^2/4$.
There $\Phi_j=[1:w_j]$ with
$w_j=(f_{j,1},\ldots,f_{j,n})/f_{j,0}$, so $w_j(0)=0$,
$dw_j(0)=I$ and the second derivatives of $w_j$ are bounded
independently of $j$. Shrinking once more, we have $|w_j|\le1$
and $\|dw_j-I\|\le1/2$. Since
$\ddbar\log(1+|w|^2)\ge\frac14\ddbar|w|^2$ on the unit ball,
$B_j\ge g_{\rm E}/16$ there in the source coordinates.
Comparison with the fixed $b_0$ gives \eqref{R12:local}.

\medskip
\noindent
\textit{\krfstep. The weighted parabolic
Schwarz inequality.}

Since $\omega_{\rm FS}$ has constant holomorphic
sectional curvature $2$, Proposition~\ref{prop:parabolic-schwarz}
gives
\begin{equation}\label{R12:transfer-schwarz}
    P_j\log H_j\leq 2H_j
    \qquad\text{where }H_j>0.
\end{equation}

Since $S_j$ is independent of
time, \eqref{R12:transfer-curvature}
gives
\begin{equation}\label{R12:transfer-S-evolution}
    P_j\log S_j
    =
    m\tr_{g_j}h_j-H_j.
\end{equation}

On $D_j^\circ$ we set
\[
    Z_j
    =
    S_j^3
    e^{-3mF_j^h}
    H_j.
\]

In a local holomorphic frame $e^{\otimes m}$, we set
\[
    L_j=\sum_{\alpha=0}^n |f_{j,\alpha}|^2.
\]
On $\{L_j>0\}$, we have $B_j=\ddbar\log L_j$
and $S_j=|e|_{k_j}^{2m}L_j$. Hence
\[
    S_j^3 B_j
    =|e|_{k_j}^{6m}
    \left(
        L_j^2\ddbar L_j
        -L_j\ii\partial L_j\wedge\bar\partial L_j
    \right).
\]
The right-hand side is smooth and vanishes on
$\{L_j=0\}$. Consequently,
\[
    Z_j=e^{-3mF_j^h}\tr_{g_j}(S_j^3B_j)
\]
extends smoothly by zero across the common zero set
of the sections, as a nonnegative function on
$(0,S)\times D_j$.

On the open set where $Z_j>0$,
equations
\eqref{R12:relative-volume-evolution},
\eqref{R12:transfer-schwarz}, and
\eqref{R12:transfer-S-evolution}
give
\begin{align*}
    P_j\log Z_j
    &=
    3P_j\log S_j
    -3mP_jF_j^h
    +P_j\log H_j \\ & \leq
    3m\tr_{g_j}h_j-3H_j 
    -3m\left(
        \tr_{g_j}h_j-\frac nt
    \right)
    +2H_j =
    \frac{3mn}{t}-H_j.
\end{align*}

Since $S_j\leq1$
and $F_j^h\geq0$, we have
\[
    Z_j\leq H_j
    \qquad\text{on }D_j^\circ.
\]
It follows that
\[
    P_j\log Z_j
    \leq\frac{3mn}{t}-Z_j
\]
where $Z_j>0$.

Using the identity
\[
    P_jZ_j
    =
    Z_jP_j\log Z_j
    -
    \frac{|\partial Z_j|_{g_j}^2}{Z_j},
\]
we obtain
\begin{equation}\label{R12:transfer-logistic}
    P_jZ_j
    \leq
    \frac{3mn}{t}Z_j-Z_j^2.
\end{equation}

This inequality also holds at
points where $Z_j=0$.
Indeed, at such a point,
nonnegativity and smoothness of $Z_j$
give
\[
    \partial_t Z_j=0,
    \qquad
    \Delta_{g_j}Z_j\geq0.
\]

\medskip
\noindent
\textit{\krfstep. The complete-flow
maximum principle.}

We fix $0<\varepsilon<S'<S$.
By completeness of $g_j(t)$ and
Lemma~\ref{lem:dist},
Lemma~\ref{lem:max}\textup{(ii)} applies to
\eqref{R12:transfer-logistic} with
\[
    Q=Z_j,\qquad Z=0,\qquad
    a=3mn,\qquad d=1,\qquad e=0.
\]
It follows that
\[
    (t-\varepsilon)Z_j(t)\leq 1+3mn
    \qquad\text{on }[\varepsilon,S']\times D_j.
\]
Since $S'<S$ is arbitrary, letting
$\varepsilon\downarrow0$ gives
\begin{equation}\label{R12:transfer-global-bound}
    Z_j(t)\leq\frac{1+3mn}{t}
    \qquad\text{on }(0,S)\times D_j.
\end{equation}

\medskip
\noindent
\textit{\krfstep. Local tensor estimates.}

On the fixed neighborhood $U_x$,
equation \eqref{R12:local} gives
\[
    S_j\geq c_x,
    \qquad
    B_j\geq c_xb_0.
\]
Consequently,
\eqref{R12:transfer-global-bound}
implies
\[
    c_x^4e^{-3mF_j^h}
    \tr_{g_j}b_0
    \leq
    \frac{1+3mn}{t}.
\]
Hence
\[
    \tr_{g_j}b_0
    \leq
    \frac{C_x}{t}e^{3mF_j^h}
    \qquad\text{on }U_x.
\]

For a finite cover $U_{x_i}$ of $E$ we take the maximum of
the corresponding threshold indices and set
$A_E=\max_i3m_{x_i}$, $C_E=\max_i C_{x_i}$.
Since $F_j^h\ge0$ by \eqref{R12:relative-volume-positive},
we obtain
\[
    \tr_{g_j(t)}b_0
    \leq
    \frac{C_E}{t}
    e^{A_EF_j^h(t)}
    \qquad\text{on }E.
\]
This proves \eqref{R12:trans}.

\medskip
\noindent
\textit{\krfstep. Application to the
reference Einstein metrics.}

We apply \eqref{R12:trans} to the complete
K\"ahler--Ricci flows
\[
    g_j(t)=th_j.
\]
Since $\partial_t(th_j)=h_j=-\Ric(th_j)$, these solve \eqref{eq:main-flow}.

For these flows,
\[
    F_j^h(t)
    =
    \log\frac{(th_j)^n}{t^nh_j^n}
    =0.
\]
Therefore \eqref{R12:trans} gives
\[
    t^{-1}\tr_{h_j}b_0
    =
    \tr_{th_j}b_0
    \leq\frac{C_E}{t}.
\]
Thus
\[
    \tr_{h_j}b_0\leq C_E,
\]
and consequently
\begin{equation}\label{R12:reference-lower}
    h_j\geq c_Eb_0
    \qquad\text{on }E.
\end{equation}

Let
$\lambda_{j,1},\ldots,\lambda_{j,n}$
denote the eigenvalues of $h_j$
with respect to $b_0$.

By \eqref{R12:reference-lower},
\[
    \lambda_{j,\alpha}\geq c_E.
\]
On the other hand, the upper
volume bound in \eqref{R12:vol}
and the smooth positivity of
$b_0$ give
\[
    \prod_{\alpha=1}^n
        \lambda_{j,\alpha}
    =
    \frac{h_j^n}{b_0^n}
    \leq C_E''.
\]
It follows that
\[
    \lambda_{j,\alpha}
    \leq C_E''c_E^{1-n}
    \qquad(1\leq\alpha\leq n).
\]
This gives \eqref{R12:reference-equivalence}.
\end{proof}

We next combine these local bounds with monotonicity of the
Einstein volumes.

\begin{corollary}\label{R12:Ein}
Under the hypotheses of
Proposition~\ref{R12:transfer},
the metrics $h_j$ converge
smoothly locally on $M$ to a
K\"ahler metric $h_*$ satisfying
\[
    \Ric(h_*)=-h_*.
\]
For every $w\in\mathcal A_\mu$, the class of stationary
viscosity subsolutions of \eqref{eq:stationary} relative to $\mu$,
we have
\begin{equation}\label{R12:stationary-maximality}
    e^w\mu\leq h_*^n.
\end{equation}
\end{corollary}

\begin{proof}
On $D_j$ the function $w_j=\log(h_{j+1}^n/\mu)$ satisfies
$\theta_\mu+\ddbar w_j=h_{j+1}$ and $h_{j+1}^n=e^{w_j}\mu$.
Applying \eqref{eq:stationary-volume-lower} to $w_j$ and the
complete solution $t h_j$ of \eqref{eq:main-flow} gives
\begin{equation}\label{R12:reference-volume-monotonicity}
    h_{j+1}^n\leq h_j^n
    \qquad\text{on }D_j.
\end{equation}

We fix a relatively compact holomorphic coordinate ball
$B\Subset M$. For all sufficiently large $j$, we write
\[
    h_j^n=e^{A_j}dV_{\rm E}.
\]
Since $\Ric(h_j)=-h_j$, we have
\[
    h_j=\ddbar A_j.
\]
By our volume convention
\eqref{eq:euclidean-volume-convention}, the functions
$A_j$ therefore satisfy
\begin{equation}\label{R12:reference-local-MA}
    \det\bigl((A_j)_{\alpha\bar\beta}\bigr)=e^{A_j}.
\end{equation}

By \eqref{R12:reference-equivalence}, on every
smaller coordinate ball $B'\Subset B$, we have
\begin{equation}\label{R12:reference-local-ellipticity}
    c_{B'}I
    \leq \bigl((A_j)_{\alpha\bar\beta}\bigr)
    \leq C_{B'}I,
\end{equation}
where $c_{B'},C_{B'}>0$ are independent of $j$.
On $B'\times[0,1]$ we set $\widetilde g_j(s)=(1+s)h_j$.
Since
\[
 \partial_s\widetilde g_j=h_j=-\Ric(h_j)
 =-\Ric(\widetilde g_j),
\]
$\widetilde g_j$ solves \eqref{eq:main-flow}. By
\eqref{R12:reference-local-ellipticity}, these metrics are
uniformly equivalent to the Euclidean metric on $B'\times[0,1]$.
Applying \cite[Corollary~1.2]{ShermanWeinkove2012} at $s=1$
on balls compactly contained in $B'$ gives, for every
$B''\Subset B'$ and every integer $k\ge0$,
\[
 \|h_j\|_{C^k(B'')}=\tfrac12
 \|\widetilde g_j(1)\|_{C^k(B'')}\le C_{k,B'',B'}.
\]
By \eqref{R12:reference-local-MA},
$A_j=\log\det((h_j)_{\alpha\bar\beta})$. The uniform lower
bound in \eqref{R12:reference-local-ellipticity} therefore
gives local bounds of every order for $A_j$.
Hence $(A_j)$ is precompact in $C^\infty_{\rm loc}(B)$.
By \eqref{R12:reference-volume-monotonicity} and the same
lower bound, $A_j\downarrow A_*$ pointwise for a finite
function $A_*$. Every convergent subsequence has limit $A_*$,
so
\[
    A_j\longrightarrow A_*
    \qquad\text{in }C^\infty_{\rm loc}(B).
\]
It follows that the metrics $h_j$ converge smoothly
locally on $M$ to a K\"ahler metric $h_*$, whose
positivity follows from
\eqref{R12:reference-equivalence}.
Passing to the limit in $\Ric(h_j)=-h_j$ yields
\[
    \Ric(h_*)=-h_*.
\]

For $w\in\mathcal A_\mu$, \eqref{eq:stationary-volume-lower}
applied to $w|_{D_j}$ and the complete solution $t h_j$ of
\eqref{eq:main-flow} gives $e^w\mu\le h_j^n$ on $D_j$.
Passing to the limit yields \eqref{R12:stationary-maximality}.
Conversely, $w_*=\log(h_*^n/\mu)$ satisfies
$\theta_\mu+\ddbar w_*=-\Ric(h_*)=h_*$ and
$e^{w_*}\mu=h_*^n$. Thus $w_*$ solves \eqref{eq:stationary}
relative to $\mu$, and
\[
 h_*^n=e^{w_*}\mu=\sup_{w\in\mathcal A_\mu}e^w\mu
 \quad\text{pointwise on }M.
\]
\end{proof}

\subsubsection{Proof of the smooth flow
correspondence}

\begin{proof}[Proof of Theorem~\ref{R12:smooth}]
The implication \textup{(i)}
$\Longrightarrow$\textup{(ii)}
follows by taking $T=0$.

Suppose that \textup{(ii)} holds. By the weak
zero-current correspondence established in
Theorem~\ref{thm:v14-stationary}, the metric
$g_0(1)$ satisfies
\[
    g_0(t)=tg_0(1),\qquad
    \Ric(g_0(1))=-g_0(1).
\]
This proves \textup{(ii)}$\Longrightarrow$\textup{(iii)}.

Suppose next that \textup{(iii)}
holds, and let $\eta$ be the
corresponding negative
K\"ahler--Einstein metric.
Taking
\[
    \nu=\eta^n,
\]
we have
\[
    \theta_\nu
    =
    \ddbar\log\nu
    =
    -\Ric(\eta)
    =
    \eta.
\]
Consequently,
\[
    \theta_\nu>0,
    \qquad
    \theta_\nu^n=\nu.
\]
This proves \textup{(iii)}
$\Longrightarrow$\textup{(iv)}.

It remains to prove
\textup{(iv)}$\Longrightarrow$\textup{(i)}.

We fix a smooth positive volume form $\nu$ satisfying
\[
    \theta=\ddbar\log\nu>0,
    \qquad
    \theta^n\geq\nu.
\]

\medskip
\noindent
\textit{\krfstep\label{step:exhaustion-flows}. Construction of the exhaustion flows.}

Let $T=\alpha+\ddbar\psi$ be a positive closed
$(1,1)$-current with vanishing Lelong numbers.
By Lemma~\ref{lem:closed-comparison}, there exist
an exhaustion $\{D_j\}$ of $M$ of the type prescribed
by condition~\ref{cond:intro-exhaustion} or
condition~\ref{cond:intro-proper-map}, positive
numbers $\varepsilon_j\downarrow0$, and
instantaneously complete K\"ahler--Ricci flows
\[
    g_j(t)=\alpha+(t+\varepsilon_j)\theta
                     +\ddbar U_j(t)
\]
on $(0,\infty)\times D_j$, satisfying
\[
    \partial_tU_j=\log\frac{g_j(t)^n}{\nu}.
\]
The potentials $U_j$ decrease pointwise to the
maximal potential $U$ associated with $T$.

When necessary we keep the components containing a fixed
base point, starting once it belongs to $D_j$. These components
increase and exhaust $M$. Indeed, paths from the base point
to the centers of a finite cover of a given compact set by
relatively compact coordinate balls, together with the closed
balls, lie in some $D_j$. Completeness is preserved on each
component.

Writing $V_j=U_j-I$ and $F_j=\partial_tV_j$, we have
\[
    F_j\geq0,\qquad \partial_tF_j\leq0.
\]
Moreover, Lemma~\ref{lem:closed-comparison} gives
\begin{equation}\label{R12:smooth-scalar-L1}
    \sup_{t\in[a,S]}
    \|V_j(t)\|_{L^1(E,\nu)}
    \leq C_{E,a,S}
\end{equation}
and, for every $1\leq p<\infty$,
\begin{equation}\label{R12:smooth-density-Lp}
    \sup_{t\in[a,S]}
    \|e^{F_j(t)}\|_{L^p(E,\nu)}
    \leq C_{E,a,S,p},
\end{equation}
where $E\Subset M$, $0<a<S<\infty$, and $j$ is
sufficiently large.

\medskip
\noindent
\textit{\krfstep. Complete Einstein reference metrics.}

On the same domains $D_j$, we consider the complete
K\"ahler metrics of bounded curvature
\[
    b_j^0=\theta+\ddbar v_j
\]
constructed in the proof of
Lemma~\ref{lem:closed-comparison}.
By \eqref{eq:exhaustion-reference-volume},
\[
    \log\frac{(b_j^0)^n}{\nu}
    =(d+1)v_j+\ell_j,
    \qquad \ell_j\in C^\infty(\overline D_j),
\]
where $d=n$ in case~\ref{cond:intro-exhaustion}
and $d=\dim_{\C}B$ in case~\ref{cond:intro-proper-map}.

Since $v_j$ is plurisubharmonic, we obtain
\[
\begin{aligned}
    -\Ric(b_j^0)+\ddbar(-\ell_j)
    &=\theta+(d+1)\ddbar v_j\\
    &\geq b_j^0.
\end{aligned}
\]
The function $\ell_j$ is bounded on $D_j$.
Thus Lemma~\ref{lem:fixed-domain-existence}, applied
with initial form $A=0$, gives a unique instantaneously
complete immortal K\"ahler--Ricci flow $q_j(t)$
with weak initial trace zero.

For every $\lambda>0$, the rescaled flow
$\lambda^{-1}q_j(\lambda t)$ has the same initial
trace and is instantaneously complete. By uniqueness,
\[
    q_j(\lambda t)=\lambda q_j(t).
\]
Consequently,
\[
    q_j(t)=th_j,\qquad h_j=q_j(1),
    \qquad \Ric(h_j)=-h_j,
\]
where $h_j$ is complete.

Applying the volume comparison \eqref{eq:volume}
to $q_j(t)=th_j$ with reference volume form $\nu$
gives
\begin{equation}\label{R12:smooth-volume-floor}
    h_j^n\geq\nu
    \qquad\text{on }D_j.
\end{equation}
Comparison on coordinate balls as in the proof of
\eqref{R12:vol} supplies the upper bound there with
$\mu=\nu$ and $v=0$. On each fixed cube $Q$, the positive
minimum eigenvalue of $\theta$ relative to $g_{\rm E}$
allows the choice $b_j=k_\nu^\ell|_{D_j}$ made before
Proposition~\ref{R12:jet}. The integer $\ell$ may depend
on the cube and cutoff but is independent of $j$.
This verifies \eqref{R12:twist}, so
Proposition~\ref{R12:transfer} and Corollary~\ref{R12:Ein}
apply.

\medskip
\noindent
\textit{\krfstep. Local ellipticity and smooth convergence.}

We set
\[
    F_j^h(t)=\log\frac{g_j(t)^n}{t^nh_j^n}.
\]
By \eqref{eq:volume} with reference volume $h_j^n$ and
\eqref{R12:smooth-volume-floor}, we have
\begin{equation}\label{R12:smooth-relative-density}
    0\leq F_j^h
    =F_j-\log\frac{h_j^n}{\nu}
    \leq F_j.
\end{equation}

We fix $E\Subset M$ and a smooth positive Hermitian
metric $b_0$ on a neighborhood of $E$.
Proposition~\ref{R12:transfer} therefore gives
\begin{equation}\label{R12:smooth-inverse-trace}
    \tr_{g_j(t)}b_0
    \leq\frac{C_E}{t}\exp(A_EF_j(t)).
\end{equation}
In particular, on $[a,S]\times E$,
\[
    \tr_{g_j(t)}b_0
    \leq C_{E,a}(1+e^{F_j(t)})^{A_E}.
\]
This is precisely assumption \textup{(iii)} of
Lemma~\ref{lem:local-ellipticity}.

For $1\le p<\infty$, \eqref{R12:smooth-inverse-trace} and
\eqref{R12:smooth-density-Lp} with exponent
$\max\{1,p A_E\}$ give a uniform $L^p(E,\nu)$ bound for the
inverse trace on $[a,S]$.
Furthermore, by \eqref{eq:matrix-trace-control}
and $g_j^n=t^ne^{F_j}\nu$,
\[
\begin{aligned}
    \tr_{b_0}g_j
    &\leq n\frac{g_j^n}{b_0^n}
                  (\tr_{g_j}b_0)^{n-1}\\
    &\leq C_{E,a,S}
       \exp\bigl((1+(n-1)A_E)F_j\bigr).
\end{aligned}
\]
Hence
\begin{equation}\label{R12:smooth-forward-trace-Lp}
    \sup_{t\in[a,S]}
    \|\tr_{b_0}g_j(t)\|_{L^p(E,\nu)}
    \leq C_{E,a,S,p}
\end{equation}
for every finite $p\geq1$.

The final assertion of
Lemma~\ref{lem:closed-comparison} now yields
\[
\begin{aligned}
    U_j&\longrightarrow U,\\
    g_j&\longrightarrow
       g_T:=\alpha+t\theta+\ddbar U
\end{aligned}
\qquad\text{in }
C^\infty_{\mathrm{loc}}((0,\infty)\times M),
\]
with $g_T(t)>0$ for every $t>0$.

Passing to the limit in the scalar equation gives
\[
    \partial_tU=\log\frac{g_T(t)^n}{\nu},
\]
and therefore
\[
    \partial_tg_T
    =\theta+\ddbar\log\frac{g_T^n}{\nu}
    =-\Ric(g_T).
\]
By Theorem~\ref{v5:thm:perron},
$U(t)\to\psi$ in $L^1_{\mathrm{loc}}(M)$ as
$t\downarrow0$. Consequently,
\[
    g_T(t)\rightharpoonup T
    \qquad\text{as }t\downarrow0.
\]
Since the estimates hold on arbitrary compact
positive-time cylinders, the canonical evolution
is immortal.

This proves
\textup{(iv)}$\Longrightarrow$\textup{(i)}
and the asserted smooth convergence of the
complete exhaustion flows.

For a Stein manifold, condition~\ref{cond:intro-exhaustion}
follows from the \hyperlink{krf-stein-exhaustion}{regular sublevel
set construction} in Subsection~\ref{sec:stein-exhaustion-criterion}.
\end{proof}

\begin{corollary}\label{R12:canonical-Einstein}
Suppose that $M$ satisfies either
condition~\ref{cond:intro-exhaustion}
or condition~\ref{cond:intro-proper-map}
and that one of the equivalent
conditions in
Theorem~\ref{R12:smooth} holds.

Then there exists a distinguished
normalized negative
K\"ahler--Einstein metric $h_*$
on $M$ characterized by
\[
    g_0(t)=th_*
    \qquad(t>0).
\]
Moreover, if $\eta$ is any
K\"ahler metric on $M$ satisfying
$\Ric(\eta)=-\eta$, then
\begin{equation}\label{R12:maximal-Einstein-volume}
    \eta^n\leq h_*^n.
\end{equation}

The metric $h_*$ is the smooth
local limit of the complete
normalized negative Einstein
metrics on the exhaustion
domains constructed in the proof
of Theorem~\ref{R12:smooth}.
\end{corollary}

\begin{proof}
We fix a smooth positive volume form $\nu$ on $M$ and let
$\theta=\ddbar\log\nu$. By Theorem~\ref{R12:smooth} and
\eqref{eq:canonical-zero-stationary},
\[
 g_0(t)=t(\theta+\ddbar\varphi_*),\qquad
 \varphi_*(x)=\sup_{w\in\mathcal A_\nu}w(x).
\]
Let $\mu$ be the volume form used in Corollary~\ref{R12:Ein}.
By that corollary, $h_j\to h_*$ in $C^\infty_{\rm loc}(M)$
and $\Ric(h_*)=-h_*$. For $w\in\mathcal A_\nu$,
\eqref{eq:scalar-gauge-change} gives
$v=w+\log(\nu/\mu)\in\mathcal A_\mu$. Hence
\eqref{R12:stationary-maximality} yields
\[
 e^w\nu=e^v\mu\leq h_*^n.
\]
By \eqref{eq:ricci-density}, $w_*=\log(h_*^n/\nu)$ solves
\eqref{eq:stationary} and gives equality. Thus
$\varphi_*=w_*$ and $\theta+\ddbar\varphi_*=h_*$.
For any K\"ahler metric $\eta$ with $\Ric(\eta)=-\eta$,
$\log(\eta^n/\nu)$ also solves \eqref{eq:stationary}.
The same inequality gives \eqref{R12:maximal-Einstein-volume}.
\end{proof}

\begin{remark}\label{rem:R12-volume-not-tensor}
Equality of the volume forms in
\eqref{R12:maximal-Einstein-volume} implies equality of the
metrics by \eqref{eq:ricci-density}, since
\[
 \eta=\ddbar\log\eta^n=\ddbar\log h_*^n=h_*.
\]
If $\eta$ is complete, $\log(h_*^n/\eta^n)$ solves
\eqref{eq:stationary} relative to $\eta^n$.
Applying \eqref{eq:stationary-volume-lower} to this function
and the complete solution $t\eta$ of \eqref{eq:main-flow}
gives $h_*^n\le\eta^n$. Thus $\eta=h_*$.
\end{remark}

\subsubsection{Bounded plurisubharmonic
twisting functions on hyperconvex manifolds}
\label{sec:R12-hyperconvex-twisting}

To apply Proposition~\ref{R12:jet} under \textup{(Z)},
it remains to construct the metrics in \eqref{R12:twist}.
On a hyperconvex Stein manifold we take $\ell=0$ and
construct metrics on $K_M^0=M\times\C$ whose weights are
uniformly bounded and strictly plurisubharmonic on the
prescribed cube.

\begin{lemma}\label{R12:boundedpsh}
Let $M$ be a hyperconvex Stein
manifold, and let
\[
    D_1\Subset D_2\Subset\cdots
    \Subset M,
    \qquad
    \bigcup_{j=1}^\infty D_j=M,
\]
be an exhaustion by relatively
compact smoothly bounded strongly
pseudoconvex domains.

Let $Q\Subset M$ be a compact
coordinate cube contained in
a holomorphic coordinate
neighborhood. We write
\[
    g_{\rm E}=\ddbar|z|^2
\]
in these coordinates.

Then there exist constants
$c_Q,C_Q>0$ such that, for all
sufficiently large $j$, there
exists a smooth plurisubharmonic
function $w_j$ on $D_j$
satisfying
\begin{equation}\label{R12:boundedpsh-estimates}
\begin{aligned}
    |w_j|&\leq C_Q
        &&\text{on }D_j,\\
    \ddbar w_j&\geq c_Qg_{\rm E}
        &&\text{on }Q.
\end{aligned}
\end{equation}
In particular, both constants
are independent of the
exhaustion index $j$.
\end{lemma}

\begin{proof}
By hyperconvexity, there exists a bounded
plurisubharmonic exhaustion function $\rho$ on $M$
such that
\[
    -1\leq\rho<0,
    \qquad
    \{\rho<-\delta\}\Subset M
    \quad(\delta>0).
\]
Since $M$ is Stein, let $\tau\geq0$ be a smooth
strictly plurisubharmonic exhaustion function.

We choose $\delta>0$ such that $\rho<-4\delta$ on $Q$,
and choose a regular value $R$ of $\tau$ such that
\[
    U=\{\tau<R\}\Supset
    Q\cup\overline{\{\rho<-\delta\}}.
\]
In particular, $\rho\geq-\delta$ on an inner
neighborhood of $\partial U$.

For a sufficiently small constant $\epsilon_0>0$,
the strictly plurisubharmonic function
\[
    q=-3\delta+\epsilon_0\tau
\]
satisfies
\[
    -3\delta\leq q\leq-2\delta
    \qquad\text{on }\overline U.
\]
By compactness of $Q$, there exists $c_Q>0$ such that
\[
    \ddbar q=\epsilon_0\ddbar\tau
    \geq c_Qg_{\rm E}
    \qquad\text{on }Q.
\]

We fix $j$ sufficiently large that
$\overline U\subset D_j$. Since $\rho$ is bounded,
its Lelong numbers vanish everywhere.
Applying Lemma~\ref{lem:local-current-approximation}
on $D_{j+1}$ with $b=\ddbar\tau$, we obtain smooth
functions $\rho_{j,k}\downarrow\rho$ satisfying
\[
    \ddbar\rho_{j,k}
    \geq-\epsilon_{j,k}\ddbar\tau,
    \qquad \epsilon_{j,k}\downarrow0.
\]
Thus
\[
    \widehat\rho_{j,k}
    :=\rho_{j,k}+\epsilon_{j,k}\tau
\]
are smooth plurisubharmonic functions decreasing
pointwise to $\rho$ on $D_{j+1}$.

For fixed $j$, let
\[
 E_k=\{x\in\overline D_j:\widehat\rho_{j,k}(x)\geq1\}
     \cup\{x\in Q:\widehat\rho_{j,k}(x)\geq-7\delta/2\}.
\]
These compact sets satisfy $E_{k+1}\subset E_k$ and
$\bigcap_k E_k=\varnothing$, since $\rho<0$ on
$\overline D_j$ and $\rho<-4\delta$ on $Q$.
Thus $E_{k(j)}=\varnothing$ for some $k(j)$, and
$\widehat\rho_j=\widehat\rho_{j,k(j)}$ satisfies
\[
\begin{aligned}
    -1\leq\rho\leq\widehat\rho_j&\leq1
        &&\text{on }\overline D_j,\\
    \widehat\rho_j&<-7\delta/2
        &&\text{on }Q.
\end{aligned}
\]

Let $\mathcal M_\delta$ be the convolution of $\max\{a,b\}$
with a smooth even probability density supported in
$(-\delta/6,\delta/6)^2$. It is smooth, convex and nondecreasing
in each variable. Jensen's inequality and the Lipschitz bound
in the sup norm give the bounds below. When the two entries
differ by at least $\delta/3$, the same affine branch is used
throughout the convolution and the kernel has zero first moments.
Thus
\begin{equation}\label{R12:regularized-max}
\begin{aligned}
    \max\{a,b\}
    &\leq\mathcal M_\delta(a,b)
    \leq\max\{a,b\}+\delta/6,\\
    \mathcal M_\delta(a,b)
    &=\max\{a,b\}
        \qquad\text{if }|a-b|\geq\delta/3.
\end{aligned}
\end{equation}
We set
\[
    w_j=
    \begin{cases}
        \mathcal M_\delta(\widehat\rho_j,q)
            &\text{on }U,\\
        \widehat\rho_j
            &\text{on }D_j\setminus U.
    \end{cases}
\]
On $U$ near $\partial U$, $\rho\ge-\delta$, so
\[
    \widehat\rho_j-q
    \geq-\delta+2\delta=\delta.
\]
Hence $\mathcal M_\delta(\widehat\rho_j,q)=\widehat\rho_j$
there by \eqref{R12:regularized-max}. The two expressions
glue smoothly and convex monotone composition preserves
plurisubharmonicity.

On the other hand, on $Q$ we have
\[
    q-\widehat\rho_j
    >-3\delta+7\delta/2=\delta/2.
\]
Consequently, $w_j=q$ on a neighborhood of $Q$,
and therefore
\[
    \ddbar w_j=\ddbar q\geq c_Qg_{\rm E}
    \qquad\text{on }Q.
\]
Finally, \eqref{R12:regularized-max} gives
\[
    -1\leq w_j\leq1+\delta/6
    \qquad\text{on }D_j.
\]
This proves \eqref{R12:boundedpsh-estimates},
with constants independent of $j$.
\end{proof}

We apply the bound on $Q$ to compensate the negative part
of $\ddbar\lambda_\epsilon$.

\begin{corollary}\label{R12:hyperconvex-twist}
Let $M$ be a hyperconvex Stein
manifold with a strongly
pseudoconvex exhaustion
$\{D_j\}$.

Then the twisting condition
\eqref{R12:twist} holds at every
point of $M$, with $\ell=0$.

\end{corollary}

\begin{proof}
We fix $x\in M$ and choose the coordinate cube $Q$
and the interpolation weights $\lambda_\epsilon$
as in the construction preceding
\eqref{R12:twist}. We recall that
\[
    \ddbar\lambda_\epsilon\geq-C_xg_{\rm E}
    \quad\text{on }Q,
    \qquad
    \ddbar\lambda_\epsilon\geq0
    \quad\text{on }D_j\setminus Q,
\]
where $C_x$ is independent of $j$ and $\epsilon$.

Let $w_j$ be the functions given by
Lemma~\ref{R12:boundedpsh}. We choose a fixed constant
$L>0$ such that $Lc_Q\geq C_x+1$, and define a
Hermitian metric $b_j$ on the trivial line bundle by
\[
    |1|_{b_j}^2=e^{-Lw_j}.
\]
Its curvature satisfies
\[
\begin{aligned}
    \ii\Theta(b_j)+\ddbar\lambda_\epsilon
    &=L\ddbar w_j+\ddbar\lambda_\epsilon\\
    &\geq(Lc_Q-C_x)g_{\rm E}\\
    &\geq g_{\rm E}
    \qquad\text{on }Q.
\end{aligned}
\]
Outside $Q$, both summands are nonnegative.
Consequently,
\[
    \ii\Theta(b_j)+\ddbar\lambda_\epsilon\geq0
    \qquad\text{on }D_j,
\]
with the required strict lower bound on
$\mathcal A\subset Q$.

Moreover, since $|w_j|\leq C_Q$, we have
\[
    e^{-LC_Q}
    \leq |1|_{b_j}^2
    \leq e^{LC_Q}
    \qquad\text{on }D_j.
\]
Since $k_j^0$ is the standard metric on the
trivial line bundle, these inequalities verify
the remaining metric comparisons in
\eqref{R12:twist} with $\ell=0$.
All constants are independent of $j$ and $\epsilon$.
\end{proof}

\subsubsection{Regularization of stationary
subsolutions on hyperconvex Stein manifolds}

In Theorem~\ref{R12:smooth} a smooth volume form gives
regularity for the entire evolution. On a hyperconvex
Stein manifold we can obtain such a form from a single
stationary subsolution of \eqref{eq:stationary} with
vanishing Lelong numbers. The difficulty is to obtain
uniform local estimates for the complete Einstein
metrics on the exhausting domains when this subsolution
is unbounded.

\begin{proposition}\label{R12:stationary-regularization}
Let $M$ be a hyperconvex Stein
manifold satisfying condition
\textup{(Z)}.
Then there exists a smooth
K\"ahler metric $h_*$ on $M$
satisfying
\[
    \Ric(h_*)=-h_*.
\]
Moreover, for every stationary viscosity
subsolution $w$ of \eqref{eq:stationary} relative to
a smooth positive volume form
$\mu$, we have
\begin{equation}\label{R12:hyperconvex-stationary-maximality}
    e^w\mu\leq h_*^n.
\end{equation}

In particular, conditions
\textup{(V)}, \textup{(W)}, and
\textup{(Z)} are equivalent on
a hyperconvex Stein manifold.

Under any of these conditions,
every positive closed $(1,1)$-current
with vanishing Lelong numbers
admits a smooth immortal canonical
solution of \eqref{eq:main-flow} with
the prescribed weak initial trace.
\end{proposition}

\begin{proof}
We fix a smooth positive volume form $\mu$ on $M$
and let $v$ be a subsolution of \eqref{eq:stationary} as in
condition \textup{(Z)}. In particular,
\[
    e^{-pv}\in L^1_{\mathrm{loc}}(M)
    \qquad\text{for every }0<p<\infty
\]
by \eqref{R12:stationary-integrability}.

Let $\tau\geq0$ be a smooth strictly
plurisubharmonic exhaustion function on $M$.
We choose increasing regular values $c_j\to\infty$
with $c_1>\tau(o)$ for a fixed $o\in M$.
Let $D_j$ be the component of $\{\tau<c_j\}$ containing $o$.
Every point of $M$ can be joined to $o$ by a path on which
$\tau$ is bounded, so $\bigcup_jD_j=M$.

\medskip
\noindent
\textit{\krfstep. Complete Einstein metrics on the
exhaustion domains.}

As in Section~\ref{sec:fixed}, we set
\[
    b_j^0=\ddbar(-\log(c_j-\tau)).
\]
Then $b_j^0$ is a complete K\"ahler metric of
bounded curvature on $D_j$.

We choose $\alpha_j>0$ sufficiently large that the volume
form
\[
    \widehat\mu_j=e^{\alpha_j\tau}\mu
\]
satisfies
\[
    \theta_{\widehat\mu_j}
    =\theta_\mu+\alpha_j\ddbar\tau>0
\]
on a neighborhood of $\overline D_j$.

By the determinant formula
\eqref{eq:fixed-log-volume}, we have
\[
    \log\frac{(b_j^0)^n}{\widehat\mu_j}
    =-(n+1)\log(c_j-\tau)+\ell_j,
    \qquad
    \ell_j\in C^\infty(\overline D_j).
\]
Consequently,
\[
\begin{aligned}
    -\Ric(b_j^0)+\ddbar(-\ell_j)
    &=(n+1)b_j^0+\theta_{\widehat\mu_j}\\
    &\geq(n+1)b_j^0.
\end{aligned}
\]
Since $\ell_j$ is bounded, Lemma~\ref{lem:fixed-domain-existence},
applied with initial form $A=0$, gives a unique
instantaneously complete immortal solution $q_j(t)$ of \eqref{eq:main-flow} with weak initial trace zero.

For every $\lambda>0$, the rescaled flow $\lambda^{-1}q_j(\lambda t)$ also solves \eqref{eq:main-flow}, is complete for $t>0$ and has weak initial current zero. Hence uniqueness gives $\lambda^{-1}q_j(\lambda t)=q_j(t)$
and therefore
\[
    q_j(t)=th_j,\qquad h_j=q_j(1),
    \qquad \Ric(h_j)=-h_j,
\]
where $h_j$ is complete.

\medskip
\noindent
\textit{\krfstep. Uniform estimates and smooth convergence.}

Applying Proposition~\ref{prop:stationary-volume-comparison}
to the complete solution $th_j$ of \eqref{eq:main-flow} and
$v|_{D_j}\in\mathcal A_{\mu|_{D_j}}$ gives
\[
    e^v\mu\leq h_j^n
    \qquad\text{on }D_j.
\]
The coordinate-ball comparison in the proof of
\eqref{R12:vol}, with the fixed volume $\mu$, gives
\[
    \sup_E\frac{h_j^n}{\mu}\leq C_E
\]
for every $E\Subset M$ and all sufficiently large $j$.

Thus \eqref{R12:vol} holds with the original
stationary subsolution $v$, independently of
the auxiliary volume forms $\widehat\mu_j$.

By Corollary~\ref{R12:hyperconvex-twist},
hyperconvexity implies the twisting condition
\eqref{R12:twist} with $\ell=0$. Therefore all
the hypotheses of Proposition~\ref{R12:transfer}
are satisfied.

Applying \eqref{R12:reference-equivalence} and
Corollary~\ref{R12:Ein}, we obtain
\[
    h_j\longrightarrow h_*
    \qquad\text{in }C^\infty_{\mathrm{loc}}(M),
\]
where $h_*$ is a K\"ahler metric satisfying
\[
    \Ric(h_*)=-h_*.
\]
The stationary maximality assertion of
Corollary~\ref{R12:Ein} also gives
\eqref{R12:hyperconvex-stationary-maximality}.

\medskip
\noindent
\textit{\krfstep. Equivalence of the stationary conditions.}

Setting $\nu=h_*^n$, we have
\[
    \theta_\nu=-\Ric(h_*)=h_*>0,
    \qquad
    \theta_\nu^n=\nu.
\]
Thus \textup{(Z)} implies \textup{(V)}. Together
with the elementary implications
\[
    \textup{(V)}
    \Longrightarrow\textup{(W)}
    \Longrightarrow\textup{(Z)},
\]
this establishes the asserted equivalence.

Finally, since $M$ is Stein, Theorem~\ref{R12:smooth}
applies with $\nu=h_*^n$, giving the smooth immortal
canonical evolution from every positive closed
$(1,1)$-current with vanishing Lelong numbers and
with the prescribed weak initial trace.
\end{proof}

\begin{remark}
By \eqref{R12:hyperconvex-stationary-maximality},
$v_*=\log(h_*^n/\mu)$ satisfies
\[
 v_*(x)=\sup_{v\in\mathcal A_\mu}v(x),\qquad
 \theta_\mu+\ddbar v_*=h_*,\qquad h_*^n=e^{v_*}\mu.
\]
Indeed, the last two identities show that $v_*$ itself
belongs to $\mathcal A_\mu$. Thus the pointwise supremum is
a smooth solution of \eqref{eq:stationary} relative to $\mu$.
\end{remark}

\subsubsection{Heat conservation and completeness for exhaustion limits}
\label{sec:exhausted-complete}

Under \eqref{eq:intro-reference-geometry} we have a single
reference metric $h$ complete on $M$. Using its restrictions
to the exhausting domains gives a second proof of smooth
convergence and
allows us to show that the minimal heat evolution of
the limit preserves constants. To prove completeness
we use a bounded negative plurisubharmonic exhaustion,
either on $M$ or on the base of a proper map.

\begin{theorem}\label{v5:thm:intrinsic}
\label{heat:thm:reference-smoothing}
\label{th:einstein-smooth}
Suppose that $M$ satisfies either
condition~\ref{cond:intro-exhaustion}
or condition~\ref{cond:intro-proper-map},
and admits a complete K\"ahler metric
$h$ and a smooth positive volume form
$\nu$ satisfying
\[
    \Ric(h)\geq-Kh,\qquad
    \kappa h\leq\theta=\ddbar\log\nu\leq Ch,
    \qquad \theta^n\geq\nu,
\]
for some $K\geq0$ and $C\geq\kappa>0$.

Then for every positive closed
$(1,1)$-current $T$ with vanishing
Lelong numbers, the evolution
$g_T(t)$ is a smooth solution of \eqref{eq:main-flow} for all $t>0$ satisfying
\[
    g_T(t)\rightharpoonup T
       \quad\text{as }t\downarrow0,
\]
and
\[
    g_T(t)^n\geq t^n\nu,\qquad
    R_{g_T(t)}\geq-\frac nt.
\]
Its minimal heat evolution is conservative
on every closed positive-time interval.

If $M$ is hyperconvex, or if the base
$B$ in condition~\ref{cond:intro-proper-map}
is hyperconvex, then $g_T(t)$ is
complete for every $t>0$ and is
the unique instantaneously complete
solution of \eqref{eq:main-flow} with weak initial
limit $T$.

In particular, on every Stein manifold
admitting a complete negative
K\"ahler--Einstein metric, the evolution from a positive closed
$(1,1)$-current with vanishing Lelong
numbers is smooth for all positive
times.
\end{theorem}

\begin{proof}
Let $g_j(t)$ be the complete solutions of \eqref{eq:main-flow}
constructed in Lemma~\ref{lem:closed-comparison}.
Writing $F_j=\log(g_j^n/(t^n\nu))$, we obtain from
Lemma~\ref{lem:projective-local} that
\[
    \tr_{g_j(t)}h
    \leq\frac{C_E}{t}e^{A_EF_j(t)}
\]
on every $E\Subset M$, for all sufficiently
large $j$, with constants independent of $j$.

On $[a,S]\times E$, $0<a<S$, we thus have
\[
 \tr_{g_j(t)}h\le (C_E/a)(1+e^{F_j(t)})^{A_E}.
\]
This verifies hypothesis \textup{(iii)} of
Lemma~\ref{lem:local-ellipticity} with $b=h$.
The last assertion of Lemma~\ref{lem:closed-comparison}
therefore gives
\[
    g_j\longrightarrow g_T
    \qquad\text{in }
    C^\infty_{\mathrm{loc}}((0,\infty)\times M),
\]
where $g_T(t)$ is the smooth strictly positive
canonical evolution with weak initial trace $T$.

Passing to the limit in \eqref{eq:volume} and
\eqref{eq:scalar-lower} gives
\[
    g_T(t)^n\geq t^n\nu,\qquad
    R_{g_T(t)}\geq-\frac nt.
\]
Proposition~\ref{heat:thm:linear} therefore gives
conservativity of the minimal heat evolution
on every closed positive-time interval.

Suppose $M$ is hyperconvex. For a bounded negative
plurisubharmonic exhaustion $\rho$ of $M$,
$\max\{\rho,-1\}$ is again such an exhaustion and takes
values in $[-1,0)$. The complete solutions $g_j$ of
\eqref{eq:main-flow} converge in $C^\infty_{\rm loc}$ on
$(0,\infty)\times M$ to the K\"ahler metrics $g_T(t)$.
Thus Proposition~\ref{prop:psh-length-comparison} applies,
and Corollary~\ref{heat:thm:hyper} gives completeness of
$g_T(t)$ for every $t>0$.

Under condition~\ref{cond:intro-proper-map}, let $\rho_B$ be
a bounded negative plurisubharmonic exhaustion of $B$.
Then $\rho_B\circ\pi$ is plurisubharmonic, and for each
$\varepsilon>0$,
\[
 \{\rho_B\circ\pi<-\varepsilon\}
 \subset\pi^{-1}\bigl(\overline{\{\rho_B<-\varepsilon\}}\bigr)
 \Subset M
\]
by properness of $\pi$. Hence $\rho_B\circ\pi$ is a bounded
negative plurisubharmonic exhaustion of $M$, so the same
completeness conclusion holds.

Whenever $g_T(t)$ is instantaneously complete,
uniqueness follows from
Theorem~\ref{v4:thm:comparison}.

Finally, if $M$ is Stein and admits a complete
K\"ahler--Einstein metric $\eta$ normalized by
$\Ric(\eta)=-\eta$, we take
\[
    h=\eta,\qquad \nu=\eta^n,\qquad
    \theta_\nu=\eta.
\]
Since $M$ satisfies condition~\ref{cond:intro-exhaustion},
the preceding assertions apply.
\end{proof}

For a proper map onto a curve the boundary requirement in
condition~\ref{cond:intro-proper-map} is automatic.

\begin{corollary}\label{cor:curve-base}
Let $\pi:M\to B$ be a proper surjective
holomorphic map from a connected
complex manifold onto an open Riemann
surface. Then $B$ admits an exhaustion
by smoothly bounded, relatively compact,
strongly pseudoconvex domains whose
boundaries contain no critical values
of $\pi$.
\end{corollary}

\begin{proof}
In a target coordinate the critical set is the common zero set
of the first holomorphic derivatives of $\pi$. The restriction
of $\pi$ to this closed analytic set is proper, so its image
$\Sigma$ is analytic by
\cite[Chapter~II, Theorem~8.8]{DemaillyCADG}.
Sard's theorem \cite[Theorem~6.10]{LeesmoothmanifoldBook}
gives measure zero for $\Sigma$ in $B$. Thus $\Sigma$ is
discrete and countable.

The open Riemann surface $B$ is Stein
\cite[Chapter~V, p.~134]{GrauertRemmert2004}.
By \cite[Chapter~I, Theorem~6.18]{DemaillyCADG} it admits
a smooth strictly plurisubharmonic exhaustion $\chi$.
For fixed $o\in B$, a second application of
\cite[Theorem~6.10]{LeesmoothmanifoldBook}, this time to $\chi$,
allows us to choose
regular values $c_j>\chi(o)$ with $c_j\nearrow\infty$
outside the countable set $\chi(\Sigma)$.
The components $B_j$ of $\{\chi<c_j\}$ containing $o$ satisfy
\[
    B_j\Subset B_{j+1},\qquad
    \bigcup_j B_j=B,\qquad
    \partial B_j\cap\Sigma=\varnothing.
\]
Since $\chi$ is strictly plurisubharmonic,
the domains $B_j$ are smoothly bounded and
strongly pseudoconvex.
\end{proof}

The same choice of regular values works in any dimension
when the set $\Sigma$ of critical values of $\pi$ is
countable. Indeed, for a smooth strictly plurisubharmonic
exhaustion $\chi$ of the Stein manifold $B$, the union
of $\chi(\Sigma)$ and the critical values of $\chi$ has
measure zero by \cite[Theorem~6.10]{LeesmoothmanifoldBook}.
Choosing $c_j\nearrow\infty$ outside this union as in
Corollary~\ref{cor:curve-base} gives
$\partial B_j\cap\Sigma=\varnothing$.

In Lemma~\ref{lem:closed-comparison}, submersivity over
$\partial B_j$ gives the boundary charts and the nonzero
leading coefficient in \eqref{eq:exhaustion-reference-volume}.
Under \eqref{eq:intro-reference-geometry},
Theorem~\ref{thm:v13-general} gives smooth canonical
existence for initial currents with vanishing Lelong
numbers independently of this boundary condition.

For the smooth canonical evolutions in
Theorems~\ref{R12:smooth} and~\ref{v5:thm:intrinsic},
\eqref{eq:canonical-semigroup} holds and the normalized
potential $U-I$ is concave in time by
Proposition~\ref{v5:prop:perron-concavity}.
For $a>0$,
\[
 g_T(a)=T+a\theta+\ddbar(U(a)-\psi).
\]
If $T$ and $\theta$ are $\ddbar$-exact, the resulting
distributional potential of $g_T(a)$ has a smooth
representative by \eqref{eq:ddbar-regularity}.

\subsection{Regularization under the reference-geometry condition}
\label{sec:v13-general}
We assume \eqref{eq:intro-reference-geometry} for a complete
K\"ahler metric $h$ and a smooth positive volume form $\nu$
until we turn to the incomplete implicit resolvents in
Proposition~\ref{prop:flat-implicit-resolvent}.
We write $\theta=\ddbar\log\nu$. To dispense with
the exhaustion hypotheses of Theorem~\ref{v5:thm:intrinsic},
we construct the canonical solution of \eqref{eq:main-flow}
by solving a sequence of elliptic equations.

\begin{theorem}\label{thm:v13-general}
Under \eqref{eq:intro-reference-geometry}, let
$T=\alpha+\ddbar\psi$ be a positive
closed $(1,1)$-current on $M$ with
vanishing Lelong numbers.
Then the potential $U$ of Theorem~\ref{v5:thm:perron}
is smooth on $(0,\infty)\times M$,
and
\[
    g_T(t)=\alpha+t\theta+\ddbar U(t)
\]
is a smooth solution of \eqref{eq:main-flow}
satisfying
\[
    g_T(t)\rightharpoonup T
    \qquad\text{as }t\downarrow0.
\]
Moreover, for every $t>0$,
\[
    g_T(t)^n\geq t^n\nu,\qquad
    R_{g_T(t)}\geq-\frac nt.
\]
For every $E\Subset M$ and $[a,S]\Subset(0,\infty)$, there
exist constants $C_{E,a,S},A_E>0$, independent of the initial current
$T$, such that, setting $F_T=\log(g_T^n/(t^n\nu))$, we have
\begin{equation}\label{eq:canonical-reference-trace}
    \tr_{g_T(t)}h\leq C_{E,a,S}e^{A_EF_T(t)}
    \qquad\text{on }[a,S]\times E.
\end{equation}
On every interval $[a,S]\Subset(0,\infty)$ the minimal
heat evolution is conservative, and bounded solutions
of \eqref{eq:heat-equation} with the same locally uniform
initial value at $a$ agree. These conclusions also hold
on $[0,S-a]$ for the restarted flow $s\mapsto g_T(a+s)$.
\end{theorem}

We approximate $U$ by solutions of the implicit equations
\eqref{eq:v13-grid}. The averages in \hyperlink{krf-grid-A}{Lemma~A}
give lower bounds for the approximating potentials.
The section estimates of Lemma~\ref{lem:v13-section} enter the
construction of complete Hermitian metrics in
\hyperlink{krf-grid-B}{Lemma~B}.
For each exhaustion set and each time step,
\hyperlink{krf-grid-C}{Lemma~C} gives smooth solutions of
\eqref{eq:v13-grid}. The estimates in
\hyperlink{krf-grid-D}{Lemma~D} allow us to pass to the limit in
Section~\ref{sec:grid-identification}.

\subsubsection{Initial approximation and gamma averages}
\label{sec:grid-gamma}

Let $\{D_j\}$ be an exhaustion of $M$
by smoothly bounded, relatively compact
open sets satisfying
$\overline D_j\subset D_{j+1}$.
We specify $D_j$ in \hyperlink{krf-grid-B}{Lemma~B}.
For compact $M$ we take $D_j=M$.

Let $(\varepsilon_j)$ be a sequence of positive
numbers decreasing to zero, with $\varepsilon_j\leq1$.
Applying Corollary~\ref{cor:exhaustion-current-approximation}
with $b=\theta$ and approximation errors
$\varepsilon_j/2$, we obtain smooth
functions $\psi_j$ on neighborhoods
of $\overline D_j$ such that
\begin{equation}\label{eq:grid-initial-approx}
    \alpha+\varepsilon_j\theta
             +\ddbar\psi_j
    \geq\frac{\varepsilon_j}{2}\theta,
    \qquad
    \psi_j\downarrow\psi.
\end{equation}
In particular,
\[
    \limsup_{\substack{j\to\infty\\y\to x}}
        \psi_j(y)\leq\psi(x).
\]

Let $U$ be the greatest admissible viscosity subsolution of
\eqref{eq:intro-scalar} given by Theorem~\ref{v5:thm:perron}.
We set $V=U-I$, with $I$ as in \eqref{eq:scalar-normalization}.
For $\delta>0$ and $k\ge1$, let $\lambda_{k,\delta}$ be the
gamma probability measure of shape $k$ and scale $\delta$,
\[
 d\lambda_{k,\delta}(s)=p_{k,\delta}(s)\,ds,\qquad
 p_{k,\delta}(s)=\frac{s^{k-1}e^{-s/\delta}}{\delta^k(k-1)!}
 \quad(s>0).
\]
We define
\begin{equation}\label{eq:grid-gamma-average}
 A_{\delta,0}=\psi,\qquad
 A_{\delta,k}(x)=\int_0^\infty U(s,x)\,d\lambda_{k,\delta}(s).
\end{equation}

\medskip\noindent
\hypertarget{krf-grid-A}{\textbf{Lemma A.}}
For every $\delta>0$ and $k\ge1$,
$A_{\delta,k}\in\PSH(M,\alpha+k\delta\theta)$ is a viscosity
subsolution of \eqref{eq:implicit-scalar-general} with
$\chi=\alpha+k\delta\theta$ and $a=A_{\delta,k-1}$.
The averages satisfy \eqref{eq:gamma-convergence}.

\begin{proof}
By \eqref{eq:intro-density-condition}, zero is a subsolution
of \eqref{eq:stationary}.
By Proposition~\ref{v5:prop:perron-concavity},
$V$ is nondecreasing and concave in
time, with
\[
    V\geq\psi,\qquad
    0\leq V_t
    \leq C_{E,a,S}+\frac{\psi^-}{a}
\]
almost everywhere on $[a,S]\times E$,
where $0<a<S<\infty$ and $E\Subset M$.

The coordinate-ball estimate
\eqref{eq:general-ball-upper} and
the lower bound $U\geq\psi+I$ give
\[
    \|U(t)\|_{L^1(E,\nu)}
    \leq C_E(1+t^2),\qquad t>0.
\]
Where $\psi$ is finite, $V$ is finite and concave, hence
continuous for $t>0$. On bounded time intervals the same
upper and lower bounds dominate $|U|$ locally by $C_E+|\psi|$.
Dominated convergence and the initial trace in
Theorem~\ref{v5:thm:perron} give continuity in
$L^1_{\rm loc}(M)$ on $[0,\infty)$ with $U(0)=\psi$.

The local upper bound $U(s,\cdot)\leq C_E(1+s^2)$
and the polynomial bound for $\|U(s)\|_{L^1(E,\nu)}$
imply that $A_{\delta,k}$ is locally integrable.
For $x_i\to x$ in a compact set, Fatou's lemma applied to
$C_E(1+s^2)-U(s,x_i)$ gives
$\limsup_i A_{\delta,k}(x_i)\le A_{\delta,k}(x)$.
In a coordinate ball we write $\alpha=\ddbar a_0$ and
$\nu=\nu_{\rm loc}dV_{\rm E}$. The function
$w(s,z)=U(s,z)+a_0(z)+s\log\nu_{\rm loc}(z)$ is psh in $z$.
Integrating its line submean inequalities, using the common
integrable upper bound and $\int s\,d\lambda_{k,\delta}=k\delta$,
shows that $A_{\delta,k}+a_0+k\delta\log\nu_{\rm loc}$ is psh.

Let $\phi$ be a $C^2$ upper test for $A_{\delta,k}$ at $x$.
We prove that $A_{\delta,k-1}(x)>-\infty$ and
\begin{equation}\label{eq:gamma-implicit}
\begin{gathered}
 (\alpha+k\delta\theta+\ddbar\phi)_x>0,\\
 (\alpha+k\delta\theta+\ddbar\phi)^n(x)
 \ge \exp\bigl((\phi(x)-A_{\delta,k-1}(x))/\delta\bigr)\nu(x).
\end{gathered}
\end{equation}
By \eqref{eq:scalar-test-change}, $w$ is a locally integrable
viscosity subsolution of \eqref{eq:local-measure-equation}.
Lemma~\ref{lem:affine-subsolutions} and \eqref{eq:linearized-flat}
give, for each constant Hermitian $Q>0$, the distributional inequality
\begin{equation}\label{eq:gamma-affine}
 U_s-\tr_Q\ddbar U\le
 \tr_Q(\alpha+s\theta)-n+\log\det Q-\log\nu_{\rm loc}.
\end{equation}

The gamma densities satisfy
\[
\begin{aligned}
    p'_{k,\delta}
    &=\frac{p_{k-1,\delta}-p_{k,\delta}}{\delta},
        && k\geq2,\\
    p'_{1,\delta}
    &=-\frac{p_{1,\delta}}{\delta}.
\end{aligned}
\]
Let $\zeta$ be a nonnegative smooth compactly supported
spatial test function. We set $g(s)=\int U(s,z)\zeta(z)\,dV_{\rm E}$.
We take a smooth nondecreasing $\xi$ with $\xi=0$ on
$(-\infty,1]$ and $\xi=1$ on $[2,\infty)$.
In \eqref{eq:gamma-affine} we use the test function
\[
 \zeta(z)p_{k,\delta}(s)\xi(s/\eta)(1-\xi(s/R)),
 \qquad 0<2\eta<R.
\]
Writing $p=p_{k,\delta}$ and $p(0)=\lim_{s\downarrow0}p(s)$,
the two terms arising from differentiation of the cutoffs are
\[
\begin{aligned}
 -\int_1^2 g(\eta r)p(\eta r)\xi'(r)\,dr
 &\longrightarrow -g(0)p(0) &&(\eta\downarrow0),\\
 \int_1^2 g(Rr)p(Rr)\xi'(r)\,dr
 &\longrightarrow0 &&(R\to\infty).
\end{aligned}
\]
Here $g$ is continuous at zero and $|g(s)|\le C_\zeta(1+s^2)$.
Thus integration by parts in time gives, in spatial distributions,
\[
 -p(0)\psi-\int_0^\infty U(s)p'(s)\,ds
 =\frac{A_{\delta,k}-A_{\delta,k-1}}{\delta}.
\]
In particular, $p_{1,\delta}(0)=1/\delta$ accounts for
$-A_{\delta,0}/\delta$ when $k=1$.
The polynomial bound and exponential decay of $p$ give
dominated convergence for the remaining terms. We obtain
\begin{equation}\label{eq:v13-gamma}
\begin{aligned}
    \frac{A_{\delta,k}-A_{\delta,k-1}}{\delta}
       -\tr_Q\ddbar A_{\delta,k}
    \leq{}&
       \tr_Q(\alpha+k\delta\theta)-n\\
       &+\log\det Q-\log\nu_{\rm loc}.
\end{aligned}
\end{equation}

To prove \eqref{eq:gamma-implicit} we set
\[
    w_k=A_{\delta,k}+a_0+k\delta\log\nu_{\rm loc},
    \qquad w_0=\psi+a_0.
\]
These functions are plurisubharmonic, and
\eqref{eq:v13-gamma} becomes
\[
    \tr_Q\ddbar w_k-\frac{w_k}{\delta}
    \geq n-\log\det Q-\frac{w_{k-1}}{\delta}.
\]

Suppose $q$ is $C^2$, $w_k\le q$ near $z_0$, and
$w_k(z_0)=q(z_0)$ is finite. Adding $|z-z_0|^4$ makes this
maximum of $w_k-q$ strict. For $i=k-1,k$, we set
$w_{i,\epsilon}=w_i*\rho_\epsilon$ on a smaller ball, where
$\rho_\epsilon(z)=\epsilon^{-2n}\rho(z/\epsilon)$ and
$\rho$ is a smooth nonnegative radial function of integral
one supported in the unit ball.
On a sufficiently small closed ball centered at
$z_0$, let $z_\epsilon$ maximize
$w_{k,\epsilon}-q$. We set
\[
    m_\epsilon
    =w_{k,\epsilon}(z_\epsilon)-q(z_\epsilon).
\]
The submean inequality gives $m_\epsilon\ge0$.
At any cluster point $z'$ of $z_\epsilon$,
$\limsup w_{k,\epsilon}(z_\epsilon)\le w_k(z')$ along
the corresponding subsequence by upper semicontinuity.
Strictness therefore gives
\[
    z_\epsilon\longrightarrow z_0,\qquad
    m_\epsilon\longrightarrow0.
\]
In particular, the maximizing points are interior
for small $\epsilon$.

Convolution preserves the inequality following
\eqref{eq:v13-gamma} since $Q$ is constant and the kernel is
nonnegative. At $z_\epsilon$ we have
$\ddbar w_{k,\epsilon}\le\ddbar q$, whence
\[
    \tr_Q\ddbar q(z_\epsilon)
    -\frac{q(z_\epsilon)+m_\epsilon}{\delta}
    \geq
    n-\log\det Q
      -\frac{w_{k-1,\epsilon}(z_\epsilon)}{\delta}.
\]
Since $w_{k-1}$ is upper semicontinuous,
\[
    \limsup_{\epsilon\downarrow0}
    w_{k-1,\epsilon}(z_\epsilon)
    \leq w_{k-1}(z_0).
\]
Passing to the limit gives
\[
    \tr_Q\ddbar q(z_0)-n+\log\det Q
    \geq
    \frac{q(z_0)-w_{k-1}(z_0)}{\delta}.
\]
For $Q=I$ the left side is finite, so the assumed test
forces $w_{k-1}(z_0)>-\infty$.

Let $H=(q_{i\bar j}(z_0))$. Since $w_k$ is
plurisubharmonic, \eqref{eq:psh-upper-hessian} gives $H\geq0$. If $H$ were singular,
taking $Q=H+\eta I$ and letting $\eta\downarrow0$
would give
\[
    \tr_{H+\eta I}H-n+\log\det(H+\eta I)
    \longrightarrow-\infty,
\]
contradicting the preceding inequality.
Hence $H>0$, and taking the infimum over $Q>0$
in \eqref{eq:tangent} yields
\[
    \det H
    \geq
    \exp\left(
        \frac{q(z_0)-w_{k-1}(z_0)}{\delta}
    \right).
\]
Taking $q=\phi+a_0+k\delta\log\nu_{\rm loc}$, we have
$q-w_{k-1}=\phi-A_{\delta,k-1}+\delta\log\nu_{\rm loc}$
at the point of contact. This gives \eqref{eq:gamma-implicit}.

Finally, the mean and variance of
$\lambda_{k,\delta}$ are $k\delta$ and
$k\delta^2$, respectively. We fix $E\Subset M$
and $0<a<S<\infty$. For $0<r<a/2$, let
$\omega_E(r)$ denote the modulus of continuity of
$U$ in $L^1(E,\nu)$ on $[a/2,S+a/2]$.

Using $t_k=k\delta$, the polynomial growth bound
for $U$, and Cauchy--Schwarz, we obtain
\[
\begin{aligned}
    \|A_{\delta,k}-U(t_k)\|_{L^1(E,\nu)}
    &\leq\omega_E(r)
       +C_{E,S}
        \int_{|s-t_k|>r}(1+s^2)
                       \,d\lambda_{k,\delta}(s)\\
    &\leq\omega_E(r)
       +\frac{C_{E,S}\sqrt{\delta}}{r},
\end{aligned}
\]
uniformly for $a\leq t_k\leq S$.
Indeed, integrating $(s-t_k)^2/r^2$ bounds the tail
probability by $S\delta/r^2$. Integration by parts in the
gamma density also gives
\[
    \int_0^\infty s^4\,d\lambda_{k,\delta}(s)
    =\prod_{i=0}^3(k\delta+i\delta)
    \leq(S+3)^4
\]
for $0<\delta\leq1$.
Letting $\delta\downarrow0$ and then $r\downarrow0$
gives
\begin{equation}\label{eq:gamma-convergence}
    \lim_{\delta\downarrow0}
    \sup_{\substack{k\geq1\\a\leq k\delta\leq S}}
    \|A_{\delta,k}-U(k\delta)\|_{L^1(E,\nu)}
    =0.
\end{equation}
\end{proof}

\subsubsection{First derivatives of holomorphic sections}

\begin{lemma}\label{lem:v13-section}
Let $(M,h)$ be a complete K\"ahler
manifold satisfying $\Ric(h)\geq-Kh$.
Let $(L,k_L)$ be a holomorphic
Hermitian line bundle whose curvature
form has norm bounded by $A_0$
with respect to $h$.

If $s$ is a holomorphic section
of $L$ on $B_h(x,4)$, then
\[
    \sup_{B_h(x,1)}
        \left(
            |s|_{k_L}^2
            +|\nabla s|_{h,k_L}^2
        \right)
    \leq
    \frac{C}{\vol_h B_h(x,4)}
    \int_{B_h(x,4)}
        |s|_{k_L}^2\,d\vol_h,
\]
where $\nabla$ denotes the Chern
connection of $(L,k_L)$.
The constant $C$ depends only on
the dimension, $K$ and $A_0$.
\end{lemma}
\begin{proof}
We use the real metric $h_{\R}$, its Levi--Civita connection
and the Chern connection on $L$. We write $B_r=B_h(x,r)$,
$V_r=\vol_h B_r$ and let $C$ depend only on $n,K,A_0$.
Since $\nabla_{\bar j}s=0$, tracing the commutator in normal
holomorphic coordinates gives
\[
 \nabla^*\nabla s
 =-\sum_j\nabla_{\bar j}\nabla_j s
 =Vs,\qquad V=\tr_h(\ii\Theta(k_L)),\quad |V|\le CA_0.
\]
By \eqref{eq:section-norm-lap},
$\Delta_{h_{\R}}|s|^2\ge-C|s|^2$.
For $y\in B_2$ we have $B_h(y,1)\subset B_4\subset B_h(y,6)$.
By \cite[Theorem~11.19]{LeeRiemannian2018},
$\vol_h B_h(y,1)\ge c V_4$. Applying
\eqref{eq:local-section-mean} at $y$ with radius one gives
\[
    D^2:=\sup_{B_2}|s|^2
    \leq\frac{C}{V_4}
          \int_{B_4}|s|^2\,d\vol_h.
\]

For $0<r<R\le4$ we use the Lipschitz cutoff
\[
 \chi_{r,R}(y)=\min\left\{1,\,
 \frac{2}{R-r}\left(\frac{R+r}{2}-d_h(x,y)\right)_+\right\}.
\]
It equals one on $B_r$, has compact support in $B_R$ by
completeness and satisfies $|d\chi_{r,R}|_{h_{\R}}\le2/(R-r)$
almost everywhere. The weak identities below extend to
compactly supported $W^{1,2}$ tests by density.
Indeed, after a finite partition of unity each coefficient
has compact support in a chart. Convolution with a smooth
approximate identity converges in $L^2$ both for that
coefficient and for each of its weak first derivatives.
Testing $\nabla^*\nabla s=Vs$ with $\chi^2s$, $\chi=\chi_{2,4}$,
and using
\[
 2\chi |d\chi|\,|s|\,|\nabla s|
 \le\tfrac12\chi^2|\nabla s|^2+2|d\chi|^2|s|^2,
\]
we obtain
\[
    \int_{B_2}|\nabla s|^2\,d\vol_h
    \leq C\int_{B_4}|s|^2\,d\vol_h.
\]

Let $A=\nabla s$, regarded as an
$L$-valued real one-form, and let
$\mathcal F$ denote the curvature
of the Chern connection. Then
\[
    d^\nabla A=\mathcal F s,
    \qquad
    \delta^\nabla A=Vs.
\]
Here $d^\nabla$ is the covariant exterior derivative and
$\delta^\nabla$ its formal adjoint. At each point $y\in B_2$
we choose a local real orthonormal frame $(e_a)$ such that
$\nabla^{h_{\R}}e_a(y)=0$ for every $a$, where
$\nabla^{h_{\R}}$ is the Levi--Civita connection of $h_{\R}$.
In this frame the Weitzenb\"ock formula at $y$ follows
by expanding
\[
 ((d^\nabla\delta^\nabla+\delta^\nabla d^\nabla)A)_i
 =(\nabla^*\nabla A)_i+\sum_a([\nabla_a,\nabla_i]A)_a .
\]
The second term is $(\Ric_{h_{\R}}A)_i+
\sum_a\mathcal F_{ai}A_a$, from the cotangent and line
bundle factors respectively. Denoting the latter sum by
$(\mathcal R_{\mathcal F}A)_i$ and the Ricci endomorphism by
$\Ric_h$, integration by parts gives
\begin{equation}\label{eq:v13-weitzen}
\begin{aligned}
    &\int\Re\big(
      \langle\nabla A,\nabla\Phi\rangle
      +\langle(\Ric_h+
        \mathcal R_{\mathcal F})A,\Phi\rangle
      \big)\\
    &\qquad=
    \int\Re\big(
      \langle\mathcal F s,d^\nabla\Phi\rangle
      +\langle Vs,\delta^\nabla\Phi\rangle
      \big)
\end{aligned}
\end{equation}
for every compactly supported smooth
$L$-valued one-form $\Phi$ on $B_2$.
Here $|\mathcal R_{\mathcal F}|\le CA_0$.

Assume $D>0$, since otherwise
$s\equiv0$ on $B_2$. We set
\[
    q=(|A|^2+D^2)^{1/2}.
\]
Then $|s|\leq q$ and
$|\nabla q|\leq|\nabla A|$ on $B_2$.
For $p\geq2$ and a nonnegative
cutoff function $\chi$ supported
in $B_2$, we take
\[
    \Phi=\chi^2q^{p-2}A
\]
in \eqref{eq:v13-weitzen}.
Since
$q\,dq=\Re\langle\nabla A,A\rangle$,
we have
\[
\begin{aligned}
    \Re\langle\nabla A,\nabla\Phi\rangle
    &=
    \chi^2q^{p-2}
    \big(|\nabla A|^2
         +(p-2)|\nabla q|^2\big)\\
    &\quad+
    2\chi q^{p-2}
    \Re\langle\nabla A,d\chi\otimes A\rangle.
\end{aligned}
\]
Moreover,
\[
    |\nabla\Phi|
    \leq(p-1)\chi^2q^{p-2}|\nabla A|
       +2\chi|\nabla\chi|q^{p-1}.
\]
Using $\Ric_h\ge-KI$, $|\mathcal R_{\mathcal F}|\le CA_0$
and $(p-2)|\nabla q|^2\ge0$ in \eqref{eq:v13-weitzen} yields
\[
\begin{aligned}
    \int\chi^2q^{p-2}|\nabla A|^2
    &\leq C\int
       (p\chi^2+\chi|\nabla\chi|)
       q^{p-1}|\nabla A|\\
    &\quad+
       C\int(\chi^2+|\nabla\chi|^2)q^p.
\end{aligned}
\]
Young's inequality therefore gives
\[
    \int\chi^2q^{p-2}|\nabla A|^2
    \leq Cp^2
    \int(\chi^2+|\nabla\chi|^2)q^p.
\]
Consequently,
\[
    \int|\nabla(\chi q^{p/2})|^2
    \leq Cp^4
    \int(\chi^2+|\nabla\chi|^2)q^p.
\]

We apply \cite[Theorem~3.1, p.~423]{SaloffCosteUniformV13}
on $B_2$ with dimension $d=2n$ for $n\ge2$ and $d=4$ for
$n=1$, as permitted in real dimension two.
For $\chi_0=d/(d-2)$, division by $V_2^{1/\chi_0}$ gives
\[
    \left(
       \frac{1}{V_2}
       \int_{B_2}|f|^{2\chi_0}\,d\vol_h
    \right)^{1/\chi_0}
    \leq
    \frac{C}{V_2}
    \int_{B_2}
       (|\nabla f|^2+|f|^2)\,d\vol_h
\]
for $f\in C_c^\infty(B_2)$. Applying the inequality to
differences of smooth approximants extends it to
$W^{1,2}_0(B_2)$. For $1\le r<R\le2$, we take
$f=\chi_{r,R}q^{p/2}$. The gradient estimate above then gives
\[
    \|q\|_{p\chi_0,r}
    \leq
    \left[
        Cp^4\left(1+(R-r)^{-2}\right)
    \right]^{1/p}
    \|q\|_{p,R},
\]
where
\[
    \|q\|_{p,r}
    :=
    \left(
        \frac{1}{V_2}
        \int_{B_r}q^p\,d\vol_h
    \right)^{1/p}.
\]
For $p_i=2\chi_0^i$ and $r_i=1+2^{-i}$ we set
$(p,R,r)=(p_i,r_i,r_{i+1})$. The logarithm of the product
of the iteration factors is bounded by
$C\sum_i(1+i)/p_i<\infty$. Restriction to $B_1$ and passage
to the limit therefore give
\[
    \sup_{B_1}q^2
    \leq\frac{C}{V_2}
         \int_{B_2}q^2\,d\vol_h.
\]
By the bounds for $D^2$ and $\int_{B_2}|\nabla s|^2\,d\vol_h$,
\[
\begin{aligned}
    \int_{B_2}q^2\,d\vol_h
    &=
    \int_{B_2}|\nabla s|^2\,d\vol_h
    +V_2D^2\\
    &\leq
    C\int_{B_4}|s|^2\,d\vol_h.
\end{aligned}
\]
By \cite[Theorem~11.19]{LeeRiemannian2018}, $V_4/V_2\le C$.
Combining these estimates with $|s|^2+|\nabla s|^2\le q^2$
on $B_2$ gives the asserted bound.
\end{proof}

Combining Lemmas~\ref{heat:lem:W}
and \ref{lem:v13-section}, we obtain
global pluricanonical sections with
prescribed first jets whose norms
and first covariant derivatives
decay exponentially.

More precisely, we fix $x\in M$ and
choose $b>0$. For all sufficiently
large $m$, the proof of
Lemma~\ref{heat:lem:W} realizes any
prescribed first jet of $K_M^m$
by a holomorphic section $\sigma$
satisfying
\[
    \int_M e^{2bd_h(x,y)}
        |\sigma(y)|_{k_\nu^m}^2\,h^n(y)
    <\infty.
\]
Since the curvature of $k_\nu^m$
is $m\theta$, its norm with respect
to $h$ is uniformly bounded.

By Lemma~\ref{lem:v13-section},
\[
\begin{aligned}
    &|\sigma(y)|_{k_\nu^m}^2
      +|\nabla\sigma(y)|_{h,k_\nu^m}^2\\
    &\qquad\leq
    \frac{C_m}{\vol_h B_h(y,4)}
    \int_{B_h(y,4)}
        |\sigma|_{k_\nu^m}^2\,d\vol_h.
\end{aligned}
\]
Since $B_h(x,1)\subset B_h(y,1+d_h(x,y))$,
\cite[Theorem~11.19]{LeeRiemannian2018}
gives constants $c_x>0$ and
$\beta>0$ such that
\[
    \vol_h B_h(y,4)
    \geq c_x e^{-\beta d_h(x,y)}.
\]
Here $\beta$ depends only on the
dimension and the Ricci lower bound.

Choosing $2b>\beta$ before choosing
$m$, and using the weighted integral
estimate, we obtain
\begin{equation}\label{eq:pluricanonical-derivative-decay}
    |\sigma(y)|_{k_\nu^m}^2
    +|\nabla\sigma(y)|_{h,k_\nu^m}^2
    \leq C_\sigma e^{-c_\sigma d_h(x,y)}
\end{equation}
for some positive constants
$C_\sigma$ and $c_\sigma$.

\subsubsection{Projective Jacobians and complete Hermitian backgrounds}
\label{sec:grid-projective}

Let $x_0\in M$. By Lemma~\ref{heat:lem:W}
and \eqref{eq:pluricanonical-derivative-decay},
for some sufficiently large $m$ there
exist global holomorphic sections
$\sigma_0,\ldots,\sigma_n$ of $K_M^m$
with jets of $1,z_1,\ldots,z_n$ in a local frame and coordinates centered at $x_0$.
Their projective map
\[
    \Phi=[\sigma_0:\cdots:\sigma_n]
\]
is a local biholomorphism near $x_0$. The sections and their first covariant derivatives decay exponentially.

After rescaling the sections by a
common constant, we may assume that
\[
    S=\sum_{i=0}^n|\sigma_i|_{k_\nu^m}^2
    \leq1.
\]
On $\{S>0\}$, we set
$B=\Phi^*\omega_{\rm FS}$, where
$\omega_{\rm FS}$ is the Fubini--Study
metric with local potential
$\log(1+|z|^2)$.

We consider the holomorphic section
\[
    \tau=\sigma_0^{n+1}
       d\left(\frac{\sigma_1}{\sigma_0}\right)
       \wedge\cdots\wedge
       d\left(\frac{\sigma_n}{\sigma_0}\right)
\]
of $K_M^{m(n+1)+1}$, initially defined
on $\{\sigma_0\neq0\}$.

In a local holomorphic frame $e$ of
$K_M$, we write $\sigma_i=f_i e^{\otimes m}$.
Then
\[
    \tau=
    \det\begin{pmatrix}
        f_0 & \partial_1f_0 & \cdots & \partial_nf_0\\
        \vdots & \vdots & & \vdots\\
        f_n & \partial_1f_n & \cdots & \partial_nf_n
    \end{pmatrix}
    e^{\otimes m(n+1)}
    \otimes dz^1\wedge\cdots\wedge dz^n.
\]
This expression gives a global
holomorphic extension of $\tau$.

We equip $K_M^{m(n+1)+1}$ with the
Hermitian metric $k_\nu^{m(n+1)}k_h$.
In unitary frames for $(K_M^m,k_\nu^m)$ and $(T^{1,0}M,h)$
let $\mathbf{s}$ be the column of section values and
$\mathsf J$ the matrix of first covariant derivatives.
In the holomorphic frame the $a$th derivative column changes
by $\Gamma_a(f_0,\ldots,f_n)^t$ when the connection form is
$\sum\Gamma_a dz^a$. Its determinant with the value column
is therefore unchanged. In unitary frames we obtain
\[
 \mathcal M=(\mathbf{s},\mathsf J),\qquad
 S=|\mathbf{s}|^2,\qquad |\tau|^2=|\det\mathcal M|^2
      \le S\prod_{a=1}^n|\mathsf J_{\cdot a}|^2
\]
by orthogonalizing the columns. By
\eqref{eq:pluricanonical-derivative-decay} we may choose
$c>0$ with $v=\sqrt c\,|\tau|\le1$. In particular,
\[
    v^2\leq CS.
\]
Thus $v^2$ is smooth and, for noncompact $M$,
$\lim_{x\to\infty}v(x)=0$.

Let $\Omega=\{v>0\}$. Then
$x_0\in\Omega$, and $B$ is a
K\"ahler metric on $\Omega$.
In the unitary frames, writing $B(\xi,\bar\xi)=\xi^*H_B\xi$
for its Hermitian quadratic form, differentiation of the
projective potential gives
\[
    H_B=
    \frac{\mathsf J^*\mathsf J}{S}
    -\frac{\mathsf J^*\mathbf{s}
           \mathbf{s}^*\mathsf J}{S^2}.
\]
The Schur complement formula gives
\[
\begin{aligned}
    |\det\mathcal M|^2
    &=\det
      \begin{pmatrix}
        S & \mathbf{s}^*\mathsf J\\
        \mathsf J^*\mathbf{s}
          &\mathsf J^*\mathsf J
      \end{pmatrix}\\
    &=S^{n+1}\det H_B.
\end{aligned}
\]
Consequently, on $\Omega$,
\[
    \frac{B^n}{h^n}
    =c_1\frac{v^2}{S^{n+1}},
    \qquad
    B\leq\frac{C}{S}h,
\]
where the second inequality follows
from the uniform bound for
$\mathsf J$.

Since $S\le1$ and $S\ge c'v^2$, we have
$S^3B\le Ch$ and $(S^3B)^n/h^n=c_1S^{2n-1}v^2\ge c_2v^{4n}$.
Dividing by the product of the other $n-1$ eigenvalues bounds
each eigenvalue of $S^3B$ relative to $h$ from below. Thus
\begin{equation}\label{eq:v13-projective}
\begin{gathered}
    \frac{B^n}{h^n}
       =c_1\frac{v^2}{S^{n+1}},
    \qquad
    \frac{(S^3B)^n}{h^n}
       =c_1S^{2n-1}v^2,\\
    c'v^{4n}h\leq S^3B\leq C'h,
    \qquad B\leq C'v^{-6}h.
\end{gathered}
\end{equation}

Using \eqref{eq:section-log-curvature} for the local frame
factors and $\theta_{h^n}=-\Ric(h)$ gives
\begin{equation}\label{eq:v13-projective-curvature}
\begin{aligned}
    \ddbar\log S&=B-m\theta,\\
    \ddbar\log v^2
       &=-m(n+1)\theta+\Ric(h)
        \geq-C_3\theta
\end{aligned}
\end{equation}
on $\Omega$. Here the last inequality
uses $\Ric(h)\geq-Kh$ and
$\theta\geq\kappa h$.
Furthermore, since
$\nu\leq\theta^n\leq C^nh^n$,
\[
    \frac{\nu}{B^n}
    \leq CS^{n+1}v^{-2}.
\]

For a holomorphic section $\sigma$ of $K_M^m$ with metric
$k_\nu^m$, differentiation in a local frame gives
\begin{equation}\label{eq:grid-norm}
 \partial|\sigma|^2=\langle\nabla^{1,0}\sigma,\sigma\rangle,
 \qquad
 \ddbar|\sigma|^2
 =\ii\langle\nabla^{1,0}\sigma\wedge
       \overline{\nabla^{1,0}\sigma}\rangle-m|\sigma|^2\theta .
\end{equation}
Summing and applying Cauchy--Schwarz,
\eqref{eq:pluricanonical-derivative-decay} and
\eqref{eq:intro-reference-geometry} gives
\[
    |\partial S|_h\leq C\sqrt S,
    \qquad
    |\ddbar S|_h\leq C.
\]
Hence
\[
    |\partial\log S|_h
    \leq\frac{C}{\sqrt S}
    \leq\frac{C}{v}
\]
on $\Omega$.

Finally, $S^3B$ extends smoothly
as a semipositive form on all of $M$.
Indeed, in the local frame above,
we write $|e|_{k_\nu}^2=e^{-\varphi}$
and $S_0=\sum_i|f_i|^2$. Then
\[
    S^3B=e^{-3m\varphi}
    \left(
      S_0^2\ddbar S_0
      -S_0\ii\partial S_0
                      \wedge\bar\partial S_0
    \right).
\]
The right-hand side is smooth,
including at the common zeros of
the sections, where it vanishes.

\medskip
\noindent
\hypertarget{krf-grid-B}{\textbf{Lemma B.}}
For the sections fixed in \S\ref{sec:grid-projective},
there are open sets $D_j\Subset M$ with
$\overline D_j\subset D_{j+1}$ and $\bigcup_j D_j=M$.
If $M$ is noncompact, each $D_j$ has smooth boundary.
If $M$ is compact, we take $D_j=M$ for every $j$.
There are functions $f_j\in C^\infty(D_j)$ with
$f_j\ge0$, and complete Hermitian metrics $\Theta_j\ge\theta$
on $D_j$ with the following properties. For every $K\Subset M$,
$f_j=0$ and $\Theta_j=\theta$ on a neighborhood of $K$ for all
sufficiently large $j$. The estimates
\eqref{eq:v13-depth-estimates}--\eqref{eq:v13-fixed-background}
hold for the forms and functions defined in the proof.

\begin{proof}
By Lemma~\ref{heat:lem:W} and second
countability of $M$, there exists a
countable family of global
pluricanonical sections $\gamma_i$
of degrees $m_i$, with no common zero,
satisfying
\eqref{eq:pluricanonical-derivative-decay}.
We set
\[
    q_i=|\gamma_i|_{k_\nu^{m_i}}^2.
\]
Equations \eqref{eq:grid-norm} and \eqref{eq:pluricanonical-derivative-decay} give
\[
    A_i:=\sup_M
    \left(q_i+|\partial q_i|_h
                 +|\ddbar q_i|_h\right)
    <\infty.
\]

We fix a compact exhaustion $\{K_i\}$
of $M$ and choose $c_i>0$ such that
\[
    c_i\big(A_i+\|q_i\|_{C^i(K_i)}\big)
    \leq2^{-i}.
\]
Then the series
\[
    P=S+\sum_{i=1}^{\infty}c_iq_i
\]
converges in $C^\infty_{\mathrm{loc}}(M)$
and satisfies
\[
    P\geq S,\qquad
    \sup_M\left(P+|\partial P|_h
                    +|\ddbar P|_h\right)<\infty.
\]
Since the $\gamma_i$ have no common zero, $P>0$. For each $N$,
\[
 \limsup_{x\to\infty} P(x)
 \le \limsup_{x\to\infty}\Big(S(x)+\sum_{i=1}^N c_iq_i(x)\Big)
       +\sum_{i>N}2^{-i}=2^{-N}
\]
when $M$ is noncompact, by \eqref{eq:pluricanonical-derivative-decay}.
Letting $N\to\infty$ gives $\lim_{x\to\infty}P(x)=0$.

After multiplying $P$ by a positive
constant, we may assume that
$P\leq1$ and $P\geq cS$.
Thus
\[
    \rho=-\log P
\]
is a smooth nonnegative proper function.
Since $P\geq c'v^2$ on $\Omega$,
the identities
\[
    \partial\rho=-\frac{\partial P}{P},
    \qquad
    \ddbar\rho
    =-\frac{\ddbar P}{P}
      +\frac{\ii\partial P\wedge
                    \bar\partial P}{P^2}
\]
give
\[
    |\partial\rho|_h\leq Cv^{-2},
    \qquad
    |\ddbar\rho|_h\leq Cv^{-4}.
\]
In particular,
\begin{equation}\label{eq:depth-rho}
    |\partial\rho|_h+|\ddbar\rho|_h
    \leq Cv^{-N}
\end{equation}
on $\Omega$, for some fixed $N>0$.

Suppose first that $M$ is noncompact.
By \cite[Theorem~6.10]{LeesmoothmanifoldBook} we can take
regular values $R_j\to\infty$ of $\rho$ with
$R_{j+1}>R_j+2$, and define
\[
    D_j=\{\rho<R_j\},
    \qquad d_j=R_j-\rho.
\]
These are the exhaustion sets used
in the approximation of the initial
current above.

Let $\chi$ be a nonnegative smooth function on $[0,\infty)$
equal to one near zero and vanishing on $[1/2,\infty)$.
On $D_j$ we define
\[
    f_j=\frac{\chi(d_j)^2}{d_j^2}.
\]
We write $f=f_j$ whenever
the exhaustion index is fixed.
The function $f_j$ vanishes identically
on every fixed compact subset of $M$
for all sufficiently large $j$.

For $F(s)=\chi(s)^2/s^2$ we have
$|F^{(i)}|\le C(1+F)^{1+i/2}$ for $i=1,2$, by the formula
near zero and boundedness elsewhere. Applying the chain rule
with \eqref{eq:depth-rho} gives
\begin{equation}\label{eq:v13-depth-estimates}
\begin{aligned}
    |\partial f|_h
        &\leq Cv^{-N}(1+f)^{3/2},\\
    |\ddbar f|_h
        &\leq Cv^{-N}(1+f)^2
\end{aligned}
\end{equation}
on $\Omega\cap D_j$, after increasing
$N$ if necessary. The constants are
independent of $j$.

We next choose constants
$0<\zeta_j\leq1$ and define
\[
    b_j=S^3B+\zeta_j\theta,
    \qquad
    \Theta_j=\theta+f_jb_j,
\]
using the smooth extension of $S^3B$.
These are smooth positive Hermitian
forms, not necessarily closed.
By \eqref{eq:v13-projective} and
\eqref{eq:intro-reference-geometry},
\[
    \zeta_j\theta\leq b_j\leq C\theta
\]
on $D_j$, and
\[
    b_j\geq cv^{4n}\theta
    \qquad\text{on }\Omega\cap D_j.
\]

In particular,
\begin{equation}\label{eq:v13-complete-background}
 (1+\zeta_j f_j)\theta\leq\Theta_j\leq C(1+f_j)\theta,
 \qquad \Theta_j\geq(1+cf_jv^{4n})\theta\quad\text{on }\Omega\cap D_j .
\end{equation}
Since $f_j=d_j^{-2}$ near $\partial D_j$,
the associated Riemannian metric is
complete. Indeed, the norm of
$d\log d_j$ with respect to $\Theta_j$
is bounded near $\partial D_j$ and
$\lim_{x\to\partial D_j}(-\log d_j(x))=+\infty$.

Moreover, $\Theta_j=\theta$ on a
neighborhood of every fixed compact
subset for all sufficiently large $j$.

It remains to choose $\zeta_j$ so that
the terms involving derivatives of
$\zeta_j\theta$ in the subsequent
estimates can be controlled independently
of $j$.

On $\overline D_j\cap\Omega$, we write
\[
    B=m\theta+\frac{\ddbar S}{S}
       -\frac{\ii\partial S\wedge
                    \bar\partial S}{S^2}.
\]
Since $\overline D_j$ is compact,
differentiation with respect to $h$
gives
\[
    |\nabla^hB|_h
    \leq C_j(S^{-1}+S^{-2}+S^{-3})
    \leq C_j'v^{-6}.
\]
By \eqref{eq:v13-projective},
$B\ge cv^{4n}h$. In holomorphic coordinates the difference
of the K\"ahler connections of $B$ and $h$ on $T^{1,0}M$ is
$B^{-1}\nabla^{h,1,0}B$ in endomorphism notation. Hence
\[
\begin{aligned}
    |\nabla^B-\nabla^h|_h
    &\leq C|B^{-1}|_h|\nabla^hB|_h\\
    &\leq C_jv^{-4n-6}.
\end{aligned}
\]
It follows that
\[
    |\nabla^B\theta|_h
    \leq C_jv^{-4n-6}.
\]
Each covariant index costs at most $Cv^{-2n}$ on passing
from the $h$-norm to the $B$-norm. For the three indices
of $\nabla^B\theta$ this gives
\[
    |\nabla^B\theta|_B
    \leq Cv^{-6n}|\nabla^B\theta|_h
    \leq C_jv^{-10n-6}.
\]
In particular, there exist $C_j'>0$
and a fixed $N_0>0$, independent of
$j$, such that
\[
    |\nabla^B\theta|_B
    \leq C_j'v^{-N_0}.
\]

Taking
\[
    0<\zeta_j\leq(1+C'_j)^{-1},
\]
we obtain
\begin{equation}\label{eq:v13-background-derivative}
    \zeta_j|\nabla^B\theta|_B
    \leq v^{-N_0}.
\end{equation}
This choice depends only on the
geometric data on $\overline D_j$.

If $M$ is compact, we take $D_j=M$
and $f_j=0$, with the same definitions
of $b_j$ and $\Theta_j$.

\medskip
\noindent
\emph{A uniform lower bound for the modified background.}
We claim that there exist a positive
integer $a_{\mathrm{exp}}$ and a constant $\lambda>0$,
both independent of $j$, such that
\[
    L=n\log(1+\lambda f_jv^{2a_{\mathrm{exp}}})
\]
satisfies
\begin{equation}\label{eq:v13-floor}
    \Theta_j+\ddbar L
    \geq\frac12(1+\lambda f_jv^{2a_{\mathrm{exp}}})\theta.
\end{equation}

On $\Omega\cap\{f_j>0\}$ we set
\[
    r=\frac{\lambda f_jv^{2a_{\mathrm{exp}}}}
            {1+\lambda f_jv^{2a_{\mathrm{exp}}}}.
\]
Writing $Y=\log f_j+a_{\mathrm{exp}}\log v^2$,
\[
 \ddbar L=nr\ddbar Y+nr(1-r)\ii\partial Y\wedge\bar\partial Y
       \geq nr\ddbar Y.
\]

We write $D=1+cf_jv^{4n}$, so $\Theta_j\ge D\theta$ by
\eqref{eq:v13-complete-background}. We bound each term below
by $-aD\theta$ with $a\ge0$. We fix $d_*>0$ such that $\chi=1$
on $[0,d_*]$. For $0<d_j<d_*$ we have $f_j=d_j^{-2}$ and
\[
    \ddbar\log f_j
    =\frac{2}{d_j}\ddbar\rho
      +\frac{2}{d_j^2}
          \ii\partial\rho\wedge\bar\partial\rho
    \geq-\frac{Cv^{-N}}{d_j}\theta.
\]
For $nr\ddbar\log f_j$ we may therefore take $a$ equal to
\[
    Cv^{-N}
    \frac{\lambda v^{2a_{\mathrm{exp}}}d_j}
    {(d_j^2+\lambda v^{2a_{\mathrm{exp}}})
     (d_j^2+cv^{4n})}.
\]
Using
\[
    \frac{d_j}{d_j^2+\lambda v^{2a_{\mathrm{exp}}}}
       \leq\frac{1}{2\sqrt{\lambda}v^{a_{\mathrm{exp}}}},
\]
we bound this expression by
\[
    C\sqrt{\lambda}\,v^{a_{\mathrm{exp}}-N-4n}.
\]

On the complementary region $d_j\ge d_*$ we argue as follows.
We write
\[
    w_j=\frac{\chi(d_j)}{d_j},
    \qquad f_j=w_j^2.
\]
On $\{f_j>0\}$,
\begin{equation}\label{eq:grid-square}
\begin{aligned}
    f_j\ddbar\log f_j
    &=\ddbar f_j
      -f_j^{-1}\ii\partial f_j
                         \wedge\bar\partial f_j\\
    &=2w_j\ddbar w_j
      -2\ii\partial w_j\wedge\bar\partial w_j.
\end{aligned}
\end{equation}
Since the function $d\mapsto\chi(d)/d$
and its first two derivatives are
bounded on $[d_*,\infty)$, the
estimates for $\rho$ imply
\[
    f_j\ddbar\log f_j
    \geq-Cv^{-N'}\theta
\]
for some fixed $N'>0$, independently
of $j$. Using
$r\leq\lambda f_jv^{2a_{\mathrm{exp}}}$,
we conclude that
\[
    nr\ddbar\log f_j
    \geq-C\lambda
           v^{2a_{\mathrm{exp}}-N'}\theta.
\]

Finally, \eqref{eq:v13-projective-curvature} gives
$na_{\mathrm{exp}}r\ddbar\log v^2\geq-Ca_{\mathrm{exp}}r\theta$.
For this term the relative error can be bounded using
\[
\begin{aligned}
    \frac{Ca_{\mathrm{exp}}r}{1+cf_jv^{4n}}
    &\leq
    \frac{Ca_{\mathrm{exp}}\lambda f_jv^{2a_{\mathrm{exp}}}}
         {1+cf_jv^{4n}}\\
    &\leq Ca_{\mathrm{exp}}\lambda v^{2a_{\mathrm{exp}}-4n}.
\end{aligned}
\]

We choose a positive integer $a_{\mathrm{exp}}\geq
\max\{N+4n,N'/2,2n,1\}$. Then the three error factors
$v^{a_{\mathrm{exp}}-N-4n}$, $v^{2a_{\mathrm{exp}}-N'}$ and
$v^{2a_{\mathrm{exp}}-4n}$ are at most one. With this exponent
fixed, we take $0<\lambda\le c$ so small that
$C_1\sqrt\lambda+C_2\lambda+C_3' a_{\mathrm{exp}}\lambda\le1/2$,
using the constants in the three estimates above.
Then $\lambda v^{2a_{\mathrm{exp}}}\le c v^{4n}$.
It follows that
\[
\begin{aligned}
    \Theta_j+\ddbar L
    &\geq\frac12(1+cf_jv^{4n})\theta\\
    &\geq\frac12(1+\lambda f_jv^{2a_{\mathrm{exp}}})\theta.
\end{aligned}
\]

Since $a_{\mathrm{exp}}$ is a positive integer,
$L$ is smooth on all of $D_j$.
At a point where $v=0$ or $f_j=0$,
the nonnegative function $L$ vanishes
and hence $\ddbar L\geq0$.
Thus \eqref{eq:v13-floor} holds
everywhere on $D_j$.

For the implicit equation \eqref{eq:v13-grid} on
each fixed exhaustion set $D_j$,
we also require a positive form
equivalent to the complete Hermitian
metric
\[
    H_j=(1+f_j)\theta.
\]
We set
\[
    L^0=n\log(1+\lambda_jf_j),
\]
where $\lambda_j>0$ will be chosen
sufficiently small.

We recall from
\eqref{eq:v13-complete-background} that
\[
    \Theta_j\geq(1+\zeta_jf_j)\theta.
\]
On $\{f_j>0\}$, we have
\[
    \ddbar L^0
    \geq
    \frac{n\lambda_jf_j}{1+\lambda_jf_j}
    \ddbar\log f_j.
\]
Near $\partial D_j$, where
$f_j=d_j^{-2}$, the smoothness of
$\rho$ on $\overline D_j$ gives
\[
    \ddbar\log f_j
    \geq-\frac{C_j}{d_j}\theta.
\]
Consequently,
\[
\begin{aligned}
    \ddbar L^0
    &\geq
    -\frac{C_j\lambda_jd_j}
       {(d_j^2+\lambda_j)(d_j^2+\zeta_j)}
       (1+\zeta_jf_j)\theta\\
    &\geq
    -\frac{C_j\sqrt{\lambda_j}}{\zeta_j}
       (1+\zeta_jf_j)\theta.
\end{aligned}
\]
On $\{d_j\ge d_*,\,f_j>0\}$, \eqref{eq:grid-square} gives
\[
    f_j\ddbar\log f_j\geq-C_j\theta,
\]
and hence $\ddbar L^0\geq-C_j\lambda_j\theta$.

Choosing $0<\lambda_j\leq\zeta_j$
sufficiently small, we obtain
\[
    \Theta_j+\ddbar L^0
    \geq\frac12(1+\lambda_jf_j)\theta.
\]
At points where $f_j=0$, this
inequality follows directly from
$L^0\geq0$ and $L^0=0$.

Moreover, near $\partial D_j$,
\[
    L^0=n\log(d_j^2+\lambda_j)
                     -2n\log d_j.
\]
Differentiating this expression gives
\[
    |\ddbar L^0|_\theta
    \leq C_j(1+d_j^{-2}).
\]
Combining this with $f_j=d_j^{-2}$ for $d_j<d_*$
and compactness of $\{d_j\ge d_*\}\subset D_j$ gives
\[
    |\ddbar L^0|_\theta
    \leq C_j(1+f_j)
\]
on $D_j$.

Finally, since $\nu$ and $\theta^n$
are smooth positive volume forms
on $\overline D_j$, we have
\[
    e^{L^0}\nu
    =(1+\lambda_jf_j)^n\nu
    \asymp_j(1+f_j)^n\theta^n.
\]
We therefore obtain
\begin{equation}\label{eq:v13-fixed-background}
    \Theta_j+\ddbar L^0
    \asymp_j H_j,
    \qquad
    e^{L^0}\nu\asymp_j H_j^n.
\end{equation}
Here the equivalence constants may
depend on $j$. In the compact case,
where $f_j=0$, these estimates follow
immediately with $L^0=0$.
\end{proof}

\subsubsection{Elliptic existence on exhaustion domains}
\label{sec:grid-elliptic}

For fixed $j$ and $\delta>0$, we set $t_k=k\delta$ for $k\ge0$.
For a sequence of functions $P_k$,
we write
\[
    D_\delta P_k
       =\frac{P_k-P_{k-1}}{\delta},
       \qquad k\geq1.
\]
\medskip\noindent
\hypertarget{krf-grid-C}{\textbf{Lemma C.}}
For each fixed $j$ and $\delta>0$, starting from $P_0=\psi_j$,
there are smooth $P_k$ for every $k\ge1$ satisfying
\begin{equation}\label{eq:v13-grid}
\begin{aligned}
    G_k&=\alpha+(\varepsilon_j+t_k)
                    \Theta_j+\ddbar P_k>0,\\
    D_\delta P_k&=J_k
                  =\log\frac{G_k^n}{\nu}.
\end{aligned}
\end{equation}
For fixed $j,k,\delta$, $G_k$ is uniformly equivalent to
$H_j=(1+f_j)\theta$ and $P_k-\psi_j-t_kL^0$ is bounded.
In particular $P_k\to+\infty$ at the boundary, if present.

\begin{proof}
By \eqref{eq:grid-initial-approx} and $\Theta_j\ge\theta$,
\[
 G_0=\alpha+\varepsilon_j\Theta_j+\ddbar\psi_j>0.
\]

Let $L^0$ be the function constructed
in \eqref{eq:v13-fixed-background}.
We write
\[
    P_k=\psi_j+t_kL^0+u_k,
    \qquad u_0=0,
\]
and put
\[
    T_j=\alpha+\varepsilon_j\theta
                         +\ddbar\psi_j.
\]
Defining
\[
\begin{aligned}
    \Xi_k&=T_j+\varepsilon_j f_jb_j
              +t_k(\Theta_j+\ddbar L^0),\\
    \mu_j&=e^{L^0}\nu,
\end{aligned}
\]
we obtain the equivalent equation
\begin{equation}\label{eq:v13-absorbed}
    (\Xi_k+\ddbar u_k)^n
    =e^{(u_k-u_{k-1})/\delta}\mu_j,
    \qquad \Xi_k+\ddbar u_k>0.
\end{equation}

We recall that $H_j=(1+f_j)\theta$ is
a complete Hermitian metric on $D_j$.
Since $T_j$ is strictly positive
and extends smoothly to a neighborhood
of $\overline D_j$, and since
$b_j\geq\zeta_j\theta$, we have
\[
    \Xi_k\asymp_{j,k}H_j,
    \qquad \mu_j\asymp_j H_j^n.
\]
These equivalence constants may depend
on $j$, $k$ and $\delta$.

We choose finitely many holomorphic charts
$z_\alpha:U_\alpha\to\C^n$ and $V_\alpha\Subset U_\alpha$
such that the $V_\alpha$ cover $\overline D_j$.
For $x\in V_\alpha\cap D_j$, we set
\begin{equation}\label{eq:grid-charts}
 \Phi_x(y)=z_\alpha^{-1}(z_\alpha(x)+\ell_x y),\quad |y|<4,
 \qquad
 \ell_x=\begin{cases}
 c_j\min\{1,d_j(x)\},&\partial D_j\ne\varnothing,\\
 c_j,&D_j=M\text{ compact}.
 \end{cases}
\end{equation}
Here $c_j>0$ is sufficiently small that these maps are
defined for all such centers. If $\partial D_j\ne\varnothing$,
the bound for $|Dd_j|$ in the finitely many charts allows us
to choose $c_j$ so that
\[
 \tfrac12\le\frac{d_j\circ\Phi_x}{d_j(x)}\le\tfrac32
 \quad\text{on } B_4(0).
\]
In particular $\Phi_x(B_4(0))\subset D_j$.
The derivatives of order $r\ge1$ of this ratio are bounded by
$C_{j,r}\ell_x^r/d_j(x)$. Hence the ratio and its reciprocal
have uniformly bounded derivatives of every order.

For $x$ sufficiently close to
$\partial D_j$, we have
$\ell_x=c_jd_j(x)$ and
$f_j\circ\Phi_x=(d_j\circ\Phi_x)^{-2}$.
The identity
\[
    \ell_x^2(f_j\circ\Phi_x)
    =c_j^2
      \left(\frac{d_j(x)}
                  {d_j\circ\Phi_x}\right)^2
\]
therefore gives uniform coefficient
bounds of every order for the
pullbacks of $H_j$ and $f_jb_j$.

Furthermore,
\[
\begin{aligned}
    L^0\circ\Phi_x+2n\log d_j(x)
    ={}&
    n\log\big((d_j\circ\Phi_x)^2
                           +\lambda_j\big)\\
    &-2n\log
       \left(\frac{d_j\circ\Phi_x}{d_j(x)}\right).
\end{aligned}
\]
The right-hand side has uniformly
bounded derivatives of every order.
In particular, the coefficients of
$\Phi_x^*(\ddbar L^0)$ and all their
derivatives are uniformly bounded.

It follows from the definition of
$\Xi_k$ that its pullback has
uniformly bounded coefficients and
derivatives of every order.
The equivalences
$\Xi_k\asymp_{j,k}H_j$ and
$H_j=(1+f_j)\theta$ also give uniform
positive lower bounds for the
coefficient matrices of both
pullback metrics.

Writing $\nu=\nu_\alpha dV_{\rm E}$ in the chart $z_\alpha$,
we have near the boundary
\[
 \frac{\Phi_x^*\mu_j}{dV_{\rm E}}
 = c_j^{2n}(\nu_\alpha\circ\Phi_x)
    \left(\frac{d_j(x)}{d_j\circ\Phi_x}\right)^{2n}
    \big((d_j\circ\Phi_x)^2+\lambda_j\big)^n.
\]
The right-hand side is bounded away from zero and has
uniformly bounded derivatives of every order.

For centers with $d_j(x)$ bounded below by a fixed positive
constant these conclusions follow by compactness. The bounds are
for fixed $j$, $k$ and $\delta$.

For a nonnegative integer $r$ and
$0<\gamma<1$, let
$C_b^{r,\gamma}(D_j)$ denote the
Banach space with norm
\begin{equation}\label{eq:grid-holder}
    \|u\|_{C_b^{r,\gamma}(D_j)}
    :=
    \sup_{x\in D_j}
    \|u\circ\Phi_x\|_{C^{r,\gamma}(B_1(0))}.
\end{equation}
Completeness follows by taking chartwise limits, which agree
on overlaps. If $x'=\Phi_x(y)$, $|y|<2$, then
$\ell_{x'}\asymp_j\ell_x$ by \eqref{eq:grid-charts} and the
depth ratio bound. In a ball of fixed radius about $y$ the
map $\Phi_{x'}^{-1}\circ\Phi_x$ takes values in $B_1$.
Indeed the original transitions have bounded derivatives on
the compact chart margins, and the $r$th derivatives after
rescaling are bounded by $C_{j,r}\ell_x^r/\ell_{x'}$ for
$r\ge1$. Thus the chain rule controls each local H\"older
quotient. For pairs separated by at least this radius we
use the supremum bound. Hence
\[
    \sup_{x\in D_j}
    \|u\circ\Phi_x\|_{C^{r,\gamma}(B_2(0))}
    \leq C_{j,r,\gamma}
         \|u\|_{C_b^{r,\gamma}(D_j)}.
\]
We may therefore use $B_2$ in \eqref{eq:grid-holder} with
an equivalent norm on $C_b^{r,\gamma}(D_j)$.

Finally, let $R$ be a smooth
nonnegative proper function on $D_j$
that agrees with $-\log d_j$ near
$\partial D_j$. Then
\begin{equation}\label{eq:v13-height}
    |\partial R|_{H_j}
       +|\ddbar R|_{H_j}\leq C_j.
\end{equation}
When $D_j=M$ is compact, we instead
use a finite coordinate cover and
take $R=0$.

\medskip
\noindent
\emph{A differential inequality for the trace.}
We first derive a differential inequality
that will be used both in the existence
argument on each $D_j$ and in the
subsequent estimates independent of $j$.

Let $B_0$ be a K\"ahler metric and
suppose that a smooth positive
Hermitian form $G$ can be written as
\[
    G=K_0+s_0 f_jb_j,
\]
where $K_0$ is a smooth closed real
$(1,1)$-form and $s_0\geq0$ is constant.
We set
\[
    W=\tr_{B_0}G,\qquad H=\tr_G B_0.
\]

At a fixed point, we choose holomorphic
normal coordinates for $B_0$ in which
$G$ is diagonal, with eigenvalues
$\lambda_1,\ldots,\lambda_n$.
For brevity, we write $Q=f_jb_j$ and set
\[
\begin{aligned}
    \mathcal E
       &=\sum_{i,l}\lambda_l^{-1}
         (Q_{l\bar l,i\bar i}
                    -Q_{i\bar i,l\bar l}),\\
    c_a&=s_0\sum_i
         (Q_{i\bar i,a}-Q_{a\bar i,i}).
\end{aligned}
\]
Here the subscripts following commas
denote partial derivatives in these
coordinates.

Differentiating $\log\det(G_{i\bar j})$ twice gives
\[
\begin{aligned}
    \Delta_{B_0}\log\det G
    ={}&\sum_{i,l}\lambda_l^{-1}
                       G_{l\bar l,i\bar i}\\
       &-\sum_{i,p,q}
          \frac{|G_{p\bar q,i}|^2}
               {\lambda_p\lambda_q}.
\end{aligned}
\]
On the other hand, differentiating
$W=\tr_{B_0}G$ gives
\[
    \Delta_G W
    \geq
    \sum_{i,l}\lambda_l^{-1}
                     G_{i\bar i,l\bar l}
       -C_{B_0}WH,
\]
where $C_{B_0}$ is determined by
a bound for the curvature of $B_0$.

Writing $K_0$ locally as $\ddbar u_0$, commutation of
ordinary derivatives gives
$(K_0)_{l\bar l,i\bar i}=(K_0)_{i\bar i,l\bar l}$.
Thus the contracted difference is $s_0\mathcal E$ and
\[
\begin{aligned}
    \Delta_G W
    \geq{}&
       \Delta_{B_0}\log\det G
       +\sum_{i,p,q}
          \frac{|G_{p\bar q,i}|^2}
               {\lambda_p\lambda_q}\\
       &-C_{B_0}WH-s_0|\mathcal E|.
\end{aligned}
\]

Closedness of $K_0$ also gives
\[
    W_a-c_a=\sum_iG_{a\bar i,i}.
\]
Applying the Cauchy--Schwarz inequality
with weights $\lambda_i$, we obtain
\[
    |W_a-c_a|^2
    \leq W\sum_i
               \frac{|G_{a\bar i,i}|^2}{\lambda_i}.
\]
Multiplying by $\lambda_a^{-1}$
and summing over $a$ yields
\[
    \frac{|\partial W-c|_G^2}{W}
    \leq\sum_{i,p,q}
              \frac{|G_{p\bar q,i}|^2}
                   {\lambda_p\lambda_q}.
\]

Using
\[
    \Delta_G\log W
       =\frac{\Delta_G W}{W}
            -\frac{|\partial W|_G^2}{W^2}
\]
and
\[
    |\partial W-c|_G^2-|\partial W|_G^2
    \geq-2\Re\langle c,\partial W\rangle_G,
\]
we conclude that
\begin{equation}\label{eq:v13-forward}
\begin{aligned}
    \Delta_G\log W
    \geq{}&
       \frac{\Delta_{B_0}\log\det G}{W}
       -C_{B_0}H-\frac{s_0|\mathcal E|}{W}\\
       &-\frac2W
          \Re\langle c,\partial\log W\rangle_G.
\end{aligned}
\end{equation}

\medskip
\noindent
\emph{The continuity method.}
Inductively $u_{k-1}$ belongs to $C_b^{r,\gamma}(D_j)$
for all $r\ge0$ and $0<\gamma<1$, with the chart norms
\eqref{eq:grid-holder}. This holds for $u_0=0$.
To connect \eqref{eq:v13-absorbed} to the zero solution we set
\[
    b=\log\frac{\mu_j}{\Xi_k^n}
                         -\frac{u_{k-1}}{\delta}
\]
and consider
\begin{equation}\label{eq:v13-continuity}
    \log\frac{(\Xi_k+\ddbar u)^n}{\Xi_k^n}
       =\frac{u}{\delta}+\lambda_1b,
       \qquad 0\leq\lambda_1\leq1.
\end{equation}
The function $b$ has uniformly bounded
derivatives of every order in the
rescaled coordinate charts.

We work in $C_b^{2,\gamma}(D_j)$
and require
\[
    G=\Xi_k+\ddbar u\asymp H_j.
\]
The set of functions satisfying this
positivity condition is open in
$C_b^{2,\gamma}(D_j)$.
At $\lambda_1=0$, equation
\eqref{eq:v13-continuity} has the
solution $u=0$. Every solution in this class is smooth on $D_j$.
To see this, we fix a relatively compact coordinate ball
$B\Subset D_j$ and a real coordinate direction $e_a$.
For sufficiently small $h\ne0$, we set
\[
    v_h(x)=\frac{u(x+he_a)-u(x)}{h},
    \qquad
    D_hF(x)=\frac{F(x+he_a)-F(x)}{h}.
\]
Taking difference quotients in
\eqref{eq:v13-continuity} gives
\[
\begin{aligned}
    a_h^{i\bar l}(v_h)_{i\bar l}-\delta^{-1}v_h
    ={}&D_h\log\det\Xi_k
        -a_h^{i\bar l}D_h(\Xi_k)_{i\bar l}
        +\lambda_1D_hb,
\end{aligned}
\]
where
\[
    a_h^{i\bar l}(x)=
    \int_0^1
    \bigl((1-s)G(x)+sG(x+he_a)\bigr)^{i\bar l}\,ds.
\]
Since $u\in C^{2,\gamma}$ and $G>0$, the matrices
$(a_h^{i\bar l})$ are uniformly elliptic and have
uniform $C^\gamma$ bounds on smaller coordinate balls,
independently of $h$. The right-hand side has a uniform
$C^\gamma$ bound because $\Xi_k$ and $b$ are smooth.
Since $u\in C^{2,\gamma}$, the difference quotients
$v_h$ are uniformly bounded in $L^\infty$ on
relatively compact coordinate balls.
The interior Schauder estimate
\cite[Theorem~6.2]{GilbargTrudinger2001}
therefore gives uniform local $C^{2,\gamma}$ estimates
for $v_h$, independently of $h$.
Local compactness gives convergence along a subsequence in
$C^{2,\gamma'}$ for $0<\gamma'<\gamma$ to $\partial_{x^a}u$.
The uniform $\gamma$-H\"older inequality for the second
derivatives passes to the limit at each pair of points.
Thus $u\in C_{\rm loc}^{3,\gamma}$. If $u\in C_{\rm loc}^{r+2,\gamma}$,
$r\ge1$, differentiating the equation $r$ times gives a
linear equation for each derivative of order $r$, with
coefficients and remaining terms in $C_{\rm loc}^{1,\gamma}$.
The same difference quotient estimate yields
$u\in C_{\rm loc}^{r+3,\gamma}$.

We establish estimates independent
of $\lambda_1$, with constants allowed
to depend on $j$, $k$, $\delta$ and
$u_{k-1}$.

\medskip
\noindent
\emph{Zeroth-order estimate.}
For $\xi>0$, the boundedness of $u$
and properness of $R$ imply that
$u-\xi R$ attains its maximum.
At a maximum point,
\[
    \ddbar u\leq\xi\ddbar R
                   \leq C_j\xi H_j.
\]
Since $\Xi_k\asymp_{j,k}H_j$,
equation \eqref{eq:v13-continuity}
gives at that point
\[
    \frac{u}{\delta}+\lambda_1b
    \leq n\log(1+C\xi).
\]
Letting $\xi\downarrow0$ yields
\[
    \sup_{D_j}u\leq\delta\|b\|_\infty.
\]

Similarly, at a minimum point of
$u+\xi R$,
\[
    \ddbar u\geq-\xi\ddbar R
                   \geq-C_j\xi H_j.
\]
For sufficiently small $\xi$,
we therefore obtain
\[
    \frac{u}{\delta}+\lambda_1b
    \geq n\log(1-C\xi).
\]
Letting $\xi\downarrow0$ gives the
corresponding lower bound for $u$.

Consequently,
\begin{equation}\label{eq:v13-elliptic-C0}
    \|u\|_{L^\infty(D_j)}
       \leq\delta\|b\|_{L^\infty(D_j)}.
\end{equation}
In particular, by
\eqref{eq:v13-continuity} and the
equivalence of $\Xi_k$ and $H_j$,
there exists $C>0$, independent
of $\lambda_1$, such that
\begin{equation}\label{eq:v13-elliptic-volume}
    C^{-1}\leq\frac{G^n}{H_j^n}\leq C.
\end{equation}

\medskip
\noindent
\emph{Second-order estimate.}
In \eqref{eq:v13-forward} we take $B_0=\theta$ and
\[
    G=\Xi_k+\ddbar u.
\]
Since the nonclosed part of $G$ is
$(\varepsilon_j+t_k)f_jb_j$, we take
$s_0=\varepsilon_j+t_k$ in that
inequality.

The smooth bounds for $b_j$ and $\theta$
on $\overline D_j$, together with
the definition of $f_j$, give
\[
\begin{aligned}
    |c|_\theta&\leq C(1+f_j)^{3/2},\\
    s_0|\mathcal E|
        &\leq C(1+f_j)^2\tr_G\theta.
\end{aligned}
\]
Indeed, derivatives of orders one and two of $d_j^{-2}$
are $O_j(d_j^{-3})$ and $O_j(d_j^{-4})$ near the boundary,
and $b_j$ is smooth across it.

Equation \eqref{eq:v13-continuity}
gives
\[
    \log\det G
       =\log\det\Xi_k
                     +\frac{u}{\delta}+\lambda_1b.
\]
Moreover,
\[
    \Delta_\theta u
       =\tr_\theta G-\tr_\theta\Xi_k.
\]
Since $\Xi_k\asymp_{j,k}H_j$,
the uniform bounds in the rescaled
coordinate charts give
\[
    \Delta_\theta\log\det G
    \geq-C(1+f_j).
\]
Here we have used the positivity
of $\tr_\theta G$.

We set
\[
    W_H=\tr_{H_j}G
       =\frac{\tr_\theta G}{1+f_j},
    \qquad H_H=\tr_G H_j.
\]
By \eqref{eq:v13-elliptic-volume}
and the arithmetic--geometric
mean inequality,
\[
    W_H\geq
       n\left(\frac{G^n}{H_j^n}\right)^{1/n}
       \geq c_0>0.
\]

A holomorphic coordinate change adds the logarithm of the
squared modulus of a nonvanishing Jacobian to $\log\det G$.
Thus the lower bound for $\Delta_\theta\log\det G$ also
holds in the normal coordinates of \eqref{eq:v13-forward}.

We write
\[
    W=(1+f_j)W_H,\qquad
    H=(1+f_j)^{-1}H_H.
\]
By the estimates for $\mathcal E$
and $\Delta_\theta\log\det G$,
\[
\begin{aligned}
    \frac{s_0|\mathcal E|}{W}
       &\leq\frac{CH_H}{W_H},\\
    \frac{\Delta_\theta\log\det G}{W}
       &\geq-\frac{C}{W_H}.
\end{aligned}
\]
Furthermore, putting $a=c/W$, we have
\[
    |a|_{H_j}
    \leq
    \frac{C(1+f_j)^{3/2}}
         {(1+f_j)^{1/2}W}
    =\frac{C}{W_H}.
\]

Near the boundary,
$\log(1+f_j)=\log(1+d_j^2)-2\log d_j$.
The derivative bounds for the depth ratio in
\eqref{eq:grid-charts} and compactness elsewhere give
\[
    |\partial\log(1+f_j)|_{H_j}
       +|\ddbar\log(1+f_j)|_{H_j}
    \leq C.
\]
In particular,
\[
\begin{aligned}
    |\Delta_G\log(1+f_j)|
       &\leq CH_H,\\
    |\langle a,\partial\log(1+f_j)\rangle_G|
       &\leq\frac{CH_H}{W_H}.
\end{aligned}
\]
Substituting the bounds for the two logarithmic derivatives and
\[
    \partial\log W
    =\partial\log W_H
       +\partial\log(1+f_j)
\]
into \eqref{eq:v13-forward}, and
using the lower bound $W_H\geq c_0>0$,
we obtain
\begin{equation}\label{eq:v13-fixed-trace}
    \Delta_G\log W_H
    \geq-C(1+H_H)
          -2\Re\langle a,\partial\log W_H\rangle_G,
    \qquad
    |a|_{H_j}\leq\frac{C}{W_H}.
\end{equation}

For $A_0>0$ we choose $M_0>0$
such that, by \eqref{eq:v13-elliptic-C0},
\[
    1\leq u+M_0\leq C_0
\]
on $D_j$.
For $\xi>0$, we consider
\[
    \mathcal Q_\xi
       =\log W_H-A_0u
                     +(u+M_0)^{-1}-\xi R.
\]
For each solution in the continuity
method, $G\asymp H_j$ and $u$ is bounded.
Thus $\mathcal Q_\xi$ attains its
maximum at a point $x_\xi\in D_j$.

At this point,
\[
    \partial\log W_H
       =\bigl(A_0+(u+M_0)^{-2}\bigr)\partial u
                              +\xi\partial R.
\]
Since
\[
    \Delta_G u=n-\tr_G\Xi_k,
\]
we have
\[
\begin{aligned}
    \Delta_G\bigl(-A_0u+(u+M_0)^{-1}\bigr)
      ={}&
      \bigl(A_0+(u+M_0)^{-2}\bigr)
                    (\tr_G\Xi_k-n)\\
      &+2(u+M_0)^{-3}|\partial u|_G^2.
\end{aligned}
\]

At $x_\xi$ we apply $2XY\le X^2+Y^2$ with
\[
 X=(u+M_0)^{-3/2}|\partial u|_G,\qquad
 Y=(u+M_0)^{3/2}\bigl(A_0+(u+M_0)^{-2}\bigr)|a|_G .
\]
Since $1\le u+M_0\le C_0$, we obtain
\[
\begin{aligned}
    &2\bigl(A_0+(u+M_0)^{-2}\bigr)
                     |\langle a,\partial u\rangle_G|\\
    &\qquad\leq
       (u+M_0)^{-3}|\partial u|_G^2
       +C(A_0+1)^2|a|_G^2.
\end{aligned}
\]
Since
\[
    |a|_G^2
       \leq H_H|a|_{H_j}^2
       \leq\frac{CH_H}{W_H^2},
\]
subtracting this bound from the positive term
$2(u+M_0)^{-3}|\partial u|_G^2$ leaves an error of at most
\[
    \frac{C(A_0+1)^2}{W_H^2}H_H.
\]

By \eqref{eq:v13-height} and $W_H\geq c>0$,
$\xi|\Delta_GR|+2\xi|\langle a,\partial R\rangle_G|
\leq C\xi H_H$.

There exists $c_1>0$ such that
$\Xi_k\geq c_1H_j$.
Using $\partial\mathcal Q_\xi=0$ in
\eqref{eq:v13-fixed-trace}, the two bounds above for the
gradient and the $R$ terms give at $x_\xi$
\[
\begin{aligned}
    0\geq\Delta_G\mathcal Q_\xi
    \geq{}&
       \left(
          c_1A_0-C
          -\frac{C(A_0+1)^2}{W_H^2}
          -C\xi
       \right)H_H\\
       &-C(A_0+1).
\end{aligned}
\]

We first choose $A_0$ sufficiently
large that $c_1A_0-C\geq2$.
We then choose a sufficiently large
constant $L_0$ such that
\[
    \frac{C(A_0+1)^2}{L_0^2}\leq\frac12.
\]
Finally, we restrict $\xi>0$ so that
$C\xi\leq1/2$.

If $W_H(x_\xi)\geq L_0$, the coefficient of $H_H$ in
the lower bound for $\Delta_G\mathcal Q_\xi$ is at least $1$,
hence $H_H(x_\xi)\leq C(A_0+1)$.
The eigenvalue inequality
\[
    W_H
    \leq n\frac{G^n}{H_j^n}H_H^{n-1}
\]
and \eqref{eq:v13-elliptic-volume}
then give a uniform upper bound
for $W_H(x_\xi)$.
If $W_H(x_\xi)<L_0$, this bound
already holds.

Since the terms
$-A_0u+(u+M_0)^{-1}$ are uniformly
bounded and $R\geq0$, it follows
that
\[
    \sup_{D_j}\mathcal Q_\xi\leq C,
\]
independently of sufficiently small
$\xi$ and of $\lambda_1$.

Letting $\xi\downarrow0$, we conclude
that $W_H\leq C$ on $D_j$.
Together with
\eqref{eq:v13-elliptic-volume}, this
proves
\begin{equation}\label{eq:v13-elliptic-equivalence}
    C^{-1}H_j\leq G\leq CH_j,
\end{equation}
with a constant independent of
$\lambda_1$.

\medskip
\noindent
\emph{Higher-order estimates.}
By \eqref{eq:v13-elliptic-equivalence},
the coefficient matrices of $G$
are uniformly bounded above and below
in the rescaled coordinate charts.

Since
\[
    \ddbar u=G-\Xi_k,
\]
the Euclidean Laplacian of $u$ is
uniformly bounded in these charts.
By \eqref{eq:local-poisson-control}, with Euclidean reference
metric and background $\Phi_x^*\Xi_k$, and
\eqref{eq:v13-elliptic-C0}, we obtain uniform $W^{2,p}$ bounds
for $u\circ\Phi_x$ on smaller balls,
for every $1<p<\infty$.
Taking $p>2n$ gives a uniform
$C^{1,\beta}$ bound for some
$0<\beta<1$.

In local holomorphic coordinates,
equation \eqref{eq:v13-continuity}
takes the form
\[
    \log\det\bigl((\Xi_k)_{i\bar l}
                              +u_{i\bar l}\bigr)
       =\log\det((\Xi_k)_{i\bar l})
                     +\frac{u}{\delta}+\lambda_1b.
\]
The right-hand side has a uniform
H\"older bound.

We apply the nonlinear elliptic
estimate of
\cite[Theorem~1.2]{TosattiWangWeinkoveYangV13}.
Using the maps $\iota$ and $p$
introduced in
Section~\ref{sec:preliminaries}, we set
\[
\begin{aligned}
    \mathcal S(x)&=\iota((\Xi_k)_{i\bar l}(x)),\\
    \mathcal T(N)&=\tfrac12p(N),\\
    f_{\rm loc}(x)
       &=\log\det((\Xi_k)_{i\bar l}(x))
          +\delta^{-1}u(x)+\lambda_1b(x).
\end{aligned}
\]
By \eqref{eq:v13-elliptic-equivalence},
there exist $0<c<C$, independent
of $\lambda_1$ and of the coordinate
chart, such that
\[
    \mathcal S(x)+\mathcal T(D^2u(x))
    =\iota((G_{i\bar l}(x)))\in\mathcal K,
\]
where
\[
    \mathcal K=
    \{N\in\operatorname{Sym}(2n,\R):
             cI_{2n}\leq N\leq CI_{2n}\}
\]
is compact and convex.

Let $\mathcal F$ be a smooth function
on $\operatorname{Sym}(2n,\R)$
agreeing with $\frac12\log\det N$
on a neighborhood of $\mathcal K$.
Since
$\det\iota(G)=(\det G)^2$,
equation \eqref{eq:v13-continuity}
takes the form
\[
    \mathcal F\big(\mathcal S(x)
                  +\mathcal T(D^2u(x))\big)
    =f_{\rm loc}(x).
\]

We verify conditions (H1)--(H3) of
\cite[Theorem~1.2]{TosattiWangWeinkoveYangV13}.
The function $\mathcal F$ is concave
on $\mathcal K$ and satisfies
\[
    \frac1{2C}I_{2n}
    \leq D_N\mathcal F(N)
    =\tfrac12N^{-1}
    \leq\frac1{2c}I_{2n},
    \qquad N\in\mathcal K.
\]
Since $\mathcal F$ is independent
of $x$ and bounded on $\mathcal K$,
condition (H1) holds.

The map $\mathcal T$ is linear,
and for every $P\geq0$,
\[
    \mathcal T(P)\geq0,\qquad
    \frac14\|P\|_{\rm op}
    \leq\|\mathcal T(P)\|_{\rm op}
    \leq\frac12\|P\|_{\rm op}.
\]
This verifies (H2). The uniform
coordinate bounds for $\Xi_k$
give the required H\"older bounds
for $\mathcal S$, verifying (H3).

Finally, the $C^{1,\beta}$
estimate for $u$ and the coordinate
bounds for $\Xi_k$ and $b$ give
\[
    \|f_{\rm loc}\|_{C^\beta}\leq C_\beta
\]
on smaller coordinate balls.
On each rescaled unit ball all constants are independent of
the center and of $\lambda_1$. Hence
\cite[Theorem~1.2]{TosattiWangWeinkoveYangV13} gives an
interior $C^{2,\gamma_0}$ estimate on $B_{1/2}(0)$ for some
$\gamma_0>0$. We may recenter to obtain this estimate on
the balls of \eqref{eq:grid-holder}.

Differentiating \eqref{eq:v13-continuity} in the real coordinate
$x^a$ and writing $v_a=\partial_{x^a}u$, we obtain
\begin{equation}\label{eq:v13-coordinate-linearization}
\begin{aligned}
    G^{i\bar l}(v_a)_{i\bar l}-\delta^{-1}v_a
    ={}&
    \bigl((\Xi_k)^{i\bar l}-G^{i\bar l}\bigr)
        \partial_{x^a}(\Xi_k)_{i\bar l}\\
    &+\lambda_1\partial_{x^a}b.
\end{aligned}
\end{equation}
We denote the right-hand side of
\eqref{eq:v13-coordinate-linearization} by $f_a$.
The two-sided metric bound
\eqref{eq:v13-elliptic-equivalence} and the
$C^{2,\gamma_0}$ estimate for $u$ imply that the
coefficient matrix $(G^{i\bar l})$ is uniformly elliptic
and uniformly bounded in $C^{\gamma_0}$.
The right-hand side of \eqref{eq:v13-coordinate-linearization}
is also uniformly bounded in $C^{\gamma_0}$.

For nested coordinate balls $B'\Subset B$, the interior
Schauder estimate \cite[Theorem~6.2]{GilbargTrudinger2001}
therefore gives
\[
    \|v_a\|_{C^{2,\gamma_0}(B')}
    \leq C\left(
        \|v_a\|_{L^\infty(B)}
       +\|f_a\|_{C^{\gamma_0}(B)}
    \right).
\]
This yields a uniform $C^{3,\gamma_0}$ bound for $u$.
Differentiating \eqref{eq:v13-coordinate-linearization}
further and applying the same interior estimates on
successively smaller balls proves, by induction,
uniform bounds for derivatives of $u$ of every order.

Consequently, for every nonnegative
integer $r$ and every $0<\gamma<1$,
\[
    \|u\|_{C_b^{r,\gamma}(D_j)}
    \leq C_{r,\gamma},
\]
with constants independent of
$\lambda_1$. Indeed, the uniform
bounds for derivatives of order
$r+1$ give the required H\"older
bounds for derivatives of order $r$.

\medskip
\noindent
\emph{Invertibility of the linearized operator.}
The linearization of
\eqref{eq:v13-continuity} at a
solution $u$ is
\[
    \mathcal L v
       =\Delta_Gv-\delta^{-1}v.
\]
We claim that
\[
    \mathcal L:
       C_b^{2,\gamma}(D_j)
           \longrightarrow C_b^{0,\gamma}(D_j)
\]
is an isomorphism.

For $q\in C_b^{0,\gamma}(D_j)$ we set $M_q=\delta\|q\|_\infty$.
For any coordinate ball $B\Subset D_j$ and $\varphi\in C(\partial B)$,
let $u_{B,\varphi}\in C(\overline B)\cap C^{2,\gamma}_{\rm loc}(B)$
solve
\[
 \mathcal L u_{B,\varphi}=q\quad\text{in }B,\qquad
 u_{B,\varphi}|_{\partial B}=\varphi.
\]
Existence and uniqueness follow from
\cite[Theorem~6.13]{GilbargTrudinger2001}. In real coordinates
the coefficients are smooth on $\overline B$, the principal
matrix is strictly positive, the zeroth order coefficient is
$-\delta^{-1}$ and $B$ satisfies the exterior sphere condition.

Let $\mathscr P_q$ consist of the functions $w\in C(D_j)$
with $|w|\le M_q$ such that $\mathcal L\phi(x)\ge q(x)$
whenever $\phi\in C^2$ touches $w$ from above at $x$.
The constant $-M_q$ belongs to $\mathscr P_q$, and finite
maxima preserve $\mathscr P_q$. We set
\[
 v(x)=\sup_{w\in\mathscr P_q} w(x).
\]
For $w\in\mathscr P_q$, let $u=u_{B,w|_{\partial B}}$.
If $m=\max_{\overline B}(w-u)>0$, then $u+m$ touches $w$
from above at an interior point, whereas
$\mathcal L(u+m)=q-m/\delta<q$. Hence $w\le u$ on $B$.
An interior maximum of $u$ greater than $M_q$ would give
$q=\mathcal L u<-M_q/\delta$ there. Thus $u\le M_q$.
The function equal to $u$ on $B$ and $w$ elsewhere belongs
to $\mathscr P_q$, since any upper test at a point of
$\partial B$ also touches $w$ from above.

Let $\{x_m:m\ge1\}$ be dense in $B$. Taking finite maxima,
we obtain $w_l\in\mathscr P_q$ satisfying
$w_l(x_m)>v(x_m)-1/l$ for $m\le l$.
The functions $u_l=u_{B,w_l|_{\partial B}}$ satisfy
\[
    w_l\leq u_l\leq v,\qquad
    \mathcal L u_l=q,\qquad |u_l|\leq M_q .
\]
By \cite[Theorem~6.2]{GilbargTrudinger2001} they are
locally bounded in $C^{2,\gamma}(B)$. A subsequence
converges in $C^2_{\rm loc}(B)$ to a solution $u\leq v$
with $u(x_m)=v(x_m)$ for all $m$. Since $v$ is the
supremum of continuous functions, it is lower
semicontinuous. For $x_{m_i}\to x$ we therefore have
\[
    v(x)\leq\liminf_i v(x_{m_i})
          =\lim_i u(x_{m_i})=u(x).
\]
Hence $v=u$ on $B$. Since $B$ was arbitrary,
$\mathcal L v=q$ on $D_j$ and $|v|\leq M_q$.

In \eqref{eq:grid-charts}, \eqref{eq:v13-elliptic-equivalence}
and the higher derivative bounds give uniform ellipticity and
uniform $C^\gamma$ coefficient bounds. The same interior
estimate on $B_1\Subset B_2$ and \eqref{eq:grid-holder} give
\[
 \|v\|_{C_b^{2,\gamma}(D_j)}
 \le C\big(\|v\|_\infty+\|q\|_{C_b^{0,\gamma}(D_j)}\big)
 \le C'\|q\|_{C_b^{0,\gamma}(D_j)} .
\]
For a bounded homogeneous solution $v$, at a maximum of
$v-\xi R$ we have
$\delta^{-1}v=\Delta_Gv\le\xi\Delta_G R\le C\xi$ by
\eqref{eq:v13-height} and \eqref{eq:v13-elliptic-equivalence}.
Comparing with any fixed point and letting $\xi\downarrow0$
gives $v\le0$. Applying this to $-v$ gives uniqueness.
On compact $M$ the argument uses the finite atlas and $R=0$.

\medskip
\noindent
\emph{Completion of the continuity method.}
The nonlinear operator in
\eqref{eq:v13-continuity} is smooth
on the open subset of
$C_b^{2,\gamma}(D_j)$ where
$\Xi_k+\ddbar u\asymp H_j$.
The isomorphism $\mathcal L:C_b^{2,\gamma}\to C_b^{0,\gamma}$
proved above and the implicit function theorem give openness.

To prove closedness, let
$\lambda_{1,l}\to\lambda_{1,\infty}$
be a sequence of solvable parameters
with corresponding solutions $u_l$.
The uniform estimates established
above give, after passing to a
subsequence,
\[
    u_l\longrightarrow u_\infty
       \quad\text{in }C^\infty_{\mathrm{loc}}(D_j).
\]
The limiting function retains
the uniform bounds in the rescaled
coordinate charts and satisfies
\[
    C^{-1}H_j
    \leq\Xi_k+\ddbar u_\infty
    \leq CH_j.
\]
It therefore belongs to the same
open subset of $C_b^{2,\gamma}(D_j)$
and solves \eqref{eq:v13-continuity}
at $\lambda_{1,\infty}$.

Since the equation is solvable at
$\lambda_1=0$, openness and closedness
give solvability at $\lambda_1=1$.
This yields a smooth bounded solution
$u_k$ of \eqref{eq:v13-absorbed},
with uniformly bounded derivatives
of every order in the rescaled
coordinate charts.

Induction on $k$ gives solutions
of \eqref{eq:v13-grid} for every
$k\geq1$. Each $G_k$ is uniformly
equivalent to $H_j$ and hence complete.
If $\partial D_j\ne\varnothing$, then
$\lim_{x\to\partial D_j}L^0(x)=+\infty$. Since $\psi_j$
and $u_k$ are bounded, for $k\geq1$ we obtain
\[
    P_k(x)=\psi_j(x)+t_k L^0(x)+u_k(x)
       \longrightarrow+\infty\qquad(x\to\partial D_j).
\]

\end{proof}

\subsubsection{Uniform estimates for the implicit solutions}
\label{sec:grid-uniform}

\noindent\hypertarget{krf-grid-D}{\textbf{Lemma D.}}
For the solutions of \hyperlink{krf-grid-C}{Lemma~C} the volume, concavity and slope
bounds \eqref{eq:v13-weightfloor}, \eqref{eq:v13-discrete-concavity}
and \eqref{eq:v13-discrete-secant} hold for every $\delta>0$.
For fixed projective data there are steps
$0<\delta_j\le1$ decreasing to zero, independent of the final
time, for which \eqref{eq:v13-Wglobal} and
\eqref{eq:v13-local-grid-trace} hold with constants independent
of the initial current.

\begin{proof}
We fix $S_*>0$ and consider $t_k\le S_*$. Unless otherwise
indicated, the bounds below are uniform in $j,\delta,k$.
We write $f=f_j$ and $\Delta_k=\Delta_{G_k}$.

\medskip
\noindent
\emph{Volume lower bounds.}
Let either $L=0$ and $c=1$, or let $L$
be the function constructed in
\eqref{eq:v13-floor} and $c=1/2$.
In both cases,
\[
    \Theta_j+\ddbar L>0,\qquad
    (\Theta_j+\ddbar L)^n\geq c^ne^L\nu.
\]
We claim that
\begin{equation}\label{eq:grid-floor-induction}
    G_k^n\geq (ct_k)^ne^L\nu,
    \qquad k\geq1.
\end{equation}

By \eqref{eq:v13-grid},
\begin{equation}\label{eq:v13-tensor-difference}
    \frac{G_k-G_{k-1}}{\delta}
       =\Theta_j+\ddbar J_k.
\end{equation}
Taking the trace with respect to $G_k$
gives
\[
    \Delta_k(J_k-L)
    =\frac{n-\tr_{G_k}G_{k-1}}{\delta}
       -\tr_{G_k}(\Theta_j+\ddbar L).
\]

We set
\[
    z_k=ct_k\exp\left(\frac{L-J_k}{n}\right).
\]
The arithmetic--geometric mean inequality
gives
\[
    \tr_{G_k}(\Theta_j+\ddbar L)
    \geq\frac{nz_k}{t_k}.
\]
For $k>1$, the arithmetic--geometric mean inequality and
\eqref{eq:grid-floor-induction} at $k-1$ give
\[
\begin{aligned}
    \tr_{G_k}G_{k-1}
    &\geq n\left(\frac{G_{k-1}^n}{G_k^n}\right)^{1/n}\\
    &\geq n\frac{t_{k-1}}{t_k}z_k.
\end{aligned}
\]
For $k=1$, the latter inequality follows
directly from $G_0>0$ and $t_0=0$.

Since $t_k-t_{k-1}=\delta$, we obtain
\[
    \Delta_k(J_k-L)
    \leq\frac{n}{\delta}(1-z_k).
\]
The chain rule therefore gives
\[
\begin{aligned}
    \Delta_k z_k
    &=z_k\left(
         -\frac1n\Delta_k(J_k-L)
         +\frac1{n^2}|\partial(J_k-L)|_{G_k}^2
         \right) \geq\frac{z_k(z_k-1)}{\delta}.
\end{aligned}
\]

Since $v\leq1$ and $\nu\leq\theta^n$,
both choices of $L$ satisfy
\[
    e^L\nu\leq C(1+f_j)^n\theta^n
             =CH_j^n.
\]
For each fixed $j$ and $k$, the
equivalence $G_k\asymp H_j$ therefore
implies that $z_k$ is bounded.

Let $R$ be the proper function in
\eqref{eq:v13-height}, and let
$x_\xi$ be a maximum point of
$z_k-\xi R$. Then
\[
    \frac{z_k(x_\xi)(z_k(x_\xi)-1)}{\delta}
    \leq\Delta_k z_k(x_\xi)
    \leq\xi\Delta_kR(x_\xi)
    \leq C_{j,k}\xi.
\]
Since $R\geq0$ and $z_k$ is bounded,
\[
    \lim_{\xi\downarrow0}z_k(x_\xi)
    =\sup_{D_j}z_k.
\]
Letting $\xi\downarrow0$ in the
preceding inequality gives
$\sup_{D_j}z_k\leq1$.
This proves the claimed volume lower
bound by induction.

Applying the result with the two
choices of $L$ and $c$, and writing
\[
    F_k=J_k-n\log t_k,
    \qquad k\geq1,
\]
we obtain
\begin{equation}\label{eq:v13-weightfloor}
    F_k\geq0,\qquad
    1+\lambda fv^{2a_{\mathrm{exp}}}\leq2e^{F_k/n}.
\end{equation}

\medskip
\noindent
\emph{Temporal concavity.}
We set
\[
    I_{\delta,k}
       =n\delta\sum_{i=1}^k\log t_i,
    \qquad
    V_k=P_k-I_{\delta,k},
\]
where $I_{\delta,0}=0$.
Then
\[
    V_0=\psi_j,\qquad D_\delta V_k=F_k.
\]
We prove that
\begin{equation}\label{eq:v13-discrete-concavity}
    F_k\leq F_{k-1},
    \qquad k\geq2.
\end{equation}

Suppose inductively that
\eqref{eq:v13-discrete-concavity}
holds through index $k-1$.
For $k=2$, no induction hypothesis
is needed. We set
\[
    Q_k=\frac{V_k+V_{k-2}}2-V_{k-1}
       =\frac{\delta}{2}(F_k-F_{k-1}).
\]
Since $P_i=\psi_j+t_iL^0+u_i$ and
$t_k+t_{k-2}=2t_{k-1}$, the function
$Q_k$ is bounded on $D_j$.

Let $x_\xi$ be a maximum point of
$Q_k-\xi R$. At this point,
\[
    \ddbar Q_k\leq C_j\xi H_j.
\]
Since $\alpha+(\varepsilon_j+t_k)\Theta_j$ is affine in $t_k$
and $\ddbar V_k=\ddbar P_k$, \eqref{eq:v13-grid} gives
\[
    \frac{G_k+G_{k-2}}2
       =G_{k-1}+\ddbar Q_k.
\]
Since $G_{k-1}\asymp H_j$, it follows
that at $x_\xi$,
\[
    \frac{G_k+G_{k-2}}2
    \leq(1+C_{j,k}\xi)G_{k-1}.
\]
Consequently,
\[
    \log
    \frac{\big((G_k+G_{k-2})/2\big)^n}
         {t_{k-1}^n\nu}
    \leq F_{k-1}+n\log(1+C_{j,k}\xi).
\]

For $k\geq3$, we write
\[
    \mu_k=\frac{t_k}{2t_{k-1}},
    \qquad
    1-\mu_k=\frac{t_{k-2}}{2t_{k-1}}.
\]
Then
\[
    \frac{G_k+G_{k-2}}{2t_{k-1}}
    =\mu_k\frac{G_k}{t_k}
       +(1-\mu_k)\frac{G_{k-2}}{t_{k-2}}.
\]
On a positive Hermitian segment $A+sD$ the second derivative
of $\log\det(A+sD)$ is
$-\tr(((A+sD)^{-1/2}D(A+sD)^{-1/2})^2)\le0$.
Applying concavity to the last display and using
$F_{k-2}\ge F_{k-1}$ gives
\[
\begin{aligned}
    \log
    \frac{\big((G_k+G_{k-2})/2\big)^n}
         {t_{k-1}^n\nu}
    &\geq
      \mu_k F_k+(1-\mu_k)F_{k-2}\\
    &\geq
      F_{k-1}+\mu_k(F_k-F_{k-1}).
\end{aligned}
\]
For $k=2$, we have $\mu_2=1$, and
the same lower bound follows from
\[
    \frac{G_2+G_0}{2t_1}
       \geq\frac{G_2}{t_2}.
\]

Comparing the two determinant bounds at $x_\xi$ gives
\[
 Q_k(x_\xi)=\frac{\delta}{2}(F_k-F_{k-1})(x_\xi)
 \le \frac{n\delta}{2\mu_k}\log(1+C_{j,k}\xi).
\]
Since $Q_k(x_\xi)\to\sup_{D_j}Q_k$
as $\xi\downarrow0$, we conclude
that $Q_k\leq0$.
This proves
\eqref{eq:v13-discrete-concavity}.

Finally, by \eqref{eq:v13-weightfloor}
and \eqref{eq:v13-discrete-concavity},
\[
    V_k-\psi_j
    =\delta\sum_{i=1}^kF_i
    \geq t_kF_k\geq0.
\]
Consequently,
\begin{equation}\label{eq:v13-discrete-secant}
    V_k\geq\psi_j,\qquad
    0\leq F_k\leq\frac{V_k-\psi_j}{t_k}.
\end{equation}

\medskip
\noindent
\emph{Estimates for the nonclosed part of the background.}
On $\Omega=\{v>0\}$, we apply
\eqref{eq:v13-forward} with $B_0=B$.
We set
\[
    W_k=\tr_B G_k,\qquad
    H_B=\tr_{G_k}B,\qquad
    H_\theta=\tr_{G_k}\theta,
    \qquad s_0=\varepsilon_j+t_k.
\]

We recall that
\[
    fb_j=(fS^3)B+\zeta_j f\theta.
\]
Both $B$ and $\theta$ are closed on
$\Omega$, although the form $fb_j$
need not be closed.

We examine the quantities $\mathcal E$
and $c$ in \eqref{eq:v13-forward}
in holomorphic normal coordinates
for $B$.

For a smooth function $q$ and a closed
real $(1,1)$-form $b$, the product rule
and closedness give
\[
\begin{aligned}
    &(qb)_{l\bar l,i\bar i}
       -(qb)_{i\bar i,l\bar l}=
       q_{i\bar i}b_{l\bar l}
       -q_{l\bar l}b_{i\bar i} +
       q_i b_{l\bar l,\bar i}
       +q_{\bar i}b_{l\bar l,i}
       -q_l b_{i\bar i,\bar l}
       -q_{\bar l}b_{i\bar i,l}.
\end{aligned}
\]
In particular, all terms involving
second derivatives of $b$ cancel.

Similarly,
\[
    (qb)_{i\bar i,a}-(qb)_{a\bar i,i}
       =q_a b_{i\bar i}-q_i b_{a\bar i}.
\]

We denote by $\mathcal E(qb)$ and $c(qb)$
the contributions to $\mathcal E$ and
$c$, respectively, obtained by replacing
$Q$ by $qb$ in \eqref{eq:v13-forward}.
In the above coordinates, diagonalize
$G_k$ with eigenvalues $\lambda_l$.
The preceding identities give
\[
\begin{aligned}
    |\mathcal E(qb)|
    &\leq C_n H_B
      \left(
        |\ddbar q|_B|b|_B
        +|\partial q|_B|\nabla^B b|_B
      \right),\\
    |c(qb)|_B
    &\leq C_n s_0|\partial q|_B|b|_B,
\end{aligned}
\]
where $H_B=\sum_l\lambda_l^{-1}$.

For the term $(fS^3)B$, we take
$q=fS^3$ and $b=B$. Since
$\nabla^B B=0$, only the derivatives
of $q$ occur.
By \eqref{eq:v13-depth-estimates}
and the global bounds for $S$,
$\partial S$ and $\ddbar S$,
\[
\begin{aligned}
    |\partial(fS^3)|_h
       &\leq Cv^{-N}(1+f)^{3/2},\\
    |\ddbar(fS^3)|_h
       &\leq Cv^{-N}(1+f)^2.
\end{aligned}
\]
Moreover, by \eqref{eq:v13-projective},
\[
    B\geq cv^{4n}h.
\]
Hence
\[
\begin{aligned}
    |\partial(fS^3)|_B
       &\leq Cv^{-N}(1+f)^{3/2},\\
    |\ddbar(fS^3)|_B
       &\leq Cv^{-N}(1+f)^2,
\end{aligned}
\]
after increasing the fixed exponent
$N$.

For the term $\zeta_j f\theta$, we take
$q=f$ and $b=\zeta_j\theta$.
By \eqref{eq:intro-reference-geometry},
\eqref{eq:v13-projective} and
\eqref{eq:v13-background-derivative},
\[
    |\zeta_j\theta|_B\leq Cv^{-4n},
    \qquad
    |\nabla^B(\zeta_j\theta)|_B
       \leq v^{-N_0}.
\]
The same comparison of the $B$- and
$h$-norms, together with
\eqref{eq:v13-depth-estimates}, controls
$|\partial f|_B$ and $|\ddbar f|_B$.

Adding the estimates for $(fS^3)B$ and $\zeta_j f\theta$
and using $s_0\leq\varepsilon_1+S_*$ gives
\[
\begin{aligned}
    s_0|\mathcal E|
       &\leq Cv^{-N}(1+f)^2H_B,\\
    |c|_B
       &\leq Cv^{-N}(1+f)^{3/2}.
\end{aligned}
\]
Finally, the upper bound
$B\leq Cv^{-6}h$ gives
\[
    H_B\leq Cv^{-6}H_\theta,
    \qquad
    |c|_h\leq Cv^{-3}|c|_B.
\]
Also,
\[
    \tr_B b_j
    =nS^3+\zeta_j\tr_B\theta
    \leq Cv^{-4n}.
\]
After increasing $N$ once more, we
conclude that
\begin{equation}\label{eq:v13-errs}
\begin{aligned}
    \tr_B b_j&\leq Cv^{-N},\\
    s_0|\mathcal E|
       &\leq Cv^{-N}(1+f)^2H_\theta,\\
    |c|_h&\leq Cv^{-N}(1+f)^{3/2}.
\end{aligned}
\end{equation}
Here $N>0$ is a fixed exponent,
independent of $j$, $\delta$ and $k$,
and $C$ is uniform for $t_k\leq S_*$.

\medskip
\noindent
\emph{Discrete trace and determinant inequalities.}
We set $J_0=\log(G_0^n/\nu)$, $\widehat t_0=\delta$,
$\widehat t_k=t_k$ for $k\geq1$, and $F_k=J_k-n\log\widehat t_k$.
We set
\[
 r_k=\frac{W_{k-1}}{W_k},\qquad M_k=\tr_{G_k}G_{k-1},\qquad
 \mathcal D_k=M_k-n-\log\frac{G_{k-1}^n}{G_k^n}.
\]
We choose holomorphic coordinates at this point in which $G_k=\mathrm{Id}$
and $G_{k-1}=\operatorname{diag}(\lambda_1,\ldots,\lambda_n)$,
where $\lambda_i>0$. Then $r_k=\sum_i w_i\lambda_i$ with
$w_i=B^{i\bar i}/\sum_l B^{l\bar l}>0$, $\sum_iw_i=1$.
By convexity and nonnegativity of $\phi(z)=z-1-\log z$,
\begin{equation}\label{eq:v13-discrete-remainder}
 r_k-1-\log r_k\leq\sum_iw_i\phi(\lambda_i)
 \leq\sum_i\phi(\lambda_i)=\mathcal D_k.
\end{equation}
Also $r_k\leq\max_i\lambda_i\leq M_k$.
Taking $B$- and $G_k$-traces of \eqref{eq:v13-tensor-difference},
using $\theta=\ddbar\log\nu$, gives
\begin{align}
 \Delta_B\log\det G_k
   &=\frac{W_k-W_{k-1}}{\delta}-f\tr_B b_j,
       \label{eq:v13-slice-W}\\
 \Delta_kF_k
   &=\frac{n-M_k}{\delta}-H_\theta-f\tr_{G_k}b_j.
       \label{eq:v13-slice-F}
\end{align}
Since $D_\delta\log W_k=(D_\delta W_k)/W_k+
(r_k-1-\log r_k)/\delta$, \eqref{eq:v13-forward} yields
\begin{equation}\label{eq:v13-discrete-logtrace}
\begin{aligned}
 (D_\delta-\Delta_k)\log W_k
 &\leq C_{\rm FS}H_B+
        \frac{f\tr_B b_j+s_0|\mathcal E|}{W_k}\\
 &\quad+\frac2{W_k}\Re\langle c,\partial\log W_k\rangle_{G_k}
          +\frac{r_k-1-\log r_k}{\delta}.
\end{aligned}
\end{equation}
Here $C_{\rm FS}$ is uniform because $B$ is locally biholomorphic
to the Fubini--Study metric. The exact identity
$D_\delta J_k=-\delta^{-1}\log(G_{k-1}^n/G_k^n)$ combined with
\eqref{eq:v13-slice-F} gives
\begin{equation}\label{eq:v13-discrete-density}
 (D_\delta-\Delta_k)F_k
 =H_\theta+f\tr_{G_k}b_j-nD_\delta\log\widehat t_k+
                         \frac{\mathcal D_k}{\delta}.
\end{equation}
In particular, $D_\delta\log\widehat t_1=0$.

\medskip
\noindent
\emph{Common spatial inequality for the weighted trace.}
On $\Omega$ we set $u=\log v^2$, and define
\[
 \mathcal A(F)=bF+1-e^{-F},\quad
 \chi_\beta(u)=\beta u+e^u-1,\quad
 Z_k=S^\ell W_k\,e^{\chi_\beta(u)-\mathcal A(F_k)},
\]
where $\ell>C_{\rm FS}+2$. We choose $\beta>0$ and $b\ge1$
below. We first derive a spatial inequality for $\Delta_k$
which will also be used at fixed $\delta$ in
Theorem~\ref{thm:v13-elliptic}.
For $k\geq1$, we have $F_k\geq0$ and
\[
\begin{aligned}
    b\leq\mathcal A'(F_k)&=b+e^{-F_k}\leq b+1,\\
    \mathcal A''(F_k)&=-e^{-F_k},\\
    \chi_\beta'(u)&=\beta+v^2,\\
    \chi_\beta''(u)&=v^2.
\end{aligned}
\]
By the definition of $Z_k$,
\[
\begin{aligned}
    -\Delta_k\log Z_k
    ={}&-\Delta_k\log W_k
        -\ell\Delta_k\log S -(\beta+v^2)\Delta_k u
        -v^2|\partial u|_{G_k}^2 +\mathcal A'(F_k)\Delta_k F_k
        -e^{-F_k}|\partial F_k|_{G_k}^2.
\end{aligned}
\]
The curvature identities
\eqref{eq:v13-projective-curvature}
give
\[
    \Delta_k\log S=H_B-mH_\theta,
    \qquad
    \Delta_k u\geq-C_3H_\theta.
\]
Moreover, substituting \eqref{eq:v13-slice-W}
into \eqref{eq:v13-forward}, we obtain
\[
\begin{aligned}
    -\Delta_k\log W_k
    \leq{}&\frac{r_k-1}{\delta}
        +C_{\rm FS}H_B\\
       &+\frac{f\tr_B b_j+s_0|\mathcal E|}{W_k}
        +\frac2{W_k}
         \Re\langle c,\partial\log W_k\rangle_{G_k}.
\end{aligned}
\]
Combining these inequalities with
\eqref{eq:v13-slice-F}, and discarding
the nonpositive term
$-\mathcal A'(F_k)f\tr_{G_k}b_j$, gives
\begin{equation}\label{eq:v13-spatial-penalty}
\begin{aligned}
    -\Delta_k\log Z_k
    \leq{}&(C_{\rm FS}-\ell)H_B +(\ell m+C_3(\beta+1)-b)H_\theta +\frac{r_k-1+\mathcal A'(F_k)(n-M_k)}
                    {\delta}\\
       &+\frac{f\tr_B b_j+s_0|\mathcal E|}{W_k}
        +\frac2{W_k}
         \Re\langle c,\partial\log W_k\rangle_{G_k} -e^{-F_k}|\partial F_k|_{G_k}^2
        -v^2|\partial u|_{G_k}^2.
\end{aligned}
\end{equation}
At a spatial critical point of $Z_k$,
\[
 \partial\log W_k=\mathcal A'(F_k)\partial F_k
                   -\ell\partial\log S-(\beta+v^2)\partial u .
\]
In \eqref{eq:v13-spatial-penalty} we apply Cauchy--Schwarz and
$2xy\le x^2/2+2y^2$ with $x=e^{-F_k/2}|\partial F_k|_{G_k}$
and $x=v|\partial u|_{G_k}$, respectively. This gives
\[
\begin{aligned}
 \frac{2\mathcal A'(F_k)}{W_k}
 |\langle c,\partial F_k\rangle_{G_k}|
 &\leq\tfrac12 e^{-F_k}|\partial F_k|_{G_k}^2+
       \frac{C_b e^{F_k}}{W_k^2}|c|_{G_k}^2,\\
 \frac{2(\beta+v^2)}{W_k}|\langle c,\partial u\rangle_{G_k}|
 &\leq\tfrac12v^2|\partial u|_{G_k}^2+
       \frac{C_\beta v^{-2}}{W_k^2}|c|_{G_k}^2 .
\end{aligned}
\]
For the pairing with $\partial\log S$, we use
$|\lambda|_{G_k}^2\le H_\theta|\lambda|_\theta^2$
for any covector $\lambda$. In particular we use
\[
    |\partial\log S|_h\leq C/v,
    \qquad
    |c|_{G_k}^2\leq CH_\theta|c|_h^2.
\]
By \eqref{eq:v13-errs},
\[
\begin{aligned}
    \frac{2\ell}{W_k}
       |\langle c,\partial\log S\rangle_{G_k}|
    &\leq
      \frac{CH_\theta}{vW_k}|c|_h\\
    &\leq
      \frac{Cv^{-N-1}(1+f)^{3/2}H_\theta}{W_k}.
\end{aligned}
\]
By \eqref{eq:v13-errs} the two remainders containing
$|c|_{G_k}^2/W_k^2$ have sum at most
\[
    \frac{C_{b,\beta}v^{-N_1}e^{F_k}(1+f)^3H_\theta}{W_k^2}
\]
for $N_1\ge2N+2$, since $F_k\ge0$ and $0<v\le1$.
Adding the bound for the pairing with $\partial\log S$ and
the estimates for $f\tr_B b_j$ and $s_0|\mathcal E|$ in
\eqref{eq:v13-errs}, we bound the total error by
\[
    C_{b,\beta,\ell}v^{-N_1}
    \left(
       \frac{1+f}{W_k}
       +\frac{(1+f)^2H_\theta}{W_k}
       +\frac{e^{F_k}(1+f)^3H_\theta}{W_k^2}
    \right),
\]
where $N_1$ is independent of
$b,\beta,\ell,j,\delta,k$.

By \eqref{eq:v13-weightfloor} and
$0<v\leq1$,
\[
    1+f\leq Cv^{-2a_{\mathrm{exp}}}e^{F_k/n}.
\]
Moreover, by the definition of $Z_k$,
\[
    Z_k=S^\ell W_kv^{2\beta}e^{-bF_k}
             \exp(v^2+e^{-F_k}-2).
\]
Since $S,v\leq1$ and $F_k\geq0$, we
obtain
\[
    W_k\geq Z_kv^{-2\beta}e^{bF_k}.
\]
Using these bounds for $1+f$ and $W_k^{-1}$ gives the
following three upper bounds up to a common constant
\[
\begin{aligned}
 &Z_k^{-1}v^{2\beta-N_1-2a_{\mathrm{exp}}}e^{(1/n-b)F_k},\\
 &Z_k^{-1}v^{2\beta-N_1-4a_{\mathrm{exp}}}
                    e^{(2/n-b)F_k}H_\theta,\\
 &Z_k^{-2}v^{4\beta-N_1-6a_{\mathrm{exp}}}
                    e^{(1+3/n-2b)F_k}H_\theta.
\end{aligned}
\]
We choose $\beta>2n+1$ with
$2\beta\geq N_1+4a_{\mathrm{exp}}$ and
$4\beta\geq N_1+6a_{\mathrm{exp}}$. We then take
\[
 b>\max\{1,2/n,(1+3/n)/2,\ell m+C_3(\beta+1)+2\}.
\]
All factors involving $v$ and $e^{F_k}$ are then bounded by one.
The errors are at most $C[Z_k^{-1}+(Z_k^{-1}+Z_k^{-2})H_\theta]$.
Consequently there exists $Z_*>0$, independent of $j,\delta,k$
for $t_k\leq S_*$, such that at every spatial critical point
with $Z_k\geq Z_*$, \eqref{eq:v13-spatial-penalty} implies
\begin{equation}\label{eq:v13-spatial-common}
 -\Delta_k\log Z_k
 \leq-H_B-H_\theta+C+
       \frac{r_k-1+\mathcal A'(F_k)(n-M_k)}{\delta}.
\end{equation}

\emph{Time differences and cancellation.}
Concavity of $\mathcal A$ gives
$D_\delta\mathcal A(F_k)\geq\mathcal A'(F_k)D_\delta F_k$.
Since $D_\delta\log W_k=-\delta^{-1}\log r_k$ and
$D_\delta F_k=-\delta^{-1}\log(G_{k-1}^n/G_k^n)
                   -nD_\delta\log\widehat t_k$,
adding $D_\delta\log Z_k$ to \eqref{eq:v13-spatial-common}
replaces its last term by an upper bound
\[
 \frac{r_k-1-\log r_k-\mathcal A'(F_k)\mathcal D_k}{\delta}
       +n\mathcal A'(F_k)D_\delta\log\widehat t_k.
\]
The first term is nonpositive by \eqref{eq:v13-discrete-remainder}
and $\mathcal A'\geq1$. Thus, at the same critical points,
\begin{equation}\label{eq:v13-bigZ}
 (D_\delta-\Delta_k)\log Z_k
       \leq-H_B-H_\theta+C D_\delta\log\widehat t_k+C.
\end{equation}
\medskip
\noindent
\emph{Application of the maximum principle.}
For fixed $j$, $\delta$ and $k\geq1$,
the metric $G_k$ is uniformly
equivalent to $H_j=(1+f)\theta$.
By \eqref{eq:v13-projective},
\[
    W_k\leq C_{j,k}v^{-4n}(1+f).
\]
Moreover, since $\nu\asymp_j\theta^n$,
\[
    e^{F_k/n}
    =\frac1{t_k}
       \left(\frac{G_k^n}{\nu}\right)^{1/n}
    \geq c_{j,k}(1+f).
\]
The constants here may also depend
on $\delta$. Since $F_k\geq0$,
the definition of $Z_k$ gives
\begin{equation}\label{eq:v13-Z-boundary}
    Z_k\leq C_{j,k}
        v^{2\beta-4n}(1+f)^{1-nb}.
\end{equation}
Since $2\beta-4n>0$ and $nb>1$,
and since $f_j=d_j^{-2}$ near
$\partial D_j$, the function $Z_k$
extends continuously by zero to
the boundary of $\Omega\cap D_j$.

At the initial index,
\[
    G_0=\alpha+\varepsilon_j\Theta_j
                        +\ddbar\psi_j
\]
is independent of $\delta$ and
satisfies $G_0\asymp_j H_j$.
Consequently,
\[
    W_0\leq C_jv^{-4n}(1+f),
    \qquad
    e^{J_0/n}\geq c_j(1+f).
\]
Since $F_0=J_0-n\log\delta$, choosing
$\delta\leq c_j$ ensures that
$F_0\geq0$. We then have
\[
\begin{aligned}
    Z_0
    &\leq W_0v^{2\beta}e^{-bF_0} =\delta^{nb}W_0v^{2\beta}e^{-bJ_0}\\
    &\leq C_j\delta^{nb}
         v^{2\beta-4n}(1+f)^{1-nb} \leq C_j\delta^{nb}.
\end{aligned}
\]
In particular, $Z_0$ also extends
continuously by zero to the boundary
of $\Omega\cap D_j$.

The exponents $\ell$, $\beta$ and
$b$ were chosen using only the
fixed geometric data, independently
of the time horizon $S_*$.
We may therefore choose a single
sequence $\delta_j\downarrow0$,
with $\delta_j\leq1$, such that
\[
    F_0\geq0,\qquad Z_0\leq1
\]
for every $j$.
This choice is made before
constructing the subsequent implicit
solutions. It does not depend on
the time horizon $S_*$.

Next, by \eqref{eq:matrix-trace-control},
\[
    W_k\leq n\frac{G_k^n}{B^n}H_B^{n-1}.
\]
The determinant identity in
\eqref{eq:v13-projective} and
$\nu\leq C^nh^n$ give
\[
    \frac{G_k^n}{B^n}
    =t_k^ne^{F_k}\frac{\nu}{B^n}
    \leq Ct_k^ne^{F_k}S^{n+1}v^{-2}.
\]
Hence
\[
\begin{aligned}
    Z_k
    &\leq
      Ct_k^n S^{\ell+n+1}v^{2\beta-2}
        e^{(1-b)F_k}H_B^{n-1} \leq C_{S_*}H_B^{n-1},
\end{aligned}
\]
using $S,v\leq1$, $F_k\geq0$, $b>1$
and $\beta>1$.
Thus
\begin{equation}\label{eq:v13-weighted-algebraic}
    Z_k\leq C_{S_*}H_B^{n-1}
\end{equation}
for $0<t_k\leq S_*$.

We consider the maximum of
\[
    (t_k+\delta)^{n-1}Z_k(x)
\]
over $x\in\Omega\cap D_j$ and
$0\leq t_k\leq S_*$.
If this maximum is positive, it is
attained, since there are finitely
many time indices and the functions
vanish at the spatial boundary.

If the maximum occurs at $k=0$,
its value is at most
$\delta^{n-1}\leq1$.
If it occurs at a point where
$Z_k\leq Z_*$, its value is at most
$(S_*+1)^{n-1}Z_*$.

It remains to consider a maximum
at a positive time index with
$Z_k>Z_*$. At this point,
\[
    \Delta_k\log Z_k\leq0,
\]
and comparison with the preceding
time index gives
\[
    D_\delta\log Z_k
       +(n-1)D_\delta\log(t_k+\delta)
       \geq0.
\]
By \eqref{eq:v13-bigZ},
\[
\begin{aligned}
    H_B+H_\theta
       \leq{}&
       (n-1)D_\delta\log(t_k+\delta) +C D_\delta\log\widehat t_k+C.
\end{aligned}
\]

For every $k\geq1$,
\[
    D_\delta\log(t_k+\delta)
       \leq\frac{2}{t_k+\delta}.
\]
For $k\geq2$,
\[
    D_\delta\log\widehat t_k
       \leq\frac1{t_{k-1}}
       \leq\frac3{t_k+\delta},
\]
while the first difference is zero
when $k=1$.
Consequently,
\[
    H_B+H_\theta
       \leq\frac{C_{S_*}}{t_k+\delta}
\]
at the maximum point.

Combining this inequality with
\eqref{eq:v13-weighted-algebraic}
gives
\[
    (t_k+\delta)^{n-1}Z_k
       \leq C_{S_*}
\]
at that point.
Together with the other possibilities
for the maximum, this proves
\begin{equation}\label{eq:v13-Wglobal}
    Z_k\leq C_{S_*}(t_k+\delta)^{1-n},
    \qquad 0<t_k\leq S_*,
\end{equation}
throughout $\Omega\cap D_j$.

In particular, for every
$E\Subset\Omega$ and $0<a<S_*<\infty$,
the positive lower bounds for $S$
and $v$ on $\overline E$ imply
\begin{equation}\label{eq:v13-local-grid-trace}
    \tr_B G_k
       \leq C_{E,a,S_*}e^{bF_k},
    \qquad a\leq t_k\leq S_*,
\end{equation}
for all sufficiently large $j$.
The constants are independent of $j,\delta_j,k$ and $T$.
\end{proof}

\subsubsection{Identification and parabolic regularity}
\label{sec:grid-identification}

\begin{proof}[Proof of Theorem~\ref{thm:v13-general}]
We fix the sections at $x_0$ chosen in
Section~\ref{sec:grid-projective}. For the sets $D_j$ of
\hyperlink{krf-grid-B}{Lemma~B} and the steps $\delta_j$ of
\hyperlink{krf-grid-D}{Lemma~D}, let $P_{j,k}$ be the solutions
of \eqref{eq:v13-grid} given by \hyperlink{krf-grid-C}{Lemma~C}.
We write $P_k=P_{j,k}$ and $t_k=k\delta_j$.

\medskip
\noindent
\emph{Upper and lower bounds for the potentials.}
Let $D\Subset M$ be a coordinate ball
such that $\alpha=\ddbar a_0$ on a
neighborhood of $\overline D$.
For all sufficiently large $j$,
we have $\overline D\subset D_j$
and $\Theta_j=\theta$ on a neighborhood
of $\overline D$.

Let $\eta_D$ be the complete normalized
negative K\"ahler--Einstein metric on
$D$. We set
\[
    L_D=\log\frac{\eta_D^n}{\nu}.
\]
Then
\[
    \theta+\ddbar L_D=\eta_D,
\]
and \eqref{eq:affine-ball-metric} gives
$\inf_D L_D>-\infty$ and $\lim_{x\to\partial D}L_D(x)=+\infty$.

We set
\[
\begin{aligned}
    C_{D,j}
       &=\sup_{\overline D}(\psi_j+a_0)
                     -\varepsilon_j\inf_D L_D,\\
    Q_{j,k}
       &=C_{D,j}-a_0
         +(t_k+\varepsilon_j)L_D
         +n\delta_j\sum_{i=1}^k
                       \log(t_i+\varepsilon_j),
\end{aligned}
\]
with the sum interpreted as zero
when $k=0$.

By construction, $Q_{j,0}\geq\psi_j$
on $D$. Moreover,
\[
\begin{aligned}
    \alpha+(t_k+\varepsilon_j)\theta
                        +\ddbar Q_{j,k}
       &=(t_k+\varepsilon_j)\eta_D,\\
    D_{\delta_j}Q_{j,k}
       &=L_D+n\log(t_k+\varepsilon_j).
\end{aligned}
\]
Thus $Q_{j,k}$ satisfies the implicit
scalar equation on $D$.

Suppose inductively that
$P_{k-1}\leq Q_{j,k-1}$ on $D$.
Since $\lim_{x\to\partial D}Q_{j,k}(x)=+\infty$
and $P_k$ is smooth on a neighborhood of $\overline D$,
any positive maximum of
$P_k-Q_{j,k}$ is attained in $D$.
At such a point,
\[
    G_k\leq(t_k+\varepsilon_j)\eta_D,
\]
whereas
\[
\begin{aligned}
    D_{\delta_j}P_k
    &\geq D_{\delta_j}Q_{j,k}
                  +\delta_j^{-1}(P_k-Q_{j,k})\\
    &>D_{\delta_j}Q_{j,k}.
\end{aligned}
\]
These inequalities contradict
\eqref{eq:v13-grid}.
Consequently, by induction,
\begin{equation}\label{eq:v13-grid-upper}
\begin{aligned}
    P_k+a_0
    \leq{}& C_{D,j}
             +(t_k+\varepsilon_j)L_D\\
           &+n\delta_j\sum_{i=1}^k
                         \log(t_i+\varepsilon_j).
\end{aligned}
\end{equation}

By monotonicity of $\log s$, for
$k\geq1$ we have
\[
\begin{aligned}
    0\leq I_{\delta_j,k}-I(t_k)
    &=n\sum_{i=1}^k
        \int_{t_{i-1}}^{t_i}
           \log\frac{t_i}{s}\,ds \leq n\delta_j(1+\log k),
\end{aligned}
\]
where
\[
    I_{\delta_j,k}
       =n\delta_j\sum_{i=1}^k\log t_i.
\]
Consequently,
\begin{equation}\label{eq:grid-unshifted-sums}
 \sup_{0\le t_k\le S_*}|I_{\delta_j,k}-I(t_k)|
 \longrightarrow0\qquad(j\to\infty).
\end{equation}

For the sums with $t_i$ replaced by $t_i+\varepsilon_j$, monotonicity
of $s\mapsto\log(1+\varepsilon_j/s)$
gives
\[
\begin{aligned}
    0&\leq n\delta_j\sum_{i=1}^k\log(t_i+\varepsilon_j)
                      -I_{\delta_j,k}\\
     &=n\delta_j\sum_{i=1}^k
             \log\left(1+\frac{\varepsilon_j}{t_i}\right)\\
     &\leq n\int_0^{S_*}
         \log\left(1+\frac{\varepsilon_j}{s}\right)\,ds
       \longrightarrow0 .
\end{aligned}
\]
The limit follows by dominated convergence, since
$\varepsilon_j\leq1$ for large $j$ and
$\log(1+1/s)$ is integrable near zero.
Therefore,
\begin{equation}\label{eq:grid-log-sums}
    \sup_{0\leq t_k\leq S_*}
    \left|
        n\delta_j\sum_{i=1}^k
             \log(t_i+\varepsilon_j)-I(t_k)
    \right|\longrightarrow0.
\end{equation}

We next establish the lower comparison
\begin{equation}\label{eq:v13-gamma-lower}
    A_{\delta_j,k}\leq P_k
    \qquad\text{on }D_j,
\end{equation}
where $A_{\delta_j,k}$ is defined by \eqref{eq:grid-gamma-average}.

For $k=0$, this follows from
$\psi\leq\psi_j$. Suppose that it
holds at index $k-1$.

The local upper bound
\eqref{eq:general-ball-upper},
integrated against the gamma measure,
shows that $A_{\delta_j,k}$ is bounded
above on a neighborhood of
$\overline D_j$.
If $A_{\delta_j,k}-P_k$ has positive supremum, it attains
it in $D_j$, by compactness when $D_j=M$ is compact and
otherwise by $P_k\to+\infty$ at the boundary.
Suppose this happens at $x_k$. We set
\[
    m_k=A_{\delta_j,k}(x_k)-P_k(x_k)>0.
\]
Then $P_k+m_k$ is a finite upper
test for $A_{\delta_j,k}$ at $x_k$.

By \eqref{eq:gamma-implicit} this contact is impossible
if $A_{\delta_j,k-1}(x_k)=-\infty$.
Thus $A_{\delta_j,k-1}(x_k)$ is
finite, and at $x_k$ we have
\[
\begin{aligned}
    (\alpha+t_k\theta+\ddbar P_k)^n
    &\geq
      \exp\left(
        \frac{A_{\delta_j,k}
                   -A_{\delta_j,k-1}}{\delta_j}
      \right)\nu\\
    &\geq
      \exp\left(
        \frac{P_k-P_{k-1}+m_k}{\delta_j}
      \right)\nu\\
    &>
      \exp\left(
        \frac{P_k-P_{k-1}}{\delta_j}
      \right)\nu,
\end{aligned}
\]
where the second inequality follows
from the induction hypothesis.
Here $\alpha+t_k\theta+\ddbar P_k>0$ at $x_k$ by
\eqref{eq:gamma-implicit}.

On the other hand,
\[
    \alpha+t_k\theta+\ddbar P_k
    \leq
    \alpha+(t_k+\varepsilon_j)\Theta_j
                         +\ddbar P_k=G_k.
\]
The strict determinant inequality
therefore contradicts
\eqref{eq:v13-grid}.

Induction gives \eqref{eq:v13-gamma-lower}.

\medskip
\noindent
\emph{The upper limit of the implicit potentials.}
For $(t,x)\in(0,\infty)\times M$ we set
\begin{equation}\label{eq:grid-relaxed}
    \overline P(t,x)
       =\limsup_{\substack{j\to\infty\\
                          k\delta_j\to t\\
                          y\in D_j,\ y\to x}}
                       P_{j,k}(y),
    \qquad k\in\mathbb N,\ k\ge1.
\end{equation}
By its definition and
\eqref{eq:v13-grid-upper},
$\overline P$ is upper semicontinuous
and locally bounded above.
Moreover, \eqref{eq:v13-discrete-secant}
gives
\[
    P_{j,k}\geq\psi_j+I_{\delta_j,k}
                  \geq\psi+I_{\delta_j,k}.
\]
Choosing $t_k\to t$ and passing to
the upper limit, we obtain
\[
    \overline P(t,\cdot)\geq\psi+I(t).
\]
In particular, $\overline P(t,\cdot)$
is not identically $-\infty$ for
any $t>0$.

We show that $\overline P$ is a
viscosity subsolution of
\eqref{eq:intro-scalar}.
Let $q\in C^{1,2}$ be an upper test
for $\overline P$ at a finite contact
point $(t,x)$, where $t>0$.
Adding $(s-t)^2+|z-x|^4$ to $q(s,z)$ makes the contact
strict and preserves $q_t$ and the spatial Hessian at $(t,x)$.

By \eqref{eq:grid-relaxed},
there exist, after passing to
a subsequence, indices $l_j$ and
points $y_j$ such that
\[
    (t_{l_j},y_j)\longrightarrow(t,x),
    \qquad
    P_{j,l_j}(y_j)\longrightarrow
                       \overline P(t,x).
\]
We take a closed coordinate cylinder $Q$ in positive time
containing $(t,x)$ in its interior and small enough that
$\overline P-q<0$ on $Q\setminus\{(t,x)\}$.
For each such $j$ let $(t_{k_j},x_j)$ maximize
$P_{j,k}(y)-q(t_k,y)$ over $(t_k,y)\in Q$. Then
\[
\begin{aligned}
    &P_{j,k_j}(x_j)-q(t_{k_j},x_j)\\
    &\qquad\geq
       P_{j,l_j}(y_j)-q(t_{l_j},y_j)
       \longrightarrow0.
\end{aligned}
\]
If $(s,z)\in Q$ is a limit point of
$(t_{k_j},x_j)$, the definition of
$\overline P$ gives
\[
    \overline P(s,z)-q(s,z)\geq0.
\]
By strictness of the contact,
$(s,z)=(t,x)$. Consequently,
\[
    (t_{k_j},x_j)\longrightarrow(t,x).
\]

Since $t_{k_j-1}=t_{k_j}-\delta_j\to t$ and $x_j\to x$,
both nodes at $x_j$ lie in $Q$ for large $j$.
On its spatial base $\Theta_j=\theta$ by \hyperlink{krf-grid-B}{Lemma~B}.
At the maximum point,
\[
\begin{aligned}
    \ddbar P_{j,k_j}(x_j)
       &\leq\ddbar q(t_{k_j},x_j),\\
    D_{\delta_j}P_{j,k_j}(x_j)
       &\geq
       \frac{q(t_{k_j},x_j)
             -q(t_{k_j-1},x_j)}{\delta_j}.
\end{aligned}
\]
Using \eqref{eq:v13-grid}, we obtain
\[
\begin{aligned}
    &\bigl(
       \alpha+(t_{k_j}+\varepsilon_j)\theta
                   +\ddbar q(t_{k_j},\cdot)
       \bigr)^n(x_j)\\
    &\qquad\geq
       \exp\left(
       \frac{q(t_{k_j},x_j)
             -q(t_{k_j-1},x_j)}{\delta_j}
       \right)\nu(x_j).
\end{aligned}
\]
The form on the left is positive
definite, since it dominates
$G_{k_j}$ at the maximum point.

Passing to the limit gives
\[
    (\alpha+t\theta+\ddbar q)^n(x)
       \geq e^{q_t(t,x)}\nu(x).
\]
The limiting form is semipositive
with strictly positive determinant,
and hence is positive definite.
This is the upper test for \eqref{eq:intro-scalar},
equivalently \eqref{eq:flat-upper-test} after the local
change of potential \eqref{eq:scalar-test-change}.

For the joint upper trace \eqref{eq:intro-upper-trace} of
$\overline P$, we take a ball $D$ as in \eqref{eq:v13-grid-upper}. Since
$\psi_j\downarrow\psi$ and
$\overline D$ is compact,
\[
    \lim_{j\to\infty}
       \sup_{\overline D}(\psi_j+a_0)
    =\sup_{\overline D}(\psi+a_0).
\]
Hence
\[
    C_{D,j}\longrightarrow
    \sup_{\overline D}(\psi+a_0).
\]
Taking \eqref{eq:grid-relaxed} in \eqref{eq:v13-grid-upper}
and using \eqref{eq:grid-log-sums} gives
\[
    \overline P(t)+a_0
    \leq I(t)+tL_D
                +\sup_{\overline D}(\psi+a_0).
\]
For every $x\in D$, the smoothness
of $a_0$ and $L_D$ near $x$, together
with $I(t)\to0$ as $t\downarrow0$,
therefore gives
\[
    \limsup_{\substack{t\downarrow0\\y\to x}}
        \overline P(t,y)
    \leq\sup_{\overline D}(\psi+a_0)-a_0(x).
\]
Taking coordinate balls centered at
$x$ with radii decreasing to zero,
and using upper semicontinuity of
$\psi+a_0$, we obtain
\[
    \limsup_{\substack{t\downarrow0\\y\to x}}
        \overline P(t,y)\leq\psi(x),
\]
including at points where
$\psi(x)=-\infty$.

Thus $\overline P$ is an admissible
viscosity subsolution of
\eqref{eq:intro-scalar}.
By Theorem~\ref{v5:thm:perron},
\begin{equation}\label{eq:v13-upper-limit}
    \overline P\leq U.
\end{equation}

\medskip
\noindent
\emph{Uniform local ellipticity.}
We fix $0<a<S_*<\infty$ and
$E\Subset\Omega$. In what follows,
$j$ is sufficiently large that
$\overline E\subset D_j$.

By \eqref{eq:v13-grid-upper} and
\eqref{eq:v13-discrete-secant},
$V_k$ is locally uniformly bounded
above and $V_k\geq\psi$. Moreover,
\begin{equation}\label{eq:v13-local-density-upper}
    0\leq F_k
    \leq C_{E,a,S_*}+\frac{\psi^-}{a},
    \qquad a\leq t_k\leq S_*.
\end{equation}
Since $\psi$ is locally integrable,
the functions $V_k$ are locally
uniformly bounded in $L^1$.
This also holds for $P_{j,k}=V_k+I_{\delta_j,k}$ since
$I_{\delta_j,k}-I(t_k)\to0$ uniformly for $t_k\le S_*$.

Since $\psi$ has vanishing Lelong
numbers, \eqref{eq:zero-lelong-integrability}
gives
\[
    \int_E e^{p\psi^-/a}\nu<\infty
\]
for every $1\leq p<\infty$.
Consequently,
\[
    \int_E e^{pF_k}\nu
    \leq e^{pC_{E,a,S_*}}
           \int_E e^{p\psi^-/a}\nu
    \leq C_{E,a,S_*,p}.
\]
Combining this estimate with
\eqref{eq:v13-local-grid-trace},
we obtain
\[
    \|\tr_B G_k\|_{L^p(E,\nu)}
    \leq C_{E,a,S_*,p}
\]
for every finite $p\geq1$.

Let $D\Subset\Omega$ be a coordinate
ball. For all sufficiently large $j$,
we have $\Theta_j=\theta$ on $D$ and
\[
    \ddbar P_{j,k}
    =G_k-\alpha-(t_k+\varepsilon_j)\theta.
\]
Since $G_k>0$ and $B$ is uniformly
equivalent to the Euclidean metric
on $\overline D$,
\[
    |\Delta_{\R^{2n}}P_{j,k}|
    \leq C_D(1+\tr_B G_k).
\]
Applying \eqref{eq:local-poisson-control} and
\eqref{eq:local-poisson-embedding},
we obtain, for $p>2n$ and
$D'\Subset D$,
\begin{equation}\label{eq:v13-grid-spatial-regularity}
    \|P_{j,k}\|_{W^{2,p}(D')}
    +\|P_{j,k}\|_{C^{1,\gamma}(D')}
    \leq C_{D',D,a,S_*,p},
    \qquad a\leq t_k\leq S_*,
\end{equation}
where $0<\gamma<1-2n/p$.

We use \eqref{eq:v13-grid-spatial-regularity} on
$[a/4,S_*]$.
With $l=\lfloor a/(2\delta_j)\rfloor$ we have
$a/4\le t_l\le a/2$ for large $j$. By
\eqref{eq:v13-discrete-concavity},
\[
    V_k-V_l
    =\delta_j\sum_{i=l+1}^kF_i
    \geq(t_k-t_l)F_k,
    \qquad a\leq t_k\leq S_*.
\]
Since $t_k-t_l\geq a/4$ for all
sufficiently large $j$, the local
uniform bounds for $V_k$ and $V_l$
give
\[
    0\leq F_k\leq C_{E,a,S_*}.
\]
Thus \eqref{eq:v13-local-grid-trace}
yields a pointwise upper bound
for $\tr_B G_k$ on $E$.

On the other hand,
\[
    \frac{G_k^n}{B^n}
       \geq t_k^n\frac{\nu}{B^n}
       \geq c_{E,a}>0.
\]
If $C$ bounds $\tr_B G_k$ by \eqref{eq:v13-local-grid-trace}
and the bound on $F_k$, each eigenvalue is at most $C$ and
at least $c_{E,a}C^{1-n}$ by the product bound.
Since $B\asymp h$ on $\overline E$, we obtain
\begin{equation}\label{eq:v13-local-ellipticity}
    C_{E,a,S_*}^{-1}h
    \leq G_k\leq C_{E,a,S_*}h,
    \qquad a\leq t_k\leq S_*.
\end{equation}
All constants are independent of
$j$ and $k$.
\medskip
\noindent
\emph{Identification of the limit.}
Let $\widetilde P_j$ denote the
piecewise affine interpolation in time
of the functions $P_{j,k}$.
By \eqref{eq:v13-grid},
\[
    D_{\delta_j}P_{j,k}
       =F_k+n\log t_k.
\]
By \eqref{eq:v13-local-ellipticity},
$F_k=\log(G_k^n/(t_k^n\nu))$ is locally uniformly bounded for
$a\leq t_k\leq S_*$. Hence the slopes $D_{\delta_j}P_{j,k}$
are locally uniformly bounded on positive-time strips.

We apply the slope bound and \eqref{eq:v13-grid-spatial-regularity}
on $[a/2,2S_*]$. Once $\delta_j<a/2$, every grid segment
meeting $[a,S_*]$ has both endpoints in $[a/2,2S_*]$.
Convex interpolation preserves the spatial bounds and the slope bound gives
uniform Lipschitz continuity in time on compact subsets of
$\Omega$.
The Arzel\`a--Ascoli theorem therefore gives
local uniform precompactness of $\widetilde P_j$.

Let $\widetilde P$ be a locally
uniform subsequential limit.
For any $t>0$, we choose indices
$k=k(j)$ with $t_k\to t$.
Along this subsequence,
\[
    P_{j,k}=\widetilde P_j(t_k,\cdot)
    \longrightarrow\widetilde P(t,\cdot)
\]
locally uniformly on $\Omega$.
Hence, by the definition of
$\overline P$ and
\eqref{eq:v13-upper-limit},
\[
    \widetilde P(t,\cdot)
    \leq\overline P(t,\cdot)
    \leq U(t,\cdot).
\]

Conversely, by
\eqref{eq:v13-gamma-lower},
\[
    A_{\delta_j,k}\leq P_{j,k}.
\]
It follows from
\eqref{eq:gamma-convergence} and
the local $L^1$ continuity of $U$
in time that
\[
    A_{\delta_j,k}
    \longrightarrow U(t,\cdot)
    \quad\text{in }L^1_{\mathrm{loc}}(M).
\]
In particular, for every $E\Subset\Omega$,
\[
\begin{aligned}
    \|(U(t)-\widetilde P(t))_+\|_{L^1(E,\nu)}
    &\leq
      \|U(t)-A_{\delta_j,k}\|_{L^1(E,\nu)}\\
    &\quad+
      \|P_{j,k}-\widetilde P(t)\|_{L^1(E,\nu)}
      \longrightarrow0.
\end{aligned}
\]
Therefore $\widetilde P(t)=U(t)$
almost everywhere on $\Omega$.

Moreover, passing to the limit
in the sense of currents in
\[
    \alpha+(t_k+\varepsilon_j)\theta
                    +\ddbar P_{j,k}=G_k>0
\]
gives
\[
    \alpha+t\theta+\ddbar\widetilde P(t)
    \geq0.
\]
Thus $\widetilde P(t)$ and $U(t)$ are $(\alpha+t\theta)$-psh
on $\Omega$. Their ball averages agree, so
\eqref{eq:qpsh-ball-values} gives
\[
    \widetilde P(t,\cdot)=U(t,\cdot)
    \qquad\text{on }\Omega.
\]

Since every locally uniform
subsequential limit equals $U$,
local uniform precompactness gives
\begin{equation}\label{eq:v13-uniform-convergence}
    \widetilde P_j\longrightarrow U
    \quad\text{locally uniformly on }
             (0,\infty)\times\Omega.
\end{equation}
In particular, $U$ is continuous
on $(0,\infty)\times\Omega$.

\medskip
\noindent
\emph{Parabolic regularity.}
We work on a cylinder $Q\Subset(0,\infty)\times\Omega$
whose spatial projection has closure in a coordinate
ball on which $\alpha=\ddbar a_0$ for some smooth
function $a_0$. We write $\nu=\nu_{\rm loc}dV_{\mathrm E}$.

We set
\[
    w_{j,k}=P_{j,k}+a_0
             +(t_k+\varepsilon_j)\log\nu_{\rm loc}.
\]
For all sufficiently large $j$,
equation \eqref{eq:v13-grid} on this cylinder
takes the form
\begin{equation}\label{eq:v13-flat-grid}
    D_{\delta_j}w_{j,k}
       =\log\det((w_{j,k})_{i\bar l}).
\end{equation}
By \eqref{eq:v13-local-ellipticity},
there are constants $0<c<C$ such that
\[
    c\,\mathrm{Id}
       \leq((w_{j,k})_{i\bar l})
       \leq C\,\mathrm{Id}
\]
at the nodes in $Q$.

To apply the interior parabolic estimate we need a concave
uniformly elliptic operator defined also on test Hessians
outside these bounds. We use the supporting planes of
$\log\det$ at the matrices in the prescribed interval.

Let $\mathcal H$ be the complex Hessian projection in
\eqref{eq:complex-hessian-projection}.
We set
\[
    \mathcal K=
       \{Q:\ Q=Q^*,\
              c\,\mathrm{Id}\leq Q
                          \leq C\,\mathrm{Id}\}.
\]
We set
\begin{equation}\label{eq:v13-uniform-extension}
    \mathcal F(X)
       =\inf_{Q\in\mathcal K}
          \left\{
             \tr_Q\mathcal H(X)-n+\log\det Q
          \right\}.
\end{equation}
By \eqref{eq:tangent},
\[
    \mathcal F(X)=\log\det\mathcal H(X)
\]
whenever $\mathcal H(X)\in\mathcal K$.

Each affine function in \eqref{eq:v13-uniform-extension}
at $\lambda X+(1-\lambda)Y$, $0\le\lambda\le1$, is at least
$\lambda\mathcal F(X)+(1-\lambda)\mathcal F(Y)$.
Taking the infimum gives concavity.
For $N\in\operatorname{Sym}(2n)$ with $N\ge0$,
\eqref{eq:complex-hessian-projection} gives
$\mathcal H(N)\ge0$ and $\tr\mathcal H(N)=\tfrac14\tr N$.
Hence, by \eqref{eq:v13-uniform-extension}, for every
$X\in\operatorname{Sym}(2n)$,
\begin{equation}\label{eq:v13-uniform-ellipticity}
 \frac{1}{4C}\tr N
 \le \mathcal F(X+N)-\mathcal F(X)
 \le \frac{1}{4c}\tr N.
\end{equation}

This construction in \eqref{eq:v13-uniform-extension} adapts
the supporting plane method for the determinant root in
\cite[Definition~3.1 and Lemma~3.4]{WangCMA2012}.

Equation \eqref{eq:v13-flat-grid}
can now be written as
\[
    D_{\delta_j}w_{j,k}
       =\mathcal F(D^2w_{j,k}).
\]
By \eqref{eq:v13-uniform-convergence}, the affine time
interpolants $\widetilde P_j+a_0+(t+\varepsilon_j)\log\nu_{\rm loc}$
of $w_{j,k}$ converge locally uniformly to
\[
    w(t)=U(t)+a_0+t\log\nu_{\rm loc}.
\]

We verify that $w$ is a viscosity
solution of
\begin{equation}\label{eq:v13-uniform-parabolic}
    w_t=\mathcal F(D^2w).
\end{equation}
Let a $C^{1,2}$ function $q$ touch $w$ from above at
$(s,z)\in Q$. Adding $(t-s)^2+|y-z|^4$ to $q$ makes the
contact strict without changing its time derivative or
spatial Hessian there. We take a closed cylinder $Q_0\Subset Q$
about $(s,z)$ on which $w-q$ has this unique maximum.
For each $j$, we choose $k=k(j)$ and $y=y_j$ so that
\[
 m_j=w_{j,k}(y)-q(t_k,y)
     =\max_{(t_i,x)\in Q_0}\{w_{j,i}(x)-q(t_i,x)\},
\]
where the maximum is over grid times $t_i$ and spatial
points $x$. By \eqref{eq:v13-uniform-convergence} and
comparison with grid points converging to $(s,z)$,
$m_j\to0$. Strictness then gives $(t_k,y)\to(s,z)$.
For large $j$ the point $(t_k,y)$ is interior to $Q_0$
and $(t_{k-1},y)\in Q_0$, since $\delta_j\to0$.
Comparison with $(t_{k-1},y)$ and the spatial second
derivative test at $(t_k,y)$ give
\[
\begin{aligned}
    D_{\delta_j}q(t_k,y)
       &\leq D_{\delta_j}w_{j,k}(y),\\
    D^2w_{j,k}(y)&\leq D^2q(t_k,y).
\end{aligned}
\]
Uniform ellipticity of $\mathcal F$
and the discrete equation give
\[
    D_{\delta_j}q(t_k,y)
       \leq\mathcal F(D^2q(t_k,y)).
\]
By continuity of $q_t$,
\[
 D_{\delta_j}q(t_k,y)
   =\int_0^1 q_t(t_k-\lambda\delta_j,y)\,d\lambda
   \longrightarrow q_t(s,z).
\]
Thus $q_t(s,z)\leq\mathcal F(D^2q(s,z))$.
For a lower test we subtract $(t-s)^2+|y-z|^4$ and
minimize the difference on the same grid. Both inequalities
reverse, giving $q_t(s,z)\geq\mathcal F(D^2q(s,z))$.
This proves \eqref{eq:v13-uniform-parabolic} in the viscosity sense.

We next show that $\mathcal F$ is of class $C^{1,1}$.
Writing $A=Q^{-1}$, we have
\[
    \mathcal F(X)=
    \min_{C^{-1}\mathrm{Id}\leq A\leq c^{-1}\mathrm{Id}}
    \Phi_X(A),
\]
where
\[
    \Phi_X(A)
    =\tr(A\mathcal H(X))-n-\log\det A.
\]
For $C^{-1}I\le A\le c^{-1}I$ and every Hermitian $B$,
\[
    D_A^2\Phi_X(A)[B,B]
    =\tr(A^{-1}BA^{-1}B)
    \geq c^2\|B\|_{\mathrm{HS}}^2,
\]
where $\|\cdot\|_{\mathrm{HS}}$ denotes the
Hilbert--Schmidt norm.
The compact convex matrix interval thus contains a unique
minimizer $A_X$. Along the segment from $A_X$ to $A_Y$ the
initial derivative of $\Phi_X$ is nonnegative. Integrating
the second derivative bound, and interchanging $X$ and $Y$
for the other segment, gives
\[
\begin{aligned}
    \Phi_X(A_Y)-\Phi_X(A_X)
       &\geq \frac{c^2}{2}\|A_X-A_Y\|_{\mathrm{HS}}^2,\\
    \Phi_Y(A_X)-\Phi_Y(A_Y)
       &\geq \frac{c^2}{2}\|A_X-A_Y\|_{\mathrm{HS}}^2.
\end{aligned}
\]
Adding these inequalities gives
\[
    c^2\|A_X-A_Y\|_{\mathrm{HS}}^2
    \leq
    \tr\bigl((A_Y-A_X)\mathcal H(X-Y)\bigr).
\]
Consequently,
\[
    \|A_X-A_Y\|_{\mathrm{HS}}
    \leq c^{-2}\|\mathcal H(X-Y)\|_{\mathrm{HS}}.
\]
Moreover, the definition of $\mathcal F$ gives
\[
\begin{aligned}
    \tr(A_{X+Y}\mathcal H(Y))
    &\leq\mathcal F(X+Y)-\mathcal F(X)\\
    &\leq\tr(A_X\mathcal H(Y)).
\end{aligned}
\]
It follows that
\[
    D\mathcal F(X)[Y]=\tr(A_X\mathcal H(Y)).
\]
Since $X\mapsto A_X$ is globally Lipschitz,
so is $D\mathcal F$.

Since $\|N\|_{\rm op}\le\tr N\le2n\|N\|_{\rm op}$ for $N\ge0$,
\eqref{eq:v13-uniform-ellipticity} gives
\[
 \frac{1}{4C}\|N\|_{\rm op}
 \le \mathcal F(X+N)-\mathcal F(X)
 \le \frac{n}{2c}\|N\|_{\rm op}.
\]
Thus $\mathcal F$ satisfies \cite[Definition~5.2]{ChuParabolic2016}
for every $\beta_0\in(0,1)$, since it is concave and independent
of $(t,x)$.

For $r>0$ and $[s-r^2,s]\times\overline{B_r(z)}\subset Q$,
we set
\[
 w_r(t,x)=r^{-2}w(s+r^2t,z+rx)
 \qquad\text{whenever }(s+r^2t,z+rx)\in Q.
\]
Under this change of variables, a $C^{1,2}$ test function
$\phi$ for $w_r$ corresponds to the test function
\[
 (\tau,y)\longmapsto
 r^2\phi\bigl((\tau-s)/r^2,(y-z)/r\bigr)
\]
for $w$. At the corresponding points of contact the two
tests have the same time derivative and spatial Hessian.
Hence $w_r$ is a viscosity solution of
\eqref{eq:v13-uniform-parabolic} on a neighborhood of
$(-1,0]\times B_1(0)$. At $(0,x_0)$ the inequalities also
hold for tests restricted to $t\le0$. Indeed, as in the
proof of Lemma~\ref{lem:past-upper-test}, for an upper test
$\phi$ we maximize
\[
 w_r-\phi-|x-x_0|^4-t^2-j(t_+)^2
\]
on a small closed cylinder centered at $(0,x_0)$, where $t_+=\max\{t,0\}$.
The maximizers converge to $(0,x_0)$, since every cluster
point has $t\le0$ and the perturbed contact there is strict.
At the interior maximizers the extra time derivative
$2jt_+\ge0$ can be discarded in the upper test inequality.
Letting $j\to\infty$ gives the assertion. For a lower test
we minimize with the signs of the three penalties reversed.
Since $D\mathcal F$ is Lipschitz, we may apply
\cite[Theorem~5.3]{ChuParabolic2016} with zero right-hand
side and $\alpha_0=\beta_0=\gamma=1/2$. On
$Q_{1/2}=(-1/4,0]\times B_{1/2}(0)$ this gives classical
derivatives and $D_x^2w_r\in C^{\gamma/2,\gamma}(Q_{1/2})$.
By \eqref{eq:v13-uniform-parabolic},
$\partial_tw_r=\mathcal F(D_x^2w_r)$ belongs to the same
space. On smaller cylinders the centered
spatial difference quotient with step $h$ differs from the
corresponding first derivative by $O(h^{1+\gamma})$.
Over a time interval of length $h^2$ the quotient changes by
$O(h^{1+\gamma})$, by the spatial $\gamma$-H\"older bound
for $\partial_tw_r$. Thus the spatial gradient is locally
$(1+\gamma)/2$-H\"older in time and
\[
 w_r\in C^{1+\gamma/2,\,2+\gamma}_{\rm loc}(Q_{1/2}).
\]
The interiors of the cylinders
$(s-r^2/4,s]\times B_{r/2}(z)$ cover $Q$. Hence
\[
 w\in C^{1+\gamma/2,\,2+\gamma}_{\rm loc}(Q).
\]

The inequalities
\[
    c\,\mathrm{Id}
       \leq((w_{j,k})_{i\bar l})
       \leq C\,\mathrm{Id}
\]
pass to distributions on each time slice. Indeed, for
$t_k\to t$ the functions $w_{j,k}$ converge locally uniformly
to $w(t)$ by \eqref{eq:v13-uniform-convergence}, so we may
integrate twice by parts against nonnegative compactly
supported tests in each constant complex direction.
Since the complex Hessian of $w$
is now continuous, the same
inequalities hold pointwise.

In particular, $\mathcal H(D^2w)$
belongs to $\mathcal K$.
By \eqref{eq:v13-uniform-extension},
equation \eqref{eq:v13-uniform-parabolic}
therefore becomes the original equation
\[
    w_t=\log\det(w_{i\bar l}).
\]
The complex Hessian of $w$ is strictly
positive and locally uniformly
equivalent to the Euclidean metric.

Let $Q'\Subset Q$ be nested positive-time coordinate
cylinders in the region where
$cI_n\leq(w_{i\bar l})\leq CI_n$.
For a real spatial coordinate direction $e_a$ and
sufficiently small $h\ne0$, we define
\[
    v_h(t,x)=\frac{w(t,x+he_a)-w(t,x)}{h}.
\]
Taking difference quotients of
$w_t=\log\det(w_{i\bar l})$, we obtain
\[
    \partial_tv_h=a_h^{i\bar l}(v_h)_{i\bar l},
\]
where, with $H(t,x)=(w_{p\bar q}(t,x))_{p,q}$,
\[
 a_h^{i\bar l}(t,x)
 =\int_0^1\big((1-s)H(t,x)+sH(t,x+he_a)\big)^{i\bar l}\,ds.
\]
We take $Q$ with closure inside the region of the estimates,
so the translates stay there for small $h$. The real
coefficient matrices obtained by
\eqref{eq:complex-hessian-projection} are uniformly elliptic
and bounded in $C^{\gamma/2,\gamma}(Q)$ independently of $h$.
For each fixed $h$ the quotient already has the regularity
required for \cite[Theorem~4.9]{Lieberman1996}. Its interior
estimate gives
\[
    \|v_h\|_{C^{1+\gamma/2,2+\gamma}(Q')}
    \leq C_{Q',Q}\|v_h\|_{L^\infty(Q)},
\]
with a constant independent of $h$.
Since $w$ has locally bounded spatial first derivatives,
the difference quotients $v_h$ are uniformly bounded
in $L^\infty(Q)$ for sufficiently small $|h|$.
By compactness on smaller cylinders and the local
uniform convergence $v_h\to\partial_{x^a}w$,
we obtain
\[
    \partial_{x^a}w
    \in C_{\mathrm{loc}}^{1+\gamma/2,\,2+\gamma}.
\]
For a spatial derivative of order $m\ge1$, the principal
coefficient is $H^{-1}$ and the other terms are products
of inverse entries and spatial derivatives of $w$ of order
at most $m+1$. If all derivatives through order $m$ belong
locally to $C^{1+\gamma/2,2+\gamma}$, the coefficients and
these products have first spatial derivatives in
$C^{\gamma/2,\gamma}$. Their difference quotients therefore
give uniformly bounded sources in that space. The same
interior estimate and passage to the limit give the next
order. Repeated time differentiation of
$w_t=\log\det H$ now gives smoothness.
Since the coordinate cylinder
was arbitrary, we conclude that
\[
    U\in C^\infty((0,\infty)\times\Omega),
    \qquad g_T(t)>0
    \quad\text{on }\Omega.
\]

Finally, the point $x_0$ used in the
pluricanonical construction was
arbitrary. For every $x_0\in M$,
the sections can be chosen so that
the associated projective map is
a local biholomorphism near $x_0$.
The exhaustion and grid sizes may depend on $x_0$ and the
chosen sections, but \eqref{eq:v13-uniform-convergence}
identifies every local limit with $U$.

It follows that
\[
    U\in C^\infty((0,\infty)\times M),
    \qquad
    g_T(t)=\alpha+t\theta+\ddbar U(t)>0.
\]
The scalar equation implies
\[
    \partial_tg_T=-\Ric(g_T),
\]
while the weak initial convergence
follows from
Theorem~\ref{v5:thm:perron}.

By Proposition~\ref{v5:prop:perron-concavity},
the smooth normalized potential
$V=U-I$ satisfies
\[
    \partial_tV\geq0,\qquad
    \partial_t^2V\leq0.
\]
Since
\[
    \partial_tV
       =\log\frac{g_T(t)^n}{t^n\nu},
    \qquad
    \partial_t^2V=-R_{g_T(t)}-\frac nt,
\]
we obtain
\[
    g_T(t)^n\geq t^n\nu,
    \qquad R_{g_T(t)}\geq-\frac nt.
\]
It remains to establish \eqref{eq:canonical-reference-trace}.
We subtract the piecewise affine interpolant of
$I_{\delta_j,k}$ from $\widetilde P_j$. The former converges
to $I$ locally uniformly by \eqref{eq:grid-unshifted-sums}
and continuity of $I$.
By \eqref{eq:v13-uniform-convergence} the resulting
interpolants of $V_k$ therefore converge locally uniformly
to $V_T=U-I$ on $(0,\infty)\times\Omega$.

By \eqref{eq:v13-discrete-concavity},
\[
    \frac{V_{k+l}-V_k}{l\delta_j}
    \leq F_k
    \leq\frac{V_k-V_{k-l}}{l\delta_j}.
\]
On $[a,S]\times K$, $K\Subset\Omega$, we take $0<h_0<a/2$
and $l=\lfloor h_0/\delta_j\rfloor$. Both shifted nodes
are in $[a/2,2S]$ for large $j$ and $l\delta_j\to h_0$.
We may thus pass to the
limit in both difference quotients uniformly on
the cylinder. Letting $h_0\downarrow0$ and using
the smoothness of $V_T$, we obtain
\[
    F_k-F_T(t_k)\longrightarrow0
\]
locally uniformly, where $F_T=\partial_tV_T$.

For any sequence $t_k\to t>0$, the local uniform
convergence of the potentials also gives
$G_k\rightharpoonup g_T(t)$ in the sense of currents.
Thus \eqref{eq:v13-local-grid-trace} passes to the
limit in the sense of distributions, and hence
pointwise by smoothness,
\[
    \tr_B g_T(t)\leq C_{E,a,S}e^{bF_T(t)}.
\]
On relatively compact subsets $E\Subset\Omega$,
we have $B\asymp h$. Using
\eqref{eq:matrix-trace-control} and
$g_T(t)^n\geq t^n\nu$, we obtain
\[
\begin{aligned}
    \tr_{g_T(t)}h
    &\leq C_E\tr_{g_T(t)}B\\
    &\leq nC_E\frac{B^n}{g_T(t)^n}
                    (\tr_Bg_T(t))^{n-1}\\
    &\leq C_{E,a,S}e^{(n-1)bF_T(t)}.
\end{aligned}
\]
The constants in \eqref{eq:v13-local-grid-trace}
depend only on the reference geometry, the chosen
pluricanonical sections and the indicated cylinder.
For each compact $E$ we choose the sections and a finite cover
by projective neighborhoods before fixing $T$. In
\hyperlink{krf-grid-D}{Lemma~D}, the choice of $\delta_j$
depends on $G_0$ through the requirements $Z_0\le1$ and $F_0\ge0$.
The constants in
\eqref{eq:v13-local-grid-trace} are uniform after this choice.
Taking the maximum of the local constants and
$A_E=\max\{1,\max_i (n-1)b_i\}$ over the finite cover gives
\eqref{eq:canonical-reference-trace}, since $F_T\ge0$
and the exponents $b_i$ are independent of the time interval.

On $[a,S]$, $a>0$, we have $g_T(t)^n\ge t^n\nu$.
Proposition~\ref{heat:thm:linear} gives conservativity
under \eqref{eq:intro-reference-geometry}. Two bounded
solutions of \eqref{eq:heat-equation} with the same locally
uniform initial value have difference $z$ with zero initial
trace. Both $z$ and $-z$ satisfy the growth condition of
Proposition~\ref{heat:thm:linear} by boundedness, so $z=0$.
Translating $[a,a+S]$ to $[0,S]$ gives the assertions for
the restarted flow.
\end{proof}

Taking $h=\eta$ and $\nu=\eta^n$ in
Theorem~\ref{thm:v13-general} proves
Theorem~\ref{thm:intro-existence}, since
$\ddbar\log\eta^n=\eta$ by \eqref{eq:ricci-density}.
For Corollary~\ref{cor:intro-global-approximation}, the
point is to prescribe the perturbations of the
Bott--Chern class independently of the times at which
we evaluate the potential. The monotonicity of $U-I$
allows us to do this with $\theta=\ddbar\log\nu$ in
place of the Einstein metric.

\begin{corollary}\label{cor:global-current-approximation}
Assume \eqref{eq:intro-reference-geometry}.
Let $T=\alpha+\ddbar\psi$ be a positive
closed $(1,1)$-current on $M$ with
vanishing Lelong numbers.

For every sequence $\varepsilon_j\downarrow0$
of positive numbers, there exist
smooth functions $\psi_j$ on $M$
decreasing pointwise to $\psi$ such that
\[
    \alpha+\varepsilon_j\theta
                        +\ddbar\psi_j>0.
\]
The corresponding K\"ahler forms
converge weakly to $T$ and represent
the Bott--Chern classes
\[
    [T]_{\rm BC}
            +\varepsilon_j[\theta]_{\rm BC}.
\]
Moreover, $\psi_j\to\psi$ in
$L^p_{\mathrm{loc}}(M)$ for every
$1\leq p<\infty$.
\end{corollary}

\begin{proof}
Let $t_j\downarrow0$ satisfy $t_j<\varepsilon_j$. We define
\[
    \psi_j=U(t_j)-I(t_j).
\]
By Theorem~\ref{thm:v13-general},
each $\psi_j$ is smooth.
Since $\theta^n\geq\nu$ by \eqref{eq:intro-reference-geometry},
$0\in\mathcal A_\nu$ and hence $\varphi_*\geq0$.
The time inequality in Theorem~\ref{thm:v14-weak-transfer}
therefore gives
\[
    (U-I)(t_j)-(U-I)(t_{j+1})
        \geq (t_j-t_{j+1})\varphi_*\geq0.
\]
By \eqref{eq:intro-upper-trace},
\eqref{eq:stationary-lower-barrier} and $I(t)\to0$, we obtain
$\psi_j\downarrow\psi$ pointwise.
The local $L^p$ convergence follows from
Theorem~\ref{v5:thm:perron}.

Furthermore,
\[
\begin{aligned}
    \alpha+\varepsilon_j\theta+\ddbar\psi_j
       &=g_T(t_j)
                  +(\varepsilon_j-t_j)\theta\\
       &>0.
\end{aligned}
\]
The weak convergence follows from
$g_T(t_j)\rightharpoonup T$ and
$\varepsilon_j-t_j\to0$.
The form differs from $T+\varepsilon_j\theta$ by
$\ddbar(\psi_j-\psi)$, so their Bott--Chern classes agree.
\end{proof}

In particular, taking $\nu=\eta^n$, $h=\eta$ and
$t_j=\varepsilon_j/2$ in this construction gives
Corollary~\ref{cor:intro-global-approximation}.

\subsubsection{Regularity of the maximal implicit resolvents}

The scalar envelopes also give a discrete evolution.
If $G_{k-1}$ is the previous form, an implicit time
step of size $\delta$ for \eqref{eq:main-flow} requires
$G_k+\delta\Ric(G_k)=G_{k-1}$. We prove that the
envelope in \eqref{eq:implicit-envelope} selects a
smooth positive solution at every step, even when
the initial form is only semipositive.

\begin{theorem}\label{thm:v13-elliptic}
Assume \eqref{eq:intro-reference-geometry}, and let
$A$ be a smooth closed semipositive
real $(1,1)$-form on $M$.

We fix $\delta>0$ and set $p_0=0$. For each $k\ge1$ let $p_k$
denote the maximal implicit envelope \eqref{eq:implicit-envelope}
for
\begin{equation}\label{eq:v13-resolvent}
    (A+k\delta\theta+\ddbar p_k)^n
    =\exp\left(\frac{p_k-p_{k-1}}{\delta}\right)\nu.
\end{equation}
Then all these envelopes exist, are smooth and satisfy
\eqref{eq:v13-resolvent} pointwise.

The forms
\[
    G_k=A+k\delta\theta+\ddbar p_k,
    \qquad k\geq1,
\]
are K\"ahler metrics satisfying
\[
    G_k+\delta\Ric(G_k)=G_{k-1},
    \qquad G_0=A.
\]
In particular,
\[
    \Ric(G_k)\geq-\delta^{-1}G_k.
\]
\end{theorem}
\begin{proof}
\emph{Existence of the maximal envelopes.}
We set
\[
    t_k=k\delta,\qquad
    I_{\delta,k}
       =n\delta\sum_{i=1}^k\log t_i,
    \qquad I_{\delta,0}=0.
\]
We first establish the existence
of the envelopes by induction on $k$.

Suppose that $p_{k-1}$ exists and
$p_{k-1}\geq I_{\delta,k-1}$.
Since $A\geq0$ and $\theta^n\geq\nu$,
\[
\begin{aligned}
    (A+t_k\theta)^n
    &\geq t_k^n\nu\\
    &\geq
      \exp\left(
        \frac{I_{\delta,k}-p_{k-1}}{\delta}
      \right)\nu.
\end{aligned}
\]
Thus the constant function
$I_{\delta,k}$ is a subsolution of
\eqref{eq:v13-resolvent}.

For a common local upper bound on the global subsolutions
of \eqref{eq:v13-resolvent}, we take a coordinate ball $D\Subset M$
and a
smooth local potential $a_0$ of $A$
on a neighborhood of $\overline D$.
Let $\eta_D$ be the complete
normalized negative K\"ahler--Einstein
metric on $D$. We set
\[
    L_D=\log\frac{\eta_D^n}{\nu}.
\]
We set
\[
\begin{aligned}
    q_D&=t_kL_D-a_0+C_D,\\
    C_D&=\sup_{\overline D}(p_{k-1}+a_0)
           -t_{k-1}\inf_D L_D
           +n\delta\log t_k.
\end{aligned}
\]
Then
\[
    A+t_k\theta+\ddbar q_D=t_k\eta_D.
\]
Furthermore,
\[
    \frac{q_D-p_{k-1}}{\delta}
       \geq L_D+n\log t_k,
\]
and hence
\[
    (A+t_k\theta+\ddbar q_D)^n
       \leq e^{(q_D-p_{k-1})/\delta}\nu.
\]
Thus $q_D$ is a supersolution of
\eqref{eq:v13-resolvent} on $D$.

Each global subsolution $p$ of \eqref{eq:v13-resolvent} is bounded above on $\overline D$.
By \eqref{eq:affine-ball-metric}, $q_D(x)\to+\infty$ as $x\to\partial D$. Hence a positive supremum
$m$ of $p-q_D$ would be attained in $D$. There
\eqref{eq:implicit-upper-test} with $q_D+m$ and the displayed
supersolution inequality give
\[
 e^{(q_D+m-p_{k-1})/\delta}\nu
 \le (A+t_k\theta+\ddbar q_D)^n
 \le e^{(q_D-p_{k-1})/\delta}\nu,
\]
impossible since $p_{k-1}$ is finite.
Thus $p\leq q_D$ on $D$. On each $D'\Subset D$ the
constant $\sup_{\overline{D'}}q_D$ bounds all such $p$.
For $\chi=A+t_k\theta$ and $a=p_{k-1}$, the class
$\mathcal I$ in \eqref{eq:implicit-envelope} contains
$I_{\delta,k}$ and is locally uniformly bounded above.
As proved immediately after \eqref{eq:implicit-envelope},
$p_k\in\mathcal I$ and
\[
 p_k(x)=\sup_{p\in\mathcal I}p(x)
 \qquad (x\in M).
\]
In particular, $I_{\delta,k}\le p_k\le q_D$ on $D$.
Since $p_0=I_{\delta,0}=0$, the conclusion follows by induction.

\medskip
\noindent
\emph{Approximation on exhaustion domains.}
For fixed $x_0\in M$ we take $S,v,B,\Omega$ as in
Section~\ref{sec:grid-projective} and $D_j,b_j,\Theta_j$
as in \hyperlink{krf-grid-B}{Lemma~B}. For $1\ge\varepsilon_j\downarrow0$
we apply \hyperlink{krf-grid-C}{Lemma~C} with $\alpha=A$,
$\psi_j=0$ and the given $\delta>0$, since
$A+\varepsilon_j\Theta_j\ge\varepsilon_j\Theta_j>0$.

We obtain smooth functions $P_{j,k}$
on $D_j$, with $P_{j,0}=0$, satisfying
\begin{equation}\label{eq:fixed-domain-grid}
\begin{aligned}
    G_{j,k}
       &=A+(\varepsilon_j+t_k)\Theta_j
                    +\ddbar P_{j,k}>0,\\
    D_\delta P_{j,k}
       &=\log\frac{G_{j,k}^n}{\nu}.
\end{aligned}
\end{equation}
For every fixed $j$ and $k$, the metric $G_{j,k}$
is uniformly equivalent to the complete Hermitian
metric $H_j$. Moreover, the construction gives
\[
    P_{j,k}=t_kL^0+u_{j,k},
    \qquad u_{j,k}\in L^\infty(D_j),
\]
where $L^0$ is the function constructed in
\eqref{eq:v13-fixed-background}.
If $\partial D_j\ne\varnothing$, then for $k\geq1$,
\[
   \lim_{x\to\partial D_j}L^0(x)=+\infty,\qquad
   \lim_{x\to\partial D_j}P_{j,k}(x)=+\infty.
\]

By \eqref{eq:v13-weightfloor} in \hyperlink{krf-grid-D}{Lemma~D}, summing
$D_\delta P_{j,k}\ge n\log t_k$ gives
\[
    P_{j,k}\geq I_{\delta,k}.
\]
The upper bound
\eqref{eq:v13-grid-upper} also holds with the fixed
increment $\delta$ and $\psi_j=0$.
Consequently, for each fixed $k$ and every
$E\Subset M$, there exists $C_{E,k,\delta}>0$,
independent of $j$, such that
\begin{equation}\label{eq:fixed-scalar-bound}
    \|P_{j,k}\|_{L^\infty(E)}
    \leq C_{E,k,\delta}
\end{equation}
for all sufficiently large $j$.

We claim that
\begin{equation}\label{eq:v13-resolvent-comparison}
    p_k\leq P_{j,k}\quad\text{on }D_j.
\end{equation}
The assertion holds for $k=0$.
Suppose that it holds at index $k-1$.

If $p_k-P_{j,k}$ has positive supremum $m$, it attains $m$
in $D_j$ by compactness when $D_j=M$ is compact, and otherwise
by the boundary divergence of $P_{j,k}$ and the upper bound
for $p_k$ on $\overline D_j$. At a maximizing point,
\eqref{eq:implicit-upper-test} for \eqref{eq:v13-resolvent}
with test function $P_{j,k}+m$ gives
\[
\begin{aligned}
    (A+t_k\theta+\ddbar P_{j,k})^n
       &\geq e^{(p_k-p_{k-1})/\delta}\nu\\
       &>e^{(P_{j,k}-P_{j,k-1})/\delta}\nu.
\end{aligned}
\]
By \eqref{eq:implicit-upper-test} at the same point,
$A+t_k\theta+\ddbar P_{j,k}>0$. Since $\Theta_j\ge\theta$,
we also have
\[
    A+t_k\theta+\ddbar P_{j,k}
       \leq G_{j,k},
\]
contradicting determinant monotonicity and
\eqref{eq:fixed-domain-grid}.
This proves
\eqref{eq:v13-resolvent-comparison}
by induction.

For each fixed $k$ and $x\in M$ we set
\[
    \overline p_k(x)
       =\limsup_{\substack{j\to\infty\\y\to x}}
                         P_{j,k}(y).
\]
By \eqref{eq:fixed-scalar-bound},
$\overline p_k$ is finite and upper
semicontinuous.

We prove inductively that
$\overline p_k\leq p_k$.
This holds for $k=0$.
Assume the assertion at $k-1$. Let $q$ be a $C^2$ upper
test for $\overline p_k$ at $x$. Adding $|z-x|^4$ preserves
its Hessian there and gives a strict maximum of
$\overline p_k-q$ on a small closed coordinate ball.
Along a subsequence realizing $\overline p_k(x)$ we take
maximizers $x_j$ of $P_{j,k}-q$ on this ball. Any cluster
point maximizes $\overline p_k-q$ by comparison with the
realizing sequence. Hence the maximizers are eventually
interior and
\[
    x_j\to x,\qquad
    P_{j,k}(x_j)\to\overline p_k(x).
\]
For all sufficiently large $j$,
$\Theta_j=\theta$ near these points.
The implicit equation gives
\[
\begin{aligned}
    &\bigl(A+(t_k+\varepsilon_j)\theta
                          +\ddbar q\bigr)^n(x_j)\\
    &\qquad\geq
       \exp\left(
          \frac{P_{j,k}(x_j)-P_{j,k-1}(x_j)}
               {\delta}
       \right)\nu(x_j).
\end{aligned}
\]
The form on the left is positive
definite. By the induction hypothesis,
\[
    \limsup_{j\to\infty}P_{j,k-1}(x_j)
       \leq p_{k-1}(x).
\]
Passing to the limit, we obtain
\[
    (A+t_k\theta+\ddbar q)^n(x)
       \geq e^{(q(x)-p_{k-1}(x))/\delta}\nu(x).
\]
The limiting form is semipositive
with strictly positive determinant,
and therefore is positive definite.

Adding a local potential of $A+t_k\theta$ and applying the
converse following \eqref{eq:psh-upper-hessian} gives
$\overline p_k\in\PSH(M,A+t_k\theta)$. Consequently,
$\overline p_k$ is an admissible
subsolution of
\eqref{eq:v13-resolvent}, and maximality
gives $\overline p_k\leq p_k$.

Combining this conclusion with
\eqref{eq:v13-resolvent-comparison},
we obtain
\begin{equation}\label{eq:v13-resolvent-limit}
    \limsup_{\substack{j\to\infty\\y\to x}}
                 P_{j,k}(y)=p_k(x).
\end{equation}
In particular, $P_{j,k}\to p_k$
pointwise on $M$.

\medskip
\noindent
\emph{Uniform spatial trace estimates.}
We fix a positive integer $K_*$ and put $S_*=K_*\delta$.
For fixed $j$, we suppress the exhaustion index in $G_k=G_{j,k}$ and
write $f=f_j$. On $\Omega\cap D_j$ we set
\[
\begin{gathered}
 W_k=\tr_B G_k,\quad H_B=\tr_{G_k}B,\quad
 H_\theta=\tr_{G_k}\theta,\quad \Delta_k=\Delta_{G_k},\\
 F_k=\log\frac{G_k^n}{t_k^n\nu},\quad
 r_k=\frac{W_{k-1}}{W_k},\quad M_k=\tr_{G_k}G_{k-1},\qquad k\geq1.
\end{gathered}
\]
We set $W_0=\tr_B(A+\varepsilon_j\Theta_j)$. With $u=\log v^2$
and $\ell,\beta,b$ as in \hyperlink{krf-grid-D}{Lemma~D}, we set
\[
 Z_k=S^\ell W_k\exp\{\chi_\beta(u)-\mathcal A(F_k)\}.
\]
Taking $\ddbar$ in \eqref{eq:fixed-domain-grid} gives
\eqref{eq:v13-tensor-difference}. Its traces against $B$
and $G_k$ give \eqref{eq:v13-slice-W} and \eqref{eq:v13-slice-F}.
The estimates \eqref{eq:v13-weightfloor} and \eqref{eq:v13-errs}
therefore give the same spatial inequality
\eqref{eq:v13-spatial-common} at each critical point of $Z_k$
with $Z_k\ge Z_*$, for $1\le k\le K_*$. Here one uses only
the calculation through \eqref{eq:v13-spatial-common} in
Section~\ref{sec:grid-uniform}.
Since $r_k\leq M_k$ and $\mathcal A'(F_k)\geq1$,
\[
 r_k-1+\mathcal A'(F_k)(n-M_k)
 \leq n(b+1)-1.
\]
Consequently,
\begin{equation}\label{eq:v13-resolvent-trace}
 \Delta_k\log Z_k\geq H_B+H_\theta-C(1+\delta^{-1})
\end{equation}
at these points. By \eqref{eq:v13-Z-boundary},
$\lim_{x\to\partial(\Omega\cap D_j)}Z_k(x)=0$ whenever
the boundary is nonempty. Thus $Z_k$ attains its positive
maximum in $\Omega\cap D_j$. If this maximum exceeds
$Z_*$, \eqref{eq:v13-resolvent-trace}
gives $H_B+H_\theta\leq C(1+\delta^{-1})$ there.
By \eqref{eq:v13-weighted-algebraic}, $Z_k\leq C_{K_*,\delta}$
at its maximum in either case. For $E\Subset\Omega$ this yields
\begin{equation}\label{eq:v13-resolvent-local-trace}
 \tr_B G_k\leq C_{E,K_*,\delta}e^{bF_k},\qquad 1\leq k\leq K_*.
\end{equation}
The constants are independent of $j$.

\medskip
\noindent
\emph{Local regularity and passage to the limit.}
We fix $k\ge1$. On compact subsets of $\Omega$,
\eqref{eq:fixed-scalar-bound} bounds both $P_{j,k}$ and
$P_{j,k-1}$ uniformly in $j$, with $P_{j,0}=0$.

Since
\[
    F_k=\frac{P_{j,k}-P_{j,k-1}}{\delta}
                         -n\log t_k,
\]
$F_k$ is bounded above there, with a constant depending on
$k,\delta$ and the compact set. Thus
\eqref{eq:v13-resolvent-local-trace} bounds $\tr_B G_{j,k}$.
Since $G_{j,k}^n\ge t_k^n\nu$ by \eqref{eq:v13-weightfloor},
\eqref{eq:matrix-trace-control} bounds the inverse trace as
well. On these compact sets $B\asymp h$.
Thus, for every $E\Subset\Omega$, there exists a
constant $C_{E,k,\delta}\geq1$, independent of $j$,
such that
\begin{equation}\label{eq:v13-resolvent-metric-equivalence}
    C_{E,k,\delta}^{-1}h
    \leq G_{j,k}
    \leq C_{E,k,\delta}h
    \qquad\text{on }E
\end{equation}
for all sufficiently large $j$.

We prove local bounds for all spatial derivatives of $P_{j,k}$
on $\Omega$, uniform in $j$, by induction on $k$.
In a coordinate ball relatively compact in $\Omega$, let $a_A$
be a smooth local potential of $A$. We write
$\nu=\nu_{\rm loc}dV_{\mathrm E}$.
For all sufficiently large $j$,
$\Theta_j=\theta$ on this ball.
We set
\[
    w_{j,k}
       =P_{j,k}+a_A
          +(\varepsilon_j+t_k)\log\nu_{\rm loc}.
\]
Then the coefficient matrix of
$G_{j,k}$ is $((w_{j,k})_{i\bar l})$,
and the implicit equation becomes 
\begin{equation}\label{eq:v13-resolvent-local-equation}
    \log\det((w_{j,k})_{i\bar l})
    =\frac{w_{j,k}-w_{j,k-1}}{\delta}.
\end{equation}
Since $P_{j,0}=0$,
$w_{j,0}=a_A+\varepsilon_j\log\nu_{\rm loc}$ is bounded
in every $C^m$ norm on compact subsets of this ball.
Assume these bounds for $w_{j,k-1}$.
By \eqref{eq:v13-resolvent-metric-equivalence},
$\tr_{g_{\mathrm{Euc}}}G_{j,k}$ is uniformly bounded
on relatively compact coordinate balls. Since
$w_{j,k}$ is also locally uniformly bounded, applying
\eqref{eq:local-poisson-control} with $\beta=0$ and
$P=w_{j,k}$ gives uniform interior $W^{2,p}$ estimates
for every $1<p<\infty$. For $p>2n$,
\eqref{eq:local-poisson-embedding} gives uniform interior
$C^{1,\gamma}$ bounds for $w_{j,k}$ with $\gamma=1-2n/p$.
Together with the inductive hypothesis for $w_{j,k-1}$,
these bounds imply that
\[
 f_{j,k}=\exp\left(\frac{w_{j,k}-w_{j,k-1}}{\delta}\right)
\]
is locally uniformly bounded in $C^\gamma$.
Moreover, \eqref{eq:v13-resolvent-metric-equivalence}
gives a uniform positive lower bound for $f_{j,k}$
on relatively compact coordinate balls.
Consequently, $f_{j,k}^{1/n}$ is also uniformly
bounded in $C^\gamma$ on these balls.
Also \eqref{eq:v13-resolvent-metric-equivalence} gives a uniform
upper bound for
\[
    \Delta_{\R^{2n}}w_{j,k}
    =4\tr_{g_{\mathrm{Euc}}}G_{j,k}.
\]
On each fixed smaller ball $B_r(y)$,
$r^{-2}w_{j,k}(y+r\,\cdot)$ is smooth, strictly psh and
uniformly bounded by \eqref{eq:fixed-scalar-bound} and the
fixed local data. Its Hessian determinant is $f_{j,k}$ in
the rescaled variables by \eqref{eq:v13-resolvent-local-equation}.
Thus \cite[Theorem~1.1]{WangCMA2012} gives a uniform
$C^{2,\gamma'}$ bound for $w_{j,k}$ on $B_{r/2}(y)$ for some $0<\gamma'<\gamma$.

For any real coordinate variable $x^a$, we set
$v_{j,k,a}=\partial_{x^a}w_{j,k}$. Differentiating
\eqref{eq:v13-resolvent-local-equation} yields
\begin{equation}\label{eq:v13-resolvent-linearization}
    (G_{j,k})^{i\bar l}(v_{j,k,a})_{i\bar l}
    -\delta^{-1}v_{j,k,a}
    =-\delta^{-1}\partial_{x^a}w_{j,k-1}.
\end{equation}
By \eqref{eq:v13-resolvent-metric-equivalence}
and the $C^{2,\gamma'}$ estimate for $w_{j,k}$,
the coefficient matrices in
\eqref{eq:v13-resolvent-linearization} are uniformly
elliptic and locally uniformly bounded in $C^{\gamma'}$.
The right-hand side has uniform local bounds in
every derivative order by the inductive hypothesis.

For nested coordinate balls $B'\Subset B\Subset\Omega$,
the interior Schauder estimate
\cite[Theorem~6.2]{GilbargTrudinger2001} gives
\[
\begin{aligned}
    \|v_{j,k,a}\|_{C^{2,\gamma'}(B')}
    \leq C\bigl(
        &\|v_{j,k,a}\|_{L^\infty(B)}\\
        &+\delta^{-1}
        \|\partial_{x^a}w_{j,k-1}\|_{C^{\gamma'}(B)}
    \bigr).
\end{aligned}
\]
Consequently, $w_{j,k}$ is locally uniformly bounded
in $C^{3,\gamma'}$. Differentiating
\eqref{eq:v13-resolvent-linearization} further and
applying the same estimates on successively smaller
balls gives uniform local bounds for derivatives of
every order at step $k$.

By smooth local compactness, the
potentials $P_{j,k}$ therefore admit
subsequences converging smoothly
on compact subsets of $\Omega$.
By \eqref{eq:v13-resolvent-limit},
every such limit is $p_k$.
Consequently,
\[
    P_{j,k}\longrightarrow p_k
       \qquad\text{in }C^\infty_{\rm loc}(\Omega),
\]
for every $k\geq1$.

Passing to the limit at $k$ and $k-1$ in
\eqref{eq:fixed-domain-grid}, using $\Theta_j=\theta$ locally
for large $j$ and \eqref{eq:v13-resolvent-metric-equivalence}, gives
\eqref{eq:v13-resolvent} on $\Omega$,
with
\[
    G_k=A+t_k\theta+\ddbar p_k>0.
\]

For every $x_0$ the construction in
Section~\ref{sec:grid-projective} gives such an $\Omega$
containing $x_0$. By \eqref{eq:v13-resolvent-limit} the
limits all equal $p_k$ there. Thus $p_k$ is smooth and
solves \eqref{eq:v13-resolvent} on $M$.

Finally, applying $\ddbar$ to the
logarithmic form of
\eqref{eq:v13-resolvent} gives
\[
\begin{aligned}
    G_k-G_{k-1}
       &=\delta\theta+\ddbar(p_k-p_{k-1})\\
       &=\delta\left(
           \theta+\ddbar\log\frac{G_k^n}{\nu}
          \right)\\
       &=-\delta\Ric(G_k).
\end{aligned}
\]
Hence
\[
    G_k+\delta\Ric(G_k)=G_{k-1}\geq0,
\]
so $\Ric(G_k)\ge-\delta^{-1}G_k$.
\end{proof}
\begin{remark}
The smoothness of $A$ in Theorem~\ref{thm:v13-elliptic}
is necessary already at the first step. Indeed, if $G_1$
is a smooth K\"ahler metric satisfying the current identity
$G_1+\delta\Ric(G_1)=A$, then $A$ is smooth.
\end{remark}

\subsubsection{Incompleteness of maximal implicit resolvents}

We now drop \eqref{eq:intro-reference-geometry} for the
chosen volume form. In the flat setting of
Proposition~\ref{prop:flat-stein-evolution} and
Lemma~\ref{lem:flat-envelope-deletion}, the solutions of the
implicit equation extend across the deleted submanifold.
This gives incomplete metrics at every step in the example
of Theorem~\ref{C1}.

\begin{proposition}\label{prop:flat-implicit-resolvent}
Let $\Omega\subset\C^n$ be a connected open set which is
Stein as a complex manifold. We set $T=\ddbar|z|^2$ and let
$B\ge T$ be a smooth K\"ahler form on $\Omega$.
For $\delta>0$ the maximal implicit envelope $v$ of
\eqref{eq:implicit-envelope} with $(\chi,a,\nu)=(B,0,T^n)$
for the equation
\begin{equation}\label{eq:flat-implicit-resolvent}
    (B+\ddbar v)^n
    =e^{v/\delta}T^n,
    \qquad B+\ddbar v>0,
\end{equation}
is finite and smooth on $\Omega$ and solves
\eqref{eq:flat-implicit-resolvent}.
Moreover, the K\"ahler form
\[
    B_\delta=B+\ddbar v
\]
satisfies
\begin{equation}\label{eq:flat-implicit-metric}
    B_\delta\geq T,
    \qquad
    B_\delta+\delta\Ric(B_\delta)=B.
\end{equation}

Suppose, in addition, that
\[
    Z=\Omega\cap\{z_1=\cdots=z_k=0\},
    \qquad 2\leq k\leq n.
\]
We set $\Omega^\circ=\Omega\setminus Z$. For the restricted
data the maximal implicit envelope on $\Omega^\circ$ exists
and equals $v|_{\Omega^\circ}$.
\end{proposition}

\begin{proof}
We take a smooth strictly plurisubharmonic exhaustion $\rho$
of $\Omega$ by \cite[Chapter~I, Theorem~6.18]{DemaillyCADG}.
We choose regular values $c_j\uparrow\infty$ above $\rho(p)$ at
a fixed $p\in\Omega$ by \cite[Theorem~6.10]{LeesmoothmanifoldBook}.
The components $\Omega_j$ of $\{\rho<c_j\}$ containing $p$
are smoothly bounded and strictly pseudoconvex. They exhaust
$\Omega$ since any point can be joined to $p$ by a compact
path. We set
\[
 d_j=c_j-\rho,\qquad v_j=-\log d_j+C_j\ge1,\qquad
 b_j=\ddbar v_j .
\]
The inequality $b_j\ge\ii\partial v_j\wedge\bar\partial v_j$
and properness of $v_j$ give completeness of $b_j$.

We fix $\delta>0$ and define
\[
    h_j=B+\delta(n+1)b_j
\]
on $\Omega_j$.
Since $B$ is smooth and positive definite
on a neighborhood of $\overline{\Omega_j}$,
the metric $h_j$ is uniformly equivalent
to $b_j$, with constants depending on
$j$ and $\delta$.
In particular, $h_j$ is complete.

For a center $y$ near $\partial\Omega_j$ we write $d=d_j(y)$.
In unitary affine coordinates centered at $y$ with last axis
complex normal to the level set of $d_j$ through $y$, let
$\Phi_y(\xi',\xi_n)=(\sqrt d\,\xi',d\xi_n)$.
On a fixed sufficiently small ball,
\[
 \frac{d_j\circ\Phi_y}{d}=1+O_j(|\xi_n|+|\xi|^2).
\]
Indeed, the tangential first derivatives vanish at the center.
All derivatives of order $r\ge2$ of the ratio are
$O_{j,r}(d^{r/2-1})$. The first derivatives are therefore
bounded on the ball as well. In
\[
 b_j=d_j^{-1}\ddbar\rho+
     d_j^{-2}\ii\partial d_j\wedge\bar\partial d_j
\]
the first term controls tangential vectors and the second
controls the normal direction at the center. The mixed
entries of the first term are $O(\sqrt d)$ there.
Uniform derivative bounds give ellipticity on a smaller
fixed ball. The pullbacks of $B$ also have bounded derivatives,
so $h_j$ has bounded geometry of every order, using finitely
many additional charts away from the boundary.

Let $\lambda=\delta(n+1)$, and let $A_j$ be the coefficient
matrix of $d_jB+\lambda\ddbar\rho$. We set
$u=(\partial_i d_j)_i$. Multilinearity in the columns gives
\[
 d_j^{n+1}\frac{h_j^n}{T^n}
 =d_j\det A_j+\lambda u^*\operatorname{adj}(A_j)u .
\]
Terms using two columns from $uu^*$ vanish. At the boundary
$A_j>0$ and $u\ne0$, so this expression extends smoothly
and positively to $\overline{\Omega_j}$.

Consequently, the function
\[
    F_j=(n+1)v_j-\log\frac{h_j^n}{T^n}
\]
extends smoothly to $\overline{\Omega_j}$.
In particular, $F_j$ and its derivatives
of every finite order are uniformly bounded
in the bounded-geometry charts of $h_j$,
for each fixed $j$.

For each integer $m\ge5$ and $0<\gamma<1$ we thus have
$F_j\in C^{m-2+\gamma}$ in these charts. Applying
\cite[Theorem~4.4, p.~524]{CY80} on $(\Omega_j,h_j)$
with coefficient $\delta^{-1}>0$ gives a bounded solution
$a_j$. By uniqueness the solutions for successive $m$ agree,
so $a_j$ is smooth and satisfies
\begin{equation}\label{eq:flat-implicit-CY}
    (h_j+\ddbar a_j)^n
    =
    e^{a_j/\delta+F_j}h_j^n,
\end{equation}
where $h_j+\ddbar a_j$ is uniformly
equivalent to $h_j$.

We set
\[
    q_j=\delta(n+1)v_j+a_j,
    \qquad
    C_j^\delta=B+\ddbar q_j.
\]
By the definition of $h_j$ and
\eqref{eq:flat-implicit-CY}, we have
\begin{equation}\label{eq:flat-implicit-domain}
    (C_j^\delta)^n=e^{q_j/\delta}T^n.
\end{equation}
Furthermore, $C_j^\delta$ is a complete
K\"ahler metric on $\Omega_j$, and the
boundedness of $a_j$ implies that
\begin{equation}\label{eq:flat-implicit-boundary}
    q_j(z)\longrightarrow+\infty
    \qquad\text{as }z\to\partial\Omega_j.
\end{equation}

We claim that $q_j\geq0$.
Indeed, since $B\geq T$, the zero function
is a subsolution of
\eqref{eq:flat-implicit-resolvent}.
If $q_j$ attained a negative minimum
at a point $p\in\Omega_j$, then
$\ddbar q_j(p)\geq0$ and hence
\[
    e^{q_j(p)/\delta}
    =
    \frac{(B+\ddbar q_j)^n}{T^n}(p)
    \geq
    \frac{B^n}{T^n}(p)
    \geq1,
\]
a contradiction.
The boundary behavior
\eqref{eq:flat-implicit-boundary}
ensures that a negative infimum would
be attained at an interior point.
Thus
\begin{equation}\label{eq:flat-implicit-nonnegative}
    q_j\geq0.
\end{equation}

The same comparison argument gives
\begin{equation}\label{eq:flat-implicit-monotonicity}
    q_{j+1}\leq q_j
    \qquad\text{on }\Omega_j.
\end{equation}
Indeed, $q_{j+1}$ is smooth on a
neighborhood of $\overline{\Omega_j}$, whereas
$\lim_{z\to\partial\Omega_j}q_j(z)=+\infty$ by
\eqref{eq:flat-implicit-boundary}.
If $q_{j+1}-q_j$ attained a positive
maximum at an interior point, then
\[
    B+\ddbar q_{j+1}
    \leq B+\ddbar q_j
\]
at that point.
Taking determinants and using
\eqref{eq:flat-implicit-domain} would
give $q_{j+1}\leq q_j$ there,
a contradiction.

It follows from
\eqref{eq:flat-implicit-nonnegative}
and \eqref{eq:flat-implicit-monotonicity}
that the functions $q_j$ are uniformly
bounded on every compact subset of
$\Omega$, for all sufficiently large $j$.

We next establish the metric lower bound
\begin{equation}\label{eq:flat-implicit-domain-lower}
    C_j^\delta\geq T
    \qquad\text{on }\Omega_j.
\end{equation}
Taking $\ddbar$ of the logarithm of
\eqref{eq:flat-implicit-domain} and using
$\Ric(T)=0$, we obtain
\begin{equation}\label{eq:flat-implicit-domain-Ricci}
    \Ric(C_j^\delta)
    =
    \delta^{-1}(B-C_j^\delta).
\end{equation}

Let $\alpha$ be a constant holomorphic
$(1,0)$-form of unit norm with respect
to $T$. We set
\[
    A=|\alpha|_{C_j^\delta}^2.
\]
By \eqref{eq:holomorphic-covector},
\[
    \Delta_{C_j^\delta}A
    =
    |\nabla'\alpha|_{C_j^\delta}^2
    +
    \Ric(C_j^\delta)
        (\alpha^\sharp,\overline{\alpha^\sharp}),
\]
where $C_j^\delta(X,\overline{\alpha^\sharp})=\alpha(X)$.

Since
\[
    C_j^\delta
        (\alpha^\sharp,\overline{\alpha^\sharp})
    =A,
\]
equation \eqref{eq:flat-implicit-domain-Ricci}
and the assumption $B\geq T$ imply
\[
    \Delta_{C_j^\delta}A
    \geq
    \delta^{-1}
    \left(
        |\alpha^\sharp|_T^2-A
    \right).
\]
Since $\alpha(\alpha^\sharp)=A$, the dual norm inequality
for $T$ gives
\[
    A^2
    =
    |\alpha(\alpha^\sharp)|^2
    \leq
    |\alpha|_T^2|\alpha^\sharp|_T^2
    =
    |\alpha^\sharp|_T^2.
\]
Consequently,
\begin{equation}\label{eq:flat-implicit-bochner}
    \Delta_{C_j^\delta}A
    \geq\delta^{-1}(A^2-A).
\end{equation}

For fixed $j$, the uniform equivalence
of $C_j^\delta$ and $h_j$ implies that
both $A$ and $\tr_{C_j^\delta}b_j$ are
bounded on $\Omega_j$.
Since $\lim_{x\to\partial\Omega_j}v_j(x)=+\infty$,
for each $\epsilon>0$ the function
\[
    A-\epsilon v_j
\]
attains its maximum at an interior
point $p_\epsilon$.

At this point,
\[
    \Delta_{C_j^\delta}A(p_\epsilon)
    \leq
    \epsilon\tr_{C_j^\delta}b_j(p_\epsilon).
\]
Combining this inequality with
\eqref{eq:flat-implicit-bochner}, we obtain
\[
    A(p_\epsilon)^2-A(p_\epsilon)
    \leq
    \delta\epsilon
    \sup_{\Omega_j}\tr_{C_j^\delta}b_j.
\]
Since $v_j\geq1$, the defining property
of $p_\epsilon$ implies
\[
    \lim_{\epsilon\downarrow0}
    A(p_\epsilon)=\sup_{\Omega_j}A.
\]
Letting $\epsilon\downarrow0$ therefore
gives
\[
    \sup_{\Omega_j}A\leq1.
\]
Varying $\alpha$ over all constant unit
holomorphic $(1,0)$-forms proves
\eqref{eq:flat-implicit-domain-lower}.

We fix $K\Subset\Omega$ and $j_0$ with $K\subset\Omega_{j_0}$.
By \eqref{eq:flat-implicit-monotonicity},
$q_j\le\sup_K q_{j_0}$ on $K$ for $j\ge j_0$.
Thus \eqref{eq:flat-implicit-domain} gives
\[
    \frac{(C_j^\delta)^n}{T^n}
    \leq C_K
\]
on $K$, for all sufficiently large $j$.
Since every eigenvalue of $C_j^\delta$
with respect to $T$ is at least one
by \eqref{eq:flat-implicit-domain-lower},
each is bounded by their product, giving
\begin{equation}\label{eq:flat-implicit-local-equivalence}
    T\leq C_j^\delta\leq C_KT
    \qquad\text{on }K.
\end{equation}

On a coordinate ball relatively compact in $\Omega$,
let $\beta$ be a smooth local potential of $B$. We set
$w_j=\beta+q_j$. Then
\[
    \det((w_j)_{i\bar l})=e^{q_j/\delta}.
\]
By \eqref{eq:flat-implicit-local-equivalence},
\[
    \Delta_{\R^{2n}}w_j
    =4\tr_T C_j^\delta\leq 4nC_K.
\]
Since $0\le q_j\le\sup_K q_{j_0}$ on each such compact set by
\eqref{eq:flat-implicit-nonnegative} and \eqref{eq:flat-implicit-monotonicity},
$w_j=\beta+q_j$ is locally uniformly bounded. Thus
the interior Poisson estimate
\eqref{eq:local-poisson-control} gives uniform
local $W^{2,p}$ bounds for every $1<p<\infty$.
Taking $p>2n$, we obtain uniform interior
$C^{1,\gamma}$ bounds for some $0<\gamma<1$.

Hence $e^{q_j/\delta}$ and $e^{q_j/(n\delta)}$ are uniformly
bounded in $C^\gamma$ on smaller balls and $e^{q_j/(n\delta)}\ge1$.
For $\overline{B_r(y)}$ in the coordinate ball, we set
$\widehat w_j(z)=r^{-2}w_j(y+rz)$ on $B_1(0)$. Then
\[
 \det((\widehat w_j)_{a\bar b})(z)=e^{q_j(y+rz)/\delta},
 \qquad \Delta_{\R^{2n}}\widehat w_j(z)
       =(\Delta_{\R^{2n}}w_j)(y+rz).
\]
By \cite[Theorem~1.1]{WangCMA2012}, the functions $w_j$
are uniformly bounded in $C^{2,\gamma'}(B_{r/2}(y))$
for some $0<\gamma'<\gamma$.

Differentiating $\log\det((w_j)_{i\bar l})=(w_j-\beta)/\delta$
in a real coordinate direction $x^a$ gives
\[
    (C_j^\delta)^{i\bar l}
       (\partial_{x^a}w_j)_{i\bar l}
    -\delta^{-1}\partial_{x^a}w_j
    =-\delta^{-1}\partial_{x^a}\beta.
\]
The coefficients are uniformly elliptic and
locally uniformly bounded in $C^{\gamma'}$.
Successive applications of the interior
Schauder estimates, as in the proof of
Theorem~\ref{thm:v13-elliptic}, give uniform
local bounds for all derivatives of $q_j$.

The whole sequence has a pointwise limit $v$ by
\eqref{eq:flat-implicit-nonnegative} and
\eqref{eq:flat-implicit-monotonicity}. On a countable exhaustion
the derivative bounds give a smoothly convergent diagonal
subsequence of every subsequence. Its limit must be $v$,
so $v$ is smooth and
\[
    q_j\longrightarrow v
    \qquad\text{in }C^\infty_{\mathrm{loc}}(\Omega).
\]
Passing to the limit in
\eqref{eq:flat-implicit-domain}
and \eqref{eq:flat-implicit-domain-lower}
shows that $v$ solves
\eqref{eq:flat-implicit-resolvent} and
satisfies
\[
    B+\ddbar v\geq T.
\]

We now verify maximality.
Let $V$ be any upper semicontinuous
$B$-plurisubharmonic viscosity subsolution
of \eqref{eq:flat-implicit-resolvent}
on $\Omega$.
For each $j$, the function $V$ is
bounded above on $\overline{\Omega_j}$.
Together with
\eqref{eq:flat-implicit-boundary},
this implies that a positive supremum
of $V-q_j$ would be attained at an
interior point $p$.

If $c=(V-q_j)(p)>0$, then $q_j+c$
is an upper test function for $V$ at $p$.
By \eqref{eq:implicit-upper-test} and \eqref{eq:flat-implicit-domain},
\[
    e^{(q_j(p)+c)/\delta}
    \leq
    \frac{(B+\ddbar q_j)^n}{T^n}(p)
    =
    e^{q_j(p)/\delta},
\]
a contradiction.
Thus $V\leq q_j$ on $\Omega_j$.
Letting $j\to\infty$ gives $V\leq v$.
Since $v$ is itself an admissible
subsolution, it is the maximal upper
envelope.

Taking $\ddbar$ of the logarithm of
\eqref{eq:flat-implicit-resolvent}
gives
\[
    -\Ric(B+\ddbar v)
    =\delta^{-1}\ddbar v.
\]
This proves \eqref{eq:flat-implicit-metric}.

It remains to prove invariance under
the deletion of $Z$.
Let $V$ be a viscosity subsolution of
\eqref{eq:flat-implicit-resolvent} on $\Omega^\circ$.
For $p\in Z$ we choose a polydisc $P_{2r}(p)\Subset\Omega$
on which $B=\ddbar\beta$. For $z\in P_{r/2}(p)\setminus Z$
there are distinct indices $i,l\le k$ with $z_i\ne0$.
Varying only $z_l$ over $|\zeta|\le r$ gives a disc disjoint
from $Z$. Its boundary lies in the compact set
\[
 K=\bigcup_{l=1}^k
 \{y\in\overline{P_r(p)}:|y_l|=r\}
 \subset\Omega^\circ.
\]
Since $V+\beta$ is plurisubharmonic and $|z_l|<r/2$,
the maximum principle on this disc gives
$(V+\beta)(z)\leq\sup_K(V+\beta)$.
A finite cover of $\overline{\Omega_j}\cap Z$ by these smaller
polydiscs and upper semicontinuity on the compact remainder give
\begin{equation}\label{eq:flat-implicit-deletion-upper}
    \sup_{\overline{\Omega_j}\setminus Z}V
    <\infty
\end{equation}
for every $j$.

We fix $j$ and choose $D_j>0$ sufficiently
large that
\[
    \psi_j
    =
    \log\left(
        \frac{\sum_{\alpha=1}^k|z_\alpha|^2}
             {D_j}
    \right)
    \leq0
\]
on $\Omega_j\setminus Z$.
Then $\psi_j$ is smooth and
plurisubharmonic there and tends
to $-\infty$ along $Z$.

For $\epsilon>0$, the function
\[
    V_\epsilon=V+\epsilon\psi_j
\]
is again a viscosity subsolution of
\eqref{eq:flat-implicit-resolvent}.
Indeed, if a $C^2$ function $\chi$
touches $V_\epsilon$ from above at a
point $p$, then $\chi-\epsilon\psi_j$
touches $V$ from above at $p$.
By \eqref{eq:implicit-upper-test} we have
$B+\ddbar\chi-\epsilon\ddbar\psi_j>0$ at $p$.
Adding $\epsilon\ddbar\psi_j\ge0$ increases its determinant
and $\psi_j\le0$, so
\begin{align*}
    (B+\ddbar\chi)^n(p)
    &\geq
    (B+\ddbar\chi-\epsilon\ddbar\psi_j)^n(p)\\
    &\geq
    e^{(\chi(p)-\epsilon\psi_j(p))/\delta}
        T^n(p)\\
    &\geq
    e^{\chi(p)/\delta}T^n(p).
\end{align*}

By \eqref{eq:flat-implicit-boundary}
and \eqref{eq:flat-implicit-deletion-upper},
the function $V_\epsilon-q_j$ tends
to $-\infty$ both at the outer boundary
of $\Omega_j$ and along the deleted set.
A positive supremum would therefore
be attained at an interior point of
$\Omega_j\setminus Z$.
At a positive maximum $m$, the test $q_j+m$ in
\eqref{eq:implicit-upper-test} would contradict
\eqref{eq:flat-implicit-domain} by the factor $e^{m/\delta}>1$.

It follows that
\[
    V+\epsilon\psi_j\leq q_j
    \qquad\text{on }\Omega_j\setminus Z.
\]
Letting first $\epsilon\downarrow0$
and then $j\to\infty$, we obtain
\[
    V\leq v|_{\Omega^\circ}.
\]
Conversely, $v|_{\Omega^\circ}$ is
itself an admissible subsolution on
$\Omega^\circ$.
Thus the pointwise supremum there is $v|_{\Omega^\circ}$.
It is continuous and hence equals its upper semicontinuous
regularization in \eqref{eq:implicit-envelope}.
\end{proof}

For the manifolds in Theorem~\ref{C1}, incompleteness
persists under implicit iteration. Indeed, the restriction
identity of Proposition~\ref{prop:flat-implicit-resolvent}
applies at each step. This allows arbitrary positive
time increments and also permits us to start the
iteration at a positive time of the canonical flow.

\begin{theorem}\label{X1:main}
Let $N,Z,M$ and $T$ be as in Theorem~\ref{C1}.
We fix $a\geq0$, and set
\[
    G_0=
    \begin{cases}
        T,&a=0,\\
        g_T(a),&a>0.
    \end{cases}
\]
Let $\delta_1,\ldots,\delta_\ell>0$
be arbitrary.

For $1\le k\le\ell$, the maximal implicit envelope $u_k$
of \eqref{eq:implicit-envelope} for
\begin{equation}\label{eq:variable-implicit-step}
 (G_{k-1}+\ddbar u_k)^n=e^{u_k/\delta_k}T^n
\end{equation}
exists and is smooth. Each $G_k=G_{k-1}+\ddbar u_k$ is a K\"ahler
metric on $M$ satisfying
\begin{equation}\label{eq:counterexample-implicit-chain}
    G_k+\delta_k\Ric(G_k)=G_{k-1},
    \qquad G_k\geq T.
\end{equation}
Moreover, every $G_k$ extends to a
smooth K\"ahler metric on $N$ and is
incomplete on $M$.
\end{theorem}

\begin{proof}
Let $T_N$ denote the standard flat
K\"ahler form on $N$.
If $a=0$, we set $B_0=T_N$.
If $a>0$, let
\[
    B_0=G_N(a),
\]
where $G_N(t)=T_N+\ddbar u_N(t)$ is the smooth flow from zero
potential for \eqref{eq:flat-stein-evolution} on $N$ in
Proposition~\ref{prop:flat-stein-evolution}. It dominates $T_N$.
For $a>0$, \eqref{eq:counterexample-restriction} gives
$B_0|_M=g_T(a)=G_0$. Thus in either case $B_0|_M=G_0$
and $B_0\geq T_N$.

Suppose inductively that $B_{k-1}$ is
a smooth K\"ahler form on $N$ satisfying
\[
    B_{k-1}|_M=G_{k-1},
    \qquad B_{k-1}\geq T_N.
\]
By Proposition~\ref{prop:flat-implicit-resolvent}, the maximal
implicit envelope $v_k$ on $N$ is a smooth solution of
\[
    (B_{k-1}+\ddbar v_k)^n
    =
    e^{v_k/\delta_k}T_N^n.
\]
Moreover, the metric
\[
    B_k=B_{k-1}+\ddbar v_k
\]
satisfies
\[
    B_k\geq T_N,
    \qquad
    B_k+\delta_k\Ric(B_k)=B_{k-1}.
\]

By the last assertion of
Proposition~\ref{prop:flat-implicit-resolvent}, $u_k=v_k|_M$,
so $G_k=B_k|_M$.

To compare with the cumulative scalar formulation of
\eqref{eq:v13-resolvent}, we use $\nu=T^n$, so
$\theta=\ddbar\log\nu=0$.

Writing
\[
    p_0=0,\qquad
    p_k=\sum_{i=1}^k v_i|_M,
\]
we have
\[
    B_k|_M=G_0+\ddbar p_k
\]
and
\[
    (G_0+\ddbar p_k)^n
    =
    \exp\left(
        \frac{p_k-p_{k-1}}{\delta_k}
    \right)\nu.
\]
For a fixed predecessor $p_{k-1}$,
the substitution
\[
    v=p-p_{k-1}
\]
is an order-preserving bijection
between the admissible subsolutions
of this equation and those of
\[
    (G_{k-1}+\ddbar v)^n
    =
    e^{v/\delta_k}\nu.
\]
Adding $p_{k-1}$ translates the upper tests in
\eqref{eq:implicit-upper-test} and preserves the tested form.
Thus $p_k$ is the pointwise greatest subsolution in the cumulative
formulation. For $\widehat\nu=e^f\nu$, $f\in C^\infty(M,\R)$,
let $s_0=0$, $s_k=\sum_{i=1}^k\delta_i$ and
$\widehat p_k=p_k-s_k f$. Then
\[
\begin{aligned}
 G_0+s_k\theta_{\widehat\nu}+\ddbar\widehat p_k
   &=G_0+\ddbar p_k,\\
 e^{(\widehat p_k-\widehat p_{k-1})/\delta_k}\widehat\nu
   &=e^{(p_k-p_{k-1})/\delta_k}\nu .
\end{aligned}
\]
Translation by $-s_k f$ therefore identifies the two subsolution
classes in order and leaves the metrics $G_k$ unchanged.

This proves inductively that every
$G_k$ is smooth, satisfies
\eqref{eq:counterexample-implicit-chain},
and extends to a smooth K\"ahler
metric $B_k$ on $N$.

We fix $q\in Z$ and let $e_1$ be the first coordinate vector
of $\C^n$. For sufficiently small $\epsilon>0$, the segment
$\gamma(s)=q+s e_1$, $0\leq s\leq\epsilon$, lies in $N$
and meets $Z$ only at $s=0$. For every $1\leq k\leq\ell$,
\[
    L_{G_k}(\gamma|_{(0,\epsilon]})
    =L_{B_k}(\gamma|_{[0,\epsilon]})<\infty
\]
by smoothness of $B_k$ on $N$. Since $\gamma(s)\to q\notin M$
as $s\downarrow0$, each $G_k$ is incomplete.
\end{proof}

\subsection{Regularization by holomorphic maps into negatively curved manifolds}

Under the exhaustion hypotheses of Lemma~\ref{lem:closed-comparison},
holomorphic maps to negatively curved targets give lower
bounds for the approximating metrics. When the differentials
jointly detect every nonzero tangent vector, these bounds
give the inverse trace estimate of Lemma~\ref{lem:local-ellipticity}.

\begin{theorem}\label{thm:v17-car-stein}
Let $M$ be a connected Stein manifold
such that the differentials of bounded
holomorphic functions span $T_x^{*\,1,0}M$
at every $x\in M$.

Then $M$ admits a smooth positive volume
form satisfying
\eqref{eq:intro-density-condition}.
For every positive closed $(1,1)$-current
$T$ with vanishing Lelong numbers,
the evolution $g_T(t)$ is a smooth solution of
\eqref{eq:main-flow} for $t>0$ with weak initial current $T$.

Moreover, if $f:M\to(N,b)$ is a
holomorphic map into a K\"ahler manifold
whose holomorphic sectional curvature
satisfies $H_b\leq-\kappa<0$, and
$\operatorname{rank}df\leq r$ for
some positive integer $r$, then
\begin{equation}\label{eq:v17-sharp-map-main}
    g_T(t)\geq
       \frac{\kappa(r+1)}{2r}\,t f^*b,
    \qquad t>0.
\end{equation}

More generally, the assertions concerning
smooth existence and the estimate
\eqref{eq:v17-sharp-map-main} hold
under \eqref{eq:intro-density-condition}
and either condition
\ref{cond:intro-exhaustion} or
\ref{cond:intro-proper-map}, provided
that for every $x\in M$ there exist
finitely many holomorphic maps
\[
    f_i:M\longrightarrow(N_i,b_i),
    \qquad 1\leq i\leq m,
\]
such that each $b_i$ has holomorphic
sectional curvature bounded above by
a negative constant and
\[
    \sum_{i=1}^m f_i^*b_i>0
\]
at $x$.

In either case, the evolution
from zero is given by $g_0(t)=t\eta_*$,
where $\eta_*$ is a smooth K\"ahler--Einstein
metric satisfying $\Ric(\eta_*)=-\eta_*$.
Furthermore,
\[
    t^{-1}g_T(t)\longrightarrow\eta_*
       \quad\text{in }C^\infty_{\rm loc}(M)
       \quad(t\to\infty).
\]
\end{theorem}

\begin{proof}
We first show that the hypotheses in
the Stein case imply the more general
hypotheses of the theorem.

We fix $x\in M$. By assumption, there
exist bounded holomorphic functions
$f_1,\ldots,f_n$ whose differentials
at $x$ are linearly independent.
After multiplication by suitable
positive constants, we may assume
that each $f_i$ takes values in $\D$.

The holomorphic map
\[
    f=(f_1,\ldots,f_n):M\to\D^n
\]
then has maximal rank at $x$.
Consequently, the Carath\'eodory
pseudovolume $\mathcal C_M$ is
strictly positive at every point.
Proposition~\ref{prop:v17-volumes}
therefore gives a smooth positive
volume form satisfying
\eqref{eq:intro-density-condition}.

Since $M$ is Stein, condition~\ref{cond:intro-exhaustion}
holds by the \hyperlink{krf-stein-exhaustion}{regular sublevel
set construction} in Subsection~\ref{sec:stein-exhaustion-criterion}.

Let $b_{\D}$ be the normalized
complete K\"ahler--Einstein metric
on $\D$, whose holomorphic sectional
curvature is $-1$.
The independence of the differentials
of the functions $f_i$ gives
\[
    \sum_{i=1}^n f_i^*b_{\D}>0
\]
at $x$.
Thus it suffices to prove the theorem
under its more general hypotheses.
Let $g_j(t)$ be the complete solutions of \eqref{eq:main-flow}
on the domains $D_j$ constructed in Lemma~\ref{lem:closed-comparison}.
For a holomorphic map $f:M\to(N,b)$ satisfying the curvature
and rank hypotheses of the theorem, we set
\[
    H_j=\tr_{g_j}(f|_{D_j})^*b,\qquad
    c_r=\frac{\kappa(r+1)}{2r}.
\]
In the case $A=0$ of Proposition~\ref{prop:weighted-schwarz},
we take $r_0=r$, $\phi=0$ and $c=c_r$.
Since $\Lambda_r(-\kappa)=-c_r$,
\eqref{eq:weighted-schwarz-condition} holds with equality for
the constant curvature bound $-\kappa$.
Thus \eqref{eq:trace} and \eqref{eq:weighted-schwarz-tensor} give
\begin{equation}\label{eq:map-comparison-approximants}
    H_j(t)\leq\frac{1}{c_rt},
    \qquad
    g_j(t)\geq c_rt f^*b.
\end{equation}

Let $x\in M$, and let $f_i:M\to(N_i,b_i)$,
$1\leq i\leq m$, be the maps in the hypotheses of the theorem.
Let $c_i>0$ denote
constants in
\eqref{eq:map-comparison-approximants}.
On a sufficiently small neighborhood
of $x$, there exist a smooth positive
Hermitian form $b_0$ and a constant
$d>0$ such that
\[
    \sum_{i=1}^m c_if_i^*b_i
       \geq db_0.
\]
Adding the inequalities
$g_j(t)\geq c_it f_i^*b_i$
gives
\[
    mg_j(t)\geq dtb_0,
\]
and hence
\[
    \tr_{g_j(t)}b_0\leq\frac{nm}{dt}.
\]

By a finite covering, for every
$E\Subset M$ and every fixed smooth
positive Hermitian form $b_0$ on a
neighborhood of $\overline E$,
there exists $C_E>0$ such that
\[
    \tr_{g_j(t)}b_0\leq\frac{C_E}{t}
\]
on $E$, for all sufficiently large
$j$.

This verifies \textup{(iii)} of
Lemma~\ref{lem:local-ellipticity}. By
Lemma~\ref{lem:closed-comparison}, $g_T(t)$ is
smooth and strictly positive for $t>0$, and
\[
   g_j\longrightarrow g_T
   \quad\text{in }C^\infty_{\rm loc}((0,\infty)\times M).
\]
The weak initial limit is $T$ by
Theorem~\ref{v5:thm:perron}.

Passing to the limit in
\eqref{eq:map-comparison-approximants}
gives
\eqref{eq:v17-sharp-map-main}.

\medskip
\noindent
\emph{Normalized convergence.}
For $0<\lambda\leq1$ we represent $\lambda T$ by
$(\lambda\alpha,\lambda\psi)$.
We fix $E\Subset M$ and $[a,S]\Subset(0,\infty)$.
By \eqref{eq:intro-density-condition}, zero is a subsolution
of \eqref{eq:stationary}. Applying
\eqref{eq:stationary-lower-barrier} to $\lambda T$ and
using \eqref{eq:scaled-stationary-upper} gives
\[
    \lambda\psi\leq V_{\lambda T}(t)
    \leq C_{E,S}
    \qquad\text{on }[a,S]\times E,
\]
where $C_{E,S}>0$ is independent of $\lambda$.
In particular, the functions $V_{\lambda T}$ are
uniformly bounded in $L^1(E)$ on $[a,S]$.

By concavity of $V_{\lambda T}$ in
Proposition~\ref{v5:prop:perron-concavity}, its value
$\lambda\psi$ at zero and \eqref{eq:stationary-secant-bound}
with stationary subsolution zero,
\[
\begin{aligned}
    0\leq F_{\lambda T}(t)
    &\leq\frac{V_{\lambda T}(t)-\lambda\psi}{t}\\
    &\leq\frac{C_{E,S}+\psi^-}{a}
\end{aligned}
\]
almost everywhere on $E$, for $a\leq t\leq S$.
Thus, by \eqref{eq:zero-lelong-integrability},
for every $1\leq p<\infty$,
\[
    \sup_{\substack{0<\lambda\leq1\\a\leq t\leq S}}
    \int_E e^{pF_{\lambda T}(t)}\,\nu
    \leq
    e^{pC_{E,S}/a}
    \int_E e^{p\psi^-/a}\,\nu
    <\infty.
\]
On each member of a fixed finite cover of $\overline E$,
summing \eqref{eq:v17-sharp-map-main} for the chosen maps
gives $mg_{\lambda T}(t)\ge dtb_0$ with the same $m,d$
for all $\lambda$. Hence $\tr_{g_{\lambda T}(t)}b_0\le C_E/t$.
Let $\lambda_j\in(0,1]$ with $\lambda_j\to0$.
Then $\lambda_j\alpha\to0$ in $C^\infty_{\rm loc}(M)$,
and Proposition~\ref{v5:prop:perron-concavity} gives
$F_{\lambda_j T}\geq0$ and $\partial_tF_{\lambda_j T}\leq0$.
The bounds for $V_{\lambda_j T}$, $e^{F_{\lambda_j T}}$
and $\tr_{g_{\lambda_j T}}b_0$ verify
\textup{(i)--(iii)} of Lemma~\ref{lem:local-ellipticity}.
For every $s>0$, \eqref{eq:vanishing-current-limit} and
\eqref{eq:canonical-zero-stationary} give
\[
    U_{\lambda_j T}(s)\longrightarrow
    I(s)+s\varphi_*=U_0^\infty(s)
    \quad\text{in }L^1_{\rm loc}(M).
\]
Lemma~\ref{lem:local-ellipticity} therefore gives
\[
    g_{\lambda_j T}\longrightarrow g_0
    \quad\text{in }C^\infty_{\rm loc}((0,\infty)\times M).
\]
Applying the first part of the proof to the zero current,
we obtain a smooth strictly positive $g_0(s)$ for $s>0$.
Thus Theorem~\ref{thm:v14-stationary} gives
$g_0(s)=s\eta_*$ with $\eta_*=\theta+\ddbar\varphi_*$
and $\Ric(\eta_*)=-\eta_*$. Since $(\lambda_j)$ was arbitrary,
\eqref{eq:canonical-scaling} yields
\[
    t^{-1}g_T(t)=g_{T/t}(1)\longrightarrow\eta_*
    \quad\text{in }C^\infty_{\rm loc}(M)
    \qquad(t\to\infty).
\]
\end{proof}

\begin{proof}[Proof of Theorem~\ref{thm:intro-car-stein}]
For $v\in T_xM$, \eqref{eq:intro-car-metric} gives
$F_C(x;v)=0$ precisely when $df_x(v)=0$ for every
bounded holomorphic function $f$ on $M$, since
a nonzero constant multiple of each such function takes
values in $\D$. Nondegeneracy is therefore equivalent
to the differentials spanning $T_x^{*\,1,0}M$.
Theorem~\ref{thm:v17-car-stein} gives existence and
convergence. Applying \eqref{eq:v17-sharp-map-main}
with $(N,b)=(\D,b_\D)$ and $r=\kappa=1$ gives
\[
    |v|^2_{(g_T(t))_\R}\geq t|df_x(v)|^2_{(b_\D)_\R}
    \qquad(f\in\OO(M,\D)).
\]
Taking the supremum over $f$ gives the asserted bound.
\end{proof}

In Section~\ref{sec:asymptotics} we use
\eqref{eq:canonical-reference-trace} and
\eqref{eq:v17-sharp-map-main} to study stability as the
initial current varies. Section~\ref{sec:general-length}
treats completeness of the resulting flows.

\section{Stability and Long-Time Behavior}\label{sec:asymptotics}

\subsection{Smooth stability}

We fix $\varphi\in\mathcal A_\nu$ and a smooth closed real
$(1,1)$-form $\alpha$. For $\psi_j,\psi\in\PSH(M,\alpha)$
with $\psi_j\to\psi$ in $L^1_{\rm loc}(M)$, the corresponding
maximal potentials satisfy \eqref{eq:stability-upper-limit}.
If $\psi_j\geq\psi$ on $M$ for every $j$,
Proposition~\ref{v6:prop:weak-stability} gives convergence
at each positive time. Under this order assumption, if
the Lelong numbers of all the initial currents vanish,
\eqref{v7:eq:perron-stability} also gives convergence of
the time derivatives of the normalized potentials and of
the normalized volume densities.

We now allow the forms $\alpha_j$ to vary. Under the
geometric hypotheses below, we prove smooth convergence
on compact subsets along a subsequence and give sufficient
conditions for convergence of the entire sequence.

\begin{proposition}\label{v5:prop:stability}
Suppose that either \eqref{eq:intro-reference-geometry} or
the hypotheses of Theorem~\ref{thm:v17-car-stein} hold.
Let $\nu$ be a smooth positive volume form satisfying
\eqref{eq:intro-density-condition}, chosen as in
\eqref{eq:intro-reference-geometry} in the first case.
Let
\[
    T_m=\alpha_m+\ddbar\psi_m,\qquad
    T=\alpha+\ddbar\psi
\]
be positive closed $(1,1)$-currents with vanishing Lelong
numbers, and suppose that
\[
    \alpha_m\longrightarrow\alpha
    \quad\text{in }C^\infty_{\rm loc}(M),\qquad
    \psi_m\longrightarrow\psi
    \quad\text{in }L^1_{\rm loc}(M).
\]
Let $U_m$ and $U$ be the maximal potentials for
\eqref{eq:intro-scalar} in these representatives.
Then every subsequence of $(U_m)$ admits a further
subsequence converging in
$C^\infty_{\rm loc}((0,\infty)\times M)$.
For every such limit $\widetilde U$, the form
$\alpha+t\theta+\ddbar\widetilde U(t)$ is a smooth
K\"ahler metric solving \eqref{eq:main-flow}, and
\[
    \psi+I(t)\leq\widetilde U(t)\leq U(t),\qquad
    \widetilde U(t)\longrightarrow\psi
    \quad\text{in }L^p_{\rm loc}(M)
    \quad(t\downarrow0)
\]
for every $1\leq p<\infty$.

If, in addition, $\alpha_m\geq\alpha$ and $\psi_m\geq\psi$
on $M$ for every $m$, then
\[
    U_m\longrightarrow U,\qquad
    g_{T_m}\longrightarrow g_T
    \quad\text{in }C^\infty_{\rm loc}((0,\infty)\times M).
\]
\end{proposition}

\begin{proof}
By Theorem~\ref{thm:v13-general} or the proof of
Theorem~\ref{thm:v17-car-stein}
(Lemmas~\ref{lem:closed-comparison} and \ref{lem:local-ellipticity}),
the potentials $U_m,U$ are smooth for $t>0$. By
\eqref{v6:eq:measure} they solve \eqref{eq:intro-scalar}
there. We write $V_m=U_m-I$ and $F_m=\partial_tV_m$.

On a ball $B_0$ compactly contained in a coordinate chart,
$\alpha_m\to\alpha$ smoothly on the closure. We may therefore
choose $A(z)=C|z|^2$ with $\ddbar A\ge\alpha_m$ for all $m$
and $\ddbar A\ge\alpha$. Then $u_m=\psi_m+A$ and $u=\psi+A$
are plurisubharmonic and $u_m\to u$ in $L^1_{\rm loc}$.
Writing $\nu=e^{b_\nu}dV_{\rm E}$, we have
\[
 \ddbar(U_m+A+tb_\nu)=g_{T_m}(t)+\ddbar A-\alpha_m
 \ge g_{T_m}(t).
\]
Thus $U_m+A+tb_\nu$ is a subsolution of
\eqref{eq:local-measure-equation} with $\mu=dV_{\rm E}$ by
\eqref{eq:scalar-test-change} and determinant monotonicity.
Its upper initial trace is bounded by $u_m$.
On each ball $B\Subset B_0$, Lemma~\ref{v5:lem:local-compare}
applied as in the proof of \eqref{eq:general-ball-upper} gives
\begin{equation}\label{eq:stability-ball-bound}
 V_m(t)+A+tb_\nu\le tb_B+\sup_{\overline B}u_m
 \qquad\text{on }B,
\end{equation}
where $b_B$ is given by \eqref{eq:affine-ball-metric}.
By \eqref{eq:hartogs-upper} and compactness of $\overline B$,
$\limsup_m\sup_{\overline B}u_m\le\sup_{\overline B}u$.
Covering $\overline E$ by finitely many balls $B'\Subset B$
gives a uniform upper bound for $V_m$ on $(0,S]\times E$
for every $E\Subset M$ and $S<\infty$.

By \eqref{eq:intro-density-condition}, zero is a subsolution
of \eqref{eq:stationary}. Hence \eqref{eq:stationary-lower-barrier}
gives $V_m\ge\psi_m$. Together with the uniform upper bound and
$\psi_m\to\psi$ in $L^1_{\rm loc}(M)$, this gives
Lemma~\ref{lem:local-ellipticity}\textup{(i)}.
By Proposition~\ref{v5:prop:perron-concavity},
$F_m\ge0$ and $\partial_tF_m\le0$. At each $x$ with
$\psi_m(x)>-\infty$, we have $V_m(0+,x)=\psi_m(x)$ by
Lemma~\ref{lem:general-envelope}. For $0<a\le t\le S$
and such $x\in E$, concavity gives
\begin{equation}\label{eq:stability-derivative-bound}
 F_m(t,x)\le\frac{V_m(t,x)-\psi_m(x)}{t}
 \le C_{E,a,S}+\frac{\psi_m^-(x)}a .
\end{equation}
Let $K\subset B_0$ be compact. Since $u=\psi+A$ has vanishing Lelong
numbers, \eqref{eq:zero-lelong-integrability} gives
\[
 c_K(u):=\sup\{c\ge0:e^{-2cu}\text{ is integrable on a
 neighborhood of }K\}=+\infty.
\]
For every $q>0$, \cite[Definition~0.1 and Main Theorem~0.2(2)]{DemaillyKollar2001}
with $c=q/2$ gives $e^{-qu_m}\to e^{-qu}$ in $L^1$ on a
neighborhood of $K$. Multiplication by $e^{qA}$ and a finite
covering of $\overline E$ give
\[
 e^{-q\psi_m}\longrightarrow e^{-q\psi}
 \quad\text{in }L^1(E,\nu).
\]
Each term is integrable by \eqref{eq:zero-lelong-integrability}.
For $1\le p<\infty$, \eqref{eq:stability-derivative-bound} gives
\[
 e^{pF_m(t,x)}\le e^{pC_{E,a,S}}
 \bigl(1+e^{-(p/a)\psi_m(x)}\bigr)
\]
for $a\le t\le S$ and almost every $x\in E$. Taking $q=p/a$
proves Lemma~\ref{lem:local-ellipticity}\textup{(ii)}.

Under \eqref{eq:intro-reference-geometry},
\eqref{eq:canonical-reference-trace} gives
$\tr_{g_{T_m}(t)}h\le C_{E,a,S}e^{A_EF_m(t)}$
with constants independent of $m$.
Under the hypotheses of Theorem~\ref{thm:v17-car-stein},
let $b$ be a smooth positive Hermitian form near $\overline E$.
At each point of $\overline E$ we choose maps
$f_i\colon M\to(N_i,b_i)$, $1\le i\le N$, as in that theorem,
using disc-valued maps in the Stein case. If $H_{b_i}\le-\kappa_i<0$,
we may take $r=n$ in \eqref{eq:v17-sharp-map-main}. On a
neighborhood of the point we then have
\[
 N g_{T_m}(t)\ge t\sum_{i=1}^N
 \frac{\kappa_i(n+1)}{2n}f_i^*b_i\ge dtb
\]
for some $d>0$ independent of $m$. Thus
$\tr_{g_{T_m}(t)}b\le nN/(dt)$ there.
A finite covering of $\overline E$ gives the bound in
Lemma~\ref{lem:local-ellipticity}\textup{(iii)}.
Applying Lemma~\ref{lem:local-ellipticity} on an
exhaustion of $M$ gives the asserted subsequences
and the strict positivity of each limiting metric.

Let $\widetilde U$ be a subsequential limit. Strict positivity
of the limiting metric permits passage to the limit in
\eqref{eq:intro-scalar}. Applying $\ddbar$ and using
\eqref{eq:ricci-density} gives \eqref{eq:main-flow}.
By \eqref{eq:stability-ball-bound} and \eqref{eq:hartogs-upper},
\[
 \widetilde U(t)+A+tb_\nu\le I(t)+tb_B+\sup_{\overline B}u.
\]
For a ball $B$ centered at $x$ this yields
\[
 \limsup_{\substack{t\downarrow0\\y\to x}}\widetilde U(t,y)
 \le \sup_{\overline B}u-A(x).
\]
Shrinking $B$ with $A$ fixed gives \eqref{eq:intro-upper-trace}
by upper semicontinuity of $u$, even if $u(x)=-\infty$.
Hence $\widetilde U\le U$ by Theorem~\ref{v5:thm:perron}.

At fixed $t>0$, passing to the local $L^1$ limit in
$U_m(t)\ge\psi_m+I(t)$ gives $\widetilde U(t)\ge\psi+I(t)$
almost everywhere and hence everywhere by \eqref{eq:qpsh-ball-values}.
For $1\le p<\infty$ we conclude that
\[
 \|\widetilde U(t)-\psi\|_{L^p(E,\nu)}
 \le \|U(t)-\psi\|_{L^p(E,\nu)}+|I(t)|\nu(E)^{1/p}
 \longrightarrow0\qquad(t\downarrow0)
\]
by Theorem~\ref{v5:thm:perron}.

If $\alpha_m\ge\alpha$ and $\psi_m\ge\psi$, then
\[
 \alpha_m+t\theta+\ddbar U\ge\alpha+t\theta+\ddbar U>0.
\]
Thus $U$ is a subsolution of \eqref{eq:intro-scalar} with
background $\alpha_m+t\theta$ by determinant monotonicity,
and its upper initial trace is at most $\psi_m$ by
\eqref{eq:intro-upper-trace}. Theorem~\ref{v5:thm:perron}
gives $U\leq U_m$. Hence every subsequential limit
$\widetilde U$ satisfies $U\leq\widetilde U\leq U$.
Since every subsequence admits a further subsequence
converging to $U$, we have
\[
    U_m\longrightarrow U,\qquad
    g_{T_m}=\alpha_m+t\theta+\ddbar U_m
    \longrightarrow\alpha+t\theta+\ddbar U=g_T
    \quad\text{in }C^\infty_{\rm loc}((0,\infty)\times M).
\]
\end{proof}

\subsection{Normalized convergence}

Under \eqref{eq:intro-reference-geometry}, we strengthen the weak
normalized convergence established in
Theorem~\ref{thm:v14-weak-transfer} to smooth convergence
on compact subsets.

\begin{proof}[Proof of Theorem~\ref{thm:intro-convergence}]
By Theorem~\ref{thm:v13-general}, $g_0(t)$ is smooth and
strictly positive. Theorem~\ref{thm:v14-stationary} and
\eqref{eq:canonical-zero-stationary} therefore give
\[
 g_0(t)=t\eta_*,\qquad \eta_*=\theta+\ddbar\varphi_*,
 \qquad \Ric(\eta_*)=-\eta_*.
\]
For every K\"ahler metric $\widetilde\eta$ with
$\Ric(\widetilde\eta)=-\widetilde\eta$, the same theorem gives
$\widetilde\eta^n\le e^{\varphi_*}\nu=\eta_*^n$.
Two such metrics with pointwise maximal volume have the
same volume form, hence the same Ricci form, and so coincide.

For $T=\alpha+\ddbar\psi$ with vanishing Lelong numbers,
we represent $\lambda T$ by $(\lambda\alpha,\lambda\psi)$.
As $\lambda\downarrow0$, the two entries converge to zero in
$C^\infty_{\rm loc}(M)$ and $L^1_{\rm loc}(M)$, respectively.
By Proposition~\ref{v5:prop:stability}, every sequence
$\lambda_j\to0^+$ has a subsequence along which $U_{\lambda_jT}$
converges smoothly on compact subsets of $(0,\infty)\times M$.
For each $s>0$, \eqref{eq:vanishing-current-limit} gives
\[
 U_{\lambda T}(s)-I(s)\longrightarrow s\varphi_*
 \quad\text{in }L^1_{\rm loc}(M).
\]
Thus every smooth limit equals $U_0$ by
\eqref{eq:canonical-zero-stationary}. Consequently,
\[
    U_{\lambda T}\longrightarrow U_0,\qquad
    g_{\lambda T}(s)\longrightarrow s\eta_*
    \quad\text{in }C^\infty_{\rm loc}((0,\infty)\times M).
\]
The scaling identity \eqref{eq:canonical-scaling} gives
\[
    t^{-1}g_T(t)=g_{T/t}(1)\longrightarrow g_0(1)=\eta_*
    \quad\text{in }C^\infty_{\rm loc}(M).
\]

If $\eta$ is a complete K\"ahler metric with
$\Ric(\eta)=-\eta$, then $t\eta$ solves
\eqref{eq:main-flow}, is instantaneously complete and
has weak initial current zero. Hence $t\eta=g_0(t)$ by
Theorem~\ref{v5:thm:perron}, so $\eta=\eta_*$.
In particular, $h=\eta$ and $\nu=\eta^n$ satisfy
\eqref{eq:intro-reference-geometry}, and
Theorem~\ref{thm:v13-general} gives smoothness and strict
positivity of $g_T(t)$ for all $t>0$. Taking the top exterior power of
$t^{-1}g_T(t)$ gives
\[
 \frac{g_T(t)^n}{t^n\eta^n}\longrightarrow1
 \quad\text{locally uniformly and in }L^p_{\rm loc}(M,\eta^n)
 \quad(1\le p<\infty).
\]
\end{proof}

For a bounded perturbation of a multiple of $\eta_*$ we
obtain a global rate of convergence for the volume densities.

\begin{proposition}\label{prop:bounded-density-rate}
Suppose that the pointwise greatest element $\varphi_*$
of $\mathcal A_\nu$ is smooth and $\eta_*=\theta+\ddbar\varphi_*>0$.
By Theorem~\ref{thm:v14-stationary}, $\Ric(\eta_*)=-\eta_*$
and $g_0(t)=t\eta_*$. Let
\[
 T=\ell\eta_*+\ddbar\psi,\qquad \ell\ge0,\qquad
 \psi\in\PSH(M,\ell\eta_*)\ \text{bounded}.
\]
Let $U$ be the maximal potential for \eqref{eq:intro-scalar}
with data $(\ell\eta_*,\psi)$ and reference volume $\eta_*^n$.
We write $V=U-I$. For each $t>0$ the derivative
$F_T(t,x)=\partial_tV(t,x)$ exists for almost every $x$
by Theorem~\ref{v6:thm:measure}.
For every $0<s<t$, we have
\[
    0\leq F_T(t)\leq
    \frac{n\int_s^t\log(1+\ell/r)\,dr+
          \operatorname{osc}_M\psi}{t-s}
\]
almost everywhere on $M$, where
$\operatorname{osc}_M\psi=\sup_M\psi-\inf_M\psi$.
For $t>0$ let $\rho_t$ denote the Radon--Nikodym derivative
of $\langle g_T(t)^n\rangle$ with respect to $t^n\eta_*^n$.
Then
\begin{equation}\label{eq:normalized-density-rate}
 0\le\log\rho_t\le
 \frac{2}{t}\bigl(n\ell\log2+\operatorname{osc}_M\psi\bigr)
 \qquad\text{almost everywhere on }M.
\end{equation}
In particular, $\|\rho_t-1\|_{L^\infty(M,\eta_*^n)}=O(t^{-1})$
as $t\to\infty$. On every open set where $g_T(t)$ is smooth
and strictly positive, \eqref{eq:normalized-density-rate}
holds pointwise for $\rho_t=g_T(t)^n/(t^n\eta_*^n)$.
\end{proposition}

\begin{proof}
By \eqref{eq:stationary-maximal}, $\eta_*^n=e^{\varphi_*}\nu$.
With $\gamma=\varphi_*$ in \eqref{eq:scalar-gauge-change},
the greatest stationary weight becomes zero. Thus
\eqref{eq:canonical-zero-stationary} gives $U_0=I$ for the
reference volume $\eta_*^n$. We set
\[
 I_\ell(t)=I(t+\ell)-I(\ell).
\]
For $\ell>0$, \eqref{eq:canonical-semigroup} at time $\ell$
gives $I(t+\ell)$ as the maximal potential for
\eqref{eq:intro-scalar} with data $(\ell\eta_*,I(\ell))$.
By \eqref{eq:scalar-gauge-change}, $I_\ell$ is therefore the
maximal potential for $(\ell\eta_*,0)$. This also holds for
$\ell=0$ since $I(0)=0$.

By \eqref{eq:intro-upper-trace}, increasing the initial
potential enlarges the admissible class. Comparison with
the constant initial values $\inf_M\psi$ and $\sup_M\psi$
and another application of \eqref{eq:scalar-gauge-change} give
\begin{equation}\label{eq:bounded-psi-scalar}
    I_\ell(t)+\inf_M\psi\leq U(t)
    \leq I_\ell(t)+\sup_M\psi.
\end{equation}
Since $\psi$ is bounded, $T$ has vanishing Lelong numbers.
By \eqref{v6:eq:measure}, $\rho_t=e^{F_T(t)}$ almost everywhere.
Proposition~\ref{v5:prop:perron-concavity} with stationary
weight zero gives monotonicity and concavity of $V$ in time.
Using \eqref{eq:bounded-psi-scalar}, we obtain
\[
\begin{aligned}
    0\leq F_T(t)
    &\leq\frac{V(t)-V(s)}{t-s}\\
    &\leq\frac{I_\ell(t)-I(t)-I_\ell(s)+I(s)
              +\operatorname{osc}_M\psi}{t-s}\\
    &=\frac{n\int_s^t\log(1+\ell/r)\,dr
              +\operatorname{osc}_M\psi}{t-s}
\end{aligned}
\]
almost everywhere on $M$.

Taking $s=t/2$ and using $\log(1+\ell/r)\le\ell/r$
gives \eqref{eq:normalized-density-rate}. Thus
\[
 \|\rho_t-1\|_{L^\infty(M,\eta_*^n)}
 \le \exp\!\left(\frac{2(n\ell\log2+\operatorname{osc}_M\psi)}{t}\right)-1
 =O(t^{-1}).
\]
Where $g_T(t)$ is smooth and strictly positive, the continuous
density $g_T(t)^n/(t^n\eta_*^n)$ satisfies the same bounds
everywhere on that open set.
\end{proof}

\begin{remark}
In dimension one the volume ratio determines the metric.
For $n\geq2$, eigenvalues $L,L^{-1},1,\ldots,1$ have
product one for every $L>0$. To obtain a rate for the
metrics we use the potential bound
\eqref{eq:bounded-psi-scalar} and interior regularity.
\end{remark}

\begin{corollary}\label{cor:bounded-geometry-tensor-rate}
Under the hypotheses of Proposition~\ref{prop:bounded-density-rate},
for every $E\Subset M$ and every integer $k\geq0$, the metrics $g_T(t)$ are smooth near $\overline E$ for all sufficiently
large $t$ and satisfy
\[
    \sup_E|(\nabla^{\eta_*})^k
        (t^{-1}g_T(t)-\eta_*)|_{\eta_*}
    \leq\frac{C_{E,k}}{t}.
\]
If $\eta_*$ admits holomorphic coordinate charts of fixed
radius, centered at every point of $M$, in which its
coefficients are uniformly equivalent to the Euclidean
metric and have uniformly bounded derivatives of every
order, then the estimates hold uniformly on $M$, with
constants $C_k$ for every $k\geq0$.
\end{corollary}

\begin{proof}
By \eqref{eq:scalar-gauge-change} we may subtract $\inf_M\psi$
from $\psi$. For $0<\lambda\le1$ we use the representative
$(\lambda\ell\eta_*,\lambda\psi)$ of $\lambda T$ and the
volume $\eta_*^n$. We set
\[
 B_\lambda(s)=(s+\lambda\ell)\eta_*,
 \qquad u_\lambda(s)=U_{\lambda T}(s)-I_{\lambda\ell}(s).
\]
By \eqref{eq:bounded-psi-scalar},
\begin{equation}\label{eq:rate-potential-size}
 0\le u_\lambda\le\lambda\operatorname{osc}_M\psi.
\end{equation}

Let $K\Subset M$ be compact. By Corollary~\ref{v6:cor:perron-smooth}%
\textup{(ii)} applied to $T$, there is $t_K>0$ such that
$g_T(t)$ is smooth and strictly positive near $K$ for $t>t_K$.
In the proof of Corollary~\ref{v6:cor:perron-smooth}%
\textup{(ii)}, we work in local coordinates with
$\ddbar a_0=\ell\eta_*$. For the volume form $\eta_*^n$
we have $\varphi_*=0$. On each fixed cylinder in the
variables $(\log t,x)$ to which Lemma~\ref{lem:wang} applies,
a subsequence of the functions $u_j$ in that proof converges
smoothly on smaller cylinders to
\[
    \frac{V_T(t,x)+a_0(x)}{t}.
\]
After increasing $t_K$ if necessary, these smaller cylinders
cover $(t_K,\infty)\times K$. Hence $U_T=V_T+I$ is smooth
near each point of this set.
For $1/(2\lambda)>t_K$ and $1/2\le s\le3/2$,
\eqref{eq:canonical-scaling} gives
\[
 V_{\lambda T}(s)=\lambda V_T(s/\lambda),\qquad
 G_\lambda(s):=g_{\lambda T}(s)=\lambda g_T(s/\lambda)
 =B_\lambda(s)+\ddbar u_\lambda(s).
\]
Thus \eqref{v6:eq:measure} holds with smooth densities near
$K$ on this interval. Since $I'_{\lambda\ell}(s)=n\log(s+\lambda\ell)$,
\begin{equation}\label{eq:rate-potential-equation}
 \partial_su_\lambda
 =\log\frac{G_\lambda^n}{\eta_*^n}-n\log(s+\lambda\ell)
 =\log\frac{G_\lambda^n}{B_\lambda^n}.
\end{equation}

For each $j\ge0$, Corollary~\ref{v6:cor:perron-smooth}%
\textup{(ii)} gives
\[
 \sup_{1/2\le s\le3/2}
 \|G_\lambda(s)-s\eta_*\|_{C^j(K)}
 \le\frac32\sup_{t\ge1/(2\lambda)}
 \|t^{-1}g_T(t)-\eta_*\|_{C^j(K)}
 \longrightarrow0\qquad(\lambda\downarrow0).
\]
Here the norms involve only spatial derivatives in a finite
covering of $K$ by coordinate charts. In particular $G_\lambda$
and $B_\lambda$ are uniformly equivalent to $\eta_*$ on
$[1/2,3/2]\times K$. Repeated differentiation of
$\partial_sG_\lambda=-\Ric(G_\lambda)$ in \eqref{eq:main-flow}
gives uniform bounds for all mixed derivatives there.

We choose $K$ with $\overline E\subset\operatorname{int}K$.
For coordinate cylinders
$Q'\Subset Q\Subset(1/2,3/2)\times\operatorname{int}K$,
\eqref{eq:potential-difference-estimate} applied to
\eqref{eq:rate-potential-equation} with the pair
$(B_\lambda,G_\lambda)$ gives, by \eqref{eq:rate-potential-size},
\[
 \|u_\lambda\|_{C^{k+2}(Q')}
 \le C_{Q',Q,k}\|u_\lambda\|_{L^\infty(Q)}
 \le C_{Q',Q,k}\lambda\operatorname{osc}_M\psi .
\]
A finite covering of $\{1\}\times\overline E$ by such $Q'$
and the smoothness of $\eta_*$ give
\[
 \sup_E|(\nabla^{\eta_*})^k\ddbar u_\lambda(1)|_{\eta_*}
 \le C_{E,k}\lambda\operatorname{osc}_M\psi .
\]
Finally, by \eqref{eq:canonical-scaling},
\[
    t^{-1}g_T(t)=g_{T/t}(1)
        =(1+\ell/t)\eta_*+\ddbar u_{1/t}(1).
\]
The term $(\ell/t)\eta_*$ has norm $O(t^{-1})$ and
all its positive-order covariant derivatives vanish.
This gives the asserted local estimates.

For the global estimate, let $\Phi_x:B_{r_0}(0)\to M$
be the charts in the statement, with $\Phi_x(0)=x$ and
$\Phi_x^*\eta_*\ge c\,g_{\rm Euc}$ for fixed $c,r_0>0$.
Every curve from $x$ leaving $\Phi_x(B_{r_0/2}(0))$ has
length at least $\sqrt c\,r_0/2$. Thus a Cauchy sequence
has a tail in the compact set
$\Phi_x(\overline{B_{r_0/2}(0)})$ for $x$ a sufficiently
late term. Hence $\eta_*$ is complete.

With $h=\eta_*$ and $\nu=\eta_*^n$,
\eqref{eq:intro-reference-geometry} holds. By
Theorem~\ref{thm:v13-general} and \eqref{v6:eq:measure},
$u_\lambda$ solves \eqref{eq:rate-potential-equation}
smoothly on $(0,\infty)\times M$ for every $0<\lambda\le1$.
In each chart we use the same cylinders
\[
 (1,0)\in Q'\Subset Q\Subset Q_0
 =(1/2,3/2)\times B_{r_0/2}(0).
\]
We apply Lemma~\ref{lem:wang} on $Q_0$ with
$B=B_\lambda$, $\mu=B_\lambda^n$, $\kappa=0$ and $u_*=0$,
writing the forms in the chart. On $\overline{Q_0}$,
$mI_n\le B_\lambda\le M_0I_n$ and all derivatives of
$B_\lambda$ are bounded independently of $x,\lambda$.
Indeed, $1/2\le s+\lambda\ell\le3/2+\ell$.
For $\|X\|_{\rm op}\le m$ we have
$\|\mathcal H(X)\|_{\rm op}\le\|X\|_{\rm op}/2$
since $\iota(\mathcal H(X))=(X+J^TXJ)/4$
and $J$ is orthogonal. Hence
\[
 \tfrac12 B_\lambda\le B_\lambda+\mathcal H(X)
 \le\tfrac32 B_\lambda,\qquad
 \frac{\det(B_\lambda+\mathcal H(X))}{\det B_\lambda}\ge2^{-n}.
\]
Thus the proof of Lemma~\ref{lem:wang} applies with
$\rho=m/2$ and $d_*=2^{-n-1}$ in every chart. By
\eqref{eq:rate-potential-size} its smallness condition holds
for all sufficiently small $\lambda$, independently of $x$.
The lemma gives uniform ellipticity and derivative bounds for
$G_\lambda$ on $Q$. Applying \eqref{eq:potential-difference-estimate}
on $Q'\Subset Q$ and using the uniform bounds for the connection
coefficients of $\eta_*$ and their derivatives gives
\[
 \sup_M|(\nabla^{\eta_*})^k\ddbar u_\lambda(1)|_{\eta_*}
 \le C_k\lambda\operatorname{osc}_M\psi .
\]
Taking $\lambda=1/t$ gives the global estimate.
\end{proof}

For a given instantaneously complete immortal flow,
smooth convergence also gives local uniform convergence
of the logarithmic volume ratio. To integrate this ratio
back to time zero we use the initial potential.

\begin{proof}[Proof of Theorem~\ref{p1:t:v4late}]
By instantaneous completeness, \eqref{eq:scalar-lower}
gives $R_{g(t)}\ge-n/t$. Thus \eqref{eq:weighted-scalar-condition}
holds with $k_D(t)=n/t$. Theorem~\ref{p1:t:trace} and
Proposition~\ref{v4:prop:lelong} give a weak initial current
$T$ with vanishing Lelong numbers, and
Theorem~\ref{v5:thm:perron} gives $g(t)=g_T(t)$.
With $h=\eta$ and $\nu=\eta^n$, Theorem~\ref{thm:intro-convergence}
gives $t^{-1}g(t)\to\eta$ in $C^\infty_{\rm loc}(M)$.
Consequently $(t^{-1}g(t))^n/\eta^n\to1$ uniformly on
each compact set. The ratio is eventually at least $1/2$
there, so its logarithm converges uniformly to zero.

By Lemma~\ref{v5:lem:bott}, we may write $T=\alpha+\ddbar\psi$.
For $0<\varepsilon<t$, Theorems~\ref{v5:thm:perron} and
\ref{thm:v13-general} give
\[
 \int_\varepsilon^t\log\frac{g(s)^n}{\eta^n}\,ds
 =U_T(t)-U_T(\varepsilon)
 \longrightarrow U_T(t)-\psi
 \quad\text{in }L^q_{\rm loc}(M)
 \qquad(\varepsilon\downarrow0)
\]
for every $1\le q<\infty$. This identifies the increment
$p_{\eta^n}(t)$ of Lemma~\ref{p1:l:v3localgauge}.

Since $\eta_*=\eta$ by Theorem~\ref{thm:intro-convergence},
\eqref{eq:stationary-maximal} gives $\varphi_*=0$ for $\nu=\eta^n$.
For the representative $(\alpha/t,\psi/t)$ of $T/t$,
\eqref{eq:canonical-scaling} yields
\[
 \frac{p_{\eta^n}(t)-I(t)}{t}
 =\frac{V_T(t)-\psi}{t}
 =V_{T/t}(1)-\frac{\psi}{t}
 \longrightarrow0\quad\text{in }L^q_{\rm loc}(M)
\]
by \eqref{eq:vanishing-current-limit} at time one and
\eqref{eq:qpsh-finite-powers}. Since
$I(t)=\int_0^t n\log s\,ds$ by \eqref{eq:scalar-normalization},
the left side equals the time average in
Theorem~\ref{p1:t:v4late}.
\end{proof}

\subsection{Variation of the initial potential}

Linearizing the logarithm of the determinant in
\eqref{eq:intro-scalar} gives the Laplacian of the evolving
metric. On a noncompact manifold we must also identify
the solution of the heat equation that represents the
variation. We first compute the error in the linearization
in \eqref{eq:v11-perturb-defect}. Concavity in the initial
potential (Proposition~\ref{v5:prop:perron-concavity})
determines the initial value of each limit of the difference
quotients. Conservativity then gives uniqueness among bounded
solutions by \eqref{eq:bounded-heat-comparison}.

Assume \eqref{eq:intro-reference-geometry}, and let $T$ be a
positive closed $(1,1)$-current with vanishing Lelong numbers.
For $a>0$ we set $b_a=g_T(a)$. Let $f$ be a bounded smooth
real function on $M$ and suppose that for some $\lambda_0>0$,
\[
 b_a+\lambda\ddbar f>0\qquad(|\lambda|\le\lambda_0).
\]
If $f$ has compact support, such a $\lambda_0$ exists by
strict positivity of $b_a$ on $\operatorname{supp}f$.

Let $u_\lambda$ be the maximal
potential for \eqref{eq:intro-scalar} with data
$(b_a,\lambda f)$ and volume $\nu$. We set
\[
 g^{(\lambda)}(0)=b_a+\lambda\ddbar f,\qquad
 g^{(\lambda)}(r)=b_a+r\theta+\ddbar u_\lambda(r)\quad(r>0).
\]
By \eqref{eq:canonical-semigroup}, $g^{(0)}(r)=g_T(a+r)$ for
$r\ge0$. We denote by $P^0_{s,r}$ the minimal heat evolution
for \eqref{eq:heat-equation} along $g^{(0)}$, $0\le s\le r$.

For positive Hermitian forms $A$ and
$B$, we define
\[
    \mathcal E(A,B)
       =\tr_A B-n-\log\frac{B^n}{A^n}.
\]
If $\mu_1,\ldots,\mu_n$ are the
eigenvalues of $B$ relative to $A$,
then
\[
    \mathcal E(A,B)
       =\sum_{i=1}^n
          (\mu_i-1-\log\mu_i)\geq0.
\]
Equality holds if and only if $A=B$.

\begin{theorem}\label{thm:v11-perturb}
Let $T$, $a$, $f$ and $\lambda_0$ be as above. Then
for every $|\lambda|\leq\lambda_0$,
$r>0$ and $x\in M$, we have
\begin{align}
    &\lambda P^0_{0,r}f(x)
           -(u_\lambda-u_0)(r,x)
        \notag\\
    &\qquad=
       \int_0^r
          P^0_{s,r}\bigl(
              \mathcal E(g^{(0)}(s),g^{(\lambda)}(s))
                    \bigr)(x)\,ds
       \geq0.
       \label{eq:v11-perturb-defect}
\end{align}
Moreover,
\begin{equation}\label{eq:v11-perturb-derivative}
    \left.
       \frac{d}{d\lambda}u_\lambda(r,x)
    \right|_{\lambda=0}
       =P^0_{0,r}f(x).
\end{equation}
More precisely,
\[
 \frac{u_\lambda(r,x)-u_0(r,x)}{\lambda}
 \longrightarrow P^0_{0,r}f(x)
 \quad\text{in }C^\infty_{\rm loc}((0,\infty)\times M)
 \qquad(\lambda\to0^\pm).
\]
\end{theorem}

\begin{proof}
\emph{The nonlinear variation identity.}
All the initial forms are smooth and positive, so
Theorem~\ref{thm:v13-general} and \eqref{v6:eq:measure} give smooth solutions of
\eqref{eq:intro-scalar} for $r>0$. We write
$w_\lambda=u_\lambda-u_0$ and $c_\lambda=|\lambda|\|f\|_\infty$.
By \eqref{eq:scalar-gauge-change}, $u_0\pm c_\lambda$
are the maximal potentials for \eqref{eq:intro-scalar}
with background $b_a+r\theta$ and constant initial values
$\pm c_\lambda$. Since $-c_\lambda\leq\lambda f\leq c_\lambda$,
inclusion of the admissible classes by
\eqref{eq:intro-upper-trace} gives
\begin{equation}\label{eq:perturbation-scalar-bound}
    |w_\lambda|\leq c_\lambda .
\end{equation}
Subtracting \eqref{eq:intro-scalar} for the data
$(b_a,\lambda f)$ and $(b_a,0)$ and taking the $g^{(0)}$-trace
of $\ddbar w_\lambda=g^{(\lambda)}-g^{(0)}$, we obtain
\begin{equation}\label{eq:perturbation-heat}
\begin{aligned}
 \partial_r w_\lambda&=\log\frac{(g^{(\lambda)})^n}{(g^{(0)})^n},\\
 \Delta_{g^{(0)}}w_\lambda&=\tr_{g^{(0)}}g^{(\lambda)}-n,\\
 (\partial_r-\Delta_{g^{(0)}})w_\lambda&=-\mathcal E(g^{(0)},g^{(\lambda)}).
\end{aligned}
\end{equation}

For $S>0$, Theorem~\ref{thm:v13-general} on $[a,a+S]$
gives \eqref{eq:heat-conservative} for $P^0$ on $[0,S]$.
By \eqref{eq:intro-density-condition}, zero is a locally
bounded subsolution of \eqref{eq:stationary}. Thus
\eqref{eq:stationary-lower-barrier} and
\eqref{eq:intro-upper-trace} give, for fixed $\lambda$,
\[
 u_\lambda(r)\ge\lambda f+I(r),\qquad
 \limsup_{\substack{r\downarrow0\\y\to x}}u_\lambda(r,y)
 \le\lambda f(x).
\]
By continuity of $f$ and compactness, the second inequality
gives $\limsup_{r\downarrow0}\sup_K(u_\lambda(r)-\lambda f)\le0$
for each compact $K\subset M$. Hence
\begin{equation}\label{eq:perturbation-initial}
 u_\lambda(r)\longrightarrow\lambda f,\qquad
 w_\lambda(r)\longrightarrow\lambda f
 \quad\text{locally uniformly on }M\quad(r\downarrow0).
\end{equation}

Since $g^{(\lambda)}(0)$ is smooth and strictly positive,
Corollary~\ref{v6:cor:perron-smooth}\textup{(i)} with
$\varphi=0$ in $\mathcal A_\nu$ gives smooth local extension to $r=0$.
Thus $\mathcal E(g^{(0)},g^{(\lambda)})$ is continuous and nonnegative
on $[0,S]\times M$. By \eqref{eq:perturbation-scalar-bound}
and \eqref{eq:perturbation-initial}, we may apply
\eqref{eq:heat-duhamel} with $\sigma=-1$ to
\eqref{eq:perturbation-heat}. This gives
\eqref{eq:v11-perturb-defect} for $0<r\le S$, with the
integral bounded by $2|\lambda|\|f\|_\infty$ since
$|P^0_{0,r}f|\le\|f\|_\infty$.

\medskip
\noindent
\emph{Differentiation with respect to the initial potential.}
Here $b_a$ is fixed and $\lambda f\to0$ locally uniformly.
The compactness assertion of Proposition~\ref{v5:prop:stability}
therefore applies along every sequence $\lambda\to0$.
By \eqref{eq:perturbation-scalar-bound} the only possible
limit of $u_\lambda$ is $u_0$. Consequently,
\[
    u_\lambda\longrightarrow u_0,\qquad
    g^{(\lambda)}\longrightarrow g^{(0)}
    \quad\text{in }C^\infty_{\rm loc}((0,\infty)\times M).
\]

For $\lambda\ne0$ we set
\[
    v_\lambda
       =\frac{u_\lambda-u_0}{\lambda}.
\]
By \eqref{eq:perturbation-scalar-bound},
\[
    |v_\lambda|\leq\|f\|_\infty.
\]
By \eqref{eq:perturbation-heat} and
\eqref{eq:potential-difference-identity},
\begin{equation}\label{eq:perturbation-quotient}
 \partial_r v_\lambda
 =\int_0^1\Delta_{(1-\sigma)g^{(0)}+\sigma g^{(\lambda)}}
                  v_\lambda\,d\sigma .
\end{equation}
For coordinate cylinders $Q'\Subset Q\Subset(0,\infty)\times M$,
the forms $(1-\sigma)g^{(0)}+\sigma g^{(\lambda)}$ converge smoothly
to $g^{(0)}$ on $\overline Q$, uniformly in $\sigma\in[0,1]$.
They are therefore uniformly positive for sufficiently small
$|\lambda|$, and their inverses converge smoothly as well.
Applying \eqref{eq:potential-difference-estimate} to $w_\lambda$
and using \eqref{eq:perturbation-scalar-bound} gives
\[
 \|v_\lambda\|_{C^k(Q')}
 \le C_{Q',Q,k}\frac{\|w_\lambda\|_{L^\infty(Q)}}{|\lambda|}
 \le C_{Q',Q,k}\|f\|_\infty .
\]
A finite covering of each compact set gives equicontinuity
through order $k$ from the bounds through order $k+1$.
By Arzel\`a--Ascoli and diagonal extraction over a compact
exhaustion and $k$, each sequence $\lambda_j\to0$,
$\lambda_j\ne0$, has a subsequence along which $v_{\lambda_j}$
converges in $C^\infty_{\rm loc}((0,\infty)\times M)$.
Passing to the limit in \eqref{eq:perturbation-quotient} gives
\[
 \partial_r v=\Delta_{g^{(0)}(r)}v,\qquad |v|\le\|f\|_\infty
\]
for every such limit $v$.

For fixed $(r,x)$, Proposition~\ref{v5:prop:perron-concavity}
applied to the representatives $(b_a,\lambda f)$ gives
concavity of $\lambda\mapsto u_\lambda(r,x)$, since $I(r)$
is independent of $\lambda$. Consequently,
\[
 \frac{u_{\lambda_0}-u_0}{\lambda_0}
 \le v_\lambda\le
 \frac{u_{-\lambda_0}-u_0}{-\lambda_0}
 \qquad(0<|\lambda|<\lambda_0).
\]
These bounds pass to $v$. By \eqref{eq:perturbation-initial}
both outer quotients converge to $f$ locally uniformly as
$r\downarrow0$. Hence $v(r)\to f$ locally uniformly on $M$.

For every $S>0$, the solution $P^0_{0,r}f$ of
\eqref{eq:heat-equation} is bounded on $[0,S]\times M$ and
has locally uniform initial value $f$ by
\eqref{eq:heat-continuous-trace} applied to $f_\pm$.
Since $P^0$ is conservative on $[0,S]$,
\eqref{eq:bounded-heat-comparison} applied to
$\pm(v-P^0_{0,r}f)$ gives
\[
 v(r,x)=P^0_{0,r}f(x)\qquad(0<r\le S).
\]
Thus the difference quotients converge in
$C^\infty_{\rm loc}((0,\infty)\times M)$ as $\lambda\to0$
from either side, which gives \eqref{eq:v11-perturb-derivative}.
\end{proof}

\section{Instantaneous Completeness}
\label{sec:general-length}

On a manifold admitting a complete K\"ahler metric
$\eta$ with $\Ric(\eta)=-\eta$, completeness of $g_T(t)$
for every $t>0$ and every positive closed $(1,1)$-current
$T$ with vanishing Lelong numbers is equivalent to
completeness of $g_T(1)$ for every such $T$. Indeed,
\eqref{eq:canonical-scaling} gives
$g_T(t)=t\,g_{T/t}(1)$, and $T/t$ again has vanishing
Lelong numbers.

Suppose that complete solutions $g_j(t)$ of \eqref{eq:main-flow}
on an exhaustion $(D_j)$ of $M$ converge smoothly on compact
sets to a K\"ahler metric $g(t)$ for $t>0$. To prove completeness
of $g(t)$ it suffices to show that every divergent curve has
infinite $g(t)$-length. We first obtain a lower bound for
$d_{g(t)}(o,x)$ in terms of a negative plurisubharmonic
function evaluated at $x$. We then obtain length estimates
from holomorphic maps, pluriharmonic functions and volume
forms. In the last subsection we use these estimates to
continue local inverse branches along curves.

\subsection{Heat comparison and plurisubharmonic functions}

We denote by $P^j_{a,t}$ the minimal evolution of
\eqref{eq:heat-equation} on $D_j$ for $g_j$, as defined in
\eqref{eq:minimal-heat-evolution}. The following estimate
applies in particular to the solutions constructed in
Lemma~\ref{lem:closed-comparison}.

\begin{lemma}\label{heat:lem:harnack}
Let $g_j$ be a smooth solution of \eqref{eq:main-flow}
on $(0,S)\times D_j$, complete at each positive time,
where $0<S\le\infty$. For every bounded nonnegative Borel
function $f$ on $D_j$, $p>1$, $0<a<t<S$ and $x,y$ in
the same component of $D_j$, we have
\begin{equation}\label{heat:eq:harnack}
    (P^j_{a,t}f(x))^p
    \leq P^j_{a,t}(f^p)(y)
    \exp\left(
        \frac{p\,d_{g_j(t)}(x,y)^2}
             {2(p-1)(t-a)}
    \right).
\end{equation}
\end{lemma}

\begin{proof}
On the component containing $x$ and $y$, we set
\[
 b=\frac{t-a}{2},\qquad k_r=g_{j,\R}(t-2r),\qquad 0\le r<t/2 .
\]
By \eqref{eq:real-metric-evolution} and
\eqref{eq:real-complex-factors},
\[
 \partial_r k_r=2\Ric_{\R}(k_r),\qquad
 \Delta_{k_r}=2\Delta_{g_j(t-2r)}.
\]
Let $X_r$ be the diffusion with generator $\Delta_{k_r}$
started at $z$ at time $\sigma$, as in
\cite[\S2, pp.~777--778]{ChengTimeDependent2017}.
For a smoothly bounded relatively compact domain $D$ containing
$z$, let $\tau_D$ be the first exit time from $D$.
The lifetime $\zeta$ is the limit of these exit times along
an exhaustion of the component, with time horizon $t/2$.

For $\sigma<\tau<t/2$, we put $a'=t-2\tau$. If
$0\le h\in C_c^\infty(D)$, then
\[
 v(r,\cdot)=P^{D,j}_{a',t-2r}h,\qquad
 (\partial_r+\Delta_{k_r})v=0,\qquad v(\tau,\cdot)=h .
\]
By the boundary estimates before \eqref{eq:dirichlet-positive},
$v$ is continuous on $[\sigma,\tau]\times\overline D$
and vanishes on $[\sigma,\tau]\times\partial D$.
For smooth domains $D_m\Subset D$ exhausting $D$ and containing
$z$, It\^o's formula gives
\[
 v(\sigma,z)=\mathbb E_{\sigma,z}\bigl[v(\rho_m,X_{\rho_m})\bigr],
 \qquad \rho_m=\min\{\tau_{D_m},\tau-1/m\},
\]
for all sufficiently large $m$. Bounded convergence gives
\[
 v(\sigma,z)=\mathbb E_{\sigma,z}
 \bigl[h(X_\tau)\mathbf 1_{\{\tau<\tau_D\}}\bigr].
\]
The contribution on $\{\tau_D=\tau\}$ is zero since $h$
vanishes near $\partial D$. Exhausting the component and
using \eqref{eq:minimal-heat-evolution}, we obtain
\[
 P^j_{a',t-2\sigma}h(z)=\mathbb E_{\sigma,z}
 \bigl[h(X_\tau)\mathbf 1_{\{\tau<\zeta\}}\bigr].
\]
The measure in \eqref{eq:heat-kernel-representation} and
the measure
\[
    E\longmapsto\mathbb P_{\sigma,z}(X_\tau\in E,\ \tau<\zeta)
\]
are finite and agree on nonnegative smooth compactly
supported test functions. For either measure $\mu$ and
each open set $O$ in the component, regularity gives
\[
    \mu(O)=\sup\left\{\int h\,d\mu:
    h\in C_c^\infty(O),\ 0\leq h\leq1\right\}.
\]
Indeed, for every compact $K\subset O$ we may take such
an $h$ equal to one on $K$. The measures thus agree on
open sets and, by outer regularity, on all Borel sets.
Taking $h=1$ and using \eqref{eq:complete-heat},
we obtain $\mathbb P_{\sigma,z}(\tau<\zeta)=1$ for every
$\sigma<\tau<t/2$. For $\tau_m\uparrow t/2$ with
$\sigma<\tau_m<t/2$, it follows that
\[
    \mathbb P_{\sigma,z}(\zeta\geq t/2)
    =\mathbb P_{\sigma,z}\Bigl(\bigcap_m\{\tau_m<\zeta\}\Bigr)=1.
\]

Since
\[
    \Ric_{\R}(k_r)-\tfrac12\partial_r k_r=0,
\]
the curvature condition
\cite[(3.15), p.~784]{ChengTimeDependent2017}
holds with zero drift and $K=0$. Taking
$\sigma=0$ and $\tau=b$, we obtain from
\cite[Theorem~3.9(ii), p.~787]{ChengTimeDependent2017}
\[
    (P^j_{a,t}f(x))^p
    \leq P^j_{a,t}(f^p)(y)
    \exp\left(
        \frac{p\,d_{k_0}(x,y)^2}{4(p-1)b}
    \right).
\]
Substituting $k_0=g_{j,\R}(t)$ and $b=(t-a)/2$
gives \eqref{heat:eq:harnack}.
\end{proof}

We next pass to a smooth limit of the metrics. Conservativity
of the limiting heat evolution will identify the two bounds
in \eqref{eq:heat-domain-squeeze}.

\begin{proposition}\label{prop:heat-harnack-limit}
Let $g_j$ be smooth solutions of \eqref{eq:main-flow}
on $(0,\infty)\times D_j$, complete at each positive time,
where $(D_j)$ is an exhaustion of $M$. Suppose that
$g_j\to g$ in $C^\infty_{\rm loc}((0,\infty)\times M)$
for a smooth family of K\"ahler metrics $g(t)$.
Suppose that the minimal heat evolution of
$g(t)$ is conservative. Then, for every bounded
nonnegative Borel function $f$ on $M$, $p>1$,
$0<a<t$ and $x,y\in M$, we have
\begin{equation}\label{eq:canonical-harnack}
    (P^{\min}_{a,t}f(x))^p
    \leq P^{\min}_{a,t}(f^p)(y)
    \exp\left(
        \frac{p\,d_{g(t)}(x,y)^2}
             {2(p-1)(t-a)}
    \right).
\end{equation}
\end{proposition}

\begin{proof}
For $0\le f\le A$ Borel and $z\in D\Subset M$, with $D$
smoothly bounded, \eqref{eq:heat-domain-squeeze} gives
\[
 P^{D,j}_{a,t}f(z)\le P^j_{a,t}f(z)
 \le A-P^{D,j}_{a,t}(A-f)(z)
 \qquad(\overline D\subset D_j).
\]
We restrict the data to the indicated domains.
Since $f|_D,(A-f)|_D\in L^2(D,dV_a)$, we may first apply
\eqref{eq:heat-fixed-domain-limit} and then exhaust $M$ by
$D$. By \eqref{eq:minimal-heat-evolution},
\[
 P^{\min}_{a,t}f(z)\le\liminf_{j\to\infty}P^j_{a,t}f(z)
 \le\limsup_{j\to\infty}P^j_{a,t}f(z)
 \le A-P^{\min}_{a,t}(A-f)(z).
\]
The difference between the last and first terms is
$A(1-P^{\min}_{a,t}1(z))=0$ by \eqref{eq:heat-conservative}.
Thus $P^j_{a,t}f(z)\to P^{\min}_{a,t}f(z)$, and the same
argument applies to $f^p$.

For every piecewise smooth path $\gamma$ from $x$ to $y$,
its image lies in one component of $D_j$ for all large $j$.
Smooth local convergence alone gives
\[
 \limsup_{j\to\infty}d_{g_j(t)}(x,y)
 \le \lim_{j\to\infty}L_{g_j(t)}(\gamma)=L_{g(t)}(\gamma).
\]
Taking the infimum over $\gamma$ yields
\begin{equation}\label{eq:distance-limsup}
 \limsup_{j\to\infty}d_{g_j(t)}(x,y)\le d_{g(t)}(x,y).
\end{equation}
Passing to the upper limit in \eqref{heat:eq:harnack}
now gives \eqref{eq:canonical-harnack}.
\end{proof}

For negative plurisubharmonic functions, comparison on the
complete domains $D_j$ suffices. The next estimate therefore
holds without a conservativity assumption on $g$.

\begin{proposition}\label{prop:psh-length-comparison}
Let $g_j$ be instantaneously complete solutions of
\eqref{eq:main-flow} on $(0,\infty)\times D_j$ for an exhaustion
$(D_j)$ of $M$, converging in $C^\infty_{\rm loc}((0,\infty)\times M)$
to a smooth family of K\"ahler metrics $g(t)$.
Let $\rho\in\PSH(M)$ satisfy $-1\leq\rho<0$.
For $o\in M$ and $0<a<t$ there exists
$c\in(0,1)$ such that
\begin{equation}\label{heat:eq:sharp_hyper}
    \sqrt{-\log(-\rho(x))}
    \leq \sqrt{\log(1/c)}
       +\frac{d_{g(t)}(o,x)}{\sqrt{2(t-a)}},
    \qquad x\in M.
\end{equation}
The constant $c$ may be chosen uniformly
for a family of such functions $\rho$ if
$-\rho\geq\delta>0$ on a fixed compact
subset of $M$ with nonempty interior.
\end{proposition}

\begin{proof}
We put $f=-\rho$. Since $f$ is positive and lower
semicontinuous, there is a nonzero $\chi\in C_c^\infty(M)$
with $0\le\chi\le f$. If $q\in C^{1,2}$ touches $f$ from
below at $(s,x)$, $a<s\leq t$, then $\partial_s q(s,x)=0$
for $s<t$. At $s=t$ we have $q(t-h,x)\leq f(x)=q(t,x)$
for all sufficiently small $h>0$, so $\partial_s q(t,x)\geq0$.
Since $-q(s,\cdot)$ touches $\rho$ from above at $x$, the
submean inequality on complex lines gives $\ddbar q(s,x)\leq0$.
Thus $\partial_s q-\Delta_{g_j(s)}q\geq0$ at the contact
point, and $f$ is a viscosity supersolution of
\eqref{eq:heat-equation} for $g_j$.

By \eqref{eq:heat-continuous-trace}, the bounded viscosity
subsolution $P^j_{a,s}\chi-f$ of \eqref{eq:heat-equation}
has upper limit at most $\chi(x)-f(x)\le0$ as
$(s,y)\to(a,x)$ with $s>a$. By \eqref{eq:complete-heat}
and \eqref{eq:bounded-heat-comparison} on each component,
\[
 P^j_{a,t}(\chi^p)\le P^j_{a,t}\chi\le f\qquad(p>1),
\]
since $\chi\le1$. For a smoothly bounded domain
$\Omega\Subset M$ containing $o$ and $\operatorname{supp}\chi$,
\eqref{eq:heat-domain-squeeze}, \eqref{eq:heat-fixed-domain-limit}
and \eqref{eq:dirichlet-positive} give, for all large $j$,
\[
 P^j_{a,t}\chi(o)\ge P^{\Omega,j}_{a,t}\chi(o)
 \ge c:=\tfrac12 P^\Omega_{a,t}\chi(o)>0.
\]
For fixed $x\in M$, the points $o,x$ lie in one component
of $D_j$ for all sufficiently large $j$.
Applying \eqref{heat:eq:harnack} to $\chi$ gives
\[
 -\log f(x)\le p\log(1/c)+\frac{p}{p-1}
       \frac{d_{g_j(t)}(o,x)^2}{2(t-a)}.
\]
Using the identity
\[
    \inf_{p>1}\left(pA+\frac{p}{p-1}B\right)
    =(\sqrt A+\sqrt B)^2,
    \qquad A>0,\ B\geq0,
\]
and passing to the limit by \eqref{eq:distance-limsup},
we obtain \eqref{heat:eq:sharp_hyper}. If $f\geq\delta>0$
on a fixed compact set $K$ with nonempty interior, we choose
$0\not\equiv\chi\in C_c^\infty(\operatorname{int}K)$ with
$0\leq\chi\leq\delta$. The same $\chi$ then gives a common
constant $c$ for the entire family.
\end{proof}

For a negative plurisubharmonic exhaustion $\rho$,
\eqref{heat:eq:sharp_hyper} places each closed metric ball
in a relatively compact sublevel set of $\rho$.

\begin{proof}[Proof of Corollary~\ref{heat:thm:hyper}]
Let $\rho$ be a bounded negative plurisubharmonic
exhaustion of $M$. Replacing $\rho$ by
$\max\{\rho,-1\}$, we may assume that
$-1\leq\rho<0$.

We fix $o\in M$ and $0<a<t$. By
\eqref{heat:eq:sharp_hyper}, for every $R>0$
and every $x$ in the closed $g(t)$-ball of
radius $R$ about $o$, we have
\[
    -\rho(x)\geq c_R
    :=\exp\left[
        -\left(
            \sqrt{\log(1/c)}
            +\frac{R}{\sqrt{2(t-a)}}
        \right)^2
    \right]>0.
\]
Setting $\varepsilon_R=c_R/2$, we obtain
\[
    \overline{B}_{g(t)}(o,R)
    \subset\{\rho<-\varepsilon_R\}
    \Subset M.
\]
The closed ball is compact since $d_{g(t)}$ induces the
manifold topology. Every $d_{g(t)}$-Cauchy sequence is
contained in such a ball and hence converges.

Under the additional hypotheses on $M$ and the volume
form, Lemma~\ref{lem:closed-comparison} and
Theorem~\ref{R12:smooth} give instantaneously complete
solutions of \eqref{eq:main-flow} on an exhaustion of
$M$ converging smoothly on compact subsets of
$(0,\infty)\times M$ to $g_T$. The first assertion
therefore gives completeness of $g_T(t)$ for each
$t>0$. Uniqueness follows from
Theorem~\ref{thm:intro-uniqueness}.
\end{proof}

We now prove Theorem~\ref{R12:hyper}. In the notation
introduced after Theorem~\ref{R12:smooth}, condition
\textup{(i)} of Theorem~\ref{R12:hyper} is \textup{(Z)}.
We also identify the complete metric in \textup{(ii)}
with $h_*$ of Corollary~\ref{R12:canonical-Einstein}.

\begin{proof}[Proof of Theorem~\ref{R12:hyper}]
Suppose first that \textup{(i)} holds.
By Proposition~\ref{R12:stationary-regularization},
condition \textup{(V)} holds.
Since $M$ is Stein, Theorem~\ref{R12:smooth} gives a smooth
canonical solution $g_T$ of \eqref{eq:main-flow} with weak
initial current $T$ for every $T$ in \textup{(iii)}. Moreover,
the complete solutions $g_j$ of Lemma~\ref{lem:closed-comparison}
satisfy
\[
 g_j\longrightarrow g_T\quad\text{in }
 C^\infty_{\rm loc}((0,\infty)\times M).
\]
By hyperconvexity and Corollary~\ref{heat:thm:hyper},
$g_T(t)$ is complete for every $t>0$.
Uniqueness follows from Theorem~\ref{v4:thm:comparison}.
This proves \textup{(i)}$\Longrightarrow$\textup{(iii)}.

Taking $T=0$ gives
\textup{(iii)}$\Longrightarrow$\textup{(iv)},
while Corollary~\ref{cor:intro-zero} gives
\textup{(iv)}$\Longrightarrow$\textup{(ii)}.

Finally, suppose that \textup{(ii)} holds.
Taking $\mu=\eta^n$, we have
\[
    \theta_\mu=-\Ric(\eta)=\eta,
    \qquad
    \theta_\mu^n=\mu.
\]
Thus $v=0$ satisfies \eqref{R12:stat} with equality and
has vanishing Lelong numbers, proving
\textup{(ii)}$\Longrightarrow$\textup{(i)}.
The remaining equivalences follow from
Proposition~\ref{R12:stationary-regularization} and
Theorem~\ref{R12:smooth}. By Corollaries~\ref{cor:intro-zero}
and~\ref{R12:canonical-Einstein},
\begin{equation}\label{R12:hyperconvex-zero-flow}
 t\eta=g_0(t)=th_*\qquad(t>0).
\end{equation}
\end{proof}

For Corollary~\ref{cor:intro-hyperconvex-stein}, after
normalizing the Einstein constant to $-1$, the implication
\textup{(ii)}$\Rightarrow$\textup{(iii)} of
Theorem~\ref{R12:hyper} gives surjectivity.
Theorem~\ref{thm:intro-uniqueness} shows that the map
taking a flow to its weak initial current is well defined
and injective.

The geometric hypotheses of Theorems~\ref{R12:smooth}
and~\ref{R12:hyper} can also be imposed on a covering space.

\begin{corollary}\label{R12:cover}
Let $\pi:\widetilde M\to M$ be a connected
unramified holomorphic covering of a connected
complex manifold $M$.

\begin{enumerate}[label=\textup{(\roman*)}]

\item Suppose that $\widetilde M$ satisfies either
condition~\ref{cond:intro-exhaustion} or
condition~\ref{cond:intro-proper-map}.
Then the four conditions in
Theorem~\ref{R12:smooth} are equivalent on $M$.
Moreover, they are equivalent to condition
\textup{(V)} on $\widetilde M$.

\item Suppose that $\widetilde M$ is hyperconvex
and Stein.
Then the four conditions in
Theorem~\ref{R12:hyper} are equivalent on $M$.
Moreover, they are equivalent to condition
\textup{(Z)} on $\widetilde M$.

In particular, conditions \textup{(V)},
\textup{(W)}, and \textup{(Z)} are equivalent
on $M$ and on $\widetilde M$.

\end{enumerate}

Under the equivalent conditions in \textup{(i)}, the canonical
evolutions on $M$ and $\widetilde M$ satisfy
\begin{equation}\label{R12:cover-naturality}
    \pi^*g_T(t)=g_{\pi^*T}(t),
    \qquad t>0,
\end{equation}
for every positive closed $(1,1)$-current
$T$ on $M$ with vanishing Lelong numbers.

Under the equivalent conditions in
\textup{(ii)}, these evolutions are
instantaneously complete.
\end{corollary}

\begin{proof}
\emph{(i).}
If condition \textup{(V)} holds on $M$, with reference
volume form $\nu$, then
\[
    \theta_{\pi^*\nu}=\pi^*\theta_\nu>0,
    \qquad
    \theta_{\pi^*\nu}^{\,n}
        =\pi^*(\theta_\nu^n)\geq\pi^*\nu.
\]
Thus condition \textup{(V)} holds on $\widetilde M$.

Conversely, suppose that condition \textup{(V)} holds
on $\widetilde M$. Let $T$ be a positive closed
$(1,1)$-current on $M$ with vanishing Lelong numbers.
Since $\pi$ is a local biholomorphism, $\pi^*T$ also
has vanishing Lelong numbers. By
Theorem~\ref{R12:smooth}, its canonical evolution
$g_{\pi^*T}(t)$ is smooth and strictly positive
for every $t>0$.

We write $T=\alpha+\ddbar\psi$ and choose a smooth positive
volume form $\mu$ on $M$. By \textup{(V)} on $\widetilde M$,
$\mathcal A_{\pi^*\mu}\ne\varnothing$, so
$\mathcal A_\mu\ne\varnothing$ by Corollary~\ref{cor:v14-cover}.
By Theorem~\ref{v5:thm:perron}, we may compute the canonical
currents using $(\alpha,\psi,\mu)$ and
$(\pi^*\alpha,\psi\circ\pi,\pi^*\mu)$, respectively.
Thus \eqref{eq:regular-covering-potential} gives
\eqref{R12:cover-naturality}. For every local inverse
$\sigma:W\to\widetilde M$ of $\pi$,
\[
 g_T(t)|_W=\sigma^*g_{\pi^*T}(t).
\]
Hence $g_T$ is a smooth positive solution of \eqref{eq:main-flow}
with weak initial current $T$.

This proves assertion \textup{(i)} of Theorem~\ref{R12:smooth}
on $M$. Taking $T=0$ gives \textup{(ii)}. Under \textup{(ii)},
\eqref{eq:canonical-scaling} gives $g_0(t)=tg_0(1)$, so
\eqref{eq:main-flow} yields $\Ric(g_0(1))=-g_0(1)$.
This proves \textup{(iii)}. For any metric $\eta$ as in
\textup{(iii)}, $\nu=\eta^n$ satisfies
\eqref{eq:intro-density-condition}, giving \textup{(iv)}.

\medskip
\noindent
\emph{(ii).}
Condition \textup{(Z)} on $M$ implies \textup{(Z)} on
$\widetilde M$, since \eqref{eq:stationary-upper-test}
and vanishing of Lelong numbers are preserved in local
biholomorphic coordinates.

Conversely, suppose that \textup{(Z)} holds on $\widetilde M$.
By Proposition~\ref{R12:stationary-regularization}, so does
\textup{(V)}. Since $\widetilde M$ is Stein, part \textup{(i)}
applies. For each $T$ as in Theorem~\ref{R12:hyper}\textup{(iii)},
$g_{\pi^*T}(t)$ is complete by Theorem~\ref{R12:hyper}.
By \eqref{R12:cover-naturality} and Corollary~\ref{cor:v14-cover},
$g_T(t)$ is complete as well. Theorem~\ref{v4:thm:comparison}
gives uniqueness.

We have proved assertion \textup{(iii)} of Theorem~\ref{R12:hyper}
on $M$. Taking $T=0$ gives \textup{(iv)}, which implies
\textup{(ii)} by Corollary~\ref{cor:intro-zero}.
For $\eta$ as in \textup{(ii)}, $\nu=\eta^n$ satisfies
\eqref{eq:intro-density-condition}. Thus \textup{(V)} holds,
and $v=0$ in \eqref{R12:stat} with $\mu=\nu$ gives
\textup{(W)}. Local boundedness implies vanishing of Lelong
numbers, hence \textup{(Z)}, which is \textup{(i)}.
The equivalence of \textup{(V)}, \textup{(W)} and \textup{(Z)}
on $\widetilde M$ follows from
Proposition~\ref{R12:stationary-regularization}.
\end{proof}

\subsection{Holomorphic maps and curvature bounds}

Throughout this subsection, $(D_j)$ is an exhaustion of $M$
and $g_j$ is an instantaneously complete solution of
\eqref{eq:main-flow} on $(0,\infty)\times D_j$. We assume that
\begin{equation}\label{eq:map-smooth-limit}
 g_j\longrightarrow g\quad\text{in }
 C^\infty_{\rm loc}((0,\infty)\times M)
\end{equation}
for a smooth family of K\"ahler metrics $g(t)$.
We first use Proposition~\ref{prop:weighted-schwarz} to
compare lengths outside a compact subset of $M$.

\begin{proposition}\label{v8:prop:exterior}
Let $K\subset M$ be compact and let $b$ be a K\"ahler metric on
$M\setminus K$ with $H_b\le-\kappa<0$. Suppose that for every
divergent curve $\gamma:[0,1)\to M$,
\[
 L_b(\gamma|_{[s,1)})=\infty
 \quad\text{whenever }\gamma([s,1))\subset M\setminus K .
\]
Then $g(t)$ is complete for every $t>0$.
Moreover, there exists a compact set
$K'\supset K$ such that, for every
$[a,S]\Subset(0,\infty)$,
\[
    g(t)\geq c_{a,S}b
    \quad\text{on }M\setminus K',
    \qquad a\leq t\leq S,
\]
for some $c_{a,S}>0$.
\end{proposition}

\begin{proof}
For compact $M$ the assertion holds with $K'=M$.
Suppose that $M$ is noncompact. We let $K'$
be the closure of a smoothly bounded relatively compact
open set containing $K$.
For all sufficiently large $j$, $K'\subset D_j$. For the identity into
$(M\setminus K,b)$ we set $H_j=\tr_{g_j} b$ and
$c=(n+1)\kappa/(2n)$. Smooth convergence gives a common bound
$B>0$ for $H_j$ on $[a/2,S]\times\partial K'$. By \eqref{eq:royden-coefficient} and
\eqref{eq:exterior-map-trace} with rank bound $n$,
$\phi=A=0$ and starting time $a/2$,
\[
 (t-a/2)H_j(t,x)\le\max\{c^{-1},SB\},
 \qquad a\le t\le S,\quad x\in D_j\setminus K'.
\]
On components disjoint from $K'$ we use \eqref{eq:trace}.
Since $b\le H_jg_j$, passage to the limit at each point gives
the asserted comparison with $c_{a,S}=a/(2\max\{c^{-1},SB\})$.
Every divergent curve eventually leaves $K'$ and hence has
infinite $g(t)$-length.
\end{proof}

The same argument applies to a proper holomorphic map, even
at points where its differential has a kernel.

\begin{proposition}\label{v9:prop:proper}
Let $p:M\to A$ be a proper holomorphic map between complex
manifolds. Suppose that $A$ carries a complete K\"ahler metric
$b$ with $H_b\le-\kappa<0$ outside a compact subset of $A$.
Then $g(t)$ is complete for every $t>0$.
Moreover, for every $[a,S]\Subset(0,\infty)$,
there exists $c_{a,S}>0$ such that
\[
    g(t)\geq c_{a,S}p^*b,
    \qquad a\leq t\leq S.
\]
\end{proposition}

\begin{proof}
Let $K\subset A$ be compact with $H_b\le-\kappa$ on
$A\setminus K$. Since $p^{-1}(K)$ is compact, it lies in the
interior of the closure $K'$ of a relatively compact open set
with smooth boundary. For $M$ compact we take $K'=M$.
For $[a,S]\Subset(0,\infty)$, \eqref{eq:map-smooth-limit} gives
$H_j=\tr_{g_j}p^*b\le B$ on $[a/2,S]\times K'$ for some $B>0$
and all sufficiently large $j$. On $D_j\setminus K'$,
\eqref{eq:exterior-map-trace} with rank bound $n$ gives
\[
 H_j(t,x)\le \frac{2}{a}\max\left\{\frac{2n}{(n+1)\kappa},SB\right\}
 \qquad(a\le t\le S).
\]
Here we take $\phi=0$ and the coefficient of $\theta_\nu$ in
\eqref{eq:weighted-schwarz-condition} equal to zero. Also, \eqref{eq:trace} gives the same bound on
components disjoint from $K'$. The right hand side also
bounds $B$. Since $0\le p^*b\le H_jg_j$ even at critical points,
passage to the limit gives the asserted tensor inequality.

If $\gamma$ is divergent, then $p\circ\gamma$ is divergent
because $p^{-1}(L)$ is compact for each compact $L\subset A$.
Completeness of $b$ gives
\[
 L_{g(t)}(\gamma)\ge\sqrt{c_{a,S}}\,L_b(p\circ\gamma)=\infty .
\]
\end{proof}

When the curvature bound holds everywhere, the comparison
constant can be chosen uniformly for a family of maps.

\begin{proposition}\label{prop:family-schwarz}
Let $f_\lambda:M\to(N_\lambda,b_\lambda)$
be a family of holomorphic maps with
$\operatorname{rank}_{\C}df_\lambda\le r$, where $r\ge1$,
and suppose that the K\"ahler metrics $b_\lambda$ satisfy
$H_{b_\lambda}\le-\kappa<0$ for a common $\kappa$.
For $v\in T_xM$ we put
\[
 F(x;v)=\sup_\lambda|d(f_\lambda)_x(v)|_{(b_\lambda)_{\R}},
 \qquad c_r=\frac{\kappa(r+1)}{2r}.
\]
Then
\begin{equation}\label{eq:family-schwarz}
 |v|_{g_{\R}(t)}^2\ge c_rt F(x;v)^2.
\end{equation}
If $L_F(\gamma)=\infty$ for every divergent curve $\gamma$,
then $g(t)$ is complete for every $t>0$.
\end{proposition}

\begin{proof}
By \eqref{eq:royden-coefficient} and
\eqref{eq:weighted-schwarz-tensor} with $\phi=A=0$ and $c=c_r$,
\[
 g_j(t)\ge c_rt f_\lambda^*b_\lambda \quad\text{on }D_j .
\]
Passing to the limit for each $\lambda$ and taking the supremum
gives \eqref{eq:family-schwarz}. Thus $F$ is finite and locally
bounded on $TM$. As a supremum of continuous functions that
are seminorms on each tangent space, $F$ is lower semicontinuous
and restricts to a seminorm on each $T_xM$.
By \eqref{eq:path-seminorm},
$L_{g(t)}(\gamma)\ge\sqrt{c_rt}\,L_F(\gamma)$.
The conclusion follows from the divergent curve criterion
in Section~\ref{sec:preliminaries}.
\end{proof}

Taking all holomorphic maps to the unit disc relates
the length bound of Theorem~\ref{thm:intro-car-stein}
to completeness. Integrating the supremum of the
infinitesimal norms along a curve gives a bound at
least as strong as taking the supremum of the
distances between its image endpoints.

\begin{corollary}\label{cor:caratheodory-length}
On the unit disc let
$b_\D$ be the complete K\"ahler metric with
$\Ric(b_\D)=-b_\D$. We put
\[
 F_C(x;v)=\sup_{f\in\mathcal O(M,\D)}|df_x(v)|_{(b_\D)_{\R}},
 \qquad
 c_M(x,y)=\sup_{f\in\mathcal O(M,\D)}d_{b_\D}(f(x),f(y)).
\]
Let $d_C^\ell=d_{F_C}$ be the length pseudodistance
of \eqref{eq:path-seminorm}. Then
\[
 |v|_{g_{\R}(t)}^2\ge t F_C(x;v)^2,\qquad
 c_M(x,y)\le d_C^\ell(x,y)\le t^{-1/2}d_{g(t)}(x,y).
\]
If either $c_M$ or $d_C^\ell$ is a complete metric inducing
the manifold topology, then $g(t)$ is complete for every $t>0$.

Let $T$ be a positive closed $(1,1)$-current on $M$ with
vanishing Lelong numbers. If on a connected unramified
holomorphic covering $\pi:\widetilde M\to M$ the canonical
evolution $g_{\pi^*T}$ is a limit as in \eqref{eq:map-smooth-limit}
of instantaneously complete solutions of \eqref{eq:main-flow} and either
distance hypothesis holds on $\widetilde M$, then $g_T$
is instantaneously complete on $M$.
\end{corollary}

\begin{proof}
Since $H_{b_\D}=-1$, \eqref{eq:family-schwarz} with
$r=\kappa=1$ gives the tangent vector inequality.
For every piecewise smooth path $\gamma$ from $x$ to $y$
and $f\in\mathcal O(M,\D)$,
\[
 d_{b_\D}(f(x),f(y))\le L_{b_\D}(f\circ\gamma)
 \le L_{F_C}(\gamma)\le t^{-1/2}L_{g(t)}(\gamma).
\]
Taking the supremum over $f$ and the infimum over $\gamma$
gives the distance inequalities. Every $d_{g(t)}$-Cauchy
sequence is therefore Cauchy for both pseudodistances.
Under either hypothesis it converges in the manifold topology,
hence also in $d_{g(t)}$.

Applying this argument on $\widetilde M$ gives completeness
of $g_{\pi^*T}(t)$. By \eqref{eq:regular-covering-potential},
$\pi^*g_T(t)=g_{\pi^*T}(t)$, so $g_T(t)$ is smooth and
positive. Completeness follows from Corollary~\ref{cor:v14-cover}.
\end{proof}

In the normalization \eqref{eq:metric-conventions},
\[
 b_\D=\frac{2\ii\,dz\wedge d\bar z}{(1-|z|^2)^2}.
\]
Indeed, $\Ric(b_\D)=-b_\D$ and the radial length element
is $2\,dr/(1-r^2)$. Along any curve the length element
dominates $2|dr|/(1-r^2)$, so every divergent curve has
infinite length.
Disc automorphisms preserve $b_\D$ by direct substitution.
For $h\in\mathcal O(\D,\D)$ with $h(0)=0$, the maximum
principle applied to $h(z)/z$ on $|z|\le r<1$ gives
$|h'(0)|\le1/r$. Letting $r\uparrow1$ and conjugating by
disc automorphisms gives $h^*b_\D\le b_\D$ for every
holomorphic self-map of $\D$. Thus on $\D$ the identity
realizes $F_C$, and $g_0(t)=tb_\D$ by
\eqref{R12:hyperconvex-zero-flow}. The coefficient $t$
in Corollary~\ref{cor:caratheodory-length} is therefore sharp.

For the infinitesimal Kobayashi pseudometric
\[
 F_K(x;v)=\inf\{|\xi|_{(b_\D)_{\R}}:
 h\in\mathcal O(\D,M),\ h(0)=x,\ \xi\in T_0\D,\ dh_0(\xi)=v\},
\]
we have $F_C\le F_K$ by applying the disc inequality to
$f\circ h$ for $f\in\mathcal O(M,\D)$.

The function $F_C$ is continuous on $TM$. Indeed, suppose that
$(x_j,v_j)\to(x,v)$. After passing to a subsequence realizing
the upper limit, we choose $f_j\in\mathcal O(M,\D)$ with
\[
 f_j(x_j)=0,\qquad F_C(x_j;v_j)\le
 |d(f_j)_{x_j}(v_j)|_{(b_\D)_{\R}}+1/j ,
\]
using a disc automorphism for the normalization. By the Cauchy
estimates and a diagonal argument, a further subsequence
converges locally uniformly, together with its first derivatives,
to a holomorphic function $f$ with $|f|\le1$ and $f(x)=0$.
The maximum principle gives $f(M)\subset\D$. Thus
\[
 \limsup_{j\to\infty}F_C(x_j;v_j)
 \le |df_x(v)|_{(b_\D)_{\R}}\le F_C(x;v).
\]
Lower semicontinuity follows from the supremum formula.

Positive definiteness of $F_C$ does not imply completeness
of $d_C^\ell$. On $\D^*=\D\setminus\{0\}$, every holomorphic
map to $\D$ extends holomorphically to $\D$ with values in
$\D$. Indeed, boundedness forces all negative Laurent
coefficients to vanish, and the maximum principle excludes
a boundary value at zero. Hence $F_C$ is the restriction
of the disc norm. The sequence $(1/j)_{j\ge2}$ is Cauchy
for $d_C^\ell$ by the radial length formula, but has no
limit in $\D^*$ since $d_C^\ell\ge d_{b_\D}|_{\D^*\times\D^*}$.

\subsection{Pluriharmonic functions}

For a real pluriharmonic function $u$, we estimate
$|u(x)-u(o)|$ by applying \eqref{heat:eq:harnack}
to $|b+u-u(o)|$, $b\in\R$. A logarithmic volume ratio controls
the heat evolution of $(u-u(o))^2$ at $o$.

\begin{proposition}\label{prop:pluriharmonic-length}
Let $\nu$ be a smooth positive volume form on $M$ satisfying
\eqref{eq:intro-density-condition}.
We set $\theta=\ddbar\log\nu$. Let $(D_j)$ be an exhaustion
of $M$ by relatively compact open sets and let $g_j$ be
instantaneously complete solutions of \eqref{eq:main-flow}
on $(0,\infty)\times D_j$. Suppose that $g_j\to g$ in
$C^\infty_{\rm loc}((0,\infty)\times M)$ for a smooth family
of K\"ahler metrics $g(t)$.

Let $u$ be a real pluriharmonic function on
$M$ satisfying $|du|_{\theta_{\R}}\leq L$.
Then, for every $0<a<t$ and $o,x\in M$,
\begin{equation}\label{eq:pluriharmonic-length}
\begin{aligned}
    |u(x)-u(o)|^2
    &\leq L^2\log\frac{g(t,o)^n}{a^n\nu(o)}\\
    &\quad\times
    \left(
        \exp\left(\frac{d_{g(t)}(o,x)^2}{t-a}\right)
        -1
    \right).
\end{aligned}
\end{equation}
\end{proposition}

\begin{proof}
We fix $0<a<t$ and $o,x\in M$. For all sufficiently large
$j$, a fixed path from $o$ to $x$ lies in $D_j$. On the
component containing this path we put
\[
 v=u-u(o),\qquad P_j=\partial_s-\Delta_{g_j(s)},\qquad
 J_j(s)=\log\frac{g_j(s)^n}{a^n\nu},\quad a\le s\le t.
\]
By \eqref{eq:volume} and \eqref{eq:log-density-evolution},
\[
 J_j(s)\ge n\log(s/a)\ge0,\qquad P_jJ_j=\tr_{g_j}\theta.
\]
Since $\ddbar u=0$, we have $P_jv=0$. By
\eqref{eq:real-complex-factors},
$2|\partial u|_\theta^2=|du|_{\theta_{\R}}^2\le L^2$.
Thus $2\ii\partial u\wedge\bar\partial u\le L^2\theta$
by Cauchy--Schwarz. Taking the trace and using
\eqref{eq:parabolic-product-chain}, we obtain
\[
 P_j(v^2+L^2J_j)=-2\Gamma_{g_j}(u)+L^2\tr_{g_j}\theta\ge0.
\]
Thus $v^2+L^2J_j$ is a nonnegative supersolution of
\eqref{eq:heat-equation} for $g_j$, with initial value at
least $v^2$ at $s=a$. On each smoothly bounded relatively
compact subdomain $D$
containing $o$, the Dirichlet solution $P^{D,j}_{a,s}(v^2)$
of \eqref{eq:heat-equation} has zero lateral trace and initial
value $v^2$. Hence \eqref{eq:weak-heat-comparison} gives
$P^{D,j}_{a,s}(v^2)\le v^2+L^2J_j$. Exhausting the component
and using \eqref{eq:minimal-heat-evolution} at $o$ gives
\[
 V_j:=P^j_{a,t}(v^2)(o)\le L^2J_j(t,o).
\]

Since $D_j\Subset M$, $v$ is bounded on $D_j$.
By \eqref{eq:complete-heat}, $P^j_{a,t}1=1$. Applying
\eqref{eq:heat-continuous-trace} to $v_\pm$ and
\eqref{eq:bounded-heat-comparison} to
$\pm(P^j_{a,s}v-v)$ gives $P^j_{a,t}v=v$.
For $\delta=v(x)$ and $A_j=\exp(d_{g_j(t)}(o,x)^2/(t-a))$,
\eqref{heat:eq:harnack} with $p=2$ gives, for every $b\in\R$,
\[
 \begin{aligned}
 (b+\delta)^2
 &=\bigl(P^j_{a,t}(b+v)(x)\bigr)^2
 \le\bigl(P^j_{a,t}(|b+v|)(x)\bigr)^2\\
 &\le A_j P^j_{a,t}\bigl((b+v)^2\bigr)(o)
 =A_j(b^2+V_j),
 \end{aligned}
\]
where the last equality uses $P^j_{a,t}v(o)=v(o)=0$.
For $x\ne o$ we have $A_j>1$. Taking $b=\delta/(A_j-1)$
yields
\[
 \delta^2\le(A_j-1)V_j\le(A_j-1)L^2J_j(t,o).
\]
For $x=o$ both sides vanish. Since
$J_j(t,o)\to\log(g(t,o)^n/(a^n\nu(o)))$,
\eqref{eq:distance-limsup} gives \eqref{eq:pluriharmonic-length}.
\end{proof}

A single family of functions or maps may control
escape only in some directions. Each of
\eqref{heat:eq:sharp_hyper}, \eqref{eq:family-schwarz}
and \eqref{eq:pluriharmonic-length} confines a metric
ball to a set defined by the corresponding family.
It suffices that the intersection of these three sets
be relatively compact.

\begin{theorem}\label{thm:combined-completeness}
Let $\nu$ be a smooth positive volume form on $M$ that satisfies
\eqref{eq:intro-density-condition}.
With $\theta=\ddbar\log\nu$, suppose that there exist three
nonempty families with the following properties.
\begin{enumerate}[label=\textup{(\roman*)}]
\item Real pluriharmonic functions $u_\alpha$ on $M$ satisfy
$|du_\alpha|_{\theta_{\R}}\le L$ for a common $L>0$.
\item The functions $\rho_\beta\in\PSH(M)$ satisfy
$-1\le\rho_\beta<0$ on $M$ and $-\rho_\beta\ge\delta$
on a fixed compact set $K\subset M$ with nonempty interior,
for some $\delta>0$ independent of $\beta$.
\item The holomorphic maps $f_\lambda:M\to(N_\lambda,b_\lambda)$
have complex rank at most $r\ge1$, and the K\"ahler metrics
$b_\lambda$ satisfy $H_{b_\lambda}\le-\kappa<0$ for a common
$\kappa$.
\end{enumerate}
Let $d_F$ be the length pseudodistance in \eqref{eq:path-seminorm}
for $F(x;v)=\sup_\lambda|d(f_\lambda)_x(v)|_{(b_\lambda)_{\R}}$.
Suppose that for some $o\in M$ and all $R,\varepsilon>0$,
\begin{equation}\label{eq:combined-sublevels}
 \left\{x\in M:
 \begin{aligned}
 &\sup_\alpha|u_\alpha(x)-u_\alpha(o)|\le R,\\
 &\inf_\beta(-\rho_\beta(x))\ge\varepsilon,\qquad d_F(o,x)\le R
 \end{aligned}
 \right\}\Subset M .
\end{equation}
Then every smooth limit $g$ as in
Proposition~\ref{prop:pluriharmonic-length} is complete
for every $t>0$.

If $M$ satisfies condition~\ref{cond:intro-exhaustion}
or~\ref{cond:intro-proper-map}, then every positive closed
$(1,1)$-current $T$ on $M$ with vanishing Lelong numbers
admits a unique instantaneously complete solution of
\eqref{eq:main-flow} on $(0,\infty)\times M$ with weak
initial current $T$. This solution is $g_T$.
\end{theorem}

\begin{proof}
First, $F$ is locally bounded on $TM$. In a coordinate ball
$B(z_0,2s)$, for $z\in B(z_0,s)$ and a Euclidean unit vector
$v$, we set $h(\zeta)=z+s\zeta v$ for $\zeta\in\D$.
Applying \eqref{eq:weighted-schwarz-tensor} to
$f_\lambda\circ h$ and the complete solution $t b_\D$ of
\eqref{eq:main-flow}, with $\phi=A=0$ and rank bound one,
gives $(f_\lambda\circ h)^*b_\lambda\le\kappa^{-1}b_\D$.
Thus $F(z;v)\le2/(s\sqrt\kappa)$ by the formula for $b_\D$
following Corollary~\ref{cor:caratheodory-length}.
As a supremum of continuous functions that are seminorms
on each tangent space, $F$ is lower semicontinuous and
restricts to a seminorm on each tangent space.

Let $g$ be as in Proposition~\ref{prop:pluriharmonic-length}.
We fix $0<a<t$, $R_0>0$ and put $c_r=\kappa(r+1)/(2r)$.
For $x\in\overline B_{g(t)}(o,R_0)$,
\eqref{eq:pluriharmonic-length} and \textup{(i)} give
\[
 \sup_\alpha|u_\alpha(x)-u_\alpha(o)|\le
 A_{R_0}:=L\left[
 \log\frac{g(t,o)^n}{a^n\nu(o)}
 \left(e^{R_0^2/(t-a)}-1\right)\right]^{1/2}.
\]
Indeed, $g(t,o)^n\ge t^n\nu(o)$ by \eqref{eq:volume}
and convergence at $(t,o)$.
By \textup{(ii)}, Proposition~\ref{prop:psh-length-comparison}
gives a single $c\in(0,1)$ in \eqref{heat:eq:sharp_hyper}
for all $\beta$. By \textup{(iii)}, \eqref{eq:family-schwarz}
and \eqref{eq:path-seminorm} apply. Hence on the same ball
\[
 \inf_\beta(-\rho_\beta)\ge
 \varepsilon_{R_0}:=\exp\left[-\left(\sqrt{\log(1/c)}
 +\frac{R_0}{\sqrt{2(t-a)}}\right)^2\right],\qquad
 d_F(o,x)\le\frac{R_0}{\sqrt{c_rt}} .
\]
Taking $R=\max\{A_{R_0},R_0/\sqrt{c_rt}\}$ and
$\varepsilon=\varepsilon_{R_0}$ in \eqref{eq:combined-sublevels}
gives compactness of $\overline B_{g(t)}(o,R_0)$, since it is
closed in $M$. Thus $g(t)$ is complete.

Under condition~\ref{cond:intro-exhaustion}
or~\ref{cond:intro-proper-map}, \eqref{eq:intro-density-condition}
gives assertion \textup{(iv)} of Theorem~\ref{R12:smooth}.
For every $T$ in the statement, that theorem gives the smooth
solution $g_T$ with weak initial current $T$ and the convergence
\[
 g_j\longrightarrow g_T\quad\text{in }
 C^\infty_{\rm loc}((0,\infty)\times M)
\]
for the complete solutions of Lemma~\ref{lem:closed-comparison}.
The first assertion gives completeness of $g_T(t)$ for $t>0$.
Uniqueness follows from \eqref{eq:scalar-lower} and
Theorem~\ref{v4:thm:comparison}.
\end{proof}

For a proper holomorphic map to $\C^N$, the real and imaginary
parts of its components will give \eqref{eq:combined-sublevels}.

\begin{corollary}\label{cor:proper-pluriharmonic}
Suppose that $M$ satisfies condition~\ref{cond:intro-exhaustion}
or~\ref{cond:intro-proper-map} and that a smooth positive
volume form $\nu$ on $M$ satisfies
\eqref{eq:intro-density-condition}. If there is a proper
holomorphic map $f:M\to\C^N$ such that
\[
 f^*g_{\mathrm{Euc}}\le C\theta,\qquad
 \theta=\ddbar\log\nu,\qquad C>0,
\]
then for every positive closed $(1,1)$-current $T$ on $M$
with vanishing Lelong numbers, $g_T$ is the unique
instantaneously complete solution of \eqref{eq:main-flow}
on $(0,\infty)\times M$ with weak initial current $T$.
\end{corollary}

\begin{proof}
Writing $f_k=u_k+\ii v_k$ for $1\le k\le N$, we obtain
from \eqref{eq:metric-conventions} and
\eqref{eq:euclidean-volume-convention}
\[
 2\sum_{k=1}^N(du_k\otimes du_k+dv_k\otimes dv_k)
 \le C\theta_{\R}.
\]
Hence the real pluriharmonic functions $u_k,v_k$ satisfy
\textup{(i)} of Theorem~\ref{thm:combined-completeness}
with $L=\sqrt{C/2}$. For \textup{(ii)} and \textup{(iii)}
we take $\rho\equiv-1$ and a constant map to $(\D,b_\D)$,
respectively. Then $d_F=0$ and every $x$ in
\eqref{eq:combined-sublevels} satisfies
\[
 \sum_{k=1}^N |f_k(x)-f_k(o)|^2\le2NR^2.
\]
The inverse image of this closed Euclidean ball is compact
by properness of $f$. Theorem~\ref{thm:combined-completeness}
therefore applies.
\end{proof}

A holomorphic map to a complex torus induces a map to
Euclidean space on the pullback of the universal covering.
For a compact source, the induced map is proper.

\begin{corollary}\label{cor:torus-induced-cover}
Let $X$ be a connected compact K\"ahler manifold of positive
dimension with a K\"ahler metric $\eta_X$ satisfying $\Ric(\eta_X)=-\eta_X$.
Let $b:X\to A=\C^N/\Lambda$ be a holomorphic map to a complex
torus such that $b^{-1}(y)$ is a finite set for every $y\in A$.
Let $X'$ be a connected component of $X\times_A\C^N$,
formed with the universal covering $\varpi:\C^N\to A$.

Then $X'$ is Stein and admits a complete K\"ahler--Einstein
metric with Einstein constant $-1$. Let $M=X'$ or $M=X'\times F$,
where $F$ is a connected compact K\"ahler manifold with a
K\"ahler--Einstein metric of Einstein constant $-1$.
For every positive closed $(1,1)$-current $T$ on $M$ with
vanishing Lelong numbers, $g_T$ is the unique instantaneously
complete solution of \eqref{eq:main-flow} on $(0,\infty)\times M$
with weak initial current $T$.
\end{corollary}

\begin{proof}
Let $p:X'\to X$ and $q:X'\to\C^N$ denote the two projections.
If $U\subset X$ is a connected open set such that $b(U)$
lies in an evenly covered open subset of $A$, then
the fiber product over $U$ is the disjoint union of the graphs
of $\sigma\circ b|_U$ over the local inverses $\sigma$ of $\varpi$.
Each graph lies in a single connected component. Since $X$
is connected, path lifting from a point of $X'$ gives $p(X')=X$.
Thus $p$ is an unramified holomorphic covering.
The metric $\eta_{X'}=p^*\eta_X$ satisfies
$\Ric(\eta_{X'})=-\eta_{X'}$ and is complete by
\cite[Corollary~6.24]{LeeRiemannian2018}.

The fiber product is closed in $X\times\C^N$, being the inverse
image of the diagonal under $(b,\varpi)$. Its component $X'$
is therefore closed. Since $X$ is compact, $q$ is closed and
$q^{-1}(K)=X'\cap(X\times K)$ is compact for every compact
$K\subset\C^N$. Moreover,
\[
 q^{-1}(z)\subset b^{-1}(\varpi(z))\times\{z\}.
\]
Thus $q$ is a finite holomorphic map in the sense of
\cite[Ch.~I, \S1, Definition~1, p.~45]{GrauertRemmert2004}.
Since $\C^N$ is Stein,
\cite[Ch.~V, \S1, Theorem~1(d), p.~125]{GrauertRemmert2004}
implies that $X'$ is Stein.

By \cite[Ch.~I, Theorem~6.18 and its proof]{DemaillyCADG},
$X'$ admits a smooth strictly plurisubharmonic exhaustion.
As in \hyperlink{krf-stein-exhaustion}{Subsection~\ref*{sec:stein-exhaustion-criterion}}, we take the components through
a fixed point of sublevel sets at regular values increasing to
$+\infty$ \cite[Theorem~6.10]{LeesmoothmanifoldBook}.
This gives
condition~\ref{cond:intro-exhaustion}.

Let $\omega_A$ be the flat form with
$\varpi^*\omega_A=g_{\mathrm{Euc}}$ as in
\eqref{eq:euclidean-volume-convention}. Compactness of $X$
gives $b^*\omega_A\le C\eta_X$ for some $C>0$. Since
$\varpi\circ q=b\circ p$,
\[
 q^*g_{\mathrm{Euc}}=p^*b^*\omega_A\le C\eta_{X'}.
\]
For $d=\dim_\C X'$ and $\nu=\eta_{X'}^d$ we have
$\ddbar\log\nu=-\Ric(\eta_{X'})=\eta_{X'}$.
Thus \eqref{eq:intro-density-condition} holds with equality
in the volume inequality, and
Corollary~\ref{cor:proper-pluriharmonic} applies to $q$.

For $M=X'\times F$ let $\pi_{X'}$ and $\pi_F$ be the projections.
We choose $\eta_F$ with $\Ric(\eta_F)=-\eta_F$. The product
metric $\eta_M=\pi_{X'}^*\eta_{X'}+\pi_F^*\eta_F$ is complete.
By \eqref{eq:ricci-product},
\[
 \Ric(\eta_M)=\pi_{X'}^*\Ric(\eta_{X'})+\pi_F^*\Ric(\eta_F)=-\eta_M.
\]

The surjection $\pi_{X'}$ is proper since $F$ is compact.
Its differential is the projection onto the first summand,
so there are no critical values. Since $\dim_\C X'>0$,
the exhaustion of $X'$ by these regular sublevels verifies
condition~\ref{cond:intro-proper-map} for $M$.

The proper map $Q=q\circ\pi_{X'}$ satisfies
\[
 Q^*g_{\mathrm{Euc}}\le C\pi_{X'}^*\eta_{X'}\le C\eta_M .
\]
For $\nu=\eta_M^{\dim_\C M}$ we have $\ddbar\log\nu=\eta_M$,
so Corollary~\ref{cor:proper-pluriharmonic} applies to $Q$.
\end{proof}

\begin{remark}\label{rem:torus-induced-cover}
Corollary~\ref{cor:torus-induced-cover} applies to arbitrary
positive closed $(1,1)$-currents with vanishing Lelong numbers
on $X'\times F$. For $T=\pi_{X'}^*T_{X'}$,
\eqref{eq:canonical-compact-factor} gives in addition
\[
 g_T(t)=\pi_{X'}^*g_{T_{X'}}(t)+t\pi_F^*\eta_F .
\]
Indeed, $v=0$ satisfies \eqref{R12:stat} with equality for
$\mu=\eta_{X'}^{\dim_\C X'}$, as required in
Proposition~\ref{prop:canonical-compact-factor}.
If $\dim_\C F>0$, the product is not Stein, since holomorphic
functions are constant on each compact connected fiber
$\{x\}\times F$ by the maximum principle.
\end{remark}

\subsection{Logarithmic volume estimates}
A smooth positive volume form $\Omega$ is \emph{flat} if
$\ddbar\log\Omega=0$, equivalently, if
$\log(\Omega/dV_{\rm E})$ is pluriharmonic in every
holomorphic coordinate chart.
For a solution $g(t)$ of \eqref{eq:main-flow},
\eqref{eq:log-density-evolution} then gives
\[
 (\partial_t-\Delta_{g(t)})\log\frac{g(t)^n}{\Omega}=0 .
\]
We use this identity to bound the variation of a logarithmic
volume ratio on metric balls.

\begin{proposition}\label{th:flat}
\label{v10:prop:flat-length}
Let $(D_j)$ be an exhaustion of $M$ and let $g_j$ be
instantaneously complete solutions of \eqref{eq:main-flow}
on $(0,\infty)\times D_j$ satisfying $g_j(t)^n\ge t^n\nu$
for a continuous positive volume form $\nu$ on $M$.
For a nonempty family of flat volume forms $\Omega_\alpha$
on $M$, we put
\[
 h_\alpha=\log\frac{\nu}{\Omega_\alpha},\qquad
 H(x)=\sup_\alpha h_\alpha(x).
\]
Suppose that $h_\alpha\ge0$ for all $\alpha$, that $H(o)<\infty$
for some $o\in M$ and that $\{H\le b\}\Subset M$ for every
$b\in\R$.

If a subsequence of $g_j$ converges to a family of K\"ahler
metrics $g(t)$ in $C^\infty_{\rm loc}((0,\infty)\times M)$,
then $g(t)$ is complete for every $t>0$.

For $\tau>0$, suppose that $g_j(\tau,o)^n/\nu(o)\le C$
for $j\ge j_0$, where $o\in D_j$ for $j\ge j_0$.
Then for each $R>0$ there is a compact $K_R\subset M$ such that
\[
 B_{g_j(\tau)}(o,R)\subset K_R
 \qquad j\ge j_0 .
\]
If $C$ and $j_0$ are independent of $\tau\in[a,S]\Subset(0,\infty)$,
then $K_R$ may be chosen independently of $\tau$ as well.

For a single flat form $\Omega$ it suffices that $\log(\nu/\Omega)$
be bounded below and that $\log(\nu/\Omega)\to+\infty$
as $x\to\infty$ in $M$.
\end{proposition}

\begin{proof}
For a single form with $\log(\nu/\Omega)\ge b$, replacing
$\Omega$ by $e^b\Omega$ makes $\log(\nu/\Omega)$ nonnegative.
For fixed $j,\alpha$ and $0<\varepsilon<S'$, we write
$g=g_j$, $P=\partial_t-\Delta_{g(t)}$ and set
\[
 L=1+\log\frac{g^n}{\varepsilon^n\Omega_\alpha},
 \qquad X=\log L,\qquad q=|\partial X|_g^2
 \quad(\varepsilon\le t\le S').
\]
By hypothesis $L\ge1+h_\alpha\ge1$. Since $\Omega_\alpha$
is flat, \eqref{eq:log-density-evolution},
\eqref{eq:scalar-lower} and \eqref{eq:parabolic-product-chain}
give
\[
 PL=0,\qquad L_t=-R_g\le n/t,\qquad PX=q .
\]
By \eqref{eq:evolving-bochner-real} and $PX=q$,
\[
 Pq=2\Re\langle\partial q,\partial X\rangle_g
     -\tfrac12|\nabla^2_{g_{\R}}X|_{g_{\R}}^2.
\]
Cauchy--Schwarz applied to the $2n$ eigenvalues of the real
Hessian and \eqref{eq:real-complex-factors} give
\[
 \tfrac12|\nabla^2_{g_{\R}}X|_{g_{\R}}^2
 \ge \frac{(\Delta_{g_{\R}}X)^2}{4n}
 =\frac{(\Delta_gX)^2}{n}.
\]
Since $X_t=L_t/L\leq n/t$ by $L\geq1$ and
$\Delta_g X=X_t-q$, we have $\Delta_g X\leq n/t-q$.
With $\mathcal D=P-2\Gamma_g(\cdot,X)$ this gives
\begin{equation}\label{eq:flat-gradient-differential}
 \mathcal D q\le -\frac{(q-n/t)_+^2}{n}
                  \le -\frac{q^2}{n}+\frac{2q}{t}.
\end{equation}
In Lemma~\ref{lem:max}\textup{(ii)} we take
\[
 Q=q,\qquad Z=\partial X,\qquad a=2,\quad d=1/n,\quad e=1 .
\]
Indeed, $|Z|_g=\sqrt q$ and \eqref{eq:flat-gradient-differential}
gives \eqref{eq:quadratic-differential-inequality}.
Since $g_j$ solves \eqref{eq:main-flow} and is complete on
each component of $D_j$, the hypotheses of Lemma~\ref{lem:dist}
hold there. Thus \eqref{eq:maximum-global} gives
$(t-\varepsilon)q\le3n$.

For $\tau>0$ we take $\varepsilon=\tau/2$ and $S'>\tau$.
Writing $X_{j,\alpha}(\tau,\cdot)$ for $X$ at this time
with this choice of $\varepsilon$, we have
\begin{equation*}
 \tag{\theequation a}\label{eq:flat-log-gradient}
 |dX_{j,\alpha}(\tau,\cdot)|_{g_{j,\R}(\tau)}^2
 =2q(\tau,\cdot)\le12n/\tau
\end{equation*}
by \eqref{eq:real-complex-factors}. Integrating along paths
from $o$ to $x$ in the component of $o$ and taking the
infimum of their lengths gives
\begin{equation}\label{eq:flat-path-control}
 \log(1+h_\alpha(x))\le X_{j,\alpha}(\tau,o)
       +\sqrt{12n/\tau}\,d_{g_j(\tau)}(o,x).
\end{equation}
If $g_j(\tau,o)^n/\nu(o)\le C$ for $j\ge j_0$, then
\[
 \begin{aligned}
 e^{X_{j,\alpha}(\tau,o)}
 &=1+\log\frac{g_j(\tau,o)^n}{\nu(o)}
       +n\log(2/\tau)+h_\alpha(o)\\
 &\le 1+\log C+n\log(2/\tau)+H(o)=:B_\tau .
 \end{aligned}
\]
Hence \eqref{eq:flat-path-control} gives
\[
 B_{g_j(\tau)}(o,R)\subset
 \left\{H\le B_\tau\exp\bigl(\sqrt{12n/\tau}\,R\bigr)-1\right\}
 \Subset M .
\]
The closure of this sublevel set is a possible $K_R$.
For a common $C$ and $j_0$ on $[a,S]$, replacing $\tau$
by $a$ in the upper bound gives a single compact set.

Finally, along any subsequence converging smoothly on compact
sets to a metric $g$, the bound at $(\tau,o)$ holds for every
fixed $\tau>0$. Each fixed $x\in M$ lies in the component of
$o$ in $D_j$ for all large $j$. By \eqref{eq:distance-limsup}
and \eqref{eq:flat-path-control},
\[
 1+H(x)\le B_\tau
       \exp\bigl(\sqrt{12n/\tau}\,d_{g(\tau)}(o,x)\bigr).
\]
Every closed $g(\tau)$-ball about $o$ is therefore compact,
which proves completeness.
\end{proof}

For example, suppose that $M$ satisfies
\ref{cond:intro-exhaustion} or \ref{cond:intro-proper-map}
and that $\nu$ satisfies \eqref{eq:intro-density-condition}.
For every positive closed $(1,1)$-current $T$ with
vanishing Lelong numbers, the flows in
Lemma~\ref{lem:closed-comparison} satisfy
\[
    \log\frac{g_j(t)^n}{t^n\nu}
       =\partial_t(U_j-I)\geq0
\]
by \eqref{eq:exhausted-flow} and the bound $F_j\geq0$
in that lemma. By
Theorem~\ref{R12:smooth} and Proposition~\ref{th:flat},
$g_T(t)$ is complete for every $t>0$ if a flat volume
form $\Omega$ on $M$ satisfies
\[
    \inf_M\log(\nu/\Omega)>-\infty,\qquad
    \log(\nu/\Omega)\longrightarrow+\infty
    \quad (x\to\infty\text{ in }M).
\]

\subsection{Logarithmic gradient estimates with a source term}

For the solutions $g_j$ of Lemma~\ref{lem:closed-comparison}
and a smooth positive volume form $\mu$ with $\theta_\mu=\ddbar\log\mu$,
\eqref{eq:log-density-evolution} gives
\[
 (\partial_s-\Delta_{g_j(s)})\log(g_j(s)^n/\mu)
 =\tr_{g_j(s)}\theta_\mu .
\]
To estimate the gradient in the presence of this source term,
we first justify integration by parts for each fixed $j$.

Let $g_j,h_j=C_j b_j,v_j$ and $d$ be as in the proof of
Lemma~\ref{lem:closed-comparison}. In the charts $\Phi_x$
following \eqref{eq:exhaustion-reference-volume}, the rescaling
\eqref{eq:fixed-boundary-charts} acts on the first $d$ coordinates.
In case~\ref{cond:intro-proper-map} the remaining coordinates
are the fiber coordinates. Near $\partial D_j$,
\[
 v_j\circ\Phi_x=v_j(x)-\log q_x,\qquad
 q_x=\frac{r_j\circ\Phi_x}{r_j(x)},\qquad \tfrac12\le q_x\le2 .
\]
The bounds for $q_x$ following \eqref{eq:exhaustion-reference-volume}, obtained as in the proof of
\eqref{eq:fixed-chart-bounds}, therefore bound every spatial
derivative of $v_j\circ\Phi_x$ of positive order.
By a fixed dilation and a finite collection of charts on the
compact remainder, we may take $\Phi_x(0)=x$ with $\Phi_x$
defined near $\overline B_2\subset\C^n$.

For $0<a<S$, the bounds for $\Phi_x^*b_j$ and
\eqref{eq:fixed-equivalence} give
\begin{equation}\label{eq:strip-chart-control}
 C^{-1}g_{\mathrm{Euc}}\le\Phi_x^*g_j(s)\le Cg_{\mathrm{Euc}}
 \quad\text{on }B_2,\qquad a/2\le s\le S ,
\end{equation}
where $C>1$ is independent of $x$. We apply
\cite[Corollary~1.2, (1-3)--(1-4), p.~492]{ShermanWeinkove2012}
on balls of fixed radius less than one centered in $B_1$,
with reference metric $g_{\mathrm{Euc}}$ and initial time $a/2$.
Since $s-a/2\ge a/2$ on $[a,S]$, all spatial derivatives of
$\Phi_x^*g_j$ are bounded on $[a,S]\times B_1$.
Differentiating $g^{-1}g=I$ and
$\partial_s g_{\alpha\bar\beta}
=\partial_\alpha\partial_{\bar\beta}\log\det g$
for $g=\Phi_x^*g_j$ gives all mixed derivative bounds by
induction. The constants may depend on $j,a,S$ and the order
of differentiation, uniformly in $x$.

Finally, \eqref{eq:fixed-equivalence} and
\eqref{eq:exhaustion-reference-volume} give
$e^{-Av_j}g_j(s)^n\le C e^{-(A-d-1)v_j}\nu$. Since $v_j\ge1$
and $D_j\Subset M$,
\begin{equation}\label{eq:strip-weight-volume}
 \sup_{a\le s\le S}\int_{D_j}e^{-Av_j}g_j(s)^n<\infty
 \qquad(A>d+1).
\end{equation}

\begin{lemma}\label{lem:adjoint-fisher}
Let $k(s)=g_{j,\R}(s)$ on
$[a,S]\Subset(0,\infty)$. We write $m=2n$.
Suppose that the Riemannian scalar curvature
$\mathcal R$ of $k(s)$ satisfies
$\mathcal R\geq-K$ for some $K\geq0$.

For $t\in(a,S]$ we set $k_r=k(t-r)$,
$0\leq r\leq t-a$. There exist smooth positive
solutions of the conjugate heat equation
\begin{equation}\label{eq:adjoint-heat}
    \partial_r w
    =\frac12(\Delta_{k_r}w-\mathcal Rw)
\end{equation}
such that the probability measures
\[
    d\lambda_r=w(r)\,dV_{k_r}
\]
satisfy
\begin{equation}\label{eq:adjoint-fisher}
 \int_{D_j}|d\log w|_{k_r}^2\,d\lambda_r\le\frac mr+K,
 \qquad 0<r\le t-a .
\end{equation}
For each $x\in D_j$ there is a sequence of such solutions
with $\lambda_0^{(\ell)}\rightharpoonup\delta_x$ against
bounded continuous functions.

For every smooth $u$ on $[a,t]\times D_j$ with
$u$, $|du|_{k(s)}$ and $Pu$ bounded, we have
\begin{equation}\label{eq:adjoint-duality}
    \frac{d}{dr}\int_{D_j}u(t-r)\,d\lambda_r
    =-\int_{D_j}(Pu)(t-r)\,d\lambda_r,
\end{equation}
where $P=\partial_s-\frac12\Delta_{k(s)}$.
\end{lemma}

\begin{proof}
We fix $A>A'>d+1$. Since $dV_{k(s)}=g_j(s)^n/n!$ by
\eqref{eq:euclidean-volume-convention} and the identity
following it, \eqref{eq:strip-weight-volume} gives
\[
 \sup_{a\le s\le S}\int_{D_j}e^{-A'v_j}\,dV_{k(s)}<\infty .
\]
In particular,
for every nonnegative integer $N$, we have
\begin{equation}\label{eq:adjoint-weighted-tail}
\begin{aligned}
    &\sup_{s\in[a,S]}
    \int_{\{v_j\geq R\}}
        (1+v_j)^N e^{-Av_j}\,dV_{k(s)}\\
    &\quad\leq
    \sup_{u\geq R}(1+u)^N e^{-(A-A')u}
    \sup_{s\in[a,S]}
        \int_{D_j}e^{-A'v_j}\,dV_{k(s)}
    \longrightarrow 0
\end{aligned}
\end{equation}
as $R\to\infty$.

For $0\le\chi\in C_c^\infty(D_j)$, $\chi\not\equiv0$, and
$\varepsilon>0$, we take
\[
 w(0)=c_\varepsilon(\chi+\varepsilon e^{-Av_j}),\qquad
 c_\varepsilon^{-1}=\int_{D_j}(\chi+\varepsilon e^{-Av_j})\,dV_{k_0}.
\]
Writing $w=e^{-Av_j}z$ in \eqref{eq:adjoint-heat} gives
\begin{equation}\label{eq:adjoint-conjugated}
\begin{aligned}
 \partial_r z=L_r z
 &:=\tfrac12\Delta_{k_r}z-A\langle dv_j,dz\rangle_{k_r}\\
 &\quad+\tfrac12(A^2|dv_j|_{k_r}^2-A\Delta_{k_r}v_j-\mathcal R)z .
\end{aligned}
\end{equation}
By \eqref{eq:strip-chart-control} and the derivative estimates
following it, $L_r$ is uniformly elliptic in the charts on $B_1$
and its coefficients have bounded derivatives of all orders.
The function $z_0=c_\varepsilon(e^{Av_j}\chi+\varepsilon)$
has bounded derivatives of every order in these charts and
$\inf_{D_j}z_0>0$.

Let $E_l\Subset D_j$ be smoothly bounded open sets exhausting
$D_j$. On $[0,t-a]\times E_l$ we solve
\[
 (\partial_r-L_r)y_l=L_r z_0,\qquad
 y_l(0)=0,\qquad y_l|_{\partial E_l}=0
\]
in the sense of \eqref{eq:heat-weak}. Indeed, with
$H=L^2(E_l,dV_{k_0})$ and $V=H^1_0(E_l)$, the additional
terms in the bilinear form are bounded by
$C_l\|y_l\|_V\|\varphi\|_H$ for $\varphi\in V$.
Young's inequality preserves the lower bound
$c_l\|y_l\|_V^2-C_l\|y_l\|_H^2$ in the proof of
\eqref{eq:heat-energy-bound}. The Galerkin construction in
Section~\ref{sec:minimal-heat} therefore applies.
For the difference $u$ of a subsolution and a supersolution
of \eqref{eq:adjoint-conjugated} with ordered initial and
lateral traces, the drift contributes at most
\[
 \tfrac12\int_{E_l}|du_+|_{k_r}^2\,dV_{k_r}
       +C_l\int_{E_l}u_+^2\,dV_{k_r}
\]
to the right side of \eqref{eq:dirichlet-energy-comparison}.
The zeroth-order term is bounded by $C_l\int_{E_l}u_+^2\,dV_{k_r}$. Thus Gronwall's inequality gives comparison
as in \eqref{eq:weak-heat-comparison}. For $B\ge\sup|L_r1|$,
comparison with spatially constant functions gives
\[
 e^{-Br}\inf_{D_j}z_0\le z_l:=z_0+y_l\le e^{Br}\sup_{D_j}z_0 .
\]

We verify the estimates at $r=0$. In a chart with
$\Phi_x(\overline B_{3/4})\subset E_l$ we use the proof of
\eqref{eq:local-heat-energy} with a spatial cutoff supported
in $B_{3/4}$. On integrating \eqref{eq:heat-pivot-energy}
for the product of the cutoff with $y_l$ or any iterated
spatial difference quotient of $y_l$, the initial term
vanishes. Indeed, for fixed sufficiently small increments
each such quotient is a finite linear combination of
translates of $y_l$, whose initial trace in $L^2$ is zero.
Thus \eqref{eq:local-heat-energy} holds from $r=0$ with
$G=0$ and $G_0=L_r z_0$ for $y_l$, without a cutoff in time.
In the induction following \eqref{eq:local-heat-energy},
the additional term in $G_0$ is the corresponding difference
quotient of $L_r z_0$, uniformly bounded by its spatial
derivatives. Applying that estimate on nested balls and
passing to weak limits as the increments vanish gives, for
every integer $h\ge0$ and $T=t-a$,
\[
 \|y_l\circ\Phi_x\|_{L^\infty(0,T;H^h(B_{1/2}))}
 +\|y_l\circ\Phi_x\|_{L^2(0,T;H^{h+1}(B_{1/2}))}\le C_h .
\]
Here $C_h$ is independent of $x,l$. Indeed, for concentric
balls $B'\Subset B$ and $|\delta|<\dist(B',\partial B)$,
\[
 \|D_\delta^i v\|_{L^2((0,T)\times B')}
 \le\|\partial_i v\|_{L^2((0,T)\times B)}
\]
by integration along coordinate segments and density.
This bounds the next difference quotient at each step,
and each commutator differentiates a coefficient at least once.

By \eqref{eq:adjoint-conjugated} the bound with $h+2$ in
place of $h$ gives $\partial_r z_l$ bounded in
$L^\infty(0,T;H^h(B_{1/2}))$ in these coordinates.
Thus $z_l$ is Lipschitz in time with values in every $H^h$
and has trace $z_0$. Repeated differentiation of
\eqref{eq:adjoint-conjugated} gives continuity and uniform
bounds for all time derivatives in every $H^h$ up to $r=0$.
Spatial Sobolev embedding, as in the proof of
\eqref{eq:heat-interior-energy}, gives the corresponding
pointwise bounds.

Each fixed chart satisfies the inclusion in $E_l$ for all
large $l$. A diagonal subsequence converges smoothly on compact
subsets of $[0,T]\times D_j$ to a solution $z$ of
\eqref{eq:adjoint-conjugated} with $z(0)=z_0$ and
$0<c\le z\le C$. The chart estimates pass to $z$ with the
same constants. Consequently all derivatives of $w$ are
$O(e^{-Av_j})$, and $f=-\log w=Av_j-\log z$ has bounded
derivatives of positive order. These bounds may depend on
$j,a,S$ and the initial density.

By \eqref{eq:real-volume-evolution} and \eqref{eq:adjoint-heat},
\[
    \partial_r(w\,dV_{k_r})
    =\frac12\Delta_{k_r}w\,dV_{k_r}.
\]
We fix a smooth function $0\leq\chi_0\leq1$ on
$[0,\infty)$, equal to $1$ on $[0,1]$ and to $0$
on $[2,\infty)$, and set $\zeta_R=\chi_0(v_j/R)$.
Properness of $v_j$ gives $\zeta_R\in C_c^\infty(D_j)$.
By \eqref{eq:strip-chart-control} and the derivative bounds
for $v_j\circ\Phi_x$, for $R\ge1$ we have
\begin{equation}\label{eq:adjoint-cutoff}
\begin{aligned}
 |d\zeta_R|_{k_r}+|\Delta_{k_r}\zeta_R|&\le C_{j,a,S}/R,\\
 \operatorname{supp}d\zeta_R&\subset\{R\le v_j\le2R\}.
\end{aligned}
\end{equation}
For any smooth $u$, integration by parts transfers
$\Delta_{k_r}$ from $w$ to $\zeta_R u(t-r)$ and gives
\begin{align}
    \frac{d}{dr}\int_{D_j}\zeta_R u(t-r)\,d\lambda_r
    &=-\int_{D_j}\zeta_R(Pu)(t-r)\,d\lambda_r
        \notag\\
    &\quad+\frac12\int_{D_j}
        \bigl(u\Delta_{k_r}\zeta_R
        +2\langle du,d\zeta_R\rangle_{k_r}\bigr)
        \,d\lambda_r.
    \label{eq:adjoint-cutoff-duality}
\end{align}
Here $u$, $du$ and $Pu$ are evaluated at $t-r$.
Since $w\le Ce^{-Av_j}$, \eqref{eq:strip-weight-volume}
bounds $\lambda_r(D_j)$ uniformly in $r$.
For bounded $u$, $|du|_{k(s)}$ and $Pu$, the second
integral on the right of \eqref{eq:adjoint-cutoff-duality}
is $O(R^{-1})$ by \eqref{eq:adjoint-cutoff}.
The integrals of $\zeta_Ru$ and $\zeta_RPu$ converge
uniformly in $r$ by \eqref{eq:adjoint-weighted-tail}.
Integrating \eqref{eq:adjoint-cutoff-duality} on $[0,r]$
and passing to the limit gives
\[
 \int_{D_j}u(t-r)\,d\lambda_r-\int_{D_j}u(t)\,d\lambda_0
 =-\int_0^r\!\int_{D_j}(Pu)(t-\sigma)\,d\lambda_\sigma\,d\sigma .
\]
For $u=1$ this gives $\lambda_r(D_j)=\lambda_0(D_j)=1$.
The inner integral is continuous as a uniform limit of
continuous functions, proving \eqref{eq:adjoint-duality}.

It remains to prove \eqref{eq:adjoint-fisher}.
We set $q=|df|^2$ and
\[
    \mathcal F(r)
    =\int_{D_j}(\mathcal R+q)\,d\lambda_r.
\]
All contractions below are taken with respect to $k_r$.
The bounds for the derivatives of $f$ and $\mathcal R$ imply
that $u(s)=(\mathcal R+q)(t-s)$ satisfies the hypotheses of
\eqref{eq:adjoint-duality}. In each spatial integration by
parts we insert $\zeta_R$ from \eqref{eq:adjoint-cutoff}.
The terms involving $d\zeta_R$ are bounded in absolute value
by $CR^{-1}\lambda_r(D_j)=C/R$. For the remaining terms we
use \eqref{eq:adjoint-weighted-tail}.

We derive the analogue of Perelman's variation formula
\cite[(1.3)--(1.4), pp.~5--6]{Perelman2002Entropy}
for $\partial_r k_r=\Ric_{\R}(k_r)$. In Perelman's
normalization $\partial_\tau k=-2\Ric_{\R}(k)$, so
$d\tau/dr=-1/2$. For $g=g_j(t-r)$, diagonalization in
a unitary frame gives $\mathcal R=2R_g$ and
$|\Ric_{\R}|^2=2|\Ric(g)|_g^2$. By
\eqref{eq:scalar-curvature-evolution},
\eqref{eq:real-complex-factors} and \eqref{eq:adjoint-heat},
\[
\begin{aligned}
    \partial_r\mathcal R
        &=-\frac12\Delta\mathcal R-|\Ric_{\R}|^2,\\
    \partial_r f
        &=\frac12(\Delta f-q+\mathcal R),\\
    \partial_r q
        &=-\Ric_{\R}(\nabla f,\nabla f)
            +2\langle df,d(\partial_r f)\rangle.
\end{aligned}
\]
By the Bochner formula
\cite[Problem~7-7, p.~223]{LeeRiemannian2018},
\[
 \tfrac12\Delta q=|\nabla^2 f|^2+
 \langle df,d\Delta f\rangle+\Ric_{\R}(\nabla f,\nabla f).
\]
Applying \eqref{eq:adjoint-duality} to
$u(s)=(\mathcal R+q)(t-s)$ and substituting gives
\[
\begin{aligned}
    \mathcal F'(r)
    &=\int_{D_j}
        \left(\partial_r+\frac12\Delta\right)
        (\mathcal R+q)\,d\lambda_r\\
    &=\int_{D_j}\bigl(
        -|\Ric_{\R}|^2+|\nabla^2 f|^2
        +2\langle df,d\Delta f\rangle\\
    &\hspace{26mm}
        -\langle df,dq\rangle
        +\langle df,d\mathcal R\rangle
        \bigr)\,d\lambda_r.
\end{aligned}
\]
Since $w=e^{-f}$, integration by parts gives
\[
    \int_{D_j}\Delta q\,d\lambda_r
    =\int_{D_j}\langle df,dq\rangle\,d\lambda_r.
\]
Thus, by the Bochner formula,
\[
\begin{aligned}
    &\int_{D_j}
        \bigl(2\langle df,d\Delta f\rangle
                    -\langle df,dq\rangle\bigr)
        \,d\lambda_r\\
    &\quad=-2\int_{D_j}
        \bigl(|\nabla^2 f|^2
              +\Ric_{\R}(\nabla f,\nabla f)\bigr)
        \,d\lambda_r.
\end{aligned}
\]
Integrating the divergence of
$w\,\Ric_{\R}(\nabla f,\cdot)^\sharp$ and using $dw=-w\,df$
and $\operatorname{div}\Ric_{\R}=\tfrac12d\mathcal R$
\cite[Proposition~7.18, (7.31), p.~209]{LeeRiemannian2018}
gives
\[
\begin{aligned}
    &\int_{D_j}\langle\Ric_{\R},\nabla^2 f\rangle
        \,d\lambda_r\\
    &\quad=\int_{D_j}
        \left(\Ric_{\R}(\nabla f,\nabla f)
            -\frac12\langle d\mathcal R,df\rangle\right)
        \,d\lambda_r.
\end{aligned}
\]
Substituting these two identities into the expression
for $\mathcal F'(r)$, we obtain
\[
    \mathcal F'(r)
    =-\int_{D_j}|\Ric_{\R}+\nabla^2 f|^2\,d\lambda_r.
\]

Similarly,
\[
    \int_{D_j}\Delta f\,d\lambda_r
    =\int_{D_j}|df|^2\,d\lambda_r.
\]
Applying $|B|^2\ge(\tr_{k_r} B)^2/m$ to
$B=\Ric_{\R}+\nabla^2 f$ and then Cauchy--Schwarz with
respect to the probability measure $\lambda_r$, we obtain
\[
\begin{aligned}
    \mathcal F'(r)
    &\leq-\frac1m\int_{D_j}
                (\mathcal R+\Delta f)^2\,d\lambda_r\\
    &\leq-\frac1m
        \left(\int_{D_j}
                (\mathcal R+\Delta f)\,d\lambda_r\right)^2\\
    &=-\frac1m\mathcal F(r)^2.
\end{aligned}
\]
If $\mathcal F(r)>0$, monotonicity implies that
$\mathcal F$ is positive on $[0,r]$. Integrating
$(1/\mathcal F)'\geq1/m$ gives
$\mathcal F(r)\leq m/r$. The same upper bound holds
trivially when $\mathcal F(r)\leq0$. Therefore, since
$\mathcal R\geq-K$,
\[
    \int_{D_j}|d\log w|^2\,d\lambda_r
    \leq\mathcal F(r)+K
    \leq\frac mr+K.
\]
This proves \eqref{eq:adjoint-fisher}.

For $x\in D_j$ we choose $0\le\chi_\ell\in C_c^\infty(D_j)$
supported in coordinate balls centered at $x$ of radii
decreasing to zero, with $\int_{D_j}\chi_\ell\,dV_{k_0}=1$.
Taking $\chi=\chi_\ell$ and $\varepsilon=1/\ell$, we obtain
for every bounded continuous $\varphi$ on $D_j$
\[
 c_{1/\ell}=\left(1+\ell^{-1}\int_{D_j}e^{-Av_j}\,dV_{k_0}\right)^{-1}
 \longrightarrow1,\qquad
 \int_{D_j}\varphi\,d\lambda_0^{(\ell)}\longrightarrow\varphi(x)
 .
\]
Indeed, the oscillation of $\varphi$ on the support of
$\chi_\ell$ converges to zero, and the second summand in
$w(0)$ has integral $O(\ell^{-1})$.
\end{proof}

In the next estimate, integration by parts transfers a spatial
derivative from the source to the other factors in the integral.
We use \eqref{eq:adjoint-fisher} for the derivative of the
density.

\begin{proposition}\label{prop:log-gradient-source}
Let $k(s)=g_{j,\R}(s)$ on
$[a,S]\Subset(0,\infty)$. We set
$P=\partial_s-\frac12\Delta_{k(s)}$.
Let $J\ge1$ be smooth on $[a,S]\times D_j$. We set
$X=\log J$. Suppose that
\begin{equation}\label{eq:source-spatial-bounds}
 \sup_{[a,S]\times D_j}
 \bigl(|dX|_{k(s)}+|\nabla^2_{k(s)}X|_{k(s)}\bigr)<\infty .
\end{equation}
This bound may depend on $j$.

Suppose that
\[
    X_s\leq A,\qquad
    \left|\frac{PJ}{J}\right|\leq B,
    \qquad \mathcal R\geq-K,
\]
where $A,B,K\geq0$. Then
\begin{equation}\label{eq:log-gradient-source}
    \sup_{a<s\leq S}\ \sup_{D_j}
    (s-a)|d\log J|_{k(s)}^2
    \leq C,
\end{equation}
where
\[
    C=C\bigl(2n,(S-a)A,(S-a)B,(S-a)K\bigr).
\]
\end{proposition}

\begin{proof}
Let $L=S-a$. The rescaling $\widehat k(\sigma)=L^{-1}k(a+L\sigma)$
and $\widehat J(\sigma)=J(a+L\sigma)$, $0\leq\sigma\leq1$, replaces
$(A,B,K)$ by $(LA,LB,LK)$ and $|dX|_k^2$ by $L|dX|_k^2$.
We now work on $[0,1]$, omitting hats and using $A,B,K$ for
the rescaled constants. For $t\in(0,1]$ we apply
Lemma~\ref{lem:adjoint-fisher} at the original time $a+Lt$.
With $m=2n$, the rescaled density and measure are
\[
 \widehat w(r)=L^{m/2}w(Lr),\qquad
 d\widehat\lambda_r=\widehat w(r)\,dV_{\widehat k(t-r)}
 =d\lambda_{Lr},\qquad 0\le r\le t.
\]
Substitution gives \eqref{eq:adjoint-heat} and
\eqref{eq:adjoint-cutoff-duality} for the rescaled family.
The left side of \eqref{eq:adjoint-fisher} is multiplied
by $L$, so its bound is $L(m/(Lr)+K_{\rm orig})=m/r+K$,
where $K_{\rm orig}$ denotes the original curvature constant.

We put $V=PJ/J$, $q=|dX|_k^2$, $D=|\nabla_k^2X|_k$ and
$P=\partial_s-\tfrac12\Delta_k$, with all norms taken
with respect to $k(s)$.
By \eqref{eq:parabolic-product-chain} and
\eqref{eq:evolving-bochner-real},
\begin{equation}\label{eq:source-bochner}
\begin{aligned}
    PX&=V+\frac12q,\\
    \Delta X&\leq2(A+B)-q,\\
    Pq&=-D^2+\langle dX,dq\rangle
                 +2\langle dX,dV\rangle.
\end{aligned}
\end{equation}
Consequently,
\[
    D^2\geq\frac1m
        \bigl(q-2(A+B)\bigr)_+^2
    \geq\frac{q^2}{2m}
        -\frac{4(A+B)^2}{m}.
\]

For $p=8m+2$, Young's inequality gives
\[
 p q^{p-1/2}|dq|\le
 \tfrac{p(p-1)}4 q^{p-2}|dq|^2+\tfrac p{p-1}q^{p+1}.
\]
By \eqref{eq:source-bochner} and
\eqref{eq:parabolic-product-chain},
\begin{equation}\label{eq:source-moment-identity}
\begin{aligned}
 P(q^p)&=H+2p q^{p-1}\langle dX,dV\rangle,\\
 H&=p q^{p-1}(\langle dX,dq\rangle-D^2)
       -\tfrac{p(p-1)}2 q^{p-2}|dq|^2 .
\end{aligned}
\end{equation}
Using $D^2\ge q^2/(2m)-4(A+B)^2/m$ for half of the
term $-p q^{p-1}D^2$, we obtain, with
$c=p/(4m)-p/(p-1)>0$,
\begin{equation}\label{eq:source-gradient-power}
\begin{aligned}
    P(q^p)
    &\leq-\frac p2q^{p-1}D^2
          -c q^{p+1}+Cq^{p-1}\\
    &\quad+2p q^{p-1}\langle dX,dV\rangle,
\end{aligned}
\end{equation}
where $c>0$ and $C$ depend only on
$m,A,B$.

By \eqref{eq:source-spatial-bounds},
\[
 M_*:=\sup_{0<s\le1}\sup_{D_j}s q(s)<\infty .
\]
If $M_*=0$ the estimate
holds. Otherwise we fix $t\in(0,1]$ and $x\in D_j$ with
$tq(t,x)>3M_*/4$. For the rescaled probabilities
$d\lambda_r=w(r)dV_{k(t-r)}$ of Lemma~\ref{lem:adjoint-fisher},
we set
\[
 M_p(r)=\int_{D_j}q(t-r)^p\,d\lambda_r,\qquad 0\le r\le t .
\]
Since $q(t)^p$ is bounded and continuous, the convergence
of the initial measures in Lemma~\ref{lem:adjoint-fisher}
allows us to choose $\lambda_0$ with $t^pM_p(0)\ge(M_*/2)^p$. In the integrals
below $X,q,D,V,H$ are evaluated at $s=t-r$.

With $\zeta_R$ as in \eqref{eq:adjoint-cutoff}, we set
\[
 I_R(r)=2p\int_{D_j}\zeta_Rq^{p-1}\langle dX,dV\rangle\,d\lambda_r .
\]
Integration by parts on the support of $\zeta_R$ gives
\[
\begin{aligned}
 I_R(r)={}&-2p\int_{D_j}\zeta_R V
 \bigl(q^{p-1}\Delta X+(p-1)q^{p-2}\langle dq,dX\rangle\\
 &\hspace{37mm}+q^{p-1}\langle d\log w,dX\rangle\bigr)\,d\lambda_r\\
 &-2p\int_{D_j} Vq^{p-1}\langle d\zeta_R,dX\rangle\,d\lambda_r .
\end{aligned}
\]
For fixed $j$ and initial density, $|d\log w|$ is bounded
by the construction in Lemma~\ref{lem:adjoint-fisher}.
Since $|dq|\le2\sqrt q D$ and $|\Delta X|\le\sqrt m D$,
\eqref{eq:source-spatial-bounds} bounds the integrand of the
first integral uniformly in $R,r$. By
\eqref{eq:adjoint-weighted-tail} and \eqref{eq:adjoint-cutoff},
$I_R\to I$ uniformly on $[0,t]$, where $I$ is the expression
on the right with $\zeta_R$ replaced by $1$.

The first two summands in that integral are bounded in
absolute value, after multiplication by $2p|V|$, by
$2pB(\sqrt m+2(p-1))q^{p-1}D$. Young's inequality for this
product and Cauchy--Schwarz with \eqref{eq:adjoint-fisher}
for the last summand give, for $r>0$,
\begin{equation}\label{eq:source-integral-control}
\begin{aligned}
 |I(r)|\le{}&\tfrac p2\int_{D_j}q^{p-1}D^2\,d\lambda_r
       + C\int_{D_j}q^{p-1}\,d\lambda_r\\
 &+2pB\bigl(\sup_{D_j}q(t-r)\bigr)^{p-1/2}
                           (m/r+K)^{1/2}.
\end{aligned}
\end{equation}
For $0\le u<v\le t/2$ we integrate
\eqref{eq:adjoint-cutoff-duality} with test function $q^p$.
By \eqref{eq:source-moment-identity} the integral of
$\zeta_R P(q^p)$ is $\int_{D_j}\zeta_R H\,d\lambda_r+I_R(r)$.
By \eqref{eq:source-spatial-bounds}, $H,q^p$ and $d(q^p)$
are bounded for fixed $j$, so the terms involving derivatives
of $\zeta_R$ are $O(R^{-1})$ by \eqref{eq:adjoint-cutoff}.
Letting $R\to\infty$ and using $I_R\to I$ uniformly, we obtain
\[
 M_p(v)-M_p(u)
 =-\int_u^v\left(\int_{D_j}H\,d\lambda_r+I(r)\right)dr .
\]
Thus $M_p$ is absolutely continuous on $[0,t/2]$.
By \eqref{eq:source-moment-identity}, the terms involving $\int q^{p-1}D^2\,d\lambda_r$ cancel
in the lower bound for $M_p'$ obtained from
\eqref{eq:source-gradient-power} and
\eqref{eq:source-integral-control}. Since
$\sup_{D_j}q(t-r)\le2M_*/t$ for $0\le r\le t/2$,
for almost every $r\in(0,t/2)$ we have
\[
\begin{aligned}
 M_p'(r)&\ge c\int_{D_j}q^{p+1}\,d\lambda_r
            -C\int_{D_j}q^{p-1}\,d\lambda_r\\
 &\quad-C(2M_*/t)^{p-1/2}(r^{-1/2}+\sqrt K).
\end{aligned}
\]
Using $Cq^{p-1}\le(c/2)q^{p+1}+C'$ and Jensen's inequality
for $\lambda_r$, we obtain, with $c_1=c/2$,
\[
 M_p'(r)\ge c_1 M_p(r)^{1+1/p}
   -C\bigl[1+(2M_*/t)^{p-1/2}(r^{-1/2}+\sqrt K)\bigr].
\]
For $y(\sigma)=t^pM_p(t\sigma)$, $0\le\sigma\le1/2$, this gives
\[
\begin{aligned}
 y'&\ge c_1 y^{1+1/p}-E(\sigma),\\
 E(\sigma)&=C\bigl[t^{p+1}+(2M_*)^{p-1/2}
         (t\sigma^{-1/2}+t^{3/2}\sqrt K)\bigr].
\end{aligned}
\]
Since $t\le1$ and $y(0)\ge(M_*/2)^p$,
\[
 \int_0^{1/2}E(\sigma)\,d\sigma
 \le C_{m,A,B,K}(1+M_*^{p-1/2})\le\tfrac12 y(0)
\]
whenever $M_*$ exceeds a constant depending only on $m,A,B,K$.
In this case
\[
 y(\sigma)\ge z(\sigma):=\tfrac12y(0)
       +c_1\int_0^\sigma y(\alpha)^{1+1/p}\,d\alpha>0 .
\]
Thus $(z^{-1/p})'\le-c_1/p$, and
\[
 \frac{c_1}{2p}\le z(0)^{-1/p}\le\frac{2^{1+1/p}}{M_*}.
\]
In either case $M_*$ is bounded in terms of $m,A,B,K$ only.
Returning to $[a,S]$ gives \eqref{eq:log-gradient-source}.
\end{proof}

For $J_j=1+\log(g_j^n/(a_0^n\mu))$ the source is
$\tr_{g_j}\theta_\mu$ by \eqref{eq:log-density-evolution}.
We bound its ratio to $J_j$ by comparing $\theta_\mu$
with a sum of pullbacks of K\"ahler metrics.

\begin{corollary}\label{cor:log-volume-source}
Let $\nu$ be a smooth positive volume form
on $M$ satisfying
$\theta_\nu>0$ and $\theta_\nu^n\geq\nu$,
and let $g_j(t)$ be the complete solutions
constructed in Lemma~\ref{lem:closed-comparison}.

Suppose that $\mu$ is a smooth positive
volume form on $M$ with $\mu\leq\nu$.
Assume that there exist finitely many
holomorphic maps
\[
    f_\lambda:M\longrightarrow(N_\lambda,b_\lambda),
    \qquad 1\leq\lambda\leq k,
\]
where each $b_\lambda$ is a K\"ahler metric
of nonpositive holomorphic sectional curvature,
such that
\begin{equation}\label{eq:source-curvature-comparison}
    c_0\beta\leq\theta_\mu\leq C_0\beta,
    \qquad
    \beta=\sum_{\lambda=1}^k f_\lambda^*b_\lambda,
\end{equation}
for constants $0<c_0\leq C_0$.

We fix $a_0>0$ and set
\[
    J_j(s)=1+\log\frac{g_j(s)^n}{a_0^n\mu},
    \qquad s\geq a_0.
\]
Then
\begin{equation}\label{eq:source-trace}
    c_0(s-a_0)\tr_{g_j(s)}\beta\leq J_j(s),
    \qquad s>a_0.
\end{equation}
Moreover, on every interval
$[a,S]\Subset(a_0,\infty)$, there exists a
constant $C_{a,S}$, independent of $j$,
such that
\begin{equation}\label{eq:log-volume-source-bound}
    |d\log J_j|_{g_{j,\R}}
    +|P_j\log J_j|
    \leq C_{a,S},
\end{equation}
where $P_j=\partial_s-\Delta_{g_j(s)}$.
\end{corollary}

\begin{proof}
By \eqref{eq:volume} and $\mu\leq\nu$,
we have
\[
    J_j(s)\geq1+\log\frac{\nu}{\mu}
                   +n\log\frac{s}{a_0}\geq1.
\]
By \eqref{eq:log-density-evolution},
$P_jJ_j=\tr_{g_j}\theta_\mu$. Writing
\[
 H_j=\tr_{g_j}\beta
     =\sum_{\lambda=1}^k
       \tr_{g_j}(f_\lambda^*b_\lambda),
\]
we obtain $P_jH_j\le0$ by applying the first
inequality of \eqref{eq:parabolic-schwarz}
to each $f_\lambda$ with curvature upper bound zero.
Consequently, \eqref{eq:source-curvature-comparison}
gives
\[
 P_j\bigl(c_0(s-a_0)H_j-J_j\bigr)
 \le c_0H_j-\tr_{g_j}\theta_\mu\le0.
\]
On $[a_0,S]\times D_j$, $H_j$ is bounded for fixed $j$ by
\eqref{eq:fixed-equivalence}, $h_j\ge\theta_\nu$ and
smoothness of $\beta$ near $\overline D_j$.
Thus $c_0(s-a_0)H_j-J_j$ is a subsolution of
\eqref{eq:heat-equation} for $g_j$, bounded above on
$[a_0,S]\times D_j$ and at most $-1$ at $s=a_0$. Lemma~\ref{lem:max}\textup{(iii)} on each
component gives \eqref{eq:source-trace}. In particular,
\[
    0\leq\frac{P_jJ_j}{J_j}
    \leq\frac{C_0}{c_0(s-a_0)}.
\]

Let $a_1=(a_0+a)/2$. By \eqref{eq:scalar-lower},
\eqref{eq:real-complex-factors} and $J_j\ge1$, on $[a_1,S]$,
\[
 \partial_s\log J_j=-R_{g_j}/J_j\le n/a_1,\qquad
 R_{g_{j,\R}}\ge-2n/a_1 .
\]
To verify \eqref{eq:source-spatial-bounds}, we use
\eqref{eq:exhaustion-reference-volume} to write
\[
 J_j=1-n\log a_0+(d+1)v_j+\ell_j+\log(\nu/\mu)
                   +\log(g_j^n/b_j^n).
\]
In the charts of \eqref{eq:strip-chart-control} the last
ratio equals $\det(\Phi_x^*g_j)/\det(\Phi_x^*b_j)$.
The estimates following \eqref{eq:exhaustion-reference-volume}
and \eqref{eq:strip-chart-control}, with $a_1$ in place of $a$,
bound both matrices, their inverses and their first two
spatial derivatives on $B_1$. The functions $\ell_j$ and
$\log(\nu/\mu)$ are smooth up to $\partial D_j$, and the
first two derivatives of $\Phi_x$ and $v_j\circ\Phi_x$ are
bounded uniformly in $x$ for fixed $j$. Since $J_j\ge1$,
the first two spatial derivatives of $\log J_j$ are bounded
in the same charts. The Christoffel symbols of
$\Phi_x^*g_{j,\R}$ are bounded there as well, giving
\eqref{eq:source-spatial-bounds}.

We may therefore apply
Proposition~\ref{prop:log-gradient-source}
on $[a_1,S]$ with
\[
    A=\frac n{a_1},\qquad
    B=\frac{C_0}{c_0(a_1-a_0)},\qquad
    K=\frac{2n}{a_1}.
\]
Since these constants are independent of $j$,
there exists a constant $C$, independent of $j$,
such that
\[
    (s-a_1)|d\log J_j|_{g_{j,\R}}^2\leq C,
    \qquad a_1<s\leq S.
\]
In particular,
\[
    |d\log J_j|_{g_{j,\R}}^2
    \leq\frac{C}{a-a_1}
    \qquad\text{on }[a,S].
\]

By \eqref{eq:parabolic-product-chain} and
\eqref{eq:real-complex-factors},
\[
 P_j\log J_j
 =\frac{P_jJ_j}{J_j}+\frac12|d\log J_j|_{g_{j,\R}}^2,
\]
so \eqref{eq:source-trace} and \eqref{eq:source-curvature-comparison}
give \eqref{eq:log-volume-source-bound} together with the
gradient estimate from Proposition~\ref{prop:log-gradient-source}.
\end{proof}

\subsection{Continuation of local inverse branches}
\label{sec:local-continuation}

Let $\pi:M\to X$ be a locally biholomorphic map of connected
complex manifolds of dimension $n$. To deduce convergence
of a curve $\gamma$ from that of $\pi\circ\gamma$, we
construct an inverse branch on a ball containing
$\pi(\gamma(s))$ for all $s$ sufficiently close to the
endpoint. The essential point is to bound the radius from
below independently of the exhaustion index.

\begin{lemma}\label{lem:local-continuation}
Let $\{D_j\}$ be an exhaustion of $M$, and let
$G_j$ be complete K\"ahler metrics on $D_j$
converging in $C^\infty_{\mathrm{loc}}(M)$ to
a K\"ahler metric $G$. Let $U$ be a coordinate
ball in $X$, and suppose there are smooth functions
$L_j\geq1$ on $D_j\cap\pi^{-1}(U)$ converging
locally smoothly to $L$ on $\pi^{-1}(U)$.

Suppose that
\[
    |d\log L_j|_{G_{j,\R}}\leq C
\]
and that, for every $A>1$,
\begin{equation}\label{eq:local-continuation-comparison}
    G_j\asymp\pi^*g_{\mathrm{Euc}}
    \quad\text{on }
    D_j\cap\pi^{-1}(U)\cap\{L_j\leq A\},
\end{equation}
with comparison constants independent of $j$.

Then every locally piecewise smooth curve of finite
$G$-length whose projection converges to a point
of $U$ converges in $M$.
\end{lemma}

\begin{proof}
Let $\gamma:[0,\ell)\to M$ be a locally
piecewise smooth curve of finite $G$-length
such that
\[
    \lim_{s\uparrow\ell}\pi(\gamma(s))=p\in U.
\]
The local convergence of $G_j$ and $L_j$
gives
\[
    |d\log L|_{G_{\R}}\leq C
    \quad\text{on }\pi^{-1}(U).
\]
We choose $s_1<\ell$ such that the projection of
$\gamma([s_1,\ell))$ is contained in $U$.
Integrating the preceding gradient estimate along
$\gamma$ gives
\[
    \log L(\gamma(s))
    \leq \log L(\gamma(s_1))
        +C\,L_G(\gamma|_{[s_1,s]}),
    \qquad s_1\leq s<\ell.
\]
Since $\gamma$ has finite $G$-length, the right-hand
side is uniformly bounded. We may therefore choose
$A>1$ such that
\[
    \sup_{s_1\leq s<\ell}L(\gamma(s))<A.
\]

Let $B\Subset U$ be a coordinate ball containing $p$.
Distances and balls in these coordinates refer to the
real metric $g_{\mathrm{Euc},\R}$ given by
\eqref{eq:metric-conventions} and
\eqref{eq:euclidean-volume-convention}.
By \eqref{eq:local-continuation-comparison} with $2A$
in place of $A$,
there exists $C_A>0$, independent of $j$,
such that
\[
    |v|_{G_{j,\R}}
    \leq C_A|d\pi(v)|_{g_{\mathrm{Euc},\R}}
\]
on $D_j\cap\pi^{-1}(U)\cap\{L_j\leq2A\}$.
Let $r>0$ satisfy
\[
    r<\dist_{\mathrm{Euc}}(B,\partial U),
    \qquad CC_A r<\log2.
\]

We fix $x\in D_j\cap\pi^{-1}(B)$ with $L_j(x)\le A$.
For $y\in B_{\mathrm{Euc}}(\pi(x),r)$, we set
\[
 c_y(u)=(1-u)\pi(x)+uy,\qquad 0\le u\le1,
\]
and define
\[
 \tau_y=\sup\left\{
 \begin{array}{@{}l@{}}
 \tau\in(0,1]:\ \text{there exists }
 \alpha\in C([0,\tau],D_j)\\
 \text{with }\alpha(0)=x,\quad
 \pi\circ\alpha=c_y|_{[0,\tau]}
 \end{array}
 \right\}.
\]
Since $\pi$ is locally biholomorphic at $x$,
we have $\tau_y>0$.

If $\alpha_i:[0,\tau_i]\to D_j$, $i=1,2$,
are two such lifts, then
\[
 \{u\in[0,\min\{\tau_1,\tau_2\}]:
       \alpha_1(u)=\alpha_2(u)\}
\]
contains $0$, is closed by continuity and is
relatively open by local injectivity of $\pi$.
Hence $\alpha_1=\alpha_2$ on
$[0,\min\{\tau_1,\tau_2\}]$.
Their restrictions therefore determine a unique
smooth curve
\[
 \alpha_y:[0,\tau_y)\longrightarrow D_j,
 \qquad
 \alpha_y(0)=x,\qquad
 \pi\circ\alpha_y=c_y|_{[0,\tau_y)}.
\]
Indeed, locally $\alpha_y$ is the composition of
$c_y$ with a holomorphic inverse of $\pi$.

Whenever $L_j\circ\alpha_y\le2A$ on $[0,u]$,
\eqref{eq:local-continuation-comparison} gives
\[
 |\dot\alpha_y(v)|_{G_{j,\R}}
 \le C_A|\dot c_y(v)|_{g_{\mathrm{Euc},\R}}
 \le C_A r,\qquad 0\le v\le u.
\]
Integrating $|d\log L_j|_{G_{j,\R}}\le C$ along
$\alpha_y|_{[0,u]}$, we obtain
\[
 L_j(\alpha_y(u))
 \le L_j(x)e^{CC_Aru}
 \le Ae^{CC_Ar}<2A.
\]
By continuity,
$L_j(\alpha_y(u))<2A$ for every $u<\tau_y$.
Consequently,
\[
 d_{G_j}(\alpha_y(u),\alpha_y(v))
 \le C_A r|u-v|,
 \qquad 0\le u,v<\tau_y.
\]

Completeness of $G_j$ gives a point $x_y\in D_j$
such that
\[
 \lim_{u\uparrow\tau_y}\alpha_y(u)=x_y,
 \qquad \pi(x_y)=c_y(\tau_y).
\]
If $\tau_y<1$, a local holomorphic inverse of
$\pi$ taking $c_y(\tau_y)$ to $x_y$ extends
$\alpha_y$ to $[0,\tau_y+\varepsilon]$
for some $\varepsilon>0$, contradicting the
definition of $\tau_y$. Thus $\tau_y=1$.
Extending $\alpha_y$ continuously to $[0,1]$,
we set
\[
 \sigma:B_{\mathrm{Euc}}(\pi(x),r)\longrightarrow D_j,
 \qquad \sigma(y)=\alpha_y(1).
\]
Then $\pi\circ\sigma=\id$ and $\sigma(\pi(x))=x$.

For fixed $y$ we subdivide $[0,1]$ into finitely many closed
subintervals on each of which the lifted curve lies in an
open set mapped biholomorphically by $\pi$ onto its image.
At a common endpoint the two inverse branches agree near
its projection, since they take the same value there.
By compactness of each projected subarc, the same branches
therefore lift $c_{y'}$ for all $y'$ sufficiently close to $y$.
Thus $\sigma$ agrees near $y$ with the last holomorphic
inverse branch.

There exists $s_0\in[s_1,\ell)$ such that,
for $x=\gamma(s_0)$,
\[
    \pi(x)\in B,\qquad
    \pi(\gamma([s_0,\ell)))\cup\{p\}
       \subset B_{\mathrm{Euc}}(\pi(x),r).
\]
Since $L(x)<A$, we fix $j$ with $x\in D_j$ and $L_j(x)<A$.
For the branch $\sigma$ just constructed at $x$, the curves
$\gamma$ and $\sigma\circ\pi\circ\gamma$ in $M$ have the
same projection and agree at $s_0$. Their coincidence set
is open and closed in $[s_0,\ell)$. Hence
\[
 \gamma(s)=\sigma(\pi(\gamma(s)))\longrightarrow\sigma(p)
 \quad\text{as }s\uparrow\ell .
\]
\end{proof}

A lower bound for $g_j$ by a pullback metric controls the
length of the projected curve. A bound for the volume ratio
on sublevel sets then gives the upper bound in
\eqref{eq:local-continuation-comparison}.

\begin{proposition}\label{prop:ambient-lower-completeness}
Let $g_j$ be complete solutions of \eqref{eq:main-flow}
on $(0,\infty)\times D_j$ for an exhaustion $(D_j)$ of $M$,
converging in $C^\infty_{\rm loc}((0,\infty)\times M)$
to a smooth family of K\"ahler metrics $g(t)$.
Suppose that $X$ admits a smooth Hermitian metric $b$
such that for every $[a,S]\Subset(0,\infty)$,
\begin{equation}\label{eq:ambient-lower-comparison}
 g_j(s)\ge c_{a,S}\pi^*b,\qquad a\le s\le S ,
\end{equation}
where $c_{a,S}>0$ is independent of $j$.
If $b$ is complete or $\pi(M)\Subset X$, then $g(t)$
is complete for every $t>0$.
\end{proposition}

\begin{proof}
We fix $t>0$ and a locally piecewise smooth curve
$\gamma:[0,\ell)\to M$ of finite $g(t)$-length.
By \eqref{eq:ambient-lower-comparison},
$g(t)\ge c_{t/2,t}\pi^*b$. Hence
\[
 L_b(\pi\circ\gamma)\le c_{t/2,t}^{-1/2}L_{g(t)}(\gamma)<\infty .
\]
The projected curve is Cauchy as $s\uparrow\ell$ and
converges to some $p\in X$ by completeness of $b$ or
compactness of $\overline{\pi(M)}$.

In a coordinate chart at $p$ we choose concentric balls
$U\Subset U'$ about $p$ with $\overline{U'}$ contained
in the chart. On $[t/2,t]\times(D_j\cap\pi^{-1}(U'))$ we set
\[
 P_j=\partial_s-\Delta_{g_j(s)},\qquad
 L_j(s)=C_0+\log\frac{g_j(s)^n}{\pi^*dV_{\mathrm E}} .
\]
By \eqref{eq:ambient-lower-comparison} and compactness
of $\overline{U'}$, we may take $C_0$ independent of $j$
so that $L_j\ge1$.

We set $X_j=\log L_j$ and
$q_j=|\partial X_j|_{g_j}^2$.
Since the coordinate volume is flat,
\eqref{eq:log-density-evolution} and \eqref{eq:scalar-lower}
give $P_jL_j=0$ and $\partial_sL_j\le n/s$. By
\eqref{eq:flat-gradient-differential},
\begin{equation}\label{eq:local-flat-bochner}
    \mathcal D_jq_j
    \leq\frac{2q_j}{s}-\frac{q_j^2}{n},
\end{equation}
where
\[
    \mathcal D_j=P_j-
    2\Re\langle\partial(\cdot),\partial X_j\rangle_{g_j}.
\]

We take $\zeta\in C_c^\infty(U')$ with $0\le\zeta\le1$
and $\zeta=1$ on $U$, and set $\xi=(\zeta\circ\pi)^2$
over $U'$, extended by zero elsewhere.
Since $\Gamma_{g_j}(\xi)/\xi=4\Gamma_{g_j}(\zeta\circ\pi)$
where $\xi>0$, \eqref{eq:ambient-lower-comparison} gives
\[
 |P_j\xi|+\Gamma_{g_j}(\xi)/\xi\le C_t
 \quad\text{on }\{\xi>0\},\quad t/2\le s\le t ,
\]
uniformly in $j$.

On a component $E$ of $D_j$ we fix $o\in E$ and use
the function $\chi$ of \eqref{eq:distance-cutoff} to set
\[
 \chi_R(s,x)=\chi(d_{g_j(s)}(o,x)/R),\qquad \Xi_R=\xi\chi_R .
\]
By \eqref{eq:distance-balls}, for fixed $E,j,R$ the support
of $\Xi_R$ lies in a common compact subset of $E$ for
$t/2\le s\le t$. Thus $(s-t/2)\Xi_R q_j$, extended by
zero outside $\pi^{-1}(U')$, attains a maximum $M_R$.

At a positive maximum we replace $\chi_R$ by the smooth
local lower support $\widetilde\chi_R$ constructed from
\eqref{eq:distance-support} in the proof of
Lemma~\ref{lem:max}\textup{(ii)}. Then
$\widetilde\Xi_R=\xi\widetilde\chi_R$ preserves the local
maximum and its value. By \eqref{eq:parabolic-product-chain},
\eqref{eq:distance-cutoff-estimates} and
$|\partial\xi|_{g_j}\le C_t\sqrt\xi$, at that point
\[
 P_j\widetilde\Xi_R+
 2\frac{\Gamma_{g_j}(\widetilde\Xi_R)}{\widetilde\Xi_R}
 \le C_t+\frac{C_{j,E,t}}R,\qquad
 \frac{\Gamma_{g_j}(\widetilde\Xi_R)}{\widetilde\Xi_R}
 \le C_t+\frac C{R^2}
\]
for all sufficiently large $R$. Indeed,
$|\partial\widetilde\chi_R|_{g_j}\le C\sqrt{\widetilde\chi_R}/R$,
so the mixed term is $O_t(R^{-1})$.
Applying \eqref{eq:local-maximum-calculation} to
\eqref{eq:local-flat-bochner} with $Q=q_j$, $Z=\partial X_j$,
$a=2$, $d=1/n$, $e=1$ and $\varepsilon=t/2$ gives
\[
 M_R/n\le C_t+C_{j,E,t}/R+C_t\sqrt{M_R}.
\]
Young's inequality gives $M_R\le C'_t+C'_{j,E,t}/R$.
For each $x\in E\cap\pi^{-1}(U)$, $\Xi_R(t,x)=1$ for all
large $R$. Letting $R\to\infty$ and using
\eqref{eq:real-complex-factors}, we obtain
\[
 |d\log L_j(t)|_{g_{j,\R}(t)}^2=2q_j(t)\le 4C'_t/t
 \quad\text{on }D_j\cap\pi^{-1}(U).
\]

On $\{L_j(t)\le A\}$ over $U$ we have
$g_j(t)^n\le e^{A-C_0}\pi^*dV_{\mathrm E}$. Hence
\eqref{eq:ambient-lower-comparison} and
\eqref{eq:matrix-trace-control} give
\[
    g_j(t)\asymp\pi^*g_{\mathrm{Euc}}
    \quad\text{on }
    D_j\cap\pi^{-1}(U)\cap\{L_j(t)\leq A\},
\]
uniformly in $j$.

At time $t$, smooth local convergence of $g_j(t)$ and
the formula for $L_j(t)$ give smooth local convergence of
$L_j(t)$ on $\pi^{-1}(U)$. Lemma~\ref{lem:local-continuation}
therefore gives convergence of $\gamma$ in $M$, proving
completeness by the curve criterion in Section~\ref{sec:preliminaries}.
\end{proof}

We next assume a bound for $\tr_{g_j(t)}\pi^*b$ only
on sublevel sets of a logarithmic volume ratio over
compact subsets of $X$.

\begin{proposition}\label{prop:volume-sublevel-completeness}
Let $g_j$ be complete solutions of \eqref{eq:main-flow}
on $(0,\infty)\times D_j$ for an exhaustion $(D_j)$ of $M$,
converging to a smooth family of K\"ahler metrics $g(t)$
in $C^\infty_{\rm loc}((0,\infty)\times M)$.
Let $\mu$ be a smooth positive volume form on $X$,
and let $b$ be a smooth Hermitian metric on $X$.

We fix $t>a_0>0$ and put
\[
    J_j=1+\log\frac{g_j(t)^n}{a_0^n\pi^*\mu},
    \qquad
    J=1+\log\frac{g(t)^n}{a_0^n\pi^*\mu}.
\]
Suppose that $J_j\geq1$ and
\begin{equation}\label{eq:sublevel-gradient}
    |d\log J_j|_{g_{j,\R}(t)}\leq C
\end{equation}
uniformly in $j$. Suppose further that, for every
compact set $K\subset X$ and every $A>1$,
\begin{equation}\label{eq:sublevel-trace}
    \tr_{g_j(t)}\pi^*b\leq C_{K,A}
    \quad\text{on }
    D_j\cap\pi^{-1}(K)\cap\{J_j\leq A\},
\end{equation}
where $C_{K,A}$ is independent of $j$.

If
\[
    \pi(\{J\leq A\})\Subset X
    \qquad\text{for every }A>1,
\]
then $g(t)$ is complete.
\end{proposition}

\begin{proof}
Let $\gamma:[0,\ell)\to M$ be a locally piecewise
smooth curve of finite $g(t)$-length. Since $J_j\to J$
in $C^1_{\rm loc}(M)$ and $J_j\ge1$, passing to the limit in
\eqref{eq:sublevel-gradient} gives
\[
    |d\log J|_{g_{\R}(t)}\leq C.
\]
Integrating along $\gamma$, we obtain
\[
    \log J(\gamma(s))
    \leq \log J(\gamma(0))
        +C\,L_{g(t)}(\gamma|_{[0,s]}).
\]
Hence there exists $A>1$ such that $J\leq A$
along $\gamma$. By the projected relative compactness
hypothesis, the set
\[
    K=\overline{\pi(\{J\leq A\})}
\]
is compact in $X$.

We fix $A'>A$. For every $s<\ell$ there is $j(s)$ such that
\[
 \gamma(s)\in D_j,\qquad J_j(\gamma(s))<A'
 \qquad(j\ge j(s)),
\]
since $J_j(\gamma(s))\to J(\gamma(s))\le A$.
Applying \eqref{eq:sublevel-trace} with $K,A'$ and passing
to the limit at each $\gamma(s)$ gives
\[
    \tr_{g(t)}\pi^*b\leq C_{K,A'}
    \qquad\text{along }\gamma.
\]
In particular,
\[
    g(t)\geq C_{K,A'}^{-1}\pi^*b
    \qquad\text{along }\gamma.
\]
Thus $\pi\circ\gamma$ has finite $b$-length.
Since its image is contained in the compact set
$K$, it converges to a point $p\in K$.

We choose a coordinate ball $U$ containing $p$, whose
closure is compactly contained in a holomorphic
coordinate chart. For every $B>1$,
\eqref{eq:sublevel-trace} gives a uniform trace bound
on
\[
    D_j\cap\pi^{-1}(U)\cap\{J_j\leq B\}.
\]
On the same set, the definition of $J_j$ implies
\[
    g_j(t)^n
    =a_0^n e^{J_j-1}\pi^*\mu
    \leq C_{U,B}\pi^*dV_{\mathrm E}.
\]
Combining these estimates with
\eqref{eq:matrix-trace-control} and the uniform
comparison of $b$ with $g_{\mathrm{Euc}}$ on
$\overline U$, we obtain
\[
    g_j(t)\asymp\pi^*g_{\mathrm{Euc}}
    \quad\text{on }
    D_j\cap\pi^{-1}(U)\cap\{J_j\leq B\},
\]
with comparison constants independent of $j$.

All the hypotheses of Lemma~\ref{lem:local-continuation}
are therefore satisfied with $G_j=g_j(t)$ and
$L_j=J_j$. The lemma gives convergence of $\gamma$
in $M$. Since every locally piecewise smooth curve
of finite $g(t)$-length converges in $M$, the metric
$g(t)$ is complete.
\end{proof}

\medskip
\noindent\emph{Heat decay and completeness.}
Let $(M,\eta)$ be a complete K\"ahler manifold with
$\Ric(\eta)=-\eta$, and let $T$ be a positive closed
$(1,1)$-current with vanishing Lelong numbers.
We relate completeness of $g_T(t)$ to the decay of
$P^{\min}_{a,t}f$ along sequences leaving every compact
subset of $M$. We first verify \eqref{eq:canonical-harnack}
when $M$ is Stein. In this case $M$ satisfies
condition~\ref{cond:intro-exhaustion} by
the \hyperlink{krf-stein-exhaustion}{construction from regular
sublevel sets} in Subsection~\ref{sec:stein-exhaustion-criterion}.
Since $\ddbar\log\eta^n=\eta$ by \eqref{eq:ricci-density},
Lemma~\ref{lem:closed-comparison} and
Theorem~\ref{R12:smooth} with $\nu=\eta^n$ give
instantaneously complete solutions $g_j$ of
\eqref{eq:main-flow} on an exhaustion $D_j$ of $M$ with
\[
    g_j\longrightarrow g_T
    \quad\text{in }C^\infty_{\rm loc}((0,\infty)\times M).
\]
For $h=\eta$ and $\nu=\eta^n$,
Theorem~\ref{thm:v13-general} gives conservativity of
the minimal heat evolution along $g_T$.
Proposition~\ref{prop:heat-harnack-limit} therefore
gives \eqref{eq:canonical-harnack} on every such Stein manifold.

Suppose \eqref{eq:canonical-harnack} holds. We fix $t>0$
and $o\in M$. Then completeness of $g_T(t)$ is equivalent to the following
condition. For every sequence $x_j\to\infty$ in $M$ with
$R=\sup_j d_{g_T(t)}(o,x_j)<\infty$, there exist $0<a<t$
and $0\not\equiv f\in C_c^\infty(M)$ with $0\leq f\leq1$
such that $P^{\min}_{a,t}f(x_j)\to0$.

Indeed, for such a sequence, \eqref{eq:canonical-harnack}
with $p=2$ and $f^2\leq f$ gives
\[
    \inf_j P^{\min}_{a,t}f(x_j)
    \geq e^{-R^2/(t-a)}
         \bigl(P^{\min}_{a,t}f(o)\bigr)^2>0.
\]
For the strict inequality, we choose a connected smoothly
bounded $D\Subset M$ containing $o$ and $\operatorname{supp}f$.
By \eqref{eq:heat-domain-squeeze} and
\eqref{eq:dirichlet-positive},
$P^{\min}_{a,t}f(o)\geq P^D_{a,t}f(o)>0$.
Thus the decay condition holds precisely when no sequence
leaving every compact subset of $M$ is bounded in
$d_{g_T(t)}$. By the Hopf--Rinow theorem
\cite[Theorem~6.19 and Corollary~6.21]{LeeRiemannian2018},
this is equivalent to completeness of $g_T(t)$.

For the flat initial metric in Theorem~\ref{C1}, we
can compute the obstruction to decay. As a sequence
approaches the deleted submanifold, the limiting value
of the heat evolution is the value of the ambient
solution at the missing point.

\begin{proposition}\label{C3}
Let $N,Z,M,\eta$ and $T$ be as in Theorem~\ref{C1}.
We denote by $P^{\min}$ and $P^N$ the minimal heat evolutions of
$g_T$ on $M$ and $G_N$ on $N$, respectively, where $G_N$
is the flow in \eqref{eq:counterexample-restriction}.
For $0\not\equiv f\in C_c^\infty(M)$ with $0\le f\le1$,
let $\widetilde f$ be its extension by zero to $N$.
If $x_j\in M$ and $x_j\to q\in Z$ in $N$, then
\begin{equation}\label{eq:counterexample-heat-nondecay}
 \lim_{j\to\infty}P^{\min}_{a,t}f(x_j)
 =P^N_{a,t}\widetilde f(q)>0
 \qquad(0<a<t).
\end{equation}
There exists such a sequence leaving every compact subset
of $M$ and satisfying
\[
 \sup_j d_{g_T(t)}(o,x_j)<\infty
 \qquad(o\in M,\ t>0).
\]
\end{proposition}

\begin{proof}
By \eqref{eq:counterexample-restriction}, $G_N(s)|_M=g_T(s)$
for $s>0$. Since $\eta$ is complete with $\Ric(\eta)=-\eta$
and the smooth form $T$ has vanishing Lelong numbers,
Theorem~\ref{thm:v13-general} with $h=\eta$ and $\nu=\eta^n$
gives $P^{\min}_{a,s}1=1$ for $s>a>0$.

We fix $0<a<t$. Since $\operatorname{supp}f\Subset M$,
we have $\widetilde f\in C_c^\infty(N)$. By
\eqref{eq:minimal-heat-evolution} and \eqref{eq:heat-continuous-trace},
$u(s,\cdot)=P^N_{a,s}\widetilde f$ is smooth for $s>a$ and
\begin{equation}\label{eq:counterexample-ambient-heat}
 \partial_su=\Delta_{G_N(s)}u,\qquad
 u(s,\cdot)\xrightarrow[s\downarrow a]{}\widetilde f
 \quad\text{locally uniformly on }N.
\end{equation}
Let $B$ be a domain in the connected exhaustion of $N$
constructed in the proof of Proposition~\ref{prop:flat-stein-evolution}
such that $\{q\}\cup\operatorname{supp}\widetilde f\subset B$.
By \eqref{eq:heat-domain-squeeze} and \eqref{eq:dirichlet-positive},
\begin{equation}\label{eq:counterexample-ambient-heat-positive}
 u(t,q)\ge P^B_{a,t}\widetilde f(q)>0.
\end{equation}

Let $F$ be a Borel function on $N$ with $0\le F\le A$,
and let $(D_k)$ be a smoothly bounded exhaustion of $M$.
By \eqref{eq:counterexample-restriction}, the Dirichlet
evolutions on $D_k$ for the two metrics agree. Applying
\eqref{eq:heat-domain-squeeze} on $N$ gives
\[
 P^{D_k}_{a,t}(F|_M)\le P^N_{a,t}F
 \le A-P^{D_k}_{a,t}(A-F|_M)
 \qquad\text{on }D_k.
\]
At each $x\in M$, the two bounds converge by
\eqref{eq:minimal-heat-evolution} to the same value, since
\[
 A-P^{\min}_{a,t}(A-F|_M)
 =P^{\min}_{a,t}(F|_M)+A(1-P^{\min}_{a,t}1)
 =P^{\min}_{a,t}(F|_M).
\]
Consequently,
\begin{equation}\label{eq:counterexample-heat-comparison}
 (P^N_{a,t}F)|_M=P^{\min}_{a,t}(F|_M).
\end{equation}
Taking $F=\widetilde f$ and using continuity of $u(t,\cdot)$
at $q$ and \eqref{eq:counterexample-ambient-heat-positive},
we obtain
\begin{equation}\label{eq:counterexample-heat-lower}
 \lim_{j\to\infty}P^{\min}_{a,t}f(x_j)
 =\lim_{j\to\infty}u(t,x_j)=u(t,q)>0.
\end{equation}

For the second assertion, we fix $q\in Z$ and let $e_1$ be the
first coordinate vector in $\C^n$. We choose $\epsilon>0$ so that
$\gamma(s)=q+s e_1$ lies in $N$ for $0\leq s\leq\epsilon$.
Then $x_j=\gamma(\epsilon/j)\in M$ and $x_j\to q$ in $N$,
so $x_j$ leaves every compact subset of $M$. For $o\in M$
and $t>0$, \eqref{eq:counterexample-restriction} gives
\[
 \sup_j d_{g_T(t)}(o,x_j)
 \leq d_{g_T(t)}(o,\gamma(\epsilon))
      +L_{G_N(t)}(\gamma|_{[0,\epsilon]})<\infty
\]
by smoothness of $G_N(t)$ on $N$.
\end{proof}

\begin{remark}\label{rem:heat-incomplete}
For $\nu=\eta^n$ on $M$, $\varphi=0$ solves
\eqref{eq:stationary}. Since $s\eta$ is a complete solution
of \eqref{eq:main-flow} with weak initial limit zero,
Theorem~\ref{v5:thm:perron} gives $g_0(s)=s\eta$.
For the flat form $T$ in Proposition~\ref{C3},
the heat evolution of $g_T$ is conservative and satisfies
\eqref{eq:canonical-harnack}, although
\eqref{eq:counterexample-heat-nondecay} holds.

Indeed, taking $F=1$ in \eqref{eq:counterexample-heat-comparison}
gives $P^N_{a,t}1=1$ on $M$, hence on $N$ by continuity.
The complete flows constructed in the proof of
Proposition~\ref{prop:flat-stein-evolution} converge along
a subsequence to $G_N$ in $C^\infty_{\rm loc}$ for positive
times. Proposition~\ref{prop:heat-harnack-limit} therefore
gives \eqref{eq:canonical-harnack} on $N$. For a bounded nonnegative Borel function $f$ on $M$,
applying that inequality to its zero extension $\widetilde f$
and using \eqref{eq:counterexample-heat-comparison}
for $F=\widetilde f$ and $F=(\widetilde f)^p$, together with
$d_{G_N(t)}(x,y)\le d_{g_T(t)}(x,y)$ for $x,y\in M$,
gives \eqref{eq:canonical-harnack} on $M$.
\end{remark}

Thus conservativity and the Harnack inequality
\eqref{eq:canonical-harnack} together do not imply
completeness. In the examples of Theorem~\ref{C1}, the failure
of decay is explicit in \eqref{eq:counterexample-heat-nondecay}.
The obstruction comes from the smooth extension of the
flow across the deleted submanifold, which we establish
in \eqref{eq:counterexample-restriction}.

\section{Complex-Geometric Characterizations and Examples}
\label{app:applications}
We first apply the length estimates of
Section~\ref{sec:general-length} to Stein Riemann domains.
To prove \textup{(ii)}$\Rightarrow$\textup{(i)} in
Theorem~\ref{thm:intro-stein-domains}, we use the volume form of a complete negative
K\"ahler--Einstein metric to construct a strictly
plurisubharmonic exhaustion of the domain.
For complements of divisors, we use the growth of
a ratio of volume forms near the divisor to control
the lengths of curves.

Let $N$ be a connected complex manifold and $Z\subset N$
a closed analytic subset of codimension at least two.
Suppose that the canonical evolution of a positive closed
$(1,1)$-current $T$ on $N$ exists on $(0,S)$.
By Theorem~\ref{thm:v12-hartogs}\textup{(i)}, its restriction
to $N\setminus Z$ is the canonical evolution of
$T|_{N\setminus Z}$. If $Z\ne\varnothing$ and $g_T(t)$ is
smooth and positive definite on $N$, its restriction is
incomplete by part~\textup{(iii)} of the same theorem.
We use this observation to prove Theorem~\ref{C1}.
Finally, Theorem~\ref{thm:stein-envelope} restricts the
dimension of the removed set when the complement admits
a complete negative K\"ahler--Einstein metric and the
ambient manifold is Stein.

\subsection{Stein Riemann domains and ambient curvature}
\label{sec:ambient-curvature}

A negative upper bound for the holomorphic sectional
curvature of the ambient metric yields a lower bound
for the evolving metric on $M$. More generally, the
complex Hessian of a function on $M$ can compensate
for positive curvature. We use $\Lambda_n$ as defined
in \eqref{eq:royden-coefficient}.

\begin{theorem}\label{thm:intro-ambient-flow}
Let $\pi:M\to X$ be a Stein Riemann domain of
dimension $n$, and let $b$ be a K\"ahler metric on
$X$ whose holomorphic sectional curvature is
bounded above pointwise by $B:X\to\R$.
Suppose that either $b$ is complete or
$\pi(M)\Subset X$.

If there exists a smooth real-valued function
$\phi$ on $M$, bounded below, satisfying
\begin{equation}\label{eq:ambient-curvature-compensation}
    \ddbar\phi\geq
    \bigl(\Lambda_n(B\circ\pi)+ce^\phi\bigr)\pi^*b
\end{equation}
for some constant $c>0$, then $M$ admits a complete
K\"ahler--Einstein metric $\eta$ satisfying
$\Ric(\eta)=-\eta$. Furthermore, for every positive
closed $(1,1)$-current $T$ with vanishing Lelong
numbers, $g_T(t)$ is the unique smooth
instantaneously complete immortal K\"ahler--Ricci
flow with weak initial limit $T$, and
\[
    g_T(t)\geq ct e^\phi\pi^*b,
    \qquad t>0.
\]
\end{theorem}

We use \eqref{eq:ambient-curvature-compensation} to bound
both the Einstein metrics $\eta_j$ and the rescaled
metrics $t^{-1}g_j(t)$ from below on the exhaustion
domains. This allows us to apply
Proposition~\ref{prop:ambient-lower-completeness}
first to $t\eta_j$ and then to $g_j(t)$.

\begin{proof}
By \cite[Ch.~I, Theorem~6.18 and its proof, p.~51]{DemaillyCADG},
$M$ admits a smooth strictly plurisubharmonic exhaustion
$\chi$. We take the components $D_j$ of the
sublevel sets $\{\chi<c_j\}$ through a fixed point,
where the $c_j$ are regular values chosen as in
the \hyperlink{krf-stein-exhaustion}{construction} in
Subsection~\ref{sec:stein-exhaustion-criterion}.
Each $D_j$ is Stein by \cite[Theorem~5.2.10, p.~127]{Hormander1990}
applied to the exhaustion $(c_j-\chi)^{-1}$ of $D_j$.
The form $h_0=\ddbar\chi$ is
a K\"ahler metric on $M$. For each $j$, the Hermitian metric
$e^{A_j\chi}h_0$ has strictly negative Chern--Ricci
curvature on a neighborhood of $\overline D_j$
provided $A_j$ is sufficiently large. Indeed,
\[
    \Ric(e^{A_j\chi}h_0)
    =\Ric(h_0)-nA_j\ddbar\chi.
\]
Consequently, by
\cite[Corollary~4.7, p.~525]{CY80}
(also \cite[Theorem~1.1]{VanCoevering2012}),
each $D_j$ admits a complete K\"ahler--Einstein
metric $\eta_j$ normalized by
$\Ric(\eta_j)=-\eta_j$.

The metrics $t\eta_j$ solve \eqref{eq:main-flow} on $D_j$
and are complete for $t>0$. By
\eqref{eq:ambient-curvature-compensation},
\eqref{eq:weighted-schwarz-condition} holds for $f=\pi|_{D_j}$,
$A=0$ and $r_0=n$. By \eqref{eq:trace} and
\eqref{eq:weighted-schwarz-tensor} in
Proposition~\ref{prop:weighted-schwarz},
\[
 e^\phi\tr_{\eta_j}\pi^*b\le c^{-1},\qquad
 \eta_j\ge c_0\pi^*b,\quad c_0=ce^{\inf_M\phi}>0.
\]
On a coordinate ball $U\Subset M$, let $\eta_U$ be its complete
normalized negative Einstein metric. By \eqref{eq:volume}, applied to
$t\eta_U$ with reference $\eta_j^n|_U$, we have $\eta_j^n\le\eta_U^n$
for all large $j$. We fix a smaller coordinate ball $U'\Subset U$. Since
$\pi$ is locally biholomorphic, the lower bound
$\eta_j\geq c_0\pi^*b$ gives
$\eta_j\geq c_{U'}g_{\mathrm{Euc}}$ on $U'$, for some
$c_{U'}>0$ independent of $j$. Moreover,
\[
    \frac{\eta_j^n}{g_{\mathrm{Euc}}^n}
    \leq
    \sup_{\overline{U'}}
    \frac{\eta_U^n}{g_{\mathrm{Euc}}^n}
    =A_{U'}<\infty.
\]
By \eqref{eq:matrix-trace-control},
\[
    \tr_{g_{\mathrm{Euc}}}\eta_j
    \leq n A_{U'}
    \left(\frac{n}{c_{U'}}\right)^{n-1}.
\]
Consequently, there exists a constant $C_{U'}\geq1$,
independent of $j$, such that
\begin{equation}\label{eq:ambient-einstein-local-equivalence}
    C_{U'}^{-1}g_{\mathrm{Euc}}
    \leq \eta_j
    \leq C_{U'}g_{\mathrm{Euc}}
    \qquad\text{on }U'
\end{equation}
for all sufficiently large $j$.

In the coordinates on $U$, we set
$u_j=\log(\eta_j^n/dV_{\mathrm E})$.
Since $\Ric(\eta_j)=-\eta_j$, we have
\begin{equation}\label{eq:ambient-einstein-local-equation}
    \ddbar u_j=\eta_j,
    \qquad
    \det((u_j)_{k\bar l})=e^{u_j}.
\end{equation}
By \eqref{eq:ambient-einstein-local-equivalence}, both
$|u_j|$ and
$\Delta_{\R^{2n}}u_j=4\tr_{g_{\mathrm{Euc}}}\eta_j$
are uniformly bounded on $U'$. Applying
\eqref{eq:local-poisson-control} with $P=u_j$, $\beta=0$
and $G=\eta_j$, we obtain uniform interior $W^{2,p}$ bounds
for every $1<p<\infty$. For $p>2n$,
\eqref{eq:local-poisson-embedding} gives uniform interior
$C^{1,\alpha}$ bounds with $\alpha=1-2n/p$.

By \eqref{eq:ambient-einstein-local-equivalence},
$f_j=e^{u_j}$ satisfies $f_j^{1/n}\ge C_{U'}^{-1}$.
The interior $C^{1,\alpha}$ bounds for $u_j$ give uniform
interior $C^\alpha$ bounds for $f_j$ and $f_j^{1/n}$.
On each fixed ball $B_{\rm E}(z_0,r)\Subset U'$ the functions
\[
 w_j(\zeta)=r^{-2}u_j(z_0+r\zeta),\qquad |\zeta|<1,
\]
are strictly plurisubharmonic, have uniformly bounded
Laplacians and satisfy
$\det H(w_j)(\zeta)=f_j(z_0+r\zeta)$ by
\eqref{eq:ambient-einstein-local-equation}.
Thus \cite[Theorem~1.1, p.~939]{WangCMA2012} gives a uniform
$C^{2,\gamma}$ bound for $u_j$ on $B_{\rm E}(z_0,r/2)$
for some $0<\gamma<\alpha$.

For a real coordinate $x^a$ let $v_{j,a}=\partial_{x^a}u_j$.
Differentiating the logarithm of the determinant in
\eqref{eq:ambient-einstein-local-equation} gives
\begin{equation}\label{eq:ambient-einstein-linearization}
 (\eta_j)^{k\bar l}(v_{j,a})_{k\bar l}-v_{j,a}=0 .
\end{equation}
The principal matrices are uniformly elliptic by
\eqref{eq:ambient-einstein-local-equivalence}.
Since $\eta_j=\ddbar u_j$, their $C^\gamma$ bounds follow
from the $C^{2,\gamma}$ bounds for $u_j$ and
$A^{-1}-B^{-1}=A^{-1}(B-A)B^{-1}$.
In real coordinates the interior Schauder estimate
\cite[Theorem~6.2, p.~90]{GilbargTrudinger2001} gives
uniform interior $C^{2,\gamma}$ bounds for $v_{j,a}$,
and hence $C^{3,\gamma}$ bounds for $u_j$.
Differentiating \eqref{eq:ambient-einstein-linearization}
further and applying the same estimate on successively
smaller coordinate balls gives uniform interior bounds
for every derivative of $u_j$.

Since the coordinate ball was arbitrary, a diagonal
subsequence of $\eta_j=\ddbar u_j$ converges in
$C^\infty_{\mathrm{loc}}(M)$ to a K\"ahler metric
$\eta$. Passing to the limit in
$\Ric(\eta_j)=-\eta_j$ gives $\Ric(\eta)=-\eta$. Proposition~\ref{prop:ambient-lower-completeness},
applied to $t\eta_j\to t\eta$, gives completeness of $\eta$.

For each $T$ as in the statement, we take $h=\eta$ and
$\nu=\eta^n$, so $\theta_\nu=\eta$.
By Theorem~\ref{R12:smooth}, the complete solutions
$g_j(t)$ of \eqref{eq:main-flow} constructed in
Lemma~\ref{lem:closed-comparison} converge to $g_T$ in
$C^\infty_{\rm loc}((0,\infty)\times M)$.
By \eqref{eq:ambient-curvature-compensation},
we may apply \eqref{eq:weighted-schwarz-tensor}
with $f=\pi|_{D_j}$, $A=0$ and $r_0=n$. We obtain
\begin{equation}\label{eq:ambient-tensor-floor}
 g_j(t)\ge ct e^\phi\pi^*b\ge c_0t\pi^*b.
\end{equation}
Passing to the smooth local limit in \eqref{eq:ambient-tensor-floor} gives
$g_T(t)\geq ct e^\phi\pi^*b$ for every $t>0$.
Proposition~\ref{prop:ambient-lower-completeness} and
Theorem~\ref{v4:thm:comparison} now give completeness and uniqueness.
\end{proof}

\begin{proof}[Proof of Corollary~\ref{cor:intro-ambient-negative-curvature}]
Taking $B=-\kappa$, $\phi=0$ and
$c=-\Lambda_n(-\kappa)=(n+1)\kappa/(2n)$ gives
\eqref{eq:ambient-curvature-compensation} with equality.
The conclusion follows from Theorem~\ref{thm:intro-ambient-flow}.
\end{proof}

Wu--Yau \cite[Theorem~1.3, pp.~2902--2903]{WuYauCover2018}
obtain a complete negative K\"ahler--Einstein metric
on a complete K\"ahler manifold $(Y,\omega)$ with
$-B\leq H_\omega\leq A$ under the following hypothesis.
There is a holomorphic covering $p:\widetilde Y\to Y$
such that for each $y\in\widetilde Y$ there is a
holomorphic map $F:\widetilde Y\to (P,h)$ into a
K\"ahler manifold with
\[
    H_h\leq-1,\qquad
    (F^*h)_y\geq c(p^*\omega)_y,
\]
where $A,B,c>0$ are independent of $y$.
In Corollary~\ref{cor:intro-ambient-negative-curvature},
completeness is assumed on $(X,b)$, and $\pi^*b$
may be incomplete on $M$.

When $\pi(M)\Subset X$, we may choose a constant upper
bound for $H_b$ on a neighborhood of $\overline{\pi(M)}$.
In this case a bounded smooth function $\rho$ satisfying
$\ddbar\rho\ge\delta\pi^*b$ for some $\delta>0$ yields
\eqref{eq:ambient-curvature-compensation} with $\phi=A\rho$
for all sufficiently large $A$.

\begin{proof}[Proof of Corollary~\ref{cor:ambient-psh}]
Replacing $X$ by a smaller neighborhood of
$\overline{\pi(M)}$, we may assume that $b$
is defined on $X$ and that $H_b\leq B$
for some constant $B$. Let $A>0$ satisfy
$A\delta>\Lambda_n(B)$. Since $\rho$
is bounded, there exists $c>0$ satisfying
\[
    A\delta\geq\Lambda_n(B)+ce^{A\rho}.
\]
Theorem~\ref{thm:intro-ambient-flow} with $\phi=A\rho$
gives the assertions of the corollary, with lower bound
$g_T(t)\geq c e^{A\inf_M\rho}t\pi^*b$.
\end{proof}

\begin{remark}\label{v141:cor:paper21}
If $u$ is smooth and strictly plurisubharmonic near
$\overline D$, then $b=\ddbar u$ and $\rho=u|_D$
satisfy the hypotheses of
Theorem~\ref{thm:intro-stein-domains} with $\delta=1$,
since $\overline D$ is compact. In particular, a
holomorphic immersion $\iota$ of a neighborhood of
$\overline D$ into $\C^N$ gives such a function
$u=|\iota|^2$. Indeed, by
\eqref{eq:euclidean-volume-convention},
\[
    \ddbar|\iota|^2=\iota^*g_{\mathrm{Euc}}>0.
\]
When $X$ is Stein, such an immersion exists by
\cite[Theorem~3, p.~926]{NarasimhanEmbedding}.

More generally, for a Stein Riemann domain $\pi:M\to X$
with $\pi(M)\Subset X$, an immersion $\iota$ defined
near $\overline{\pi(M)}$ gives
\[
    b=\iota^*g_{\mathrm{Euc}},\qquad
    \rho=|\iota\circ\pi|^2,\qquad
    \ddbar\rho=\pi^*b .
\]
Here $\rho$ is bounded by compactness of
$\overline{\pi(M)}$, so Corollary~\ref{cor:ambient-psh}
applies.
Suppose now that $\pi$ is the inclusion of a relatively
compact Stein domain $M\subset X$ and that a neighborhood
of $\overline M$ admits such an immersion. If $T=\ddbar\psi$
for some $\psi\in\PSH(M)$ and $T$ has vanishing Lelong
numbers, \cite[Theorem~4.9\textup{(i)}]{GangulyKRsol2026Paper21}
gives a smooth solution of \eqref{eq:main-flow} on
$(0,\infty)$ with weak initial limit $T$. Its instantaneous
completeness follows from
\cite[Theorem~4.13]{GangulyKRsol2026Paper21}.
Corollary~\ref{cor:ambient-psh} applies to every positive
closed $(1,1)$-current with vanishing Lelong numbers,
without requiring a global psh potential. Whenever both
constructions apply, the flows agree by
Theorem~\ref{v4:thm:comparison}.

The hypothesis on $\rho$ in Theorem~\ref{thm:intro-stein-domains} can hold even when no
neighborhood of $\overline D$ admits a holomorphic
immersion into Euclidean space. Let
$X=\C^n/(\Z^n+\ii\Z^n)$, and let $q:\C^n\to X$ be the
quotient map. We set $Q=(0,1)^n+\ii(0,1)^n$ and
$D=q(Q)$. Since $(Q-Q)\cap(\Z^n+\ii\Z^n)=\{0\}$,
$q|_Q:Q\to D$ is biholomorphic. Moreover,
$\overline D=q(\overline Q)=X$. For the flat metric $b$ on $X$ with
$q^*b=g_{\mathrm{Euc}}$, the bounded function
$\rho(x)=|(q|_Q)^{-1}(x)|^2$ satisfies $\ddbar\rho=b|_D$.
Since every holomorphic function on $X$ is constant,
$X$ admits no holomorphic immersion into Euclidean space.
\end{remark}

\subsection{Characterizations of convex and pseudoconvex domains}
\label{sec:domain-characterizations}

In proving \textup{(ii)}$\Rightarrow$\textup{(i)} of
Theorem~\ref{thm:intro-stein-domains}, we use the
relation between the determinant of the metric and
the lengths of curves as in \cite[\S2.2, pp.~47--49]{MokYau}.
We show that the relative volume density $\eta^n/b^n$
diverges at the boundary and use $\rho$ to construct
a strictly plurisubharmonic exhaustion.

\begin{proof}[Proof of Theorem~\ref{thm:intro-stein-domains}]
If $D$ is Stein, Corollary~\ref{cor:ambient-psh} applied
to the inclusion $D\hookrightarrow X$ gives \textup{(iv)}.
Taking $T=0$ gives \textup{(iii)}, which implies
\textup{(ii)} by Corollary~\ref{cor:intro-zero}.

We now assume \textup{(ii)} and write $n=\dim_\C D$.
On a neighborhood $V$ of $\overline D$ we have $H_b\leq B$ and
$\Ric(b)\geq-Kb$ for some $B,K\geq0$, by compactness.
We choose $L>0$ with $L\delta>\max\{B,K\}$ and set
\[
    \phi=L\rho,\qquad c=(L\delta-B)e^{-\sup_D\phi}>0.
\]
Since $\Lambda_n(B)=B$ by \eqref{eq:royden-coefficient},
\[
    \ddbar\phi\geq L\delta b
       \geq\bigl(\Lambda_n(B)+ce^\phi\bigr)b.
\]
Thus \eqref{eq:weighted-schwarz-condition} holds for
the inclusion $D\hookrightarrow V$ with $A=0$ and
$r_0=n$. Since $\Ric(t\eta)=\Ric(\eta)=-\eta$,
$g(t)=t\eta$ is an instantaneously complete solution of
\eqref{eq:main-flow}. Proposition~\ref{prop:weighted-schwarz},
\eqref{eq:weighted-schwarz-tensor}, gives
\[
    \eta\geq ce^\phi b\geq c_0 b,
    \qquad c_0=ce^{\inf_D\phi}>0.
\]

We claim that $h=\log(\eta^n/b^n)$ satisfies
$h(x)\to+\infty$ as $x\to\partial D$.
Otherwise there exist $x_j\in D$ and $p\in\partial D$
such that $x_j\to p$ and $\sup_j h(x_j)<\infty$.
We choose a coordinate ball $U\Subset V$ centered at $p$
whose coordinates extend to a chart about $\overline U$.
We denote the Euclidean metric in these coordinates by $\beta$.
For some $a>0$ we have $a\beta\leq b\leq a^{-1}\beta$
on $U$.
Thus on $D\cap U$ the function
\[
    u=1+\log\frac{\eta^n}{(c_0 a)^n\beta^n}
\]
satisfies $u\geq1$. We choose a concentric ball
$U'\Subset U$. Since $x_j\to p$, we may assume
$x_j\in U'$ for every $j$. The bound $b\leq a^{-1}\beta$
gives
\[
    u(x_j)\leq 1+h(x_j)-n\log(c_0a^2),
\]
and hence $\sup_j u(x_j)<\infty$.

Since $\eta\geq c_0 a\beta$ on
$D\cap U$, every piecewise smooth curve in $D$ from $x_j$ to
$D\setminus U$ has $\eta$-length at least
$\sqrt{c_0 a}\,d_\beta(\overline{U'},\partial U)$.
Hence we may fix $r>0$, independent of $j$, with
\[
    \overline{B_\eta(x_j,2r)}\subset D\cap U .
\]
Since $\Ric(\beta)=0$, \eqref{eq:ricci-density} gives
$\ddbar u=\eta$. By \eqref{eq:kahler-real-ricci},
\eqref{eq:laplacian-conventions} and
\eqref{eq:real-complex-factors},
\[
    \Delta_{\eta_{\R}}u=2n,\qquad
    \Ric_{\R}(\eta_{\R})=-\eta_{\R}.
\]
We apply \cite[Theorem~6, (4.15), pp.~350--351]{ChengYauGradient1975}
on $B_\eta(x_j,2r)$ in real dimension $2n$.
In the notation of that theorem, we take $c=1$,
$m_1=\cdots=m_4=0$ and $m_5=2n$, since
$\nabla\Delta_{\eta_{\R}}u=0$ and
$\Delta_{\eta_{\R}}u\leq2n(u+1)$. This gives
\[
    |d\log(u+1)|_{\eta_{\R}}\leq C(n,r)
    \quad\text{on }B_\eta(x_j,r).
\]
Every point of this ball can be joined to $x_j$ by
a curve of $\eta$-length less than $r$, necessarily
contained in the ball. Integration gives
\[
    u+1\leq (u(x_j)+1)\exp(C(n,r)r)
    \quad\text{on }B_\eta(x_j,r).
\]
Thus $\eta^n/\beta^n$ is uniformly bounded above there.
Since $\tr_\eta\beta\leq n/(c_0 a)$,
\eqref{eq:matrix-trace-control} gives
$\eta\leq C_1\beta$ on $B_\eta(x_j,r)$ with
$C_1$ independent of $j$.

In the coordinates on $U$, we define
$\gamma_j(s)=(1-s)x_j+sp$ for $0\leq s\leq1$ and set
\[
    s_j=\min\{s\in[0,1]:\gamma_j(s)\notin D\}.
\]
We now fix $j$ so large that $\sqrt{C_1}\,d_\beta(x_j,p)<r$.
If $s<s_j$ were the first parameter with
$d_\eta(x_j,\gamma_j(s))=r$, then $\eta\leq C_1\beta$
along $\gamma_j|_{[0,s)}$. Integrating up to $s$ gives
\[
    r\leq L_\eta(\gamma_j|_{[0,s]})
      \leq\sqrt{C_1}\,s\,d_\beta(x_j,p)<r.
\]
Hence $\gamma_j([0,s_j))\subset B_\eta(x_j,r)$ and
for $0\leq s<t<s_j$ we have
\[
    d_\eta(\gamma_j(s),\gamma_j(t))
       \leq\sqrt{C_1}\,(t-s)d_\beta(x_j,p).
\]
By completeness, $\gamma_j(s)$ converges in $D$ as
$s\uparrow s_j$, whereas its limit in $X$ is
$\gamma_j(s_j)\in\partial D$. This proves the claim.

Finally, \eqref{eq:ricci-density} gives
\[
    \ddbar(h+L\rho)
       =\eta+\Ric(b)+L\ddbar\rho
       \geq\eta+(L\delta-K)b>0.
\]
Since $\inf_D\rho>-\infty$, for every $s\in\R$ we have
\[
    \{h+L\rho<s\}
       \subseteq \{h<s-L\inf_D\rho\}\Subset D.
\]
Here the relative compactness follows from $D\Subset X$
and $h(x)\to+\infty$ as $x\to\partial D$. Thus $h+L\rho$
is a smooth strictly plurisubharmonic exhaustion of $D$,
so $D$ is Stein by \cite[Theorem~5.2.10, p.~127]{Hormander1990}.
\end{proof}

In particular, a bounded domain in $\C^n$ is
pseudoconvex if and only if every positive closed
$(1,1)$-current with vanishing Lelong numbers admits
a unique smooth instantaneously complete immortal
K\"ahler--Ricci flow with that weak initial limit.

We prove Theorem~\ref{thm:intro-convex-domains} in a
form that also characterizes smoothness of the
canonical evolution and existence of a stationary
subsolution of \eqref{eq:stationary}.

\begin{theorem}\label{thm:v17-convex-domains}
Let $M$ be either a convex domain in $\C^n$
or a Reinhardt domain in $(\C\setminus\{0\})^n$
with convex logarithmic image
\[
    \Omega_M=
    \{(\log|z_1|,\ldots,\log|z_n|):z\in M\}.
\]
Then the following conditions are equivalent:
\begin{enumerate}[label=\textup{(\roman*)}]
    \item In the first case, $M$ contains no complex affine
    line. In the second case, $\Omega_M$ contains no real
    affine line.

    \item Every positive closed $(1,1)$-current
    $T$ with vanishing Lelong numbers on $M$
    admits a unique smooth instantaneously
    complete immortal K\"ahler--Ricci flow
    with weak initial limit $T$.

    \item There exists a smooth instantaneously
    complete K\"ahler--Ricci flow on $M$,
    defined on some interval $(0,S)$, $S>0$,
    with weak initial limit zero.

    \item $M$ admits a complete K\"ahler--Einstein
    metric $\eta$ satisfying $\Ric(\eta)=-\eta$.

    \item For every positive closed $(1,1)$-current
    $T$ with vanishing Lelong numbers on $M$,
    the evolution $g_T(t)$ is a smooth K\"ahler--Ricci flow
    for all positive times.

    \item The evolution from the zero
    current is a smooth K\"ahler--Ricci flow
    for all positive times.

    \item $M$ admits a K\"ahler--Einstein metric
    $\eta$ satisfying $\Ric(\eta)=-\eta$.

    \item There exists a smooth positive volume
    form $\nu$ on $M$ satisfying
    \[
        \theta_\nu=\ddbar\log\nu>0,
        \qquad \theta_\nu^n\geq\nu.
    \]

    \item The stationary subsolution class of
    \eqref{eq:stationary} on $M$ is nonempty.
\end{enumerate}
\end{theorem}

\begin{proof}
Suppose first that $M$ is convex and contains no complex
affine line. By \cite[Theorem~1.1, (6)$\Rightarrow$(1)]{BracciSaracco2009},
there is a biholomorphism $\Phi:M\to D$ onto a bounded
domain in $\C^n$. For every nonempty compact $K\subset M$,
the holomorphic hull $\widehat K_M$ of
Subsection~\ref{sec:stein-exhaustion-criterion} is contained in
the compact convex hull of $K$, which lies in $M$ by convexity. Indeed, a separating real linear functional
is the real part of a complex linear form $\ell$, and
$e^\ell$ separates each point outside the convex hull from
$K$. Thus $M$ and hence $D$ are Stein by
\cite[Ch.~I, Definition~6.16]{DemaillyCADG}.

Applying Theorem~\ref{thm:intro-stein-domains} to $D$ and
pulling back by $\Phi$ gives both a complete metric $\eta$
with $\Ric(\eta)=-\eta$ and, for each $T$ in \textup{(ii)},
an instantaneously complete solution of \eqref{eq:main-flow}
on $(0,\infty)$ with weak initial limit $T$.
Here the initial current on $D$ is $(\Phi^{-1})^*T$.
Since $\varphi=0$ solves \eqref{eq:stationary} for
$\nu=\eta^n$, Theorem~\ref{v5:thm:perron} identifies this
solution with $g_T$.

In the convex case we also obtain a lower bound from each
affine map to a half-plane. Let $\mathcal L$ consist of the complex
affine functions $\ell$ on $\C^n$ with $\Re\ell>0$ on $M$, and
let $b_{\mathbb H}$ be the complete metric of curvature $-1$
on the right half-plane $\mathbb H$. Since $\Lambda_1(-1)=-1$
by \eqref{eq:royden-coefficient}, \eqref{eq:weighted-schwarz-tensor}
with $f=\ell$, $r_0=1$, $A=\phi=0$ and $c=1$ gives
\begin{equation}\label{eq:convex-halfplane-comparison}
    g_T(t)\geq t\ell^*b_{\mathbb H},
    \qquad \ell\in\mathcal L.
\end{equation}

Suppose next that $M$ is Reinhardt. By Reinhardt invariance,
the coordinatewise exponential map
\[
 \pi:\Omega_M+\ii\R^n\longrightarrow M,\qquad
 \pi(w)=(e^{w_1},\ldots,e^{w_n})
\]
is surjective. On a small polydisc in $M$, the coordinatewise
logarithm and its translates by $2\pi\ii\mathbb Z^n$ give
disjoint inverse branches exhausting the preimage.
Thus $\pi$ is a holomorphic covering.

The convex tube $\Omega_M+\ii\R^n$ contains a
complex affine line if and only if $\Omega_M$
contains a real affine line. Indeed, a real affine
line $x+\R v$ in $\Omega_M$ gives the complex affine
line $x+\C v$ in the tube. Conversely, if the tube
contains a complex affine line $w+\C(a+\ii b)$,
where $a,b\in\R^n$ are not both zero, then
\[
    \Re w+sa-tb\in\Omega_M,
    \qquad s,t\in\R.
\]
Thus $\Omega_M$ contains a real affine line.

Under \textup{(i)}, the convex case applies to the tube.
Since the Lelong numbers of $\pi^*T$ vanish by
\eqref{eq:lelong-normalization} in coordinates pulled back
by $\pi$, Proposition~\ref{v9:prop:lifespan} gives
\[
 S_{\max}(M,T)=S_{\max}(\Omega_M+\ii\R^n,\pi^*T)=+\infty.
\]
By Theorem~\ref{v4:thm:comparison}, the instantaneously
complete solutions of \eqref{eq:main-flow} with weak initial
limit $T$ agree on common intervals. They therefore define
a unique such solution for all $t>0$, proving \textup{(ii)}.
The pullback of this solution by $\pi$ is instantaneously
complete by \cite[Corollary~6.24]{LeeRiemannian2018}.
On each open set on which $\pi$ is biholomorphic onto its
image, the weak initial limit of the pullback is $\pi^*T$.
The convex case gives an instantaneously complete canonical
flow on the tube with this initial current. The two flows
therefore agree by Theorem~\ref{v4:thm:comparison}.
Taking $T=0$ gives \textup{(ii)}$\Rightarrow$\textup{(iii)}.
Corollary~\ref{cor:intro-zero} gives
\textup{(iii)}$\Rightarrow$\textup{(iv)}.
Under \textup{(iv)}, Theorem~\ref{thm:v13-general} with
$h=\eta$ and $\nu=\eta^n$ gives \textup{(v)}, hence
\textup{(vi)}. By Theorem~\ref{thm:v14-stationary},
\textup{(vi)} implies \textup{(vii)}.
Under \textup{(vii)}, $\nu=\eta^n$ satisfies \textup{(viii)}.
Finally, under \textup{(viii)}, $\varphi=0$ is a subsolution
of \eqref{eq:stationary} for $\nu$. For any other smooth
positive volume form $\mu$, \eqref{eq:scalar-gauge-change}
gives the subsolution $\log(\nu/\mu)$ for $\mu$.
This proves \textup{(ix)}.

It remains to prove \textup{(ix)}$\Rightarrow$\textup{(i)}.
If a convex domain $D$ contains a complex affine line,
\cite[Proposition~1.2]{BracciSaracco2009} gives, after a
complex linear change of coordinates, $D=D'\times\C$,
where $D'$ is a point if $n=1$. For each $x=(x',x_n)\in D$
we choose $\epsilon>0$ with $x'+\epsilon\B^{n-1}\subset D'$
when $n>1$. For every $R>0$ the map
\[
 F_R:\B^n\to D,\qquad
 F_R(z',z_n)=(x'+\epsilon z',x_n+Rz_n)
\]
satisfies $F_R(0)=x$ and $|\det dF_R(0)|=\epsilon^{n-1}R$,
with the first component omitted if $n=1$. Thus
\eqref{eq:eisenman-ball} gives $\Psi_D(x)=0$ for every $x$.
By Proposition~\ref{prop:v14-eisenman}, a subsolution
$\varphi$ of \eqref{eq:stationary} would satisfy
$e^\varphi\nu\le\Psi_D=0$, contrary to
$\varphi\not\equiv-\infty$.

If $x+\R v\subset\Omega_M$ for some $v\ne0$, then
$x+\C v\subset\Omega_M+\ii\R^n$. Under \textup{(ix)},
Corollary~\ref{cor:v14-cover} would give a subsolution of
\eqref{eq:stationary} on this convex tube, a contradiction.
\end{proof}

For a smoothly bounded strongly pseudoconvex domain $D$,
the boundary geometry gives a metric of positive curvature
on $K_D$ near $\partial D$. The issue in
Theorem~\ref{thm:intro-strict-bound} is positivity on all of $D$.

\begin{proof}[Proof of Theorem~\ref{thm:intro-strict-bound}]
The equivalence of \textup{(i)} and \textup{(ii)} is proved in
\cite[Theorem~1.1]{VanCoevering2012}.
We give a direct reduction to \cite[Corollary~4.7, p.~525]{CY80}.
Under \textup{(ii)}, the metric induced by $\eta$ on $K_D$
has curvature $-\Ric(\eta)=\eta$, which proves \textup{(i)}.

Let $X$ be the ambient manifold and $r$ a smooth defining
function with $r<0$ in $D$. On $\partial D$ we have
\[
 \ddbar(r+Cr^2)=\ddbar r+2C\ii\partial r\wedge\bar\partial r.
\]
By strict positivity on complex tangents and compactness
of $\partial D$, the right side is positive definite for
$C$ sufficiently large. Thus $\rho=r+Cr^2$ is a strictly
plurisubharmonic defining function on a neighborhood of
$\partial D$, which we shrink so that $d\rho\ne0$ there.

Suppose \textup{(i)} holds. Let $h$ be the given metric on
$K_D$ and $h_0$ a smooth Hermitian metric on $K_X$ near
$\overline D$. In a common local frame $e$ we write
$|e|_h^2=e^{-\varphi}$ and $|e|_{h_0}^2=e^{-\varphi_0}$.
For small $\epsilon>0$ and $A>0$ we set
\[
 \varphi_1=\varphi_0+A(\rho+3\epsilon/2)
\]
near $\partial D$. For fixed $\epsilon$ we can choose $A$
so large that $\ddbar\varphi_1>0$ near $\partial D$ and
throughout $-2\epsilon\le\rho\le0$, and
\[
 \varphi_1-\varphi<-1\quad(\rho=-2\epsilon),\qquad
 \varphi_1-\varphi>1\quad(\rho=-\epsilon).
\]
Indeed, $\varphi_0-\varphi$ is a globally defined function
bounded on these two compact level sets.

Let $\chi$ be the convolution of $s\mapsto\max\{s,0\}$ with
an even smooth probability density supported in $(-1,1)$.
On $-2\epsilon\le\rho\le-\epsilon$ we use the weights
$\Phi=\varphi+\chi(\varphi_1-\varphi)$. They agree with
$\varphi$ near the inner level and $\varphi_1$ near the
outer level. Writing $u=\varphi_1-\varphi$, we have
\[
 \ddbar\Phi=(1-\chi'(u))\ddbar\varphi
       +\chi'(u)\ddbar\varphi_1
       +\chi''(u)\ii\partial u\wedge\bar\partial u>0
\]
since $0\le\chi'\le1$ and $\chi''\ge0$. As $u$ is independent
of the frame, these weights, together with $\varphi$ in the
interior and $\varphi_1$ near $\partial D$, define a metric
$H$ on $K_X$ with positive curvature $\omega$ on a neighborhood
of $\overline D$.

The form $\omega$ is K\"ahler. If $h_\omega$ is the induced
metric on $K_X$, then the Hermitian metric
\[
 b=(h_\omega/H)^{1/n}\omega
\]
induces $H$ on $K_X$. Hence $\Ric(b)=-\omega<0$.
By \cite[Corollary~4.7, p.~525]{CY80}, $D$ admits a complete
negative K\"ahler--Einstein metric, which we rescale to
obtain \textup{(ii)}.

Under \textup{(ii)}, for small $\epsilon>0$ the function
$\max\{\rho,-\epsilon\}$ near $\partial D$, extended by
$-\epsilon$ on the rest of $D$, is a bounded negative psh
exhaustion $\psi$ of $D$. For a fixed $o\in D$ and
sufficiently small $\delta>0$, the components of
$\{\psi<-\delta\}$ containing $o$ have smooth strongly
pseudoconvex boundary. They exhaust $D$ as $\delta\downarrow0$,
since every point can be joined to $o$ by a compact path
in $D$. Thus $D$ is hyperconvex and satisfies
condition~\ref{cond:intro-exhaustion}. Theorem~\ref{v5:thm:intrinsic}
with $h=\eta$ and $\nu=\eta^n$ gives \textup{(iii)}.
Conversely, taking $T=0$ in \textup{(iii)} and applying
Corollary~\ref{cor:intro-zero} gives \textup{(ii)}.

\end{proof}

As an application of Theorem~\ref{thm:intro-strict-bound},
we consider disk bundles over a compact connected
K\"ahler manifold $N$. Let $p:E\to N$ be a holomorphic
vector bundle of positive rank with a Griffiths-negative
Hermitian metric $h$. Suppose that $-c_1(N)-c_1(E)$
is a K\"ahler class on $N$. We set
\[
    s(v)=|v|_h^2,\qquad D_c=\{v\in E:s(v)<c\},\quad c>0.
\]
For $v\in E$ we set $x=p(v)$ and choose a local
holomorphic frame of $E$ near $x$ in which
$h_{\alpha\bar\beta}(x)=\delta_{\alpha\beta}$ and
$\partial h_{\alpha\bar\beta}(x)=0$ for all $\alpha,\beta$.
In the resulting local trivialization, we write a tangent
vector at $v$ as $(u,w)$, where $u\in T_x^{1,0}N$ and
$w\in E_x$. Differentiating
$s=h_{\alpha\bar\beta}v^\alpha\bar v^\beta$ gives the
Levi form of $s$ at $v$ evaluated on $(u,w)$,
\[
 |w|_h^2-\langle\Theta_h(u,\bar u)v,v\rangle_h,
\]
where $\Theta_h(u,\bar u)=-\partial_u\partial_{\bar u}h$
in this frame at $x$. The curvature term
$\langle\Theta_h(u,\bar u)v,v\rangle_h$ is negative
when $u\ne0$ and $v\ne0$. Thus $s$ is plurisubharmonic and
strictly so off the zero section. Since $N$ is compact,
$D_c\Subset E$. The identity $s(tv)=t^2s(v)$ for $t>0$
gives $\left.\frac{d}{dt}s(tv)\right|_{t=1}=2c$
when $s(v)=c$. Thus $D_c$ has smooth
strongly pseudoconvex boundary.

The exact sequence
$0\to p^*E\to TE\to p^*TN\to0$ gives $K_E\simeq p^*L$,
where $L=K_N\otimes\det E^*$. By hypothesis,
$c_1(L)=-c_1(N)-c_1(E)$ has a K\"ahler representative
$\omega_N$. If $k$ is a Hermitian metric on $L$ with
curvature form $\Omega_k$, then $[\Omega_k]=2\pi c_1(L)$.
By \cite[Ch.~VI, Lemma~8.6]{DemaillyCADG},
$2\pi\omega_N-\Omega_k=\ddbar f$ for some
$f\in C^\infty(N,\R)$. The metric $e^{-s}p^*(e^{-f}k)$
on $K_E$ has curvature
\[
 2\pi p^*\omega_N+\ddbar s>0,
\]
since $\ddbar s$ is semipositive and is strictly
positive on nonzero vertical vectors.
Thus $K_{D_c}=K_E|_{D_c}$ is positive.
By Theorem~\ref{thm:intro-strict-bound}\textup{(iii)},
every positive closed $(1,1)$-current on $D_c$ with
vanishing Lelong numbers is the weak initial limit
of a unique smooth instantaneously complete immortal
solution of \eqref{eq:main-flow}. The existence of
a complete negative K\"ahler--Einstein metric on $D_c$
was proved by van Coevering
\cite[Corollary~5.6]{VanCoevering2012}.

For $n\ge2$, the boundary of $\D^n$ contains nonconstant
analytic discs, yet Theorem~\ref{thm:intro-stein-domains}
gives an instantaneously complete solution of
\eqref{eq:main-flow} with weak initial limit zero on $\D^n$.
The absence of such discs does not imply existence even
for this initial current.

\begin{example}\label{ex:spherical-shell}
For $n\geq2$ we consider the domain
\[
    M=\{z\in\C^n:1<|z|<2\}.
\]
Both boundary components are smooth and contain
no nonconstant analytic discs. Indeed, if
$f:\D\to\C^n$ is holomorphic and $|f|$ is constant,
then
\[
    \frac{\partial^2}{\partial\zeta\partial\bar\zeta}
    |f|^2=\sum_{j=1}^n|f_j'|^2=0,
\]
so $f$ is constant.

We fix $1<r<2$ and write $S_r=\{|z|=r\}$. For $1<|z|<r$
there is a unit vector $v\perp z$ since $n\ge2$.
As $|z+\zeta v|^2=|z|^2+|\zeta|^2$, the disc
$|\zeta|\le\sqrt{r^2-|z|^2}$ maps into $M$ with boundary
in $S_r$. For each $f\in\mathcal O(M)$ the maximum
principle \cite[Ch.~I, (4.14)]{DemaillyCADG} applied to
$|f(z+\zeta v)|$ gives $|f(z)|\le\sup_{S_r}|f|$.
Thus $(1+1/j,0,\ldots,0)\in\widehat{(S_r)}_M$ for all
sufficiently large $j$. Since the limit $(1,0,\ldots,0)$
lies outside $M$, this holomorphic hull is not compact in $M$. Hence $M$ is not Stein by
\cite[Ch.~I, Definition~6.16]{DemaillyCADG}.
Theorem~\ref{thm:intro-stein-domains}
therefore implies that $M$ admits neither a
complete negative K\"ahler--Einstein metric nor
an instantaneously complete K\"ahler--Ricci flow
with weak initial limit zero.
\end{example}

For unbounded domains, even smooth strongly
pseudoconvex boundary does not suffice for the
existence of a negative K\"ahler--Einstein metric.

\begin{example}\label{ex:unbounded-strongly-pseudoconvex}
For every $n\geq2$, the domain
\[
    M=\left\{(z,w)\in\C^{n-1}\times\C:
       |w|^2(1+|z|^2)^{1/2}<1\right\}
\]
is Stein and has smooth strongly pseudoconvex
boundary. For $\nu=dV_{\mathrm E}|_M$, let $\mathcal A_\nu$
be the class of stationary viscosity subsolutions of
\eqref{eq:stationary}. We set $Z=\C^{n-1}\times\{0\}$.
We shall prove that
\[
 \mathcal A_\nu\ne\varnothing,\qquad
 \{\varphi_*=-\infty\}=Z,\qquad
 \varphi_*=\sup_{\varphi\in\mathcal A_\nu}\varphi.
\]
In particular, no member of $\mathcal A_\nu$ is locally
bounded on $M$, and $M$ admits no negative K\"ahler--Einstein
metric, even an incomplete one.

For $q(z,w)=|w|^2(1+|z|^2)^{1/2}$, the function $\log q$
is plurisubharmonic on $M\setminus Z$. Hence $\ddbar q\ge0$
there and, by continuity, on $M$. The function
\[
 |z|^2+|w|^2-\log(1-q)
\]
is a smooth strictly plurisubharmonic exhaustion of $M$.
Thus $M$ is Stein by \cite[Theorem~5.2.10, p.~127]{Hormander1990}.

Near $\partial M$, we use the defining function
\[
    \rho(z,w)=\log|w|^2
               +\frac12\log(1+|z|^2).
\]
Since $w\ne0$ on $\partial M$, the differential
$d\rho$ does not vanish there. Moreover,
\[
    \ddbar\rho=\frac12\ddbar\log(1+|z|^2).
\]
A complex tangent vector $(v,\xi)$ to $\partial M$
with $v=0$ must also satisfy $\xi=0$. Hence the
Levi form of $\rho$ is positive definite on the
complex tangent space of $\partial M$, proving
strong pseudoconvexity.

For $a\in\C^{n-1}$ and $R>0$ we consider the map
\[
    F_{R,a}:\B^n\longrightarrow M,\qquad
    F_{R,a}(\zeta,\xi)
       =(a+R\zeta,\lambda_{R,a}\xi),
\]
where
\[
    \lambda_{R,a}
       =\bigl(1+(|a|+R)^2\bigr)^{-1/4}.
\]
For $(\zeta,\xi)\in\B^n$, we have
\[
\begin{aligned}
    q(F_{R,a}(\zeta,\xi))
    &=\lambda_{R,a}^2|\xi|^2
        \sqrt{1+|a+R\zeta|^2}\\
    &\leq |\xi|^2<1.
\end{aligned}
\]
Hence each $F_{R,a}$ is a holomorphic embedding
into $M$, with $F_{R,a}(0)=(a,0)$ and
\[
    |\det dF_{R,a}(0)|^2
    =\frac{R^{2(n-1)}}{\sqrt{1+(|a|+R)^2}}
    \longrightarrow+\infty
    \qquad(R\to\infty).
\]
It follows from \eqref{eq:eisenman-ball} that
\[
    \Psi_M(a,0)=0
    \qquad\text{for every }a\in\C^{n-1}.
\]
For every $\varphi\in\mathcal A_\nu$,
Proposition~\ref{prop:v14-eisenman} gives
$e^\varphi\nu\le\Psi_M$, so $\varphi|_Z=-\infty$.
A negative K\"ahler--Einstein metric, normalized by
$\Ric(\eta)=-\eta$, would give a smooth solution
$\log(\eta^n/\nu)$ of \eqref{eq:stationary} by
\eqref{eq:ricci-density}, a contradiction.

On the other hand, the map
\[
    F:M\longrightarrow\D^n,\qquad
    F(z,w)=(w,w^2z_1,\ldots,w^2z_{n-1})
\]
is holomorphic and has maximal rank on $\{w\ne0\}$.
Indeed, $|w|<1$ and
\[
    |w^2z_j|
    \leq |w|^2|z|
    \leq\frac{|z|}{\sqrt{1+|z|^2}}<1.
\]
Let $\eta_{\D^n}$ be the complete K\"ahler--Einstein metric
on $\D^n$ given by Theorem~\ref{thm:intro-stein-domains},
normalized by $\Ric(\eta_{\D^n})=-\eta_{\D^n}$.
For reference volume $\eta_{\D^n}^n$, the function $0$
solves \eqref{eq:stationary} on $\D^n$.
Thus Proposition~\ref{prop:v14-eisenman} gives
$\mathcal A_\nu\ne\varnothing$ on $M$, and
\eqref{eq:stationary-pullback} yields
\[
 F^*(\eta_{\D^n}^n)\le F^*\nu_{*,\D^n}
 \le e^{\varphi_*}\nu\le\Psi_M.
\]
The left side is strictly positive on $M\setminus Z$,
while $\Psi_M|_Z=0$. Hence $\{\varphi_*=-\infty\}=Z$.

By Theorem~\ref{thm:v14-stationary} and
\eqref{eq:canonical-zero-stationary}, for every $t>0$,
\[
 U_0^\infty(t)=I(t)+t\varphi_*,
 \qquad g_0(t)=t(\theta_\nu+\ddbar\varphi_*).
\]
Thus $g_0(t)\rightharpoonup0$ as $t\downarrow0$.
If $g_0(t)$ were smooth near some $x\in Z$ for some
$t>0$, then $\ddbar\varphi_*=t^{-1}g_0(t)-\theta_\nu$
would be smooth there. By \eqref{eq:ddbar-regularity},
$\varphi_*$ would be smooth near $x$, contrary to
$\varphi_*(x)=-\infty$.
\end{example}

\subsection{Ambient volume forms and logarithmic pairs}
\label{sec:ambient-logarithmic-pairs}

To apply Proposition~\ref{prop:volume-sublevel-completeness},
we use Corollary~\ref{cor:log-volume-source} for the gradient
bound \eqref{eq:sublevel-gradient}. For \eqref{eq:sublevel-trace}
we use either \eqref{eq:source-trace} or the estimate for
pluricanonical sections in the proof of
Lemma~\ref{lem:projective-local}.

\begin{proposition}\label{prop:two-density-transfer}
Let $\pi:M\to X$ be a Stein Riemann domain.
Suppose that $X$ admits smooth positive
volume forms $\nu$ and $\mu$ satisfying
\[
    \theta_\nu>0,\qquad
    \theta_\nu^n\geq\nu,\qquad
    \mu\leq\nu,
\]
and
\[
    c_0\beta\leq\theta_\mu\leq C_0\beta,
    \qquad
    \beta=\sum_{\lambda=1}^k f_\lambda^*b_\lambda,
\]
where $0<c_0\leq C_0$, and the $f_\lambda$
are holomorphic maps from $X$ into
K\"ahler manifolds $(N_\lambda,b_\lambda)$
of nonpositive holomorphic sectional
curvature.

Assume that $\pi(M)\Subset X$ or that
$\log(\nu/\mu)$ has relatively compact
sublevel sets in $X$. Suppose, moreover,
that at every point of $\overline{\pi(M)}$
at least one of the following holds:
\begin{enumerate}[label=\textup{(\roman*)}]
\item $\beta$ is positive definite at that point.

\item For some $m\ge1$ there exist global holomorphic sections
$\sigma_0,\ldots,\sigma_N$ of $K_X^m$, bounded with respect
to $k_\nu^m$, with no common zero on a neighborhood $U$ of
the point, such that the map
\[
 U\longrightarrow\mathbb P^N,\qquad
 z\longmapsto [u_0(z):\cdots:u_N(z)]
\]
is an immersion. Here $\sigma_i=u_i e$ in a local holomorphic
frame $e$ of $K_X^m$. A change of frame multiplies the $u_i$
by a common nonvanishing function.
\end{enumerate}

Then $M$ admits a complete K\"ahler--Einstein
metric $\eta$ satisfying $\Ric(\eta)=-\eta$.
Moreover, every positive closed $(1,1)$-current
$T$ with vanishing Lelong numbers on $M$
admits a unique smooth instantaneously complete
immortal K\"ahler--Ricci flow with weak
initial limit $T$.
\end{proposition}

\begin{proof}
Let $T$ be a positive closed $(1,1)$-current
on $M$ with vanishing Lelong numbers. Since $\pi$
is locally biholomorphic, the pulled-back volume
forms satisfy
\[
    \theta_{\pi^*\nu}>0,\qquad
    \theta_{\pi^*\nu}^n\geq\pi^*\nu,\qquad
    \pi^*\mu\leq\pi^*\nu.
\]
We henceforth omit the pullback notation for
these volume forms and their logarithmic curvatures
on $M$.

The exhaustion constructed in \hyperlink{krf-stein-exhaustion}{Subsection~\ref*{sec:stein-exhaustion-criterion}} gives
condition~\ref{cond:intro-exhaustion} since $M$ is Stein.
Writing $T=\alpha+\ddbar\psi$ as in Lemma~\ref{v5:lem:bott},
we let $(D_j)$ and $g_j(t)$ be the exhaustion and the
instantaneously complete solutions of \eqref{eq:main-flow}
given by Lemma~\ref{lem:closed-comparison} for $T$ and $\nu$.
For $0<a_0<a<S$ we set
\[
    F_j=\log\frac{g_j(t)^n}{t^n\nu},
    \qquad
    J_j=1+\log\frac{g_j(t)^n}{a_0^n\mu}.
\]
By \eqref{eq:volume}, we have $F_j\geq0$.
Moreover,
\begin{equation}\label{eq:transfer-density-relation}
    J_j=1+F_j+n\log(t/a_0)+\log(\nu/\mu).
\end{equation}
In particular, $J_j\geq1+F_j$ for $t\geq a_0$.

The holomorphic maps $f_\lambda\circ\pi$ satisfy
the hypotheses of Corollary~\ref{cor:log-volume-source},
since
\[
    c_0\pi^*\beta\leq\theta_\mu
    \leq C_0\pi^*\beta,
    \qquad
    \pi^*\beta=
    \sum_{\lambda=1}^k(f_\lambda\circ\pi)^*b_\lambda.
\]
Thus on $[a,S]$ we have
\begin{equation}\label{eq:transfer-source-bounds}
    \tr_{g_j}\pi^*\beta\leq C_{a,S}J_j,
    \qquad
    |d\log J_j|_{g_{j,\R}}\leq C_{a,S},
\end{equation}
uniformly in $j$, with $a_0$ fixed.

Let $b$ be a smooth positive Hermitian metric
on $X$. Near a point satisfying \textup{(i)},
$\beta\geq c_xb$ for some $c_x>0$.
Consequently, the first inequality in
\eqref{eq:transfer-source-bounds} gives
\[
    \tr_{g_j}\pi^*b\leq C J_j
\]
over a sufficiently small neighborhood
of that point.

Let $x$ satisfy \textup{(ii)}, and let
$\sigma_0,\ldots,\sigma_N$ be the corresponding
sections of $K_X^m$. After rescaling the
sections by a common positive constant,
we may assume that
\[
    Q=\sum_{\ell=0}^N
          |\sigma_\ell|_{k_\nu^m}^2\leq1.
\]
Let $f=[\sigma_0:\cdots:\sigma_N]$ on
$\{Q>0\}$. We set
\[
    H_j=\tr_{g_j}\pi^*(f^*\omega_{\rm FS}).
\]
Using the natural isomorphism
$K_M\simeq\pi^*K_X$, we regard the pulled-back
sections as global holomorphic sections of $K_M^m$.
Their sum of squared norms with respect to the
pulled-back reference metric is $Q\circ\pi$, and
\[
    \ddbar\log(Q\circ\pi)
    =\pi^*(f^*\omega_{\rm FS})-m\theta_\nu
\]
on $\{Q\circ\pi>0\}$.

On $\{Q\circ\pi>0\}$ we set
\[
 Z_j=(Q\circ\pi)^3e^{-3mF_j}H_j,\qquad
 P_j=\partial_t-\Delta_{g_j(t)}.
\]
As in the proof of \eqref{eq:projective-weighted-trace},
$Z_j$ extends smoothly by zero across $\{Q\circ\pi=0\}$.
Indeed, in any local holomorphic frame $e$ of $K_X^m$,
writing $\sigma_i=u_i e$ and $S_u=\sum_i|u_i|^2$, we have
on $\{Q>0\}$
\[
 Q^3 f^*\omega_{\rm FS}
 =|e|_{k_\nu^m}^{6}
  \bigl(S_u^2\ddbar S_u-S_u\ii\partial S_u\wedge\bar\partial S_u\bigr).
\]
On $\{Z_j>0\}$, \eqref{eq:parabolic-schwarz} with
$H_{\omega_{\rm FS}}=2$ and \eqref{eq:volume} give
\[
 P_j\log Z_j
 \le 2H_j+3(m\tr_{g_j}\theta_\nu-H_j)
       -3m(\tr_{g_j}\theta_\nu-n/t)
 =3mn/t-H_j .
\]
Since $F_j\ge0$ and $Q\le1$, we have $Z_j\le H_j$ there.
By \eqref{eq:parabolic-product-chain},
\[
 P_j Z_j\le (3mn/t)Z_j-Z_j^2.
\]
At a zero of $Z_j$ the same inequality follows from
$\partial_t Z_j=0$ and $\Delta_{g_j(t)} Z_j\ge0$.
On each component of $D_j$, \eqref{eq:maximum-global}
on $[\varepsilon,S]$ gives $(t-\varepsilon)Z_j\le1+3mn$.
Letting $\varepsilon\downarrow0$ gives
\[
 (Q\circ\pi)^3 e^{-3mF_j}H_j\le(1+3mn)/t .
\]
By hypothesis, there exist a neighborhood
$U_x$ of $x$ and constants $c_x,c'_x>0$
such that
\[
    Q\geq c_x,\qquad
    f^*\omega_{\rm FS}\geq c'_xb
    \quad\text{on }U_x.
\]
Consequently,
\[
    \tr_{g_j}\pi^*b
    \leq\frac{C_x}{t}e^{3mF_j}
    \quad\text{on }D_j\cap\pi^{-1}(U_x).
\]

Let $K\subset X$ be compact. Since
$\log(\nu/\mu)$ is bounded on $K$,
\eqref{eq:transfer-density-relation} implies
\[
    J_j\leq F_j+C_{K,a_0,S}
    \qquad\text{on }
    [a,S]\times(D_j\cap\pi^{-1}(K)).
\]
Every point of the compact set
$K\cap\overline{\pi(M)}$ admits a neighborhood
of one of the two types considered above.
Taking a finite subcover and combining the
corresponding trace estimates, we obtain
\begin{equation}\label{eq:transfer-local-trace}
    \tr_{g_j}\pi^*b
    \leq C_{K,a,S}(1+e^{F_j})^{A_K}
\end{equation}
on $[a,S]\times(D_j\cap\pi^{-1}(K))$,
for some $A_K>0$, with constants independent
of $j$.

Since $M$ satisfies condition~\ref{cond:intro-exhaustion}
and $\nu$ satisfies \eqref{eq:intro-density-condition},
Theorem~\ref{R12:smooth}
gives a smooth solution $g_T$ of \eqref{eq:main-flow} with
weak initial limit $T$ and
\[
 g_j\longrightarrow g_T\quad\text{in }
 C^\infty_{\rm loc}((0,\infty)\times M).
\]
We fix $t>a_0$. Since $F_j\leq J_j$, for every
compact $K\subset X$ and every $B>1$,
\eqref{eq:transfer-local-trace} gives a bound
\[
    \tr_{g_j(t)}\pi^*b\leq C_{K,B,t}
\]
on $D_j\cap\pi^{-1}(K)\cap\{J_j(t)\leq B\}$,
with $C_{K,B,t}$ independent of $j$.
Moreover, the gradient estimate in
\eqref{eq:transfer-source-bounds} applies at
time $t$ upon choosing $a_0<a\leq t\leq S$.

We set
\[
    J=1+\log\frac{g_T(t)^n}{a_0^n\mu}.
\]
Passing to the limit in
\eqref{eq:transfer-density-relation}, and using
$F_j\geq0$, we have
\[
    J\geq1+\log(\nu/\mu).
\]
In particular, if $\log(\nu/\mu)$ has relatively
compact sublevel sets in $X$, then
\[
    \pi(\{J\leq B\})
    \subset
    \{x\in X:\log(\nu/\mu)(x)\leq B-1\}
    \Subset X
\]
for every $B>1$. The same relative compactness
conclusion holds immediately if $\pi(M)\Subset X$.

Proposition~\ref{prop:volume-sublevel-completeness} now gives
completeness of $g_T(t)$.
Since $a_0>0$ is arbitrary, the evolution is
instantaneously complete. Uniqueness follows
from Theorem~\ref{v4:thm:comparison}.

Taking $T=0$ and applying Corollary~\ref{cor:intro-zero}
gives a complete metric $\eta$ with $\Ric(\eta)=-\eta$.
\end{proof}

When $\pi(M)\Subset X$, the following curvature assumptions
allow us to use the identity map on a neighborhood of
$\overline{\pi(M)}$ and take $\mu=\nu$ in
Proposition~\ref{prop:two-density-transfer}.

\begin{corollary}\label{cor:nonpositive-ambient}
Let $\pi:M\to X$ be a Stein Riemann domain
such that $\pi(M)\Subset X$. Suppose that a
neighborhood of $\overline{\pi(M)}$ admits
a K\"ahler metric of nonpositive holomorphic
sectional curvature and that its canonical
bundle admits a smooth Hermitian metric of
positive curvature. Then the conclusions of
Proposition~\ref{prop:two-density-transfer}
hold.
\end{corollary}

\begin{proof}
We choose a relatively compact open neighborhood
$U$ of $\overline{\pi(M)}$ whose closure is contained
in the region where both metrics are defined.
Replacing $X$ by $U$, let $b$ denote the
K\"ahler metric and $\nu$ the volume form induced
by the Hermitian metric on the canonical bundle.
The positivity of $\theta_\nu$ on $\overline U$
ensures that the ratio $\theta_\nu^n/\nu$
has a strictly positive lower bound there.
After multiplying $\nu$ by a sufficiently
small positive constant, we have
\[
    \theta_\nu>0,\qquad
    \theta_\nu^n\geq\nu.
\]
Moreover, by compactness,
\[
    c_0b\leq\theta_\nu\leq C_0b
\]
for some $0<c_0\leq C_0$.
Proposition~\ref{prop:two-density-transfer}, with $\mu=\nu$,
$\beta=b$ and the identity map of $X$, gives the assertion.
\end{proof}

For a complement $X=\overline X\setminus D$, we seek two
volume forms $\nu$ and $\mu$ as in
Proposition~\ref{prop:two-density-transfer} for which
$\log(\nu/\mu)$ has relatively compact sublevel sets.
We obtain this growth by assigning different coefficients
to the components of $D$.

\begin{theorem}\label{thm:intro-logarithmic-pairs}
Let $\overline X$ be a smooth connected projective
manifold and let $D=\sum_iD_i$ be a reduced simple
normal crossing divisor such that $K_{\overline X}+D$
is ample. We set $X=\overline X\setminus D$.
For rational numbers $a_i<1$, let
\[
    L_a=K_{\overline X}+\sum_i a_iD_i.
\]
Suppose that for some such $a_i$ and some positive
integer $b$ with $ba_i\in\Z$ for all $i$, there is
a smooth Hermitian metric $h_a$ on $bL_a$ with the
following property. Via the defining sections $s_i$
of $D_i$, multiplication by $\prod_i s_i^{ba_i}$
identifies $K_X^{\otimes b}$ with $(bL_a)|_X$.
Let $\mu$ be the volume form on $X$ induced by
the $b$-th root of this metric on $K_X^{\otimes b}$.
We assume that the curvature
$\beta_\mu=b^{-1}\ii\Theta(bL_a,h_a)|_X=\ddbar\log\mu$
satisfies
\[
    c_0\beta\leq\beta_\mu\leq C_0\beta
    \quad\text{on }X,\qquad
    \beta=\sum_{\lambda=1}^k f_\lambda^*b_\lambda,
\]
for constants $0<c_0\leq C_0$, where
$f_\lambda:X\to(N_\lambda,b_\lambda)$ are
holomorphic maps into K\"ahler manifolds of
nonpositive holomorphic sectional curvature.

Then every Stein Riemann domain $M$ over $X$
admits a complete K\"ahler--Einstein metric
$\eta$ satisfying $\Ric(\eta)=-\eta$, and every
positive closed $(1,1)$-current $T$ on $M$
with vanishing Lelong numbers admits a unique smooth
instantaneously complete immortal K\"ahler--Ricci
flow with weak initial limit $T$.
\end{theorem}

We use $L=K_{\overline X}+D$ to construct $\nu$ and the
metric $h_a$ on $bL_a$ to construct $\mu$. The inequalities
$a_i<1$ will imply that the sublevel sets of $\log(\nu/\mu)$
are relatively compact in $X$. To verify
Proposition~\ref{prop:two-density-transfer}\textup{(ii)}
we use sections of multiples of $L$ vanishing along $D$.
This allows $\beta$ to vanish identically.
For a rational line bundle we use a metric on a positive
integral multiple and divide its curvature by that multiple.

\begin{proof}
Since $L$ is ample, it admits a smooth Hermitian metric
of positive curvature $\omega$ by
\cite[Ch.~VII, Corollary~13.3]{DemaillyCADG}.
Multiplication by the defining section of $D$ identifies
$K_X$ with $L|_X$. By the convention in
Section~\ref{sec:scalar-equations}, the induced volume form
$\nu_0$ satisfies $\theta_{\nu_0}=\omega|_X$.

For each component $D_i$ we fix its defining section $s_i$
and a smooth Hermitian metric $h_i$ on $\mathcal O_{\overline X}(D_i)$.
On $X$ we set $\ell_i=-\log|s_i|_{h_i}^2$.
Replacing $h_i$ by $e^{-A_i}h_i$ replaces $\ell_i$ by
$\ell_i+A_i$. Since $\overline X$ is compact, we may thus
arrange $\ell_i\ge L_0>1$ for all $i$ without changing
$\partial\ell_i$ or $\ddbar\ell_i$. We set
\[
    \nu=c_\nu\nu_0\prod_i\ell_i^{-2},
    \qquad c_\nu>0.
\]
Then
\[
    \theta_\nu
    =\omega
     -2\sum_i\frac{\ddbar\ell_i}{\ell_i}
     +2\sum_i
        \frac{\ii\partial\ell_i\wedge
                     \bar\partial\ell_i}{\ell_i^2}.
\]
Let $\Omega_i$ be the curvature form of $h_i$. On $X$
we have $\ddbar\ell_i=\Omega_i|_X$. By compactness there
are constants $C_i>0$ such that
$-C_i\omega\le\Omega_i\le C_i\omega$ on $\overline X$.
Taking $L_0\ge4\sum_i C_i$ gives
\[
    \theta_\nu\geq\frac12\omega+
       2\sum_i
        \frac{\ii\partial\ell_i\wedge
                     \bar\partial\ell_i}{\ell_i^2}.
\]

We cover $D$ by finitely many coordinate polydiscs
$U\Subset V$ such that the only components meeting $V$
are, after renumbering, $D_i\cap V=\{z^i=0\}$ for
$1\le i\le q$. In holomorphic frames $e_i$ on $V$ with
$s_i=z^i e_i$ and $|e_i|_{h_i}^2=e^{-\psi_i}$ we have
\[
 \ell_i=-\log|z^i|^2+\psi_i,\qquad
 \partial\ell_i=-\frac{dz^i}{z^i}+\partial\psi_i .
\]
The forms $\partial\psi_i$ are bounded on $U$ independently
of the constants $A_i$. Under $K_X\simeq L|_X$ the frame
$dz^1\wedge\cdots\wedge dz^n$ maps to $z^1\cdots z^q$
times a nonvanishing frame of $L$ on $V$. Hence on $U\cap X$
\[
 \nu_0\asymp\prod_{i=1}^q |z^i|^{-2}dV_{\mathrm E}.
\]
The inequality
\[
    |u+v|^2\geq \frac12|u|^2-|v|^2
\]
applied to the evaluation of $\partial\ell_i$
on tangent vectors shows that
\[
    \ii\partial\ell_i\wedge\bar\partial\ell_i
    \geq
    \frac{\ii dz^i\wedge d\bar z^i}{2|z^i|^2}
    -C\omega.
\]
Taking $C$ common to the finitely many polydiscs and
increasing $L_0$ so that $2nC/L_0^2\le1/4$, we obtain
\[
 \theta_\nu\ge\frac14\omega+
 \sum_{i=1}^q\frac{\ii dz^i\wedge d\bar z^i}{|z^i|^2\ell_i^2}.
\]
Since $\omega$ is uniformly equivalent to $g_{\mathrm{Euc}}$
on each $U$, there is a constant $c>0$ such that
\[
    \theta_\nu\geq c\left(
        g_{\mathrm{Euc}}+
        \sum_{i=1}^q
        \frac{\ii dz^i\wedge d\bar z^i}
             {|z^i|^2\ell_i^2}
    \right).
\]
It follows that
\[
    \theta_\nu^n\geq c'
        \prod_{i=1}^q
        \frac{1}{|z^i|^2\ell_i^2}
        dV_{\mathrm E}.
\]
For the components disjoint from $V$, the functions $\ell_i$
are bounded on $U$. Hence on each $U\cap X$,
\[
 \nu_0\prod_i\ell_i^{-2}
 \le C\prod_{i=1}^q(|z^i|^2\ell_i^2)^{-1}dV_{\mathrm E}
 \le C'\theta_\nu^n.
\]
The same comparison of the two volume forms holds on the
compact complement of these polydiscs by smoothness and
positivity. Taking $c_\nu>0$ sufficiently small gives
$\theta_\nu^n\ge\nu$ on $X$.

Let $h_a$ be the given metric on $bL_a$, where $b$ is a
positive integer with $ba_i\in\Z$ for every $i$.
On $X$, multiplication by $\prod_i s_i^{ba_i}$ identifies
$K_X^b$ with $(bL_a)|_X$, also when some $a_i<0$.
The $b$-th root of the induced metric on $K_X^b$ defines
a volume form $\mu$ with $\theta_\mu=\beta_\mu$.
In the coordinates on $V$, the squared norm of the
$b$-th tensor power of $dz^1\wedge\cdots\wedge dz^n$
is $\prod_{i=1}^q|z^i|^{2ba_i}$ times a smooth strictly
positive function on $V$. Thus $\mu$ has density
$\prod_{i=1}^q|z^i|^{-2a_i}$ times a smooth strictly
positive function relative to $dV_{\mathrm E}$.
It follows that there exists $u\in C^\infty(\overline X,\R)$
such that on $X$
\[
 \log(\nu/\mu)=u+\sum_i\bigl((1-a_i)\ell_i-2\log\ell_i\bigr).
\]
Indeed, subtracting the sum cancels all logarithmic terms
in the local expressions for $\nu$ and $\mu$.
For every $i$, the function $(1-a_i)s-2\log s$ is bounded
below on $[L_0,\infty)$ and
\[
 \lim_{s\to\infty}\bigl((1-a_i)s-2\log s\bigr)=+\infty.
\]
If $x_j\in X$ and $x_j\to x\in D_i$, then
$\ell_i(x_j)\to+\infty$, so $\log(\nu/\mu)(x_j)\to+\infty$.
Thus $\log(\nu/\mu)$ is bounded below and its sublevel sets
are relatively compact in $X$. Multiplying $\mu$ by a
sufficiently small positive constant gives $\mu\le\nu$
without changing $\theta_\mu$.

For an integer $p>\sum_i C_i$ the metric on $pL-D$
induced by the metrics on $L$ and $\mathcal O_{\overline X}(D_i)$
has curvature $p\omega-\sum_i\Omega_i>0$.
By \cite[Ch.~VII, Corollary~13.3 and Definition~11.7]{DemaillyCADG},
some positive multiple
\[
 r(pL-D)=mK_{\overline X}+(m-r)D,\qquad m=rp,
\]
is very ample. A basis of its global sections defines a
projective embedding of $\overline X$ by
\cite[Ch.~VII, Proposition~11.10\textup{(a)}]{DemaillyCADG}.
Dividing by $\prod_i s_i^{m-r}$ on $X$ gives sections
$\sigma_0,\ldots,\sigma_N$ of $K_X^m$ with pole order at
most $m-r$ along each $D_i$.

In the frame $(dz^1\wedge\cdots\wedge dz^n)^{\otimes m}$
on $U\cap X$ we therefore have
\[
 |\sigma_\lambda|_{k_\nu^m}^2
 \le C\prod_{i=1}^q |z^i|^{-2(m-r)}
                    |z^i|^{2m}\ell_i^{2m}
 = C\prod_{i=1}^q |z^i|^{2r}\ell_i^{2m}.
\]
Each factor is bounded since $\ell_i=-\log|z^i|^2+\psi_i$,
$\psi_i$ is bounded on $U$ and
$\lim_{y\to\infty}e^{-ry}(1+y)^{2m}=0$.
The finite covering of $D$ and compactness of the remainder
give boundedness on $X$. Division by $\prod_i s_i^{m-r}$
multiplies all local coefficients by the same nonvanishing
factor on $X$. Thus the sections have no common zero there
and define the restriction of the projective embedding to $X$.
This verifies \textup{(ii)} of
Proposition~\ref{prop:two-density-transfer} everywhere on $X$.
Since $\theta_\mu=\beta_\mu$, the curvature comparison in
that proposition holds by hypothesis.
\end{proof}

If $mL_a$ is unitary flat, the divisor
$m(L-L_a)=\sum_i m(1-a_i)D_i$ has support $D$ and its
defining section gives a strictly plurisubharmonic
exhaustion of $X$.

\begin{corollary}\label{v10:thm:flat-log}
Let $\overline X$ be a smooth connected
projective manifold and let $D=\sum_iD_i$
be a reduced simple normal crossing divisor
such that $K_{\overline X}+D$ is ample.
Suppose that, for some rational numbers
$a_i<1$ and some positive integer $m$
with $ma_i\in\Z$, the line bundle
\[
    K_{\overline X}^{\otimes m}\otimes
    \mathcal O_{\overline X}
        \left(\sum_i ma_iD_i\right)
\]
is unitary flat.

Then $\overline X\setminus D$ is Stein
and admits a complete normalized negative
K\"ahler--Einstein metric. Moreover, every
positive closed $(1,1)$-current $T$ with
vanishing Lelong numbers on any Stein
Riemann domain over $\overline X\setminus D$
admits a unique smooth instantaneously
complete immortal K\"ahler--Ricci flow
with weak initial limit $T$.
\end{corollary}

\begin{proof}
With $L$ and $L_a$ as in the proof of
Theorem~\ref{thm:intro-logarithmic-pairs}, we have
\[
 A=\sum_i m(1-a_i)D_i,\qquad
 \mathcal O_{\overline X}(A)\simeq L^{\otimes m}\otimes(mL_a)^*.
\]
Here $mL_a$ denotes the integral line bundle in the hypothesis.
We take a metric on $L$ of positive curvature $\omega$
by \cite[Ch.~VII, Corollary~13.3]{DemaillyCADG}.
Together with the flat metric on $mL_a$ it induces a metric
$h_A$ of curvature $m\omega$ on $\mathcal O_{\overline X}(A)$.
For the defining section $s_A$ of $A$ we obtain
\[
 \rho=-\log|s_A|_{h_A}^2,\qquad \ddbar\rho=m\omega
 \quad\text{on }X=\overline X\setminus D.
\]
For every $c\in\R$, the set
$\{\rho\le c\}=\{x\in\overline X:|s_A(x)|_{h_A}^2\ge e^{-c}\}$
is compact and disjoint from $D$. Thus $X$ is Stein by
\cite[Theorem~5.2.10, p.~127]{Hormander1990}.

Theorem~\ref{thm:intro-logarithmic-pairs} applies both to
the identity of $X$ and to every Stein Riemann domain over $X$.
Indeed, the flat metric gives $\beta_\mu=0$, and $\beta=0$
is realized by a constant
holomorphic map.
\end{proof}

For a hypersurface of degree $d$ in $\mathbb P^n$,
the choice $a_i=(n+1)/d$ makes $dL_a$ trivial.

\begin{corollary}\label{cor:projective-hypersurface}
Let $D=\sum_iD_i$ be a reduced simple normal crossing
divisor in $\mathbb P^n$ of total degree $d>n+1$. Then every
Stein Riemann domain over $\mathbb P^n\setminus D$
admits a complete normalized negative
K\"ahler--Einstein metric, and every positive
closed $(1,1)$-current $T$ with vanishing
Lelong numbers on that Riemann domain admits
a unique smooth instantaneously complete
immortal K\"ahler--Ricci flow with weak
initial limit $T$.
\end{corollary}

\begin{proof}
A homogeneous equation of degree $d$ for $D$ gives
$\mathcal O_{\mathbb P^n}(D)\simeq\mathcal O(d)$.
By \cite[Ch.~VII, (10.2), p.~347]{DemaillyCADG},
$K_{\mathbb P^n}\simeq\mathcal O(-n-1)$. Hence
$K_{\mathbb P^n}+D\simeq\mathcal O(d-n-1)$ is ample, and
\[
 K_{\mathbb P^n}^{\otimes d}\otimes
 \mathcal O_{\mathbb P^n}((n+1)D)
 \simeq\mathcal O(-d(n+1)+(n+1)d)
 \simeq\mathcal O_{\mathbb P^n}.
\]
Thus $a_i=(n+1)/d<1$ gives a flat metric on $dL_a$.
Theorem~\ref{thm:intro-logarithmic-pairs} with
$\beta_\mu=\beta=0$ gives both assertions, as in
Corollary~\ref{v10:thm:flat-log}.
\end{proof}

\subsection{Fibrations, coverings and homogeneous manifolds}

We first verify condition~\ref{cond:intro-exhaustion}
using a plurisubharmonic exhaustion. Under
condition~\ref{cond:intro-proper-map}, a curvature bound
on the base will instead give completeness via
Proposition~\ref{v9:prop:proper}.

\begin{remark}\label{v4:prop:nonstein}
Suppose that $M$ satisfies \eqref{eq:intro-reference-geometry}.
For compact $M$, Theorem~\ref{thm:v13-general} gives a smooth
immortal solution $g_T$ of \eqref{eq:main-flow} for each positive
closed $(1,1)$-current $T$ with vanishing Lelong numbers.
Every $g_T(t)$ is then complete.

Suppose $M$ is noncompact and admits a smooth psh exhaustion
$\rho$ strictly psh outside a compact set $K$. Let $c_*$
be its upper endpoint as in Subsection~\ref{sec:stein-exhaustion-criterion}.
We fix $o\in M$. By Sard's theorem
\cite[Theorem~6.10]{LeesmoothmanifoldBook} there are regular values
$c_1<c_2<\cdots$ with $c_1>\max_{K\cup\{o\}}\rho$
and $c_j\to c_*$. Let $D_j$ be the component of
$\{\rho<c_j\}$ containing $o$. Then
$\overline D_j\subset D_{j+1}$ since $\overline D_j$ is
connected and $\rho\le c_j<c_{j+1}$ on $\overline D_j$.
For each $x\in M$, the maximum of $\rho$ on a path from
$o$ to $x$ is less than $c_*$, so $x\in D_j$ for all
large $j$. Each $D_j\Subset M$ has smooth strongly
pseudoconvex boundary since $\partial D_j\subset
\{\rho=c_j\}\subset M\setminus K$. This proves
condition~\ref{cond:intro-exhaustion}. If $M$ is hyperconvex,
Theorem~\ref{v5:thm:intrinsic} gives instantaneous completeness
of $g_T$ for every such $T$.

In particular, the reference-metric condition
\eqref{eq:intro-reference-geometry} is satisfied whenever
$M$ admits a complete K\"ahler metric $h$ such that
\[
    -Ch\leq\Ric(h)\leq-\kappa h
\]
for constants $C\geq\kappa>0$. Indeed, taking
$\nu=\kappa^n h^n$, we have
\[
    \kappa h\leq\theta=-\Ric(h)\leq Ch,
    \qquad \theta^n\geq\nu.
\]
\end{remark}

For manifolds admitting proper holomorphic maps onto Stein
manifolds, completeness may instead be obtained from the
geometry of the base.

\begin{corollary}\label{v5:cor:proper-negative}
\label{v9:cor:compact-product}
Suppose that $M$ admits a smooth positive volume form
$\nu$ satisfying \eqref{eq:intro-density-condition}
and that $\pi:M\to B$ satisfies
condition~\ref{cond:intro-proper-map}. Assume that $B$ admits a
complete K\"ahler metric $h_B$ whose holomorphic sectional
curvature is bounded above by a negative constant outside
a compact subset of $B$.

Then every positive closed $(1,1)$-current $T$ on $M$ with
vanishing Lelong numbers admits a unique smooth
instantaneously complete immortal K\"ahler--Ricci flow
with weak initial limit $T$.

In particular, this conclusion holds on $X\times B$ whenever
$X$ is a compact negative K\"ahler--Einstein manifold and
$B$ is a Stein manifold admitting both a complete negative
K\"ahler--Einstein metric and a comparison metric $h_B$
as above.
\end{corollary}

\begin{proof}
By Lemma~\ref{lem:closed-comparison} and
Theorem~\ref{R12:smooth}, the instantaneously complete
solutions $g_j$ of \eqref{eq:main-flow} on the exhaustion
domains $D_j$ satisfy
\[
    g_j\longrightarrow g_T
    \quad\text{in }C^\infty_{\rm loc}((0,\infty)\times M),
    \qquad
    g_T(t)\rightharpoonup T\quad(t\downarrow0).
\]
Thus \eqref{eq:map-smooth-limit} holds with $g=g_T$.
Proposition~\ref{v9:prop:proper} applied to $\pi$ gives
completeness of $g_T(t)$ for every $t>0$. Uniqueness
follows from Theorem~\ref{v4:thm:comparison}.

If $H_{h_B}\leq-\kappa<0$ on all of $B$, we take
$f=\pi|_{D_j}$, $r_0=n$, $\phi=A=0$ and
$c=-\Lambda_n(-\kappa)=\kappa(n+1)/(2n)$ in
Proposition~\ref{prop:weighted-schwarz}.
For the constant curvature bound $-\kappa$, both
sides of \eqref{eq:weighted-schwarz-condition} vanish
by \eqref{eq:royden-coefficient}.
Thus \eqref{eq:weighted-schwarz-tensor} gives
$g_j(t)\geq ct\,\pi^*h_B$ on $D_j$. Passing to
the limit in \eqref{eq:map-smooth-limit} yields
\[
 g_T(t)\ge\frac{\kappa(n+1)}{2n}\,t\,\pi^*h_B .
\]

For the product assertion, let $\eta_X$ and $\eta_B$ be
the normalized negative K\"ahler--Einstein metrics on
$X$ and $B$, respectively. The product metric
\[
    \eta=\pi_X^*\eta_X+\pi_B^*\eta_B
\]
is complete and satisfies $\Ric(\eta)=-\eta$ by
\eqref{eq:ricci-product}. Thus $\nu=\eta^n$ satisfies
\eqref{eq:intro-density-condition} with
$\ddbar\log\nu=\eta$. If $\dim_{\C}B>0$,
the projection $X\times B\to B$ is a
proper submersion. The exhaustion of the Stein manifold $B$
from \hyperlink{krf-stein-exhaustion}{Subsection~\ref*{sec:stein-exhaustion-criterion}} therefore verifies
condition~\ref{cond:intro-proper-map}. If $B$ is a point,
the conclusion follows from Theorems~\ref{thm:v13-general}
and~\ref{v4:thm:comparison} by compactness of $X$.
\end{proof}

For a noncompact hyperbolic Riemann surface, the complete
metric of curvature $-1$ and Corollary~\ref{cor:curve-base}
allow us to apply Corollary~\ref{v5:cor:proper-negative}
even when the map has critical points.

\begin{corollary}\label{cor:hyperbolic-base-complete}
Suppose that $M$ admits a smooth positive volume form
satisfying \eqref{eq:intro-density-condition} and a proper
surjective holomorphic map onto a noncompact hyperbolic
Riemann surface $B$. Then every positive closed $(1,1)$-current
on $M$ with vanishing Lelong numbers admits a unique smooth
instantaneously complete immortal K\"ahler--Ricci flow
with the prescribed weak initial limit.
\end{corollary}

\begin{proof}
The open Riemann surface $B$ is Stein
\cite[Ch.~V, p.~134]{GrauertRemmert2004}.
Corollary~\ref{cor:curve-base} supplies the exhaustion in
condition~\ref{cond:intro-proper-map}. Since $B$ is hyperbolic,
its universal covering surface is $\D$ by
\cite[Ch.~VIII, Theorem~11.12]{DemaillyCADG}.
The normalized metric $b_\D$ of
Corollary~\ref{cor:caratheodory-length} is invariant under
automorphisms of $\D$ by Theorem~\ref{v4:thm:comparison}
applied to $t b_\D$ and its pullback, both with weak initial
limit zero. It therefore descends to
a metric of curvature $-1$ on $B$, complete by
\cite[Corollary~6.24]{LeeRiemannian2018}.
Corollary~\ref{v5:cor:proper-negative} now applies.
\end{proof}

\begin{remark}
Suppose instead that $B$ is hyperconvex and $\pi:M\to B$
is a proper holomorphic map. For a bounded negative psh
exhaustion $\rho$ of $B$ and $c<0$,
\[
 \{\rho\circ\pi<c\}\subset\pi^{-1}(\overline{\{\rho<c\}})
 \Subset M.
\]
Thus $\rho\circ\pi$ is a bounded negative psh exhaustion
of $M$. Under the hypotheses of Theorem~\ref{v5:thm:intrinsic}
this gives instantaneous completeness of $g_T$ for each
positive closed $(1,1)$-current $T$ with vanishing Lelong
numbers.

In particular, this applies to $X\times B$, where $X$
is a compact negative K\"ahler--Einstein manifold and $B$
is a hyperconvex Stein manifold admitting a complete
negative K\"ahler--Einstein metric. In both this case and
Corollary~\ref{v5:cor:proper-negative}, the initial current
on $X\times B$ need not be a sum of pullbacks from the
two factors.
\end{remark}

We next consider the behavior of smooth existence and
instantaneous completeness under holomorphic coverings.

\begin{remark}\label{v5:rem:cover}
Let $\pi:N\to M$ be a connected unramified holomorphic
covering. By Corollary~\ref{cor:v14-cover}, the smooth
immortal existence conclusions of
Theorems~\ref{thm:v13-general} and
\ref{thm:v17-car-stein} descend from $N$ to $M$.

For a positive closed $(1,1)$-current $T$ on $M$ with
vanishing Lelong numbers, $\pi^*T$ also has vanishing Lelong
numbers by \eqref{eq:lelong-normalization} in local coordinates
pulled back by $\pi$. If $N$ is hyperconvex and satisfies the
hypotheses of Theorem~\ref{v5:thm:intrinsic}, that theorem
and Proposition~\ref{v9:prop:lifespan} give
\[
 S_{\max}(M,T)=S_{\max}(N,\pi^*T)=+\infty.
\]
By Theorem~\ref{v4:thm:comparison}, the instantaneously complete
solutions of \eqref{eq:main-flow} on $M$ with weak initial
limit $T$ agree on common intervals. They define a unique
such solution for all $t>0$.

In particular, if $M$ admits a complete normalized negative
K\"ahler--Einstein metric $\eta$ and $N$ is a hyperconvex Stein
manifold, then $h=\pi^*\eta$ is complete by
\cite[Corollary~6.24]{LeeRiemannian2018}. Taking $\nu=h^n$
gives \eqref{eq:intro-reference-geometry} on $N$, and
\hyperlink{krf-stein-exhaustion}{Subsection~\ref*{sec:stein-exhaustion-criterion}} gives condition~\ref{cond:intro-exhaustion}.
\end{remark}

On a Riemann surface with a complete metric $\eta$ satisfying
$\Ric(\eta)=-\eta$, the volume inequality in
Theorem~\ref{thm:v13-general} with $h=\eta$ and $\nu=\eta$
reduces to the metric inequality $g_T(t)\ge t\eta$.

\begin{corollary}\label{cor:surface-correspondence}
Let $M$ be a connected Riemann surface. The following
conditions are equivalent.
\begin{enumerate}[label=\textup{(\roman*)}]
\item The universal covering surface of $M$ is biholomorphic to $\D$.
\item For some smooth positive volume form $\nu$ on $M$,
the stationary equation \eqref{eq:stationary} admits a
viscosity subsolution.
\item $M$ admits a K\"ahler metric $\eta$ with $\Ric(\eta)=-\eta$.
\item For every positive closed $(1,1)$-current $T$ on $M$
with vanishing Lelong numbers, $g_T$ is a smooth
instantaneously complete immortal solution of
\eqref{eq:main-flow} with weak initial limit $T$, unique among
instantaneously complete solutions on their common intervals.
\end{enumerate}
Whenever these equivalent conditions hold, $M$ admits
a complete K\"ahler--Einstein metric $\eta_*$ satisfying
$\Ric(\eta_*)=-\eta_*$.
In \textup{(iv)} it suffices to require an instantaneously
complete solution from $T=0$ on some interval $(0,S)$, $S>0$.
\end{corollary}

\begin{proof}
Let $\pi:\widetilde M\to M$ be the universal covering.
By \cite[Ch.~VIII, Theorem~11.12]{DemaillyCADG},
$\widetilde M$ is biholomorphic to $\mathbb P^1$, $\C$ or $\D$.
Under \textup{(ii)}, Corollary~\ref{cor:v14-cover} gives
$\mathcal A_{\pi^*\nu}\ne\varnothing$ for \eqref{eq:stationary}
on $\widetilde M$. If $\widetilde M=\C$ or $\mathbb P^1$,
then for every $x\in\widetilde M$ there is an affine chart
$\zeta$ onto $\C$ with $\zeta(x)=0$.
The maps $z\mapsto\zeta^{-1}(Rz)$ from $\D$ have derivative
$R$ at zero in this chart. By \eqref{eq:eisenman-ball},
$\Psi_{\widetilde M}(x)=0$. Thus every
$\varphi\in\mathcal A_{\pi^*\nu}$ would satisfy
$e^\varphi\pi^*\nu\le\Psi_{\widetilde M}=0$ by
Proposition~\ref{prop:v14-eisenman}, a contradiction.
This proves \textup{(ii)}$\Rightarrow$\textup{(i)}.

Under \textup{(i)}, Theorem~\ref{thm:v17-convex-domains}
on $\D$ and Proposition~\ref{v9:prop:lifespan} give
$S_{\max}(M,0)=S_{\max}(\D,0)=+\infty$.
By Corollary~\ref{cor:intro-zero}, even existence of an
instantaneously complete solution of \eqref{eq:main-flow}
from zero on a short interval gives a complete metric in
\textup{(iii)}. Conversely, for any metric in \textup{(iii)},
$\varphi=0$ solves \eqref{eq:stationary} with $\nu=\eta$,
which proves \textup{(ii)}.

For the complete metric $\eta$ obtained under \textup{(i)},
Theorem~\ref{thm:v13-general} gives a smooth immortal
solution $g_T$ of \eqref{eq:main-flow} with weak initial
limit $T$ and $g_T(t)\ge t\eta$.
Thus each $g_T(t)$ is complete, and Theorem~\ref{v4:thm:comparison}
gives uniqueness. This proves \textup{(iv)}, whose specialization
to $T=0$ gives the converse by Corollary~\ref{cor:intro-zero}.

The same equivalence holds if one requires only smooth immortal
canonical evolution for all the data in \textup{(iv)}, or only
smoothness and strict positivity of $g_0(t)$ for every $t>0$.
Indeed, the first condition implies the second, which implies
\textup{(iii)} by Theorem~\ref{thm:v14-stationary}.
The volume form of a metric in \textup{(iii)} satisfies
\eqref{eq:intro-density-condition}. For any $\nu$ satisfying
\eqref{eq:intro-density-condition}, $0\in\mathcal A_\nu$.
Thus one may also require in \textup{(ii)} a locally bounded
subsolution or one with vanishing Lelong numbers. The change
of reference in \eqref{eq:scalar-gauge-change} preserves both
properties.

For a positive $(1,1)$-current on a Riemann surface,
\cite[Ch.~III, (5.7)]{DemaillyCADG} gives
$\nu(T,x)=\lim_{r\downarrow0}T(B(x,r))=T(\{x\})$
in a local coordinate. Thus the data in \textup{(iv)}
are precisely the nonatomic nonnegative Radon measures.
Under \textup{(i)}, the theorem of Topping and Yin in
\cite[Theorem~1.3]{ToppingPeachey2025} gives a complete
conformal Ricci flow $G(\tau)$ for all $\tau>0$ with area
measures converging weakly to $T$. By
\eqref{eq:real-metric-evolution}, the K\"ahler form of
$G(t/2)$ solves \eqref{eq:main-flow}. It is also its area
form, so Theorem~\ref{v4:thm:comparison} identifies it
with $g_T(t)$.
\end{proof}

The structure theorem of Dorfmeister and Nakajima
\cite[\S7.7 and \S7.8, Remark~1]{DorfmeisterNakajima1988}
describes a homogeneous K\"ahler manifold as a holomorphic
fiber bundle over a bounded homogeneous domain. We show
that for a homogeneous negative K\"ahler--Einstein metric
the fibers are points.

\begin{corollary}\label{cor:homogeneous-einstein}
Let $M$ be a connected complex manifold admitting a
connected unramified holomorphic covering $\pi:N\to M$,
where $N$ admits a complete K\"ahler--Einstein metric
$\eta$ satisfying $\Ric(\eta)=-\eta$ and homogeneous
under holomorphic isometries.

Then every positive closed $(1,1)$-current $T$ on $M$
with vanishing Lelong numbers admits a unique smooth
instantaneously complete immortal K\"ahler--Ricci flow
with weak initial limit $T$.

In particular, the conclusion holds on bounded homogeneous
domains and their connected unramified holomorphic
covering quotients.
\end{corollary}

\begin{proof}
By \cite[\S7.7 and \S7.8, Remark~1]{DorfmeisterNakajima1988},
there is a holomorphic fiber bundle $p:N\to B$ over a
bounded homogeneous domain $B$,
with fiber biholomorphic to $F_0\times F_c$, where $F_0$
is a flat homogeneous K\"ahler manifold and $F_c$ is a
compact simply connected homogeneous K\"ahler manifold.
We show that both factors are zero-dimensional.

Suppose $r=\dim_{\C}F_0>0$. We set $n=\dim_{\C}N$.
At one point of $F_0$, compactness of the unit tangent
sphere gives a common interval $(-\epsilon,\epsilon)$
of existence for all unit speed geodesics starting there.
By homogeneity the same interval works at every point,
so these geodesics extend to $\R$. The universal Riemannian
cover of $F_0$ is complete by
\cite[Corollary~6.24]{LeeRiemannian2018} and isometric
to $\R^{2r}$ by \cite[Theorem~12.4]{LeeRiemannian2018}.
The lifted complex structure is parallel and hence constant
in Euclidean coordinates. An orthonormal complex basis
therefore gives a holomorphic covering $q:\C^r\to F_0$.

Over a trivializing neighborhood $U\subset B$, we identify
$p^{-1}(U)$ with $(U\times F_c)\times F_0$. For a holomorphic
coordinate embedding $\jmath:\D^{n-r}\to U\times F_c$ we set
\[
 F_R:\D^{n-r}\times\D^r\longrightarrow N,\qquad
 F_R(z,w)=(\jmath(z),q(Rw)),\qquad R>0,
\]
where $\D^0$ is a point. At $x=F_R(0)=F_1(0)$, in fixed
coordinates, $|\det d(F_R)_0|=R^r|\det d(F_1)_0|$ and
$\det d(F_1)_0\ne0$. Thus the polydisc version of
\eqref{eq:eisenman-ball} gives $\Psi_N^{\D^n}(x)=0$.
But $\varphi=0$ solves \eqref{eq:stationary} for $\nu=\eta^n$,
so Proposition~\ref{prop:v14-eisenman} gives
$0<\eta^n(x)\le\Psi_N^{\D^n}(x)$. Hence $F_0$ is a point.

Now $F_c=p^{-1}(b)$ for some $b\in B$. The exact sequence
\[
 0\longrightarrow TF_c\longrightarrow TN|_{F_c}
 \xrightarrow{\,dp\,}F_c\times T_bB\longrightarrow0
\]
gives $K_N|_{F_c}\simeq K_{F_c}$ on taking dual determinants,
since $\det T_b^*B$ is a fixed line. Thus the metric induced
by $\eta$ on $K_N$ gives a metric on $K_{F_c}$ of curvature
$-\Ric(\eta)|_{F_c}=\eta|_{F_c}$.

Suppose $d=\dim_{\C}F_c>0$. For a Lie group acting transitively
by holomorphic isometries on $F_c$, each orbit map is a
submersion by \cite[Theorem~7.25]{LeesmoothmanifoldBook}.
The $(1,0)$ parts of the infinitesimal generators are
holomorphic, by differentiation of the holomorphic action
maps, and span $T^{1,0}_xF_c$ at each $x$. Choosing $d$ of
them independent at one point and taking their exterior
product gives a nonzero holomorphic section $s$ of $K_{F_c}^{-1}$.
At a maximum of its squared norm for the dual metric we have
$|s|^2>0$ and
\[
 0\ge\ddbar\log|s|^2=\eta|_{F_c}>0,
\]
a contradiction. Hence $F_c$ is a point.

It follows that $N$ is biholomorphic to $B$. For any bounded
homogeneous domain $B$, there is a biholomorphism $\Phi:V\to B$
from a convex Siegel domain by
\cite[Proposition~2.7 and Theorem~2.8]{MiebachHomogeneous2010}.
If $V$ contained a complex affine line, every component of
$\Phi$ would be constant on that line by Liouville's theorem,
contrary to injectivity.

Let $T$ be a positive closed $(1,1)$-current on $M$ with
vanishing Lelong numbers. For any covering $\pi:N\to M$
as in the statement with $N$ biholomorphic to a bounded
homogeneous domain, Theorem~\ref{thm:v17-convex-domains}
in the coordinates on $V$ and Proposition~\ref{v9:prop:lifespan}
give
\[
 S_{\max}(M,T)=S_{\max}(N,\pi^*T)=+\infty,
\]
since $\pi^*T$ has vanishing Lelong numbers by
\eqref{eq:lelong-normalization}. Theorem~\ref{v4:thm:comparison}
gives agreement on common intervals and hence the unique
instantaneously complete immortal solution of \eqref{eq:main-flow}
with weak initial limit $T$.
\end{proof}

\subsection{Limitations of holomorphic-map criteria}
\label{sec:limitations-holomorphic-maps}

The manifold in Example~\ref{ex:flatbundle} admits only
constant holomorphic functions, although its universal cover
is the bidisc. In Proposition~\ref{prop:v17-entire} the length
hypothesis of Proposition~\ref{prop:family-schwarz} fails on
every connected unramified holomorphic cover. Both manifolds
admit instantaneously complete immortal solutions of
\eqref{eq:main-flow} for every positive closed $(1,1)$-current
with vanishing Lelong numbers.

\begin{example}
\label{ex:flatbundle}
Let $C$ be a compact hyperbolic curve of genus $g\ge2$,
$p:\D\to C$ its universal covering and $\Gamma$ its group of
deck transformations. By \cite[Ch.~VI, (10.1)]{DemaillyCADG},
there is a nonzero holomorphic one-form $\alpha$ on $C$.
Since $\D$ is simply connected, $p^*\alpha=du$ for a
holomorphic function $u$ on $\D$. For each $\gamma\in\Gamma$,
\[
 d(u\circ\gamma-u)=\gamma^*p^*\alpha-p^*\alpha=0.
\]
Thus $c(\gamma)=u\circ\gamma-u$ defines a homomorphism
$c:\Gamma\to(\C,+)$. If $c=0$, then $u$ descends to a
holomorphic function on $C$, hence is constant, contrary
to $\alpha\ne0$. For $\gamma_0$ with $c(\gamma_0)\ne0$
and $\lambda\in\R\setminus\mathbb Q$ the character
\[
 \chi(\gamma)=\exp\left(2\pi\ii\lambda\,
       \Re\frac{c(\gamma)}{c(\gamma_0)}\right)
\]
has infinite image since $\chi(\gamma_0)=e^{2\pi\ii\lambda}$.

The action of $\Gamma$ on $\D^2$ given by
\[
 \gamma\cdot(z,w)=(\gamma z,\chi(\gamma)w)
\]
is free and properly discontinuous since its projection to
the first factor is the deck action on $\D$. The quotient
$M=\D^2/\Gamma$ is a disk bundle over $C$ with compact zero
section. Its fibers are closed in $M$ and biholomorphic to
$\D$, so $M$ is noncompact. The product of the two metrics
$b_\D$ descends to a complete normalized negative
K\"ahler--Einstein metric on $M$ by invariance under the
action, \eqref{eq:ricci-product} and
\cite[Corollary~6.24]{LeeRiemannian2018}.

For $f\in\mathcal O(M)$ let $F$ be its lift to $\D^2$.
The Taylor series in the second variable is
\[
 F(z,w)=\sum_{j\ge0}a_j(z)w^j,\qquad
 a_j(z)=\frac{\partial_w^j F(z,0)}{j!}\in\mathcal O(\D).
\]
It converges locally uniformly on $\D^2$ by the Cauchy
estimates. Comparing coefficients in
$F(\gamma z,\chi(\gamma)w)=F(z,w)$ gives
\[
 a_j(\gamma z)=\chi(\gamma)^{-j}a_j(z).
\]
Thus $|a_j|$ descends to $C$ and attains its maximum there.
Consequently $a_j$ attains its maximum modulus on $\D$
and is constant. For $j\ge1$, $\chi(\gamma_0)^j\ne1$,
so $a_j=0$. Hence $F=a_0$.

Thus $\mathcal O(M)=\C$, and $F_C$ in
Corollary~\ref{cor:caratheodory-length} vanishes identically.
If $\Phi:M\to X$ is holomorphic and $X$ is Stein, then
$f\circ\Phi$ is constant for every $f\in\mathcal O(X)$.
Since $\mathcal O(X)$ locally separates points
\cite[Ch.~I, Definition~6.16\textup{(b)}]{DemaillyCADG},
$\Phi$ is locally constant and hence constant on the
connected manifold $M$.

For every positive closed $(1,1)$-current $T$ on $M$ with
vanishing Lelong numbers, its pullback by the quotient map
$\pi:\D^2\to M$ has vanishing Lelong numbers by
\eqref{eq:lelong-normalization}.
Theorem~\ref{thm:v17-convex-domains} on $\D^2$ and
Proposition~\ref{v9:prop:lifespan} give
$S_{\max}(M,T)=S_{\max}(\D^2,\pi^*T)=+\infty$.
As in Remark~\ref{v5:rem:cover}, Theorem~\ref{v4:thm:comparison}
gives a unique instantaneously complete immortal solution
of \eqref{eq:main-flow} with weak initial limit $T$.
\end{example}

In the next example each connected unramified holomorphic
cover contains a properly embedded copy of $\C$ on which
every map allowed in Proposition~\ref{prop:family-schwarz}
is constant.

\begin{proposition}\label{prop:v17-entire}
For every $n\geq2$, there exists a connected
Stein manifold $M$ of dimension $n$ admitting
a complete K\"ahler--Einstein metric $\eta$
satisfying $\Ric(\eta)=-\eta$, with the
following property.

For every connected unramified holomorphic
covering $\pi:\widetilde M\to M$, there
exists a proper holomorphic embedding
\[
    \iota:\C\to\widetilde M
\]
such that $f\circ\iota$ is constant for
every holomorphic map $f:\widetilde M\to X$
into a K\"ahler manifold whose holomorphic
sectional curvature is bounded above by
a negative constant.
\end{proposition}

\begin{proof}
For an integer $d>n+1$, let $D\subset\mathbb P^n$ be the
zero set of
\[
 P(z)=z_0^d+z_2z_1^{d-1}+z_2^d+\sum_{j=3}^n z_j^d .
\]
At a common zero of the first derivatives of $P$ we have
$z_0=0$ and $z_j=0$ for $3\le j\le n$. Moreover,
\[
 0=\partial_{z_1}P=(d-1)z_2z_1^{d-2},\qquad
 0=\partial_{z_2}P=z_1^{d-1}+dz_2^{d-1}.
\]
Whichever of $z_1,z_2$ vanishes, the second equation forces
the other to vanish. Thus $D$ is smooth.

Let $M=\mathbb P^n\setminus D$. As in the proof of
Corollary~\ref{cor:projective-hypersurface}, the choice
$m=d$ and $a_i=(n+1)/d$ on each component of $D$ verifies
the hypotheses of Corollary~\ref{v10:thm:flat-log}.
Thus $M$ is Stein and admits a complete normalized negative
K\"ahler--Einstein metric.

The restriction of $P$ to $L=\{z_2=\cdots=z_n=0\}$ is $z_0^d$.
Thus
\[
 \iota_0:\C\longrightarrow M,\qquad
 \iota_0(z)=[1:z:0:\cdots:0]
\]
identifies $\C$ with $L\cap M$, a closed submanifold of $M$.
In particular, $\iota_0$ is proper.

For any connected unramified holomorphic covering
$\pi:\widetilde M\to M$, simple connectivity of $\C$ and
\cite[Proposition~A.78]{LeesmoothmanifoldBook} give a lift
$\iota:\C\to\widetilde M$. Locally $\iota$ is the composition
of $\iota_0$ with a holomorphic inverse branch of $\pi$.
Thus $\iota$ is a holomorphic immersion, and
$\pi\circ\iota=\iota_0$ implies injectivity.
For every compact $K\subset\widetilde M$, the set
$\iota^{-1}(K)$ is closed in the compact set
$\iota_0^{-1}(\pi(K))$. Hence $\iota$ is a proper holomorphic
embedding.

Let $(X,b)$ be a K\"ahler manifold
whose holomorphic sectional curvature
satisfies $H_b\leq-\kappa$ for some
$\kappa>0$, and let
$f:\widetilde M\to X$ be holomorphic.

For $R>0$ let $\D_R=\{z\in\C:|z|<R\}$. Pulling back $b_\D$
by $z\mapsto z/R$ gives the complete metric
\[
 b_R=\frac{2R^2\ii\,dz\wedge d\bar z}{(R^2-|z|^2)^2},
 \qquad \Ric(b_R)=-b_R .
\]
Since $\Lambda_1(-\kappa)=-\kappa$ by
\eqref{eq:royden-coefficient}, applying
\eqref{eq:weighted-schwarz-tensor} to the complete solution
$t b_R$ of \eqref{eq:main-flow} on $\D_R$ and the map
$(f\circ\iota)|_{\D_R}$ with $\phi=A=0$, $r_0=1$
and $c=\kappa$ gives
\[
 (f\circ\iota)^*b\le\kappa^{-1}b_R\quad\text{on }\D_R.
\]
Since $b_R\to0$ locally uniformly on $\C$ as $R\to\infty$,
$d(f\circ\iota)=0$.
\end{proof}

For each covering in Proposition~\ref{prop:v17-entire}, the
curve $\gamma(s)=\iota(s)$, $0\le s<\infty$, is divergent
by properness of $\iota$. For every family of maps as in
Proposition~\ref{prop:family-schwarz} on this covering,
\[
 F(\gamma(s);\dot\gamma(s))=0\quad(s\ge0),\qquad L_F(\gamma)=0.
\]
Thus the length hypothesis of Proposition~\ref{prop:family-schwarz}
fails on every such covering, whereas on $M$ the conclusion
of Corollary~\ref{v10:thm:flat-log} applies to the identity
map $M\to M$.

\subsection{Hartogs-type extension theorems}
\label{sec:v12-hartogs}
We study the effect of deleting a closed analytic subset $Z$
of complex codimension at least two on the subsolutions of
\eqref{eq:stationary}, \eqref{eq:intro-scalar} and
\eqref{eq:implicit-scalar-general}. The compact set $K$ in
Lemma~\ref{lem:deletion-local-bound} will be independent of
the subsolution and, in the parabolic case, of time.

If $N$ is connected, so is $N\setminus Z$. Indeed, in a
coordinate ball the complex line through two distinct points
outside $Z$ meets $Z$ in a discrete set, which a path in
the line can avoid. Any two points of $N$ can be joined
by a finite chain of coordinate balls, and each overlap
contains a point outside $Z$.

\begin{lemma}\label{lem:deletion-local-bound}
Let $N$ be a complex manifold of dimension $n$
and let $Z\subset N$ be a closed analytic subset
of complex codimension at least two. For every
$p\in Z$, there exists a basis of coordinate
neighborhoods $U$ of $p$ such that, for each $U$,
there is a compact subset $K\subset U\setminus Z$
and a neighborhood $V\Subset U$ of $p$ satisfying
\[
    \sup_{V\setminus Z}u\leq\sup_K u
\]
for every $u\in\PSH(U\setminus Z)$.
\end{lemma}

\begin{proof}
In coordinates centered at $p$, we choose a holomorphic germ $F$
vanishing on $Z$ with $F\not\equiv0$. Let $F_m$ be the first
nonzero homogeneous term of its Taylor expansion. Taking the
$w$-axis in a direction $\xi$ with $F_m(\xi)\ne0$, we have
\[
 F(w\xi)=w^m\bigl(F_m(\xi)+O(w)\bigr).
\] Thus in every sufficiently
small polydisc $U=Q'\times\D_R$ centered at $p$,
\[
 Z\cap(\{0\}\times\D_R)=\{p\}.
\]
For $0<r<R$, compactness of $\{0\}\times\{|w|=r\}$
gives a polydisc $P'\Subset Q'$ centered at $0$ such that
\[
 K=\overline{P'}\times\{|w|=r\}\subset U\setminus Z.
\]
We set $V=P'\times\D_r$.

By \cite[Chapter~II, Proposition~5.6]{DemaillyCADG},
$Z\cap V$ is a union of smooth strata of complex dimensions
$0,\ldots,n-2$, some possibly empty. On each stratum the
projection $(z',w)\mapsto z'$ has real rank at most
$2n-4<2n-2$. By Sard's theorem
\cite[Theorem~6.10]{LeesmoothmanifoldBook}, the projection
of $Z\cap V$ has measure zero in $P'$. For every $z'$
outside this projection, $\{z'\}\times\overline{\D}_r$
is disjoint from $Z$. The maximum principle
\cite[Chapter~I, (4.14)]{DemaillyCADG} gives
\[
 u(z',w)\leq\sup_{|\zeta|=r}u(z',\zeta)
         \leq\sup_K u\qquad (|w|<r).
\]
Thus $u\leq\sup_K u$ almost everywhere on $V\setminus Z$.
Applying \eqref{eq:psh-ball-mean} on balls compactly contained
in $V\setminus Z$ proves the bound everywhere there.
\end{proof}

Locally, if $f_1,\ldots,f_m$ define $Z$, we may rescale
them on a smaller chart so that
\[
 \chi_Z=\log\sum_{\ell=1}^m|f_\ell|^2\leq0.
\]
By \cite[Chapter~I, Example~5.12]{DemaillyCADG}, $\chi_Z$ is psh.
It is smooth off $Z$ and equal to $-\infty$
precisely on $Z$. In particular, $Z$ is locally pluripolar.
Lemma~\ref{lem:deletion-local-bound} and
\cite[Chapter~I, Theorem~5.24]{DemaillyCADG} therefore give
a unique psh extension of every $u\in\PSH(N\setminus Z)$.
By \eqref{eq:qpsh-ball-values} and upper semicontinuity,
its value at $x\in Z$ is $\limsup_{N\setminus Z\ni y\to x}u(y)$.

\begin{proposition}\label{prop:v17-stationary-deletion}
Let $N$ be a connected complex manifold and let
$Z\subset N$ be a closed analytic subset of complex
codimension at least two. We set $M=N\setminus Z$
and let $\nu$ be a smooth positive volume form on $N$.
Then the restriction map
\[
    \mathcal A_\nu\longrightarrow\mathcal A_{\nu|_M},
    \qquad \varphi\longmapsto\varphi|_M,
\]
is a bijection. If $\mathcal A_\nu\ne\varnothing$,
the stationary envelopes of \eqref{eq:stationary}
on $N$ and $M$ satisfy
\[
    \varphi_{*,M}=\varphi_{*,N}|_M.
\]
\end{proposition}

\begin{proof}
Restriction preserves \eqref{eq:stationary-upper-test}.
Since $Z$ has measure zero, \eqref{eq:qpsh-ball-values} gives
\[
 \varphi_1\leq\varphi_2\ \text{on }N
 \quad\Longleftrightarrow\quad
 \varphi_1|_M\leq\varphi_2|_M
 \qquad(\varphi_1,\varphi_2\in\mathcal A_\nu).
\]

Let $\varphi\in\mathcal A_{\nu|_M}$. In a coordinate
neighborhood $U$ with $\nu=e^{b_\nu}dV_{\mathrm E}$,
let $\widetilde b$ be the psh extension of
$b=\varphi+b_\nu$ from $U\setminus Z$. For $\varepsilon>0$
we set $b_\varepsilon=\widetilde b+\varepsilon\chi_Z$,
with $\chi_Z$ as defined after Lemma~\ref{lem:deletion-local-bound}. If $q$ touches $b_\varepsilon$
from above at a finite value, the point lies outside $Z$
and $q-\varepsilon\chi_Z$ touches $b$ from above. Since
$H(\chi_Z)\geq0$ there, \eqref{eq:stationary-upper-test} gives
\[
 H(q)\geq H(q-\varepsilon\chi_Z)>0,\qquad
 \det H(q)\geq\det H(q-\varepsilon\chi_Z)
       \geq e^{q-\varepsilon\chi_Z}\geq e^q.
\]

For every open neighborhood $G\subset U$ of $x$ and every
$\rho>0$, we have
\[
 \sup_{\substack{y\in G\\0<\varepsilon<\rho}} b_\varepsilon(y)
 =\sup_{y\in G\setminus Z} b(y),
\]
since $\sup_{0<\varepsilon<\rho}\varepsilon\chi_Z(y)=0$
for $y\notin Z$. Taking the infimum over $G$ and $\rho$
gives
\[
 \limsup_{\varepsilon\downarrow0,\,y\to x}b_\varepsilon(y)
 =\widetilde b(x).
\]
Let $q$ touch $\widetilde b$ from above at $x$.
By \eqref{eq:upper-test-transfer} there are upper tests
$q_j$ for $b_{\varepsilon_j}$ at $x_j$, with
$\varepsilon_j\downarrow0$ and $x_j\to x$.
Passing to the limit in \eqref{eq:stationary-upper-test}
for $q_j$ gives
\[
 H(q)(x)\geq0,\qquad \det H(q)(x)\geq e^{q(x)}>0.
\]
Thus $H(q)(x)>0$, proving \eqref{eq:stationary-upper-test}.

The functions $\widetilde b-b_\nu$ agree on overlaps
by \eqref{eq:qpsh-ball-values} and extend $\varphi$
to a member of $\mathcal A_\nu$. Since restriction
preserves the pointwise order in both directions,
Theorem~\ref{thm:v14-stationary} gives
$\varphi_{*,M}=\varphi_{*,N}|_M$.
\end{proof}

For \eqref{eq:intro-scalar} we must also verify
\eqref{eq:intro-upper-trace} at each $p\in Z$, including
the points where $\psi(p)=-\infty$.

\begin{theorem}\label{thm:v12-hartogs}
Let $N$ be a connected complex manifold, $Z\subset N$ a closed
analytic subset of complex codimension at least two and
$M=N\setminus Z$. We fix a smooth positive volume form $\nu$ on
$N$ and a positive closed $(1,1)$-current $T=\alpha+\ddbar\psi$
on $N$. We write $\theta=\ddbar\log\nu$ and use the restricted
data on $M$.
\begin{enumerate}[label=\textup{(\roman*)}]
    \item For $0<S\leq\infty$, restriction gives a bijection
    $\mathcal S_S(N)\to\mathcal S_S(M)$ between the admissible
    classes for \eqref{eq:intro-scalar}. The parabolic envelope
    \eqref{eq:parabolic-envelope} exists on $N$ if and only if
    it exists on $M$. In this case
    \[
       U_S^M=U_S^N|_{(0,S)\times M},\qquad
       g_{T|_M}(t)=g_T(t)|_M\quad(0<t<S).
    \]
    \item For $\delta>0$ and $X\in\{N,M\}$ we set $p_0^X=\psi|_X$.
    For $k\geq1$ let $p_k^X$ denote the envelope
    \eqref{eq:implicit-envelope} for the equation
    \begin{equation}\label{eq:hartogs-step}
        \big((\alpha+k\delta\theta)|_X+\ddbar p\big)^n
        =\exp\big((p-p_{k-1}^X)/\delta\big)\nu|_X .
    \end{equation}
    For every $k\geq1$, the envelopes exist through step $k$
    on $N$ if and only if they exist through step $k$ on $M$.
    In this case $p_k^M=p_k^N|_M$.

    \item Suppose $Z\ne\varnothing$. Whenever $g_T(t)$ is
    smooth and positive definite on $N$, $g_{T|_M}(t)$ is
    incomplete. If $N$ admits a complete K\"ahler--Einstein
    metric $\eta$ with $\Ric(\eta)=-\eta$ and $T$ has
    vanishing Lelong numbers, $g_{T|_M}(t)$ is smooth and
    incomplete for every $t>0$. In this case no instantaneously
    complete solution of \eqref{eq:main-flow} on $M$ has weak
    initial current $T|_M$. In particular, if $N$ admits
    such a metric $\eta$, then $M$ admits no complete
    negative K\"ahler--Einstein metric.
\end{enumerate}
\end{theorem}

\begin{proof}
\noindent\textup{(i)}
Let $X=N$ or $M$ and $V\in\mathcal S_S(X)$. In a coordinate
ball we write
\[
 w=V+a+tb_\nu,\qquad \ddbar a=\alpha,\qquad
 b_\nu=\log(\nu/dV_{\mathrm E}),
\]
as in \eqref{eq:scalar-test-change}. For each $t_0\in(0,S)$,
$w(t_0,\cdot)$ is psh or identically $-\infty$. Indeed, the
proof of Lemma~\ref{lem:general-envelope} by maximizing
\[
 w(t,z)-q(z)-(t-t_0)^2/\delta
\]
for a strict upper test $q$ of $w(t_0,\cdot)$ uses only
upper semicontinuity and \eqref{eq:flat-upper-test}.
It gives $H(q)\geq0$ at the contact point, so the assertion
follows from the converse to \eqref{eq:psh-upper-hessian}.
By connectedness, $V(t_0,\cdot)$ is therefore either
quasi-psh on $X$ or identically $-\infty$.

A nontrivial slice is finite almost everywhere and hence
remains nontrivial on restriction to $M$. Thus restriction
maps $\mathcal S_S(N)$ into $\mathcal S_S(M)$ and is
injective by \eqref{eq:qpsh-ball-values} on each nontrivial
slice.

For $V\in\mathcal S_S(M)$ we set
\[
 \widetilde V(t,x)=
 \limsup_{\substack{(s,y)\to(t,x)\\y\in M}} V(s,y),
 \qquad (t,x)\in(0,S)\times N.
\]
By \eqref{eq:sc-envelopes}, $\widetilde V=V$ over $M$.
We fix $p\in Z$ and a coordinate neighborhood $U$ of $p$
as in Lemma~\ref{lem:deletion-local-bound}. Applying the
lemma to $w(t,\cdot)$ whenever it is nontrivial gives a
neighborhood $W\Subset U$ of $p$ and a compact set
$K\subset U\setminus Z$ such that
\begin{equation}\label{eq:deletion-parabolic-bound}
 \sup_{W\setminus Z} w(t,\cdot)\leq\sup_K w(t,\cdot)
 \qquad (0<t<S).
\end{equation}
For $[a_1,a_2]\Subset(0,S)$, upper semicontinuity gives
$\sup_{[a_1,a_2]\times K} w<+\infty$. Thus $\widetilde V$
is locally bounded above and upper semicontinuous.

For every real $C>\psi(p)+a(p)$ we can choose $U$ so small
that $\psi+a<C$ on $U$, and then choose $W,K$ as in
\eqref{eq:deletion-parabolic-bound}. By compactness of $K$
and \eqref{eq:intro-upper-trace},
\[
 \limsup_{t\downarrow0}\sup_K w(t,\cdot)
 \leq\max_K(\psi+a)<C.
\]
Indeed, from any sequence of maximizing points in $K$
we can extract a subsequence converging to a point of $K$
and apply \eqref{eq:intro-upper-trace} there.
By \eqref{eq:deletion-parabolic-bound} and the definition of
$\widetilde V$,
\[
 \limsup_{(t,x)\to(0,p),\,t>0}
 \bigl(\widetilde V(t,x)+a(x)+tb_\nu(x)\bigr)\leq C.
\]
Taking the infimum over all such $C$ proves \eqref{eq:intro-upper-trace}
at $p$, also when $\psi(p)=-\infty$.

With $\chi_Z$ as defined after
Lemma~\ref{lem:deletion-local-bound}, let
$w_\varepsilon=\widetilde V+a+tb_\nu+\varepsilon\chi_Z$.
If $q$ touches $w_\varepsilon$ from above at a finite value,
the contact point lies over $M$, where $q-\varepsilon\chi_Z$
touches $w$ from above.
Since $\partial_t\chi_Z=0$, \eqref{eq:flat-upper-test} gives
\[
 H(q)\geq H(q-\varepsilon\chi_Z)>0,\qquad
 \det H(q)\geq\det H(q-\varepsilon\chi_Z)\geq e^{q_t}.
\]
Taking suprema over space-time neighborhoods as in
Proposition~\ref{prop:v17-stationary-deletion} gives
\[
 \limsup_{\substack{\varepsilon\downarrow0\\(s,y)\to(t,x)}}
 w_\varepsilon(s,y)=\widetilde V(t,x)+a(x)+tb_\nu(x).
\]
Let $q$ touch $\widetilde V+a+tb_\nu$ from above at $(t,x)$.
By \eqref{eq:upper-test-transfer} there are upper tests
$q_j$ for $w_{\varepsilon_j}$ at $(t_j,x_j)$ with
$\varepsilon_j\downarrow0$ and $(t_j,x_j)\to(t,x)$.
Passing to the limit in \eqref{eq:flat-upper-test} gives
\[
 H(q)(t,x)\geq0,\qquad
 \det H(q)(t,x)\geq e^{q_t(t,x)}>0.
\]
Thus $H(q)(t,x)>0$ and $\widetilde V\in\mathcal S_S(N)$.

It follows that for each $t\in(0,S)$ there exists a member
of $\mathcal S_S(N)$ finite somewhere at time $t$ if and
only if the same holds on $M$. Whenever the envelopes exist,
the pointwise suprema in \eqref{eq:parabolic-envelope} agree
on the open set $(0,S)\times M$. Their regularizations
\eqref{eq:sc-envelopes} agree there as well. Applying $\ddbar$
in space and adding $\alpha+t\theta$ proves \textup{(i)}.

\smallskip
\noindent\textup{(ii)}
We have $p_0^M=p_0^N|_M$. Suppose the envelopes exist
through step $k-1$ on both manifolds and
$p_{k-1}^M=p_{k-1}^N|_M$. We write
$\chi=\alpha+k\delta\theta$, $a=p_{k-1}^N$, and let
$\mathcal I_X$ denote the class of subsolutions of
\eqref{eq:hartogs-step} on $X$ defined by
\eqref{eq:implicit-upper-test}.

For $p\in\mathcal I_M$ and a smooth local potential $h$ of
$\chi$ on $N$, the psh function $p+h$ extends across $Z$
by Lemma~\ref{lem:deletion-local-bound} and
\cite[Chapter~I, Theorem~5.24]{DemaillyCADG}. Subtracting $h$
gives
\[
 \widetilde p(x)=\limsup_{M\ni y\to x}p(y),
 \qquad \widetilde p\in\PSH(N,\chi).
\]
With $\chi_Z$ as defined after Lemma~\ref{lem:deletion-local-bound},
we set $p_\varepsilon=\widetilde p+\varepsilon\chi_Z$ locally.
If $q$ touches $p_\varepsilon$ from above at a finite value,
then $q-\varepsilon\chi_Z$ touches $p$ from above on $M$.
By \eqref{eq:implicit-upper-test} and $\chi_Z\leq0$,
\[
 \chi+\ddbar q\geq\chi+\ddbar(q-\varepsilon\chi_Z)>0,\qquad
 \frac{(\chi+\ddbar q)^n}{\nu}
 \geq e^{(q-\varepsilon\chi_Z-a)/\delta}
 \geq e^{(q-a)/\delta}.
\]
As in Proposition~\ref{prop:v17-stationary-deletion},
the upper relaxed limit \eqref{eq:upper-relaxed-limit} of
$p_\varepsilon$ is $\widetilde p$.

Let $q$ touch $\widetilde p$ from above at $x$.
By \eqref{eq:upper-test-transfer} there are upper tests
$q_j$ for $p_{\varepsilon_j}$ at $x_j$, with
$\varepsilon_j\downarrow0$ and $x_j\to x$.
By \eqref{eq:implicit-upper-test} and upper semicontinuity
of $a$, we have $(\chi+\ddbar q)_x\geq0$ and
\[
 \frac{(\chi+\ddbar q)^n}{\nu}(x)
 \geq\liminf_{j\to\infty}e^{(q_j(x_j)-a(x_j))/\delta}
 \geq e^{(q(x)-a(x))/\delta}.
\]
Finiteness of the left side gives $a(x)>-\infty$. Hence
$(\chi+\ddbar q)_x$ is positive definite, proving
\eqref{eq:implicit-upper-test}.

Restriction and extension are inverse by
\eqref{eq:qpsh-ball-values} and preserve pointwise order.
If either envelope exists, it is the greatest member of its
class by Section~\ref{sec:scalar-equations},
\eqref{eq:implicit-envelope}. Its image is the greatest
member of the other class and, being upper semicontinuous,
bounds that class locally uniformly from above. Hence the
other envelope exists and equals this image. Induction
gives \textup{(ii)}.

\smallskip
\noindent\textup{(iii)}
Suppose that $Z\ne\varnothing$. We fix a time $t$ for which
$g_T(t)$ is smooth and positive definite on $N$. For any
$p\in Z$ the axis in the proof of Lemma~\ref{lem:deletion-local-bound}
contains a closed segment ending at $p$ and otherwise contained
in $M$. The segment has finite $g_T(t)$-length by smoothness.
With $p$ omitted, the segment is divergent in $M$, since
every compact subset of $M$ is closed in $N$ and excludes $p$.
By \textup{(i)} and the curve criterion in
Section~\ref{sec:preliminaries}, $g_{T|_M}(t)$ is incomplete.

Now let $\Ric(\eta)=-\eta$ on $N$ with $\eta$ complete.
By \eqref{eq:scalar-gauge-change} we can take $\nu=\eta^n$.
Then $\theta=\eta$, so \eqref{eq:intro-reference-geometry}
holds on $N$ with $h=\eta$ and $K=\kappa=C=1$. If $T$ has
vanishing Lelong numbers, Theorem~\ref{thm:v13-general}
gives a smooth K\"ahler metric $g_T(t)$ for every $t>0$.
Its restriction $g_{T|_M}(t)$ is therefore incomplete
for every $t>0$.

Since $\theta^n=\nu$, the function $0$ solves
\eqref{eq:stationary} also on $M$ with reference $\nu|_M$.
By Theorem~\ref{v5:thm:perron}, any instantaneously complete
solution of \eqref{eq:main-flow} on $(0,S)\times M$ with
weak initial current $T|_M$ would coincide with $g_{T|_M}(t)$
for $0<t<S$, a contradiction. Taking $T=0$ excludes a
complete negative K\"ahler--Einstein metric $\widehat\eta$
on $M$, since after normalization $t\widehat\eta$ would
give such a solution.
\end{proof}

In the blow-up of the ball at the origin, the exceptional
divisor contributes to the current $g_0(t)$ even though
the stationary volume is the pullback of the Einstein volume.

\begin{example}\label{ex:blowup-stationary}
Let $n\geq2$, and let $\pi:M=\operatorname{Bl}_0\B^n\to\B^n$
be the blow-up at the origin. We set $E=\pi^{-1}(0)$.
Let $\eta$ be the complete normalized negative
K\"ahler--Einstein metric on $\B^n$. The stationary volume
$\nu_{*,M}$ of Proposition~\ref{prop:v14-eisenman} satisfies
\[
    \nu_{*,M}=\pi^*\eta^n.
\]
However, the evolution $g_0(t)$ from zero satisfies
\[
\begin{aligned}
    g_0(t)&=t\pi^*\eta+2\pi(n-1)t[E],\\
    \langle g_0(t)^n\rangle&=t^n\pi^*\eta^n,
\end{aligned}
\]
where $\langle[E],\xi\rangle=\int_E\xi|_E$ for every compactly
supported smooth $(n-1,n-1)$-form $\xi$. In particular,
\[
 \nu(g_0(t),x)=2\pi(n-1)t\qquad (t>0,\ x\in E),
 \qquad g_0(t)\rightharpoonup0\quad(t\downarrow0).
\]

Indeed, we fix a smooth positive volume form $\nu$ on $M$
and set
\[
    p=\log\frac{\pi^*\eta^n}{\nu},
\]
with value $-\infty$ on $E$.
By \eqref{eq:model-stationary-volume} and
Proposition~\ref{prop:v14-eisenman} applied to $\pi$,
$\mathcal A_\nu\ne\varnothing$ and
$\pi^*\eta^n\leq\nu_{*,M}$.
Let $\iota:M\setminus E\hookrightarrow M$ denote
the inclusion. We set
\[
    F=\iota\circ
    \bigl(\pi|_{M\setminus E}\bigr)^{-1}
    :\B^n\setminus\{0\}\longrightarrow M.
\]
By \eqref{eq:stationary-pullback} applied to $F$
and Proposition~\ref{prop:v17-stationary-deletion}
applied to $\B^n$ and $\{0\}$,
\[
    F^*\nu_{*,M}\leq\nu_{*,\B^n\setminus\{0\}}
    =\eta^n|_{\B^n\setminus\{0\}}.
\]
Thus $\varphi_*=p$ on $M\setminus E$.

In the chart of the blow-up in which the first homogeneous
coordinate is nonzero, we have
\[
    \pi(s,\xi)=(s,s\xi_1,\ldots,s\xi_{n-1}),
    \qquad \det_{\C}d\pi=s^{n-1}.
\]
Writing $dV_{\mathrm E}$ for the Euclidean coordinate volume
on the ball, the local logarithmic weight of $\pi^*\eta^n$
in the blow-up chart is
\[
    \log\left(\frac{\eta^n}{dV_{\mathrm E}}\circ\pi\right)
        +(n-1)\log|s|^2.
\]
The same formula holds after permuting coordinates in the
other charts. Thus $p$ is quasi-psh, and
\eqref{eq:qpsh-ball-values} gives $p=\varphi_*$ also on $E$.
Since $\ddbar=\ii\partial\bar\partial$, the
Poincar\'e--Lelong formula for $\log|s|$
\cite[Chapter~III, (2.15)]{DemaillyCADG} gives
\[
    \ddbar\log|s|^2=2\pi[E].
\]
Consequently,
\[
    \theta+\ddbar\varphi_*
        =\pi^*\eta+2\pi(n-1)[E].
\]
The formula for $g_0(t)$ follows from
\eqref{eq:canonical-zero-stationary}.

By Theorem~\ref{thm:v14-stationary} and homogeneity of
\eqref{eq:nonpluripolar-product},
\[
 \langle g_0(t)^n\rangle=t^n e^{\varphi_*}\nu=t^n\pi^*\eta^n.
\]
At each $x\in E$ a local potential of $g_0(t)$ differs from
$2(n-1)t\log|s|$ by a smooth function. Since $s$ is a local
coordinate transverse to $E$, $\nu(\log|s|,x)=1$.
Equation~\eqref{eq:lelong-normalization} gives the asserted
Lelong number. The weak limit follows from
$g_0(t)=t g_0(1)$.
\end{example}

On the punctured ball, the reference metric in
\eqref{eq:intro-reference-geometry} can be complete even
though the canonical evolution from zero is incomplete
at every positive time.

\begin{example}\label{ex:v13-puncture}
Let $n\geq2$ and $M=\B^n\setminus\{0\}$.
We set
\[
    d=-\log|z|^2,\qquad
    \nu=d^{-1}dV_{\mathrm E},\qquad
    h=\theta_\nu=\ddbar(-\log d).
\]
For $s=|z|^2$ and $F(s)=-\log(-\log s)$, we have
\[
 h_{j\bar k}=F'(s)\delta_{jk}+F''(s)\bar z^jz^k,\qquad
 F'(s)=\frac1{sd},\qquad F'(s)+sF''(s)=\frac1{sd^2}.
\]
Thus the eigenvalues relative to $g_{\mathrm{Euc}}$ are
$1/(sd^2)$ in the complex radial direction and $1/(sd)$
on its orthogonal complement. Writing $r=|z|$ and using
\eqref{eq:euclidean-volume-convention}, we obtain
\[
\begin{aligned}
    \frac{h^n}{dV_{\mathrm E}}
        &=r^{-2n}d^{-(n+1)},\\
    \Ric(h)
        &=n\ddbar\log|z|^2-(n+1)h
          \geq-(n+1)h,\\
    \frac{\theta_\nu^n}{\nu}
        &=\left(\frac{e^d}{d}\right)^n
          \geq1.
\end{aligned}
\]
Moreover, since the radial part of the associated
Riemannian metric is
\[
    \frac{2\,dr^2}{r^2d^2},
\]
and
\[
    \frac{d}{dr}\log d=-\frac{2}{rd},
\]
we obtain
\[
    |\nabla_{h_{\R}}\log d|_{h_{\R}}^2=2.
\]
Hence $|\log d(x)-\log d(y)|\leq\sqrt2\,d_h(x,y)$.
Since
\[
 \lim_{r\downarrow0}\log d=+\infty,\qquad
 \lim_{r\uparrow1}\log d=-\infty,
\]
every $d_h$-Cauchy sequence lies in a compact annulus
in $M$ and therefore converges. Thus $h$ is complete.
Since $\theta_\nu=h$, condition \eqref{eq:intro-reference-geometry}
holds with $K=n+1$ and $\kappa=C=1$.

Let $\eta$ denote the complete
K\"ahler--Einstein metric on $\B^n$
satisfying $\Ric(\eta)=-\eta$.
With reference volume $\eta^n$ on $\B^n$, the function $0$
solves \eqref{eq:stationary}. Theorem~\ref{v5:thm:perron}
therefore identifies the complete solution $t\eta$ of
\eqref{eq:main-flow} with the canonical evolution from zero
on $\B^n$. By Theorem~\ref{thm:v12-hartogs}\textup{(i), (iii)}
and independence of the reference volume,
\[
 g_0(t)=t\eta|_M\qquad(t>0).
\]
Each $g_0(t)$ is incomplete, and $M$ admits no complete
negative K\"ahler--Einstein metric. For $n=2$, Mok--Yau
\cite[\S4.1, pp.~53--54]{MokYau} exhibit a different complete
K\"ahler metric of bounded Ricci curvature on $M$.

Let $P^{\min}_{a,t}$ and $P^{\B^n}_{a,t}$ denote the minimal
heat evolutions \eqref{eq:minimal-heat-evolution} for $g_0$
on $M$ and for $s\mapsto s\eta$ on $\B^n$, respectively.
By Theorem~\ref{thm:v13-general} applied to $(M,h,\nu)$
with $T=0$, we have $P^{\min}_{a,t}1=1$ for $0<a<t$.

Let $0\leq f\in C_c^\infty(M)$, $f\not\equiv0$, and let
$\widetilde f$ be its smooth extension by zero to $\B^n$.
For fixed $a>0$, the functions
\[
 P^{\min}_{a,s}f,\qquad
 (P^{\B^n}_{a,s}\widetilde f)|_M\qquad(s>a)
\]
solve \eqref{eq:heat-equation} on $M$ for $g_0(s)=s\eta|_M$.
Both are bounded by $\sup_M f$ by \eqref{eq:heat-uniform-bound}
and have locally uniform initial value $f$ by
\eqref{eq:heat-continuous-trace}. Uniqueness in
Theorem~\ref{thm:v13-general} gives
\[
 P^{\min}_{a,t}f=(P^{\B^n}_{a,t}\widetilde f)|_M.
\]
Let $B\Subset\B^n$ be a ball centered at $0$ containing
$\operatorname{supp}\widetilde f$. Since
$P^{\B^n}_{a,t}\widetilde f$ is smooth by
Section~\ref{sec:minimal-heat}, \eqref{eq:heat-domain-squeeze}
and \eqref{eq:dirichlet-positive} give
\[
 \lim_{z\to0}P^{\min}_{a,t}f(z)
 = (P^{\B^n}_{a,t}\widetilde f)(0)
 \geq (P^B_{a,t}\widetilde f)(0)>0.
\]
Every sequence in $M$ converging to $0$ in $\B^n$ leaves
every compact subset of $M$. Consequently,
\[
 P^{\min}_{a,t}f\notin C_0(M)
 =\{u\in C(M):u(x_j)\to0\ \text{whenever }x_j\to\infty
   \text{ in }M\}.
\]
\end{example}

\subsection{Counterexamples to instantaneous completeness}
\label{sec:incomplete-counterexamples}

For a prescribed codimension $k\geq2$, we first remove a
complex line from a Stein domain in $\C^{k+1}$. We construct
a complete negative K\"ahler--Einstein metric on the complement
by compactifying it and computing the logarithmic canonical
bundle. Products with punctured curves then give the examples
in Theorem~\ref{C1} in every dimension $n>k$.

\begin{lemma}\label{lem:counterexample-geometry}
Let $k\geq2$ and $m=k+1$. For $1\leq j\leq k$, we set
$a_j=3^{k(j-1)}$ if $k\geq3$ and take $(a_1,a_2)=(1,2)$
if $k=2$. For $(x,w)\in\C^k\times\C$ we set
\[
    P(x)=\sum_{j=1}^k x_j^2,\qquad
    Q(x)=\sum_{j=1}^k a_jx_j^{2m},\qquad
    H(x,w)=1+P(x)+w^2Q(x).
\]
Let $N=\{H\ne0\}$, $Z=\{0\}\times\C$ and $M=N\setminus Z$.
Then $N$ is a connected Stein domain, $Z$ is a closed
complex submanifold of $N$ of codimension $k$, and $M$
is connected and non-Stein. There is a complete K\"ahler
metric $\eta$ on $M$ satisfying
\[
    \Ric(\eta)=-\eta,\qquad \int_M\eta^{k+1}<\infty.
\]
\end{lemma}

\begin{proof}
Since $H(0,w)=1$, the axis $Z$ lies in $N$.
The complex line through two distinct points of $N$ meets
$\{H=0\}$ in only finitely many points. If the two points
lie in $M$, the line also meets $Z$ in at most one point.
Removing these finite sets leaves the line path connected,
which proves both connectedness assertions.

For a nonempty compact $K\subset N$, applying the definition
of $\widehat K_N$ in Subsection~\ref{sec:stein-exhaustion-criterion}
to the coordinate functions and $1/H$ gives
\[
 \widehat K_N\subset
 \{z\in\C^{k+1}: |z_j|\leq\max_K|z_j|\ (1\leq j\leq k+1),
                  \ |H(z)|\geq\min_K|H|\},
 \qquad z=(x,w).
\]
The set on the right is compact and contained in $N$, since
$\min_K|H|>0$. Thus $\widehat K_N$, which is closed in $N$,
is compact, and $N$ is Stein.

By Lemma~\ref{lem:deletion-local-bound} at $0\in Z$, there
are a compact $K\subset M$ and a neighborhood $V$ of $0$
in $N$ such that
\[
 |f(z)|\leq\max_K|f|\qquad(z\in V\setminus Z,\ f\in\OO(M)).
\]
Indeed, $|f|$ is plurisubharmonic and $K,V$ are independent
of $f$. Hence $V\setminus Z\subset\widehat K_M$.
Since $0\in Z$ is a limit point of $V\setminus Z$ in $N$,
$\widehat K_M$ is not compact in $M$. Thus $M$ is not Stein.

Let $B=\mathbb P^{k-1}$, $L=\OO_B(-1)$ and
\[
   E=\OO_B\oplus L\oplus L^{\otimes m},\qquad
   \pi:Y=\mathbb P(E)\longrightarrow B,
\]
where $\mathbb P(E)$ parametrizes lines in the fibers of $E$.
We write $\xi=\OO_Y(1)$ and $F=\pi^*\OO_B(1)$, using additive
notation for line bundles. Over a line $\ell\subset\C^k$
we write the fiber coordinates as
\[
    [z:s:t],\qquad z\in\C,\quad s\in\ell,\quad
    t\in\ell^{\otimes m}.
\]
Viewing $P$ and $Q$ as linear forms on
$\operatorname{Sym}^2\C^k$ and $\operatorname{Sym}^{2m}\C^k$,
respectively, we set
\[
 D_\infty=\{z=0\},\qquad D_0=\{s=0\},\qquad
 D_2=\{z^2+P(s^{\otimes2})+Q(t^{\otimes2})=0\}.
\]
Let $S=\OO_Y(-1)\subset\pi^*E$ be the line bundle whose
fiber at $(\ell,[v])$ is $\C v\subset E_\ell$. The projections
of $S$ onto the first two summands of $\pi^*E$ are sections
of $S^*$ and $S^*\otimes\pi^*L$ with zero divisors
$D_\infty$ and $D_0$, respectively. The quadratic polynomial
defining $D_2$ restricts to a section of $(S^*)^{\otimes2}$.
Consequently,
\[
 D_\infty\sim\xi,\qquad D_0\sim\xi-F,\qquad D_2\sim2\xi.
\]

We first verify transversality of the hypersurfaces defined
by $P$ and $Q$ in $B$. Both are smooth, since $dP_x$ and
$dQ_x$ are nonzero for $x\ne0$. At a common zero $[x]$
the two covectors annihilate $\C x$ by homogeneity.
Thus a dependence of the differentials in a projective chart
would imply $dQ_x=c\,dP_x$ for some $c\ne0$. Comparing
coefficients of $dx_j$, we would obtain
\[
 m a_jx_j^{2m-1}=cx_j,\qquad
 |x_j|^2=|c/m|^{1/k}a_j^{-1/k}\quad\text{if }x_j\ne0,
\]
since $m-1=k$. Let $i=\min\{j:x_j\ne0\}$. For $k\geq3$,
\[
 \sum_{j=i+1}^k a_j^{-1/k}
 \leq a_i^{-1/k}\sum_{h=1}^\infty3^{-h}
 =\tfrac12 a_i^{-1/k}.
\]
For $k=2$ we likewise have $\sum_{j>i}a_j^{-1/k}<a_i^{-1/k}$
since $a_2^{-1/2}=2^{-1/2}<1=a_1^{-1/2}$. We conclude that
\[
 |x_i|^2>\sum_{j>i}|x_j|^2
 \geq\left|\sum_{j>i}x_j^2\right|=|x_i|^2,
\]
where the last equality follows from $P(x)=0$.

The divisors $D_\infty$ and $D_0$ are transverse coordinate
hyperplanes in each fiber. To show that $D=D_\infty+D_0+D_2$
is reduced with simple normal crossings, it suffices to verify
that a local defining function of $D_2$ has nonzero differential
on its zero set when restricted to each of
\[
 Y,\qquad D_\infty,\qquad D_0,\qquad D_\infty\cap D_0.
\]
In a local holomorphic frame $e$ of $L$, we write
$s=\sigma e$, $t=\tau e^{\otimes m}$, $p=P(e)$ and $q=Q(e)$.
On the chart $z\ne0$ we set $z=1$. The equation is
$1+p\sigma^2+q\tau^2=0$, with $\sigma=0$ on $D_0$.
At a zero, at least one of $p\sigma,q\tau$ is nonzero,
so a derivative in a free fiber coordinate is nonzero.

At $z=0$ and $\sigma\ne0$ we set $\sigma=1$. The equation
is $z^2+p+q\tau^2=0$. If $q\tau\ne0$, the derivative in
$\tau$ is nonzero. Otherwise, either $\tau=0$ and $p=0$,
or $\tau\ne0$ and $p=q=0$. In the first case the differential
along $B$ is $dp\ne0$, and in the second it is
$dp+\tau^2\,dq\ne0$ by transversality. These derivatives
are unchanged upon restriction to $D_\infty$.

Finally, at $z=\sigma=0$ we set $\tau=1$. The equation is
$z^2+p\sigma^2+q=0$, so $q=0$ and the differential along
$B$ is $dq\ne0$ on all four restrictions. This proves the
simple normal crossings assertion.

Since $\pi$ is a holomorphic submersion, its differential
gives the exact sequence of holomorphic vector bundles
\[
 0\longrightarrow T_{Y/B}\longrightarrow T_Y
 \xrightarrow{\,d\pi\,}\pi^*T_B\longrightarrow0,
 \qquad T_{Y/B}=\ker d\pi .
\]
At $(\ell,[v])$, a curve of lines $[v(u)]$ in
$\mathbb P(E_\ell)$ with $v(0)=v$ determines the linear map
$\C v\to E_\ell/\C v$ sending $v$ to $v'(0)\bmod\C v$.
This identifies the tangent space of the fiber with
$\operatorname{Hom}(\C v,E_\ell/\C v)$. Hence
\[
 T_{Y/B}\simeq S^*\otimes(\pi^*E/S),\qquad
 \det T_{Y/B}\simeq(S^*)^{\otimes3}\otimes\pi^*\det E.
\]
Taking determinants in the exact sequence and dualizing gives
$K_Y\simeq S^{\otimes3}\otimes\pi^*(K_B\otimes(\det E)^*)$.
Since $K_B=\OO_B(-k)$ by
\cite[Ch.~VII, (10.2), p.~347]{DemaillyCADG} and
$\det E=\OO_B(-m-1)$, we have
\[
 K_Y=-3\xi+(m+1-k)F,\qquad D\sim4\xi-F.
\]
Thus $m=k+1$ gives
\begin{equation}\label{eq:counterexample-log-canonical}
    K_Y+D=\xi+(m-k)F=\xi+F.
\end{equation}

To prove very ampleness, we set
$V=\C\oplus\C^k\oplus\operatorname{Sym}^m\C^k$.
For each $\ell\in B$ the inclusions $\ell\subset\C^k$ and
$\ell^{\otimes m}\subset\operatorname{Sym}^m\C^k$ give
\[
 \iota_\ell:E_\ell=\C\oplus\ell\oplus\ell^{\otimes m}\hookrightarrow V.
\]
Thus $E$ is a subbundle of $B\times V$, and the induced map
\[
 j:Y\longrightarrow B\times\mathbb P(V),\qquad
 (\ell,[v])\longmapsto(\ell,[\iota_\ell(v)])
\]
is a closed embedding. Indeed, in a local frame of $B\times V$
whose first three vectors span $E$, its image is defined by
the vanishing of the remaining homogeneous coordinates.
The Segre embedding is
\[
 \begin{aligned}
 \operatorname{Seg}:B\times\mathbb P(V)&\longrightarrow\mathbb P(\C^k\otimes V),\\
 ([x],[v])&\longmapsto[x\otimes v].
 \end{aligned}
\]
The line $\C(x\otimes v)$ is $(\C x)\otimes(\C v)$, so
$(\operatorname{Seg}\circ j)^*\OO(-1)\simeq\pi^*L\otimes S$.
Dualizing, we obtain
$(\operatorname{Seg}\circ j)^*\OO(1)\simeq\pi^*\OO_B(1)\otimes S^*$.
By \eqref{eq:counterexample-log-canonical} this is $K_Y+D$,
which is therefore very ample.

On $Y\setminus(D_\infty\cup D_0)$ we normalize $z=1$.
Then $x=s\ne0$ determines $\ell=\C x$, and there is a
unique $w\in\C$ such that $t=w x^{\otimes m}$.
If $x_j\ne0$, then $w=t_{j\cdots j}/x_j^m$, where
$t_{j\cdots j}$ denotes the corresponding tensor component.
The resulting biholomorphism has inverse
\[
   (x,w)\longmapsto (\C x,[1:x:w x^{\otimes m}]).
\]
Since $Q(t^{\otimes2})=w^2Q(x)$, this map identifies
$M$ with $Y\setminus D$.

The variety $Y$ is smooth and projective, $D$ is reduced
with simple normal crossings, and $K_Y+D$ is ample by
\eqref{eq:counterexample-log-canonical}.
By \cite[Theorem~1, pp.~399--400, and property~(ii), p.~400]{Kobayashi1984},
$M$ admits a complete K\"ahler metric $b$ of finite volume
with $\Ric(b)=-c b$ for some $c>0$.
Then $\eta=cb$ satisfies $\Ric(\eta)=-\eta$.
\end{proof}

We first construct the evolution of the Euclidean form
on the ambient Stein domain. The domain can be unbounded,
so the bounded-domain consequence of
Theorem~\ref{thm:intro-stein-domains} does not apply
directly. Flatness supplies the zero subsolution and
lets us compare the evolving form with the initial one.

\begin{proposition}\label{prop:flat-stein-evolution}
Let $\Omega\subset\C^n$ be a Stein domain. We set
$T=\ddbar |z|^2$. For $(\alpha,\psi,\nu)=(T,0,T^n)$,
equation \eqref{eq:intro-scalar} becomes
\begin{equation}\label{eq:flat-stein-evolution}
    \partial_t u=\log\frac{(T+\ddbar u)^n}{T^n},
    \qquad T+\ddbar u>0.
\end{equation}
Let $\mathcal S_\infty(\Omega)$ be the class of admissible
viscosity subsolutions of \eqref{eq:flat-stein-evolution}
with upper initial condition \eqref{eq:intro-upper-trace}
for $\psi=0$. Then
\[
 W(t,z)=\sup_{V\in\mathcal S_\infty(\Omega)}V(t,z)
\]
is finite, and $u=W$ is smooth on $(0,\infty)\times\Omega$,
solves \eqref{eq:flat-stein-evolution}, and satisfies
\[
    u(t,\cdot)\longrightarrow0
    \quad\text{in }C^0_{\mathrm{loc}}(\Omega)
    \quad\text{as }t\downarrow0.
\]
Moreover, the associated K\"ahler--Ricci flow
\[
    G(t)=T+\ddbar u(t,\cdot)
\]
satisfies $G(t)\ge T$ for every $t>0$. In particular,
\[
    G(t)\rightharpoonup T
    \quad\text{as }t\downarrow0
\]
in the sense of currents.
\end{proposition}

\begin{proof}
By the \hyperlink{krf-stein-exhaustion}{construction} in
Subsection~\ref{sec:stein-exhaustion-criterion}, we take a
smooth strictly plurisubharmonic exhaustion $\rho$ of $\Omega$,
a point $o\in\Omega$ and regular values $c_j>\rho(o)$ increasing
to $+\infty$. The components $\Omega_j$ of $\{\rho<c_j\}$
through $o$ exhaust $\Omega$, have smooth strongly pseudoconvex
boundary and satisfy $\Omega_j\Subset\Omega_{j+1}$.

For fixed $j$ we write
\[
    d_j=c_j-\rho
\]
on $\Omega_j$, where $c_j$ is the corresponding
regular value of $\rho$, and set
\[
    v_j=-\log d_j+C_j,
    \qquad
    b_j=\ddbar v_j,
\]
where $C_j$ is chosen so that $v_j\ge1$.
In particular,
\begin{equation}\label{eq:flat-stein-background}
    b_j
    =
    \frac{\ddbar\rho}{d_j}
    +
    \frac{\sqrt{-1}\,\partial d_j
          \wedge\bar\partial d_j}{d_j^2}.
\end{equation}
Since $\rho$ is strictly plurisubharmonic on a
neighborhood of $\overline{\Omega_j}$, there exists
$a_j>0$ such that $b_j\ge a_jT$.
By \eqref{eq:flat-stein-background},
$b_j\geq\ii\partial v_j\wedge\bar\partial v_j$, so
$|\partial v_j|_{b_j}\leq1$. Thus
\eqref{eq:real-complex-factors} gives
\[
 |v_j(x)-v_j(y)|\leq\sqrt2\,d_{b_j}(x,y).
\]
Every $d_{b_j}$-Cauchy sequence lies in a compact sublevel
set of $v_j$ and therefore converges in $\Omega_j$.

The calculation in \eqref{eq:fixed-determinant}--\eqref{eq:fixed-log-volume}
applies with $\chi=\rho$, $d=d_j$ and reference volume $T^n$.
In the charts \eqref{eq:fixed-boundary-charts}, $b_j$ and its
inverse have uniform bounds with all derivatives. The same
upper bounds hold for the coefficients of $T$ by the affine
rescaling. Thus for fixed $0<\epsilon\le1$ the complete metric
$\omega_0=T+\epsilon b_j$ is uniformly equivalent to $b_j$,
with bounded curvature and all curvature derivatives bounded.
In the original coordinates we set
$A=d_jT+\epsilon\ddbar\rho$ in matrix notation and
$a=(\partial_i d_j)_i$. The rank-one calculation in
\eqref{eq:fixed-determinant} gives
\[
 d_j^{n+1}\frac{\omega_0^n}{T^n}
 =d_j\det A+\epsilon a^*\operatorname{adj}(A)a .
\]
The right side is smooth and positive up to the boundary
since $A>0$ and $a\ne0$ there. Hence
$L_{j,\epsilon}=\log(\omega_0^n/T^n)-(n+1)v_j$ extends
smoothly to the closure. Its covariant derivatives of every
order are bounded for $\omega_0$ by the chart bounds.

For $\tau>0$ we put $s=e^\tau-1$ and
$F_\tau=-(1-e^{-\tau})L_{j,\epsilon}$. Since
$\Ric(\omega_0)=-(n+1)b_j-\ddbar L_{j,\epsilon}$,
\begin{align*}
 &-\Ric(\omega_0)+e^{-\tau}(\omega_0+\Ric(\omega_0))
       +\ddbar F_\tau\\
 &\qquad=e^{-\tau}(\omega_0+s(n+1)b_j)\asymp\omega_0 .
\end{align*}
The equivalence constants may depend on $j,\epsilon,\tau$.
Together with the bounds for the covariant derivatives of
$F_\tau$, this verifies conditions \textup{(3)} and \textup{(4)}
of \cite[Theorem~4.1, p.~94]{LottZhang2011} for every $\tau>0$.
By that theorem and \cite[Lemma~3.6, pp.~92--93]{LottZhang2011},
the equation
\[
 \partial_\tau\widehat\omega=-\Ric(\widehat\omega)-\widehat\omega,
 \qquad \widehat\omega(0)=\omega_0
\]
admits complete solutions with bounded curvature on arbitrarily
long finite intervals. The metrics
\[
 g_{j,\epsilon}(s)=(1+s)\widehat\omega(\log(1+s))
\]
solve \eqref{eq:main-flow} and agree on common intervals by
Theorem~\ref{v4:thm:comparison}. Thus $g_{j,\epsilon}$ is
defined for all $s\ge0$. On each $[0,S]$ the curvature bound
gives $|\partial_s g_{j,\epsilon}|_{g_{j,\epsilon}}\le C_{j,\epsilon,S}$.
Integrating on each fixed nonzero tangent vector gives
$e^{-C_{j,\epsilon,S}s}\omega_0\le g_{j,\epsilon}(s)
\le e^{C_{j,\epsilon,S}s}\omega_0$.

We claim that
\begin{equation}\label{eq:flat-stein-lower}
    g_{j,\epsilon}(t)\ge T
    \qquad\text{for all }t\ge0.
\end{equation}
To prove this, let $\alpha$ be a constant
holomorphic $(1,0)$-form of unit norm with
respect to $T$. By \eqref{eq:holomorphic-covector-evolution},
\[
    (\partial_t-\Delta_{g_{j,\epsilon}})
    |\alpha|_{g_{j,\epsilon}}^2
    =
    -|\nabla'\alpha|_{g_{j,\epsilon}}^2
    \le0.
\]

Initially,
\[
    |\alpha|_{g_{j,\epsilon}(0)}^2\le1.
\]
We fix a finite time interval $[0,S]$.
The uniform equivalence of $g_{j,\epsilon}(t)$
and $g_{j,\epsilon}(0)$ implies that both
$|\alpha|_{g_{j,\epsilon}(t)}^2$ and
$\tr_{g_{j,\epsilon}(t)}b_j$ are bounded on
$[0,S]\times\Omega_j$.

We choose
\[
    B>\sup_{[0,S]\times\Omega_j}
    \tr_{g_{j,\epsilon}(t)}b_j.
\]
For $\delta>0$ we set
$h_\delta=|\alpha|_{g_{j,\epsilon}}^2-\delta(v_j+Bt)$.
By \eqref{eq:holomorphic-covector-evolution} and
\eqref{eq:flat-stein-background},
\[
 (\partial_t-\Delta_{g_{j,\epsilon}})h_\delta
 \le-\delta(B-\tr_{g_{j,\epsilon}}b_j)<0.
\]
Since $v_j$ is proper and $|\alpha|_{g_{j,\epsilon}}^2$
is bounded on $[0,S]\times\Omega_j$, $h_\delta$ attains
its maximum there. At a maximum with $t>0$ we would have
$\partial_t h_\delta\ge0$ and $\Delta_{g_{j,\epsilon}}h_\delta\le0$.
Hence $h_\delta(t,z)\le\sup_{\Omega_j}h_\delta(0,\cdot)\le1$.
Letting $\delta\downarrow0$ and varying
$\alpha$ over all constant unit holomorphic
$(1,0)$-forms yields
\eqref{eq:flat-stein-lower}.

We define the potential
\begin{equation}\label{eq:flat-stein-approx-potential}
    u_{j,\epsilon}(t,z)
    =
    \epsilon v_j(z)
    +
    \int_0^t
    \log\frac{g_{j,\epsilon}(r,z)^n}{T^n(z)}
    \,dr.
\end{equation}
Applying $\ddbar$ in \eqref{eq:flat-stein-approx-potential}
and using \eqref{eq:main-flow}, $\Ric(T)=0$ and
$\ddbar v_j=b_j$ gives
\[
    g_{j,\epsilon}(t)
    =T+\ddbar u_{j,\epsilon}(t,\cdot).
\]
Thus $u_{j,\epsilon}$ solves
\eqref{eq:flat-stein-evolution} on
$(0,\infty)\times\Omega_j$, with initial
potential $\epsilon v_j$. Moreover,
\eqref{eq:flat-stein-lower} implies
\begin{equation}\label{eq:flat-stein-potential-lower}
    \partial_tu_{j,\epsilon}\ge0,
    \qquad
    u_{j,\epsilon}\ge\epsilon v_j.
\end{equation}

Let $V$ be any admissible viscosity subsolution of
\eqref{eq:flat-stein-evolution} on $(0,\infty)\times\Omega$
with \eqref{eq:intro-upper-trace} for zero data. We claim
\begin{equation}\label{eq:flat-stein-envelope-comparison}
    V\le u_{j,\epsilon}
    \quad\text{on }(0,\infty)\times\Omega_j.
\end{equation}
For $S>0$ we extend $V$ to time zero by zero.
By \eqref{eq:intro-upper-trace} this is upper semicontinuous,
hence bounded above on $[0,S]\times\overline{\Omega_j}$.
Since $u_{j,\epsilon}\ge\epsilon v_j$ by
\eqref{eq:flat-stein-potential-lower}, for $\gamma>0$ any
positive supremum of $V-u_{j,\epsilon}-\gamma/(S-t)$ on
$(0,S)\times\Omega_j$ is attained at an interior point
$(t_0,z_0)$. Adding the supremum to $u_{j,\epsilon}+\gamma/(S-t)$
gives an upper test for $V$. In the flat coordinates,
\eqref{eq:flat-upper-test} after addition of $|z|^2$ gives
\[
    \partial_tu_{j,\epsilon}
    +\frac{\gamma}{(S-t_0)^2}
    \le
    \log\frac{(T+\ddbar u_{j,\epsilon})^n}{T^n}
    =
    \partial_tu_{j,\epsilon},
\]
a contradiction. Letting $\gamma\downarrow0$
and then varying $S$ proves
\eqref{eq:flat-stein-envelope-comparison}.

For $j\ge2$ we choose $0<\epsilon_j\le\epsilon_{j-1}/2$ so that
$\epsilon_j\sup_{\overline{\Omega_{j-1}}}v_j\le1/j$, starting
with $\epsilon_1=1$. Then $\epsilon_jv_j\to0$ locally uniformly
on $\Omega$.
For brevity, we write
\[
    u_j=u_{j,\epsilon_j},
    \qquad
    g_j=g_{j,\epsilon_j}.
\]
We fix $k$ and $0<\epsilon\le1$. For all
sufficiently large $j$,
\[
    \sup_{\overline{\Omega_k}}\epsilon_jv_j
    \le\epsilon
    \le\inf_{\Omega_k}\epsilon v_k.
\]
For such $j>k$, we have $u_j(0,\cdot)\le u_{k,\epsilon}(0,\cdot)$
on $\Omega_k$, and $u_j$ is bounded on
$[0,S]\times\overline{\Omega_k}$ for every $S>0$.
Applying the argument of \eqref{eq:flat-stein-envelope-comparison}
to $u_j-u_{k,\epsilon}-\gamma/(S-t)$ and using
\eqref{eq:flat-stein-potential-lower} gives
\begin{equation}\label{eq:flat-stein-local-upper}
    0\le u_j\le u_{k,\epsilon}
    \quad\text{on }[0,\infty)\times\Omega_k.
\end{equation}
Taking $\epsilon=1$ gives a uniform bound on $[0,S]\times K$
for $K\Subset\Omega_k$ and $j$ large, since $u_{k,1}$ is
continuous on that compact set.

Furthermore, if $K\Subset\Omega_k$, then
\[
    \limsup_{t\downarrow0}
    \limsup_{j\to\infty}\sup_Ku_j(t,\cdot)
    \le\epsilon\sup_Kv_k.
\]
Since $\epsilon>0$ is arbitrary, we obtain
\begin{equation}\label{eq:flat-stein-initial-trace}
    \lim_{t\downarrow0}
    \limsup_{j\to\infty}\sup_Ku_j(t,\cdot)
    =0.
\end{equation}

Since $g_j(t)$ is complete for every $t>0$,
\eqref{eq:scalar-lower} gives, with $R_j=\tr_{g_j}\Ric(g_j)$,
\begin{equation}\label{eq:flat-stein-scalar-lower}
    R_j(t,\cdot)\ge-\frac nt,
    \qquad t>0.
\end{equation}
By \eqref{eq:flat-stein-evolution} and \eqref{eq:log-density-time},
$\partial_t^2u_j=-R_j$. Thus $\partial_tu_j-n\log t$ is
nonincreasing. On $t/2\le s\le t$ this gives
$\partial_tu_j(t)\le\partial_su_j(s)+n\log2$. Averaging yields
\begin{equation}\label{eq:flat-stein-time-estimate}
    \partial_tu_j(t,\cdot)
    \le
    \frac2t\bigl(u_j(t,\cdot)-u_j(t/2,\cdot)\bigr)
    +n\log2.
\end{equation}
By \eqref{eq:flat-stein-local-upper} the right side is bounded
on $[\tau,S]\times K$ for $0<\tau<S$ and $K\Subset\Omega$,
giving a uniform upper bound for $\partial_tu_j=\log(g_j^n/T^n)$.

On the other hand,
\eqref{eq:flat-stein-lower} gives $g_j\ge T$.
Thus every eigenvalue of $g_j$ with respect
to $T$ is at least one. The upper bound for
their product therefore gives an upper bound
for each individual eigenvalue. In particular,
for every $K\Subset\Omega$ and
$0<\tau<S<\infty$, there exists a constant
$C=C(K,\tau,S)$, independent of all sufficiently
large $j$, such that
\begin{equation}\label{eq:flat-stein-local-equivalence}
    T\le g_j(t)\le CT
    \quad\text{on }[\tau,S]\times K.
\end{equation}

For $x\in\Omega$ we choose $0<r<1$ with
$B_T(x,r)\Subset\Omega$. By \eqref{eq:flat-stein-local-equivalence}
we can fix $A>1$ independent of all sufficiently large $j$ with
\[
 A^{-1}T\leq g_j\leq AT
 \quad\text{on }[\tau/2,S]\times\overline{B_T(x,r)}.
\]
Applying \cite[Corollary~1.2, (1-3)--(1-4), p.~492]{ShermanWeinkove2012}
to $s\mapsto g_j(s+\tau/2)$ with reference metric $T$ gives,
for every $m\geq1$,
\[
 \sup_{[\tau,S]\times B_T(x,r/2)}
 |\nabla_T^m g_j|_T\leq C_{m,x,r,\tau,S},
\]
since $t-\tau/2\geq\tau/2$ for $t\in[\tau,S]$.
Differentiating \eqref{eq:main-flow} and using $g_j\geq T$
gives the corresponding bounds for all mixed derivatives.
By Arzel\`a--Ascoli and diagonal extraction on a compact
exhaustion of $(0,\infty)\times\Omega$, a subsequence satisfies
$g_j\to G$ in $C^\infty_{\rm loc}$. Since $G\ge T$,
we may pass to the limit in \eqref{eq:main-flow}.
Moreover,
\[
 \Delta_{\R^{2n}}u_j=4\tr_T(g_j-T),\qquad
 \partial_tu_j=\log(g_j^n/T^n).
\]
We fix $p>2n$. Starting with \eqref{eq:flat-stein-local-upper},
we apply \eqref{eq:interior-scalar-poisson} on successively
smaller balls to $u_j$ and its spatial derivatives.
The first identity and the bounds for $g_j$ give local
$W^{m,p}$ bounds in space for every $m$, uniformly on
$[\tau,S]$. By \eqref{eq:local-poisson-embedding} these give
bounds for all spatial derivatives. Differentiating the second
identity gives the bounds for derivatives involving time.
After passing to a further subsequence,
\[
    u_j\longrightarrow u
    \quad\text{in }C^\infty_{\mathrm{loc}}
    ((0,\infty)\times\Omega).
\]
The limit satisfies
\[
    G=T+\ddbar u\ge T
\]
and solves \eqref{eq:flat-stein-evolution}.
By \eqref{eq:flat-stein-initial-trace},
\[
    u(t,\cdot)\longrightarrow0
    \quad\text{in }C^0_{\mathrm{loc}}(\Omega)
    \quad\text{as }t\downarrow0.
\]

Passing to the limit in \eqref{eq:flat-stein-envelope-comparison}
gives $V\leq u$ for every $V\in\mathcal S_\infty(\Omega)$.
Since $u$ solves \eqref{eq:flat-stein-evolution} and converges
locally uniformly to zero as $t\downarrow0$, we have
$u\in\mathcal S_\infty(\Omega)$. Thus $u=W$, and the same
convergence gives
\[
 G(t)=T+\ddbar u(t,\cdot)\rightharpoonup T
 \qquad(t\downarrow0).
\]
\end{proof}

Theorem~\ref{thm:v12-hartogs} now gives the following
restriction formula for \eqref{eq:flat-stein-evolution}.

\begin{lemma}\label{lem:flat-envelope-deletion}
Let $\Omega\subset\C^n$ be a Stein domain. We set
\[
 Z=\Omega\cap\{z_1=\cdots=z_k=0\},\qquad
 2\leq k\leq n,\qquad \Omega^\circ=\Omega\setminus Z.
\]
For $D=\Omega,\Omega^\circ$, let $u_D$ be the parabolic
envelope \eqref{eq:parabolic-envelope} on $(0,\infty)\times D$
for $(\alpha,\psi,\nu)=(T,0,T^n)$, where $T=\ddbar|z|^2$.
Then
\begin{equation}\label{eq:flat-envelope-deletion}
 u_{\Omega^\circ}=u_\Omega|_{(0,\infty)\times\Omega^\circ}.
\end{equation}
In particular, $u_{\Omega^\circ}$ is finite and smooth for
positive time, and $T+\ddbar u_{\Omega^\circ}(t)$ extends to
a smooth K\"ahler metric on $\Omega$ for every $t>0$.
\end{lemma}

\begin{proof}
Since $\theta_{T^n}=0$, the function $u\equiv0$ solves
\eqref{eq:flat-stein-evolution} and satisfies
\eqref{eq:intro-upper-trace} with $\psi=0$ on each
$D\in\{\Omega,\Omega^\circ\}$. Thus $u\in\mathcal S_\infty(D)$
and $u(t,\cdot)\not\equiv-\infty$ for every $t>0$.
Both envelopes in \eqref{eq:flat-envelope-deletion} are
therefore defined by \eqref{eq:parabolic-envelope}.
Theorem~\ref{thm:v12-hartogs}\textup{(i)} with $S=\infty$
gives \eqref{eq:flat-envelope-deletion}.
By Proposition~\ref{prop:flat-stein-evolution},
$T+\ddbar u_\Omega(t)$ is the required extension.
\end{proof}

We now combine Lemma~\ref{lem:counterexample-geometry} with
the restriction formula \eqref{eq:flat-envelope-deletion}.

\begin{proof}[Proof of Theorem~\ref{C1}]
Let $N_0,Z_0,M_0,H$ and $\eta_0$ be the domain, line,
complement, polynomial and metric of
Lemma~\ref{lem:counterexample-geometry}. We set
\[
 r=n-k-1,\qquad
 \Sigma=\C\setminus\{-1,1\}=\mathbb P^1\setminus\{-1,1,\infty\}.
\]
In coordinates $z=(x,w,y)\in\C^k\times\C\times\C^r$,
let
\[
 \begin{aligned}
 A(z)&=H(x,w)\prod_{i=1}^r(1-y_i^2),\qquad
 N=\{A\ne0\}=N_0\times\Sigma^r,\\
 Z&=Z_0\times\Sigma^r,\qquad M=N\setminus Z=M_0\times\Sigma^r.
 \end{aligned}
\]
For $r=0$, $\Sigma^0$ is a point and the empty product is $1$.
All three manifolds are connected, and $Z=\{x=0\}\cap N$
is biholomorphic to $\C\times\Sigma^r$.
For each nonempty compact $K\subset N$, the coordinates bound
$\widehat K_N$ and $1/A$ gives $|A|\geq\min_K|A|>0$ there.
Thus $\widehat K_N$ is compact in $N$, so $N$ is Stein.
As in Lemma~\ref{lem:counterexample-geometry},
Lemma~\ref{lem:deletion-local-bound} at $0\in Z$ gives a
compact $K\subset M$ with $0\in\overline{\widehat K_M}$ in $N$.
Hence $M$ is not Stein.

By \cite[Ch.~VII, (10.2), p.~347]{DemaillyCADG},
\[
 K_{\mathbb P^1}+[-1]+[1]+[\infty]\simeq\OO_{\mathbb P^1}(1).
\]
By \cite[Theorem~1, pp.~399--400, and property~(ii), p.~400]{Kobayashi1984},
after a constant rescaling $\Sigma$ carries a complete
K\"ahler metric $b$ with $\Ric(b)=-b$ and $\int_\Sigma b<\infty$.
For the projections $\pi_0$ onto $M_0$ and $\pi_i$ onto the
$i$-th copy of $\Sigma$, we set
\[
    \eta=\pi_0^*\eta_0+\sum_{i=1}^r\pi_i^*b.
\]
Each projection is $1$-Lipschitz, so an $\eta$-Cauchy sequence
projects to a Cauchy sequence in each complete factor. The
componentwise limits give a limit in $M$. By
\eqref{eq:ricci-product},
\[
 \begin{aligned}
 \Ric(\eta)
 &=\pi_0^*\Ric(\eta_0)+\sum_{i=1}^r\pi_i^*\Ric(b)
 =-\eta,\\
 \frac{\eta^n}{n!}
 &=\pi_0^*\left(\frac{\eta_0^{k+1}}{(k+1)!}\right)
          \wedge\bigwedge_{i=1}^r\pi_i^*b .
 \end{aligned}
\]
Integration over $M_0\times\Sigma^r$ gives
\[
 \int_M\eta^n=\frac{n!}{(k+1)!}
 \left(\int_{M_0}\eta_0^{k+1}\right)
 \left(\int_\Sigma b\right)^r<\infty.
\]

We set
\[
 T_N=\ddbar|z|^2,\qquad T=T_N|_M,\qquad
 \varphi=\log\frac{\eta^n}{T^n}.
\]
Since $\theta_{T^n}=0$ and
\[
 \theta_{T^n}+\ddbar\varphi=-\Ric(\eta)=\eta,\qquad
 e^\varphi T^n=\eta^n,
\]
we have $\varphi\in\mathcal A_{T^n}$ for \eqref{eq:stationary}.
With $(\alpha,\psi,\nu)=(T,0,T^n)$, the potential $U$ of
Theorem~\ref{v5:thm:perron} is therefore the envelope $u_M$
of Lemma~\ref{lem:flat-envelope-deletion}.

Let $u_N$ be the solution of \eqref{eq:flat-stein-evolution}
given by Proposition~\ref{prop:flat-stein-evolution} on $N$.
We set $G_N(t)=T_N+\ddbar u_N(t)$. By
\eqref{eq:flat-envelope-deletion},
\begin{equation}\label{eq:counterexample-restriction}
 g_T(t)=T+\ddbar U(t)=G_N(t)|_M,\qquad t>0.
\end{equation}
Proposition~\ref{prop:flat-stein-evolution} gives
$G_N(t)\rightharpoonup T_N$ as $t\downarrow0$, hence
$g_T(t)\rightharpoonup T$. Since $G_N(t)$ is smooth and
positive definite on $N$, the first assertion of
Theorem~\ref{thm:v12-hartogs}\textup{(iii)} gives
incompleteness of $g_T(t)$ for every $t>0$.

If $\widetilde g(t)$ were an instantaneously complete
solution of \eqref{eq:main-flow} on $(0,S)\times M$
with weak initial current $T$, then
Theorem~\ref{v5:thm:perron} and
Lemma~\ref{p1:l:v3localgauge} would give
\[
 U(t)=\lim_{\delta\downarrow0}\int_\delta^t
 \log\frac{\widetilde g(s)^n}{T^n}\,ds
 \quad\text{in }L^1_{\rm loc}(M),\qquad 0<t<S.
\]
By \eqref{eq:intrinsic-scalar-increment} with $\mu=T^n$,
\[
 \widetilde g(t)=T+\ddbar U(t)=g_T(t),
 \qquad 0<t<S,
\]
contradicting \textup{(i)}.

\end{proof}

In Theorem~\ref{C1} the larger Stein domain $N$ admits
no complete negative K\"ahler--Einstein metric. Indeed,
the existence of such a metric on $N$ would preclude
its existence on $M=N\setminus Z$ by
Theorem~\ref{thm:v12-hartogs}\textup{(iii)}.

The existence of a complete negative Einstein metric
on $M=N\setminus Z$ also bears on a nonexistence
assertion of Gao--Yau--Zhou
\cite[Remark~2.2]{GaoYauZhou2017}. Since their proposed
extension concerns noncompact ambient manifolds, we
distinguish it from the compact case in the statement
of their theorem.

\begin{remark}\label{rem:counterexample-gao-yau-zhou}
In the setting of \cite[Problems~1.1--1.2, pp.~1272--1273]{GaoYauZhou2017},
let $X$ be a compact K\"ahler manifold and $A\subset X$
a smooth complex subvariety of codimension at least two.
Gao--Yau--Zhou \cite[Theorem~1.3]{GaoYauZhou2017} state
that $X\setminus A$ admits no complete K\"ahler metric
$\omega$ satisfying
\[
 -\lambda\omega\leq\Ric(\omega)\leq0
 \qquad\text{for some }\lambda\geq0.
\]
In \cite[Corollary~1.4]{GaoYauZhou2017} they deduce the nonexistence of complete
K\"ahler--Einstein metrics on $X\setminus A$.

In \cite[Remark~2.2, p.~1277]{GaoYauZhou2017} the authors
assert that their Theorem~1.3 also holds for noncompact $X$.
Lemma~\ref{lem:counterexample-geometry} gives a counterexample
to this extension. Indeed, both $N$ and $Z$ are noncompact,
and the complete metric $\eta$ on $N\setminus Z$ satisfies
$\Ric(\eta)=-\eta$.

To examine the lower bound in \cite[(2.4), p.~1275]{GaoYauZhou2017},
we specialize Lemma~\ref{lem:counterexample-geometry} to $k=2$.
In the chart $[1:u]$ on $\mathbb P^1$ let $e=(1,u)$ be the
local frame of $L$. On $z=1$ we write the fiber coordinates as
$[1:se:\tau e^{\otimes3}]$. The identification with $M$
in Lemma~\ref{lem:counterexample-geometry} gives
\begin{equation}\label{eq:counterexample-local-coordinates}
 x_1=s,\qquad x_2=su,\qquad \tau=ws^3.
\end{equation}
Here $D_0=\{s=0\}$ and $D_2$ has equation
\[
 1+(1+u^2)s^2+(1+2u^6)\tau^2=0.
\]
Thus $q=(u,s,\tau)=(0,0,0)$ lies on $D_0$ alone.

On a sufficiently small polydisc $V$ about $q$, we set
\[
 \beta=\ii(ds\wedge d\bar s+du\wedge d\bar u
                 +d\tau\wedge d\bar\tau).
\]
On $V\setminus D_0$ we claim that
\begin{equation}\label{eq:counterexample-cusp-model}
 \eta\asymp\eta_{\rm mod}:=
 \frac{\ii\,ds\wedge d\bar s}{|s|^2(\log|s|^2)^2}
       +\ii\,du\wedge d\bar u+\ii\,d\tau\wedge d\bar\tau .
\end{equation}
Indeed, the solution of \cite[\S3, (4), pp.~407--409]{Kobayashi1984}
belongs to the set $U$ defined there on p.~407. Hence $\eta$
is uniformly equivalent to the reference metric
$\omega=-\Ric\Psi$ in that construction. By
\cite[Lemma~1, (2)--(3), pp.~401--402]{Kobayashi1984},
after rescaling the Hermitian norms of the defining sections,
\[
 \omega=\omega_1+
 \frac{2\ii\,\partial\ell\wedge\bar\partial\ell}{\ell^2},
 \qquad
 \ell=-\log|s|^2+\phi,\qquad c\beta\leq\omega_1\leq C\beta ,
\]
where $\phi$ is smooth on $V$ and $0<c<C$. Indeed, the
curvature terms divided by the logarithms of the squared
norms can be made uniformly small relative to the smooth
positive form representing $K_Y+D$. The remaining terms
from $D_\infty$ and $D_2$ are smooth and semipositive near $q$.
The reference form and the Monge--Amp\`ere equation
are also discussed in \cite[\S5, (5.3)--(5.6)]{RochonZhang2012}.

Since $\partial\ell=-ds/s+\partial\phi$, for any $(1,0)$-vector
$v$ we have
\[
 \frac{|ds(v)|^2}{2|s|^2}-|\partial\phi(v)|^2
 \leq|\partial\ell(v)|^2
 \leq\frac{2|ds(v)|^2}{|s|^2}+2|\partial\phi(v)|^2.
\]
Shrinking $V$ gives $\ell\asymp-\log|s|^2$ and
$2|\partial\phi|_\beta^2/\ell^2\leq c/2$.
This proves \eqref{eq:counterexample-cusp-model}.

We fix $a>0$. For all sufficiently small $r>0$ and $|w|\leq a$,
the point $(r,0,w)$ has coordinates $(u,s,\tau)=(0,r,wr^3)$
in $V\setminus D_0$. By \eqref{eq:counterexample-local-coordinates},
$\partial_w=r^3\partial_\tau$ at these points. Thus
\eqref{eq:counterexample-cusp-model} gives
\[
 \eta_{w\bar w}(r,0,w)=r^6\eta_{\tau\bar\tau}(0,r,wr^3)
 \asymp r^6\qquad (|w|\leq a),
\]
uniformly as $r\downarrow0$. In particular, no $c_0>0$
satisfies $\eta\geq c_0 g_{\mathrm{Euc}}$ on the complement
of $Z$ in any coordinate polydisc centered at the origin
in $(x_1,x_2,w)$. This is the lower bound in
\cite[(2.4), p.~1275]{GaoYauZhou2017} applied to this
noncompact example.

For $\sigma_r(v)=(r,0,v)$, $0\leq v\leq a$, the convention
\eqref{eq:metric-conventions} gives
\begin{equation}\label{eq:counterexample-tangential-collapse}
 L_\eta(\sigma_r)
 =\int_0^a\sqrt{2\eta_{w\bar w}(r,0,v)}\,dv
 \leq C_a a r^3.
\end{equation}

Writing $p_r=(r,0,0)$ and $q_r=(r,0,a)$, we have for every
$o\in M$
\[
 \lim_{r\downarrow0}d_\eta(p_r,q_r)=0,\qquad
 \lim_{r\downarrow0}d_\eta(o,p_r)
 =\lim_{r\downarrow0}d_\eta(o,q_r)=+\infty.
\]
The first equality follows from
\eqref{eq:counterexample-tangential-collapse}. For the other
two, the limits of $p_r$ and $q_r$ in $N$ are distinct points
of $Z$, whereas every closed $\eta$-ball about $o$ is compact
in $M$ by the Hopf--Rinow argument in
Section~\ref{sec:preliminaries}
\cite[Theorem~6.19 and Corollary~6.21]{LeeRiemannian2018}.

We choose $\delta>0$ with $2\delta^2+3a^2\delta^6<1$ and put
\[
 U=\{(x,w):|x_1|<\delta,\ |x_2|<\delta,\ |w|<a\}.
\]
Then $\overline U\subset N$, since
$|H-1|\leq2\delta^2+3a^2\delta^6$ on $\overline U$.
For all sufficiently small $r>0$,
$\sigma_r([0,a))\subset U\cap M$ and
$\sigma_r(a)=q_r\in\partial U\cap M$.
Hence \eqref{eq:counterexample-tangential-collapse} gives
\[
 d_\eta(p_r,\partial U\cap M)
 \leq\inf_{\gamma\in\mathcal C_r}L_\eta(\gamma)
 \leq C_a a r^3,
\]
where $\mathcal C_r$ consists of piecewise smooth curves
$\gamma:[0,1]\to M$ with
\[
 \gamma(0)=p_r,\qquad \gamma([0,1))\subset U\cap M,\qquad
 \gamma(1)\in\partial U\cap M.
\]
In the proof of \cite[Lemma~2.1, pp.~1276--1277]{GaoYauZhou2017}
a minimizing geodesic to a graph is chosen in the product
of $\R$ with a coordinate polydisc minus the subvariety.
Completeness of $(M,\eta)$ alone does not justify this choice.
Indeed, $(U\cap M,\eta)$ is incomplete, as is seen by
restricting $\sigma_r$ to $[0,a)$ for any fixed small $r>0$.

We can test the conclusion of
\cite[Lemma~2.1, (2.8), and the argument following (2.11),
pp.~1276--1277]{GaoYauZhou2017} directly in this example.
We choose $\xi>0$ so that $\overline{\D_\xi^3}\subset N$.
On $\D_\xi^3\setminus Z$ we set
\[
 (z_1,z_2,z_3)=(x_1,x_2,w),\qquad
 F_j(z)=z_j/\xi,\qquad h_j=\tr_\eta F_j^*b_\D,\qquad
 h=\sum_{j=1}^3 h_j,
\]
where $b_\D$ is the disc metric of
Corollary~\ref{cor:caratheodory-length}. On
$W=\D_{\xi/2}^3\setminus Z$ let $f=-(1+h)^{-1/2}$.
Evaluating $F_3^*b_\D\leq h_3\eta$ on $\partial_w$ gives
\[
 h(p_r)\geq h_3(p_r)
 \geq\frac{2}{\xi^2\eta_{w\bar w}(p_r)}
 \longrightarrow+\infty\qquad(r\downarrow0),
\]
so $\sup_W f=0$, although $f<0$ on $W$. For each
$\epsilon>0$, $h$ is bounded on the compact set
$\overline W\cap\{|x|\geq\epsilon\}$. Consequently,
for every sequence $y_k\in W$ with $f(y_k)\to0$,
we have $|x(y_k)|\to0$.

Since $H_{b_\D}=-1$ and $\Lambda_1(-1)=-1$ by
\eqref{eq:royden-coefficient}, applying
\eqref{eq:parabolic-schwarz} to $F_j$ and the solution
$t\eta$ of \eqref{eq:main-flow} gives
\[
 (\partial_t-\Delta_{t\eta})(h_j/t)\leq-(h_j/t)^2.
\]
Hence $\Delta_\eta h_j\geq h_j^2-h_j$ and
$\Delta_\eta h\geq h^2/3-h$. Differentiating $f$ gives
\[
 \frac{\Delta_\eta f}{\sqrt{1+h}}+3|\partial f|_\eta^2
 =\frac{\Delta_\eta h}{2(1+h)^2}
 \geq\frac{h^2/3-h}{2(1+h)^2}.
\]
If $y_k\in W$ satisfied
\[
 f(y_k)\to0,\qquad |\partial f|_\eta(y_k)\to0,\qquad
 \limsup_{k\to\infty}\Delta_\eta f(y_k)\leq0,
\]
then $h(y_k)\to+\infty$ and hence
\[
 \frac16\leq\limsup_{k\to\infty}
 \left(\frac{\Delta_\eta f}{\sqrt{1+h}}
              +3|\partial f|_\eta^2\right)(y_k)\leq0.
\]
Thus, by \eqref{eq:real-complex-factors}, the conclusion of
\cite[(2.8)]{GaoYauZhou2017} fails for $f$ on $W$.
Since both $N$ and $Z$ are noncompact, this example
leaves the compact case of
\cite[Theorem~1.3]{GaoYauZhou2017} undecided.
\end{remark}

\subsection{Stein envelopes and complete
negative K\"ahler--Einstein metrics}
\label{sec:stein-envelope}

In every example of Theorem~\ref{C1}, the manifold $M=N\setminus Z$
admits a complete negative K\"ahler--Einstein metric, and every
holomorphic function on $M$ extends to $N$
(Remark~\ref{rem:envelope-completeness-problem}).
More generally, suppose that $M$ is a domain in a
connected Stein manifold $N$, every holomorphic function
on $M$ extends to $N$, and $M$ admits a complete negative
K\"ahler--Einstein metric. We prove that $N\setminus M$ is
analytic of codimension at least two and has no isolated
points. The local form of this result will imply that
a domain in a Stein surface is Stein whenever it admits
a complete negative K\"ahler--Einstein metric
(Corollary~\ref{cor:stein-envelope-surface}).

Let $W$ be a coordinate ball and $U\subset W$ a domain.
In coordinates identifying $W$ with the unit ball $\B^n$,
$U$ is a Riemann domain in the sense of
\cite[Definition~5.4.4]{Hormander1990}.
By \cite[Theorems~5.4.3 and~5.4.5 and the proof of the latter]{Hormander1990},
its envelope of holomorphy is a connected Stein manifold
$N_U$ with an open embedding $\iota\colon U\to N_U$ such that
$\iota^*\colon\OO(N_U)\to\OO(U)$ is bijective.
The coordinate functions extend to a locally biholomorphic
map $\pi\colon N_U\to\C^n$ satisfying $\pi(\iota(z))=z$.
For $q\in\C^n$ with $|q|\ge1$, the affine function
\[
 \ell_q(z)=|q|^2-\sum_{j=1}^n z_j\overline{q_j}
\]
vanishes at $q$ and has no zero in $\B^n$. The extension
$F_q$ of $(1/\ell_q)|_U$ satisfies
$F_q\cdot(\ell_q\circ\pi)=1$ on $N_U$ by the identity theorem.
Thus $\pi(N_U)\subset W$. We identify $U$ with $\iota(U)$.

We prove Theorem~\ref{intro:stein-extension} and its
local version simultaneously.

\begin{theorem}\label{thm:stein-envelope}
Let $(M,\eta)$ be a connected complete K\"ahler--Einstein
manifold of complex dimension $n$ with $\Ric(\eta)=-\eta$.
Let $(U,N)$ be one of the following pairs.
\begin{enumerate}[label=\textup{(\roman*)},ref=(\roman*)]
\item\label{case:envelope-global}
$U=M$ is open in a connected Stein manifold $N$, and
$\OO(N)\to\OO(M)$ is bijective.
\item\label{case:envelope-relative}
$M$ is a domain in a complex manifold $X$, $U$ is a connected
component of $M\cap W$ for a coordinate ball $W\subset X$,
and $N=N_U$.
\end{enumerate}
Then $N\setminus U$ is a closed complex analytic subset of $N$
of codimension at least two and has no isolated points.
\end{theorem}

We construct holomorphic sections of $K_M^{\otimes m}$ whose
norms decay exponentially with distance from a prescribed
point. Pairing them with tensor powers of sections of $K_N^{-1}$ gives
holomorphic functions on $U$ that extend to $N$. We use
these extensions to bound the determinant of $\eta$ and
to describe $N\setminus U$ as their common zero set.
At an isolated point of this set, a gradient estimate for
the coordinates then gives a path of finite $\eta$-length
approaching the point. In both cases we use completeness
on $M$, even when $U$ is a proper subdomain.

\subsubsection{Decaying pluricanonical sections}

Throughout the proof, let $h$ denote
the Hermitian metric on the canonical
bundle $K_M$ induced by $\eta$.
Since $\Ric(\eta)=-\eta$, its curvature
satisfies
\[
    \sqrt{-1}\Theta(K_M,h)=\eta.
\]
We denote the induced metric on
$K_M^{\otimes m}$ by $h^m$ and write
$|\cdot|_{h^m}$ for the corresponding
pointwise norm.

All $L^2$ norms below are taken with
respect to the relevant induced
Hermitian metrics and the volume form
$dV_\eta=\eta^n/n!$.
We write $d_\eta$ for the distance
associated with the underlying
Riemannian metric.

\begin{lemma}\label{lem:decaying-pluricanonical-peaks}
For each $x\in M$ there exist an integer $m_x\ge2$ and
sections $s_{m,x}\in H^0(M,K_M^{\otimes m})$ for all
$m\ge m_x$ such that
\begin{align}
    \sup_M |s_{m,x}|_{h^m}&\leq1,
    \label{eq:pluricanonical-peak-bound}\\
    |s_{m,x}(y)|_{h^m}&\leq e^{-d_\eta(x,y)}
    \qquad(y\in M),
    \label{eq:pluricanonical-peak-decay}\\
    \lim_{m\to\infty}|s_{m,x}(x)|_{h^m}^{2/m}&=1.
    \label{eq:pluricanonical-peak-normalization}
\end{align}
\end{lemma}

\begin{proof}
We fix $x\in M$. In holomorphic coordinates $z$ centered at
$x$, let $e$ be a local holomorphic frame of $K_M$.
We write $|e|_h^2=e^{-\phi}$. Since $\ddbar\phi=\eta$, a
linear change of coordinates gives
\[
 \phi(z)=2\operatorname{Re}P(z)+|z|^2+O(|z|^3)
\]
for a holomorphic polynomial $P$ of degree at most two.
Replacing $e$ by $\exp(P)e$ and writing $\phi$ for the
new weight gives $\phi(z)=|z|^2+O(|z|^3)$.
On a smaller neighborhood we therefore have
$c|z|^2\le\phi(z)\le C|z|^2$ for some $c,C>0$.

We choose a smooth function $\chi$ supported in a compact
subset of this neighborhood with $0\le\chi\le1$ and
$\chi=1$ near $x$. For $m\ge2$ we set
\[
    a_m=\chi e^{\otimes m},
    \qquad
    \alpha_m=\bar\partial a_m,
\]
where $a_m$ is extended by zero
outside the coordinate neighborhood.

Since $\phi$ is strictly positive
on the support of $\bar\partial\chi$,
there exist constants $C_x,c_x>0$,
independent of $m$, such that
\begin{equation}\label{eq:pluricanonical-seed}
    \|a_m\|_{L^2}\leq C_x,
    \qquad
    \|\alpha_m\|_{L^2}
        \leq C_xe^{-c_xm}.
\end{equation}
Moreover, $\bar\partial\alpha_m=0$.

We use the argument of Lemma~\ref{heat:lem:W} without the
auxiliary weight. In the holomorphic frame $e$, the map
\[
 \beta\otimes e^{\otimes m}\longmapsto
 (\beta\wedge e)\otimes e^{\otimes(m-1)}
\]
identifies forms of type $(0,q)$ with values in $K_M^{\otimes m}$
isometrically with forms of type $(n,q)$ with values in
$K_M^{\otimes(m-1)}$. This map is independent of the frame
and commutes with $\bar\partial$. The twisting metric has
weight $(m-1)\phi$, so its curvature form is
$\ddbar((m-1)\phi)=(m-1)\eta$.

Let $\mathcal H_q$ be the $L^2$ space of $K_M^{\otimes m}$-valued
$(0,q)$-forms. We write
$D_q\colon\operatorname{Dom}D_q\subset\mathcal H_q\to\mathcal H_{q+1}$
for $\bar\partial$ with its maximal domain. On $\mathcal H_1$
we use $D_1$ and the Hilbert space adjoint $D_0^*$ of $D_0$.
On $\mathcal D=\operatorname{Dom}D_1\cap\operatorname{Dom}D_0^*$
we set
\[
 Q(v,w)=\langle D_1v,D_1w\rangle_{L^2}
        +\langle D_0^*v,D_0^*w\rangle_{L^2},\qquad Q(v)=Q(v,v).
\]
Under this identification, for smooth compactly supported $v$,
\cite[Lemma~4.4, p.~473]{Demailly1982Estimates} gives
\begin{equation}\label{eq:envelope-pluricanonical-coercivity}
    Q(v)\geq(m-1)\|v\|_{L^2}^2.
\end{equation}
Indeed, if $\Lambda_\eta$ is the adjoint of $\eta\wedge$,
then
$[\eta\wedge,\Lambda_\eta]$ acts on $(n,1)$-forms
by $n+1-n=1$. By completeness and
\cite[Lemma~4.3, p.~473]{Demailly1982Estimates}, the inequality
extends by density to $\mathcal D$.

For $m\ge2$, $Q^{1/2}$ is equivalent to
$(\|v\|_{L^2}^2+Q(v))^{1/2}$, a complete norm since both
operators are closed. By \eqref{eq:envelope-pluricanonical-coercivity},
\[
 |\langle\alpha_m,\xi\rangle_{L^2}|
 \le (m-1)^{-1/2}\|\alpha_m\|_{L^2}Q(\xi)^{1/2}.
\]
The Riesz representation theorem on $(\mathcal D,Q)$ gives
$v_m\in\mathcal D$ satisfying
\begin{equation}\label{eq:pluricanonical-weak-equation}
 Q(v_m,\xi)=\langle\alpha_m,\xi\rangle_{L^2},
 \qquad \xi\in\mathcal D.
\end{equation}
Let $b$ be the orthogonal projection of $v_m$ in $L^2$
onto $(\ker D_1)^\perp$. Since $v_m-b\in\ker D_1$,
we have $b\in\operatorname{Dom}D_1$ and $D_1b=D_1v_m$.
Also $\operatorname{im}D_0\subset\ker D_1$, so
$b\perp\operatorname{im}D_0$. Hence
$b\in\operatorname{Dom}D_0^*$ with $D_0^*b=0$. Taking $\xi=b$ in
\eqref{eq:pluricanonical-weak-equation} gives
$Q(b)=Q(v_m,b)=0$ since $\alpha_m\in\ker D_1$.
Thus $b=0$ by \eqref{eq:envelope-pluricanonical-coercivity}.
With $D_1v_m=0$, tests against compactly supported smooth forms
in \eqref{eq:pluricanonical-weak-equation} give
$\bar\partial w_m=\alpha_m$ in distributions for $w_m=D_0^*v_m$.

To estimate $w_m$ at infinity we set $r(y)=d_\eta(x,y)$
and, for $B,R>0$,
\[
 \rho_R(y)=\exp\!\big(B\min\{r(y),R\}\big).
\]
Since $r$ is $1$-Lipschitz, $\rho_R$ is bounded and
Lipschitz with $|d\rho_R|_\eta\le B\rho_R$ almost everywhere.

For $\rho\in\{\rho_R,\rho_R^2\}$, let $A_\rho$ denote exterior
multiplication by $\bar\partial\rho$ and $A_\rho^*$ its
pointwise adjoint. Since $\rho$ and $|d\rho|_\eta$ are
essentially bounded for fixed $R$, the proof of
\eqref{eq:jet-product-rules}, with the density assertion of
\cite[Lemma~4.3]{Demailly1982Estimates}, gives
$\rho v\in\mathcal D$ for $v\in\mathcal D$ and
\[
 D_1(\rho v)=\rho D_1v+A_\rho v,\qquad
 D_0^*(\rho v)=\rho D_0^*v-A_\rho^*v .
\]
In a unitary coframe with first covector parallel to
$\bar\partial\rho_R$ wherever it is nonzero, we obtain
\[
 |A_{\rho_R}v|^2+|A_{\rho_R}^*v|^2
 =|\bar\partial\rho_R|_\eta^2|v|^2.
\]
Expanding both terms of $Q$ and using
$A_{\rho_R^2}=2\rho_RA_{\rho_R}$ gives
\begin{equation}\label{eq:pluricanonical-weighted-identity}
 Q(\rho_Rv_m)=\operatorname{Re} Q(v_m,\rho_R^2v_m)
  +\int_M|\bar\partial\rho_R|_\eta^2|v_m|^2\,dV_\eta .
\end{equation}
Using \eqref{eq:pluricanonical-weak-equation} and
$|\bar\partial\rho_R|_\eta\le B\rho_R$ gives
\begin{equation}\label{eq:pluricanonical-weighted-preliminary}
 Q(\rho_Rv_m)\le
 \|\rho_R\alpha_m\|_{L^2}\|\rho_Rv_m\|_{L^2}
 +B^2\|\rho_Rv_m\|_{L^2}^2 .
\end{equation}
We take
\[
    m\geq 2B^2+2.
\]
Applying
\eqref{eq:envelope-pluricanonical-coercivity}
to $\rho_Rv_m$ and absorbing the
last term in
\eqref{eq:pluricanonical-weighted-preliminary}
gives
\[
    \frac12Q(\rho_Rv_m)
    \leq
    \frac{1}{\sqrt{m-1}}
    \|\rho_R\alpha_m\|_{L^2}
    Q(\rho_Rv_m)^{1/2}.
\]
Consequently,
\begin{equation}\label{eq:pluricanonical-weighted-energy}
    Q(\rho_Rv_m)^{1/2}
    \leq
    \frac{2}{\sqrt{m-1}}
    \|\rho_R\alpha_m\|_{L^2}.
\end{equation}

The product rule for $D_0^*$ and $w_m=D_0^*v_m$ give
\[
 \|\rho_Rw_m\|_{L^2}\le
 \|D_0^*(\rho_Rv_m)\|_{L^2}+\|A_{\rho_R}^*v_m\|_{L^2}
 \le Q(\rho_Rv_m)^{1/2}+B\|\rho_Rv_m\|_{L^2}.
\]
By \eqref{eq:envelope-pluricanonical-coercivity} and
\eqref{eq:pluricanonical-weighted-energy},
\[
 \|\rho_Rw_m\|_{L^2}
 \le \frac{2}{\sqrt{m-1}}
 \left(1+\frac{B}{\sqrt{m-1}}\right)\|\rho_R\alpha_m\|_{L^2}.
\]

The support of $\alpha_m$ is
contained in a fixed compact set
independent of $m$.
Thus \eqref{eq:pluricanonical-seed}
implies
\[
    \|\rho_R\alpha_m\|_{L^2}
    \leq C_{x,B}e^{-c_xm},
\]
uniformly in $R$.
Letting $R\to\infty$ and using
monotone convergence, we obtain
\begin{equation}\label{eq:pluricanonical-weighted-solution}
    \|e^{Br}w_m\|_{L^2}
    \leq C_{x,B}e^{-c_xm}.
\end{equation}

We set $\sigma_m=a_m-w_m$. In a holomorphic frame its
coefficient $F$ belongs to $L^2_{\rm loc}$ and satisfies
$\bar\partial F=0$ in distributions. By the argument following
\eqref{R12:jet-singular-estimate} in the proof of
Proposition~\ref{R12:jet}, $F$ has a holomorphic representative.
These representatives agree on overlaps in the corresponding
frames since they agree almost everywhere. Thus $\sigma_m$
is holomorphic, as is $w_m=e^{\otimes m}-\sigma_m$ near $x$.
There we write $w_m=f_me^{\otimes m}$.

For sufficiently large $m$, the
coordinate ball
\[
    \{|z|<m^{-1/2}\}
\]
is contained in this neighborhood.
On this ball, the estimate
$\phi(z)\leq C|z|^2$ gives
\[
    e^{-m\phi(z)}\geq e^{-C}.
\]
On a fixed smaller chart $dV_\eta$ is comparable to
$dV_{\rm E}$. Applying \eqref{eq:psh-ball-mean} to $|f_m|^2$ gives
\begin{align*}
    |w_m(x)|_{h^m}^2
    &=|f_m(0)|^2\\
    &\leq C_xm^n
        \int_{|z|<m^{-1/2}}
        |f_m|^2\,dV_{\rm E}\\
    &\leq C_xm^n\|w_m\|_{L^2}^2\\
    &\leq C_{x,B}m^ne^{-2c_xm}.
\end{align*}
Since $|a_m(x)|_{h^m}=1$, it follows
that
\begin{equation}\label{eq:pluricanonical-center}
    |\sigma_m(x)|_{h^m}\longrightarrow1
    \qquad\text{as }m\to\infty.
\end{equation}

Moreover, the compact support of
$a_m$, together with
\eqref{eq:pluricanonical-seed}
and
\eqref{eq:pluricanonical-weighted-solution},
gives
\begin{equation}\label{eq:pluricanonical-weighted-holomorphic}
    \|e^{Br}\sigma_m\|_{L^2}
    \leq C_{x,B}
\end{equation}
for all sufficiently large $m$.

For $r_m=(1+2nm)^{-1/2}$, \eqref{eq:section-norm-lap} gives
$\Delta_{\eta_{\R}}q_m\ge-2nm q_m$ for
$q_m=|\sigma_m|_{h^m}^2$, since $\ii\Theta(h)=\eta$.
As $\sqrt{2nm}\,r_m\le1$ and $\Ric(\eta)=-\eta$,
\eqref{eq:local-section-mean} yields
\begin{equation}\label{eq:pluricanonical-mean-value}
    |\sigma_m(y)|_{h^m}^2
    \leq
    \frac{C_n}
    {\operatorname{Vol}_\eta(B_\eta(y,r_m))}
    \int_{B_\eta(y,r_m)}
        |\sigma_m|_{h^m}^2\,dV_\eta,
\end{equation}
with $C_n$ independent of $m$ and $y$.

Let $d=2n$, $\kappa=(d-1)^{-1/2}$ and $r(y)=d_\eta(x,y)$.
By \eqref{eq:kahler-real-ricci},
$\Ric_{\R}(\eta_{\R})=-(d-1)\kappa^2\eta_{\R}$.
Since $B_\eta(x,1)\subset B_\eta(y,r(y)+1)$, Bishop--Gromov
comparison at $y$ \cite[Theorem~11.19]{LeeRiemannian2018} gives
\[
 \Vol_\eta B_\eta(y,r_m)\ge
 \Vol_\eta B_\eta(x,1)
 \frac{\int_0^{r_m}(\sinh(\kappa s)/\kappa)^{d-1}\,ds}
      {\int_0^{r(y)+1}(\sinh(\kappa s)/\kappa)^{d-1}\,ds}.
\]
For $s\ge0$ we have $\kappa s\le\sinh(\kappa s)\le e^{\kappa s}/2$.
Thus the numerator is at least $r_m^d/d$ and the denominator
is at most $C_d e^{\sqrt{d-1}\,r(y)}$. In particular,
\begin{equation}\label{eq:pluricanonical-ball-volume}
 \Vol_\eta B_\eta(y,r_m)\ge c_x r_m^{2n}e^{-\sqrt{2n-1}\,r(y)}.
\end{equation}
For $z\in B_\eta(y,r_m)$, $r(z)\ge r(y)-r_m\ge r(y)-1$.
By \eqref{eq:pluricanonical-weighted-holomorphic},
\[
 \int_{B_\eta(y,r_m)}|\sigma_m|_{h^m}^2\,dV_\eta
 \le e^{-2B(r(y)-1)}\|e^{Br}\sigma_m\|_{L^2}^2
 \le C_{x,B}e^{-2Br(y)}.
\]
Substitution in \eqref{eq:pluricanonical-mean-value}, using
\eqref{eq:pluricanonical-ball-volume} and $r_m^{-2n}=(1+2nm)^n$,
gives
\[
 |\sigma_m(y)|_{h^m}^2
 \le C_{x,B}(1+m)^n e^{-(2B-\sqrt{2n-1})r(y)}.
\]
We now fix $B=1+\tfrac12\sqrt{2n-1}$. For all sufficiently
large $m$, in particular $m\ge 2B^2+2$ as required in the
derivation of \eqref{eq:pluricanonical-weighted-energy},
we obtain, with $C_x$ independent of $m$ and $y$,
\begin{equation}\label{eq:pluricanonical-global-decay}
    |\sigma_m(y)|_{h^m}^2
    \leq C_x(1+m)^ne^{-2d_\eta(x,y)}.
\end{equation}

With
\[
 A_m=\max\{1,\sqrt{C_x}(1+m)^{n/2}\},\qquad
 s_{m,x}=A_m^{-1}\sigma_m,
\]
\eqref{eq:pluricanonical-global-decay} gives
$|s_{m,x}(y)|_{h^m}\le e^{-d_\eta(x,y)}\le1$, proving
\eqref{eq:pluricanonical-peak-bound} and
\eqref{eq:pluricanonical-peak-decay}.
Since $A_m^{2/m}\to1$, \eqref{eq:pluricanonical-center} gives
\[
 |s_{m,x}(x)|_{h^m}^{2/m}
 = A_m^{-2/m}|\sigma_m(x)|_{h^m}^{2/m}\longrightarrow1\qquad(m\to\infty).
\]
\end{proof}

\subsubsection{Holomorphic extension and
the Einstein determinant}

In both cases of Theorem~\ref{thm:stein-envelope}, $U$ is
open in the connected Stein manifold $N$, and the map
\begin{equation}\label{eq:envelope-restriction-isomorphism}
    \OO(N)\longrightarrow\OO(U)
\end{equation}
is bijective.

We measure distances in $M$. If $u_j\in U$
and $u_j\to p\in\partial_N U$ in $N$, then
\begin{equation}\label{eq:envelope-intrinsic-escape}
 d_\eta(x,u_j)\longrightarrow\infty\qquad(x\in M).
\end{equation}
Indeed, in case~\ref{case:envelope-global} the limit $p$
lies outside $M$. In case~\ref{case:envelope-relative},
$u_j=\pi(\iota(u_j))\to\pi(p)$ in $W$. If $\pi(p)\in M$,
then $\pi(p)\in U$ since $U$ is closed in $M\cap W$.
Continuity of $\iota$ would give $p=\iota(\pi(p))\in U$.
Thus $\pi(p)\notin M$. In either case no subsequence
converges in $M$. Each closed metric ball about $x$ is
the image under $\exp_x$ of the corresponding compact ball
in $T_xM$ by \cite[Theorem~6.19 and Corollary~6.21]{LeeRiemannian2018}.
This proves \eqref{eq:envelope-intrinsic-escape}.

To bound the determinant of $\eta$ near $\partial_N U$,
we first control holomorphic functions on a compact subset
of $N$ by their values on a fixed compact subset of $U$.

\begin{lemma}\label{lem:envelope-extension-estimate}
For every compact subset $L\subset N$,
there exists a nonempty compact subset
$Q\subset U$ such that
\begin{equation}\label{eq:envelope-extension-estimate}
    \sup_L|f|\leq\sup_Q|f|,
    \qquad f\in\OO(N).
\end{equation}
\end{lemma}

\begin{proof}
By \eqref{eq:envelope-restriction-isomorphism}, $N$ is a
holomorphic extension of $U$. By
\cite[Lemma~5.4.1, p.~137]{Hormander1990}, there is a compact
set $Q\subset U$ satisfying \eqref{eq:envelope-extension-estimate}.
If $L$ is empty we may take $Q$ to be any singleton in $U$.
\end{proof}

On $U$ the canonical bundles of $M$ and $N$ both restrict
to $K_U$. Let $h^*$ denote the metric on $K_M^{-1}$ dual
to $h$. For $x\in U$, $m\ge m_x$ as in
Lemma~\ref{lem:decaying-pluricanonical-peaks} and
$\tau\in H^0(N,K_N^{-1})$, \eqref{eq:envelope-restriction-isomorphism}
gives a unique $F_{m,x,\tau}\in\OO(N)$ such that
\begin{equation}\label{eq:envelope-contracted-section}
 F_{m,x,\tau}|_U=(\tau|_U)^{\otimes m}(s_{m,x}|_U).
\end{equation}
In particular, on $U$ we have
\begin{equation}\label{eq:envelope-contracted-norm}
    |F_{m,x,\tau}|^{2/m}
    =
    |\tau|_{h^*}^2
    |s_{m,x}|_{h^m}^{2/m}.
\end{equation}

\begin{lemma}\label{lem:envelope-determinant-bound}
For every compact subset $L\subset N$
and every $\tau\in H^0(N,K_N^{-1})$,
we have
\begin{equation}\label{eq:envelope-anticanonical-bound}
    \sup_{U\cap L}|\tau|_{h^*}^2<\infty.
\end{equation}

Consequently, for every point $p\in N$,
there exist a relatively compact
coordinate neighborhood $V$ of $p$
and a constant $C_V>0$ such that,
writing
\[
    \eta=
    \sqrt{-1}\sum_{i,j=1}^n
    \eta_{i\bar j}\,
    dz_i\wedge d\bar z_j
\]
on $U\cap V$, one has
\begin{equation}\label{eq:envelope-determinant-bound}
    \det(\eta_{i\bar j})\leq C_V
    \qquad\text{on }U\cap V.
\end{equation}
\end{lemma}

\begin{proof}
Given a compact set $L\subset N$, we choose $Q$ as in
Lemma~\ref{lem:envelope-extension-estimate}. For fixed
$x\in U\cap L$ and $m\ge m_x$, equations
\eqref{eq:envelope-contracted-norm},
\eqref{eq:envelope-extension-estimate} and
\eqref{eq:pluricanonical-peak-bound} give
\[
 |\tau(x)|_{h^*}^2 |s_{m,x}(x)|_{h^m}^{2/m}
 =|F_{m,x,\tau}(x)|^{2/m}
 \le\sup_Q |F_{m,x,\tau}|^{2/m}
 \le\sup_Q|\tau|_{h^*}^2 .
\]
By \eqref{eq:pluricanonical-peak-normalization}, letting
$m\to\infty$ gives $|\tau(x)|_{h^*}^2\le\sup_Q|\tau|_{h^*}^2$.
Since $Q$ depends only on $L$, taking the supremum over
$x\in U\cap L$ gives
\begin{equation}\label{eq:envelope-uniform-dual-bound}
 \sup_{U\cap L}|\tau|_{h^*}^2\le\sup_Q|\tau|_{h^*}^2<\infty.
\end{equation}

For $p\in N$, Cartan's Theorem~A
\cite[Theorem~7.2.8, p.~190]{Hormander1990} applied to
$K_N^{-1}$ gives global sections generating the stalk at $p$.
Their values span the fiber, so some $\tau\in H^0(N,K_N^{-1})$
satisfies $\tau(p)\ne0$. In any coordinates about $p$ we write
\[
 \tau=b(z)(dz_1\wedge\cdots\wedge dz_n)^{-1}.
\]
On a sufficiently small neighborhood $V$ of $p$ with compact
closure in the chart, $\inf_{\overline V}|b|>0$. Since
$|dz_1\wedge\cdots\wedge dz_n|_h^2=1/\det(\eta_{i\bar j})$,
\eqref{eq:envelope-uniform-dual-bound} with $L=\overline V$ gives
\[
 \det(\eta_{i\bar j})
 =\frac{|\tau|_{h^*}^2}{|b|^2}
 \le\frac{\sup_Q|\tau|_{h^*}^2}{\inf_{\overline V}|b|^2}
 \quad\text{on }U\cap V .
\]
\end{proof}

\subsubsection{Analyticity and codimension
of the envelope complement}

We show that the functions in \eqref{eq:envelope-contracted-section}
vanish on $\partial_N U$ and have no common zero in $U$.

\begin{lemma}\label{lem:envelope-complement-analytic}
There exists a proper closed complex
analytic subset $Z\subset N$ such that
\[
    U=N\setminus Z.
\]
\end{lemma}

\begin{proof}
We fix $x\in U$, $m\ge m_x$ and $\tau\in H^0(N,K_N^{-1})$.
For $p\in\partial_N U$ let $u_j\in U$ satisfy $u_j\to p$ in $N$.
By \eqref{eq:envelope-anticanonical-bound} applied to
$\{p\}\cup\{u_j:j\ge1\}$, the norms $|\tau(u_j)|_{h^*}$ are
bounded. Equations \eqref{eq:envelope-contracted-norm},
\eqref{eq:pluricanonical-peak-decay} and
\eqref{eq:envelope-intrinsic-escape} give
\[
 |F_{m,x,\tau}(u_j)|
 \le |\tau(u_j)|_{h^*}^m e^{-d_\eta(x,u_j)}
 \longrightarrow0 .
\]
By continuity,
\begin{equation}\label{eq:envelope-boundary-vanishing}
    F_{m,x,\tau}(p)=0.
\end{equation}

We set
\[
 \mathscr F=\{F_{m,x,\tau}:x\in U,\ m\ge m_x,\
                  \tau\in H^0(N,K_N^{-1})\},\qquad
 Z=\bigcap_{F\in\mathscr F} F^{-1}(0).
\]
By \eqref{eq:envelope-boundary-vanishing},
\begin{equation}\label{eq:envelope-boundary-inclusion}
 \partial_N U\subset Z .
\end{equation}
Each zero locus is analytic on all of $N$. By
\cite[Chapter~II, Theorem~5.5]{DemaillyCADG}, near each point
the intersection defining $Z$ equals the intersection of a
finite subfamily. In particular $Z$ is analytic.

For $x\in U$, we choose $\tau$ with $\tau(x)\ne0$ as in the
proof of Lemma~\ref{lem:envelope-determinant-bound}.
By \eqref{eq:pluricanonical-peak-normalization},
$s_{m,x}(x)\ne0$ for all sufficiently large $m$. Thus
\[
 F_{m,x,\tau}(x)=\tau(x)^{\otimes m}(s_{m,x}(x))\ne0,
\]
and hence
\begin{equation}\label{eq:envelope-no-interior-zeros}
 Z\cap U=\varnothing .
\end{equation}

By \eqref{eq:envelope-boundary-inclusion} and
\eqref{eq:envelope-no-interior-zeros}, $U$ is a nonempty
open and closed subset of $N\setminus Z$. Since $Z$ is a
proper analytic subset of the connected manifold $N$,
$N\setminus Z$ is connected by
\cite[Chapter~II, Remark~4.2]{DemaillyCADG}.
Hence $U=N\setminus Z$.
\end{proof}

A hypersurface component would allow a quotient of sections
that is holomorphic on $U$ but cannot extend to $N$.

\begin{lemma}\label{lem:envelope-complement-codimension}
The analytic set $Z=N\setminus U$
has complex codimension at least two
in $N$.
\end{lemma}

\begin{proof}
Suppose $D$ is an irreducible component of $Z$ of codimension one.
Its reduced ideal on the complex manifold $N$ is locally
principal by \cite[Chapter~II, Theorem~6.6(a)]{DemaillyCADG}.
Local generators differ by holomorphic units and define the
line bundle $\OO_N(D)$ with its canonical section $s_D$
whose zero set is exactly $D$.
For $p\in D$ we choose $t\in H^0(N,\OO_N(D))$ with $t(p)\ne0$
by \cite[Theorem~7.2.8]{Hormander1990}. As $U\cap D=\varnothing$,
\eqref{eq:envelope-restriction-isomorphism} extends
$(t/s_D)|_U$ to $F\in\OO(N)$. The sections $t$ and $Fs_D$
agree on $U$ and hence on $N$ by connectedness. This contradicts
$t(p)\ne0$. Since $Z$ is proper, its codimension is at least two.
\end{proof}

\subsubsection{Exclusion of isolated points
in the envelope complement}

Near an isolated point of $N\setminus U$, we use the real
and imaginary parts of the coordinates to bound
$\sum_j\eta^{j\bar j}$. Together with
\eqref{eq:envelope-determinant-bound}, this gives an upper
bound for $\eta$ in the same coordinates.

\begin{lemma}\label{lem:envelope-complement-puncture}
The analytic set $Z=N\setminus U$
has no isolated points.
\end{lemma}

\begin{proof}
Suppose $p$ is an isolated point of $Z$. In
case~\ref{case:envelope-global} we set $Y=N$ and $P=\id_N$.
In case~\ref{case:envelope-relative} we set $Y=X$ and
$P=\pi\colon N\to W\subset X$. In both cases $P|_U$ is the
inclusion of $U$ into $Y$, and $P(p)\notin M$ by the proof of
\eqref{eq:envelope-intrinsic-escape}.

Since $P$ is locally biholomorphic, there is a neighborhood
$V$ of $p$ with $V\cap Z=\{p\}$ such that $P|_V$ maps $V$
biholomorphically onto a coordinate ball $B(0,2a)$ in $Y$
centered at $P(p)$. In these coordinates
\[
 B(0,2a)\cap M=P(V\setminus\{p\})=B(0,2a)\setminus\{0\}.
\]
We use the same coordinates on $V$ via $P$. For
$V_a=\{0<|z|<a\}$ and $S=\{|z|=a\}$, compactness of
$\overline{B(0,a)}$ in $Y$ gives
\[
 \overline{V_a}^{\,M}=\overline{B(0,a)}\cap M=V_a\cup S,
 \qquad \partial_M V_a=S.
\]
In particular, $S$ is compact in $M$.

By \eqref{eq:envelope-intrinsic-escape},
for every fixed $o\in M$ we have
\[
    d_\eta(o,z)\longrightarrow+\infty
    \qquad\text{as }z\to0,\ z\ne0.
\]
Since $S$ is compact in $M$,
the triangle inequality gives
\[
    d_\eta(z,S)
    \geq d_\eta(o,z)
        -\sup_{q\in S}d_\eta(o,q).
\]
Consequently,
\begin{equation}\label{eq:envelope-puncture-sphere-distance}
    d_\eta(z,S)\longrightarrow+\infty
    \qquad\text{as }z\to0,\ z\ne0.
\end{equation}

It follows that there exists
$0<a_0<a$ such that
\begin{equation}\label{eq:envelope-puncture-ball-containment}
    B_\eta(z,2)\subset V_a
    \qquad\text{whenever }0<|z|<a_0.
\end{equation}
Indeed, by
\eqref{eq:envelope-puncture-sphere-distance},
we may choose $a_0$ so that
$d_\eta(z,S)>2$ for every such $z$.
For $y\in M\setminus V_a$, every piecewise smooth path from
$z$ to $y$ meets $S$, so $d_\eta(z,y)\ge d_\eta(z,S)>2$.

We write $z_j=x_j+\ii y_j$ for $1\le j\le n$. By
\eqref{eq:real-complex-factors}, $x_j$ and $y_j$ are
$\eta_{\R}$-harmonic on $V_a$. For $0<|z|<a_0$,
\eqref{eq:envelope-puncture-ball-containment} gives
$\overline{B_\eta(z,1)}\subset V_a$. Each function
$f\in\{a+x_j,a+y_j\}$ is positive and harmonic there,
with $f\le2a$. By \eqref{eq:kahler-real-ricci},
$\Ric_{\R}(\eta_{\R})=-\eta_{\R}$.
In \cite[Theorem~6, (4.15), pp.~350--351]{ChengYauGradient1975}
we take radius one, $c=a$ and $m_1=\cdots=m_5=0$,
since $\Delta_{\eta_{\R}}f=0$. At the center this gives
\[
 |\nabla_\eta f|(z)\le C_n(f(z)+a)\le3C_na .
\]
Consequently,
\begin{equation}\label{eq:envelope-puncture-coordinate-gradients}
    |\nabla_\eta x_j|(z)
    +
    |\nabla_\eta y_j|(z)
    \leq C_{n,a}
\end{equation}
for every $0<|z|<a_0$.

Let $G=(\eta_{i\bar j})$ in the coordinates $z$. We write
$\eta^{i\bar j}=(G^{-1})_{ji}$ as in
\eqref{eq:metric-conventions}. Since
$\partial x_j=dz_j/2$ and $\partial y_j=dz_j/(2\ii)$,
\[
 |\nabla_\eta x_j|^2=|\nabla_\eta y_j|^2
 =\tfrac12\eta^{j\bar j}.
\]
Therefore,
\eqref{eq:envelope-puncture-coordinate-gradients}
implies the inverse trace estimate
\[
    \sum_{j=1}^n\eta^{j\bar j}
    \leq C
    \qquad\text{on }\{0<|z|<a_0\},
\]
where $C$ is independent of $z$.

Equivalently, the eigenvalues
of $(\eta_{i\bar j})$ with respect
to the Euclidean Hermitian metric
are bounded below by a positive
constant.
Thus there exists $c>0$ such that
\begin{equation}\label{eq:envelope-puncture-metric-lower}
    \eta\geq c\,\ddbar|z|^2
    \qquad\text{on }\{0<|z|<a_0\}.
\end{equation}

Applying the proof of \eqref{eq:envelope-determinant-bound}
in the coordinates $z$ at $p$ and decreasing $a_0$ if needed,
we obtain a constant $C'>0$ such that
\begin{equation}\label{eq:envelope-puncture-determinant}
    \det(\eta_{i\bar j})\leq C'
    \qquad\text{on }\{0<|z|<a_0\}.
\end{equation}

Let $\lambda_1(z),\ldots,\lambda_n(z)$
denote the eigenvalues of
$(\eta_{i\bar j})$ with respect
to the Euclidean Hermitian metric.
By
\eqref{eq:envelope-puncture-metric-lower}
and
\eqref{eq:envelope-puncture-determinant},
we have
\[
    \lambda_j(z)\geq c,
    \qquad
    \prod_{j=1}^n\lambda_j(z)\leq C'.
\]
Consequently, for every $j$,
\[
    \lambda_j(z)
    \leq
    \frac{C'}{\prod_{k\ne j}\lambda_k(z)}
    \leq C'c^{1-n}.
\]
Hence
\begin{equation}\label{eq:envelope-puncture-metric-equivalence}
    c\,\ddbar|z|^2
    \leq\eta
    \leq C'c^{1-n}\ddbar|z|^2
    \qquad\text{on }\{0<|z|<a_0\}.
\end{equation}

For a Euclidean unit vector $\xi\in\C^n$ we set
$\gamma(r)=r\xi$, $0<r\le a_0/2$. By
\eqref{eq:metric-conventions} and
\eqref{eq:envelope-puncture-metric-equivalence},
\[
 d_\eta(\gamma(a_0/2),\gamma(r))\le L_\eta(\gamma)
 \le \sqrt{2C'c^{1-n}}\,a_0/2,
\]
contrary to \eqref{eq:envelope-intrinsic-escape} as $r\downarrow0$.
\end{proof}

\begin{proof}[Proof of Theorem~\ref{thm:stein-envelope}]
In both cases, Lemma~\ref{lem:envelope-complement-analytic}
shows that $N\setminus U$ is a closed analytic subset of $N$.
By Lemma~\ref{lem:envelope-complement-codimension} its
codimension is at least two, and by
Lemma~\ref{lem:envelope-complement-puncture} it has no
isolated points.
\end{proof}

The range $2\leq k<n$ in Theorem~\ref{C1} is sharp among
deletions of codimension at least two. In fact, if a domain
$M$ in a complex manifold $X$ of dimension $n\geq2$ admits
a complete K\"ahler metric $\eta$ with $\Ric(\eta)=-\eta$,
then $X\setminus M$ has no isolated point.

Indeed, if $p$ were such a point, we could choose a coordinate
ball $W$ about $p$ with $U=W\cap M=W\setminus\{p\}$.
By Lemma~\ref{lem:deletion-local-bound} applied to $|f|$ for
$f\in\OO(U)$, there is a compact $K\subset U$ such that
$p\in\overline{\widehat K_U}$ in $W$. Thus $U$ is
not Stein, so $N_U\setminus\iota(U)\ne\varnothing$.
By Theorem~\ref{thm:stein-envelope}\textup{\ref{case:envelope-relative}},
this complement is analytic of positive codimension and has
no isolated points. For $q\in N_U\setminus\iota(U)$, we choose
$u_j\in U$ with $\iota(u_j)\to q$, using the density of
$\iota(U)$ in $N_U$. If $\pi(q)\in U$, then
\[
    q=\lim_{j\to\infty}\iota(u_j)
     =\lim_{j\to\infty}\iota\bigl(\pi(\iota(u_j))\bigr)
     =\iota(\pi(q))\in\iota(U),
\]
a contradiction. Hence $N_U\setminus\iota(U)\subset\pi^{-1}(p)$,
which is discrete since $\pi$ is locally biholomorphic.
This contradicts Theorem~\ref{thm:stein-envelope}.

On a complex surface an analytic subset of codimension at
least two is discrete. The local conclusion of
Theorem~\ref{thm:stein-envelope} therefore implies local
Steinness. Here a domain $M\subset X$ is \emph{locally Stein}
in $X$ if every point of $X$ has a neighborhood $W$ such
that $M\cap W$ is Stein whenever it is nonempty.

\begin{proof}[Proof of Corollary~\ref{cor:stein-envelope-surface}]
Let $W\subset X$ be a coordinate ball meeting $M$. For each
component $U$ of $M\cap W$, Theorem~\ref{thm:stein-envelope}%
\textup{\ref{case:envelope-relative}} shows that $N_U\setminus U$
is discrete and has no isolated points. Hence $U=N_U$ is Stein.

The components $U_j$ of $M\cap W$ are open and at most
countably many. By
\cite[Ch.~I, Theorem~6.18 and its proof, p.~51]{DemaillyCADG},
each $U_j$ admits a smooth strictly plurisubharmonic
exhaustion $\rho_j$, which we may take to be nonnegative
by adding a constant. We define $\rho$ on $M\cap W$ by
$\rho|_{U_j}=j+\rho_j$. For every $c\in\R$,
\[
    \{\rho<c\}=\bigcup_{j<c}\{x\in U_j:\rho_j(x)<c-j\}
        \Subset M\cap W,
\]
since the union is finite. Thus $M\cap W$ is Stein by
\cite[Theorem~5.2.10, p.~127]{Hormander1990}.

If $X$ is Stein, the Docquier--Grauert theorem
\cite[\S3.1, Definition~11, and \S3.6, S\"atze~10--11]{DocquierGrauert1960},
in the form \cite[Theorem~(4.3)]{SiuLevi1978}, gives
Steinness of $M$. For $X=\C^2$ the exhaustion criterion
\cite[Theorem~5.2.10, p.~127]{Hormander1990} then gives pseudoconvexity.
\end{proof}

In dimension three the codimension bound leaves only
curves and isolated points. Excluding isolated points
therefore determines the dimension of every component,
as illustrated by Lemma~\ref{lem:counterexample-geometry}.

\begin{corollary}\label{cor:stein-envelope-threefold}
If $n=3$ in Theorem~\ref{thm:stein-envelope} and
$N\setminus U\ne\varnothing$, then $N\setminus U$
is a pure one-dimensional analytic set.
\end{corollary}

\begin{proof}
Each irreducible component has dimension at most one.
A zero-dimensional component would consist of a point lying
on no other component, by maximality of the component. The components form a
locally finite family of closed sets by
\cite[Chapter~II, (5.3)]{DemaillyCADG}. A sufficiently small
neighborhood of the point would therefore miss every other
component, contrary to Theorem~\ref{thm:stein-envelope}.
\end{proof}

We now return to the global extension hypothesis of
Theorem~\ref{intro:stein-extension}. In a Stein surface
the dimension bound rules out a nonempty complement.
In higher dimensions compactness of the complement
gives the same conclusion, since a Stein manifold
contains no compact analytic subvariety of positive
dimension.

\begin{corollary}\label{cor:envelope-surface-filling}
Let $N$ be a connected Stein surface
and let $M\subset N$ be a domain
such that the restriction map
\[
    \OO(N)\longrightarrow\OO(M)
\]
is bijective.
If $M$ admits a complete
K\"ahler--Einstein metric $\eta$
satisfying $\Ric(\eta)=-\eta$,
then $M=N$.
\end{corollary}

\begin{proof}
By Theorem~\ref{thm:stein-envelope},
the complement $N\setminus M$
is an analytic set of complex
codimension at least two and
has no isolated points.
Since $\dim_{\C}N=2$, the complement
must be empty.
\end{proof}

\begin{corollary}\label{cor:envelope-compact-complement}
Let $N$ be a connected Stein manifold
and let $M\subset N$ be a domain
such that the restriction map
\[
    \OO(N)\longrightarrow\OO(M)
\]
is bijective.
Suppose that $M$ admits a complete
K\"ahler--Einstein metric $\eta$
satisfying $\Ric(\eta)=-\eta$.

If $N\setminus M$ is compact,
then $M=N$.
\end{corollary}

\begin{proof}
By Theorem~\ref{thm:stein-envelope},
the complement $N\setminus M$
is a closed analytic subset of $N$.

By \cite[Theorem~3, p.~926]{NarasimhanEmbedding}, there is a
holomorphic embedding $F:N\to\C^{2\dim_{\C}N+1}$.
The components of $F$ separate the points of $N$. Thus the compact analytic
subset $N\setminus M$ is finite by
\cite[Chapter~II, Theorem~5.9]{DemaillyCADG}. Since
Theorem~\ref{thm:stein-envelope} excludes isolated points,
$N\setminus M$ is empty.
\end{proof}

\begin{remark}
\label{rem:envelope-mok-yau}
For relatively compact domains in Stein manifolds,
the equivalence of \textup{(i)} and \textup{(ii)} in
Theorem~\ref{thm:intro-stein-domains} is due to
Mok--Yau \cite[Main Theorem and \S3.2, pp.~52--53]{MokYau}.
Without relative compactness, Theorem~\ref{thm:stein-envelope}
describes the complement in a smooth Stein envelope
of a domain admitting a complete negative
K\"ahler--Einstein metric.
In particular, Corollary~\ref{cor:stein-envelope-surface}
gives pseudoconvexity for arbitrary domains in $\C^2$
admitting such a metric.
\end{remark}

\begin{remark}
\label{rem:envelope-completeness-problem}

Let $M=N\setminus Z$ be as in Theorem~\ref{C1} and let
$f\in\OO(M)$.
Since $|f|$ is plurisubharmonic, Lemma~\ref{lem:deletion-local-bound}
gives a local bound for $|f|$ near every point of $Z$.
The set $Z$ is analytic, so $f$ extends uniquely to $N$ by
\cite[Chapter~II, Remark~4.2]{DemaillyCADG}. Since $N$ is Stein,
it is the envelope of holomorphy of $M$ by
\cite[Theorem~5.4.3 and the paragraph following it]{Hormander1990}.
In the example corresponding to $k$, the complement
$N\setminus M=Z$ has codimension $k$. As $k$ varies,
these examples realize every codimension $2\leq k<n$.
For $n=3$, $Z=\{0\}\times\C$ is a noncompact smooth curve, as
permitted by Corollaries~\ref{cor:stein-envelope-threefold}
and~\ref{cor:envelope-compact-complement}.

In dimension two, Corollary~\ref{cor:envelope-surface-filling}
excludes the same construction. Indeed, if a domain $M$ in
a connected Stein surface $N$ admits a complete negative
K\"ahler--Einstein metric and every $f\in\OO(M)$ extends
to $N$, then $M=N$.

At a singular point of a Stein space the anticanonical
sheaf need not be locally free. Even if it is, the proof of
Lemma~\ref{lem:envelope-complement-puncture} uses a coordinate
ball centered at the missing point both to estimate the inverse
metric and to construct the radial curve. The conclusion about
isolated points therefore remains restricted to smooth envelopes.

For comparison, let $p$ be an isolated log canonical
algebraic surface singularity which is not log terminal.
On a sufficiently small strongly pseudoconvex neighborhood
$U$ of $p$ with smooth boundary and Cartier canonical divisor,
Datar--Fu--Song \cite[Theorems~1.1 and~1.2, pp.~80--81]{DatarFuSong2023}
construct a negative K\"ahler--Einstein metric $h$ of finite
volume on $U\setminus\{p\}$ satisfying
\[
 \lim_{x\to p}d_h(q,x)=+\infty
 \qquad(q\in U\setminus\{p\}).
\]
This estimate concerns approach to $p$ and gives no
distance bound for approach to $\partial U$.
\end{remark}

\section*{Acknowledgments}

The author thanks Max Hallgren and Yuan Yuan
for helpful discussions concerning the subject
of this paper. The author is also grateful to
Peter Ebenfelt and Ming Xiao for their
encouragement and support.

\section*{AI-use declaration}

The author developed the general approach to the
correspondence problem studied in this paper.
In the course of this work, the author used OpenAI's
ChatGPT to study background material, locate references,
translate passages from non-English sources, and improve
the exposition. ChatGPT also helped the author keep track
of notation and of the relations among results in this
paper and the companion papers on K\"ahler--Ricci solitons
\cite{ganguly2026nontrivialexpandingkahlerriccisolitons,
GangulySolitonRigidity2026,GangulyKRsol2026Paper21}.

The author used ChatGPT to revise portions of the
proofs and to check mathematical arguments and citations.
In particular, the counterexamples
to instantaneous completeness in
Subsection~\ref{sec:incomplete-counterexamples} were
developed through repeated exchanges between the author
and ChatGPT (GPT-6.2 and GPT-6.3). Suggestions from these
exchanges contributed both to the geometric construction
in Lemma~\ref{lem:counterexample-geometry} and to its
extension to all codimensions $2\leq k<n$ in
Theorem~\ref{C1}.

The author takes full responsibility for the mathematical
statements, proofs, references, and exposition of this paper.

\renewcommand{\bibliofont}{\linespread{0.965}\footnotesize}
\def\MR#1{\unskip}
\bibliographystyle{amsplain}
\bibliography{KRFSoumya}
\end{document}